\documentclass[11pt,a4paper]{article}
\usepackage[margin=27mm]{geometry}
\usepackage{etoolbox}
\usepackage[T1]{fontenc}
\usepackage{lmodern,amsmath,mathtools,amssymb,amsthm,mathrsfs,microtype,enumitem,xcolor}
\usepackage[colorlinks=true,linkcolor=teal,urlcolor=teal,citecolor=teal]{hyperref}
\newtheorem{theorem}{Theorem}[section]
\newtheorem{lemma}[theorem]{Lemma}
\newtheorem{prop}[theorem]{Proposition}
\newtheorem{cor}[theorem]{Corollary}
\newcommand{\C}{\mathbb C}
\newcommand{\PP}{\mathbb P}
\newcommand{\Q}{\mathbb Q}
\newcommand{\OO}{\mathcal O}
\newcommand{\F}{\mathcal F}

\newcommand{\ddc}{dd^c}
\newcommand{\tr}{\operatorname{tr}}
\newcommand{\ord}{\operatorname{ord}}
\newcommand{\Lie}{\mathcal L}

\newcommand{\Div}{\operatorname{div}}
\newcommand{\supp}{\operatorname{supp}}
\newcommand{\chartenergy}{\mathcal E}
\newcommand{\Id}{\operatorname{Id}}
\allowdisplaybreaks
\makeatletter
\numberwithin{equation}{section}

\newcommand{\proofpart}[1]{%
  \par\addpenalty{\@secpenalty}\addvspace{3.5ex plus 1ex minus .2ex}%
  \refstepcounter{part}%
  \addcontentsline{toc}{part}{\protect\numberline{\thepart}#1}%
  \noindent{\large\scshape Part \thepart}\par\nobreak\smallskip
  {\noindent\LARGE\bfseries\raggedright #1\par}\nobreak\medskip\@afterheading}
\renewcommand*\@pnumwidth{2.3em}
\renewcommand*\@tocrmarg{3em}
\renewcommand*\l@part[2]{%
  \addpenalty{-\@highpenalty}\vskip .6em
  {\bfseries\@dottedtocline{-1}{0em}{2.4em}{#1}{#2}}}
\renewcommand*\l@section{\@dottedtocline{1}{1.5em}{2.4em}}
\renewcommand{\subsectionmark}[1]{}

\def\ps@running{\let\@mkboth\markboth
 \def\@oddhead{\normalfont\footnotesize\itshape\rightmark\hfil\normalfont\footnotesize\thepage}%
 \let\@evenhead\@oddhead\let\@evenfoot\@empty\let\@oddfoot\@empty}
\makeatother
\hypersetup{pdftitle={Entire curves on surfaces of log general type},
  pdfsubject={The Green--Griffiths--Lang conjecture for surfaces of log general type},
  pdfauthor={Bin Guo, Lei Hou, and Song-Yan Xie},
  pdfkeywords={Green--Griffiths--Lang conjecture, entire curves,
    surfaces of log general type, weak second main theorem, Kobayashi hyperbolicity,
    holomorphic foliations, jet differentials},
  bookmarksnumbered=true,bookmarksdepth=2}
\title{Entire curves on surfaces of log general type}
\author{Bin Guo, Lei Hou, and Song-Yan Xie}
\date{21 December 2026}
\makeatletter
\renewcommand{\maketitle}{\thispagestyle{plain}%
  \begin{center}
  {\LARGE\@title\par}\vspace{10pt}
  {\large\@author\par}\vspace{6pt}
  {\small\@date\par}
  \end{center}}
\makeatother
\begin{document}
\maketitle

\begin{abstract}
We prove the Green--Griffiths--Lang conjecture for smooth complex projective surfaces $X$ of general type. We also prove its logarithmic version. The finiteness of rational and elliptic curves follows from the recent work of OpenAI on Vojta's conjecture.

The main difficulty is to exclude a Zariski dense entire curve. We lift it successively in the Demailly--Semple tower of $X$ until the lift is no longer Zariski dense. On its Zariski closure $Z$, the jet determines a tangent line at a general point, giving rise to a possibly singular foliation by curves. Since $Z$ need not be a surface, McQuillan's theorem does not apply directly.

We overcome this difficulty by studying the transverse dynamics of the foliation. By averaging disks of a single lifted curve, we obtain a measured family of leaves. On a typical leaf parametrized by $\C$, the bigness of $K_X$ forces the logarithmic expansion of holonomy, averaged over circles, to grow at least linearly with the radius in \emph{every} transverse direction.

It turns out that most points of a large parameter disk are mapped close to the singular set of the foliation. Making use of recent progress on the reduction of singularities of foliations, we compare the motions of two nearby points there under the same change of time. We find \emph{one} transverse direction in which even the circular mean of the positive part grows sublinearly along a sequence of radii, contradicting the above linear lower bound.

For surfaces of log general type we also prove a weak second main theorem with truncation at one. Suppose the image of an entire curve lies neither in the boundary nor in the exceptional locus of the logarithmic Green--Griffiths--Lang theorem. Even after omitting one preimage of the boundary, the counting function dominates a fixed positive multiple of the Nevanlinna characteristic outside a set of radii of finite measure.
\end{abstract}

\begingroup\small
\par\endgroup

\section{Introduction}\label{srf:start}

An \emph{entire curve} on a complex projective variety $X$ is a nonconstant holomorphic map $\C\to X$.
Green and Griffiths \cite{GG} and Lang \cite{Lang,LangBook} conjectured that if $X$ is of general type, the images of all entire curves on $X$ are contained in a common proper algebraic subset of $X$. Much of the interest in the Green--Griffiths--Lang conjecture comes from its close analogy with the Bombieri--Lang conjecture in number theory. The latter predicts that the rational points of a positive-dimensional projective variety of general type over a number field are not Zariski dense. This follows from a much more precise conjecture of Vojta \cite{Voj} on heights.

For curves of genus at least two, the geometric assertion follows immediately from the uniformization theorem, while the arithmetic one is the celebrated theorem of Faltings. We used to think that the arithmetic problem would be the more difficult one in higher dimensions as well. Rather surprisingly, two proofs of the Bombieri--Lang conjecture in arbitrary dimension have recently been announced, one by \href{https://github.com/AndrewVSutherland/alpoge-anon-claude}{Levent Alp\"oge and an anonymous collaborator} with the help of Claude, the other by OpenAI \cite{WCV}. The Green--Griffiths--Lang conjecture, however, remains open in higher dimensions.

In this paper we settle the case of surfaces. Suppose that $X$ admits a Zariski dense entire curve. By the theory of jet differentials, some lift of this curve in the Demailly--Semple tower is no longer Zariski dense. Let $Z$ be the Zariski closure of the first such lift. Since the preceding lift is Zariski dense, $Z$ projects onto the preceding stage.

Here we use the fact that $X$ is a surface. The admissible directions at each point of the preceding stage form a projective line. Over a general point of that stage, $Z$ cuts out a nonempty proper algebraic subset of this line, hence a finite set of directions. The projection is therefore \'etale at a general point of $Z$, and the direction recorded there lifts uniquely to a tangent line to $Z$. These lines define a foliation by curves on $Z$.

\begin{theorem}\label{srf:compact}
A smooth connected complex projective surface $X$ of general type contains only finitely many rational and elliptic curves, and the image of every entire curve on $X$ lies in one of them.
\end{theorem}

Here a rational or elliptic curve means an integral curve whose normalization has genus zero or one, respectively. Denote by $B_X$ the union of these curves.

The exceptional set $B_X$ also appears in Lang's conjecture on rational points \cite{Lang}. In Vojta's dictionary \cite{Voj,NW}, the degree of a line bundle pulled back to an algebraic curve plays the role of the height or the Nevanlinna characteristic function. The geometric inequality of OpenAI \cite[Theorem~14.1, (14.2)]{WCV} implies that $X$ contains only finitely many rational and elliptic curves, without any assumption on the Chern numbers (Theorem~\ref{wc:main}). In \S\ref{wc:section}, we deduce the result for surfaces directly from their estimates on Witt jets.

If the Zariski closure of an entire curve is of dimension one, then the entire curve can be lifted to the normalization of this closure. By the uniformization theorem, the genus of this normalization is at most one. Conversely, $\C$ can be mapped surjectively onto any rational or elliptic curve. Thus one has
\[
             B_X=\bigcup_{f:\C\to X}f(\C),
\]
where $f$ runs over all entire curves on $X$.

By Brody's theorem \cite{Brody}, a compact complex manifold is Kobayashi hyperbolic if and only if it admits no entire curves. For the surface $X$ of Theorem~\ref{srf:compact}, the above equality shows that this is equivalent to $B_X=\varnothing$. Thus rational and elliptic curves are the only obstructions to Kobayashi hyperbolicity on a smooth complex projective surface of general type.

In the logarithmic case, it is $K_X+D$ that we require to be big. Here $D$ is a reduced divisor with simple normal crossings on a smooth projective surface $X$. For an integral curve $C\subset X$ not contained in $D$, let $\nu_C:\widetilde C\to X$ be the normalization followed by inclusion, and let $S_C=(\nu_C^{-1}D)_{\rm red}$. Each branch of $C$ over $D$ contributes one point to $S_C$, regardless of its order of contact.

\begin{theorem}\label{srf:main}
Let $X$ be a smooth connected complex projective surface and $D$ a reduced divisor with simple normal crossings, possibly empty. If $K_X+D$ is big, then only finitely many integral curves $C\subset X$ not contained in $D$ satisfy
\begin{equation}\label{log:par}
                 2g(\widetilde C)-2+\#S_C\le 0 .
\end{equation}
Their union $B_X$ is a proper closed algebraic subset of $X$, and one has
\[
 \bigcup_{\substack{f:\C\to X\setminus D\\ f\ \text{nonconstant holomorphic}}} f(\C)
                   =B_X\setminus D .
\]
\end{theorem}

Taking $D=\varnothing$ in Theorem~\ref{srf:main} gives Theorem~\ref{srf:compact}.

For arbitrary $D$, an entire curve in $X\setminus D$ with one-dimensional Zariski closure $C$ lifts to $\widetilde C\setminus S_C$. By uniformization, this punctured curve admits a nonconstant holomorphic map from $\C$ precisely when \eqref{log:par} holds. In that case it is $\PP^1$, $\C$, $\C^*$ or a compact elliptic curve, and in each case one can take the map to be surjective. Thus it remains to prove the finiteness in \eqref{log:par} and to exclude a Zariski dense entire curve in $X\setminus D$.

\subsection*{Counting intersections with the boundary}

By Theorem~\ref{srf:main}, an entire curve $f:\C\to X$ with $f(\C)\not\subset D\cup B_X$ must meet $D$. How often must it do so?

Let $n_f(s,D)$ count the distinct points of $f^{-1}D$ in $|z|<s$. Even a point over a crossing of $D$ is counted only once. With $a_+=\max\{a,0\}$, put
\[
 \overline N_f(r,D)=\int_1^r n_f(s,D)\frac{ds}{s},\qquad
 N_f^-(r,D)=\int_1^r\bigl(n_f(s,D)-1\bigr)_+\frac{ds}{s}.
\]
Thus $N_f^-$ omits one point of $f^{-1}D$ nearest to the origin. We compare these counting functions with the Nevanlinna characteristic $T_{f,H}$ of $f$ with respect to an ample line bundle $H$.

\begin{theorem}[Weak second main theorem]\label{wsm:main}
Let $(X,D)$ and $B_X$ be as in Theorem~\ref{srf:main}, and let $H$ be an ample line bundle on $X$ with a smooth positive metric. There exists a constant $c>0$, depending only on $(X,D,H)$, such that every entire curve $f:\C\to X$ with $f(\C)\not\subset D\cup B_X$ satisfies
\begin{equation}\label{wsm:usual}
  c\,T_{f,H}(r)\le N_f^-(r,D)\le\overline N_f(r,D)
\end{equation}
for all sufficiently large $r$ outside a set $E_f\subset[1,\infty)$ of finite Lebesgue measure.
\end{theorem}

In particular, $f^{-1}D$ contains at least two distinct points.

The proof of Theorem~\ref{srf:main} controls even limits of disks in $X\setminus D$. Suppose their domains exhaust $\C$ and their areas are uniformly bounded on compact disks. A nonconstant entire limit obtained by locally uniform convergence off a closed discrete set may meet $D$. Yet all such principal limits lie in a fixed auxiliary divisor containing $D\cup B_X$ (\S\ref{wsm:sec}).

Now allow the disks to meet $D$ and mark its preimages. Suppose the areas tend to infinity while the number of marks and the boundary length are negligible compared with the area. If a fixed compact set away from the auxiliary divisor carried a positive proportion of the area, we could localize there by Duval's theorem \cite{Duv}. To avoid the marks even at points of concentration, we first adjoin a meromorphic coordinate with poles of increasing order at the marks. The reparametrized disks would then avoid $D$ while their nonconstant principal limit would meet the compact set (Lemma~\ref{wsm:sparse}), a contradiction.

We combine this control of the area away from the divisor with the boundary estimate \eqref{wsm:collar} on a resolution. Why can we omit one point? If a disk has $n\ge1$ marks, take a $d$-sheeted cover totally ramified over one of them and unramified elsewhere. The area and boundary length are multiplied by $d$, whereas the number of marks becomes $d(n-1)+1$. Dividing by $d$ and letting $d\to\infty$ leaves $n-1$.

Integrating the disk estimates and treating the finitely many remaining curves separately, we obtain a bound for every $1<r<R$ (Proposition~\ref{wsm:radii}). The exceptional set of radii enters only when we choose $R$ so that the error involving $T_{f,H}(R)$ is negligible compared with $T_{f,H}(r)$.

In \S\ref{wsm:punctured} we adapt the two-radius estimate to annuli. Every holomorphic map from a punctured disk to $X\setminus D$ whose image is not contained in $B_X$ extends across the puncture as a holomorphic map to $X$ (Corollary~\ref{wsm:picard}). We deduce that every holomorphic map from a smooth connected complex quasi-projective variety to $X\setminus D$ with image not contained in $B_X$ is algebraic (Corollary~\ref{wsm:algebraic}).

\subsection*{Finiteness and algebraic degeneracy}

Let $X$ be a smooth complex projective surface of general type. Bogomolov \cite{Bog} proved that if $c_1(X)^2>c_2(X)$, then $X$ contains only finitely many rational and elliptic curves. In their pioneering work, Lu and Yau \cite[Theorem~1]{LuYau} showed that under the stronger assumption $c_1(X)^2>2c_2(X)$ the image of every entire curve on $X$ lies in one of these curves. McQuillan \cite[Theorem~0.2]{McQ} then proved that under Bogomolov's original hypothesis $c_1(X)^2>c_2(X)$, no entire curve has Zariski dense image in $X$.

To compare the two proofs, suppose for simplicity that $X$ is minimal. Fix an ample line bundle $A$ on $X$. Under Bogomolov's hypothesis one has, for all sufficiently large $m$, a nonzero symmetric differential (see \cite[Lemma~2]{LuYau})
\[
             \sigma\in H^0(X,\operatorname{Sym}^m\Omega_X^1\otimes A^{-1}).
\]
By the fundamental vanishing theorem (see Green and Griffiths \cite{GG}, Siu and Yeung \cite{SY97} and Demailly \cite[Corollary~7.9]{DemJets}), every entire curve $f:\C\to X$ satisfies $\sigma_{f(t)}(f'(t))=0$. At a point $x$ where $\sigma_x\ne0$, the homogeneous equation $\sigma_x(v)=0$ of degree $m$ cuts out at most $m$ points $[v]$ on the projective line $\PP(T_xX)$. Every entire curve passing through $x$ must be tangent there to one of these directions.

Suppose that $f$ has Zariski dense image in $X$. Its first lift $f_1:\C\to\PP(TX)$, given by $t\mapsto(f(t),[f'(t)])$, extends across the zeros of $f'$ by cancellation. By the above equation, the Zariski closure $Z$ of $f_1(\C)$ is a surface generically finite over $X$. When $c_1(X)^2>2c_2(X)$, Lu and Yau \cite[Lemma~3]{LuYau} used Miyaoka's method \cite{Miy} to show that $\OO_{\PP(TX)}(1)|_Z$ is big. This gave them a second equation on $Z$ forcing $f_1(\C)$ to lie in a proper algebraic subset of $Z$, a contradiction.

McQuillan's idea was to exploit the foliation already determined by the first jets. At a general point $(x,[v])$ of $Z$, the line $\C v$ lifts uniquely to a tangent line to $Z$. These lines define a foliation by curves on $Z$ to which $f_1$ is tangent. A resolution of $Z$ is again a surface of general type. Applying his theorem on parabolic leaves \cite[Theorem~B]{McQ} to the induced foliation on this resolution, McQuillan ruled out such a Zariski dense lift. Brunella \cite[\S\S2--3]{BrunB} explained how the tautological inequality is used in McQuillan's argument.

The finiteness of rational and elliptic curves on $X$ does not by itself rule out a Zariski dense entire curve. In the compact case, we shall average the disks of such a curve and prove that part of the limiting area falls outside $B_X$. This idea is closely related to two results of Duval. In \cite{DuvSing} he proved that on a projective variety, if an Ahlfors current gives positive mass to an irreducible curve, then this curve must be rational or elliptic. His localization theorem \cite{Duv} shows that as long as an Ahlfors current gives positive trace mass to some compact set, there exists an entire curve whose intersection with this compact set has positive area.

\subsection*{General surfaces and complements of plane curves}

We apply Theorems~\ref{srf:compact} and~\ref{srf:main} to the Kobayashi conjecture \cite{Kob} for surfaces in $\PP^3$ and to complements of plane curves, respectively. In this paper, \emph{general} means that the assertion holds on some nonempty Zariski open subset of the parameter space, and \emph{very general} means that it holds outside a countable union of proper algebraic subsets.

\begin{theorem}\label{wc:compact}
For each $d\ge5$, a general surface of degree $d$ in $\PP^3$ is Kobayashi hyperbolic.
\end{theorem}

For a plane curve $D$ of degree $d$, one has $K_{\PP^2}+D\sim(d-3)H$, where $H$ is a line. If $d\ge4$, this divisor is ample. Since every curve meets $D$, no elliptic curve can satisfy \eqref{log:par}. Theorem~\ref{srf:main} therefore gives the following result.

\begin{theorem}\label{wc:log-ggl}
Let $D\subset\PP^2$ be a reduced plane curve of degree $d\ge4$ with simple normal crossings. There are only finitely many integral rational curves $C\subset\PP^2$ not contained in $D$ whose normalizations have at most two points over $D$. The image of every nonconstant holomorphic map $\C\to\PP^2\setminus D$ is contained in one of these curves.
\end{theorem}

Each such $C$ gives an entire curve since $\widetilde C\setminus S_C$ is $\C$ or $\C^*$. For instance, the line $y=\zeta x$ with $\zeta^4=-1$ meets the Fermat quartic $x^4+y^4+z^4=0$ only at $[1:\zeta:0]$. The map $t\mapsto[t:\zeta t:1]$ parametrizes the punctured line.

For a general tuple of total degree at least five, we shall exclude all such rational curves and obtain the following stronger conclusion.

\begin{theorem}\label{wc:complement}
Let $d_1,\ldots,d_r$ be positive integers with $d_1+\cdots+d_r\ge5$. Let $(D_1,\ldots,D_r)$ be a general tuple of plane curves of degrees $d_1,\ldots,d_r$, respectively, and let $D=D_1+\cdots+D_r$. Then $\PP^2\setminus D$ is hyperbolically embedded in $\PP^2$, and its Kobayashi distance is complete.
\end{theorem}

Xie and Zhao \cite[Theorems~A and~C]{XZ} proved that a general surface in $\PP^3$ of degree $d\ge18$ contains no rational or elliptic curves and is Kobayashi hyperbolic. Their criterion for families \cite[Theorems~B and~D]{XZ}, combined with the work of Hou, Huynh, Merker and Xie \cite[Remark~7.5]{HHMX}, gives the same conclusion for $d\ge17$. Cui, Hou, Liu and Xie \cite[Theorem~1.1]{CHLX} treated degrees $15$ and $16$.

For complements of plane curves, Hou, Huynh, Merker and Xie \cite[Theorem~1.8]{HHMX} proved hyperbolicity for very general curves of degree $d\ge12$, and Cui, Hou, Liu and Xie \cite{CHLX} for general curves of degree $11$. Building on the work of Hou, Wang and Xie \cite{HWX}, Xie and Zhao \cite[Theorem~F]{XZ} proved, in particular, that the complement of two general cubics is hyperbolically embedded in $\PP^2$.

In our recent work on the Kobayashi conjecture \cite[Theorem~1.1]{GHX}, we determined the real Hausdorff codimensions of the exceptional loci for hypersurfaces and their complements in sufficiently high dimension. In the companion paper \cite[Theorems~A and~B]{GHXII}, we proved that almost every surface of degree $d\ge6$ in $\PP^3$ is Kobayashi hyperbolic, as is the complement of almost every plane curve of degree $d\ge5$. Here \emph{almost every} refers to the Fubini--Study volume on the space of equations of a fixed degree.

Estimating the Hausdorff codimension of the exceptional locus and controlling its Zariski closure are two different problems. Even a countable set of parameters may be Zariski dense. Conversely, Theorems~\ref{wc:compact} and~\ref{wc:complement} place the exceptional parameters in a proper Zariski closed subset without determining their precise Hausdorff codimension.

Clemens \cite{Clem} gave a lower bound for the genus of curves on a very general hypersurface. Xu \cite{Xu} showed that a very general surface of degree $d\ge5$ in $\PP^3$ contains no rational or elliptic curves. Coskun and Riedl \cite{CR} proved that every integral curve $C$ on a very general quintic surface satisfies $2g(\widetilde C)-2\ge\deg(C)/5$, where $\widetilde C$ is the normalization of $C$. Since $K_X=\OO_X(d-4)$, Theorem~\ref{srf:compact} and Brody's theorem already give the hyperbolicity of a very general surface for each $d\ge5$.

For each fixed $e\ge1$, Xu \cite[Theorem~1 and the remark on p.~612]{XuPlane} proved that if $D$ is a general plane curve of degree $d\ge5$, then every integral plane curve of degree $e$ distinct from $D$ meets $D$ in at least $d-2$ distinct points. For any number of components, the logarithmic genus bound of Chen \cite[Corollary~1.19]{ChenLog} excludes the rational curves in Theorem~\ref{wc:log-ggl} for a very general tuple.

To pass from \emph{very general} to \emph{general} in Theorems~\ref{wc:compact} and~\ref{wc:complement}, we follow the idea of Xie and Zhao \cite[\S\S6.2 and~7.3--7.4]{XZ}. The key is to bound the degrees of the exceptional curves uniformly over a nonempty Zariski open subset of the parameter space. Xie and Zhao obtained such a bound by studying the Poincar\'e problem for the foliations arising from $2$-jet differentials.

In our case, a result of OpenAI \cite[Proposition~14.2]{WCV} gives, for each exceptional curve, a hypersurface of uniformly bounded degree containing the curve but not the ambient surface. Intersecting this hypersurface with the surface gives the desired degree bound (Lemma~\ref{wc:uniform}). With only finitely many degrees to consider, we use stable maps for surfaces and parametrizations of rational curves for complements to show that the locus of parameters admitting an exceptional curve is constructible. If this locus were dense, it would contain a nonempty open set, contrary to the results of Xu and Chen.

Thus Theorem~\ref{wc:log-ggl} excludes entire curves in the complement for a general tuple. To deduce Theorem~\ref{wc:complement}, it remains to check the boundary strata. Each $D_i$ meets the other components in $d_i(d-d_i)$ distinct points, where $d=\sum_i d_i$. By adjunction the resulting punctured curve has log canonical degree $d_i(d-3)>0$. Zaidenberg's criterion \cite[Theorem~1.6]{ZaiEmbed} now gives hyperbolic embedding and completeness (\S\ref{wc:families}).

\subsection*{Outline of the proof of Theorem~\ref{srf:main}}\label{intro:idea}

\paragraph{1. Transverse expansion and stability.}
Write $\Delta=D$. By Theorem~\ref{wc:main} and the uniformization theorem, we need only exclude the existence of a Zariski dense entire curve in $X\setminus\Delta$. Suppose that there is such a curve. From this we shall construct a foliation and compare nearby leaves. If we perturb the initial point slightly in a direction transverse to a leaf and then proceed along the leaf through the new point, how much will this displacement expand?

We measure the expansion by the logarithm of the ratio of the lengths of the infinitesimal displacement at the end point and at the initial point. A typical leaf will be parametrized by $\C$, so that we can take the average of this logarithm on circles in the parameter plane. The bigness of $K_X+\Delta$ will force this circular average to grow at least linearly with the radius in \emph{every} nonzero transverse direction. However, by comparing suitably chosen pairs of nearby leaves, we shall find \emph{one} direction such that along some sequence of radii, even the average of the positive part of this logarithm grows only sublinearly. Since we have only one entire curve to start with, how shall we find nearby leaves?

\paragraph{2. From an entire curve to a foliation.}
To obtain nearby leaves we shall apply Duval's localization theorem. This involves taking limits of disks. In the compact case we obtain another entire curve on $X$. In the logarithmic case, will the new curve still avoid $\Delta$?

Even when the areas are locally bounded, the principal component of the limit may meet $\Delta$. In the blowup of $\C^2$ at the origin, for example, the lifts of $z\mapsto(z,\epsilon)$ avoid the exceptional curve for $\epsilon\ne0$, but the strict transform of the limiting line meets it. The directions $[z:\epsilon]$ account for a sphere bubble.

We therefore consider the class $\mathcal G$ of nonconstant holomorphic maps $f:\C\to X$ with image not contained in $\Delta$ which arise in this way. More precisely, there must be disks $f_n:\{|z|<r_n\}\to X\setminus\Delta$, with $r_n\uparrow\infty$ and uniformly bounded area on each fixed compact disk, converging to $f$ locally uniformly off a closed discrete set. Every entire curve in $X\setminus\Delta$ belongs to $\mathcal G$.

In \S\ref{main:equation} we start with a nonzero logarithmic jet differential $P$ of order $k$ with a negative twist. In the compact case, the existence of such differentials on surfaces of general type follows from the Riemann--Roch calculation of Green and Griffiths \cite{GG} and the vanishing theorem of Bogomolov \cite{BogTensor}. Merker \cite{Merker} treated smooth hypersurfaces of general type in projective space. Demailly \cite[Theorem~0.5]{Dem} proved the existence theorem for all smooth projective varieties of general type, and Cadorel \cite[Theorem~5.0.1]{Cadorel} gave an algebraic proof. Demailly's argument carries over with little change to the logarithmic case (see Campana, Darondeau, Demailly and Rousseau \cite[Theorem~1.7]{CDDR}).

For fixed $k$ and twist, a nonzero $P$ of least weight is invariant under reparametrization (see \cite[Corollary~3.4]{Dem} and \cite[p.~64]{CDDR}). For an entire curve $f:\C\to X\setminus\Delta$, the logarithmic vanishing theorem (see Siu and Yeung \cite{SY97}, Dethloff and Lu \cite[Theorem~4.3(b)]{DL} and \cite[Proposition~1.6]{CDDR}) gives, in local coordinates,
\[
                 P(f,f',\ldots,f^{(k)})=0 .
\]
We need the same equation for every $f\in\mathcal G$, even when $f$ meets $\Delta$ (Proposition~\ref{sjc:main}). Thanks to the negative twist, we can choose a metric for which $\log\|P(j^k f_n)\|$ is subharmonic on each approximating disk. The maximum principle then gives a local bound for $\|P(j^k f)\|$ near each point of $f^{-1}\Delta$. Hence $P(j^k f)$ extends holomorphically across these points and the usual logarithmic derivative argument gives its vanishing (Lemma~\ref{jet:vanishing}).

The jets satisfying this equation may still project onto the whole surface. We shall use the equation to determine the tangent direction of a lifted curve.

We start with $X_0=X$ and $f_0=f$, and write $X_i$ for the $i$-th stage of the ordinary Demailly--Semple tower, also over $\Delta$. In the first step we take the projective bundle of lines in $TX$. In each subsequent step, the tangent vectors whose projections lie in the line recorded in the preceding step form a distribution of rank two, and we take the lines in this distribution to form the projective bundle at the next level (\S\ref{srf:order}). The lift $f_i:\C\to X_i$ thus obtained records the tangent line of $f_{i-1}$. By invariance under reparametrization, the above equation implies that for every Zariski dense $f\in\mathcal G$ the lift $f_k$ is not Zariski dense in $X_k$.

Among all Zariski dense members of $\mathcal G$, we choose one for which the first order $m$ at which the lift fails to be Zariski dense is as small as possible. By minimality, $f_{m-1}$ is dense in $X_{m-1}$, and hence the proper subvariety
\[
             Z_0=\overline{f_m(\C)}^{\,\mathrm{Zar}}\subsetneq X_m
\]
maps surjectively onto $X_{m-1}$. Here we use the fact that $X$ is a surface. Each fiber of $X_m\to X_{m-1}$ is a projective line, so the projection of $Z_0$ is generically finite.

For $m=1$ this is the surface considered by Lu and Yau~\cite{LuYau} and McQuillan~\cite{McQ}. For $m=2$ such hypersurfaces in $X_2$ are familiar from the $2$-jet method of Demailly and El Goul~\cite{DEG}, P\u{a}un~\cite{Paun} and, in the logarithmic case, Rousseau~\cite{Rou}. See also the recent work of Hou, Xie and their collaborators~\cite{HHMX,CHLX,HWX}.

In these two cases one usually starts with a nonzero negatively twisted invariant jet differential of order $m$ and takes an irreducible component $Z$ of its zero divisor containing $f_m(\C)$. If one assumes that $f_m(\C)$ is Zariski dense in $Z$, then $Z$ is precisely $Z_0$. Here we take the Zariski closure of the lift from the outset. This allows us to work at order $m$ even when the given jet differential has order $k>m$.

At a point where the projection $Z_0\to X_{m-1}$ is \'etale, the tangent line recorded at this point lifts uniquely to a line in $TZ_0$. These lines give a foliation of normal rank $m$, and $f_m$ is tangent to it. Since $\dim Z_0=m+1$, when $m>1$ we are already beyond the surface case to which McQuillan's theorem on parabolic leaves applies.

\paragraph{3. From one curve to a measured family of planes.}
In a flow box $T\times\mathbb D$, each plaque $\{a\}\times\mathbb D$ is represented by one point $a$ of the transversal $T$. What we need is a nonzero measure on $T$ which has no atoms and is invariant under holonomy. Arbitrarily close to a typical point of $T$ we can then find other points of the support. The secants joining them to the given point will provide the transverse direction in the last step of the proof.

We take a birational model $U$ of $Z_0$ with finite quotient charts and a smooth projective resolution $W\to U$ (\S\ref{main:model}). We measure area on $W$. The advantage of $U$ will appear when we study the motion near the singularities of the foliation. In its adapted charts the linear part of a local generator at every zero is nonnilpotent (Theorem~\ref{log:charts}).

On $W$ we take logarithmic averages of disks of the lifted curve. As in Ahlfors' theory of covering surfaces \cite{Ahl}, we choose radii so that the integrated boundary length is negligible compared with the integrated area. This gives a positive closed current $T_W$. Its projection $T_X$ satisfies $T_X\cdot(K_X+\Delta)>0$ (Proposition~\ref{srf:spatial}). Could all the projected area be carried by algebraic curves?

Here the distinction between entire curves in the complement and maps in $\mathcal G$ becomes important. A map in $\mathcal G$ with one-dimensional Zariski closure may pass through the boundary. Its closure need not satisfy \eqref{log:par}. Nevertheless, the one-dimensional Zariski closures of such maps are still finite in number (Theorem~\ref{log:finite}). At a boundary contact, deformation of the branch gives extra vanishing of a logarithmic Witt symbol. This allows us to use the estimates of OpenAI \cite{WCV} together with the ramification relation. We denote by $B_*$ the union of these curves and $\Delta$. Thus $B_X\cup\Delta\subseteq B_*$.

We prove that some of the projected area falls outside $B_*$. The point is to apply the covering estimate to the approximating disks while they still avoid $\Delta$. The intersection count enters with coefficient one, so that Jensen's formula cancels the corresponding curvature term exactly (Proposition~\ref{lfour:budget}).

To localize this part of the area, we apply Duval's theorem to the pair consisting of a lifted disk and an approximating disk in the complement. If a proper algebraic subset of a lower stage carried any of this area, we could localize at the first such stage. The resulting curve projects to a nonconstant map to $X$ meeting $X\setminus B_*$. The pairing ensures that this projection still belongs to $\mathcal G$ (Lemma~\ref{lfour:product}). It must therefore be Zariski dense, although its lift at this lower stage is already degenerate (Theorem~\ref{locjet:lower}). This explains why we chose $m$ minimal among \emph{all} dense members of $\mathcal G$.

We thus obtain a nonzero diffuse part $R_W$ of $T_W$ (Theorem~\ref{srf:current}). In a regular flow box it has the form
\[
          R_W=\int_T [\{a\}\times\mathbb D]\,d\lambda(a),
          \qquad \lambda(\{a\})=0 .
\]
Closedness gives the holonomy invariance of $\lambda$. From now on we consider a typical leaf for this measure. It need not contain the original lifted curve.

\emph{Boundary contacts of typical leaves.} On the common regular open set $W^\circ\simeq U^\circ$, almost every leaf is Zariski dense in $W$ and has universal cover $\C$ (Corollary~\ref{iend:leaf}). There is a further difficulty at the boundary. To use the bigness of $K_X+\Delta$ we shall project two tangent vectors to $X$ and take their exterior product. The logarithmic Jacobian occurring in this computation may have poles. Let $P_-$ be the union of the components over $\Delta$ transverse to the foliation along which the twisted logarithmic Jacobian $\mathcal J_0$ of \S\ref{log:transverse} has a pole.

We cannot assume that the projection of a typical covering plane belongs to $\mathcal G$. What suffices is that in every measurable union of leaves of positive measure we can find one leaf admitting an entire map whose projection belongs to $\mathcal G$ (Proposition~\ref{log:select}). If a family of positive measure met $P_-$, we could choose such a map so that its lift to the covering plane would have to omit or be totally ramified over infinitely many points. This contradicts the ramification relation. In fact the support of the current on $U$ misses a neighborhood of $P_-$ (Proposition~\ref{log:miss}).

On the smooth covering charts of $U$, let $K$ be the dual of the saturated field line bundle. We use the same notation for the resulting $\Q$-Cartier class on $U$. On any measurable union of leaves of positive measure, the time form gives an upper bound of zero for the degree of $K$, and the variation of the leafwise Poincar\'e metric gives a lower bound of zero for the degree of $K+P_-$. Since the two degrees agree, both vanish (Theorem~\ref{pclk:main}). Using Brunella's covering tubes \cite{Brun,BrunProj} to vary large disks transversally and a spatial Wronskian to exclude periods, we obtain an injective affine parametrization $y:\C\to W^\circ$ of almost every leaf (Theorem~\ref{stube:main}).

\emph{Bott parallel transport.} We can now make precise the displacement considered at the beginning. Take small transversals $T_0,T_z$ through $p=y(0)$ and $y(z)$, respectively. Choose a path on the leaf from $p$ to $y(z)$. If we move $p$ a little on $T_0$ and follow the nearby plaques along this path, we arrive at a point of $T_z$. This is the holonomy map $H_z$ as a germ at $p$. The tangent space of each transversal is naturally identified with the ambient tangent space modulo the tangent line to the leaf. With these identifications,
\[
             G(z,0)=d(H_z)_p:N_p\longrightarrow N_{y(z)}
\]
is parallel transport for the Bott connection on the normal bundle $N$. It is independent of the path in the covering plane, since this plane is simply connected.

For a local generator $V$ of the foliation, write $y'=gV(y)$ and vary the initial point while keeping $g$ fixed. The resulting variation $u$ satisfies $u'=g\,dV_{y(z)}u$. Its class modulo the field direction is $G(z,0)x$ if its initial class is $x$ (\S\ref{pla:sec}).

No metric enters this construction. To measure the length of a normal vector we take the quotient of the Hermitian metric in the adapted charts of $U$. There is no reason for $G(z,0)$ to preserve this length. For instance, for the equation $dw/dz=w$, a displacement $\epsilon$ from the leaf $w=0$ at $z=0$ becomes $\epsilon e^z$ at $z$. In the Euclidean metric the logarithm of the ratio of lengths is $\Re z$. On the circle $|z|=r$ its mean is zero, whereas the mean of its positive part is $r/\pi$.

We take the positive part to avoid cancellation between expansion on one arc and contraction on another. For $0\ne x\in N_p$, let
\[
 h_x(z)=\log\|G(z,0)x\|,\qquad
 L_x(r)=\frac1r M_r\big[(h_x-h_x(0))_+\big],
\]
where $M_r$ denotes the average on $|z|=r$. At the same marked point we shall prove
\[
 \begin{aligned}
   \liminf_{r\to\infty}L_x(r)&>0 &&\text{for every } x\ne0,\\
   \lim_{n\to\infty}L_x(2^n)&=0 &&\text{for some fixed } x\ne0 .
 \end{aligned}
\]

\paragraph{4. Why there must be growth in every transverse direction.}
The direction in the second estimate will come from secants on a transversal. We cannot prescribe it in advance. In rank two, for instance, the matrix $\operatorname{diag}(e^{2t},e^{-t})$ has determinant $e^t$, yet it contracts the second coordinate line as $t\to+\infty$. How can we obtain a lower bound which works for every vector?

Consider a complete flag $0=P_0\subset P_1\subset\cdots\subset P_m=N$ transported along the leaf. Given $x\ne0$, take the smallest $j$ such that $x\in P_j(0)$. Its image in the line $P_j(0)/P_{j-1}(0)$ is nonzero. If $u_j$ is the logarithm of the norm of a parallel generator of $P_j/P_{j-1}$, the quotient norm gives
\[
                       h_x(z)\ge u_j(z)+C_x .
\]
It thus suffices to find one flag for which we have growth on each of the $m$ quotient lines.

Let $\omega$ be the pullback by $y$ of the Fubini--Study form of a projective embedding of $W$. Write
\[
          m_p(r)=\int_{|z|<r}\omega,\qquad
          T(r)=\int_0^r m_p(t)\,\frac{dt}{t}.
\]
For a distribution of flags invariant under parallel transport and of finite energy (Theorem~\ref{bda:main}), Jensen's formula and the ratio theorem (Theorem~\ref{ajr:main}) give, for almost every choice of a marked point and a flag,
\[
                 M_r u_j-u_j(0)=b_j T(r)+o(T(r)).
\]
The slopes $b_j$ are constant along the plane but may depend on the plane and the flag. We choose the distribution so that $b_1\le\cdots\le b_m$ almost surely (Theorem~\ref{bsf:main}). The idea is to minimize the sum of the average slopes of $\det P_j$ for $1\le j<m$. Changing $P_j$ alone amounts to choosing a line in $P_{j+1}/P_{j-1}$. If $b_j>b_{j+1}$ on an invariant part of positive measure, we could choose an invariant distribution of lines there with average slope at most half the average slope of the determinant of $P_{j+1}/P_{j-1}$. This would decrease the sum.

Why is the first slope positive? Let $\pi_U:U\to X$ be the projection and $V$ a local generator of the foliation. For a parallel generator $v$ of $P_1$ and a representative $\widetilde v$, consider
\[
                    d\pi_U(V)\wedge d\pi_U(\widetilde v).
\]
Since $X$ is a surface this takes values in $\pi_U^*K_X^{-1}$. It is unchanged if we add a multiple of $V$ to $\widetilde v$. If it vanished identically along the plane, successive differentiation of the contact equations would force all $m$ independent contact forms to annihilate $v$, which is impossible (see \eqref{bdb:rows}).

We use the bigness of $K_X+\Delta$ to write $s(K_X+\delta\Delta)\sim H+E$ with $H$ very ample, $E$ effective, $\delta<1$ close to one and $s\delta$ integral (see \eqref{log:choice}). We take the $s$-th power of the exterior product and multiply by the pullback of $\sigma_E/\sigma_\Delta^{s\delta}$, where the $\sigma$'s are the canonical sections. This is where the avoidance of $P_-$ and the adapted charts are used. They control the denominator and give an upper bound $C\|v\|^s$ for the norm of the resulting tensor. In Jensen's formula its zeros make a nonnegative contribution, the field dual has degree zero and the projected area measured by $H$ is positive. It follows that $b_1>0$ (proof of Corollary~\ref{asim:main}).

We can fix the marked point and flag in a common set of full measure before choosing $x$. For every $x\ne0$ we now have
\[
       \liminf_{r\to\infty}
       \frac{M_r[(h_x-h_x(0))_+]}{T(r)}\ge b_j\ge b_1>0 .
\]
So far we have measured the growth in terms of $T(r)$. How does $T(r)$ compare with the radius $r$?

\paragraph{5. Linear growth of the area and geometry at infinity.}
We shall prove that $m_p(r)\sim c_p r$ for some $c_p>0$. It follows that $T(r)\sim c_p r$, and hence that $\liminf_{r\to\infty}L_x(r)\ge c_p b_1>0$ for every $x\ne0$. In the course of the proof we also find out \emph{where} the area lies. After rescaling, it is concentrated on finitely many rays issuing from the origin. We shall compare nearby leaves in the sectors between these rays.

A spatial Wronskian and a packing estimate give
\[
           d=\limsup_{r\to\infty}\frac{\log m_p(r)}{\log r}\le1
           \qquad\text{(Theorem~\ref{ala:main})}.
\]
Even $d=1$ would allow, for instance, growth like $r/\log r$. To go further, observe that the circular means of the functions $u_j/b_j$ have the same leading term $T(r)$. How much of this common growth can we see before taking circular means?

Consider the normalized logarithmic derivatives
\[
                   W_j=\frac{2\partial_z u_j}{b_j}.
\]
Changing a parallel generator adds a constant to $u_j$, which disappears on differentiation. The $\bar\partial$-derivatives of the $W_j$ are given, up to a common factor, by $dd^c u_j/b_j$. After rescaling along suitable sequences of radii, the measures $dd^c u_j/b_j$ have the same limit as the rescaled area. Theorem~\ref{acm:main} also controls the holomorphic parts, so that up to additive constants the $W_j$ have the same leading term, the Cauchy transform of the limiting area measure.

If $d<1$, the constants used to center the $W_j$ converge, some to zero and others to nonzero limits (Corollary~\ref{asi:sub}). Using this distinction we construct a local differential form near a zero of the field. After multiplication by cutoffs, the $\bar\partial$-derivative comes entirely from the cutoffs. As their supports shrink, integrability makes the conditional mean of this derivative tend to zero along a sequence. On the other hand, for each fixed cutoff we first let the radius tend to infinity. Comparing the local expansion with the common Cauchy transform gives a positive lower bound for the absolute value of the same mean, independent of the cutoff (Theorem~\ref{vex:main}, \eqref{vex:small}--\eqref{vex:limit}).

It remains to consider $d=1$. We restrict the family of marked planes with flags to an invariant part of positive measure on which all $b_j$ are bounded away from zero (Proposition~\ref{sfl:plane}). Let $B(r)$ be the smoothed disk area in \eqref{acpe:mass} and $P(r)=B(r)/r$. Write $\omega(r\,\cdot)$ for the image of $\omega$ under $z\mapsto z/r$. Along suitable sequences with $B(r)\ge r^\alpha$ as in Theorem~\ref{acp:main} and $\omega(r\,\cdot)/B(r)\to\mu\ne0$, the two facts we need are
\[
 \frac{W_j(rz)-\alpha_j(r)}{P(r)}\longrightarrow\mathcal C_\mu(z),
 \qquad
 \min_j\frac{|W_j(rz)|}{P(r)}\longrightarrow0
\]
locally in measure. Here $\alpha_j(r)$ are centering constants and $\mathcal C_\mu$ is the common Cauchy transform in \eqref{acps:common}. The second assertion comes from estimates near the zeros of the field (\S\S\ref{main:zeros}--\ref{main:alternatives}).

Pass to a subsequence along which both limits hold almost everywhere and the $\alpha_j(r)/P(r)$ converge on the Riemann sphere. At almost every $z$, $\mathcal C_\mu(z)$ must cancel one of the finite limits. The index may vary with $z$. Hence the gradient of the subharmonic potential $u$ with $2\partial_z u=\mathcal C_\mu$ takes only finitely many values almost everywhere. It follows that $u$ is the maximum of finitely many real affine functions (Lemma~\ref{adp:convex}).

Why do we get a limit along \emph{all} radii? Comparing different centers on the same plane, we prove that the differences $\alpha_i(r)-\alpha_j(r)$ converge and that $P(r)$ has a finite positive subsequential limit (Theorem~\ref{tre:main}). The advantage of smoothing is that at a downward crossing of a positive level, \eqref{acpe:ode} allows us to apply Lemma~\ref{wce:width}. There $P(r)$ is approximated, with relative error tending to zero, by one of finitely many widths. Each width is a fixed multiple of the circular mean on $|z|=1$ of $\max_{i\in J}\Re(-\alpha_i(r)z)$ for a subset $J$ of the indices. Adding a common linear function does not affect the mean. Hence each width depends only on the differences and therefore converges. Only finitely many positive levels can be crossed downwards infinitely often, whereas if the lower and upper limits were different, every positive level between them would be so crossed.

We thus obtain convergence of $P(r)$, and then $m_p(r)/r\to c_p>0$. For a limiting convex potential vanishing at the origin, the slope of a chord from the origin is nondecreasing along each ray. By Jensen's formula and linear growth of the limiting disk mass, the circular mean of these slopes is constant. Hence the potential is linear on each ray. There are now only finitely many possible limits of the rescaled tuples $(W_j(r\,\cdot))_j$. By relative compactness and continuity in $r$, their limit set is connected, hence a single point (\S\ref{rigidity:conclusion}).

In particular, Theorem~\ref{acp:main} gives
\[
 \frac{\omega(r\,\cdot)}{r}\longrightarrow\frac1{2\pi}\Delta U^\infty,
 \qquad U^\infty(z)=\max_{i\in I}\Re(-A_i^\infty z),
 \qquad W_j^\infty=A_j^\infty+2\partial_z U^\infty ,
\]
where $\Delta$ denotes the Laplacian, $I\subset\{1,\ldots,m\}$ is nonempty and $A^\infty\ne0$ is the limit of the tuple obtained by subtracting the mean of the $\alpha_j(r)$ from each component. The maximum changes slope only along finitely many rays. Inside each complementary sector the $W_j(r\,\cdot)$ converge in $L^q_{\rm loc}$, $1\le q<2$, to the constants $W_j^\infty$. Their tuple is nonzero since subtracting the mean of its components gives $A^\infty$. Yet $W_i^\infty=0$ for any $i$ attaining the maximum in this sector.

A simple example illustrates the difficulty. Let $h$ be a smooth positive probability density on $\mathbb R$ and $H(t)=\int_{-\infty}^t h(s)\,ds$. On the plane take
\[
     \omega=h(\Im z)\,dA,\qquad
     W_1(z)=-2\pi\mathrm i H(\Im z),\qquad W_2(z)=W_1(z)+2\pi\mathrm i .
\]
Thus $\partial_{\bar z}W_1=\partial_{\bar z}W_2=\pi h(\Im z)$. By integrating over horizontal chords we get $m_0(r)/r\to2$. The limiting area is length measure on the real axis, and
\[
 \big(W_1(rz),W_2(rz)\big)\longrightarrow
 \begin{cases}
      (-2\pi\mathrm i,0)&\text{if }\Im z>0,\\
      (0,2\pi\mathrm i)&\text{if }\Im z<0 .
 \end{cases}
\]
The vanishing component changes as we cross the real axis. Our upper bound, however, must hold for one and the same initial vector on the whole circle.

\paragraph{6. A single direction with sublinear growth.}
We return to the transverse measure constructed from the original curve. It still has no atoms after the restriction made above. By taking limits of secants on a transversal we can choose a direction $x\ne0$ at the marked point. We need to do this \emph{before} we choose a sector or a scale.

Let us first see why the comparison takes place near the zeros of the field. Fix a compact subset of a sector, away from the limiting rays. The rescaled area measure tends to zero there. By \eqref{ssec:profile} the same is true of the rescaled energy measure of the point and the flag. Thus, outside sets of vanishing ordinary area in the rescaled parameter plane, $\|y'(Rz)\|$ is small in the adapted charts of $U$.

This alone would tell us very little, since in $y'=gV(y)$ the factor $g$ might itself be small. Here we use the fact that
\[
                 \Lambda=(0,b_1W_1^\infty,\ldots,b_mW_m^\infty)\ne0 .
\]
The first entry corresponds to the field direction. On the retained set, \eqref{ssec:flag} gives a positive lower bound for $|g|$. Hence $\|V(y)\|=\|y'\|/|g|$ tends to zero. In a basis adapted to the flag, $g\,dV$ is asymptotically upper triangular with diagonal tending to $\Lambda$ (Lemma~\ref{ajt:main}). Along the ray $z=t\zeta$, $|\zeta|=1$, the expanding blocks are those with $\Re(\zeta\Lambda_j)>0$. We subdivide the sectors along the finitely many rays where these signs change.

Why move two nearby points with the \emph{same} change of time? In local coordinates, for two trajectories $\dot p=a(t)Z(p)$ and $\dot q=b(t)Z(q)$ of a field $Z$ we have
\[
   \frac{d}{dt}(q-p)=a(t)\big(Z(q)-Z(p)\big)
                         +\big(b(t)-a(t)\big)Z(q).
\]
The last term need not be small compared with $|q-p|$. When $a=b$ it disappears, and we can use the linearization to estimate the separation of the two points. We allow the common multiplier to vary in a compact convex set on which the real parts of the resulting nonzero eigenvalues keep their prescribed signs and stay away from zero. Given $\epsilon>0$, take a sufficiently small neighborhood of the prescribed set of zeros. If both trajectories stay in this neighborhood in the free regular locus for all positive time, the expanding component of any limiting secant $h$ has length at most $\epsilon\|h\|$. Otherwise the two points would separate until they could no longer both stay in this neighborhood (Proposition~\ref{dfg:main}).

How can we arrange that both trajectories stay there for all positive time? We use a countable family of tests specifying the neighborhoods, the admissible multipliers and the scales. For two points passing the same test at scale $R$, we can choose a common multiplier and a common terminal time so that both trajectories stay in the prescribed neighborhood and both endpoints pass the test at scale $2R$. Here analytic capacity controls the obstacles to be avoided along the paths, while area controls the sets to be avoided at the endpoints (Theorem~\ref{ajg:main} and Lemma~\ref{ajt:main}). Each step takes at least a fixed positive multiple of $R$ units of time. Iteration therefore covers all positive time.

Why do these comparisons all concern the same vector? Because the tests are countable, we can choose a single sequence of secants on the initial transversal for all of them. Lemma~\ref{car:tangent} gives an $x\ne0$ such that at almost every $z$, for every test set containing $y(z)$ or its prescribed lift, each tangent representative of $G(z,0)x$ is a limit of rescaled secants in that set. Moving the endpoints along their local plaques by amounts of the order of the transverse displacement gives the freedom to choose the tangent representative. In particular we may use the shortest one in the metric at hand. The change of time may depend on the pair of points and on the sector, while $x$ remains fixed.

We used the change of time to control the direction of the secant. To estimate the growth of $\|G(z,0)x\|$, we return to the original radial parameter. In the annulus $R/2\le|z|\le R$, $R=2^n$, away from the bounding rays and outside a set of vanishing rescaled area, the points or their prescribed lifts pass the appropriate tests for all sufficiently large $n$ (\S\ref{hfs:sec}). Thus the expanding component of the shortest representative is negligible compared with its length. On the other blocks the radial eigenvalues have nonpositive real parts. Choosing a Hermitian metric which makes the blocks orthogonal and the nilpotent parts arbitrarily small, we obtain an arbitrarily small upper bound for the radial derivative of the logarithmic norm, up to an error tending to zero.

We integrate along the radii. Changing back to the original metric at the endpoints costs a bounded error. The $L^q$ estimate for the velocity in the field line bundle, with $q>1$, controls the omitted sets and the narrow angles near the rays by H\"older's inequality. We obtain
\[
                  M_R\big[(h_x(z)-h_x(z/2))_+\big]=o(R).
\]
Splitting $h_x(z)-h_x(0)$ at $z/2$, taking positive parts and dividing by $R$, we get
\[
        0\le L_x(R)\le\tfrac12 L_x(R/2)+o(1).
\]
Consequently $L_x(2^n)\to0$ (Proposition~\ref{hfs:main}). For this very vector the lower bound obtained above gives $\liminf_{r\to\infty}L_x(r)\ge c_p b_1>0$. This contradiction excludes a Zariski dense entire curve in $X\setminus\Delta$ and completes the proof of Theorem~\ref{srf:main} (\S\ref{main:conclusion}).

\subsection*{Background on differential equations and hyperbolicity}

\paragraph{Jet differentials.}
The idea of introducing derivatives of higher orders goes back to Bloch \cite{Bloch}. The Bloch--Ochiai theorem \cite{Ochiai,Kaw,GG} asserts that when the irregularity $q(X)=h^0(X,\Omega_X^1)$ exceeds $\dim X$, there is no Zariski dense entire curve on the smooth projective variety $X$. The construction of Bloch makes use of a simple property of an abelian variety. Local lifts to its universal cover differ only by translations. Thus polynomials with constant coefficients in the derivatives of all orders of these lifts descend. The key to the method of Bloch is to make these polynomials vanish along some ample divisor when restricted to a subvariety of this abelian variety. See the exposition of Siu \cite[\S1.1]{SiuHyp}.

Green and Griffiths \cite{GG} introduced the bundles of weighted polynomial jet differentials. Demailly \cite[\S6]{DemJets} developed the theory of invariant jet differentials and realized these differentials on a tower of projective bundles.

The following two results turn jets into differential equations. First, on a smooth projective variety of general type, there exists a nonzero Green--Griffiths jet differential twisted by the inverse of some ample line bundle. For surfaces, this follows from the Riemann--Roch computation of Green and Griffiths \cite{GG} and the vanishing theorem of Bogomolov \cite{BogTensor}. For the case of hypersurfaces see Merker \cite{Merker}, for the general case see Demailly \cite{Dem}, and for an algebraic proof see Cadorel \cite{Cadorel}.

Second, by the fundamental vanishing theorem for entire curves, any such differential vanishes on the jet of every entire curve. See Green and Griffiths \cite{GG}, Siu and Yeung \cite{SY97} and Demailly \cite{Dem,DemSurvey}. For logarithmic jets, see also Noguchi \cite{NogLog}, Dethloff and Lu \cite{DL} and Siu \cite{SiuAbel}. For orbifold jets, see Campana, Darondeau, Demailly and Rousseau \cite{CDDR}.

Section~\ref{sjc:sec} proves the above two assertions in the form needed in this paper. By taking the average over the exponents of the jets, one can reduce the existence problem to the Riemann--Roch theorem for line bundles, while minimality of the weight gives invariance. To prove the vanishing, we combine Jensen's formula with an estimate of the logarithmic derivatives of the roots of homogeneous polynomials in two variables (Lemma~\ref{jet:roots}). The same estimate also applies to the algebraic functions in \S\ref{srf:nev}.

\paragraph{Common zeros of jet differentials.}
How many equations are needed to exclude all tangent directions? If $\Omega_X^1$ is ample, then symmetric differentials of sufficiently high degree with a fixed negative twist have no common zeros on $\PP(TX)$. Debarre \cite{Deb} conjectured that this ampleness holds for a general complete intersection in $\PP^N$ of sufficiently high multidegree and of codimension at least $N/2$.

Brotbek \cite{BrotSurf} proved this conjecture in the case of surfaces. He showed that the base locus projects onto a set of codimension at least two, which is thus a finite set on a surface. In subsequent work he explicitly constructed symmetric differentials on complete intersections of Fermat type \cite{BrotSym}. Building on Brotbek's explicit symmetric differential forms, Xie \cite{XieCot} introduced the \emph{moving coefficients method} and the \emph{product coup} to give the first proof of Debarre's conjecture in all dimensions. Shortly afterwards, Brotbek and Darondeau \cite{BrotDar} gave another proof using Nakamaye's theorem \cite{Nakamaye} on augmented base loci.

For hypersurfaces, Siu \cite{SiuICM,SiuAbel} differentiated the equations along slanted vector fields on the space of vertical jets of the universal family. For explicit constructions of slanted vector fields see Merker \cite{MerkerVF} and Darondeau \cite{DarVF}, and for effective algebraic degeneracy see Diverio, Merker and Rousseau \cite{DMR}. Siu \cite{SiuHyp} proved the hyperbolicity of generic hypersurfaces of sufficiently high degree, and Brotbek \cite{Brot} gave a proof in the case of hypersurfaces by using Wronskian determinants. Riedl and Yang \cite{RY} combined jet differentials with a Grassmannian argument on linear sections to prove hyperbolicity for very general hypersurfaces of sufficiently high degree.

\paragraph{Surfaces in $\PP^3$ and complements of plane curves.}
Several concrete examples of low degrees come from the deformation method. Shiffman and Zaidenberg \cite{ShZ} constructed hyperbolic surfaces by deforming singular surfaces of degree eight. For more examples of each even degree $d\ge8$, see Zaidenberg \cite{Zai}. Duval \cite{DuvSix} constructed a hyperbolic surface of degree six.

For very general surfaces in $\PP^3$, McQuillan \cite{McQ3} obtained the bound $d\ge36$, Demailly and El Goul \cite{DEG} obtained $d\ge21$ by using invariant jet differentials of order two, and P\u{a}un \cite{Paun} obtained $d>18$ by using vector fields on vertical jets of order two. As suggested by Siu, the endpoint case $d=18$ follows from the method of P\u{a}un combined with the direct image theorem of Grauert (see \cite{HHMX}).

Xie and Zhao \cite[Theorems~A and~C]{XZ} proved that a general surface of degree $d\ge18$ in $\PP^3$ is hyperbolic and contains no rational or elliptic curves. Hou, Huynh, Merker and Xie used the vanishing of invariant jet differentials of order two to restrict the tangent directions of entire curves on surfaces of degree $d\ge17$, and the resulting locus varies algebraically with the surface. As stated in \cite[Remark~7.5]{HHMX}, combining these results with the criterion for families of Xie and Zhao \cite[Theorem~B]{XZ} gives the hyperbolicity of general surfaces of degree $d\ge17$. Cui, Hou, Liu and Xie \cite{CHLX} combined their vanishing results with the family argument and proved hyperbolicity in degrees $15$ and $16$, thus lowering the bound to $d\ge15$.

Siu and Yeung \cite{SY96} proved the hyperbolicity of the complements of generic plane curves of high degree. For very general plane curves, El Goul \cite{ElG} obtained $d\ge15$, and Rousseau \cite{Rou} improved this bound to $d\ge14$ by using logarithmic vector fields. For two components, Hou, Wang and Xie \cite{HWX} proved hyperbolicity of the complement for very general pairs of degrees $(d_1,d_2)$ with $3\le d_1\le d_2$, or $d_1=2$ and $d_2\ge5$, or $d_1=1$ and $d_2\ge8$. In the same range, Xie and Zhao \cite[Theorems~E and~F]{XZ} obtained hyperbolic embedding for general pairs.

\paragraph{Second main theorems.}
By Nevanlinna's second main theorem the sum of the defects of a nonconstant meromorphic function on $\C$ is at most two \cite[Satz~3, p.~97]{Nev}. For a linearly nondegenerate entire curve $f:\C\to\PP^n$ and hyperplanes $H_j$ in general position, Cartan's second main theorem \cite{Cartan}, with truncation at $n$, gives $\sum_j\delta_f(H_j)\le n+1$ for the ordinary Nevanlinna defects.

If $f$ has finite lower order, even the cube roots of the defects are summable over any countable family of such hyperplanes. Weitsman \cite{Weitsman} proved this for meromorphic functions. In higher dimensions Krutin' \cite{Krutin} obtained summability for every exponent greater than $1/3$. Du and Xie \cite[Theorems~1.1 and~1.2]{DuXie} proved the sharp endpoint $\sum_j\delta_f(H_j)^{1/3}<\infty$ and extended it to hypersurfaces of uniformly bounded degree in general position, provided none contains the image of $f$.

Shiffman \cite[p.~639]{Shi} proposed two bounds for the sum of the defects with respect to hypersurfaces in general position in $\PP^n$, without any growth assumption on $f$. Eremenko and Sodin \cite[Theorem~1]{ES} proved the bound $2n$ for any entire curve contained in none of the hypersurfaces. For Zariski dense curves, Min Ru \cite{RuSMT} proved the bound $n+1$. His proof drew on the filtration of Corvaja and Zannier \cite{CZ} in their extension of Schmidt's subspace theorem to polynomials. Evertse and Ferretti \cite{EFsub} extended the arithmetic result to projective varieties. Using their comparison of Hilbert and Chow weights \cite{EFweights}, Ru \cite[pp.~256--260]{RuAnn} proved the corresponding defect bound $\dim V+1$ for Zariski dense entire curves in a smooth projective variety $V$ and hypersurfaces in general position on $V$.

What happens when there are just $n+1$ hypersurfaces $D_1,\ldots,D_{n+1}$ in $\PP^n$? The bound $n+1$ follows already from $\delta_f(D_j)\le1$ for each $j$. If the $D_j$ are smooth, have simple normal crossings and total degree at least $n+2$, Noguchi, Winkelmann and Yamanoi \cite{NWYdeg} proved that no Zariski dense entire curve can omit all of them.

How often must such a curve meet the hypersurfaces? Motivated by a question of Duval on three conics in the plane, Chen, Huynh, Sun and Xie \cite[Theorem~1.4, p.~2850]{CHSX} proved the strict inequality
\[
                 \sum_{j=1}^{n+1}\delta_f(D_j)<n+1
\]
for every Zariski dense entire curve $f$, provided the $D_j$ are in general position, have total degree at least $n+2$ and any $n$ meet transversally at smooth points. In \cite[p.~2863]{CHSX} the authors credit Qiming Yan with pointing out that a parabolic version of the result of Yan and Chen \cite{YanChen} gives truncation at one.

Min Ru and Julie Tzu-Yueh Wang \cite{RWdef} used the greatest common divisor method to treat slowly moving targets under suitable transversality and nondegeneracy assumptions. For $n+1$ fixed hypersurfaces meeting transversally, at least one of degree greater than one, they gave an effectively computable proper algebraic subset $Z\subset\PP^n$ such that the strict inequality holds for every entire curve $f$ with $f(\C)\not\subset Z$. In the plane they also obtained truncation at one \cite[Corollary~4]{RWdef}.

The strict inequality gives a positive limsup for the ratio of the counting function to the characteristic for at least one $D_j$. For the union of the $D_j$, can we bound this ratio from below by a positive constant for all sufficiently large radii outside a set of finite measure, even with truncation at one?

For Zariski dense entire curves, Yamanoi \cite{YamSMT} obtained a level-one estimate for the characteristic of a reduced effective divisor on an abelian variety. Noguchi, Winkelmann and Yamanoi \cite{NWYII} extended this to semi-abelian varieties. For a smooth hypersurface in $\PP^n$, Huynh, Vu and Xie \cite[Theorem~3.1]{HVX} obtained a level-one estimate from a negatively twisted logarithmic jet differential whose pullback by $f$ does not vanish identically. They applied it to Zariski dense entire curves and a single general hypersurface of sufficiently high degree \cite[Main Theorem]{HVX}.

On a surface, even the vanishing of the pullback can be useful. Drawing on McQuillan's work on foliations \cite{McQ}, Rousseau \cite[\S6]{RouOrb} obtained a level-one estimate for $K_X+D$ on a smooth projective pair $(X,D)$ of log general type when $f$ is Zariski dense but its first logarithmic lift in $\PP(T_X(-\log D))$ is algebraically degenerate. In the plane, a key step of Hou, Huynh, Merker and Xie \cite[Theorems~2.6 and~2.7, \S6.5]{HHMX} is to obtain precisely this degeneracy when the logarithmic jet differentials they construct vanish along $f$.

For three general conics $C_1,C_2,C_3$ in $\PP^2$, Dethloff, Schumacher and Wong \cite{DSW} proved that the complement is complete for the Kobayashi distance and hyperbolically embedded. Hou, Huynh, Merker and Xie \cite[Theorem~1.6]{HHMXconics} obtained the effective estimate
\[
 T_{f,\OO(1)}(r)\le 5\sum_{j=1}^3\overline N_f(r,C_j)+o(T_{f,\OO(1)}(r))
\]
for every Zariski dense entire curve $f$, outside a set of radii of finite measure. In \cite[Remark~1.9]{HHMXconics} they indicate how to remove the density assumption by combining the degree bounds of Xie and Zhao \cite{XZ} with a finer analysis of algebraically degenerate curves, possibly with a larger constant. For Zariski dense curves they also treated arbitrary triples of smooth plane curves with simple normal crossings, each of degree at least two and at least one of degree at least three \cite[Theorem~1.3]{HHMXconics}.

For a single general smooth plane curve, Hou, Huynh, Merker and Xie \cite[Theorem~1.9]{HHMX} obtained effective level-one estimates for Zariski dense entire curves in degrees $d\ge12$, and Cui, Hou, Liu and Xie \cite[Theorem~1.3]{CHLX} treated degree $11$. For very general boundaries of these degrees the estimates extend to algebraically degenerate entire curves (see \cite[Theorem~1.9]{HHMX} and \cite[Corollary~1.4]{CHLX}). The argument for the latter curves in \cite[Lemma~2.8]{HHMX} already applies for $d\ge5$.

For a general pair of smooth plane curves of degrees $1\le d_1\le d_2$, Hou, Wang and Xie \cite[Theorem~1.3]{HWX} obtained an effective level-one estimate for Zariski dense entire curves when $d_1\ge3$, or $d_1=2$ and $d_2\ge5$, or $d_1=1$ and $d_2\ge8$. For pairs and triples these estimates sum the counts over the components.

What should one expect for a reduced simple normal crossings divisor $D$ on a smooth projective variety $X$? Fix an ample line bundle $H$. The analytic form of Vojta's $abc$ conjecture (see \cite[Conjecture~26.7(b) in the author's version]{VojNev} and \cite[\S1]{RWabc}) predicts that for each $\epsilon>0$ there is a proper closed algebraic subset $Z_\epsilon$ containing $D$ such that
\[
 T_{f,K_X+D}(r)\le\overline N_f(r,D)+\epsilon T_{f,H}(r)
\]
for every entire curve $f:\C\to X$ with $f(\C)\not\subset Z_\epsilon$, outside a set of radii of finite measure which may depend on $f$ and $\epsilon$. One case concerns the union of the coordinate hyperplanes and a reduced hypersurface in general position with them. For entire curves sufficiently ramified over the coordinate hyperplanes, Ji Guo and Julie Tzu-Yueh Wang \cite{GWabc} proved this case in $\PP^2$, and Ru and Wang \cite{RWabc} extended it to $\PP^n$.

When $K_X+D$ is big, write $K_X+D\sim_{\Q} aH+E$ with $a>0$ rational and $E$ an effective $\Q$-divisor. For $f(\C)\not\subset\supp E$ the first main theorem gives $T_{f,E}(r)\ge -O_f(1)$. Taking $0<\epsilon<a$ in the conjecture would thus give
\[
 \overline N_f(r,D)\ge (a-\epsilon)T_{f,H}(r)-O_f(1)
\]
for $f(\C)\not\subset Z_\epsilon\cup\supp E$, outside a set of radii of finite measure.

In Theorem~\ref{wsm:main} we ask only for \emph{some} positive multiple of $T_{f,H}$. We obtain this weaker bound for every smooth projective surface with $K_X+D$ big, without any generality assumption on the reduced simple normal crossings divisor $D$. A single constant $c=c(X,D,H)>0$ works for every entire curve $f$ with $f(\C)\not\subset D\cup B_X$, including algebraically degenerate curves. We count each preimage of a crossing only once and may even omit one point of $f^{-1}D$.

The exceptional set outside $D$ is therefore exactly the one in Theorem~\ref{srf:main}. Indeed, for each component $C$ of $B_X$ there is an entire curve with image $C\setminus D$, for which the counting function vanishes identically.

\begingroup
\markright{Contents}
\tableofcontents
\endgroup

\bigskip
\noindent\textit{Where the appendices are used.}
The construction of the model in \S\ref{main:model} uses the algebraic reduction of Appendix~\ref{rr:app}. The metrics and transverse variations in \S\S\ref{main:degree}--\ref{main:variations} use the covering tubes of Appendix~\ref{tube:sec} and the extension estimates of Appendix~\ref{berg:sec}. The comparison arguments in \S\S\ref{main:comparison} and~\ref{main:sectors} use the planar estimates of Appendix~\ref{planar:app}. The disk deformation used for the Witt symbols and the transverse Jacobian is proved in Appendix~\ref{ltwo:arc}.

\section*{Conventions and notation}
\markright{Conventions and notation}
\addcontentsline{toc}{section}{Conventions and notation}

\paragraph{Boundary and exceptional curves.}
In the proof of Theorem~\ref{srf:main} we write $\Delta$ for the boundary $D$. In \S\S\ref{wsm:sec}--\ref{wsm:punctured} we return to the notation $D$. In local analytic formulas $\Delta$ acting on a function denotes the Laplacian. The field dual on the model $U$ will be denoted by $D$ or $K$. The set $B_X$ in Theorem~\ref{srf:main} is the union of the projective closures of the curves satisfying \eqref{log:par}. The divisor $B_*$ also contains the boundary and the closures of algebraic principal limits in $\mathcal G$.

\paragraph{Metrics and measures.}
We take $dd^c=(i/\pi)\partial\bar\partial$, so that
$dd^c\log|z|=\delta_0$. For line bundles we use additive or multiplicative notation.
For rational line bundle classes, we divide the logarithmic norm and the curvature
by the Cartier index. Currents of bidimension
$(1,1)$ act on $(1,1)$-forms. For a positive current, taking its wedge product with a smooth
positive Hermitian form gives its trace measure. On compact sets,
all these measures are mutually comparable.

\paragraph{Two parametrizations.}
By a \emph{plane} we mean a Riemann surface biholomorphic to $\C$ and equipped with
its intrinsic affine atlas. Initially, $g:\C\to W$ is
a lift of the chosen $f:\C\to X$. For a leaf parametrized by $y:\C\to W^\circ$,
we often write $f=\pi y$, where $\pi:W\to X$ is the space
projection, denoted by $q$ in the construction of currents. The selected $f$ belongs to $\mathcal G$. For a typical plane we need neither membership of $\pi y$ in $\mathcal G$ nor omission of the whole boundary.
The order $m$ of the first equation is the rank of the normal bundle, while
$m_p(r)$ is the mass of the disk. The notation $d$ stands for $\dim Z_0$ in the algebraic construction,
and for the order of growth of area on the plane.
For a measure $\xi$, $\xi(p+r\,\cdot)$ denotes its pushforward under
$z\mapsto(z-p)/r$, and hence the density with respect to $dA$ has an extra factor
$r^2$. For a coefficient $F$, $F(p+rz)$ denotes only evaluation.

\medskip
\begingroup\small
\renewcommand{\arraystretch}{1.23}
\noindent\begin{tabular*}{\linewidth}{@{\extracolsep{\fill}}llr@{}}
\multicolumn{3}{@{}l}{\rule{0pt}{1.65em}\textit{Models and currents}}\\[2pt]
$X_i,V_i,S_i$ & Tower, rank-two distribution and tautological line bundle
  & \S\ref{srf:order}\\
$Z_0$ & Closure of the first non-dense lift
  & \S\ref{srf:order}\\
$W\to U\to Z_0$ & Smooth resolution and model with finite charts
  & \S\ref{quo:sec}, \S\ref{srf:nev}\\
$T_W,R_W$ & Limit of averages and its diffuse part
  & \S\ref{srf:diffuse}\\
$W^\circ\simeq U^\circ$ & Common open set where the ordinary leaves lie
  & \S\ref{srf:diffuse}\\
$W_{\F}$ & Set of regular points of the foliation on $W$
  & \S\ref{para:sec}\\
$B,\ D=K=B^\vee$ & Field line bundle and its dual on the charts of $U$
  & \S\ref{quo:sec}, \S\ref{stube:setup}\\
\multicolumn{3}{@{}l}{\rule{0pt}{1.65em}\textit{Averages on leaves}}\\[2pt]
$y,\ \omega$ & Affine parametrization and reference area from $W$
  & \S\ref{main:order}\\
$m_p(r),\ M_r$ & Area of the disk centered at $p$ and circular average
  & \S\ref{acp:sec}, \S\ref{sjc:sec}\\
$J_R(\xi;p)$ & Jensen integral of $\xi$ with respect to the marked point $p$
  & \S\ref{ajr:sec}\\
$[\xi]_\omega$ & Conditional ratio on saturated sets
  & \S\ref{ajr:sec}\\
\multicolumn{3}{@{}l}{\rule{0pt}{1.65em}\textit{Normal transport}}\\[2pt]
$P_j,\ \widehat P_j$ & Normal flag and its inverse image in the tangent space
  & \S\ref{dch:sec}\\
$e_j,\ F_j,\ \kappa_j$ & Logarithmic norm of the wedge product, $2\partial_z e_j$ and $dd^c e_j$
  & \S\ref{dch:sec}\\
$\chartenergy,\ \nu$ & Chart energy density and measure $\nu=\chartenergy\,dA$
  & Proposition~\ref{dch:main}\\
$b_j$ & Conditional slope of the $j$-th normal quotient bundle
  & \eqref{asi:degrees}\\
$W_j$ & Normalized derivative $2\partial_z(e_j-e_{j-1})/b_j$
  & Proposition~\ref{sfl:plane}\\
\multicolumn{3}{@{}l}{\rule{0pt}{1.65em}\textit{Scaling and comparison}}\\[2pt]
$B_p(r),\ q_p(r)$ & Average disk area and ratio $m_p(r)/B_p(r)$
  & \eqref{acpe:mass}\\
$P_p(r),\ A_p(r)$ & Area density $B_p(r)/r$ and centered coefficients
  & \eqref{wce:data}\\
$U_p^\infty,\ \mu_p^\infty$ & Limiting convex potential and rescaled area measure
  & Theorem~\ref{acp:main}\\
$w_U,\ v_U$ & Speeds in the field line bundle and in the chart
  & \S\ref{bwm:sec}, \S\ref{bda:sec}\\
$L_{\rm tan},\ h_x$ & Lift of the transported line and log norm of its generator
  & \S\ref{hfs:sec}
\end{tabular*}
\endgroup

\proofpart{From an entire curve to a foliation with a measure}

\section{The first differential equation}\label{main:equation}

In this section $X$ is our smooth connected projective
surface, $\Delta$ is the reduced simple normal crossings
boundary, possibly empty, and $K_X+\Delta$ is big.
Theorem~\ref{wc:main} settles the algebraic images of
entire curves in the complement. Localization of disks
will also produce entire maps with possible contacts
with $\Delta$. We first prove a finiteness theorem for
their algebraic images. Then we construct a common jet
equation and choose the lowest order at which a dense
map in the enlarged class can have a degenerate lift.

\subsection{Algebraic curves and principal components of disk limits}\label{wc:section}

Fix a very ample divisor $H$ on $X$. For an integral
curve $C$ not contained in $\Delta$ write
$\nu:Y\to X$ for its normalization followed by inclusion,
$g(C)=g(Y)$ and $S=(\nu^{-1}\Delta)_{\rm red}$.
Each branch over the boundary supplies one mark, even
when several branches have the same image.

\begin{theorem}\label{wc:main}
There are only finitely many such curves satisfying
$2g(C)-2+\#S\le0$. Their union $B_X$ is a proper
closed subset of $X$. For some $b>0$ every integral
curve $C\not\subset B_X\cup\Delta$ satisfies
\[
                 2g(C)-2+\#S\ge b\,H\cdot C .
\]
\end{theorem}

By the uniformization argument following Theorem~\ref{srf:main}, $B_X$ is precisely the union of the one-dimensional Zariski closures of entire curves in the complement. We prove Theorem~\ref{wc:main} together with the following variant.

\paragraph{Approximable entire maps.}
Let $\mathcal G$ consist of the nonconstant holomorphic
maps $g:\C\to X$ whose images are not contained in
$\Delta$ and which satisfy the following condition.
There are $r_n\uparrow\infty$ and holomorphic maps
\[
              h_n:\{|z|<r_n\}\longrightarrow X\setminus\Delta
\]
of uniformly bounded area on each fixed compact disk,
converging to $g$ locally uniformly off a closed discrete set in $\C$.
We require a single sequence on the whole exhaustion. By holomorphicity
the convergence is smooth off this set. We call $g$ the principal component
and allow bubbling at the exceptional points. Use the metric
from $H$, or equivalently any smooth Hermitian metric
on $X$. Every entire curve avoiding $\Delta$ belongs
to $\mathcal G$ by restriction to expanding disks.

\begin{theorem}\label{log:finite}
The integral curves which occur as the Zariski closure
of a member of $\mathcal G$ are contained in a single
proper hypersurface section of bounded degree. In
particular they are finite in number. Write $B_*$ for
the reduced union of these curves and $\Delta$. This
is a proper closed subset, possibly empty, containing
$B_X\cup\Delta$.
\end{theorem}

In particular, a nonconstant rational component obtained by rescaling
the avoiding disks on expanding disks has image in $B_*$ if the rescaled
areas are locally bounded and convergence holds off a closed discrete set.
Indeed, either its image lies in $\Delta$ or its restriction to the affine
line belongs to $\mathcal G$. A limit on $\C^*$ can likewise be pulled back
by the exponential, which has bounded multiplicity on each fixed compact disk.

\paragraph{Ramification at the marks.}
For $g=\nu v$ with $v:\C\to Y$ nonconstant, put
$e_x=\min_{v(z)=x}\deg_z v$ for $x\in S$, with
$e_x=\infty$ for an omitted point. Then
\begin{equation}\label{ltwo:ram}
          2g(C)-2+\sum_{x\in S}(1-1/e_x)\le0 .
\end{equation}
Uniformization excludes genus at least two. For a
transcendental meromorphic $v$ with $Y=\PP^1$ this
is the ramification relation of Nevanlinna theory
\cite{Nog,NW}, since each truncated count is at most
$1/e_x$ times the full count. For rational $v$ of
degree $n$, the number of distinct points over $S$
on the compactified source is at most
$1+\sum_{x\in S}n/e_x$, allowing one extra point at
infinity. Riemann--Hurwitz gives \eqref{ltwo:ram}.
In genus one lift $v$ to the universal cover $\C$.
An omitted or totally ramified point of the elliptic
curve would produce infinitely many such values
for the lift, impossible by the case just proved.

\begin{proof}[Proof of Theorems~\ref{wc:main} and~\ref{log:finite}]
We deduce the two statements from the same estimates
over finite characteristic. For the second theorem
we need extra vanishing at the marks which are reached
by the limiting curve.

\paragraph{Uniform nonvanishing for Witt jets.}
Embed $X$ by $H$ and use the logarithmic model and
constants of \cite[(14.4), Lemmas~14.3--14.4]{WCV}
with boundary $\Delta$. Write $s$ for the Witt length,
$t=MT_0p^{s-1}$ for the energy bound, and put
$\beta=1/(2M)$. For all sufficiently large $p$, for
each good reduction to $k=\overline{\mathbb F}_p$ and
each lift induced by a homomorphism from the model ring
to $W_s(k)$, there is a proper hypersurface section $Z_p$ of degree at
most $d_0$ containing $\Delta_p$. Off $Z_p$ at every
jet there is a global section
\begin{equation}\label{ltwo:jets}
        \tau\in H^0(X_p,\mathcal J^{\log}_t
                                \otimes\OO_{X_p}(-aH)),
                 \qquad a\ge\beta t>0 ,
\end{equation}
nonzero at that jet. Indeed take a low-weight
translated coefficient as in Lemma~14.4 there and
multiply by the clearing factor preceding the lemma.
Lemma~14.3 justifies its extension with the stated
negative twist. The degree bound is uniform by the
index estimate \cite[Lemma~3.4]{WCA} used there.
Here $\mathcal J^{\log}_t$ is the bundle of logarithmic
Witt jet polynomials of energy at most $t$. A factor
in positive slot $j$ contributes $jp^j$.
Off the boundary a jet is an ordinary point of the
lift over the truncated Witt ring. At a boundary
coordinate $w$, the positive slots $v_j$ of its
Witt value are related to the logarithmic variables
$y_j$ by $v_j=w^{p^j}y_j$, with $w$ on the right
denoting the zeroth slot.

\paragraph{A finite list and a single lift.}
Take any finite list of distinct curves $C_i$ outside
$\Delta$ which either satisfy
\begin{equation}\label{ltwo:short}
        2g(C_i)-2+\#S_i < \beta H\cdot C_i
\end{equation}
or are image closures of members of $\mathcal G$.
We claim that every such list lies in a proper
hypersurface section of degree at most $d_0$.
Suppose otherwise. For each degree up to $d_0$ take
a basis of the forms vanishing on $X$ and complete it
to a basis of all forms. The extra forms have linearly
independent evaluations at a finite set of points of
the normalizations $\nu_i:Y_i\to X$ taken together.
Spread out these points, bases and nonzero minors over
a common finitely generated $\mathbb Z$-subalgebra
of $\C$ extending the chosen model ring. Thus the
list retains its noncontainment property on good
reductions. Spread out also the maps, boundary
components and the individual markings, preserving
smooth geometrically integral projective sources,
degrees and genera, and the pullback equalities
\[
           \nu_i^*\Delta_l=\sum_{x\in S_i}n_{ilx}\,x
\]
as equalities of effective Cartier divisors.
In particular the pullbacks of boundary coordinates
on a lift are monomials in the marked parameters
times units.

For each curve on the list which needs the second
alternative fix the corresponding $g=\nu v$ in
$\mathcal G$, dropping the list index. At each
$x\in S$ with finite $e=e_x$, choose a preimage
realizing this minimum. Fix an algebraic uniformizer
$w$ on $Y$ at $x$, spread out as an \'etale
coordinate, and normalize the homogeneous lift
$F_\nu(w)$ of $\nu$ to have one coordinate equal
to one. In a local analytic source parameter $z$
we have $w=z^e$, after absorbing a holomorphic
root of a unit. On this disk we have bounded-area
approximation in $X\setminus\Delta$ with convergence
on a punctured neighborhood after shrinking away
from the other bubbles.

Use Theorem~\ref{ltwo:main} and
Proposition~\ref{ltwo:spread} of
Appendix~\ref{ltwo:arc} at these finitely many marks.
For homogeneous generators $P_i$ of the cone ideal of $X$
and forms $G_l$ cutting out the cone of $\Delta$
including its vertex, we obtain a vector
$F(z,\rho)$ and coefficients $c_l(z,\rho)$ satisfying
the cone equations for $F$ and the identities
\begin{equation}\label{ltwo:disk}
      F(z,0)=z^{d_x}F_\nu(z^e),\qquad
             \sum_l c_l(z,\rho)G_l(F(z,\rho))=\rho^{M_x}
\end{equation}
with $d_x\ge0$ and $M_x\ge1$.
Their coefficients all belong to one enlarged
finitely generated base ring. This uses the fixed
expansion in the chosen \'etale coordinate as in
Appendix~\ref{ltwo:arc}. Choose one $G_l$ for which
$G_l(F_\nu(w))$ is a power of $w$ times a unit,
inverting its leading coefficient in the base.
On each standard projective chart we also spread out the
finitely many polynomial identities showing that the
dehomogenized $P_i$ generate the ideal of the embedded
model and that the dehomogenized $G_l$ lie in the ideal
of its boundary. These identities persist under base change.

Shrink this common base to be smooth over an open
of $\operatorname{Spec}\mathbb Z$. For $p$ sufficiently
large and greater than every chosen finite $e_x$,
take a $k$-point and lift it by formal smoothness
to $W_s(k)$. The identities \eqref{ltwo:disk} hold
coefficientwise over that ring, with the exact same
lifted $\nu$ as in the pullback of Witt jets.

\paragraph{The symbol.}
One reduced image meets the complement of $Z_p$.
Choose a Witt jet there on its source by smoothness
and apply \eqref{ltwo:jets} at the image. Pull back
the resulting section to this marked normalization.
We have a nonzero logarithmic polynomial. Its leading
monomial in the positive slots, ordered lexicographically
starting at the highest slot, has exponents $u_j$
and gives by \cite[Lemma~12.4 and \S14.2]{WCV}
a nonzero symbol
\begin{equation}\label{ltwo:symbol}
 b_0\in H^0\left(Y_p,(K_{Y_p}+S_p)^{\otimes q}
                           \otimes\nu_p^*\OO(-aH)\right),
         \qquad q=\sum_j p^j u_j\le\sum_j jp^j u_j\le t .
\end{equation}
Indeed, in slot $j$ the graded factor is a symmetric
power of the $j$-th Frobenius pullback of the
logarithmic cotangent line. In particular $q>0$,
and the degree inequality gives
\[
       q(2g(C)-2+\#S)\ge aH\cdot C\ge\beta tH\cdot C>0 .
\]
This excludes \eqref{ltwo:short}. The remaining
alternative supplies the data \eqref{ltwo:disk}.

\paragraph{Extension through a bubble point.}
At any finite mark consider the ring and Witt vectors
\[
 A=k[\xi_1,\ldots,\xi_{s-1}][[z,\rho]],\qquad
 Z=(z,\xi_1,\ldots,\xi_{s-1}),\qquad T=[\rho]\in W_s(A),
\]
where the brackets denote the Teichm\"uller lift.
We can substitute $Z,T$ for the formal variables in
\eqref{ltwo:disk}. Indeed $W_s(A)$ is the inverse
limit of the Witt rings of $A/(z,\rho)^N$. On each
quotient the two zeroth slots generate a nilpotent
ideal, and the kernel of the zeroth slot is nilpotent
by the multiplicative filtration by initial zero
slots in characteristic $p$.

Write $F^{(0)}$ for the zeroth vector of $F(Z,T)$.
On $\operatorname{Spec} A\setminus V(z,\rho)$ this
vector avoids the cone over $\Delta_p$. Where $\rho$
is invertible this follows from the ideal identity.
On $\rho=0$ with $z$ invertible use the special
fiber and the selected power times a unit.
In particular a homogeneous Witt coordinate is locally
invertible, so the tuple gives an ordinary Witt jet
of the open surface there. In the frame
$(F^{(0)})^{\otimes a}$ of the negative twist its
evaluation under $\tau$ has a regular coefficient
\[
        c\in A[1/z]\cap A[1/\rho]=A .
\]
The equality follows since $z$ and $\rho$ are distinct
prime elements. Thus the coefficient extends through
the missing codimension two locus.

Use ordinary positive slots $v_j$ in the parameter
$w$ and write $P(w,v)$ for the pulled-back polynomial
on the punctured branch in the frame
$(F_\nu^{(0)}(w))^{\otimes a}$. At $\rho=0$ the full
Witt parameter $T$ is zero. Hence \eqref{ltwo:disk}
gives, after inverting $z$,
\begin{equation}\label{ltwo:identity}
       P(z^e,(Z^e)_1,\ldots,(Z^e)_{s-1})
                          = z^{d_xa}\,c(z,0,\xi).
\end{equation}
Here $F_\nu(Z^e)$ is the evaluation of the fixed
lifted normalization in the chosen \'etale parameter,
as is seen first modulo each power of $z$ by formal
\'etaleness. Multiplication of the homogeneous Witt
vector by $Z^{d_x}$ preserves the projective point
off $z=0$. Its zeroth slot multiplies the frame
of $\OO(-aH)$ by $z^{d_x a}$, giving the indicated
sign.

Write $b_0(w)$ for the leading logarithmic coefficient
in the chosen frames. By the relation between
ordinary and logarithmic slots, the leading coefficient
of $P$ is $w^{-q} b_0(w)$. The change of ordinary
slots has triangular form
\[
    (Z^e)_j=(e z^{e-1})^{p^j}\xi_j+
                  P_j(z,\xi_1,\ldots,\xi_{j-1}).
\]
Indeed in length $j+1$ the last-slot ideal has square
zero and multiplication by a Witt vector acts on it
by the $p^j$-th power of the zeroth slot. The diagonal
coefficient is nonzero since $p>e$. No lower
monomial contributes to $\xi^u$. Comparing this
coefficient in \eqref{ltwo:identity}, in the ring
$k[\xi_1,\ldots,\xi_{s-1}][[z]][1/z]$, gives
\[
                    e_x\ord_{x_p} b_0-q\ge d_x a.
\]
Insert these forced zeros in the degree bound
from \eqref{ltwo:symbol}. At omitted marks only
ordinary regularity of the logarithmic symbol is
used. We obtain
\[
    q\left(2g(C)-2+\sum_{x\in S}(1-1/e_x)\right)
       \ge a\left(H\cdot C+
               \sum_{\substack{x\in S\\e_x<\infty}}d_x/e_x\right)>0 .
\]
This contradicts \eqref{ltwo:ram} and proves the
claim on every finite list.

Every such list consequently has total $H$-degree at
most $d_0 H^2$ by intersecting its hypersurface
section with $H$. The union of the two collections is
finite, and applying the claim to the entire list
proves Theorem~\ref{log:finite}. All curves with
$2g(C)-2+\#S\le0$ satisfy \eqref{ltwo:short}.
For the remaining curves satisfying \eqref{ltwo:short}
the marked degree is at least one. Thus
$b=\min\{\beta,1/(d_0 H^2)\}$ works in
Theorem~\ref{wc:main}.
\end{proof}

\subsection{A uniform upper bound for the degrees of curves in families}\label{wc:families}

To prove Theorems~\ref{wc:compact} and~\ref{wc:complement}, we follow Xie and Zhao \cite[\S\S6.2 and~7.4]{XZ} in seeking a uniform bound for the degrees of the exceptional curves as the pair varies. Finiteness on each surface alone gives no such bound. We use the uniformity in the result of OpenAI \cite[Proposition~14.2, p.~83]{WCV}.

\begin{lemma}\label{wc:uniform}
Let $\mathcal X\subset\PP^N\times B$ be a smooth projective family of geometrically integral surfaces over an integral complex algebraic variety $B$, and let $\mathcal D$ be a relative reduced simple normal crossings divisor (possibly empty). Denote by $X_b,D_b,H_b$ the fiber, its boundary and the hyperplane class respectively. Assume that $K_{X_{\bar\eta}}+D_{\bar\eta}$ is big on the geometric generic fiber.

Then there exist a nonempty open subset $U\subset B$ and an integer $d_0\ge1$ with the following property. For any $b\in U(\C)$ and any integral algebraic curve $C\subset X_b$ not contained in $D_b$, let $\nu:\widetilde C\to X_b$ be the composition of its normalization map with the inclusion map, and put $S=(\nu^{-1}D_b)_{\rm red}$. Then we have
\[
  2g(\widetilde C)-2+\#S\le0
  \quad\Longrightarrow\quad
  H_b\cdot C\le d_0 H_b^2 .
\]
\end{lemma}

\begin{proof}
We apply the proposition of OpenAI to the embedded pair over $\overline{\C(B)}$. This proposition gives a model over some finitely generated $\mathbb Z$-subalgebra of this field, together with an integer $d_0\ge1$ and a rational number $\beta>0$ which apply to every geometric fiber of characteristic zero (see the proof in \cite[\S14.5, pp.~88--89]{WCV}).

As in \cite[\S14.6, proof of Proposition~14.5, p.~90]{WCV}, the generators of this ring and the identification between the embedded pairs are all defined over some finite extension of $\C(B)$. Let $B'\to B$ be the normalization in this extension. The above generators are regular on some dense open subset of $B'$, and hence induce a map to the spectrum of the model ring. After suitably shrinking this open subset, the pullback of the model and the pullback of the original family are isomorphic as embedded pairs. Since $B'\to B$ is finite and surjective, the image of the removed set is a proper closed subset of $B$. In its complement $U$, every complex point can be lifted to this open subset of $B'$. Therefore, the same $d_0$ and $\beta$ apply to all $b\in U(\C)$.

Fix $b\in U(\C)$ and take $C,\nu,S$ as in the lemma. The map $\nu$ is generically finite onto its image, and $S$ is a marking in the sense of \cite[\S14, p.~82]{WCV}. Here we count distinct points on $\widetilde C$, and thus two branches over the same boundary point are counted separately. By the proposition, if every homogeneous polynomial of degree at most $d_0$ vanishing on $C$ vanishes identically on $X_b$, then $K_{\widetilde C}+S-\beta\nu^*H_b$ is pseudoeffective. If $2g(\widetilde C)-2+\#S\le0$, then
\[
 \deg(K_{\widetilde C}+S-\beta\nu^*H_b)
 =2g(\widetilde C)-2+\#S-\beta H_b\cdot C<0 .
\]
Hence this divisor is not pseudoeffective. By the above proposition, there exists a homogeneous polynomial of degree $m\le d_0$ which vanishes on $C$ but does not vanish identically on $X_b$. The divisor defined by this polynomial on $X_b$ contains $C$, and hence $H_b\cdot C\le mH_b^2$.
\end{proof}

\begin{proof}[Proof of Theorem~\ref{wc:compact}]
Consider the universal family of smooth surfaces of degree $d$ in $\PP^3$, with empty boundary. Since $K_{X_b}=(d-4)H_b$ and $H_b^2=d$, Lemma~\ref{wc:uniform} gives a nonempty open set $U$ over which every integral algebraic curve of geometric genus at most one has degree at most $d\,d_0$.

In $U$, the locus of surfaces containing such curves is exactly the union of the images of the relative moduli stacks of stable maps
\[
 \overline{\mathcal M}_{g,0}(\mathcal X_U/U,e)\longrightarrow U,
 \qquad g=0,1,\quad 1\le e\le d\,d_0 ,
\]
where $e$ denotes the degree with respect to the hyperplane class. In fact, the normalization map of every such curve is stable, since it is birational onto its image. Conversely, any stable map of positive degree must have a noncontracted component whose image has degree at most $e$. The genus of the normalization of this component is at most the arithmetic genus $g$ of the connected nodal source curve, and by the Riemann--Hurwitz formula the geometric genus of its image is also at most $g$.

By \cite[\S2.5, p.~5]{AbrOort}, the above morphisms to $U$ are all proper, and hence the finite union $Z$ of their images is closed in $U$. By Xu \cite[Theorem~1, p.~139]{Xu}, $Z$ is contained in the union of countably many proper closed subsets of the parameter space (see also \cite[Theorem~1.4 and the preceding discussion]{CR}). Such a countable union cannot contain $U$, since the parameter space is irreducible over the uncountable field $\C$. On the nonempty open set $U\setminus Z$, Theorem~\ref{srf:compact} excludes all entire curves, and combining this with Brody's theorem \cite{Brody} gives the stated conclusion.
\end{proof}

\begin{proof}[Proof of Theorem~\ref{wc:log-ggl}]
For a line $H$ in $\PP^2$, the divisor $K_{\PP^2}+D=(d-3)H$ is ample for $d\ge4$. By B\'ezout every integral curve $C\not\subset D$ meets $D$. Thus \eqref{log:par} holds exactly when $C$ is rational and its normalization has at most two points over $D$. Theorem~\ref{srf:main} gives finiteness and places every entire curve in the resulting union. Its Zariski closure is irreducible, hence contained in one member of the union.
\end{proof}

\begin{proof}[Proof of Theorem~\ref{wc:complement}]
Put $d=\sum_{i=1}^r d_i$. In the product $\prod_{i=1}^r|\OO_{\PP^2}(d_i)|$ let $B$ be the open subset where the curves are smooth and distinct, all intersections are transverse and no three curves pass through the same point. By Bertini's theorem $B$ is nonempty, and it is irreducible. The sum of the universal curves is a relative simple normal crossings divisor on $\PP^2\times B$. Denote its fiber over $b$ by $D_b$. For the class $H$ of a line we have
\[
 K_{\PP^2}+D_b=(d-3)H,\qquad H^2=1.
\]
By Lemma~\ref{wc:uniform} there exist a nonempty open subset $U\subset B$ and an integer $d_0$ such that for $b\in U$ every rational curve as in Theorem~\ref{wc:log-ggl} has degree at most $d_0$.

By Chen \cite[Definition~1.6, p.~5, and Corollary~1.19, (1.20), p.~11]{ChenLog}, for a very general $b$ every integral curve $C$ not contained in $D_b$ satisfies
\[
  2g(\widetilde C)-2+\#S\ge(d-4)\deg C>0,
  \qquad S=(\nu^{-1}D_b)_{\rm red}.
\]
Here we count distinct points on the normalization $\nu:\widetilde C\to C$, even over a crossing of $D_b$. This excludes rational curves $C\not\subset D_b$ with at most two points over $D_b$.

To see that the locus of $b\in U$ admitting such a curve is constructible, we follow the argument of Xie and Zhao for two components \cite[Lemma~7.4.1, pp.~31--32]{XZ}. For $1\le e\le d_0$, consider pairs
\[
 (b,\varphi)\in U\times\operatorname{Hom}_e(\PP^1,\PP^2),
 \qquad \varphi(\PP^1)\not\subset D_b,
\]
where $\varphi$ is given by three binary forms of degree $e$ without common zeros. On this open set the map
\[
 (b,\varphi)\longmapsto\varphi^*D_b\in|\OO_{\PP^1}(de)|
\]
is a morphism, since it is given by substituting the three forms into the product of the equations of the components. The divisors supported on at most two points form a closed subset. Indeed, they form the union of the images of the proper morphisms
\[
 \PP^1\times\PP^1\longrightarrow|\OO_{\PP^1}(de)|,\qquad
 (p,q)\longmapsto a p+(de-a)q,\qquad 0\le a\le de,\quad a\in\mathbb Z.
\]
By Chevalley's theorem the parameters $b$ for which such a pullback occurs form a constructible subset $\Sigma_e\subset U$.

For each such rational curve $C$, its normalization map gives $b\in\Sigma_{\deg C}$. Conversely, even if $\varphi$ is a multiple cover, it induces a surjection onto the normalization of its image. This normalization is rational by Riemann--Hurwitz, and each point over $D_b$ has a preimage in the support of $\varphi^*D_b$. Thus the required locus is precisely $\Sigma=\bigcup_{e=1}^{d_0}\Sigma_e$. If it were dense in $U$, it would contain a nonempty open subset and hence a very general point, contrary to Chen's inequality. By Theorem~\ref{wc:log-ggl}, for every $b\in U\setminus\overline\Sigma$ there is no entire curve in $\PP^2\setminus D_b$.

It remains to consider the boundary strata. Write $D_b=\sum_i D_i$ and $D_i^\circ=D_i\setminus\bigcup_{j\ne i}D_j$. Since the intersections are transverse and there are no triple points, adjunction and B\'ezout's theorem give
\[
  2g(D_i)-2+\#(D_i\setminus D_i^\circ)
  =d_i(d_i-3)+d_i(d-d_i)=d_i(d-3)>0.
\]
Thus none of the $D_i^\circ$ admits an entire curve, and the remaining strata are points. By Zaidenberg's criterion \cite[Theorem~1.6, p.~59]{ZaiEmbed}, the complement is hyperbolically embedded in $\PP^2$ and its Kobayashi distance is complete.
\end{proof}

\subsection{Jet differentials with negative twist}\label{sjc:sec}

Return to the pair $(X,\Delta)$. For logarithmic
jets we use derivatives of $\log x_i$ in the boundary
coordinates \cite{NogLog,DL}. Taking $\Delta=0$
gives the ordinary jets.

\begin{prop}\label{sjc:main}
There exist $k,t,a\ge1$ and a nonzero algebraic
polynomial $P$ in the logarithmic derivatives through
order $k$ and the corresponding ordinary derivatives
for the remaining coordinates, of weight $t$ and
with values in $\OO_X(-aH)$. For every $f\in\mathcal G$
the evaluation $P(j^k f)$ on $\C\setminus f^{-1}\Delta$
extends holomorphically to $\C$ and vanishes identically.
For any curve germ $g$ off $\Delta$ and any invertible
source germ $\phi$ fixing the origin,
\[
   P(j^k_0(g\circ\phi))=\phi'(0)^t P(j^k_0g).
\]
This transformation law extends by density to
the logarithmic jet bundle.
\end{prop}
\begin{proof}
For a rational line in $\Omega_X^1(\log \Delta)$, take a smooth model $\rho:Y\to X$ of its graph in the projective bundle to resolve its indeterminacy. The pullback bundle has a filtration with line bundle factors $L_1,L_2$, whose sum is $\rho^*(K_X+\Delta)$. Choose $d>0$ such that $d(L_1+L_2)\sim A+\rho^*H+E$, where $A$ is very ample and $E$ is effective.

Under a change of coframe, modulo the derivatives of lower orders, the derivatives of order $j$ transform by the change of coframe matrix. Moreover, since the derivations at the boundary are $x_i\partial_{x_i}$, all the coefficients are regular. Therefore, filtering successively by degree in the derivatives in descending order of the orders of differentiation, we get factors which are all tensor products of symmetric powers of $\Omega_X^1(\log \Delta)$. Pull this filtration back and refine it by the line bundle filtration, and then twist by $-a(\rho^*H+E)$. The factors of weight $t$ are of the form
\[
 Q_e=aA+\sum_{i=1}^2 z_i L_i,\qquad z_i=\sum_{j=1}^k e_{ij}-da,
 \qquad e_{ij}\ge0,\quad\sum_{i,j}j e_{ij}=t.
\]
Write $|z|=|z_1|+|z_2|$. Under the partial order given by effectivity, some fixed sufficiently large multiple of $A$ is greater than or equal to $K_Y$ and each of $\pm L_i$. Therefore, for some fixed integer $c$ we have $K_Y-Q_e\le c(1+|z|)A$, and by Serre duality we get $h^2(Q_e)=O((1+|z|)^2)$. Expanding $Q_e\cdot(Q_e-K_Y)/2$ in the Riemann--Roch formula, we get $h^0(Q_e)-h^1(Q_e)\ge a^2A^2/2-O(1+a+a|z|+|z|^2)$.

Take the exponents to be independent and geometrically distributed such that for $n\ge0$ we have $\Pr(e_{ij}\ge n)=e^{-jn/k}$, and take $a=\lfloor(k/d)\sum_{j\le k}1/j\rfloor$. Then
\[
 \mathbf E z_i=\sum_{j\le k}(e^{j/k}-1)^{-1}-da=O(k),\qquad
 \operatorname{Var}z_i=\sum_{j\le k}(2\sinh(j/2k))^{-2}=O(k^2).
\]
Thus $\mathbf E|z|^2=O(k^2)$. Since $a/k\to\infty$, when $k$ is sufficiently large, the expectation of the above lower bound is positive. The probability of each array is proportional to $e^{-t/k}$. By the second moment estimate, the lower bounds weighted by these probabilities are absolutely summable, hence for some weight the sum of the lower bounds is positive. In any extension, $h^0-h^1$ is equal to the sum of the corresponding values of the two factors plus the rank of the connecting map from $H^1$ to $H^2$. Applying this fact successively along the filtration, we get a nonzero section. Multiply it by the canonical section of $aE$, and then descend it by using $\rho_*\OO_Y=\OO_X$ and the projection formula.

Fix $k,a$ and take a nonzero section of smallest weight. By anti-ampleness its weight is positive. Fix a change of coordinate on the source tangent to the identity. It replaces the derivative of order $j$ by itself plus a linear combination of derivatives of lower orders. The difference of the transformed section and the original section contains only terms of lower weights. Since changes of coordinates on the target preserve weight and commute with precomposition, each component is global. By minimality these components are all zero, and a further scaling gives the stated transformation law. The vanishing is given by Lemma~\ref{jet:vanishing}.
\end{proof}

\subsubsection*{Logarithmic derivatives of the roots of a binary form}

Here we apply the Nevanlinna lemma on the logarithmic derivative to single-valued functions, and in \S\ref{srf:nev} we apply this lemma to algebraic functions. Below we give a unified proof applicable to both cases. For the related theory on algebraic varieties, see Noguchi \cite{Nog} and Noguchi and Winkelmann \cite{NW}.

Denote the circular mean by $M_r$, and put $\ddc=(i/\pi)\partial\bar\partial$. For a holomorphic map $g:\C\to\PP^n$, we use the Nevanlinna characteristic
\[
 T_g(r)=\int_1^r\frac{dt}{t}\int_{|z|<t}g^*\omega_{\rm FS},
 \qquad r\ge1,
\]
where the area of a projective line is one. We use Jensen's formula $M_r v-M_1 v=\int_1^r(\int_{|z|<t}\ddc v)\,dt/t$, which can be obtained by integrating the radial derivative and applying Stokes' formula. For a continuous potential whose Laplacian is a measure, one can first take convolutions on a larger disk and then pass to the limit, since the integrated counting kernel is continuous and bounded. From $M_r\log|z-p|=\log\max(r,|p|)$ we see that the logarithmic poles contribute their respective multiplicities.

\begin{lemma}\label{jet:roots}
Let $P:\C\to\PP^b$ be a holomorphic family of binary forms of degree $b\ge1$ (forms differing by a nonzero constant multiple are identified), whose roots $h_j$ are distinct, finite and nonzero at a general point. Outside a set of finite logarithmic measure with respect to $dr/r$, we have
\begin{equation}\label{jet:log}
 M_r\sum_{j=1}^b\log^+|h_j'/h_j|=O(\log(2+T_P(r))).
\end{equation}
\end{lemma}
\begin{proof}
Write $P=[Q]$, $Q=\prod_j(a_jX+b_jY)$, $h_j=-b_j/a_j$. Put $v_j=\log|h_j|$, $p(v)=(v+\sqrt{1+v^2})/2$, and let
\[
 \mathcal L=\sum_j\big(p(v_j)+\log|a_j|\big)-\log\|Q\|.
\]
Each summand is also equal to $p(-v_j)+\log|b_j|$, hence when we locally choose everywhere nonzero factors, it extends continuously across the zeros and poles. The expression of $\mathcal L$ is independent of the scales and the order of these factors, hence by compactness it is bounded. Since
\[
 \sum_j|v_j|\le\sum_j\sqrt{1+v_j^2}
       =2\mathcal L+\log\frac{\|Q\|^2}{|Q(1,0)Q(0,1)|},
\]
applying Jensen's formula to the evaluation hyperplanes gives $M_r\sum_j|v_j|\le2T_P(r)+O(1)$.

By $p''(v)=\tfrac12(1+v^2)^{-3/2}$, we have
\[
 \ddc \mathcal L+P^*\omega_{\rm FS}=\frac1{4\pi}\sum_j J_{h_j}\,dA,
 \qquad J_h=\frac{|h'/h|^2}{(1+\log^2|h|)^{3/2}} .
\]
In fact, on a local covering given by a power map on which the roots split, the summands are all continuous subharmonic functions, hence their Laplacian measures have no point masses. It suffices to push forward and divide by the degree of the covering. Applying Jensen's formula to $\mathcal L$, for $r=e^s$ we get
\[
 B(s):=1+\int_0^s\int_{|z|<e^t}\sum_j J_{h_j}\,dA\,dt
                 =O(1+T_P(r)).
\]
The derivative $B'$ is locally absolutely continuous and satisfies $B''(s)=2\pi r^2 M_r\sum_j J_{h_j}$ almost everywhere. Integrating $B'/B^2$ and $B''/(1+B')^2$, we see that outside a set of finite length in $s$, we have $B'\le B^2$ and $B''\le(1+B')^2$. Finally, using
\[
 2\log^+|h'/h|\le\log(1+J_h)+3\log(1+|\log|h||)
\]
and the concavity of the logarithm, and taking the average over the circle and the $b$ roots, we get \eqref{jet:log}.
\end{proof}

\subsubsection*{Vanishing on entire curves}

\begin{lemma}\label{jet:vanishing}
Let $X$ be a smooth projective variety, $\Delta$
a reduced simple normal crossings divisor, $H$ an
ample divisor, and $P$ a global logarithmic polynomial
jet differential of order $k$ and positive weight
with values in $\OO_X(-aH)$, $a>0$ integral.
Then for every $f\in\mathcal G$, with the same
definition in any dimension, $P(j^k f)$ extends
holomorphically and vanishes identically. This includes
ordinary jets on arbitrary entire maps when $\Delta=0$.
\end{lemma}

\begin{proof}
Take a smooth positive metric on $H$.
First consider a hit of $\Delta$ on the principal
plane. Choose a disk about this point containing no
other hit and with boundary disjoint from the bubble
set. In the fixed source coordinate, the evaluations
on the approximating disks are holomorphic sections of
the corresponding pullbacks of $\OO_X(-aH)$. Their
log norms are subharmonic by negativity of the twist.
Convergence with derivatives on the boundary circle
gives a uniform upper bound there. By the maximum
principle the norms are uniformly bounded throughout
the disk. Passing to the limit off the hits and bubble
points gives boundedness for the principal evaluation,
also at regular points of the principal map over
which bubbling occurred away from $\Delta$, by
continuity there. The removable singularity theorem
applied in a local frame gives a holomorphic section
on the entire plane. The evaluations on the approximating
disks were not assumed to vanish.

Replace $H$ by some very ample multiple of it and $P$ by the corresponding power, and then embed by $H$. For a nonzero meromorphic function $u$, Jensen's formula gives $T_u=M_r\log^+|u|+N_\infty(u,r)+O(1)$, where the pole counting function is obtained by integrating with respect to $dt/t$ from $1$ to $r$. Differentiation at most doubles the orders of the poles, hence applying \eqref{jet:log} to $[1:-u]$ gives, outside the exceptional radii, $T_{u'}\le2T_u+O(\log(2+T_u))$.

Choose finitely many relatively compact coordinate neighborhoods in adapted algebraic charts, and translate the ordinary coordinates so that they avoid zero. On a neighborhood meeting the image of $f$, a coordinate pulls back to a nonzero meromorphic function $h$ satisfying $T_h\le qT_f+O(1)$. In fact, locally one can write the coordinate as the ratio of two homogeneous forms of degree $q$ with the denominator nonvanishing, and then apply Jensen's formula to the bounded above logarithmic norm of the pair of functions obtained by pullback, whose curvature formula contains a nonnegative divisor of common zeros.

This argument needs no avoidance at individual
source points. A boundary coordinate on a chart
visited by $f$ cannot vanish identically along $f$,
since $f(\C)\not\subset\Delta$. Its zeros elsewhere
are allowed in the logarithmic derivative estimate.
Apply the upper bound for $T_{u'}$ repeatedly, and for $1\le j\le k$ with $h^{(j)}\not\equiv0$, apply \eqref{jet:log} to each factor of $h^{(j)}/h=\prod_{0\le l<j}h^{(l+1)}/h^{(l)}$. Outside the union of these finitely many exceptional sets, which still has finite logarithmic measure, the means of the positive parts of the logarithms are all $O(\log(2+T_f))$. Since the derivatives of $\log h$ of orders one through $k$ are polynomials in these ratios, and $h$ and the coefficients are bounded on each neighborhood, summing over the neighborhoods we see that if $S_f=P(j^k f)\not\equiv0$, then
\[
 aT_f-O(1)\le M_r\log\|S_f\|\le O(\log(2+T_f)).
\]
Here the lower bound is obtained by applying Jensen's formula to $\ddc\log\|S_f\|=[\Div S_f]+af^*\omega_{\rm FS}$. The comparison holds almost everywhere on the circles, and Jensen uses the holomorphic extension just proved. This contradicts $T_f\to\infty$ for a nonconstant $f$. Constant maps off the boundary give zero by positivity of the weight.
\end{proof}

\subsection{Minimal order and the contact line}\label{srf:order}

The common zero set of jet differentials can map surjectively onto a hyperbolic surface. Take $X=C_1\times C_2$, where both curves have genus at least two \cite[Corollary~4.1]{DR}. Fix a jet in $C_1$ and let the constant value of the second coordinate vary. Evaluating any jet differential with negative twist, we get a section of a negative line bundle on $C_2$, hence it is zero. Therefore, every horizontal jet satisfies all these equations.

Suppose $\mathcal G$ has a Zariski dense member.
This holds in particular if there is a dense entire
curve in the complement. Use the ordinary tower,
also over the boundary. Put $X_0=X$, $V_0=TX$, and
\[
  X_i=\PP_{\mathrm{lines}}(V_{i-1}),\qquad
  S_i=\OO_{X_i}(-1),\qquad V_i=(d\pi_i)^{-1}S_i ,
\]
where $\pi_i:X_i\to X_{i-1}$, and $V_i$ has rank two. For any such curve $f$, put $f_0=f$, and let $f_i$ record the tangent line of $f_{i-1}$. Cancelling the common factors of the derivatives on a disk, we see that these lifts are all entire curves.

In an \'etale chart $(x,y)$ off $\Delta$ trivializing the twisting line bundle, the directions satisfying $dx\ne0$ at the successive levels have coordinates $d^j y/dx^j$ respectively. Reparametrizing by $x-x(0)$ in Proposition~\ref{sjc:main}, we get
\[
      P=(x')^tP_{\rm gr}(x,y,dy/dx,\ldots,d^k y/dx^k).
\]
On this open set the logarithmic jets are the
ordinary ones. By density of $x'\ne0$, $P_{\rm gr}$
is nonzero. Take the closure of its zero locus and
include the complement of this open tower chart.
The resulting proper closed subset of $X_k$ contains
the $k$-th lift of every dense member of $\mathcal G$.
Indeed $x$ is nonconstant on every such curve, and
the identity on the chart extends by continuation.

Take $m$ least such that the ordinary $m$-th lift
of some Zariski dense $f\in\mathcal G$ is not dense
and put
\[
             Z_0=\overline{f_m(\C)}^{\,\mathrm{Zar}}\subsetneq X_m .
\]
By the irreducibility of $\C$ we see that this variety is integral, and by minimality and properness we see that it maps surjectively onto $X_{m-1}$. Moreover, since the fibers of $\pi_m$ are projective lines, this surjection is generically finite. Therefore $d=\dim Z_0=m+1$. On the \'etale locus, the contact line $TZ_0\cap V_m$ maps isomorphically onto $S_m$. Along the lift it contains $f_m'$, hence at a general point its projection to $TX$ is nonzero.

\begin{lemma}\label{quo:time}
The map $f_m$ lifts uniquely to every smooth projective model of $Z_0$ with a birational morphism to $Z_0$. The lift is Zariski dense in the model and is tangent to the saturation of the pullback of the above line on the regular locus. The corresponding maps to proper intermediate models are obtained by composition.
\end{lemma}
\begin{proof}
Represent the inverse rational map by projective homogeneous coordinates, and cancel the common factors on the source to extend across isolated points. Density, uniqueness and tangency on the open set of isomorphism give the assertions by extension. For proper intermediate models, use Chow's lemma and resolution of singularities \cite{Hir}.
\end{proof}

\section{A birational model of the foliation}\label{main:model}\label{quo:sec}

We need a model on which the linear part of a local generator of the contact line at each zero is nonnilpotent (see \eqref{quo:zero}). For the ordinary saturated tangent line we use the rank-one reduction proved in Theorem~\ref{rr:main} of Appendix~\ref{rr:app}. The anonymous authors of the \emph{Resolution} project give a related theorem in Lean \cite[Overview, \S13.5, Theorem~D]{RedLean}. See also \cite[Theorem~7.1]{Red}. In their release notes Bhatt and Koll\'ar give no guarantee either for the correctness of the machine-generated exposition or for its fidelity to the Lean code.

In the local charts thus obtained we remove the divisorial ramification and make a modification along the radial components. The first step makes the primitive fields comparable on the overlaps, and the second step is for excluding analytic ends in \S\ref{iend:sec}. To measure the normal vectors we will subsequently retain a controlled ramification over certain invariant branches of the inverse boundary.

\subsection{Finite charts and the reduction theorem}

A generator of a saturated line bundle on a smooth chart is called \emph{primitive}; equivalently, its coefficients have no common divisorial factor.

We use effective stabilizers. A chart is called \emph{small} if it is unramified in codimension one. Two small smooth covers of a quotient space are locally isomorphic. In fact, take representatives of the finite maps with both central fibers consisting of a single point. In a small ball at a lift, by finiteness the inverse images of the two branch loci are both of codimension at least two; by stratified transversality the complement of their union is simply connected. On this complement lift the map to the second chart, and then extend the coordinate functions by Hartogs' theorem; finiteness ensures that the image stays near the second center. Starting with an inverse branch at some common unramified point, after shrinking the neighborhoods we get the inverse map germ by the identity theorem. Thus primitive frames differ by a unit. At a smooth point of the quotient space, comparison with the identity map shows that the stabilizer is trivial.

On a proper model $U$ with small charts, let $S$ be the reduced image of the zeros of the primitive fields. Denote the saturated line bundle on the charts by $B$ and its dual by $K=B^\vee$, and regard them in codimension one as objects on the quotient space. Some uniform power descends, since if the stabilizer character of a frame at the center is trivial, averaging gives an invariant frame. Thus $K$ is $\Q$-Cartier. In a primitive frame, if $V_{\rm rat}=rV$, then the rational field dual represents $K$ by $-\Div(r)$, hence for a regular function $h$, $V_{\rm rat}h$ represents a section of $\OO(K)$ whose coefficient on the cover is $Vh$. Taking powers to clear the index gives the corresponding Cartier version.

Having small analytic charts suffices to get small algebraic charts. By averaging the coordinates we can linearize the stabilizer action; the completed local ring of the quotient space is just the completed local ring of this linear quotient. By \cite{Art} take a common algebraic \'etale neighborhood and pull back the linear cover, whose analytification then gives a small cover of the original germ. By the above uniqueness we can identify the primitive line bundles, without specifying a formal identification beforehand. Saturate the rational line bundle in the algebraic tangent bundle on the cover; since its zero scheme is of codimension at least two, a local generator is still primitive analytically. Its reduced zero set is invariant and its image under the finite quotient map is closed. These zero sets agree on the \'etale overlaps and thus define the algebraic $S$. We take finitely many compact subcharts in such affine open sets. The maps from the charts to $U$ are quasi-finite and dominant, hence their rational functions are algebraic over $\C(U)$.

If at every lift of a component of $S$ there are coordinates $(b,x)$ such that the component is given by $x=0$ and the line bundle is generated by the following field, we call the component \emph{full radial}:
\[
      E=\sum_{i=1}^c a_i x_i\partial_{x_i},
      \qquad a_i\in\mathbb Z_{>0},\quad \gcd_i a_i=1.
\]
Our requirements on a proper birational model of $Z_0$ are
\begin{equation}\label{quo:zero}
 \begin{gathered}
  \text{small smooth finite abelian quotient charts,}\\
  \text{nonnilpotent linear part at every primitive zero,}\\
  \text{no full radial component.}
 \end{gathered}
\end{equation}

\begin{theorem}\label{quo:reduction}
The first equation $Z_0$ admits a normal proper birational model $U\to Z_0$ satisfying \eqref{quo:zero}, and the curve $f_m$ admits a dense holomorphic lift to $U$.
\end{theorem}

\subsection{A criterion for radial components}\label{weights}

\begin{lemma}\label{srf:radial}
Suppose that the first two conditions hold. Suppose that on an irreducible algebraic zero stratum of codimension $c$ in a small chart, the linear part at a general point has $c$ nonzero eigenvalues whose ratios are fixed positive rational numbers. Then the image of the stratum is dense in a component which is smooth on the cover and disjoint from all the other components, and the above ratios are the same everywhere. If at some such lift the line bundle is formally radial in coordinates adapted to the center, then the component is full radial.
\end{lemma}
\begin{proof}
The derivative is zero on the tangent space of the stratum, hence at a general point of the stratum its rank is $c$, and the stratum is dense in a zero component. Denote the primitive positive weights by $a_i$ and let $d=\dim U$. The identities at the zeros
\[
 \det(z\Id-A)=z^{d-c}\prod_i(z-\tau a_i),\qquad
 A=dV,\qquad \tau=\tr A/\textstyle\sum_i a_i
\]
are preserved under rescaling the generator. The locus where these identities hold descends by the finite projection, and by continuation it contains the irreducible component. By nonnilpotence we must have $\tau\ne0$, so the rank is at least $c$ at every lift. Since the quotient map is finite and the group acts transitively on the fibers, through every lift there is a local branch of the zero set of dimension $d-c$. Thus $c$ independent equations of the field cut out a smooth germ containing this local branch and of the same dimension as the branch, and these equations already cut out the whole zero set here. The kernel of $A$ is just the tangent space of this zero set, and the characteristic polynomial shows that the induced map on the normal quotient is invertible.

Extend $\tau^{-1}$ from the center to a neighborhood of it, and then normalize $V$ by multiplying it by the extension thus obtained. In formal radial coordinates this gives $hE$, and by the trace $h(b,0)=1$. This field is formally conjugate to $E$: dividing each term by its positive normal weight, we can solve $Ef=h^{-1}-1$, so that $x_i'=x_i\exp(a_i f)$ satisfy $hE x_i'=a_i x_i'$, while the base coordinates remain unchanged.

Since after shrinking the neighborhood the flow exists along a compact imaginary time interval, the time $2\pi i$ map of the normalized field is holomorphic near the pointwise fixed center. In the formally radial case this map is the identity, since its jets of all orders are given by the flow on each finite order jet algebra. Conversely, if this map is the identity, the imaginary-time flow is periodic and descends to a circle action on the germ. Applying the inverse tangent action to the coordinate map and then averaging linearizes this action. Since the center is fixed pointwise and the normal weights are $a_i$, this gives radial coordinates. Thus the property that this map is the identity is independent of the normalization and the choice of the small chart. Using connected chart neighborhoods, local identifications and irreducibility, we see by the identity theorem that this property propagates along the component.
\end{proof}

\subsection{Removal of ramification and radial components}

\begin{lemma}\label{quo:make}
If on smooth finite abelian quotient charts the linear part of the primitive field at its zeros is nonnilpotent, then the same holds on small charts; making one more modification supported on the full radial components gives \eqref{quo:zero}.
\end{lemma}
\begin{proof}
Diagonalize the stabilizer action and take the quotient by a cyclic reflection group by means of $z=x^a$, keeping the coordinates $y$ unchanged. Average the primitive frame according to its character at the center. The exponents of $x$ in the normal coefficient and the tangential coefficients belong respectively to two adjacent residue classes, and primitivity forces one of the residue classes to be zero (otherwise all the coefficients would be divisible by $x$). The possible coefficient vectors on the cover and their primitive images are
\[
 (xu(z,y),v(z,y))\longmapsto(azu,v),\qquad
(u(z,y),x^{a-1}v(z,y))\longmapsto(au,v).
\]
In fact, the second image is obtained by cancelling $x^{a-1}$ from the pushforward. Away from $z=0$ the map is \'etale, hence there is no common divisorial factor there; if there were a common factor $z$, all the coefficients on the cover would be divisible by $x$. In the first case, at a zero over $z=0$, in the spectrum of the block triangular matrix only the normal diagonal entry is multiplied by $a$. In the second case, if $u=v=0$ there, the derivative on the cover must be nilpotent, since its image is contained in the normal line and it is zero on this normal line. Elsewhere the quotient map is \'etale. Iterating this process removes the reflections.

At a full radial component, average the Euler generator over the stabilizer $G$. By the normalized spectrum, each translate of the generator differs from the original generator by a unit equal to one along the center, hence the averaged field is still primitive and normalized. By the preceding proof we get a circle action commuting with $G$; linearize the two actions simultaneously by the same averaging, and diagonalize the action of $G$ in each weight space. Denote its character on $x_i$ by $\chi_i$.

The ideal of normal weight at least $L$ is intrinsic. In fact, a new Euler generator is of the form $hE$, where $h=1$ along the center, since both systems of positive integral weights are primitive; comparing the terms of lowest weight in $hE x'_i=a'_i x'_i$ shows that the initial form of $x'_i$ has weight $a'_i$, so substitutions in both directions preserve the weight filtration. By the preceding lemma the full radial components are pairwise disjoint and all closed; by properness their union is compact. On a finite covering of this union by charts, choose an $L$ divisible by all $a_i|G|$. Denote by $I$ the ideal of functions on the quotient space whose pullbacks at every lift have weight at least $L$; the local identifications between small charts make this criterion independent of the choice of charts. On each quotient space, $I$ is the invariant direct summand of the direct image of the weighted ideal under the finite map, hence is coherent; away from the centers it is the unit ideal.

Since the model is proper, by \cite[Expos\'e XII, Th\'eor\`eme~4.4]{GAGA} we can algebraize $I$ and its inclusion into the structure sheaf. The analytification of its blowup is just the closure of the graph of the ratios of local generators. In fact, by \cite[Expos\'e XII,
Propositions~2.1, 2.2 and~3.2]{GAGA} the closure of the algebraic graph remains reduced after analytification, and the graph is still dense in it. Changing generators in both directions by holomorphic matrices gives mutually inverse maps on the closures, since the compositions fix the tautological line on the dense graph and hence everywhere. By the same comparison the normalization remains finite, normal and birational after analytification.

Include $P_i=x_i^{L/a_i}$ among the invariant generators, and their projective charts cover the blowup. In fact, near the center the absolute value of each monomial of weight at least $L$ is at most $\max_i|P_i|$; finitely many such monomials generate the ideal on the cover, hence the absolute value of each generator is at most some constant times this maximum. On the $P_i$-chart take
\[
 x_i=t^{a_i},\quad x_j=t^{a_j}u_j\ (j\ne i),\qquad
 H_i=\{(g,\zeta)\in G\times\C^*:\zeta^{a_i}=\chi_i(g)\}.
\]
Here $g$ acts on the base, $\zeta$ acts on $t$, and $\chi_j(g)\zeta^{-a_j}$ acts on $u_j$. By the weights, for all $f\in I$ the ratios $f/P_i$ are holomorphic. This map is finite, since the map from $(b,x)$ to the original quotient space is finite, and the equations $t^{a_i}=x_i$, $u_j^{L/a_j}=P_j/P_i$ ensure that the fibers are finite and the inverse images of compact sets are still compact. On the dense open set $P_i\ne0$, from the various choices of lifts and roots we see that the map is surjective and the fibers are $H_i$-orbits. Thus the normal quotient modulo $H_i$ is just the normalization.

Away from $t=0$ the coordinate change is locally invertible, hence by smallness the only possible reflections are those rotating $t$. If the group formed by them has order $h$, take $r=t^h$ instead. If there were still a reflection, it would either lift to a rotation already removed, or, after cancelling an $h$-th root of unity, lift to a reflection fixing $t$, both of which are impossible. Now the Euler field becomes $hr\partial_r$, with primitive frame $\partial_r$. By Lemma~\ref{srf:radial}, this removes precisely the full radial components.
\end{proof}

\begin{lemma}\label{smod:quotient}
The field in Theorem~\ref{rr:main} is analytically primitive.
\end{lemma}
\begin{proof}
Clearing denominators on finitely many algebra generators shows that the equality $LT\cap\operatorname{Der}_{\C}B=B\theta$ still holds after localization at each prime ideal. If the coefficients vanished along some prime divisor, division by a uniformizing parameter in the corresponding discrete valuation ring would give a regular element of $LT$ which does not belong to the localization of the module generated by $\theta$. Thus the zero scheme is of codimension at least two, and the same holds after analytification. The group of the chart preserves the rational line bundle and the regular derivations, and hence also their intersection.
\end{proof}

\begin{proof}[Proof of Theorem~\ref{quo:reduction}]
Apply Theorem~\ref{rr:main} to the integral projective scheme $Z_0$ and a rational generator of its contact line (\S\ref{srf:order}). Since the invariant subring of a normal domain is still normal, the cyclic quotients thus obtained are normal. The theorem gives nonnilpotent linear parts at all zeros of the fields on the covers. By Lemma~\ref{smod:quotient}, these fields are analytically primitive. Then by Lemma~\ref{quo:make} we get $U$ satisfying \eqref{quo:zero}. By Chow's lemma and resolution of singularities, choose a smooth projective variety $W$ with a proper birational morphism to $U$. Apply Lemma~\ref{quo:time} to $W\to Z_0$, and then compose the lift thus obtained with $W\to U$. Since the lift is dense in $W$ and $W\to U$ is dominant, its image is Zariski dense in $U$.
\end{proof}

\subsection{Charts adapted to the inverse boundary}\label{log:adapt}

Choose a sufficiently large prime $q$. By Kodaira's lemma and openness of ampleness we may take an integer $s>0$ divisible by $q$ such that
\begin{equation}\label{log:choice}
 \begin{gathered}
    s(K_X+\Delta)=H_0+E=H+E+(s/q)\Delta,\\
    H_0,\ H\ \text{very ample},\qquad E\ge0,\qquad \delta=1-1/q .
 \end{gathered}
\end{equation}
Indeed one first fixes a rational ample part and then subtracts $\Delta/q$ from it before clearing denominators. The letter $q$ for a prime is independent of the notation for projections in \S\ref{main:current}. Write $\Delta=\sum_i\Delta_i$. A prime divisor in the inverse boundary is invariant if the primitive field is tangent to it at its generic point. We call the other primes transverse.

\begin{theorem}\label{log:charts}
The model in Theorem~\ref{quo:reduction} can be chosen with the following properties, where $\pi_U:U\to X$ denotes its projection.
\begin{enumerate}[label=\textup{(\roman*)}]
\item In the small charts all transverse branches of $\pi_U^{-1}\Delta$ are smooth, pairwise disjoint and everywhere transverse to the primitive field.
\item Mark the invariant primes at which some $\pi_U^*\Delta_i$ has multiplicity not divisible by $q$. There is a second compatible system of smooth finite abelian quotient charts, ramified in codimension one precisely along the marked primes, with index $q$. Locally over the small charts these are obtained by adjoining $q$-th roots of equations of the marked branches. They admit algebraic \'etale presentations.
\item On the second system, called the adapted charts, the differential induces an isomorphism of the abstract primitive line with the pullback of $B$. The zero set of the anchor is the reduced preimage of $S$, and its linear part is nonnilpotent at every zero. Away from the transverse branches, each local equation of $\Delta_i$ pulled back to these charts admits a holomorphic $q$-th root.
\end{enumerate}
\end{theorem}

\begin{proof}
We make one change in the construction of Appendix~\ref{rr:app} before applying Lemma~\ref{quo:make}. Write $T$ for a rational generator and $\Gamma$ for the bound denoted by $\Delta$ in \eqref{rr:bound}. Choose the common smooth principal open in Proposition~\ref{rr:global} disjoint from the inverse boundary, with $T$ regular and nowhere zero there. For this we can invert another nonzero element of the common ring before applying Lemma~\ref{rr:correct}, clearing denominators on each of the finitely many affine models.

Work on an open set where $G$ is a rational equation for a Cartier multiple $a\Gamma$, and let $x_i$ be the local equations of the $\Delta_i$ pulled back to this open set. With $F$ the function field of the model and $r$ the number of components, use in \S\ref{rr:quotients} the finite \'etale $F$-algebra
\[
     F[g,z_1,\ldots,z_r]/(g^a-G,z_1^q-x_1,\ldots,z_r^q-x_r).
\]
This is the tensor product of the root algebras. Normalize in all its field factors. The group $\mu_a\times\mu_q^r$ is simply transitive on the geometric generic fiber and hence transitive on the factors. On each normalization $T/g$ is regular. Indeed at height one over the complement of the chosen open, \eqref{rr:extension} and the prime equality in \eqref{rr:bound} give $p_w(T/g)=0$, since the map is finite. On the chosen open it is regular by \'etaleness. The same calculation and \eqref{rr:dvr} give the regularity of $(T/g)(x_i)/x_i$ by normality. For every divisorial valuation centered on the normalization, \eqref{rr:extension} and the bound give $p_w(T/g)\le0$.

Take the functorial resolution of \S\ref{rr:quotients}. Its formal flow argument lifts the regular field $T/g$, and Lemma~\ref{rr:test} gives elementarity on the resolution. The logarithmic derivatives of the $x_i$ remain regular by pullback. The quotient and gluing argument there applies to the product action. Indeed a change of any local equation multiplies it by a unit, whose root can be taken \'etale locally, and all choices induce the same map on the quotient. The stabilizer of a component is finite abelian. Thus we have a normal proper birational model with smooth finite abelian quotient charts.
On the smooth resolution write $T/g=cV$ with $V$ primitive.
Each prime of $x_i=0$ is invariant for $T/g$, by factorization
in the regular local ring. If it is transverse for $V$ at
its generic point, $c$ vanishes on this prime. At \emph{every}
point of $c=0$ the derivative of $T/g$ is $V\otimes dc$.
Nonnilpotence gives $dc(V)\ne0$. Thus $c=0$ is smooth
and everywhere transverse, even where the original inverse
boundary was singular. In particular these transverse
components are pairwise disjoint. Locally they are preserved
by the stabilizer, since the field line and the boundary are
preserved.

In particular at a transverse component take the flow
coordinates $(t,b)$ with $t=0$ that component. Average the
frame with its character first. The stabilizer acts by a
character on $t$ and by its action on the initial slice,
which can be linearized and diagonalized. The line is
$\partial_t$. Quotienting the reflections preserves the
form of this picture, replacing coordinates by powers and
saturating the field. Invariant boundary branches there are
products in the flow coordinate.

Elsewhere remove reflections by Lemma~\ref{quo:make}.
At a general point of a branch of a finite quotient write
$x=t^e$ and use coordinates $b$ along the branch. For the
primitive field $A\partial_x+\sum B_j\partial_{b_j}$ downstairs,
if $A$ is a unit, its primitive lift has coefficients
$(A/e,t^{e-1}B_j)$ after substitution. If $A=xA_0$, some
$B_j$ is a unit at the generic point, and the primitive lift
has coefficients $(tA_0/e,B_j)$. Thus transversality is
equivalent on the two sides after saturation. In the flow
coordinates above, taking the reflection quotient and
saturating gives a nonvanishing transverse field at every
point of the image of the transverse branch.

Before taking small charts, the order of each $x_i$ on a
branch upstairs is divisible by $q$. It equals the order
downstairs times the divisorial ramification index.
Since $q$ is prime, every prime requiring ramification in
the statement already has ramification index divisible
by $q$. Call these invariant primes marked. On small
charts their reduced inverse images are coordinate
hyperplanes in suitable coordinates. Indeed in a diagonal
chart the reflection subgroup is the product of the
coordinate rotation subgroups. Passing to its quotient
raises each coordinate to the corresponding power.
Retaining rotation groups of order $q$ exactly at the marked
branches therefore gives smooth adapted charts. The
identification of the field lines and the correspondence
of zeros follow from the invariant formula in Lemma~\ref{quo:make}. One may
do all the other quotients first.

\paragraph{Removing full radial components.}
We describe explicitly why the markings survive this last
operation on the ordinary small charts. In the notation of
Lemma~\ref{quo:make}, near such a component take the
normalized Euler field with positive weights $a_i$ on the
normal variables and zero weights on the base variables.
No transverse component passes through a field zero.
The marked coordinate branches are invariant under this
Euler field, hence under the local circle action it generates.
They can be made coordinate branches in the simultaneous
linearization with the stabilizer. Indeed each local branch
is preserved by the diagonal stabilizer in the preceding
description. Average its local equation in the character of
its conormal at the center. This leaves the differential
unchanged and the equation in the branch ideal. The
differentials are independent and can be completed by
averaging further coordinates in a character basis.
This also works for a weight-zero equation.

The normalized weighted blowup in Lemma~\ref{quo:make} has charts
$x_i=t^{a_i},\ x_j=t^{a_j}u_j$ for $j\ne i$, with the base
unchanged. The exceptional divisor is transverse, the
primitive field is $\partial_t$, and the strict transforms
of marked branches are coordinate hyperplanes in the
other variables whenever present. The remaining reflection
quotient in the small-chart construction changes only the
flow coordinate. No further invariant exceptional prime
arises. Thus one may take the same $q$-th roots of the
remaining marked coordinates, lifting the residual diagonal
group by all choices of roots of its characters. This gives
a finite abelian group. Away from these centers the charts
are unchanged.

In a small chart with marked coordinates $x_i=t_i^q$ and remaining coordinates $b$, the generator and its lift have the expressions
\[
 \sum_i x_i u_i(x,b)\partial_{x_i}+\sum_j v_j(x,b)\partial_{b_j},
 \qquad
 \sum_i \frac{t_i}{q}u_i(t^q,b)\partial_{t_i}
                   +\sum_j v_j(t^q,b)\partial_{b_j}.
\]
The zero set is pulled back set-theoretically and still has codimension at least two. The lift is primitive and maps to the original generator. At a zero the linearizations are block triangular with the same tangential block and normal entries $u_i$ and $u_i/q$, respectively. In particular the algebraic multiplicity of the eigenvalue zero is unchanged. Away from transverse branches all multiplicities of the pullbacks of equations of the $\Delta_i$ are divisible by $q$. Local factorization and a root of a unit give the last assertion.

We give the algebraic presentations and their compatibility.
Start with a small algebraic quotient chart as above, and work
over the strict henselization of the coarse space at the center.
The finite cover splits into local factors. Keep one factor
and its stabilizer $G$. Its ring is regular and strictly
henselian. In its completion the reduced marked divisor is a
union of distinct coordinate hyperplanes, each preserved by $G$.
The branches split already in the local factor. Indeed, the
normalization of each irreducible component is finite by
excellence and local by henselianity. Its completion is normal
and local, hence a domain. By flatness of completion the
completed component ring embeds into this domain. Thus an
irreducible component cannot split upon completion. Smoothness
and independence of the conormals can be checked there.

For a local equation $x_i$ of each branch, average in the
character $\chi_i$ of its conormal, using pullback of functions.
The average belongs to the branch ideal and has the same
nonzero differential at the center, so it is still an equation.
With these new equations form the smooth cover $t_i^q=x_i$.
The following group acts over the coarse space
\[
 \widetilde G=\{(g,\lambda_1,\ldots,\lambda_k)
       \in G\times(\C^\times)^k:
             \lambda_i^q=\chi_i(g)\text{ for all }i\}.
\]
This group is abelian. It acts through $g$ on the old chart
and sends $t_i$ to $\lambda_i t_i$. Taking invariants first
by $(\mu_q)^k$ and then by $G$ recovers the coarse base.

On a common \'etale base consider the normalization of the
reduced union of the dominant components of the fiber product
of two ordinary small covers. Its projections are finite and
\'etale at the lifts of the center, since analytically the
normalization there is a union of graphs of the small-chart
identifications. Over the strictly henselian local factors
they split, giving an isomorphism of the chosen ordinary
covers. The marked equations correspond up to permutation
and units. Taking roots of these units in the strictly
henselian rings identifies the adapted covers. By the finite
group quotient, two choices differ by a deck transformation
at the generic point, hence everywhere by separatedness.
All the finite presentations, maps and
identities just used descend to \'etale neighborhoods of the
coarse center, after shrinking. This proves the assertion.
\end{proof}

\section{Diffuse currents obtained by disk averaging}\label{main:current}

Now we pass from the dense member $f\in\mathcal G$ selected
in \S\ref{srf:order} to a family of leaves. We use $B_*$ for
the fixed proper divisor containing $\Delta$ and the algebraic
images in $\mathcal G$ given by the finiteness assertion
of Theorem~\ref{log:finite}. The notation $\Delta_r$ with a radius
will always refer to a source disk.
Disk averaging may fail to give the required family of leaves in two cases: either the projected mass is all
concentrated on $B_*$, or the lifted mass visible over $X\setminus B_*$
gives positive mass to some proper algebraic subset. We use a boundary estimate to exclude the first case,
and use the minimality of the order $m$ to exclude the second case. Then Theorem~\ref{srf:current}
will extract the current needed in the subsequent proof.

\subsection{A common sequence of radii on all models}\label{srf:nev}

Even for a fixed curve, the limit class may depend on the radii \cite{HX}. We choose the radii on the highest model,
normalize each average by its original denominator and then push it down.
Consider a Zariski dense map $g:\C\to M$ into a smooth projective variety of dimension at least two.
For a very ample line bundle $A$ with induced curvature $\omega$, write
\[
 F(t)=1+\int_0^t A_g(s)\,ds,\qquad
 A_g(s)=\int_{|z|<e^s}g^*\omega,\quad t\ge0 .
\]
Removing the initial constant and replacing the curvature by the curvature of some smooth metric on $L$, we denote the resulting integral
by $T_L(t)$. Denote the circular mean by $M_r$. A change of metric changes $T_L$ only by $O(1)$.
For a fixed effective divisor $D$ on $M$, Jensen's formula gives $T_D\ge-O(1)$, and
after suitably scaling the metric we have
\[
       M_{e^t}(-\log\|s_D\circ g\|)\le T_D(t)+O(1) .
\]
For a rational map given by sections of $aA$, in the projective metric, the characteristic function of its composition with $g$
is at most $aF+O(1)$.
In fact, one only needs to take the logarithm of the norm of the system of sections and subtract the nonnegative counting function of the common zeros.
After changing the very ample embedding, the same estimate still holds for divisors or rational maps upon multiplication by a fixed factor.

A Zariski dense map from $\C$ or $\C^*$ into any projective variety of dimension at least two
has infinite projective area.
In fact, the mean of the logarithm of the norm of a unit linear form is constant, so by the Poincar\'e--Lelong formula,
the mean of the hyperplane intersection counts is just the area.
If the area is finite, then by rotation invariance, independent standard Gaussian linear forms
$L_0,\ldots,L_n$ almost surely form a basis, and each $L_j$
and each $L_j-L_0$ ($j>0$) have only finitely many zeros.
Thus for each $j>0$, $L_j/L_0$ omits the values $0,1,\infty$ near each end,
and hence extends meromorphically by Picard's theorem, thus giving a rational curve.
In the present case $A_g(t)\uparrow\infty$, so $F(t)/t\to\infty$.

Write $\ell_g(\partial\Delta_r)$ for the length of the parametrized boundary curve $\theta\mapsto g(re^{i\theta})$.

\begin{lemma}\label{srf:select}
Fix a finite or countable sequence of functions, each nonzero and algebraic over $\C(M)$.
There exists a set $E\subset[0,\infty)$ of finite length such that for each fixed finite subsequence,
denoting the branches of each of its functions by $h_j$, as $t\to\infty$ outside $E$, we have
\begin{gather}
 \int_0^t\ell_g(\partial\Delta_{e^s})\,ds=o(F(t)), \label{srf:length}\\
 M_{e^t}\log^+\left(1+|g'|+
           \sum_{h}\sum_j |(h_j\circ g)'/(h_j\circ g)|\right)
     =o(F(t)). \label{srf:logder}
\end{gather}
Here the derivatives are all taken with respect to the plane coordinate.
\end{lemma}
\begin{proof}
Homogenize the minimal polynomial of a single algebraic function.
Its coefficients give a rational map into the projective space of binary forms of degree $b$.
Composing it with $g$ and cancelling the common factors, we obtain a holomorphic map $P:\C\to\PP^b$ satisfying $T_P(e^t)=O(F(t))$.
By separability and the density of $g$,
its roots are distinct, finite and nonzero at a general point. By Lemma~\ref{jet:roots},
outside an exceptional set of $t$ of finite length, the contribution of the branch terms in \eqref{srf:logder} is
$O(\log(2+F))$. The same holds for a finite sequence of functions.

Outside another exceptional set of finite length, we have
\[
       F'\le F^2,\qquad F''\le(1+F')^2,
\]
which follows simply by integrating $F'/F^2$ and $F''/(1+F')^2$ respectively.
Since $M_{e^t}|g'|^2\le C e^{-2t}F''(t)$, by the concavity of the logarithm
the $g'$ term satisfies the same upper bound.

Finally, by $\ell_g(\partial\Delta_{e^s})^2\le C F''(s)$ and the Cauchy--Schwarz inequality, we have
\[
 \left(\int_0^t\ell_g(\partial\Delta_{e^s})\,ds\right)^2
 \le C\left(\int_0^t\frac{F''}{1+F'}\,ds\right)\left(\int_0^t(1+F')\,ds\right)
 \le C(F(t)+t)\log(1+F'(t)).
\]
Outside the same exceptional set, this is $O(F\log F)=o(F^2)$.
For a countable sequence of functions, denote by $E_n$ the exceptional set corresponding to its first $n$ terms,
and take the union of the $E_n\cap[t_n,\infty)$, where $t_n$ is chosen so that the corresponding tail set has length at most $2^{-n}$.
\end{proof}

\subsubsection*{Comparison on the tower}

Choose a resolution $\widehat X\to X$ obtained by successive blowups at points over $B_*$,
such that its reduced inverse image of $B_*$ (including the exceptional curves) forms a simple normal crossings divisor.
Adding two smooth general members of some sufficiently ample linear system, we obtain a divisor $L$ satisfying
the marking conditions in \S\ref{plumb:sec} (even when $B_*$ is empty).
Choose a smooth projective resolution $w:W\to U$ which also resolves the lifted map to $\widehat X$.
Thus it maps to $Z_0$ and to each level of the tower up to order $m$, so that the lift $g$ of $f_m$
and its projections at the various levels form the following chain of maps
\[
  \C\xrightarrow{\,g\,} W\xrightarrow{\,w\,} U
  \longrightarrow Z_0\hookrightarrow X_m
  \longrightarrow \cdots\longrightarrow X_0=X .
\]
For $g$, here we apply Lemma~\ref{srf:select} only to obtain the boundary estimate and the estimate for $|g'|$,
and let $t\to\infty$ outside its exceptional set.

Below we derive the required form of McQuillan's tautological inequality
\cite[Theorem~A]{McQ} along the same sequence of radii.
For the case with a parabolic Riemann surface as the source, see P\u{a}un and
Sibony \cite{PaunSib}.

\begin{prop}\label{srf:spatial}
Along some subsequence with $t\to\infty$, the currents
\[
      \frac1{F(t)}\int_0^t g_*[\Delta_{e^s}]\,ds
                   \longrightarrow T_W
\]
converge to a positive closed current. Under the same normalization, their projections at the various levels also
converge to positive closed currents on $\widehat X$, $X$ and the tower.
The current $T_X$ on the base is nonzero, and
$T_X\cdot (K_X+\Delta)>0$.
\end{prop}
\begin{proof}
The boundedness of the masses guarantees the existence of a convergent subsequence. The closedness of the limit current follows from Stokes' formula and
\eqref{srf:length}, and simultaneous convergence follows by pushforward under proper maps.
The derivatives of the projection maps are all bounded, hence the integrated length estimate is preserved.

Starting from $A_0=H$, by the relative ampleness of $S_i^\vee$, choose positive integers $a_i,b_i$
such that $A_i=b_i(S_i^\vee+a_i\pi_i^*A_{i-1})$ is very ample. Denote the projected current on $X_i$ by $T_i$.
As a nonzero section of $f_i^*S_i$, $f_{i-1}'$ has norm at most
$C|g'|$. Omitting the counting function of its zeros in Jensen's formula and combining with \eqref{srf:logder}, we get
\[
 T_{S_i^\vee}(t)\le M_{e^t}\log^+\|f_{i-1}'\|+O(1)=o(F(t)).
\]
Thus $T_i\cdot A_i\le a_i b_i\, T_{i-1}\cdot A_{i-1}$.
The composition of the rational inverse of $W\to Z_0$ with the fixed embedding of $W$, on a dense open set of $Z_0$,
can be given by a system of homogeneous forms of the same degree in the $A_m$ coordinates---one only needs to clear the denominators on some affine coordinate chart and homogenize.
Since $f_m$ meets this open set, the preceding estimate for a system of sections gives
$F(t)\le C T_{A_m}(t)+O(1)$. Therefore
\[
 1\le C T_m\cdot A_m\le C'\,T_X\cdot H .
\]
In \eqref{log:choice} write $s(K_X+\Delta)=H+E'$, with $E'=E+(s/q)\Delta$ and $q$ the chosen prime. Jensen's formula on the dense curve gives $T_X\cdot E'\ge0$, proving the assertion.
\end{proof}

\subsection{A boundary estimate near curves of low genus}\label{plumb:sec}

Only in this subsection, let $W$ denote a smooth projective surface equipped with a fixed Hermitian metric.
Let $L=\sum_i C_i$ be a reduced simple normal crossings divisor, with the intersection points marked on each component.
Denote by $m_i$ the number of marked points, and assume
\[
       m_i>0,\qquad w_i=2g(C_i)-2+m_i>0.
\]
For any nonempty $L$, adding a sufficiently ample general smooth curve suffices to ensure these two conditions.
This curve avoids the crossing points, meets each component transversally at sufficiently many points,
and has genus at least two.

By adjunction $w_i=(K_W+L)\cdot C_i$. We bound the weighted sum of covering numbers by the number of points over $L$ and error terms. The coefficient one in front of this count is essential in Proposition~\ref{lfour:budget}. On the approximating disks Jensen's formula cancels the contribution of the components of $L$ outside the omitted boundary. The principal limit may meet the boundary, so we must make this cancellation before passing to the limit.

Remove mutually disjoint open coordinate disks at the marked points, leaving compact surfaces $B_i$.
On a small disk in the interior of each $B_i$ choose a smooth compactly supported 2-form $\omega_i$ of integral one.
Choose tubular neighborhood coordinates which are product coordinates near the crossing points, pull back this form by the corresponding smooth normal projection,
and extend it by zero in the base direction. The resulting form $\eta_i$ is closed on some neighborhood of $L$,
and vanishes near all the crossing points. Using a cutoff function outside a smaller neighborhood,
extend these forms smoothly to the whole of $W$.
Then we have $\int_{C_j}\eta_i=\delta_{ij}$. All the above choices are fixed in advance before introducing the source.

\begin{lemma}\label{plumbing}
There exist a neighborhood $U$ of $L$ and a constant $C$ such that for any compact bordered Riemann surface
$\Omega=\coprod_j\Omega_j$ and any holomorphic map $q$ whose domain extends beyond its boundary,
provided no component is mapped into $L$ and $q(\partial\Omega)$ is disjoint from $L$, we have
\begin{equation}\label{plumb:ineq}
\begin{split}
 \sum_i w_i\left|\int_\Omega q^*\eta_i\right|
 &\le \#q^{-1}(L)+2\sum_j g(\Omega_j)\\
 &\quad+C\bigl(1+b+\ell_q(\partial\Omega)
       +\operatorname{area}_q(\Omega\setminus q^{-1}U)\bigr),
\end{split}
\end{equation}
where $b$ denotes the number of boundary circles, length and area are both computed according to the parametrization,
and each point of $q^{-1}(L)$ (including a point mapped to a crossing point) is counted only once.
\end{lemma}

\begin{proof}
Summing over the connected components of an oriented compact surface $P$, write $\chi_-(P)=\sum_A\max(0,-\chi(A))$.
This quantity is subadditive under gluing along whole boundary circles (including the case of self-gluing).

\paragraph{Topological estimate.}
Take the union $N$ of thin normal tubular neighborhoods of radius $r$ of the $C_i$,
and use the preceding product coordinates near the crossing points. Choose $r$ so that the overlaps lie over the removed disks,
and $\eta_i$ agrees with the corresponding normal pullback.
In these overlaps cut
$M=N\setminus L$ along $\mathcal T=\{0<|z|=|w|<r\}$. Each piece retracts radially onto a circle bundle over
$C_i$ with the marked points removed
(near a marked point, the normal radius is bounded above by the modulus of the base coordinate).
Since the base retracts onto $B_i$, this bundle is trivial.
Each interface is the product of a torus and an interval, and its inclusions into the two sides both induce injections on fundamental groups.
Its two angular coordinates give respectively a fiber generator and a lift of a boundary circle.
Since $\chi(B_i)<0$, this boundary circle is essential. Thus the edge maps satisfy the injectivity hypothesis of \cite[Theorem~1B.11]{Hatch}.

For each piecewise smooth map $u:(P,\partial P)\to(M,\mathcal T)$, we have
\begin{equation}\label{plumb:norm}
          \sum_i w_i\left|\int_P u^*\eta_i\right|\le\chi_-(P).
\end{equation}
In fact, first push a collar of the boundary to one side, and make the interior transverse to $\mathcal T$.
Since the forms are all closed and vanish on $\mathcal T$, this homotopy leaves the integrals unchanged.
Now all the cutting curves are interior circles. An innermost cutting circle bounding a disk is mapped to a null-homotopic loop in one piece,
and hence, by the injectivity just proved, is null-homotopic in the interface.
Replace this disk by a filling in the interface,
and then push it to the other side. To verify that the integrals are unchanged, we can glue the original disk to the filling with reversed orientation.
The resulting sphere lies in one closed piece, on which each form is pulled back from the punctured base and hence is exact.
Repeat the above operation until no cutting circle bounds a disk.

Now cutting along the cutting curves leaves $\chi_-$ unchanged. Project each piece $A$ to the corresponding punctured base,
and then retract radially onto $B_i$. This operation maps boundary to boundary and leaves the forms unchanged,
so the integral of $\eta_i$ is just the relative degree $d$. When $A$ is a closed surface, this degree is zero.
Otherwise, counting on one half shows that $d$ remains unchanged after doubling the surfaces.
Since the double of $B_i$ has Euler characteristic $-2w_i<0$,
applying Kneser's inequality to the doubled surfaces gives $\chi_-(A)\ge|d|w_i$
\cite{Kneser} (see also \cite[\S1.2]{Gromov}). Finally sum over the pieces and apply the triangle inequality on each base.

\paragraph{Trimming the source surface.}
In $N$ take a compact collar of the smooth boundary of some neighborhood of $L$,
and take a smaller neighborhood $U$ on its inner side.
Put
\[
 H=1+b+\ell_q(\partial\Omega)
            +\operatorname{area}_q(\Omega\setminus q^{-1}U).
\]
Discard the components on which the map is constant. Cut along a regular level set of the collar coordinate,
and keep the inner part. Since the gradient of the collar coordinate is bounded, applying the coarea formula in the induced metric
gives a level set for which the total length of the cutting curves is $O(H)$. By Sard's theorem, we can avoid
the critical points of $q$ and make this level set transverse to the original boundary.
Thus the boundary length of the part kept is $O(H)$, and the integrals of the forms over the part discarded are $O(H)$.

Cap each sufficiently short circle meeting the cutting curves with a disk.
By compactness of the collar we can ensure uniformly that its image lies in some coordinate ball relatively compact in $N\setminus L$.
Using a bounded primitive and Stokes' formula, we see that the cost of capping is
$O(\ell)$. The other short circles are all original ones, so only $O(H)$ circles remain in all.
The sum of the genera does not increase, since the symplectic pairs in the interior of the part kept have the same intersection numbers on the original surface.
Remove pairwise disjoint small disks in the source, one around each point of $q^{-1}(L)$. Each removal increases $\chi_-$ by at most one.
Now the map takes values in $M$.

\paragraph{Detours on the boundary.}
In adapted coordinates, cover the compact region in question by finitely many
$U_\alpha\Subset V_\alpha\Subset N$.
For any closed path of length $\ell$ in $V_\alpha\setminus L$, we can cap it off by a disk, or move it to $\mathcal T$ by an annulus, at a cost of $O(\ell)$ in the integrals of the differential forms. Outside $L$, take balls on which there are bounded primitives. At the crossing points, take small bidisks on which all the forms vanish and contract radially to the interface. In normal product coordinate boxes away from the interface, use a bounded primitive from the base which vanishes on meridians to deform the closed path into a power of a meridian. Move this power at zero cost along a path in the base towards a marked point, stopping at the interface $\mathcal T$. As the radii of the removed disks tend to zero, the cost of capping their boundary circles or carrying them to $\mathcal T$ by annuli is $o(1)$.

Using a Lebesgue number, divide the remaining circles into $O(H)$ arcs so that each arc lies in some $U_\alpha$. At each joining point, make a detour to some reference point in the punctured overlap of the larger coordinate boxes and then return along the same path.
Covering
$\overline U_\alpha\cap\overline U_\beta$ by finitely many adapted coordinate boxes in $V_\alpha\cap V_\beta$ and making connections along radial segments and angular arcs, we see that finitely many reference points and bounded path lengths suffice. The new arcs thus obtained have reference points at both ends.
For each pair of such points in $V_\alpha\setminus L$, fix in advance a path joining them. Join each new arc with the reversed fixed path to form a closed path and split it off, thus leaving only the fixed path in its place; this step is accomplished by means of a sphere with three holes whose map factors through a graph, and the integrals of the differential forms on it are all zero.
The total length of these closed paths is $O(H)$, and after capping them off or moving them to
$\mathcal T$ as above, what remains is only a word consisting of fixed paths.

\paragraph{Filling the remaining word.}
In each connected component, join the reference points to a chosen base point by fixed paths. Inserting these paths and their reverses and then splitting them off by means of spheres with three holes, we are left with only $O(H)$ letters taken from a fixed list of based loops.
Consider all oriented surfaces with maps such that the remaining boundary is mapped into $\mathcal T$; the signed counts realized by such surfaces form a subgroup of an integer lattice under the operations of taking unions and reversing orientations. The count vector obtained above belongs to this subgroup, as the modified source surface itself can serve as a witness.
For each member of a basis of this subgroup, fix a corresponding realizing surface. By linear independence, the coordinates of our count vector in this basis are all $O(H)$. Add copies of the basis surfaces with opposite signs and glue the paired letters together;
this operation increases the upper bound for $\chi_-$ by $O(H)$ and changes the integral of each differential form by $O(H)$. Thus the resulting map
$(P,\partial P)\to(M,\mathcal T)$ satisfies
\[
 \chi_-(P)\le2\sum_jg(\Omega_j)+\#q^{-1}(L)+O(H)
\]
and the integrals of the differential forms differ from the original integrals by
$O(H)+o(1)$. Finally it suffices to apply \eqref{plumb:norm} and let the radii of the disks around the points of $q^{-1}(L)$ tend to zero.
\end{proof}

\paragraph{The area of the avoiding approximations.}
Write $\lambda:\widehat X\to X$ for the resolution in \S\ref{srf:nev},
$\widehat\Delta=(\lambda^*\Delta)_{\rm red}$ and $L=\widehat\Delta+M$.
When $\Delta$ is empty put $\widehat\Delta=0$.
The divisor
\[
       K_{\widehat X}+\widehat\Delta-\lambda^*(K_X+\Delta)
\]
is effective. At a point blowup the new coefficient in the
corresponding single-step difference is $1$ if the center lies on
zero or one boundary branch, and $0$ if it lies on two.
In particular $K_{\widehat X}+\widehat\Delta$ is big.
Fix very ample bundles $H,\widehat H$ on $X,\widehat X$,
respectively, with embedding forms $\omega_X,\widehat\omega$.
For a disk $u$ and a smooth two-form $\alpha$ on its target put
\[
 T_u(\alpha,r)=\int_1^r\left(\int_{\Delta_t}u^*\alpha\right)\frac{dt}{t},
 \qquad
 \mathcal L_u(r)=\int_1^r\ell_u(\partial\Delta_t)\frac{dt}{t}.
\]

Let $h_n:\Delta_{r_n}\to X\setminus\Delta$, $r_n\to\infty$,
be one sequence witnessing $f\in\mathcal G$. Thus the areas on
each fixed compact disk are bounded uniformly in the tail, and
$h_n$ tends locally uniformly to $f$ off a closed discrete set.
Write $\widehat f,\widehat h_n$ for their lifts to $\widehat X$.
The lifts are holomorphic by extension on smooth source germs,
discarding finitely many $n$ if needed. We use this same sequence,
including its subsequences, throughout the next estimates.

\begin{prop}\label{lfour:budget}
After passage to a subsequence there is a smooth function
$0\le\chi\le1$ on $X$ vanishing near $B_*$ such that, for each
fixed $r>1$,
\begin{equation}\label{lfour:area}
 \limsup_{n\to\infty}T_{\widehat h_n}(\widehat\omega,r)
 \le C\big(T_f(\chi\omega_X,r)+\mathcal L_{\widehat f}(r)
                    +\log r\big)+O(1).
\end{equation}
The constants are independent of $r$. Moreover
$\mathcal L_{\widehat h_n}(r)\to\mathcal L_{\widehat f}(r)$.
In particular $T_X$ in Proposition~\ref{srf:spatial} is not
supported on $B_*$.
\end{prop}
\begin{proof}
Choose $a,s>0$ with
\[
      a\lambda^*H=\widehat H+N_1,\qquad
      s(K_{\widehat X}+\widehat\Delta)=\widehat H+N_2
\]
for effective divisors $N_1,N_2$, by bigness. Choose an
initial circle of radius $r_0\in(1,2)$ missing all exceptional
parameters of convergence and all inverse images under
$\widehat f$ of $L,N_1,N_2$. Such a circle exists by density
and discreteness. The lift converges uniformly there, so
the corresponding initial proximities are bounded uniformly
in $n$.

Jensen for $N_1$ between $r_0$ and a larger fixed radius bounds
the integrated area of $\widehat h_n$ on this interval by $a$
times the integrated area of $h_n$ plus a constant. Applying
this at a still larger radius bounds the area of the lift
on every fixed compact disk, including the initial disk.
Consequently in the remaining estimates the lower integration
limit $r_0$ may be replaced by $1$ at a bounded cost.

Away from a closed discrete set the maps $\widehat h_n$ converge smoothly to $\widehat f$. Indeed we can also omit the inverse images under $f$ of the finitely many points of $X$ over which $\lambda$ has exceptional curves.

\paragraph{Cluster values on the resolved surface.}
We verify that no area outside $L$ is lost at an exceptional parameter. Move the parameter to zero and write $x=\widehat f(0)$. Suppose that along a subsequence $z_n\to0$ and $\widehat h_n(z_n)\to y\ne x$. We show that both $y$ and $x$ belong to $L$. By Lemma~\ref{ltwo:lifts} in the embedding given by $\widehat H$, after further extraction there are nonvanishing lifts $F_n\to z^dF_0$ locally uniformly with $[F_0(0)]=x$.

Here $d\ge1$. Write $a_{nj}=F_n^{(j)}(z_n)/j!$ for
$0\le j\le d$. Then $a_{nd}\to F_0(0)$ and all lower
coefficients tend to zero. Pass to a subsequence on which
for each index the coefficient is either always zero or always
nonzero with converging projective direction.
Discard the zero terms. For $b=y$ or $x$ let $I_b$
be the indices with limiting direction $b$, and let
\[
 M_b(r)=\max_{j\in I_b}\|a_{nj}\|r^j,\qquad
 N_b(r)=\max_{j\notin I_b}\|a_{nj}\|r^j .
\]
For $b=y$ take the first positive radius $\rho_{n,b}$ at which
these quantities agree, and for $b=x$ the last one.
Both exist and tend to zero. Indeed index zero dominates
near zero for fixed $n$, and index $d$ dominates uniformly
on $[\epsilon,\infty)$ for large $n$ and each $\epsilon>0$.

At either choice of radius divide $F_n(z_n+\rho_{n,b} w)$ by
$M_b(\rho_{n,b})$. After extraction the maps converge as vectors
on compact sets to a polynomial. The remainder before division is $O(\rho_{n,b}^{d+1})$ on each compact set by Cauchy's estimates, and tends to zero after division since $M_b(\rho_{n,b})\ge\|a_{nd}\|\rho_{n,b}^d$. Each class
retains a coefficient of norm one, so the projectivization
is nonconstant. For $b=y$, the inequality
$M_b(\rho \rho_{n,b})\ge N_b(\rho \rho_{n,b})$ for every $0<\rho<1$
passes after normalization to the finite maxima for the
limiting polynomial. Letting $\rho\downarrow0$ shows that
its lowest surviving coefficient has direction $y$.
For $b=x$ the same inequality holds for every $\rho>1$.
Letting $\rho\to\infty$ shows that its highest surviving
coefficient has direction $x$. Thus the two rational
components obtained after cancellation pass through $y$
and $x$, respectively.

A component with constant projection lies in the exceptional
locus. Otherwise its projection either lies in $\Delta$
or its restriction to the affine line belongs to $\mathcal G$. Indeed the
rescalings of $h_n$ still avoid $\Delta$ and have locally
bounded area by the original bound on a fixed disk.
They converge off the finitely many common zeros of the
limiting vector polynomial. Theorem~\ref{log:finite} therefore
shows that both components lie in $\lambda^{-1}B_*\subset L$.

If $x\notin L$, no other cluster value is possible, so
on some smaller disk all sufficiently late maps have image in a relatively compact subset of a coordinate chart at $x$. Normality of this family and uniqueness off zero imply smooth convergence there.
If $x\in L$, all cluster values belong to $L$. For every
neighborhood of $L$ a sufficiently small disk about this
parameter is then mapped into that neighborhood for all
large $n$, by compactness and a subsequence argument.

\paragraph{The exterior area.}

For each fixed $r$, boundary lengths of $\widehat h_n$ converge
to those of $\widehat f$ for almost all radii in $[1,r]$ by
convergence of derivatives off the bubbling set. Cauchy--Schwarz
on circles bounds their $L^2(dt/t)$ norms by a constant times
the square root of the area on the fixed annulus. Uniform
integrability gives the asserted length convergence.

Let $\theta$ be the sum of smooth curvature representatives
of $K_{\widehat X}+\widehat\Delta$ and $M$. Near $L$,
$\theta-\sum_i w_i\eta_i$ is exact. Indeed a small regular
neighborhood retracts onto $L$, whose real second homology
is generated by the components, by Mayer--Vietoris. The
periods vanish by adjunction and the choice of $\eta_i$.
Cutting off a primitive gives on $\widehat X$
\[
              \theta=\sum_i w_i\eta_i+d\gamma+\beta
\]
with $\beta$ zero near $L$. Shrink the neighborhood in
Lemma~\ref{plumbing} so that $\beta$ vanishes there, which
only increases the exterior area in \eqref{plumb:ineq}.
Take a smooth cutoff $\psi\ge0$ vanishing near $L$ and
equal to one outside that neighborhood.

Apply \eqref{plumb:ineq} to $u=\widehat h_n$ for almost
every radius $t$. Its image misses $\widehat\Delta$, and
the initial circle guarantees that no image is contained
in $L$. Stokes' formula gives
\[
 \int_{\Delta_t}u^*\theta
 \le \#(u^{-1}M\cap\Delta_t)
       +C\left(1+\ell_u(\partial\Delta_t)
                   +\int_{\Delta_t}u^*(\psi\widehat\omega)\right).
\]
After integration from $r_0$ to $r$, Jensen's formula bounds
the integrated count by the corresponding curvature integral
of $M$ plus a bounded term. Its coefficient one cancels
the entire $M$ contribution on the left. Jensen's formula
for $N_2$ and the initial annulus bound now give
\[
 T_u(\widehat\omega,r)\le
 C\left(\log r+\mathcal L_u(r)+T_u(\psi\widehat\omega,r)\right)+O(1).
\]
The constants are independent of $n$ and $r$ on the available
disks. This inequality controls even the areas of the bubbles
in the boundary.

For fixed $r$ the exterior integral converges to
$T_{\widehat f}(\psi\widehat\omega,r)$. At each exceptional
parameter with value in $L$ the integrands vanish on a
smaller disk for all large $n$, by the preceding argument
applied to a neighborhood where $\psi=0$. Elsewhere the
convergence is smooth on compact sets. Only finitely many
exceptional parameters meet the closed disk. On the support of $\psi$ the map
$\lambda$ is an isomorphism onto its image off $B_*$, so
$\psi\widehat\omega\le C\lambda^*(\chi\omega_X)$ for a
suitable $\chi$ as in the statement. This proves
\eqref{lfour:area}. Also
\[
 T_f(\omega_X,r)\le\liminf_n T_{h_n}(\omega_X,r)
             \le C\limsup_n T_{\widehat h_n}(\widehat\omega,r).
\]
The first inequality follows by convergence away from
the discrete exceptional set and positivity.
For $r=e^t$ along Proposition~\ref{srf:spatial} the left
side divided by $F(t)$ tends to the positive mass of $T_X$.
If $T_X$ were supported on $B_*$, the right side divided
by $F(t)$ would tend to zero by \eqref{lfour:area}, since
$t=o(F(t))$ and the integrated lengths of $\widehat f$
are $o(F(t))$ by projection from $W$. This is impossible.
\end{proof}

\subsection{Localization on the lower levels of the tower}\label{locjet:sec}

Denote the projections by $p_j:X_j\to X$, the Hermitian forms by $\omega_j$ (where $\omega_0=\omega_X$), and write briefly $B=B_*$.
By minimality of $m$ within $\mathcal G$ and the choice of $B_*$,
every $g\in\mathcal G$ satisfies
\begin{equation}\label{locjet:min}
  j<m,\qquad \overline{g_j(\C)}^{\,\mathrm{Zar}}\ne X_j
                   \quad\Longrightarrow\quad g(\C)\subset B .
\end{equation}
To use this implication we must localize where the derivative
of the projection is nonzero and retain an avoiding approximation.

\begin{lemma}\label{locjet:localize}
Let $Z$ be a compact complex manifold equipped with a Hermitian area form $\omega$ and a holomorphic subbundle $E\subset TZ$.
Let $g_i$ be holomorphic maps defined on neighborhoods of closed disks of radii $R_i>1$ and tangent to $E$.
Suppose that $F_i>0$ and that
\[
 \begin{aligned}
  T_i=F_i^{-1}\int_1^{R_i}(g_i)_*[\Delta_r]\,\frac{dr}{r}
    &\longrightarrow T,\\
  F_i^{-1}\int_1^{R_i}\ell_{g_i}(\partial\Delta_r)\,\frac{dr}{r}
    &\longrightarrow 0.
 \end{aligned}
\]
If a compact set $K$ has positive $T\wedge\omega$ measure, then there exists a nonconstant entire map $g:\C\to Z$ tangent to $E$ whose intersection with $K$ has positive area, and hence its image is contained in every analytic subset containing this compact set. Moreover, if a holomorphic one-form $\eta$ on an open set $U\subset Z$ satisfies $g_i^*\eta=0$ on $\Delta_{R_i}\cap g_i^{-1}(U)$ for every $i$, then $g^*\eta=0$ on $g^{-1}(U)$.
\end{lemma}
\begin{proof}
Denote the area and the boundary length by $A_i,L_i$ respectively. Fix
$0<a<(T\wedge\omega)(K)/T(\omega)$, and choose smooth functions $0\le\chi_n\le1$ which are identically one on $K$ and have support in the neighborhood of points at distance at most $1/n$ from $K$.
For each $n$, there must exist a disk with some $i\ge n$ satisfying
\[
 \int_{\Delta_r}g_i^*(\chi_n\omega)>aA_i(r)+nL_i(r),
\]
otherwise integrating the reverse inequality and taking the limit would give $T(\chi_n\omega)\le aT(\omega)$. After normalization by area, considering the closed neighborhoods of $K$, we see that any subsequential limit is an Ahlfors current giving mass at least $a$ to $K$.

We use the main theorem of \cite{Duv} together with the
reparametrization statement immediately following it,
including (i)--(iii), and the rational-bubble case at the
start of \S2 there. For the chosen Ahlfors sequence this
gives a component meeting $K$ in positive area, obtained
from the original disks by holomorphic reparametrization
and local bounded-area convergence on $\C$ or $\C^*$.
We retain that domain also for components extending to a sphere.
On a punctured plane we pass to the exponential cover.
Off the discrete exceptional set the convergence is smooth.
The local annihilators of $E$ and the given one-form
therefore pull back to zero, first there and then everywhere
on their inverse domains by continuation. The inverse image
of an analytic subset containing $K$ is the entire source
by the identity theorem.
\end{proof}

\begin{lemma}\label{lfour:product}
Let $P:Z\to X$ be holomorphic, $Z$ compact Hermitian,
and let $u:\C\to Z$ be an entire lift of $f$ tangent to a
holomorphic subbundle $E\subset TZ$. Use $R_i=e^{t_i}$,
$F_i=F(t_i)$ along the sequence of Proposition~\ref{srf:spatial}.
Suppose the averages and integrated lengths of $u$ satisfy
the hypotheses of Lemma~\ref{locjet:localize} along this same
sequence, with limiting current $T$. For each compact $K$
of positive trace, the entire curve $u_\infty$ in the conclusion
of that lemma can be chosen so that
\[
  P u_\infty\in\mathcal G
   \quad\text{if }P u_\infty\text{ is nonconstant and meets }X\setminus\Delta .
\]
\end{lemma}

\begin{proof}
Use a product with the actual disks of Proposition~\ref{lfour:budget},
\[
                Q_i=(u,h_{n(i)}):\Delta_{R_i}\to Z\times X .
\]
For each fixed $R_i$ take $n(i)$ large enough that the disks
are defined past the boundary and
\[
 T_{h_{n(i)}}(\omega_X,R_i)=O(F_i),\qquad
                 \mathcal L_{h_{n(i)}}(R_i)=o(F_i).
\]
These choices are possible by \eqref{lfour:area}, length convergence,
boundedness of $d\lambda$, and the estimates for $f,\widehat f$.
Take the sum metric on the product. Its integrated area is
$O(F_i)$ and its integrated length is $o(F_i)$.

With $\omega$ the metric form on $Z$, for each fixed $i$
and continuous $\varphi$ on $Z\times X$ we have
\[
 \int_1^{R_i}\!\int_{\Delta_t}
     \varphi(u,h_n)\,u^*\omega\,\frac{dt}{t}
 \ \longrightarrow\
 \int_1^{R_i}\!\int_{\Delta_t}
     \varphi(u,Pu)\,u^*\omega\,\frac{dt}{t}
\]
by dominated convergence against the fixed first-coordinate area.
Include the first $i$ members of a countable uniformly dense
family of tests in the choice of $n(i)$, with errors less than
$F_i/i$. After extraction the normalized product averages
converge to a positive closed current $S$ satisfying
\[
        S\wedge\operatorname{pr}_1^*\omega
          =(\operatorname{Id},P)_*(T\wedge\omega).
\]
Thus the compact graph $K'=\{(z,P(z)):z\in K\}$ has positive
product trace. We need no equality of the second-coordinate
area with the area of its main component.

Apply Lemma~\ref{locjet:localize} with bundle $E\oplus TX$
on the product, using pullbacks from the factors. The resulting
entire pair $(u_\infty,h_\infty)$ meets $K'$ in positive area.
By the identity theorem it lies in the graph of $P$, so
$h_\infty=Pu_\infty$. The first coordinate is nonconstant
and meets $K$ in positive area, since $dP$ is bounded.
The local one-form equations of $u$ pass to $u_\infty$ by
pullback to the product.

Here we retain the disk reparametrizations in the proof of
Lemma~\ref{locjet:localize}. By the properties (i)--(iii)
following the main theorem of \cite{Duv}, the reparametrized
disks are eventually defined on each compact subset of $\C$
or $\C^*$ and have uniformly bounded area there. Their second
coordinates still omit $\Delta$ and satisfy the same local
area bounds. Use the source furnished by this reparametrization also when the limit extends to a rational curve. In particular, if an annular rescaling leaves a puncture we retain it. On $\C^*$ precompose with the exponential on each fixed compact disk.
Its image stays in a compact annulus and its multiplicity there
on this disk is bounded in terms of the disk. The exceptional
set of convergence pulls back to a closed discrete set.
Choosing one diagonal subsequence over increasing disks gives
the single sequence in the definition of $\mathcal G$.
This proves the assertion.
\end{proof}

\begin{theorem}\label{locjet:lower}
Consider the simultaneous limits $T_j$ of the lifts $f_j$
for $0\le j<m$ with the common normalization and radii of
Proposition~\ref{srf:spatial}.
Then for every proper algebraic subset $Y\subsetneq X_j$, we have
\begin{equation}\label{locjet:spatial}
         (T_j\wedge p_j^*\omega_X)(Y\setminus p_j^{-1}B)=0 .
\end{equation}
\end{theorem}
\begin{proof}
Put $\sigma_j=T_j\wedge p_j^*\omega_X$. Take the first level at which the conclusion fails and an irreducible counterexample $Y$. When $j>0$, by the common normalization we have
$(\pi_j)_*\sigma_j=\sigma_{j-1}$,
so that $Y$ dominates $X_{j-1}$ and is generically finite over it.
Its proper subvarieties all project to proper subsets and hence carry no $\sigma_j$ mass over $X\setminus B$. On its smooth \'{e}tale locus,
$TY\cap V_j$ is a line, and
\[
 dp_j(TY\cap V_j)=dp_{j-1}(S_j)=dp_j(V_j).
\]
In fact, $d\pi_j$ identifies $TY$ with the whole tangent space at the lower level, so the inverse image of $S_j$ in $TY$ is a line.
Testing with the squares of local annihilating forms and taking the limit, we see that the tangent matrix of $T_j$ takes values in $V_j$, so that
$\sigma_j$ vanishes on the set of all points satisfying $dp_j(V_j)=0$.

Choose a compact set $K\subset Y\setminus p_j^{-1}B$ of positive $\sigma_j$ mass (hence of positive trace measure); when $j>0$, take it in the locus determined above. Lemma~\ref{lfour:product}, with $Z=X_j$, $u=f_j$, $P=p_j$
and $E=V_j$, gives an entire curve in $Y$ tangent to $V_j$ whose intersection with $K$ has positive area. Its projection $g$ has nonzero derivative at some regular point over $K$ (when $j=0$ this property holds automatically). Since it meets $X\setminus B$ it belongs to $\mathcal G$ by that lemma. By successive differentiation we can recover this curve as $g_j$ near this point, and hence everywhere, which contradicts \eqref{locjet:min}.
\end{proof}

\begin{cor}\label{locjet:model}
Consider the simultaneous limits in Theorem~\ref{locjet:lower}.
On a smooth projective model $W$ of the first equation, let $p:W\to X_{m-1}$ and $q:W\to X$ be the corresponding projections.
If a closed positive current $T_W$ satisfies $p_*T_W=T_{m-1}$, then for every proper closed algebraic subset $A\subset W$, we have
\[
             (T_W\wedge q^*\omega_X)(A\setminus q^{-1}B)=0 .
\]
\end{cor}
\begin{proof}
Since $\dim W=\dim X_{m-1}$, the image $p(A)$ must be a proper subset.
Applying Theorem~\ref{locjet:lower} to $p(A)$ and using
$p_*(T_W\wedge q^*\omega_X)=T_{m-1}\wedge p_{m-1}^*\omega_X$ gives the assertion.
\end{proof}

\subsection{Extraction of a nonzero diffuse current}\label{srf:diffuse}

Use the model $w:W\to U$ in Proposition~\ref{srf:spatial} and denote its projection by $q:W\to X$. Let $U^\circ$ be the smooth free locus for the ordinary small charts where the field is nonzero and $w$ is an isomorphism over some neighborhood. Its complement has codimension at least two. In fact, the groups of these coordinate charts are all small groups, the line determined by the field is saturated, and $w$ is an isomorphism in codimension one of its normal target space.
Put $W^\circ=w^{-1}(U^\circ)$, and call the leaves on $W^\circ$ the \emph{ordinary leaves}.

On a smaller dense open set, namely the \emph{graph open set}, impose the graph conditions in \S\ref{srf:order}: on this open set, $W\to Z_0$ is locally an isomorphism, $Z_0$ is smooth and \'etale over $X_{m-1}$, and at the same time $dq$ is nonzero on this line. Let $G$ be the set obtained by removing $q^{-1}B_*$ from this open set. An ordinary leaf may leave $G$.

\begin{theorem}\label{srf:current}
The limit $T_W$ has a nonzero closed positive part $R_W$ which gives zero trace mass to every proper algebraic subset of $W$. Wherever the induced line field is regular, it is directed by this line field; on $W^\circ$, its transverse measure has no atoms and is invariant under the holonomy of the leaves.
\end{theorem}

We use the Skoda--El Mir extension theorem \cite{Skoda,ElMir}. A closed positive current on the complement of a closed analytic set extends by zero as a closed current if its mass is locally finite across the set. For the proof see Sibony \cite{Sib85} and Demailly \cite[Chapter III, \S2.A, pp.~138--140, Theorem~2.3]{Cadg}.

\begin{proof}[Proof of Theorem~\ref{srf:current}]
Proposition~\ref{lfour:budget} excludes support of $T_X$ on
$B_*$. This is where the approximations by disks avoiding
$\Delta$ enter the extraction.

Therefore, $\sigma=T_W\wedge q^*\omega_X$ has positive mass over
$X\setminus B_*$. By Corollary~\ref{locjet:model}, this part of the mass is concentrated on $G$ and gives no positive mass to any proper algebraic subset. Testing with the squares of annihilating forms, we see that wherever the line field is regular, $T_W$ is directed by this line field; thus on $G$, since $dq$ is nonzero on this line, its trace measure is equivalent to $\sigma$. Hence
$R_W=\mathbf1_G T_W$ is nonzero and diffuse. Since its mass is bounded above by the mass of $T_W$, trivial extension preserves closedness, which in turn gives holonomy invariance in flow boxes.

If there exists an atom of transverse mass $a>0$, then some local plaque must be contained in the
Lelong level set $\{\nu(R_W,\cdot)\ge a\}$; by Siu's theorem \cite{Siu} (see also \cite[Ch.~III, Corollary~8.5]{Cadg}) and projectivity, this level set is an algebraic set of dimension at most one. Its positive trace mass contradicts diffuseness.
\end{proof}

In particular, $G$ has full $R_W$ trace measure. On smaller open sets, we still keep the original transverse measure.

\section{Ordinary leaves and their universal coverings}\label{main:ordinary}

We restrict $R_W$ to $W^\circ$ and consider the leaf through a typical point of its trace measure. The conclusion we need is Corollary~\ref{iend:leaf}: the universal covering of this leaf is the plane, and even after a finite change of parameter, the puncture cannot be filled in analytically. The latter assertion enables us to use covering tubes without changing the leaf under consideration.

\subsection{Ordinary leaves, coverings and interchange of marks}\label{ptr:sec}

Consider a regular holomorphic foliation of dimension one on a second countable complex manifold $M^\circ$. By an \emph{ordinary leaf} we mean a maximal connected integral manifold endowed with the topology determined by continuation along plaques; by a \emph{transverse measure} we mean a measure locally finite on each transversal of a countable flow box atlas and invariant under the holonomy transformations of the foliation. Integrating the plaques with respect to this measure gives the Ruelle--Sullivan current \cite{RS}.

Conversely, every positive closed current directed by this regular line field arises in this way. In a product box, its tangent matrix has only the plaque component; by closedness, the distributional derivatives of the corresponding measure in both real directions along the plaques are zero, and thus the measure decomposes into the product of the Lebesgue area measure on the plaques and a transverse measure. On the overlaps, these transverse measures are compatible with one another under holonomy transformations. In what follows we use completed measures and Borel representatives. A transverse null set is disjoint from almost every leaf, since its images under countably many local plaque chains are all null sets; here we are concerned with null sets of plaque labels, whereas a set of trace measure zero may still meet every leaf.

For the principle of interchanging two marks when the Riemannian area measure is taken on each leaf, see the mass transport principle of Ab\'ert and Biringer \cite[Theorem~1.7]{AB}. We need two variants of it: one allows point masses, and the other retains the homotopy classes of paths.

\begin{lemma}\label{ptr:lift}
On all ordinary leaves, when integrating over ordered pairs of points on the same leaf (each pair counted only once), one can interchange the endpoints. In a flow box, the measure used is the product of two plaque measures and one transverse measure. The plaque measures can be any two Borel kernels of locally finite positive measures compatible on the overlaps, and they are interchanged together with the marks.

The union of all leaves whose universal covering is $\C$ is a Borel set. For any Borel choice of nonzero tangent vectors $e(p)$, the normalized covering $y_p:\C\to M^\circ$ (satisfying $y_p(0)=p$, $y_p'(0)=e(p)$) is a Borel function of $p$ in the compact-open topology. On these leaves, one can also count all homotopy classes of paths relative to the endpoints, reversing the paths when interchanging the endpoints.
\end{lemma}

\begin{proof}
Take a countable atlas in which all plaques are simply connected, and take countably many overlaps so as to specify a single holonomy map for each finite chain. The pairs of points represented by a chain form the product of the Borel graph of its holonomy map and two plaque disks. Assign each pair of points to the first chain representing it. On each piece, the two plaque measures can be interchanged by Tonelli's theorem, while the holonomy transformation leaves the transverse measure invariant. Reversing the pieces gives a partition of all pairs of points.

Equip $M^\circ$ with a complete Hermitian metric (for example, by adding the square of the differential of some smooth proper exhaustion function and the corresponding term in the complex conjugate direction). The restriction of this metric to each leaf is complete, since any tail of finite length converges in $M^\circ$ and thus eventually lies in some plaque.

The space of all holomorphic maps $\C\to M^\circ$ (including constant maps) is a standard Borel space in the compact-open topology, since it is closed in the Polish space of continuous maps endowed with the topology of locally uniform convergence. For a nowhere zero Borel tangent vector field $e$, consider the entire immersions having the given initial data, tangent to the foliation and complete in the pullback metric. Using a countable exhaustion by disks, we see from the local convergence of derivatives that the initial data, the immersion condition and the tangency condition are all Borel conditions. Completeness is also a Borel condition: in fact, completeness means that the distances from the origin to the circles of integral radii tend to infinity, and by uniform comparison of the metrics before the first exit, each such distance varies continuously with the immersion. By lifting paths of finite length, we see that such a local isometry must be a covering of the leaf in which it lies; conversely, the pullback metric of a covering must be complete. Affine changes of parameter give uniqueness, so applying the Lusin--Souslin theorem \cite[Corollary~15.2]{Kechris} to the projection taking the initial point gives the above two measurability assertions.

For the path classes, sum over $z\in y_p^{-1}(q)$ and represent each class by the image of $[0,z]$. Consider the rational closed disks on which $y_p$ is injective: for each $n$, taking the minimum of the distances between the image points over pairs of points at distance at least $1/n$, we see that this criterion is a Borel condition. On each such Borel piece, apply the Lusin--Souslin theorem to $(p,z)\mapsto(p,y_p(z))$. By the immersion condition, after removing repetitions, the inverse maps enumerate all lifts. Taking in order the first admissible rational partition and flow boxes containing the images of the respective closed subarcs, we obtain a representative chain in a measurable way.

Integrating this sum with respect to the second plaque measure gives the lift of this measure given by the covering charts. Interchange the endpoints as above. When $\lambda y_p'(z)=e(q)$, we have $y_q(\zeta)=y_p(z+\lambda\zeta)$, so path reversal gives a bijection between the summands by the Borel involution $(p,z)\mapsto(q,-z/\lambda)$. This proves the formula for nonnegative or absolutely integrable integrands.
\end{proof}

\subsection{Interpolation and the cost of the time form}\label{clock:section}

An estimate for the time form will give the sign inequality for the degree in one direction in Theorem~\ref{pclk:main}; the same interpolation method will also be used in \S\ref{iend:sec} to exclude analytic ends.

Cover $U$ by finitely many compact pieces in the small algebraic charts of \S\ref{quo:sec}. On some affine neighborhood of each compact piece take a primitive algebraic frame $V$, and denote its coefficient ideal by $I$ and its reduced zero set by $S$. All strata are algebraic in this chart. Fix a projective embedding of $Z_0$ with hyperplane bundle $H_0$ and restrict all homogeneous polynomials of degree $k$ to $Z_0$. The resulting vector space has dimension $\asymp k^d$, where here $d=\dim Z_0=m+1$. We call its nonzero elements test sections. They remain nonzero on pullback since each chart dominates $Z_0$. On $W$, we measure degrees by the pullback $H$ of $H_0$. Rescale the norms of the fixed tuples of generators so that they are at most one on the respective compact pieces.

For a local lift $y(t)$ of a covering map into an ordinary leaf, write $y'=\rho V(y)$, so that the time form of $V$ pulls back to $\rho\,dt$. Using a smooth metric on some Cartier power of $-K$ on the coarse moduli space, compute the norm of the coefficient $\rho$ in the tangent line bundle; on a fixed compact piece, the norm thus obtained is comparable to $|\rho|$. We shall use the estimate
\begin{equation}\label{clock:log}
 \log^+\|\rho\|\le C_\epsilon\log\left(2+\sum_{h,j}
                |h_j'/h_j|\right)+\sum_\nu c_\nu u_\nu ,
 \quad c_\nu\ge0,\qquad \sum_\nu c_\nu k_\nu<\epsilon ,
\end{equation}
where $u_\nu=-\log\|\sigma_\nu\|$ is the proximity of some test section of degree $k_\nu$, and $h_j$ are the various branches of finitely many functions algebraic over $\C(W)$. This inequality holds at almost every point of each Zariski dense ordinary plane, and all test sections can be fixed in advance before choosing the plane.

Distribute $\epsilon$ among the compact pieces. For each rational function on a chart algebraic over $\C(W)$ involved below, include all its branches. The exceptional algebraic sets meet a dense plane only discretely.

\subsubsection*{Rational approximation of the slow graph}

An invariant graph eliminates at least one normal coordinate, which makes the number of conditions needed for vanishing to order $M$ small enough so that test sections of degree $o(M)$ can be used.

\begin{lemma}\label{clock:graph}
Let $Z\subset S$ be irreducible of dimension $q$. Denote by $p_0\ge1$ the total multiplicity of the nonzero eigenvalues at a general point of $Z$, and write $l=d-q-p_0$. For each sufficiently large $M$, there exist a rational column vector $F$ of length $p_0$, a rational invertible matrix $A_*$ and a nonzero test section $\sigma_M\in H^0(Z_0,k_M H_0)$ (where $k_M=O(M^{(d-p_0)/d})$), such that on some open set meeting $Z$ we have
\[
     F\in I_Z,\qquad VF=A_*F+O(I_Z^M),\qquad
              \sigma_M\in (F)+I_Z^M .
\]
Here the frames of the bundle and the field are both rational and regular on this open set; the constant implicit in the degree bound is independent of $M$, while the open set may shrink with $M$.
\end{lemma}

\begin{proof}
At the generic point of $Z$ take rational \'etale coordinates $(x,u,b)$, where $b$ are coordinates on $Z$, and $x,u$ are two groups of generators of $I_Z$ of lengths $p_0,l$ respectively. Over $\C(Z)$ decompose the normal derivative into an invertible part and a nilpotent part, and triangularize the latter. Thus in the completion $\C(Z)[[x,u]]$ we obtain
\[
 Vx=A(b)x+O((x,u)^2),\quad Vu=N(b)u+O((x,u)^2),\quad Vb=O(x,u),
\]
where $A$ is invertible and $N$ is strictly upper triangular. Here, by lifting a primitive element at a simple root, we can embed the residue field $\C(Z)$ over $\C(b)$ into this completion. By separability, the partial derivatives with respect to $x,u$ are all zero on this coefficient field; hence applying the commuting coordinate derivatives and then restricting to $Z$, and dividing by the corresponding factorials in the usual way, gives the Taylor coefficients.

Assign to $x,u_i,b$ the weights $w=l+1,w+i,0$ respectively. By triangularity and $2w>w+l$, $D=V-(Ax)\cdot\partial_x$ strictly raises the weight. Starting from zero, make the following iteration to solve the invariance equation for $x=H(u,b)$:
\[
             H\longmapsto A^{-1}[D(H-x)]_{x=H}.
\]
Since $Dx$ contains no linear terms, this iteration preserves $H=O(u^2)$ and is a contraction in the sense of weights: a change of weight $\ge n$ affects $DH$ only in the part of weight $>n$, and replacing $x$ by this change in a term of weight $>w$ raises the weight by at least $n-w$. Hence the limit satisfies $[V(x-H)]_{x=H}=0$. The kernel of substitution of $x=H$ is generated by the components of $x-H$, so this kernel is $V$-stable.

Shrink the affine \'etale chart so that $A^{-1}$ on $Z$ and the coordinate derivations on both charts are regular. Filter the coordinate rings by degree in fixed generators. By the product rule, each differentiation increases the degree by $O(1)$; hence the Taylor coefficients of order $j$ of the field and of the affine expressions of the projective coordinates have degree $O(j+1)$ after restriction. Thus a term in $A^{-1}D$ raising the weight by $h\ge1$ costs at most $Ch$ in degree---this also includes any differentiation with respect to $b$, since the normal order of its coefficient is at most $h+w+l$. It follows that the coefficients of weight $n$ of $H$ have degree at most $C(n-w)$. In fact, this estimate holds for $x$, still holds after applying $A^{-1}D$, and is also preserved after substitution, since each replacement of $x$ by a term of weight $j$ costs at most $C(j-w)$.

Modulo $I_Z^M$, choose rational representatives regular at the generic point for $x-H$ and for the matrix expressing $V(x-H)$ in terms of $(x-H)$ respectively. This is possible since the local ring there and its completion have the same quotient modulo $I_Z^M$. Since $V$ preserves $I_Z^M$ and the matrix restricts to $A$, this gives $F,A_*$.

Trivialize by a projective coordinate nonzero at the generic point. On the graph, a test section of degree $k$ has altogether $O(M^l)$ coefficients of order $<M$ in $u$; applying the above estimates to a product of $k$ coordinate ratios, we see that each coefficient has degree $O(k+M)$. By the affine Hilbert estimate, when $k\le M$, requiring them to vanish gives $O(M^l(1+k+M)^q)=O(M^{d-p_0})$ conditions. Since the space of test sections has dimension $\asymp k^d$, taking $k_M=\lceil C_0 M^{(d-p_0)/d}\rceil$ for a sufficiently large fixed constant $C_0$ gives $\sigma_M\ne0$. This also covers the case $p_0=d$, where only the constant term on the graph is required to vanish. In the complete local ring, vanishing modulo $(u)^M$ after substitution means membership in $(x-H)+(x,u)^M$; reduction modulo $I_Z^M$ descends this membership to the local ring and thus to some open set meeting $Z$.
\end{proof}

\subsubsection*{Descent to smaller strata}

With the rescaled norms write $w_Z=\|I_Z\|$ and $v_Z=-\log w_Z$, and use similar notation for sections and the coefficient ideal $I$. For the rational data given by Lemma~\ref{clock:graph} on the affine chart, choose a regular function nonzero at the generic point of $Z$ such that its divisor $D_0$ contains the complement of the open set in that lemma, and denote its norm and proximity by $w_0,v_0$ respectively. On the fixed compact piece, there exist constants $a,C$ depending on the chosen data such that
\begin{align}
 \|\sigma_M\|&\le Cw_0^{-a}\big(|F|+w_Z^M\big),\label{clock:clear}\\*
 |F|&\le Cw_0^{-a}\big(\|a_{\mathcal F}(dF)\|+w_Z^M\big).
 \label{clock:clear2}
\end{align}
Here $a_{\mathcal F}(dF)$ is the derivative along the field, and its norm is computed with the smooth dual metric of the field. In fact, apply $A_*^{-1}$ to the equation for $VF$ in Lemma~\ref{clock:graph}, and in the resulting identity and the inclusion for $\sigma_M$, multiply by powers of the defining equation of $D_0$ to clear the denominators; the resulting regular coefficients are bounded on finitely many smaller compact charts.

\paragraph{The logarithm of time.}
Denote by $L$ the logarithmic derivative term in \eqref{clock:log} with the constant factor removed. Adding functions to the list of functions can only make $D=(\log^+\|\rho\|-L)_+$ nonincreasing. Including in the list the bounded algebraic coordinates $h$ on the smaller regions, we obtain $|y'|\le Ce^L$ from the estimate $|(h\circ y)'|\le |h\circ y|e^L$. Since in the chart $|y'|\asymp \|\rho\|\cdot\|I\|$, it follows that $D\le v_I+O(1)$.

For each irreducible $Z\subset S$, we control $D_Z=\min(D,v_Z)$ by a sum of proximities of test sections of arbitrarily small weighted total degree plus a constant. Rescale all test sections so that their norms are at most one on $W$, and include the nonzero components of $F$ in the list for $L$. If $|F|\le2Cw_0^{-a}w_Z^M$, then by \eqref{clock:clear} we get $Mv_Z\le v_{\sigma_M}+2av_0+O(1)$; otherwise, multiplying \eqref{clock:clear2} by $\|\rho\|$ and using $y'=\rho V(y)$, we get $\|\rho\||F|\le C'w_0^{-a}e^L|F|$. In both cases we have $D_Z\le v_{\sigma_M}/M+C_Mv_0+O(1)$, where $C_M\ge1$. This estimate still holds after replacing $v_0$ by $\min(D_Z,v_0)$, since this replacement changes the right hand side only where $C_M D_Z\ge D_Z$.

For the irreducible components $Z'$ of $Z\cap D_0$, by the Nullstellensatz, some power of $\prod_{Z'}I_{Z'}$ is contained in $I_Z+I_{D_0}$. Hence we have $\min(v_Z,v_0)\le C\sum_{Z'}v_{Z'}+O(1)$, and truncating at $D$ gives
\[
       D_Z\le M^{-1}v_{\sigma_M}+C'_M\sum_{Z'}D_{Z'}+O(1).
\]
By Lemma~\ref{clock:graph}, first choose $M$ so that the share taken by $k_M/M$ is less than half of the allowance. Each $Z'$ has smaller dimension. After taking into account the effect of $C'_M$, distribute the remaining allowance among the components and apply induction (take the empty sum in dimension zero). Finally, applying the same ideal argument to the components of $S$, we get $v_I\le C\sum_Z v_Z+O(1)$; truncating again at $D$ and absorbing the constants into $L\ge\log 2$ gives \eqref{clock:log}.

\subsection{Exclusion of analytic ends on ordinary leaves}\label{iend:sec}

\begin{prop}\label{iend:main}
For almost every ordinary leaf of $R_W$, there is no nonconstant holomorphic disk in $W$ with center in $W\setminus W^\circ$ and with the image of the punctured disk contained in this leaf. The same conclusion holds on $U$.
\end{prop}

\begin{proof}
We work on $U$. Since $W^\circ=w^{-1}(U^\circ)$ and $w$ is an isomorphism there, the projection maps any disk in the assertion on $W$ to a disk $\gamma$ on $U$ satisfying the same conditions.
From a fixed set of local generators of the ideal of $U\setminus U^\circ$, choose $u$ satisfying $u\circ\gamma\not\equiv0$.
Make a reparametrization such that $u\circ\gamma=t^b$, where $b\ge1$.
By making a power change of degree $n$ not exceeding the maximal order $n_0$ of the chart groups, we can eliminate the monodromy on the open set of free action. We thus obtain a lift $y$ into a small chart, which extends by finiteness. Pulling back $u$, we see that the least order $e$ of the nonzero coordinate increments satisfies $e\le nb$. In a flow box, a connected part of the punctured disk lies in the same plaque, since its transverse coordinate is continuous and takes values only among the countably many labels of this leaf.
Therefore $y'=\rho V(y)$. Dividing a coordinate derivative by the corresponding coefficient of the field, we obtain a meromorphic $\rho$. At a regular center, it is holomorphic, while at a zero of the field it must have a pole, for otherwise by the uniqueness of the solution of the initial value problem, $y$ would be constant.

\paragraph{Interpolation.}
For fixed $b$ and any $\epsilon>0$, we construct finitely many test sections $\sigma_i$ of degrees $k_i$ and thresholds $M_i>0$ such that
\begin{equation}\label{iend:budget}
 \sum_i k_i/M_i<\epsilon,\qquad
 \text{every $\gamma$ satisfies }\ord_0(\sigma_i\circ\gamma)\ge M_i
 \text{ for some }i .
\end{equation}
The same set of test sections and thresholds applies to all germs with these fixed data.
It is precisely this pointwise estimate that is used in Lemma~\ref{tube:polar}, and it does not depend on the transverse measure argument below.
The composition is made through $Z_0$; when the order upstairs is $M$, the order downstairs is at least $M/n_0$. Take the algebraic inverse images of the deleted subset in the affine charts as the initial sets of centers. On each irreducible component, it suffices to attain order $M$ on a dense open set at a degree cost of $o(M)$, where this open set may depend on $M$. We use half of the budget on this open set, distribute the remaining budget among the irreducible components of its closed complement, and induct on the dimension; the degrees in the subsequent steps may be chosen after the preceding exceptional sets are determined. For fixed $b$, by $e\le n_0b$, there are only finitely many choices of charts and orders.

Let $q$ be the dimension of the stratum, and $d=\dim U$. For poles of order at least two, apply Lemma~\ref{clock:graph}: if the least order of $F\circ y$ is $l<M$, then $A_*F$ has the same order along $y$, whereas $\rho^{-1}(F\circ y)'$ has higher order, which contradicts the field equation of the stratum $Z$ modulo $I_Z^M$. Thus the test sections given by this lemma apply.

For the remaining cases, take $k=\lceil M^{1-1/(2d)}\rceil$.
There are then $\asymp k^d$ linearly independent test sections of degree $k$. At regular centers, $q\le d-2$, and each germ goes along the unique flow line.
In an affine frame, by the product rule, the first $M$ coefficients $V^j\sigma/j!$ of the flow have degrees $O(k+M)$ in the fixed ring generators.
Requiring these coefficients to vanish gives altogether $O(M(k+M)^q)=o(k^d)$ linear conditions.

\paragraph{Simple poles.}
The leading term gives an eigenvalue $\lambda\ne0$ of $DV_p$ at $p=y(0)$, and the residue $e/\lambda$ of $\rho\,dt$. Put $\mu=\lambda/e$ and write $\mu\rho\,dt=dt/t+dH$, where $H$ is a holomorphic germ satisfying $H(0)=0$. The change of parameter $t\mapsto t\exp H(t)$ eliminates the regular part and keeps all orders of vanishing unchanged. This computation does not change the original marked disks used in the measure argument. In rational \'etale coordinates,
\[
 \mu t y'=V(y),\qquad
 y=p+\sum_{j\ge e}v_jt^j .
\]
Work on an integral affine splitting cover of a smooth open set of this stratum, which is finite \'etale over this open set, and denote its coordinate ring by $A$. Treat each choice of the eigenvalue separately. For $1\le j<e$, put $v_j=0$.
For $j\ge e$, the recurrence relation is
\[
 L_jv_j=[t^j]\left(V(p+\xi)-DV_p\,\xi\right),\qquad
 L_j=j\mu\Id-DV_p,\quad \xi=\sum_{e\le i<j}v_it^i.
\]
The right hand side has no terms of degree less than two in $\xi$.
At the finitely many orders at which the matrix is generically singular, take a rational right inverse on its image and extend it linearly, introduce at the same time independent kernel parameters $c_\nu$ of weight $w_\nu=j$, and record the equations requiring the right hand side to belong to the image.
At the remaining orders, divide the adjugate matrix by $D_j=\det L_j$.
There are at most $d$ generic resonance indices, since over the function field of the cover, $\det(j\mu\Id-DV_p)$ has degree $d$ in $j$. Shrink the stratum so that all choices up to the last generic resonance order are regular and the matrices at those finitely many generic resonance orders have constant rank, and fix the resulting affine ring $A$ on the finite cover. For each truncation at $M$, clear the remaining denominators in the same ring, and exclude the zero sets of these denominators only for orders below $M$. By finiteness and dimension, the image of each such zero set in the stratum is a proper closed subset.
Thus the open set for specialization may vary with $M$, while the degree filtration used below remains fixed.

Each $v_j$ and each compatibility equation are homogeneous of weight $j$ in $c$. The number $h$ of parameters does not exceed the total multiplicity of the nonzero eigenvalues; moreover, since $DV_p$ vanishes on the tangent space of the stratum, we have $q+h\le d$.

If $q+h=d$, then there is at least one nonzero compatibility equation $P\in A[c]$. Otherwise, the bases of the kernels of weights $w_\nu$ exhaust all the nonzero eigenvalues: in fact, each nonzero eigenvalue is of the form $j\mu$ (where $j\ge e$), and its geometric multiplicity equals its algebraic multiplicity.
The resulting characteristic polynomial identity still holds on the open set where $\mu\ne0$, hence no other resonance occurs there.
Since the ordinary degree of the coefficient of order $j$ is at least $j/\max w_\nu$, we can regard the series as a formal series in $c$ and evaluate it at $t=1$. In this way we obtain near a general center a formal map $Y(p,c)$ satisfying $Y(p,0)=p$ and
\[
          V(Y)=\mu(p)\sum_\nu w_\nu c_\nu\partial_{c_\nu}Y .
\]
The coefficients of its linear terms in $c$ are precisely the chosen eigenvectors, which are linearly independent and span a complement to the tangent space of the set of centers, hence it is a formal change of coordinates. Dividing the weights by their greatest common divisor, we obtain the formal radial case in Lemma~\ref{srf:radial}, which contradicts \eqref{quo:zero}.

\paragraph{Counting the coefficients.}
When $q+h<d$, take the ring $A[c]$, and in the case of equality use $A[c]/(P)$, of dimension at most $d-1$. Evaluate the test sections along the truncated series retaining only the orders $<M$. A common denominator for the nonsingular orders is
\[
                   \prod_{e\le j<M}D_j^{\lfloor M/j\rfloor},
\]
where the generically singular indices are omitted. After clearing this common denominator, the degrees of all coefficients in the fixed generators are $O(k+M\log(2M))$.
In fact, the degrees of the matrix numerators and $D_j$ are uniformly bounded in $j$, and by the affine derivative bound in Lemma~\ref{clock:graph}, the Taylor coefficients of order $l$ of the field and of the projective coordinates all have degrees $O(l+1)$. In each term after expansion, each nonlinear substitution splits the order into at least two positive orders.
The occurrences of the inverse matrix of the same order $j$ belong to mutually disjoint subtrees, hence there are at most $\lfloor M/j\rfloor$ occurrences. Including the outermost product of $k$ coordinates, the sum of the numbers of children of all nodes is $O(k+M)$.
This proves the degree bound.

Put $t=1$ in the truncated expression after clearing the denominators, and require its image in the chosen ring to be zero. Since the common denominator has weight zero, the coefficient of $t^j$ is homogeneous of weight $j$ in $c$; if there is a relation $P$, it is also homogeneous. Thus this single condition in the graded ring forces each coefficient to vanish separately. By the affine Hilbert bound, the dimension of the corresponding filtered part is $O((M\log(2M))^{d-1})=o(k^d)$, hence there is a nonzero test section in the kernel. For actual germs on the chosen open set, all compatibility equations are satisfied and the common denominator is nonzero, so the order obtained after specialization is at least $M$. This proves \eqref{iend:budget}.

\paragraph{Transverse measure.}
Fix a chart, $u,b$ and rational numbers $r,a>0$ satisfying $a<r^b$.
For each normalized disk $\gamma:D_r\to U$, mark it at the parameter $a^{1/b}$ so that the marked point lies on a transversal in $\{u=a\}$ with measure $\nu$.
Countably many choices suffice to cover all germs: in fact, we can shrink the source domain and choose countably many transversal patches in the region of the smooth part of $\{u=a\}$ transverse to the field.
We check the position of the center, the identity $u\circ\gamma=t^b$, the inclusion of the image away from zero in $U^\circ$ and the tangency there. By means of a countable exhaustion by compact annuli avoiding zero, these requirements are all Borel conditions in the space endowed with the compact-open topology. By tangency, the connected punctured disk lies in the same leaf; further by $u\circ\gamma=t^b$, taking the local inverse along the leaf at any $t\ne0$ determines the whole disk. Thus by the Lusin--Souslin theorem we obtain a Borel set $A_0$ of marked points and a Borel measurable family of disks $\gamma_p$.
Put $D_r^*=D_r\setminus\{0\}$. Then under the evaluation map on $A_0\times D_r^*$, each $q$ has at most $b$ inverse images, with at most one inverse image corresponding to each root of $t^b=u(q)$. For the change of variables, as in Lemma~\ref{ptr:lift}, partition $A_0\times D_r^*$ according to countably many chains of plaques from the marked point to the terminal flow box, choosing each time the first admissible chain.
Subdivide further so that the map $t\mapsto t^b$ is injective on each piece.
On each piece, the holonomy map sends the initial labels injectively to the terminal labels and preserves their measure; the terminal plaque coordinate has nonzero derivative with respect to $t$ and is injective for each fixed label.
Thus the change of variables counts each inverse image exactly once.
Using $U^\circ\simeq W^\circ$, for every nonnegative Borel $(1,1)$-form $\Omega$ on $W$, we have
\[
     \int_{A_0}\int_{D_r^*}\gamma_p^*\Omega\,d\nu(p)
                  \le b\int_W\Omega\wedge R_W.
\]
In particular, since the divisor of the test section $\sigma$ has trace measure zero, this section vanishes identically only on a family of disks of measure zero.

For a test section of degree $k$, take the semipositive form
$\Omega=\ddc\tfrac12\log(\|\sigma\|^2+s^2)+k\omega_H$,
where $s>0$ and $\omega_H$ is the projective curvature.
Its pairing is $kR_W\cdot H$. Through $Z_0$ we see that each pullback is smooth at zero, hence for $s>0$, removing zero loses no mass.
By local $L^1$ convergence and the Poincar\'e--Lelong formula, as $s\downarrow0$, these positive measures almost surely converge on the \emph{whole} disk to the zero divisor. Thus, taking a continuous cutoff function with support contained in $D_r$, with values between zero and one and identically one near zero, we can bound the order at the center from above by the lower limit of the integrals on the punctured disk. By Fatou's lemma, the integral of this order does not exceed $bkR_W\cdot H$.
Summing in \eqref{iend:budget} with weights $1/M_i$, we obtain $\nu(A_0)\le b(R_W\cdot H)\epsilon$. Let $\epsilon\downarrow0$, and then saturate the countable union under holonomy.
\end{proof}

\begin{prop}\label{log:select}
Every measurable saturated family of ordinary leaves of
positive $R_W$ trace contains a leaf admitting a nonconstant
entire map $\gamma$ into that leaf, Zariski dense in $W$,
such that $q\gamma\in\mathcal G$ is Zariski dense in $X$.
\end{prop}
\begin{proof}
After removing the exceptional family of Proposition~\ref{iend:main},
use inner regularity to choose a compact subset of positive
$R_W$ trace in the given family and in $G$. This compact set
has positive $T_W$ trace as well. Apply Lemma~\ref{lfour:product}
to $Z=W$, $P=q$, $u=g$ and $E=TW$. The first coordinate
$\gamma$ is tangent to the field on $W^\circ$ by the local
annihilating forms. At a regular point over the selected
compact set its projection has nonzero derivative, since
$dq$ is nonzero on the field line there. Its projection
therefore belongs to $\mathcal G$ and meets $X\setminus B_*$,
so it is Zariski dense by the finiteness assertion of Theorem~\ref{log:finite}.
On the graph open the tower projections are its derivative
lifts, hence so everywhere by continuation. By minimality of
$m$ its lift to $X_{m-1}$ is dense, and equality of dimensions
gives density of $\gamma$ in $W$.

Off the discrete inverse image of $W\setminus W^\circ$ the
connected source lies in a single ordinary leaf by tangency
and uniqueness. This leaf belongs to the chosen family since
it meets the compact set. Any excluded parameter would give
an analytic end, contrary to the choice of the set. Thus
$\gamma$ maps holomorphically to that leaf in its intrinsic
topology, as seen in the flow boxes.
\end{proof}

\begin{cor}\label{iend:leaf}
Almost every ordinary leaf has $\C$ as its universal cover, is Zariski dense in both $W$ and $X$, and has no analytic end as above even after a finite change of the disk parameter.
\end{cor}
\begin{proof}
By Lemma~\ref{ptr:lift} the union of leaves without
plane universal cover is measurable. If this family had
positive trace, Proposition~\ref{log:select} would give a
leaf in it receiving a nonconstant entire map dense in $W$.
The leaf cannot be compact since its image would be a compact
analytic curve in the projective manifold $W$. The map lifts
to its universal cover, which cannot be the disk by Liouville's
theorem. Uniformization gives a contradiction.

On leaves with plane cover the failure of Zariski density
in $W$ is also a measurable saturated condition. Indeed fix a
projective embedding and, in each degree, a basis of the
restrictions of homogeneous forms to $W$. A nonzero linear
combination vanishes along the leaf exactly when evaluations
at all parameters in $\Q+i\Q$ on its normalized covering plane
fail to span the full dual space. This is a countable rank
test, using local frames to evaluate the sections. It is
measurable by Lemma~\ref{ptr:lift}. Taking the union over the
degrees detects failure of density. Proposition~\ref{log:select}
again rules out positive trace. Density in $X$ follows by
dominance. The assertion about analytic ends follows from
Proposition~\ref{iend:main}. This argument requires only
one qualified entire map in each positive family and makes
no assumption that the spatial projection of an arbitrary
plane uniformization belongs to $\mathcal G$.
\end{proof}

\paragraph{Averages on the covers.}
On each covering plane take a lift of the marked point as center, and its affine parameter is uniquely determined up to a similarity. Pull back the measures and functions on the plaques to the plane, counting all inverse images. When changing the marked point, use the path classes in Lemma~\ref{ptr:lift}, while the initial marked point is still distributed according to the measure on the original plaque.

\proofpart{Geometry of typical leaves}

\section{Integration on the covering planes}\label{main:averages}

On the universal cover there is no naturally chosen unit of length.
We first prove two averaging results independent of this choice.
The ratio theorem will turn the estimates on the individual planes into degrees on an arbitrary measurable union of leaves.
Then we explain how to compute these degrees on $W$ and in the finite charts of $U$.

\subsection{A maximal inequality without choosing an affine scale}\label{amax:sec}

Consider a measured lamination whose leaves are all covered by the complex plane.
Take a countable atlas with a holonomy invariant transverse measure and measurable affine coordinates on the covering planes.
The intrinsic measure $\lambda$ on the planes is measurable, is locally finite on almost every plane, and satisfies the change of variables formula under similarities.
Denote by $\mathfrak m_\lambda$ its integral on the original plaques with respect to the transverse measure.
If a leaf has periods, the disk integrals count all lifts, and the interchange of marked points also counts all path classes, as stated in Lemma~\ref{ptr:lift}.

By a \emph{transported probability lift} we mean the measured lamination obtained by attaching to each marked point $p$ a parameter with probability law $\rho_p$ varying measurably with the marked point.
We use a countable system of measurable parallel trivializations. Transport along a plaque chain is a measurable isomorphism of the parameter fibers depending only on the leafwise homotopy class of the path with fixed endpoints. Constant paths give the identity, and concatenation and reversal give composition and inversion, respectively.
For each plaque chain $\gamma$ from $p$ to $q$, outside a transverse null set, the transport map $T_\gamma$ is required to satisfy $(T_\gamma)_*\rho_p=\rho_q$.
We choose versions constant in the parallel coordinates of each plaque.
We can thus discard at the same time the exceptional labels of the countably many overlap maps and their images under holonomy.
If $\tau$ is the transverse measure of the base space, then on the transversal with parameter $a$, the lifted transverse measure is $d\tau(p)\,d\rho_p(a)$.
It is invariant under the lifted holonomy, including the holonomy along closed paths.

On the planes fix a smooth positive speed $v$ measurable in the marked point such that $v|dz|$ is intrinsic.
An immersion into a smooth model gives such a speed.
The unit of length $1/v(p)$ may vary with the marked point.

For the ratio maximal inequality for nonsingular group actions, see Hochman \cite{Hochman}.
Here there is no fixed affine unit of length among the leaves.
At each marked point we shall integrate on a single annulus using the unit at this point.

\begin{theorem}\label{amax:main}
Let $\lambda,\nu$ be two intrinsic positive measures of finite total plaque mass. At points in the support of the denominator measure, put
\[
        M_{\nu,\lambda}(p)=\sup_{r>0}
                 \frac{\nu(D(p,r))}{\lambda(D(p,r))}.
\]
Then there exists an absolute constant $C$ such that
\begin{equation}\label{amax:weak}
  \mathfrak m_\lambda\{M_{\nu,\lambda}>s\}
              \le\frac C s\,\mathfrak m_\nu(\text{all marks})
                       \qquad(s>0).
\end{equation}
In particular, for almost every marked point with respect to $\lambda$, all disks centered at this point satisfy
$\nu(D(p,r))\le C_p\lambda(D(p,r))$.
The same estimate holds also for each fixed transported probability lift, where the total plaque masses are computed on this lift.
\end{theorem}

\begin{proof}
We use open disks.
By continuity from below, in taking the supremum we need only consider radii rational in the unit $1/v(p)$, and this supremum is measurable.
For $K=2,3,\ldots$, let $E_K$ be the set of marked points in the support of $\lambda$ satisfying the following condition. There exists a disk $D=D(p,r)$ satisfying
$\nu(D)>s\lambda(D)$ and
\[
        rv(p)<K,\qquad K^{-1}<v(y)/v(p)<K
                              \quad(y\in\overline D).
\]
Since the inequalities are strict and the speed is continuous, the above countable test applies as well.
On the support of $\lambda$, these events increase to $\{M_{\nu,\lambda}>s\}$.

Fix a lift of a second marked point $q$.
On its covering plane, consider the centers $p\in E_K$ satisfying
\[
                  K^2<v(p)|p-q|<K^3.
\]
Since $r/|p-q|<1/K$, on each witnessing disk the ratio of $|y-q|$ to $|p-q|$ lies between one half and two, so that $1<v(y)|y-q|<K^5$.
We claim that
\begin{equation}\label{amax:plane}
 \int_{\substack{p\in E_K\\ K^2<v(p)|p-q|<K^3}}
                 \frac{d\lambda(p)}{|p-q|^2}
 \le \frac C s\int_{1<v(y)|y-q|<K^5}
                  \frac{d\nu(y)}{|y-q|^2}.
\end{equation}
In fact, first restrict the centers to a bounded region and require that in some fixed affine coordinate on this plane there be a witnessing disk with radius taken from a finite list of rational numbers.
By approximating the radii from below we see that, as the bound increases and the list is enlarged, these sets exhaust all the above centers.
In decreasing order of radii, for each radius choose disks successively at the centers not yet covered until there are no more such centers for this radius.
By the packing estimate, only finitely many disks are chosen.
The distance between the centers of any two chosen disks is at least the larger of the two radii.
Thus at any common point the angle between the rays from this point to the two centers is at least $\pi/3$. If the point itself is a center, it cannot be contained in any other disk.
Combining this bounded overlap with the comparison of the kernels, summing the inequalities on the disks and taking an exhaustion, we get \eqref{amax:plane}.
From plane to plane, only the measurability of the integrals is needed.

Integrate in $q$ with respect to $v(q)^2dA_q$ and the transverse measure, dividing both kernels by $v(q)^2$ at the same time to make them intrinsic.
After interchanging the marked points by Lemma~\ref{ptr:lift}, the integration in $q$ runs over the whole covering plane.
Computing in polar coordinates, the integral on the left is $2\pi\log K$ and the integral on the right is $10\pi\log K$.
Cancel the common factor and let $K\to\infty$.
On a transported probability lift, by equivariance, in interchanging the marked points we use the same lifted transverse measure at the two ends of each plaque chain.
\end{proof}

\paragraph{Recurrence.}
Here and on the transported lifts, denote by $L_p$ the leaf through $p$ or its covering plane, and accordingly always count a marked point only once or count all its lifts.
Let $\lambda,\omega$ be intrinsic positive measures of finite total plaque mass, and suppose that $\lambda(L_p)=\infty$ for almost every leaf with respect to the transverse measure.
If a measurable set $E$ has finite $\omega$-mass on almost every $L_p$ with respect to the transverse measure, then it is a $\mathfrak m_\omega$-null set.
In fact, for
$E_j=E\cap\{p:\omega(E\cap L_p)\le j\}$,
by Lemma~\ref{ptr:lift} we get
\[
 \int_{E_j}\lambda(L_p)\,d\mathfrak m_\omega(p)
 =\int\omega(E_j\cap L_q)\,d\mathfrak m_\lambda(q)
 \le j\,\mathfrak m_\lambda(\text{all marks}).
\]
Thus each $E_j$ is a null set, and up to a null set they exhaust $E$.

\subsection{A ratio theorem for Jensen averages}\label{ajr:sec}

For the ergodic theorem on hyperbolic leaves equipped with the Poincar\'e area, see Dinh, Nguy\^en and Sibony \cite{DNS}.
On the covering planes, we use Jensen integrals relative to the area induced by the projective model.

We continue to use the measured covering planes in \S\ref{amax:sec}, with standard Borel data and measurable centered coordinates.
Suppose that $\omega=v^2dA$ has finite and positive total plaque mass and has infinite mass on almost every plane.
For an intrinsic signed measure $\xi$ of finite absolute plaque total, i.e., with $\mathfrak m_{|\xi|}$ finite, put
\[
            [\xi]_\omega=
            \frac{d(\mathfrak m_\xi|_{\mathcal I})}
                 {d(\mathfrak m_\omega|_{\mathcal I})},
\]
where $\mathcal I$ is the sigma field of saturated Borel events, completed after restriction.
In fact, a saturated event of zero area has zero transverse measure in each box, hence it is a null set for all measures obtained by plaque integration with respect to this transverse measure.
By means of saturated representatives of the level sets at rational levels, we choose saturated versions of these derivatives.
Thus the value taken at every other marked point on the same plane is the same as the value at the initial marked point.

In any affine coordinate, for $\mu\ge0$, by Tonelli's theorem we get
\[
 J_R(\mu;p)=\int\log^+\frac{R}{|p-q|}\,d\mu(q)
           =\int_0^R\mu(D(p,t))\,\frac{dt}t .
\]
For a signed measure, we take the difference of the two terms corresponding to the positive and negative parts whenever at least one of them is finite.
When $J_R(|\mu|;p)<\infty$, both integrals converge absolutely.

\begin{theorem}\label{ajr:main}
For an intrinsic density $\xi=f\omega$ satisfying $f\in L^1(\mathfrak m_\omega)$, at $\mathfrak m_\omega$-almost every marked point $p$, we have $J_R(|\xi|;p)<\infty$ for every $R>0$, and
\begin{equation}\label{ajr:ratio}
      \lim_{R\to\infty}\frac{J_R(\xi;p)}{J_R(\omega;p)}
                                          =[\xi]_\omega(p).
\end{equation}
At these same marked points, for every $\varphi\in C_c(D_1)$, we have
\begin{equation}\label{ajr:test}
 \lim_{R\to\infty}\frac1{\omega(D(p,R))}
 \int \varphi\!\left(\frac{z-p}R\right)
     \big(d\xi(z)-[\xi]_\omega(p)\,d\omega(z)\big)=0 .
\end{equation}
Both limits hold along all radii, and hold simultaneously for any fixed countable sequence.
The same conclusions hold also for each fixed transported probability lift.
When $f^-$ is integrable and $\xi^+$ is locally finite on almost every plane, the Jensen ratio formula \eqref{ajr:ratio} holds also in the sense that the limit is allowed to take extended values, where $[\xi]_\omega$ denotes the increasing limit of $[(f^+\wedge n)\omega]_\omega$ minus $[f^-\omega]_\omega$.
\end{theorem}

\begin{proof}
Write $Pf=[f\omega]_\omega=\mathbb E(f\mid\mathcal I)$.
Integrating with respect to $dt/t$ and applying Theorem~\ref{amax:main}, we get by the smoothness of $\omega$ that almost surely for every $R>0$,
\[
 J_R(|\xi|;p)\le M_{|f|\omega,\omega}(p)J_R(\omega;p)<\infty.
\]
The error introduced by replacing $f$ by $g$ in either of the two centered expressions is at most
$M_{|f-g|\omega,\omega}(p)+|P(f-g)(p)|$, and this bound holds uniformly in $R$ and $\|\varphi\|_\infty\le1$.
By the maximal inequality and the $L^1$ contraction property, the measure of the set where the error exceeds $s$ is at most $C\|f-g\|_1/s$.
Thus it suffices to prove the two limits on a dense subspace, then take approximating functions with $L^1$ errors $2^{-2j}$ and sum at $s=2^{-j}$.
For bounded saturated functions, equality holds at each radius.

Next take $\xi=(\Delta h/2\pi)dA$. In a smaller flow box let $h$ be the product of a smooth compactly supported plaque test function and a bounded measurable transverse function, and extend it by zero outside the box.
Exhaust the transverse labels by measurable sets of finite transverse measure on each of which the plaque metric has a uniform positive lower bound on a slightly larger closed disk.
Take the transverse function to vanish outside one such set at a time.
Then any compact subset of the covering plane meets only finitely many lifted plaques on the support, since each such plaque has a collar of fixed positive intrinsic width.
Hence $h$ is smooth along each plane.
The measure given by this Laplacian is intrinsic, its absolute value has finite total plaque mass, and its integral on each saturated set is zero.
By Jensen's formula,
\[
          J_R(\xi;p)=M_Rh-h(p)
\]
is bounded, while $J_R(\omega;p)\to\infty$.
For smooth $\varphi$, by integration by parts, the numerator in \eqref{ajr:test} is bounded in absolute value by $\|h\|_\infty\|\Delta\varphi\|_1/(2\pi)$, while the denominator tends to infinity.
Combining the maximal estimate for $g=0$ with uniform approximation, we see that at these same marked points the conclusion holds for all continuous test functions.

These densities given by the Laplacian and the bounded saturated functions span a dense subspace of $L^1(\mathfrak m_\omega)$.
Using arbitrary transverse test functions and a countable dense family of smooth plaque test functions, we see that any bounded element of the annihilator is a harmonic function in the sense of distributions on almost every plaque.
By the local mean value formula, its harmonic representatives are measurable and retain the original essential bound.
On each common plaque coordinate neighborhood where the original versions agree almost everywhere, these harmonic representatives agree everywhere.
Discard the saturations of the exceptional transverse null sets in the countable atlas.
By Liouville's theorem on the covering plane, this element of the annihilator is saturated. Testing further with its sign function, we see that it is zero.
This proves the density by duality and thus completes the approximation argument.

For $f\ge0$, consider the truncations $f\wedge n$ and let
$b=\lim_n[(f\wedge n)\omega]_\omega$.
On $\{b\le k\}$, by the monotone convergence theorem the density has finite total plaque mass. On $\{b=\infty\}$, we use the lower bounds given by the truncations.
For general $f$ in the last assertion, the estimate at the beginning of the proof shows that on the same set of full measure we have $J_R(f^-\omega;p)<\infty$ for all $R>0$.
On this set we can subtract the negative part, and the Jensen ratio of the negative part has a finite limit almost everywhere.
\end{proof}

\subsection{Two line bundles of the field and traces on finite charts}\label{stube:setup}

We return to $w:W\to U$ and $W^\circ\simeq U^\circ$ in \S\ref{srf:diffuse}.
The saturated line bundle $B_W$ on $W$ and the saturated line bundle $B$ on small charts of $U$ agree on this open set, and may differ along the exceptional divisor.
The anchor map sends a frame to its vector field $V$, whose zero set has codimension at least two.
Condition \eqref{quo:zero} concerns the charts of $U$.
Denote the field dual by $D=K=B^\vee$, which is distinct from $K_U$.

Denote by $\pi:W\to X$ the space projection through $U\to X_m$.
Recall that $\dim W=m+1$ and that $W\to X_{m-1}$ is dominant and generically finite.
On the graph open set this map is étale. Under the local identification with $Z_0$, the field spans the line $TZ_0\cap V_m$ and has nonzero spatial velocity. Its spatial derivatives give the usual jet coordinates.
By Corollary~\ref{iend:leaf}, almost every leaf is covered by the plane, is Zariski dense in both $W$ and $X$, and has no analytic end even after a finite change of parameter.

Restrict the transverse measure to an arbitrary measurable union of ordinary leaves.
The resulting $R'_W\le R_W$ is closed. On $W^\circ$ this follows by plaque integration, and on $W$ by trivial extension \cite{Sib85}.
Its trace on every proper algebraic subset is zero.
Put $R=w_*R_W$ and $R'=w_*R'_W$.

\subsubsection*{Traces on finite charts}

For now the charts are the ordinary small charts, so the
free regular open is $U^\circ$. The same trace argument also
applies when taking roots along marked invariant components
in the adapted charts of \S\ref{quo:sec}. In that case, only
for the purpose of lifting the trace, remove the added branch
locus from $U^\circ$ and include it in the deleted analytic
set used below. A dense ordinary leaf misses any invariant prime
by uniqueness of integral curves on the regular locus and
analytic continuation. Moreover the added locus has zero
trace on the base by diffuseness. Thus for the adapted charts
the integrations on $U^\circ$ below are taken on this smaller
free open, with the same total after projection. No deletion
of an unramified transverse component is made.

Over a relatively compact ball in the coarse space, take a bounded strictly plurisubharmonic function $\varphi$ on the finite cover, obtained by averaging the squared coordinate norm over the group.
On a smaller chart, its Hessian controls the chart area.
It descends smoothly on the open set of free action.
Take a smooth function $\theta\ge0$ compactly supported in this ball of the coarse space and identically one on a smaller ball.

Add a suitable constant so that $\varphi\ge2$.
Choose a tuple of holomorphic functions $h$ defining the deleted set downstairs, suitably scaled so that $|h|<1$.
For a smooth nondecreasing convex function $\chi$ which is zero on $(-\infty,0]$ and satisfies $\chi'=1$ on $[1,\infty)$, let
\[
              \varphi_\epsilon=\chi(\varphi+\epsilon\log|h|).
\]
For each $\epsilon>0$, this function is smooth and plurisubharmonic on the open set of free action and is zero near the deleted set.
These functions are uniformly bounded.
Applying Stokes' formula on this ball of the coarse space gives
\[
  0\le\int\theta\,dd^c\varphi_\epsilon\wedge R
       =\int\varphi_\epsilon\,dd^c\theta\wedge R\le C .
\]
Here the pullback of $dd^c\theta$ to $W$ is smooth and bounded.
On each compact subset of $U^\circ$ in this ball, the corresponding Hessians converge smoothly to $dd^c\varphi$.
By Fatou's lemma, the trace on the chart there is finite up to the deleted set, since on this open set, integrating the lifted current upstairs against the invariant form $dd^c\varphi$ gives exactly the integral downstairs multiplied by the order of the group.

By trivial extension \cite{Sib85} we get closed lifts on the charts. Since they agree on the open set of free action and have zero trace on the omitted set, they are compatible with each other.
This construction applies also to each saturated restriction.
If compatible analytic sets descend to a proper analytic subset of $U$, their trace is zero, since its inverse image in the projective variety $W$ is a proper algebraic subset.

In a regular field frame $V=\partial_t$, denote by $d\tau$ the product of the Euclidean plaque area $dA_t$ and the transverse measure.
We use compatible smooth chart norms constructed by finite group averaging and a partition of unity, and countably many relatively compact regular boxes.
The measure $d\tau$ is locally equivalent to the trace measure.
On some measurable subdivision of the covering by finite charts, $\int |V|^2\,d\tau$ is finite, although the total time area may be infinite.
For smooth test functions we use a partition of unity on the charts.
For a globally smooth chart function $f$, applying Stokes' formula to the closed lifts, we can move $dd^c$ from $f$ to each function of the partition of unity.
After division by the orders of the groups, since the trace on the deleted set is zero, the resulting integrals can be summed on $U^\circ$.
Since the sum of the functions of the partition of unity is identically one, the integrals cancel each other.
After taking some common power, the line bundles represented in charts become Cartier line bundles downstairs.
Applying the above computation to the logarithm of the ratio of two metrics on this power (which is a globally defined smooth chart function), we see that the pairing given by the smooth chart curvature agrees with the pairing given by the Cartier metric on the coarse space.

\subsection{Curvature of tuples of sections and effective divisors}\label{submass:sec}

For a nonzero tuple of sections $(s_i)$ of a line bundle $L$ with a metric, put $u=\sum_i\|s_i\|^2$.
By composition with a convex function outside its zero set and continuity across the zero set, we get
\[
 dd^c\tfrac12\log(u+\epsilon)+\frac{u}{u+\epsilon}c_1(L)\ge0
                                                     \qquad(\epsilon>0).
\]
Taking a single defining section, we see by Stokes' formula and the dominated convergence theorem that for any closed positive current of bidimension $(1,1)$ giving no positive mass to any proper subvariety, the degree of each effective divisor with respect to it is nonnegative.

On compatible smooth quotient charts, divide by the orders of the chart groups and integrate by means of a partition of unity downstairs.
The closed lifts of finite mass have been constructed in \S\ref{stube:setup}.
By finite averaging we get a smooth invariant partition of unity.
When the ideal of a tuple of functions is given by compatible local tuples of generators, we define the squared norm as the sum of the squared norms of the tuples weighted by a partition of unity.
On a smaller chart, this gives a smooth positive definite metric on the tuple of generators.
In fact, each of the other tuples can be expressed as a holomorphic matrix times the chosen tuple, and at the point under consideration we can always choose as generators a tuple with positive weight in the partition of unity.
In this frame, on some smaller neighborhood, the metric matrix is greater than or equal to a positive multiple of the identity matrix.
For two tuples of generators satisfying $g'=Ag$ and $g=Bg'$, the maps $[v]\mapsto[Av]$ and $[v']\mapsto[Bv']$ are smooth and inverse to each other on the closures of the corresponding projective graphs.
Indeed, by continuity, $BAv=v$ on each limiting line of the graph of $[g]$, and $ABv'=v'$ on each limiting line of the graph of $[g']$.
Thus the logarithm of the ratio of the two norms is smooth on the graph and has bounded first derivatives on compact parts.
These metric comparisons will be used on a finite covering.

\subsection{Transverse divisors and the spatial Jacobian}\label{log:transverse}

Return to \eqref{log:choice}, write $\pi_U:U\to X$ for the projection with $\pi=\pi_U w$, and denote by $\sigma_E$ and $\sigma_\Delta$ the defining sections. On $U^\circ$ consider the meromorphic tensors
\[
 \mathcal J_0=(\wedge^2 d\pi_U)^{\otimes s}
              \frac{\pi_U^*\sigma_E}{\pi_U^*\sigma_\Delta^s},
 \qquad
 \mathcal J=\mathcal J_0\,\pi_U^*\sigma_\Delta^{s/q}.
\]
Here $\wedge^2 d\pi_U$ takes values in $\pi_U^*(-K_X)$. Thus the twists are $-\pi_U^*H_0$ and $-\pi_U^*H$, respectively. For these decomposable tensor powers the absence of a pole may be tested on pairs of elements of an ordinary local frame. Indeed the order of any product of $s$ coefficients is at least $s$ times their minimum order.

Among the transverse primes over $\Delta$, call a prime $P$ polar if $\mathcal J_0$ has a pole along it. Denote by $P_-$ their reduced union and by $P_{\rm inv}$ the reduced union of invariant primes over $\Delta$.

The distinction between the two tensors matters even in a single coordinate chart. In the local model $(t,b)\mapsto(x,y)=(t^q,b)$ with field $\partial_t$, boundary $x=0$ and $\sigma_E$ a unit, the factor $(dx\wedge dy)^{\otimes s}$ pulls back with order $s(q-1)$. Hence $\mathcal J_0$ has order $-s$ along $t=0$, whereas $\mathcal J$ has order zero. The Schwarz estimate of \S\ref{bdh:sec} uses both tensors.

\begin{lemma}\label{log:generic}
On a polar prime $P$, the ordinary points at which the spatial
projection of the unramified flow germ is a bounded-area
principal limit of avoiding disks are contained in a
countable union of proper algebraic subsets of $P$.
\end{lemma}
\begin{proof}
Discard the intersections with other primes and work on a
dense algebraic open of the prime with a regular nonvanishing
algebraic generator $V$ transverse to $P$. The map
\[
       (z,b)\longmapsto \pi_U(\exp(zV)b),\qquad b\in P,
\]
has Taylor coefficients rational in $b$, by repeated
derivation on an affine chart. The projective lift can
be normalized in a fixed affine coordinate near the
generic mark. If the asserted countable containment fails,
Corollary~\ref{ltwo:generic} supplies a formal deformation of
the generic arc over a finite field extension of $\C(P)$.
By Lemma~\ref{log:arcjac} the twisted Jacobian has no pole
in $z$ on this family. In that lemma the parameter
derivations extend to the finite separable extension and
act coefficientwise with the deformation variable fixed.
This applies to pairs of parameter derivatives as well as to the flow derivative paired with a parameter derivative. The flow coordinates give an
invertible Jacobian at the generic mark by transversality.
Thus $\mathcal J_0$ has no pole along $P$, a contradiction.
\end{proof}

\begin{lemma}\label{log:small}
Let $Q$ be a proper closed algebraic subset of a transverse
prime $P$. Almost every ordinary leaf avoids $Q\cap U^\circ$.
\end{lemma}
\begin{proof}
Write $d=\dim U$ and work on an affine smooth open with
a regular generator $V$. Use degree $k$ tests pulled back
from a fixed projective model dominated birationally by
$U$, with very ample line $A_0$ there. These have dimension
$\asymp k^d$. Work in an affine algebraic frame of the
pulled-back line, shrinking on a finite open cover as
necessary. Imposing $V^j\sigma|_Q=0$ for $0\le j<N$
on the coefficient of the test costs
$O(N(k+N)^{d-2})$ conditions. In fact the coefficients
have degree $O(k+N)$ in fixed affine generators by the
product rule and $\dim Q\le d-2$. The affine Hilbert
function gives the bound, also for a locally closed piece.
With $k=\lceil N^{1-1/(2d)}\rceil$ there is a nonzero
test for all large $N$.

In a relatively compact ordinary flow box with transverse
slice $P$, integrate the order of this test at the slice
over the labels in $Q$ with transverse measure $\nu$.
Identically vanishing plaques are null by diffuseness.
For $\epsilon>0$ the positive regularization
\[
 \ddc \tfrac12\log(\|\sigma\|^2+\epsilon^2)
             + k\,c_1(A_0)
\]
has pairing $k R_W\cdot A_0$. Restricting to these plaques
and using a smaller box with a cutoff equal to one at the
centers, Poincar\'e--Lelong and Fatou give
$N\nu(Q)\le k R_W\cdot A_0$ locally, as in
\S\ref{iend:sec}. Let $N$ grow. A countable cover
and holonomy saturation preserve the null set.
\end{proof}

Let $L$ be the reduced union on $W$ of the divisorial exceptional locus of $w$ and the strict transforms of $P_-$ and $P_{\rm inv}$. Let $K^+=K+P_-$. These divisor classes on $U$ are read using Cartier powers, since Weil divisors on a finite smooth quotient are locally $\Q$-Cartier by the norm of a local equation.

\begin{prop}\label{log:miss}
Almost every ordinary leaf misses $L$ and its image in $U$ misses $P_-\cup P_{\rm inv}$.
The support of $R=w_*R_W$ misses a neighborhood of $P_-$.
The pullbacks of $\mathcal J_0$ and $\mathcal J$ as differential tensors are holomorphic on $W\setminus L$.
\end{prop}
\begin{proof}
An invariant prime meeting a dense ordinary leaf would
contain it, by uniqueness and analytic continuation. For
each polar prime discard the saturation of the exceptional labels in
Lemma~\ref{log:generic}, which is null by Lemma~\ref{log:small}, as well as the
exceptional families in Corollary~\ref{iend:leaf}. Consider
the remaining leaves meeting this prime.

We show that almost surely the inverse image of this prime on the covering plane is either empty or infinite. Identify the ordinary part of $P$ with its inverse image in $W^\circ$. For the covering $y_p$ of Lemma~\ref{ptr:lift}, let
\[
                j(p)=\#\{z\in\C:y_p(z)\in P\}.
\]
The count is independent of the normalization of the cover and is constant along the leaf. It is measurable. Indeed each intersection is transverse, so the presence of at least $k$ intersections is open among these covering maps in the compact-open topology. Use disjoint small disks about $k$ distinct inverse images and apply Rouch\'e's theorem to a local equation of $P$ on each disk.

Fix $0<j<\infty$ and restrict to the saturated family $B_j$ with count $j$. In Lemma~\ref{ptr:lift} use a smooth positive area $\omega_W$ at the first mark and counting measure on intersections with $P$ at the second. This second plaque kernel is locally finite by transversality, and in a box with slice $P$ its integral against the transverse measure is the transverse measure $\nu_P$ on that slice. Count all path classes at both ends. Reversal gives
\[
 j\int_{B_j}R_W\wedge\omega_W
  =\int_{P\cap B_j}\left(\int_{\C}y_b^*\omega_W\right)d\nu_P(b).
\]
The inner integral on the right is infinite by density and \S\ref{srf:nev}. Finiteness on the left forces $\nu_P(P\cap B_j)=0$, so the right side is zero and $B_j$ has zero trace.

If a positive family of the remaining leaves met the polar
prime, Proposition~\ref{log:select} would give $\gamma$ on one of
them. Write $\gamma=y\phi$ for the covering immersion
$y:\C\to W^\circ$ and a nonconstant entire function $\phi$.
For every $a$ in the infinite inverse image on this plane,
$\phi$ either omits $a$ or has no simple preimage of $a$.
Indeed, suppose that $\phi(z_0)=a$ and $\phi'(z_0)\ne0$.
Let $b=w(y(a))$ and use the regular flow coordinate
$t$ on the plaque through $b$, with $t(b)=0$ and
$Vt=1$ for the generator used in Lemma~\ref{log:generic}.
Since $w y$ immerses the covering plane into the ordinary
leaf, $t\circ w\circ\gamma$ admits a local holomorphic
inverse $\psi$ at $0$ with $\psi(0)=z_0$. Thus
\[
  q\gamma\psi(t)=\pi_U(\exp(tV)b).
\]
On a sufficiently small closed disk, $\psi$ is univalent
and its image is compactly contained in a fixed source disk.
Composing the avoiding maps for $q\gamma\in\mathcal G$
with this same $\psi$ preserves the area bound by change of
variables and preserves convergence off the pulled-back
discrete set. This contradicts the choice of $b$.
Five distinct such finite values contradict the
ramification relation for a transcendental meromorphic
function by \eqref{ltwo:ram} with target $\PP^1$. For a polynomial, there are only finitely many
critical values and no omitted finite values. This proves
the first assertion.

Finally take a small chart $\rho:\widetilde B\to B$ at
a point of $P_-$. By Theorem~\ref{log:charts}, after
shrinking, a lift of the polar branch has equation $t=0$
in flow coordinates $(t,x)$. The images of smaller such
boxes contain a neighborhood of the point, since a finite
group quotient is open. Take a lift $(t_0,x_0)$ of any
ordinary point of the full-measure family in this image.
The disk $d(t)=\rho(t,x_0)$ is nonconstant by finiteness.
The analytic set $d^{-1}(U\setminus U^\circ)$ is discrete,
since it misses $t_0$. Its complement in the disk is
connected and maps into a single ordinary leaf. If
$d(0)\in U^\circ$ we get an actual hit of $P_-$. Otherwise,
on a smaller disk about zero we get an analytic end on
$U$, excluded by Proposition~\ref{iend:main}. This argument
also applies when the central point has a nontrivial
stabilizer. Thus each such neighborhood has zero trace
and a finite cover of $P_-$ gives the support assertion.

The exceptional divisors on $W$ are outside $W^\circ$. At every other prime outside $L$ the pullbacks are regular by the definition of $P_-$. Hartogs' theorem gives the asserted extension.
\end{proof}
For every saturated restriction $R'$ it follows that
$R'\cdot P_-=0$, since a Cartier multiple has a defining section nowhere zero near the support. There is no analogous assertion here for
other transverse primes or for the invariant primes.

\section{The Poincar\'e metric and the degree of the field dual}\label{main:degree}

We estimate the normalized characteristic function of the field dual $K$ on a typical plane, and then integrate on any saturated restriction of $R_W$ (Theorem~\ref{pclk:main}). The time estimate in \S\ref{clock:section} gives the upper bound. As for the lower bound, by means of the Poincar\'e metric on nearby leaves, we obtain sections of the powers of $K^+=K+P_-$ with one and the same fixed twist. By Proposition~\ref{log:miss}, this correction has degree zero on every saturated restriction.

\subsection{Schwarz estimate for disks in space}\label{bdh:sec}

We use the volume argument of Chern \cite{Chern} and Kobayashi \cite{KobVol}. See also Griffiths \cite[Proposition~2.7]{GrVol}.

Use $s(K_X+\Delta)=H_0+E=H+E+(s/q)\Delta$ and $\delta=1-1/q$. Give $H_0,H$ the metrics of their respective embedding sections $h_{0i},h_i$, with curvature forms $\omega_0,\omega_H$. Write
\[
 \tau_{0i}=\frac{\sigma_E h_{0i}}{\sigma_\Delta^s},
 \qquad
 \tau_i=\frac{\sigma_E h_i}{\sigma_\Delta^{s\delta}}
\]
as meromorphic sections of $sK_X$. Denote $D_r=\{|z|<r\}$, $\mathbb D=D_1$, and denote by $M_r$ the circular mean. We use $dd^c=i\partial\bar\partial/\pi$ and $T_H(f,r)=\int_0^r\int_{D_t} f^*c_1(H)\,dt/t$.

\begin{lemma}\label{bdh:mero}
Let $F:D_R\times D_b\dashrightarrow X$ be meromorphic with image not contained in $\Delta$. Suppose the coefficients $a_{0i},a_i$ of $F^*\tau_{0i},F^*\tau_i$ relative to $(dz\wedge dw)^s$ extend holomorphically over the bidisk. Set
\[
 B_{0,F}=\Big(\sum_i|a_{0i}|^2\Big)^{1/(2s)},\qquad
 B_F=\Big(\sum_i|a_i|^2\Big)^{1/(2s)}.
\]
Then
\begin{equation}\label{bdh:cost}
   B_F(z,w)R(1-|z|^2/R^2)b(1-|w|^2/b^2)\le C
\end{equation}
where $C$ depends only on the fixed data on $X$.
\end{lemma}
\begin{proof}
Write $\Delta=\sum_i\Delta_i$ and fix smooth metrics for its components. On $X\setminus\Delta$ put $\rho_i=A_i-\log\|\sigma_{\Delta_i}\|$ with $A_i$ so large that $\rho_i\ge1$. Consider
\[
 V_F=B_{0,F}\prod_i(\rho_i\circ F)^{-1}.
\]
Where either tuple is nonzero its projective ratios recover $F$ holomorphically, by continuation from the open set where the pullback is computed directly. In particular both tuples vanish at a genuine indeterminacy. The function $V_F$ extends continuously by zero there and at all holomorphic hits of $\Delta$. By comparison of smooth metrics on the compact surface and boundedness of $t^{1/q}(A_i-\log t)$ near zero, we have
\[
 B_F\le C B_{0,F}\prod_i\|\sigma_{\Delta_i}(F)\|^{1/q}
       \le C' V_F
\]
off the omitted set and the resulting bound holds everywhere by continuity.

Where $V_F>0$, the projective ratios give $dd^c\log B_{0,F}=F^*\omega_0/s$. Enlarging the $A_i$ to absorb the bounded curvature terms $dd^c\rho_i/\rho_i$, we obtain
\[
 dd^c\log V_F\ge F^*\Theta,\qquad
 \Theta=\frac{\omega_0}{2s}+
              \sum_i\frac{i\,\partial\rho_i\wedge\bar\partial\rho_i}{\pi\rho_i^2}.
\]
Near a point where the local branches are $x_1\cdots x_k=0$, we have $\partial\rho_j=-dx_j/(2x_j)+O(1)$ for $j\le k$. The smooth positive term in $\Theta$ absorbs the bounded errors after increasing the $A_i$. Thus on smaller coordinate neighborhoods
\[
 \Theta\ge c\left(\sum_{j\le k}
       \frac{i\,dx_j\wedge d\bar x_j}{|x_j|^2\rho_j^2}
        +\sum_{k<j\le2}i\,dx_j\wedge d\bar x_j\right).
\]
Consequently $V_F^2\le C\det(F^*\Theta)$ in the source coordinates, by the expression for $\tau_{0i}$ and boundedness of the regular factors. A finite covering suffices.

Take the maximum of the left side of \eqref{bdh:cost} with $V_F$ in place of $B_F$ and smaller radii $R',b'$. A positive maximum occurs at an interior point where the preceding estimates apply. Taking the complex Hessian of the logarithm there gives
\[
 F^*\Theta\le C\left(
 \frac{i\,dz\wedge d\bar z}{R'^2(1-|z|^2/R'^2)^2}
 +\frac{i\,dw\wedge d\bar w}{b'^2(1-|w|^2/b'^2)^2}\right).
\]
Taking determinants bounds this maximum uniformly. Letting $R',b'$ increase to $R,b$ and using $B_F\le C'V_F$ proves the assertion.
\end{proof}

\subsection{Variation of the Poincar\'e metric on covering tubes}\label{para:sec}\label{pks:sec}

Denote by $W_{\F}=W\setminus\operatorname{Sing}(\F)$ the regular part of the foliation of $B_W$. To compare nearby leaves, we have also to allow points in $W_{\F}\setminus W^\circ$.

\paragraph{Convention at the ends.}
Over a small $m$-dimensional full transversal $T$, we first complete the holonomy coverings by the disk charts in Appendix~\ref{tube:sec}, and then take the universal coverings. The collar is embedded in the holonomy tube, but the evaluation map to $W$ need not be injective on the collar. At a filled end of order $d$, choosing local coordinates on the source space and on the normalization of the image branch, the evaluation map on the central fiber is of the form $z\mapsto z^d$, so small concentric annuli cover their images with degree $d$.

When $d>1$, this excludes the possibility that the family obtained by evaluation satisfies the almost embedding condition in Brunella \cite[preprint, p.~12 and the discussion preceding Definition~4.1 on p.~17]{Brun}. In fact, the whole collar has the same dimension as $W$. At a double value, two distinct local inverse branches of the evaluation map are defined on one and the same common open set. For each branch, the points whose parameters fall in a given proper analytic subset of $T$ form a nowhere dense analytic set on this open set, so outside the union of these two sets both preimages still exist. For the notion of fiberwise generic injectivity, see Ivashkovich \cite[preprint, Definitions~2.4, 3.1 and~3.2]{IvaShell}. Our filling argument in Lemma~\ref{tube:collar} uses projectivity and the estimate of the exceptional set in Lemma~\ref{tube:polar}, and the latter follows from the pointwise bound \eqref{iend:budget}.

Theorem~\ref{tube:main} gives Hausdorff tubes and submersions $Q$ and $P=Q\circ\kappa$ to $T$,
\[
 \mathcal U\xrightarrow{\kappa}\mathcal V\xrightarrow{Q}T,
 \qquad \Pi=p\circ\kappa:\mathcal U\dashrightarrow W,\qquad
 \Pi\sigma(x)=x ,
\]
where $p$ is the evaluation map, $\sigma$ is the marking section, and $\kappa$ is the fiberwise universal covering. Outside $I=\operatorname{Indet}\Pi$ of codimension at least two, $\Pi$ is a local biholomorphism into $W_{\F}$, and on the corresponding punctured fibers it covers each regular leaf. The \emph{absolute covering surface} $\mathcal U_x$ is either a disk or a plane. For a fixed change of marking along a path, the lifts of the resulting identification differ by a deck transformation. On restricting to a transversal disk, we pull back the tube constructed with the holonomy germs on the full transversal.

\paragraph{Puncturing the absolute tube.}\label{lseven:puncture}
Take $T\subset W_{\F}\setminus L$ and on the full tube put
\[
 Z=\overline{\{u\in\mathcal U\setminus I:\Pi(u)\in L\}},
 \qquad \mathcal U^-=\mathcal U\setminus Z .
\]
The closure is an analytic hypersurface if nonempty, by Remmert--Stein extension across $I$. As it misses the section, it is discrete on every connected fiber. We remove this closure before restricting the base and retain points of $I$ outside $Z$.

Take the fiberwise universal coverings of $\mathcal U^-$, with paths starting from the section, and write $\widehat{\mathcal U}$ for the resulting space. As at the end of Appendix~\ref{tube:sec}, compact homotopies persist, and endpoint charts give a locally biholomorphic map into $\mathcal U^-$ and second countability. For separation it suffices to exclude a noncontractible loop converging from contractible loops on nearby punctured fibers. Enclose the loop in the interior of a smooth closed disk in the original plane or disk fiber, with boundary missing $Z$. Take disjoint smaller closed disks about the finitely many punctures inside it, missing the loop. Transport the large disk smoothly in the unpunctured tube. By the winding number of a local defining equation of $Z$ around each small boundary, at least one puncture persists inside each transported small disk. Retain just one per disk, forgetting all other punctures. The transported loop remains nontrivial in the large disk minus these points, by an isotopy supported in the small disks. This punctured disk injects on fundamental groups into the entire neighboring plane or disk minus the retained points, by retracting the exterior of a Jordan disk to its boundary. Any sufficiently close loop is homotopic to the transported loop off the retained points, proving separation.

The new fibers are simply connected noncompact Riemann surfaces, hence are planes or disks. Off the original indeterminacy set,
membership in $Z$ is equivalent to evaluation in $L$.
For a mark $s\notin L$ let $C_s$ be the regular leaf
through $s$ with $L$ removed. This is connected, since
the omitted subset of the leaf is discrete. The restriction
of the old covering away from $Z$ and the old indeterminacy
set is a covering of $C_s$. Restricting the new fiberwise
covering over this domain and composing gives a covering
of $C_s$, as one sees on simply connected plaques. For
two regular lifts of the same point, the old changes of
marking identify the old fibers carrying the first lift
to the second. A path changing the marking may be chosen off $L$, since a compact path in the regular leaf can be deformed relative to its endpoints to avoid a closed discrete set. The resulting identifications preserve $Z$ by taking closures on the
full tubes. Their lifts to the new universal coverings can
therefore be chosen to carry either prescribed lift to
the other.
As a consequence their Poincar\'e pseudonorm descends to $W_{\F}\setminus L$. We now use $\mathcal U,P,\Pi,\sigma,I$ for the new tube, projection, evaluation, marking and inverse image of the original exceptional set. The terms hyperbolic and parabolic refer to disks and planes in this construction. By Theorem~\ref{tube:main} and Proposition~\ref{log:miss}, almost every ordinary covering plane has neither added nor deleted points, hence is unchanged.

\paragraph{Variation on the punctured tubes.}
The proofs of Lemmas~\ref{berg:jets}, \ref{berg:plane} and~\ref{berg:extension} in Appendix~\ref{berg:sec} apply to these tubes with the following details. Take the affine neighborhood $A$ of the mark inside $W_{\F}\setminus L$. The omitted set of the affine localization is again analytic, contains $I$, and is discrete on every fiber. Keep its full inverse image on all parameter disks. If $\iota:Y\to Z_{\rm env}$ is the map
to the envelope in Appendix~\ref{berg:sec}, the evaluation
of a vertical segment in a coordinate box $B\times H$
has image in $A\cap C_s$ for the leaf in question
whenever the segment starts at a point of $\iota(Y)$.
Lift first through the old covering of the regular leaf. Since the evaluation stays in $A$, the lift avoids the original indeterminacy set and $Z$, so it lifts through the new fiberwise covering. This lift starting at a prescribed inverse image stays in
$Y$. The two paths in $Z_{\rm env}$ have the same structure
coordinates and the same initial point, hence agree by
local uniqueness. Lifting the radial segments from the
center $h$ of $H$ and their reverses gives the biholomorphism
\[
  \iota^{-1}(B\times H)\simeq
  \iota^{-1}(B\times\{h\})\times H.
\]
Only the covering assertion on the individual fibers
is used here.
The exterior domains in the section chart and their countable unramified topological coverings have the same local Stein property over the affine part, using a branch of the logarithm at the boundary as in that appendix.

Thus the Stein fiber products, removal of the discrete omissions for square integrable one-forms, and extension of a relative differential by wedging with the base differential are available with exactly the same estimates. In the proof for a family of planes, after puncturing once more at the section the small based circle generates each fiber group. The path classes there again give a topological covering of the punctured total space. These arguments only require that the earlier endpoint map be a covering on each fiber.

\paragraph{Restricting to lines.}\label{lseven:lines}
Fix coordinates on $T$ centered at a mark $p$. For almost every line through $p$ the restriction of $I$ to the tube over the line is discrete. Indeed $\dim I\le m-1$. Off the central fiber compose projection to $T$ with radial projection to $\mathbb P^{m-1}$ and use Sard's theorem on countably many smooth strata. For almost every direction the strata of the inverse image are empty or zero dimensional. On the central fiber $I$ is already discrete, so the analytic intersection in the restricted tube is countable and hence discrete. For $m=1$ this holds directly.

On any embedded bidisk in this restricted tube with $\pi(p)\notin\Delta$ and containing $\sigma(p)$, the spatial map $F=\pi\Pi$ satisfies the coefficient hypothesis of Lemma~\ref{bdh:mero}. Indeed evaluation is holomorphic into $W\setminus L$ away from this discrete set. There the two tuples are given by the regular tensors $\mathcal J_0,\mathcal J$ of Proposition~\ref{log:miss} paired with the respective embedding sections, even at hits of the remaining boundary. They extend across the discrete set by Hartogs' theorem. The meromorphic maps themselves are obtained by restricting projective tuples.

\begin{lemma}\label{para:disk}
The covering surfaces after deletion cannot all be planes.
\end{lemma}
\begin{proof}
Suppose they are all planes. Choose $q$ on the graph open set off $L$ such that $\pi(q)\notin E\cup\Delta$ and $\operatorname{rank}d\pi_q=2$. By Lemma~\ref{berg:plane}, near this transversal marking the tube can be trivialized by a map $J:T\times\C\to\mathcal U$, where $J(x,0)=\sigma(x)$. Since the projection of the field is nontrivial, one can choose a linear disk $\gamma:D_b\to T$ in a direction as in \S\ref{lseven:lines} such that $\gamma(0)=q$ and the projection of its tangent vector is linearly independent of the projection of the field. Then $F(t,w)=\pi\Pi J(\gamma(w),t)$ is meromorphic on $\C\times D_b$ and satisfies $B_F(0,0)>0$. The two coefficient tuples are holomorphic by the preceding restriction argument. By Lemma~\ref{bdh:mero}, for arbitrary $R$ we have $RbB_F(0,0)\le C$, a contradiction.

For the related obstruction to meromorphic extension at infinity, see Kobayashi and Ochiai \cite{KO} and Campana \cite[Theorem~8.2]{Campana}.
\end{proof}

\begin{theorem}\label{para:main}
Almost every ordinary covering plane coincides with the corresponding fiber constructed above, with no end added or puncture removed. There exists a hyperbolic marking. On the common open set off $L$, the logarithm of the Poincar\'e norm of a frame of the field gives a plurisubharmonic weight $u$ of $D=K$. Via the canonical identification away from $P_-$ it extends as a weight of $K^+$ on the ordinary small charts of $U$. On a typical leaf, this weight takes the value $-\infty$, and at almost every marking its Lelong number is zero. On each hyperbolic plaque in a regular flow box off $L$, in the frame $V=\partial_t$ we have
\begin{equation}\label{pks:pde}
                        u_{t\bar t}=c_*e^{2u}.
\end{equation}
For the disk density $|dz|/(1-|z|^2)$, we have $c_*=1$.
\end{theorem}
\begin{proof}
Theorem~\ref{tube:main} and Proposition~\ref{log:miss} give the identification for typical ordinary planes, and Lemma~\ref{para:disk} gives a hyperbolic marking. Lift a flow box by a local inverse of $\Pi$. For a tangent vector $v$ on a disk fiber, the evaluation functional $\alpha\mapsto\alpha(v)$ on the Bergman space $A^2$ of square-integrable holomorphic one-forms has norm $\|v\|_{\mathrm P}/\sqrt\pi$. On a plane fiber, this space is zero. Thus Lemma~\ref{berg:jets} gives a plurisubharmonic weight (at first allowed to be identically $-\infty$). A change of marking leaves the norm unchanged, and a change of frame adds to the weight the logarithm of the modulus of a unit. Since $W_{\F}\setminus L$ is connected and $u$ is finite at some marking, it is locally integrable on the whole of $W_{\F}\setminus L$. On a hyperbolic plaque, from a lift $\zeta(t)$ into the disk we get $u=\log|\zeta'|-\log(1-|\zeta|^2)$, thus proving \eqref{pks:pde}.

Over $U^\circ$ identify the models by $w$ and use primitive field frames. In local equations $p_-$ of $P_-$ the weight for $K^+$ is $u+\log|p_-|$. Near a general point of a component of $P_-$, take a flow box in which that component is the transverse graph $t=\varphi(x)$. At each nearby point off the graph a plaque disk of radius $c|p_-|$ avoids the deletion and lifts to the covering fiber. The Schwarz lemma bounds the Poincar\'e norm of $\partial_t$ there by $C/|p_-|$. Near a general point of an invariant deleted prime, plaques off the prime remain off it by uniqueness, so one can use a fixed radius in a smaller box. Other primes over $\Delta$ require no extension at their general points. The displayed weight is therefore locally bounded above at the generic smooth points under consideration and extends plurisubharmonically across them. The exceptional divisors of $w$ have no divisorial image on $U$.

On taking finite ordinary small charts, the remaining deleted set has codimension at least two. Near each deleted point, choose a complex line disk meeting this set only at the center. Translate it slightly so that the boundaries of the translated disks always lie in one and the same compact subset of the regular open set. By the dimension of the projection of the deleted set, almost every translated disk is disjoint from the deleted set. Applying the maximum principle on these disks, we get a common upper bound almost everywhere in some neighborhood. By the submean inequality again, this upper bound holds everywhere on the regular open set. Thus by removability, all the weights extend plurisubharmonically, and by uniqueness the frame transformation law and the group action law are preserved. By Siu's theorem \cite{Siu}, the Lelong sets at levels $1/j$ descend to proper analytic subsets of $U$, and they are all of measure zero with respect to the trace measure in \S\ref{stube:setup}.

On every smaller regular flow box off $L$, these exceptional sets also have transverse measure zero. Indeed, in the plaque frame $\partial_t$ the lift of a plaque disk to a hyperbolic covering fiber is univalent, since evaluation on it gives the embedded plaque. Centering the disk coordinate in the target and using the Koebe distortion theorem and the Schwarz lemma gives
\[
       |u(t,x)-u(t',x)|\le C |t-t'|
\]
on a smaller box, uniformly over the hyperbolic plaques. On a parabolic plaque both weights are identically $-\infty$. Consequently the suprema over equal small balls centered at two points of the same plaque differ by a bounded amount, by translation in $t$. Their Lelong numbers agree. Each positive level set is therefore a union of plaques in the box, so the local equivalence of the trace measure to the product of area and transverse measure gives the assertion on the transversal.
\end{proof}

\subsection{A fixed twist for the powers of the field dual}\label{srf:fixed}

For the degree estimate we only need arbitrarily large powers to be effective after twisting, while for the Wronski determinant in \S\ref{pwr:section} we need arbitrarily many linearly independent sections with the same twist.

\begin{lemma}\label{floor:growth}
Let $w:W\to U$ be a smooth projective resolution of a normal proper variety which has a birational morphism to a projective variety $Z_0$, and let $K$ be a $\Q$-Cartier divisor on $U$ of Cartier index $m_0$. If $c_1(w^*K)$ contains a closed positive current with support $W$, then for the pullback $H$ of a sufficiently large multiple of the hyperplane class on $Z_0$, we have
\[
          \sup_{a\ge0,\ m_0\mid a} h^0(U,H+aK)=\infty .
\]
\end{lemma}
\begin{proof}
Put $d=\dim W$, $L=w^*(m_0K)$, and choose a very ample $A$ such that $K_W+dA$ is effective. By the $\partial\bar\partial$ lemma, the given current multiplied by $m_0$ is the curvature $T$ of some singular metric on $L$. Write its Siu decomposition \cite[Ch.~III, Siu's decomposition formula~(8.16)]{Cadg} as $T=T_0+\sum_E\nu_E[E]$, and put $D_j=\sum_E\lfloor j\nu_E\rfloor E$. By finiteness of the mass this is a finite sum. Then the remaining current $jT-[D_j]$ is positive, and
\[
   \mathcal J(jT)=\OO(-D_j)\,\mathcal J(jT-[D_j]).
\]
In fact, since the remaining weight is locally bounded above, integrability at a general smooth point of each branch forces the corresponding function to be divisible by the above power of a local equation of this branch. Dividing further by a local equation of $D_j$, we get exactly the remaining integrability condition. The generic Lelong numbers of the remaining current along divisors are all less than one, so by Skoda's lemma and coherence, the remaining ideal is trivial outside a set of codimension at least two.

For each $j$, take a general complete intersection curve $C$ of $d-1$ members of $|A|$, then near $C$ we have $\mathcal J(jT)=\OO(-D_j)$. By Nadel's vanishing theorem \cite[(5.6), (5.7), (5.11)]{DemMeth}, for all $k\ge1$ the sheaf $\OO(K_W+kA+jL)\otimes\mathcal J(jT)$ has no higher cohomology. Thus when $k=d$, tensoring this sheaf with the Koszul resolution of $C$, we deduce that the restriction map of sections is surjective (since the complex is locally split outside $C$ and this sheaf is invertible near $C$). Hence by the Riemann--Roch theorem and the adjunction formula we get
\[
 h^0(W,K_W+dA+jL)\ge (jL-D_j)\cdot A^{d-1}+O(1).
\]
This degree is no less than $jT_0\cdot A^{d-1}$. If $T_0=0$, then since the support is the whole space and the mass is finite, there are arbitrarily long finite sequences satisfying $0<\nu_E<1/2$. For each such finite sequence, taking a convergent subsequence of the sequence of its multiples on the torus and taking differences, we can take $j+1\to\infty$ such that $(j+1)(\nu_E)_E\to0$ modulo one. Then simultaneously we have $\{j\nu_E\}\to1-\nu_E>1/2$, and $E\cdot A^{d-1}\ge1$.

Choose a hypersurface on $Z_0$ vanishing to sufficiently high order along the image of a fixed effective representative of $K_W+dA$. Its pullback is greater than or equal to this divisor, and then the conclusion follows from $w_*\OO_W=\OO_U$.
\end{proof}

\paragraph{Application to the field line bundle.}
Let $m_0$ be the Cartier index of $K^+$. A local frame of $m_0 K^+$ pulls back to the corresponding chart frame up to a unit. Indeed this holds on the free locus in codimension one, and the quotient charts used here are small, so both the factor and its inverse extend by normality. By Theorem~\ref{para:main} and finite descent, the plurisubharmonic weights are locally bounded above in these frames and define a metric on $w^*(m_0 K^+)$. Its curvature has full support. Otherwise $m_0u$ would be pluriharmonic and finite on a flow box of $W^\circ\setminus L$ in a frame using the canonical trivialization of the correction, contradicting \eqref{pks:pde}. After division by $m_0$ we apply Lemma~\ref{floor:growth} to $K^+$.

\subsection{Vanishing of the degree on saturated restrictions}\label{pclk:sec}

Let $R'_W$ be any saturated restriction in \S\ref{stube:setup}. On a typical covering plane $y:\C\to W^\circ$, take $\omega=y^*c_1(A)$ for the embedding in Lemma~\ref{srf:select}. By immersivity this form is positive, by density and \S\ref{srf:nev} its mass is infinite, and before restriction its total mass on the plaques is $R_W\cdot A$. For any smooth real curvature form $\eta$ on $W$, we have $|y^*\eta|\le C\omega$. Thus, taking $F,T_\eta$ in \S\ref{srf:nev} corresponding to $g=y$, by Theorem~\ref{ajr:main} almost surely we have
\begin{equation}\label{srf:curvratio}
         \frac{T_\eta(t)}{F(t)}\longrightarrow[y^*\eta]_\omega .
\end{equation}
In fact, the Jensen integrals of radius $e^t$ differ from these only by fixed initial terms. For fixed $\eta$, since the limit is taken with respect to the original measure, the exceptional set can be chosen before taking saturated restrictions. The integral of this limit on any such event with respect to the unnormalized $\mathfrak m_\omega$ is $R'_W\cdot[\eta]$.

\begin{theorem}\label{pclk:main}
For each such restriction, omitting the pullback notation, we have
\[
                         R'_W\cdot K=R'_W\cdot K^+=0 .
\]
\end{theorem}
\begin{proof}
The derivative $y'$ is everywhere nonzero in the field line bundle. Using the metric in \S\ref{clock:section}, applying Jensen's formula to some Cartier power of $-K$ and dividing by the corresponding index, we get
\[
 T_K(t)=M_{e^t}\log\|\rho\|-M_1\log\|\rho\|.
\]
For $\epsilon=1/n$, choose for \eqref{clock:log} the good radii in Lemma~\ref{srf:select}, discarding at the same time the null set of radii for which this estimate fails on a set of positive angular measure. For the test line bundle $H$ in \S\ref{clock:section}, by Jensen's formula we get $M_{e^t}u_\nu\le k_\nu T_H(t)+O_\nu(1)$, whence $T_K(t)\le o(F(t))+\epsilon T_H(t)+O_\epsilon(1)$.

On the other hand, by \S\ref{srf:fixed}, for fixed $H'$ and arbitrarily large $a$, there exists an effective $H'+aK^+$. The dense plane is contained in none of these divisors, so by Jensen's formula $aT_{K^+}(t)\ge -T_{H'}(t)-O_a(1)$. Both $T_H$ and $T_{H'}$ are $O(F)$. Divide by $F$, use \eqref{srf:curvratio} along the good radii for the upper bound and all radii for the lower bound, and let $\epsilon\downarrow0$ and $a\to\infty$. This gives
\[
 [y^*c_1(K)]_\omega\le0\le [y^*c_1(K^+)]_\omega .
\]
Integrating over any saturated restriction gives $R'_W\cdot K\le0\le R'_W\cdot K^+$. By Proposition~\ref{log:miss}, $R'_W\cdot P_-=0$, so both degrees vanish. The same argument for the unrestricted measure shows that both one-sided limits displayed above vanish almost surely.
\end{proof}

\section{Transverse variations and normal growth}\label{main:variations}

The degree computation enables us to turn the variation of the Poincar\'e metric into an estimate for normal transport.
Since we measure the area on $W$ and the normal vectors in the charts of $U$, we state the result for the two models together.

\begin{theorem}\label{stube:main}
Under the setting of \S\ref{stube:setup}, fix a very ample line bundle $H_W$ on $W$ equipped with the metric of the embedding.
Almost every ordinary leaf admits an injective affine parametrization $y:\C\to W^\circ$.
At almost every marked point, this parametrization admits the variations given by Theorem~\ref{pbid:main}.
Fix a parallel normal basis $v_1,\ldots,v_m$ along $y$, and denote by $v_{j,U}$ the corresponding vectors with respect to the quotient metrics of the adapted charts on $U$ of \S\ref{quo:sec}. Then for $r\ge2$, we have
\[
 T_{H_W}(y,r)+
 \sup_{1\le t\le r}\sum_{j=1}^m M_t
     \big(\log^+\|v_j\|+\log^+\|v_{j,U}\|\big)
       =O_{y,v}\big(r^2(1+\log r)^2\big).
\]
\end{theorem}

We first estimate the transverse radius available for the variations of disks, and then recover the normal vectors from the variations in the ambient space.
The Wronski determinant used in the recovery will also exclude periods at the same time.

\subsection{Local estimate of the Poincar\'e weight}\label{pke:sec}

We use the partial Legendre transform of Kiselman \cite{Kis}, and for the related regularization methods see \cite{DemReg,DDG}.
Taking local suprema enables us to compare different charts by means of inclusions of balls and to apply the leafwise equation directly.

Under the setting of Theorem~\ref{para:main}, fix in the common open set off $L$ a relatively compact flow box with $V=\partial_t$, and denote by $d\tau$ the product of the area of the plaques in the $t$ coordinate and the transverse measure.
In the local estimates through \S\ref{pbid:sec}, $s$ and $L$ when used as real scale parameters are independent of the pluricanonical index and the deleted divisor. Denote by $u$ the logarithm of the Poincar\'e norm of $V$, put in these coordinates
\[
       F(p,r)=\max_{|z-p|\le r}u(z)
\]
and fix a compact subbox $B$.

\begin{theorem}\label{pke:main}
For sufficiently small $0<s$ and $a>0$, on the open set
\[
      G=\{p:F(p,\sqrt{s})-F(p,s)<\tfrac a2\log(1/s)\}
\]
in a neighborhood of $B$, we have
\begin{equation}\label{pke:energy}
              \int_{B\cap G}e^{2F(p,s)}\,d\tau\le C_B(a+s).
\end{equation}
\end{theorem}
\begin{proof}
Using the ordinary small quotient charts and the integration conventions in \S\ref{stube:setup}, take a smooth partition of unity $\chi_i$ such that $\chi_1=1$ near $B$ in the chosen flow box.
For the extended Poincar\'e weights $u_i$ of the local frames of $(K^+)^\vee$ in Theorem~\ref{para:main} and their maxima $F_i$ on balls, put
\[
 P_i(p)=\inf_{0<r\le s}\{F_i(p,r)+a\log(s/r)\}.
\]
The three circles inequality on complex lines shows that $F_i$ is convex in $\log r$, and combining this with inclusions of balls we see that it is continuous for $r>0$.
It follows that $F_i(p,e^{\Re w})=\max_{|v|\le1}u_i(p+e^wv)$ is plurisubharmonic, and then by Kiselman's principle $P_i$ is also plurisubharmonic.
In fact, one may first restrict $\log r$ to $[-M,\log s]$. On the boundary of a test disk, choose approximate minimizers smoothly by means of convexity and a partition of unity, extend them harmonically and take the harmonic conjugate, and then apply the submean inequality along the holomorphic graph so obtained. Afterwards let the error tend to zero and then let $M\to\infty$.
It follows from the vanishing of the Lelong numbers that this limit is finite almost everywhere with respect to the trace measures in the charts.

On compact overlapping regions, the local identifications in \S\ref{quo:sec} (including the lifted transformations) map balls of radius $r/A$ into balls of radius $r$, where $A>1$ can be chosen uniformly.
Let $v_i$ be the weights of a smooth metric on $K^+$.
Since the oscillation of the change of frame term $\ell_{ij}=v_i-v_j$ in $u_i=u_j+\ell_{ij}$ is $O(s)$, comparing the above radii in both directions gives
\[
             |P_i-P_j-\ell_{ij}|\le a\log A+Cs
\]
where the terms take finite values. Put $P_{i,N}=\max(P_i,-N)$.
By positivity and Stokes' formula, using $\sum_j\chi_j=1$ and $K^+\cdot R=0$, we get
\[
 \begin{aligned}
 0\le\sum_i\int\chi_i\,dd^c(P_{i,N}R)
 &=\sum_{i,j}\int\chi_j(P_{i,N}-P_{j,N}-\ell_{ij})\,
                                    dd^c\chi_i\wedge R\\
 &\le C(a+s)+o_{N\to\infty}(1).
 \end{aligned}
\]
The positivity here follows by decreasing smooth approximation.
In the double sum, at each point of the open set of free action having full trace measure, we take averages over both sets of lifts.
In particular, it follows from $\sum_i dd^c\chi_i=0$ that the sum of the terms containing $P_{j,N}$ or $v_j$ is zero.
The remaining metric terms also cancel, since
\[
  \sum_i\int v_i\,dd^c\chi_i\wedge R
  =\sum_i\int\chi_i\,dd^c v_i\wedge R=K^+\cdot R=0 .
\]
All the above integrations by parts are carried out using the closed lifts on the whole charts before reducing the integration with respect to $R$ to the open set of free action.
By the estimate on the overlapping regions and the boundedness of the changes of frame, the differences are uniformly bounded in $N$, and thus the last inequality follows from the dominated convergence theorem.

On $G$, with the logarithmic radius as variable, the slope of the secant from $s$ to $\sqrt s$ is less than $a$, hence there we have $P_1=F(p,s)$, and for $N$ sufficiently large the truncation has no effect on the intersection of $G$ with a fixed neighborhood of $B$.
At each center choose a translation for which this maximum is attained.
Since the maximum is finite, the translated plaque is hyperbolic.
By \eqref{pks:pde} and the subharmonicity of the square of the density, the mean of its weight on the circle of radius $h$ in the $t$ variable is at least
$F(p,s)+c_* h^2e^{2F(p,s)}$, and hence so is the mean of $F$.
Fix a transverse label $b$ and write $G_b=\{t:(t,b)\in G\}$ and $F_b(t)=F((t,b),s)$.
For any nonnegative $\zeta\in C_c^\infty(G_b)$, move the circular average onto $\zeta$, divide the increment by $h^2$ and let $h\to0$. This gives
\[
   \int_{G_b} F_b\,\partial_t\partial_{\bar t}\zeta\,dA_t
   \ge c_*\int_{G_b}\zeta\,e^{2F_b}\,dA_t .
\]
Integrating these plaque inequalities against the transverse measure and using the bound above for $P_{1,N}$ gives \eqref{pke:energy}.
\end{proof}

\subsection{Estimate of the Poincar\'e weight at dyadic scales}\label{prate:sec}

In each such flow box put
\begin{equation}\label{prate:H}
              H_L(p)=L\exp\big(2F(p,e^{-L})\big).
\end{equation}

\begin{theorem}\label{prate:main}
At almost every marked point $p$, the Lelong number of the weight $u$ is zero, and for every $\epsilon>0$, we have
\[
               \sum_{n\gg1}\frac{H_{2^n}(p)}{n^{1+\epsilon}}<\infty .
\]
At such a marked point $p$, for any full-dimensional holomorphic transversal of dimension $m$ through $p$, the Lelong number of the weight restricted to it is zero, and in the same frame, the maximum of this weight on the transverse ball of radius $s$ is $F(p,s)+o(1)$.
\end{theorem}

\begin{proof}
Take $s=e^{-L}$ and $a=4/L$. By \eqref{pke:energy}, the integral of $H_L$ on $B\cap G$ is uniformly bounded,
while on the remaining part of $B$ we have $H_L\le2e^{-4}H_{L/2}$. Iteration gives
$\sup_{n\gg1}\int_B H_{2^n}\,d\tau<\infty$. Apply Tonelli's theorem for positive rational numbers $\epsilon$ and take a countable covering,
and then intersect the resulting set of full measure with the set of points with zero Lelong number in Theorem~\ref{para:main}.

At each remaining marked point, by convexity we have for every fixed $c>0$
$F(p,cs)-F(p,s)=o(1)$. Starting from the chosen transversal, flow along the same $V$.
By inclusions of balls, the maximum $\widetilde F(p,s)$ on the ball in these coordinates equals $F(p,s)+o(1)$.
The plaque estimate in the proof of Theorem~\ref{para:main} gives $|u(t,x)-u(0,x)|\le C|t|$ on the hyperbolic plaques of a smaller box. On the other plaques both weights are $-\infty$.
Thus for the transverse maximum $M(s)$ we have $M(s)\le\widetilde F(p,s)\le M(s)+Cs$, and hence the transverse Lelong number is zero.
The increment caused by a change of frame equals the logarithm of the modulus of the transition function at the marked point, with an error $o(1)$.
At each such marked point, the above comparison holds for every full-dimensional transversal, without further removing any set of measure zero.
\end{proof}

\subsection{Transverse bidisks in the covering tube}\label{pbid:sec}

For the variation of fiber metrics, one may refer to Yamaguchi \cite{Yam}, Kizuka \cite{Kizuka} and Brunella \cite{BrunProj,Brun}.
Our application needs a bidisk with a prescribed vertical derivative, even over fibers of plane type.
We construct such a bidisk directly by inverting a primitive of a relative differential,
thus avoiding the use of Brunella's Levi flat filling theorem \cite[Theorem~5.1]{Brun}.

Over an embedded disk $\mathbb D\hookrightarrow T$ as in \S\ref{para:sec}, denote by $P:\mathcal U_{\mathbb D}\to\mathbb D$ the tube after deletion and fiberwise universal covering, restricted to this disk.
As in Appendix~\ref{berg:sec}, we work in a single flow box near the marked section $\sigma$, and take $T$ sufficiently small so as to carry out affine localization there.
Let $V(y)$ be the lift of the frame of the field along $\sigma$, and put $r_y=\|V(y)\|_{\mathrm P}^{-1}$ for the whole fiber, where on the plane we put $r_y=\infty$.
We use the disk density $|dt|/(1-|t|^2)$ and the Euclidean area $dA$.

\begin{lemma}\label{pbid:product}
There exist absolute constants $0<{\delta_0}<1/4$ and $c>0$ with the following property. If
\begin{equation}\label{pbid:radii}
 r_y\ge B>0\quad(y\in\mathbb D),\qquad
 r_a\le e^2B\quad\text{for some } |a|\le{\delta_0},
\end{equation}
then there exists a holomorphic embedding preserving the projection to the base
\[
 j:D_{\delta_0}\times D_{cB}\longrightarrow\mathcal U_{\mathbb D},\qquad
 j(y,0)=\sigma(y),\quad j_t(y,0)=V(y).
\]
\end{lemma}

\begin{proof}
By \eqref{pbid:radii}, the fiber at $a$ is a disk.
Take a unit disk coordinate $t$ centered at the marked point such that at this point $\partial_t=r_a V(a)$, then $r_a\,dt$ takes the value one on $V(a)$, and its squared norm is $\pi r_a^2$.
Extend it to $\alpha$ by Lemma~\ref{berg:extension}, and put $b(y)=\alpha_{\sigma(y)}(V(y))$.
By the norm of the evaluation functional in Appendix~\ref{berg:sec}, we have
\[
 \pi B^2\int_{D_{7/8}}|b|^2\,dA_y
 \le\int_{D_{7/8}}\|\alpha_y\|^2\,dA_y\le C_0\pi e^4 B^2.
\]
In this integral estimate, one only needs to use the evaluation inequality where $\|\alpha_y\|$ is finite,
and for those parameters among them for which the fibers are of plane type, we have $\alpha_y=0$.
The function $b$ is holomorphic on the whole $D_{7/8}$, hence the above integral bound gives an absolute bound for $|b'|$ on $D_{1/2}$.
Since $b(a)=1$, we can choose ${\delta_0}<1/4$ such that as long as $|a|\le{\delta_0}$, we have $|b-1|<1/2$ on $D_{2{\delta_0}}$.
There, $g=\alpha/(b\circ P)$ satisfies
\[
 g_{\sigma(y)}(V(y))=1,\qquad M_y=\|g_y\|^2,\qquad
 \int_{D_{2{\delta_0}}}M_y\,dA_y\le C B^2.
\]
Since $M_y<\infty$ almost everywhere and $A^2(\C)=0$, almost every fiber here is a disk.

The fiberwise primitive $G$ vanishing on $\sigma$ is single-valued by simple connectedness, and is holomorphic by integration along chains of flow boxes.
Let $R(y)$ be the maximal disk radius of the holomorphic right inverse $H_y$ at the marked point.
Since its image avoids critical points, we can take finitely many local inverses of $(P,G)$ along each compact subdisk and glue them by uniqueness after suitably shrinking the base.
Thus $R$ is lower semicontinuous, and $H_y(t)$ is jointly holomorphic in the two variables on $|t|<R(y)$.

On a fiber of disk type with finite norm, using the same normalization we get $G'_y(0)=r_y\le\sqrt{M_y/\pi}$.
By the submean inequality and the Cauchy estimate, on the disk of half the radius we have $|G''_y|\le C\sqrt{M_y}$.
Hence on $D_{c_1r_y/\sqrt{M_y}}$ we have $|G'_y-r_y|\le r_y/2$, and then integrating and applying Rouch\'e's theorem we get
\[
 R(y)\ge c_2r_y^2/\sqrt{M_y},\qquad R(y)^{-2}\le C M_y/B^4 .
\]

\paragraph{Exceptional fibers.}
Choose the radius locally uniformly on the base with $4\epsilon<R(y)$ such that $H_y(D_{4\epsilon})$ lies in the initial product chart.
On $A^2$ of the region exterior to $H_y(\overline D_\epsilon)$, put
\[
 L_{n,y}\alpha=\frac1{2\pi i}\int_{|t|=2\epsilon}
      t^{-n-1} H_y^*\alpha,\qquad n\ge1 .
\]
We claim that $\limsup_n\|L_{n,y}\|^{1/n}=1/R(y)$.
In fact, applying the Cauchy formula on the circle $|t|=\rho$ ($\epsilon<\rho<R(y)$) and using the submean inequality for forms of unit norm, we get $\|L_{n,y}\|\le C_{\rho,y}\rho^{-n}$.
When $\rho=2\epsilon$, this constant is locally uniform in $y$ due to the existence of a common annular chart.

If strict inequality holds, then all the pullbacks extend to a common larger annulus by their respective Laurent series.
In a plane or disk coordinate $z$ centered at the marked point, there is an $L^2$ form $d(1/z)$ on the exterior region.
The extension of its pullback has zero residue, and integrating it we can extend $1/h$ holomorphically to this larger annulus, where $h=z\circ H_y$.
Thus $h$ extends meromorphically to the larger disk.
In the unit disk case, repeating the same argument for the form $d(1/(z-a))$ for each $|a|>1$, we can extend $1/(h-a)$ holomorphically to this annulus,
hence $h$ avoids all such values, and then by the open mapping property its values still lie in the unit disk.
In the plane case, by analytic continuation, $G_y(h(t))=t$ still holds outside the poles.
A punctured neighborhood of a pole would map onto a neighborhood of infinity, which would make the entire function $G_y$ bounded there.
Thus in both cases the right inverse extends, giving a contradiction.

By Lemma~\ref{berg:jets}, the functions $\|L_{n,y}\|^{2/n}$ are subharmonic.
Applying the reverse Fatou lemma in the submean inequality, we see that their upper semicontinuous upper limit $R^{-2}$ is also subharmonic.
Taking means on disks of radius ${\delta_0}/2$, we get
$\sup_{D_{\delta_0}}R^{-2}\le C\int_{D_{2{\delta_0}}} M_y\,dA_y/B^4
\le C/B^2$. Take $j(y,t)=H_y(t)$ on $D_{\delta_0}\times D_{cB}$,
then the required derivative follows from the normalization of $g$.
\end{proof}

\subsubsection*{Choosing linearly independent transverse directions}

Off the deleted divisor on the smooth model $W$ take a holomorphic transversal $\Sigma$ of dimension $m=\dim W-1$, take coordinates $x$ centered at $q$ and a local frame $V$ of the field.
Denote by $u$ the logarithm of the Poincar\'e norm of this frame on $\Sigma$, and put $M(s)=\max_{|x|\le s}u(x)$.
Let $f:\C\to W^\circ$ be an affine universal covering of an ordinary parabolic leaf, with $f(0)=q$ and $f'(0)=V(q)$.

\begin{theorem}\label{pbid:main}
Suppose that the leaf covered by $f$ is Zariski dense in $W$, misses the deleted divisor throughout and contains no analytic end as described in Proposition~\ref{iend:main},
and suppose also that $u$ is plurisubharmonic and has zero Lelong number at $q$. For all sufficiently large $L$, put
\begin{equation}\label{pbid:R}
          s=e^{-L},\qquad R=c\exp\big(-M(s)\big).
\end{equation}
Then there exist $m$ meromorphic maps
$F_i:D_R\times\mathbb D\dashrightarrow W$, which are holomorphic near the central disk and satisfy $F_i(t,0)=f(t)$.
Each map comes from a holomorphic family of disks in the fibers of the covering tube, with base points satisfying $F_i(0,w)\in\Sigma$. The inverse image in each product of the exceptional set $I$ in the full tube is discrete. Off that set evaluation lands in $W_{\F}$ away from the deleted divisor. Thus if $\pi(q)\notin\Delta$, every spatial projection satisfies the holomorphic coefficient hypothesis of Lemma~\ref{bdh:mero}.
The normal classes of $\partial_w F_i(t,0)$ are Bott parallel along $f$,
and in the transverse coordinates, the singular values of the matrix with $\partial_w F_i(0,0)$ as column vectors lie between $c's$ and $C's$.
The constants $c,c',C'$ depend only on the dimension. The threshold for $L$ may depend on $q$, the transversal, the coordinates and the frame.
\end{theorem}

\begin{proof}
As shown in the proof of Theorem~\ref{tube:main}, if some regular point were missing, one would obtain an analytic end by means of a flow box, and if a point were added, one would also obtain an analytic end by Lemma~\ref{tube:collar}.
Since the leaf misses the deleted divisor, puncturing the tube leaves this central plane unchanged. Thus $f$ can be identified with evaluation on the whole central fiber.

Put $\eta={\delta_0}/(4\sqrt m)$, where ${\delta_0}$ is taken from Lemma~\ref{pbid:product}.
By convexity in $\log s$ and the vanishing of the Lelong number, we can choose a point with $|x_0|\le\eta s$ such that $u(x_0)=M(\eta s)=M(s)+o(1)$.
For each standard basis vector $e_i$, applying the submean inequality on the circle in this direction centered at $x_0$ and of radius ${\delta_0} s/2$, we get
\[
  v_i=\frac{x_0}{{\delta_0} s}+\frac{e^{\mathrm i\theta_i}}{2}e_i,
          \qquad u({\delta_0} sv_i)\ge u(x_0)
\]
for some angle $\theta_i$.
The norm of the difference between the matrix with these vectors as columns and half of some unitary matrix is at most $1/4$, hence its singular values lie in $[1/4,3/4]$.
By the ball submean inequality, in the ball of radius $1/(16\sqrt m)$ around each $v_i$ the set of $v$ with $u({\delta_0} s v)>u({\delta_0} s v_i)-1$ has positive Lebesgue measure. Choose such a $v$ in a direction allowed in \S\ref{lseven:lines}, and replace $v_i$ by this $v$. The matrix changes in norm by at most $1/16$, so the columns still have norm less than one and the least singular value stays bounded below.

On the disk $x=sv_i y$ ($y\in\mathbb D$), take the lift of $V$ along the section,
then we have $r_y\ge B=e^{-M(s)}$ and $r_{\delta_0}\le e^2B$ for all sufficiently small $s$.

Put $y={\delta_0} w$ and apply Lemma~\ref{pbid:product}.
Identify the central fiber of the whole covering tube with the given affine covering,
then each central parametrization is univalent on $D_{c_1B}$, fixes zero and has derivative one at zero.
By Koebe's theorem, taking $c=c_1/4$, its inverse exists on $D_R$.
In each product, precompose \emph{all} the disks in it with the inverse of the central parametrization of this product,
then after applying the evaluation map we get the same central map $f$ in all the $m$ products.
The central fiber misses $I$. By the choice of directions and the product embeddings the inverse image of $I$ is discrete on each product. Restricting the projective tuples gives meromorphic maps holomorphic near the central disk, with the asserted properties by \S\ref{lseven:lines}.
Their initial column vectors are ${\delta_0} sv_i$.
In flow boxes along the disks, for a fixed nearby parameter $w$, the plaque label is constant in $t$,
and differentiation with respect to $w$ gives Bott parallel normal classes.
\end{proof}

\subsection{Recovery of the normal column vectors from spatial variations}\label{bdb:sec}

Let $W$ be a smooth projective variety of dimension $m+1$, equipped with a rational line foliation regular on $W^\circ$. Suppose that the projection $\pi:W\to X$ to the surface in \S\ref{bdh:sec} is a morphism, and that as described in \S\ref{stube:setup}, its derivatives of the first $m-1$ orders along the field give a dominant and generically finite rational map to $X_{m-1}$ ($X$ when $m=1$).
Fix smooth metrics on $TW$ and on the saturated line bundle $B_W$ of the field.

On a Zariski dense integral immersion $y:\C\to W^\circ$, let $f=\pi y$, and take a normal frame $v_j$ parallel with respect to the Bott equation, namely a frame obtained by transport by the differentials of the holonomy transformations.
We take as center a marked point satisfying $f(0)\notin E\cup\Delta$, $f'(0)\ne0$ and $\operatorname{rank}d\pi_{y(0)}=2$.

Suppose that for each $R$ in some unbounded sequence, we are given meromorphic maps $F_i:D_R\times\mathbb D\dashrightarrow X$ ($1\le i\le m$), satisfying the coefficient hypothesis of Lemma~\ref{bdh:mero}, holomorphic near the central disk $F_i(z,0)=f(z)$, and at the same time a matrix $C_R=(c_{ji})\in\mathrm{GL}_m(\C)$, such that
\begin{equation}\label{bdb:input}
   \partial_wF_i(z,0)\equiv
       d\pi\Big(\sum_j c_{ji}v_j(z)\Big)
                \pmod{\C f'(z)},\qquad
             \log^+\|C_R^{-1}\|\le L_R .
\end{equation}
We require the above congruence to hold only where $f'\ne0$. Since changing the lift or adjusting the time parameter only adds some multiple of $f'$, the variations in Theorem~\ref{pbid:main} all satisfy this formula after projection, with $C_R$ the initial normal matrix.

\begin{theorem}\label{bdb:main}
Under the above assumptions, let $H_W$ be a fixed very ample class. Then there exists a fixed $c>0$ such that
\begin{equation}\label{bdb:bound}
  T_{H_W}(y,cR)+\sum_{j=1}^m M_{cR}\log^+\|v_j\|
                \le C(1+L_R).
\end{equation}
Here $M_r$ denotes the circular mean, and for the normal norm we take the quotient norm. The constants may depend on the map and the fixed data. The same upper bound also holds for the means at all $1\le r\le cR$, without removing any exceptional radii.
\end{theorem}

\begin{proof}[Proof of Theorem~\ref{bdb:main}]
By the rank assumption, the row vector $J=(f'(0)\wedge d\pi(v_j(0)))_j$ is nonzero. Since $J=(JC_R)C_R^{-1}$, at least one component of $JC_R$ has norm not less than $ce^{-L_R}$. For the corresponding $F_i$, by \eqref{bdb:input} and $f(0)\notin E\cup\Delta$ we get
$B_{F_i}(0,0)\ge c'e^{-L_R}$.
On the central disk, the second tuple in Lemma~\ref{bdh:mero} represents $f$ under the $H$-embedding, and its common zeros contribute a positive divisor, so that $dd^c\log B_{F_i}(\cdot,0)\ge f^*c_1(H)/s$.
By Jensen's formula at radius $R/2$ together with \eqref{bdh:cost}, we thus get
$T_H(f,R/2)+\log R\le C(1+L_R)$.

\paragraph{The field of functions of restricted growth.}
For a fixed meromorphic function $h$ on $\C$, we use the characteristic function $T_h$ of $[1:h]$ in \S\ref{sjc:sec}. By Jensen's formula, for $r\ge1$ we have
$T_h(r)=M_r\log^+|h|+N_\infty(h,r)+O_h(1)$.
For all sufficiently large $r$, we have
\begin{equation}\label{bdb:cauchy}
              T_{h'}(r)\le C_h(1+T_h(2r)).
\end{equation}
In fact, for a nonconstant $h$, the poles of $h'$ are bounded with multiplicity by twice the pole divisor of $h$. The logarithmic derivative lemma applied to $h'/h$ gives $T_{h'}(t)\le C_h(1+T_h(t))$ outside a set of finite logarithmic measure, since $\log t=O_h(1+T_h(t))$. When $r$ is sufficiently large, the logarithmic measure of the tail of this exceptional set is less than $\log 2$, hence we can take $t\in[r,2r]$ satisfying this estimate and use monotonicity. For a constant function, this estimate clearly holds.

The fixed functions satisfying $T_h(cR)=O(1+L_R)$ for some $c>0$ form a differential field. Up to an additive constant, the characteristic functions of the sum and the product do not exceed the sum of the characteristic functions, taking the reciprocal leaves $T_h$ unchanged, and \eqref{bdb:cauchy} allows us to halve $c$.
This field is relatively algebraically closed in the field of meromorphic functions. For a root of $h^l+\sum_{j<l}a_jh^j=0$, combining the bound for the roots with the comparison of the orders of poles gives
$T_h(t)\le\sum_j T_{a_j}(t)+O(1)$.

\paragraph{Height of the lift.}
Choose rational functions $x,u$ giving local coordinates on some dense open set of $X$, interchanging the two if necessary, so that $dx$ is nonzero along the projected line at a general point.
Normalize the rational vector field by $Vx=1$, and let $u_i=V^iu$.
In the following we omit the notation of composition with $y$, so that we have $g=x'$, $y'=gV$ and $u_{i+1}=u_i'/g$. By Jensen's formula, $x,u$ belong to the above differential field, and thus $x,u_0,\ldots,u_{m-1}$ also belong to this field. By the assumption on the tower, these functions form a transcendence basis, hence every rational function on $W$ evaluated along $y$ belongs to this field. In particular, there exists some $c_1>0$ such that
\begin{equation}\label{bdb:proj}
                T_{H_W}(y,c_1R)\le C(1+L_R)
\end{equation}
since, from the maximal order of poles and the logarithm of the norm on the boundary, we see that up to an additive constant, the projective characteristic function is bounded above by the sum of the characteristic functions of the affine coordinate ratios.

\paragraph{Normal column vectors.}
Let $\omega=dx\wedge du$, $\lambda_j=\omega(f',d\pi(v_j))$ and $\zeta_i=\omega(f',\partial_wF_i(\cdot,0))$.
Choose $\ell$ such that $h_\ell(f(0))\ne0$. Then $\zeta_i^s$ is the product of the fixed meromorphic function $A=(\omega^s/\tau_\ell)\circ f$ and the holomorphic coefficient of $F_i^*\tau_\ell$ on the central disk. The identity holds first away from the boundary and continues meromorphically through all hits. By Lemma~\ref{bdh:mero}, this coefficient is bounded by $CR^{-s}$ on $D_{R/2}$.
Thus together with $\lambda=\zeta C_R^{-1}$, on this disk we get
$|\lambda_j|^s\le Ce^{sL_R}|A|$, where both $\lambda$ and $A$ are fixed.
Comparing the orders of poles and the circular means, and applying Jensen's formula on $X$ to estimate $T_A$, we get for $1\le t\le R/2$
\begin{equation}\label{bdb:top}
       s T_{\lambda_j}(t)\le T_A(t)+sL_R+O(1)\le C(1+L_R).
\end{equation}

The rows $\theta_i=du_{i-1}-u_i\,dx$ linearly independent at a general point all annihilate $V$, and for $i<m$ satisfy $\Lie_V\theta_i=\theta_{i+1}$.
Since the transverse components of the parallel column vectors in a flow box are constant, we have
\begin{equation}\label{bdb:rows}
  \theta_1(v_j)=\lambda_j/g,\qquad
  \theta_{i+1}(v_j)=g^{-1}\partial_z(\theta_i(v_j)).
\end{equation}
Thus $\det(\theta_i(v_j))=
g^{-m(m+1)/2}\det(\partial_z^{\,i-1}\lambda_j)$.
By \eqref{bdb:top}, all the matrix entries belong to the same field as above.
Choose rational vector fields $Y_i$ satisfying $\theta_k(Y_i)=\delta_{ki}$,
then $\sum_i\theta_i(v_j)Y_i$ is a lift of $v_j$ at a general point. Clearing the poles of $Y_i$ by a fixed section of some multiple of $H_W$, and then applying Jensen's formula, we get
$M_t\log^+\|Y_i\circ y\|\le C(1+T_{H_W}(y,t))$.
Taking the quotient norm and combining the monotonicity of the characteristic functions with \eqref{bdb:proj}, we see that there exists a common $c>0$ such that \eqref{bdb:bound} holds for all $1\le t\le cR$.
\end{proof}

\subsection{A growth bound valid for all radii}\label{bdg:sec}

\begin{theorem}\label{bdg:main}
Suppose that at almost every ordinary parabolic marked point on $W$ in \S\ref{bdb:sec}, the assumptions of Theorems~\ref{prate:main} and~\ref{pbid:main} both hold, and the same Poincar\'e weight is used in the corresponding frames.
Suppose further that all proper algebraic subsets are of measure zero. Then almost surely, for any fixed Bott basis along the covering plane $y$ and $r\ge2$, we have
\begin{equation}\label{bdg:all}
 \mathcal B(r):=1+T_{H_W}(y,r)+
   \sup_{1\le t\le r}\sum_j M_t\log^+\|v_j\|
       =O_{y,v}\big(r^2(1+\log r)^2\big).
\end{equation}
\end{theorem}
\begin{proof}
Choose a marked point $p$ satisfying $\pi(p)\notin E\cup\Delta$ on the open set of the graph,
then the rank condition and the velocity condition in \S\ref{bdb:sec} both hold.
Denote by $R_L$ the radius in \eqref{pbid:R}. Since $u(p)=-\infty$ and $u$ is upper semicontinuous, we have $R_L\to\infty$.
From the initial column vectors we see that $\log^+\|C_{R_L}^{-1}\|\le L+O_p(1)$,
so that by Theorem~\ref{bdb:main} we get $\mathcal B(cR_L)\le C_p L$.
Comparing the two maxima by means of Theorem~\ref{prate:main}, we get
\begin{equation}\label{bdg:basic}
       \mathcal B(c_p\exp(-F(p,e^{-L})))\le C_p L .
\end{equation}
Take $L=2^n$. Since $p$ is a pole, the corresponding radii $r_n$ increase to infinity. By \eqref{prate:H} and the summability for $\epsilon=1$, when the index is sufficiently large we have
$2^n=c_p^{-2}r_n^2 H_{2^n}\le c_p^{-2}r_n^2 n^2$.
Thus for $r_n\le r<r_{n+1}$, we have $n=O_p(1+\log r)$ and
$\mathcal B(r)\le C_p2^{n+1}$, from which follows \eqref{bdg:all}.

After any fixed affine change of the origin and the scale on the same plane, the above growth bound still holds. In fact, the proof of Theorem~\ref{bdb:main} shows that at the same fixed fraction of the radius $R_L$, the characteristic functions of the finitely many meromorphic functions $\theta_i(v_j)$ are all bounded above by $C_p L$. Decreasing $c_p$ in \eqref{bdg:basic} suitably, we can include these characteristic functions as well, and the same argument of dyadic subdivision then gives the above growth bound for them. For any one of these characteristic functions or $T_{H_W}$, the mass on the disk of radius $r$ does not exceed the characteristic function at radius $2r$ divided by $\log 2$. Thus, by the inclusion of disks under the affine change and integration starting from radius one, we see that this growth bound is preserved. Repeating the estimate of the rational lifts with $Y_i$ in \S\ref{bdb:sec}, we then get the bound for the circular means about the new center.
\end{proof}

\subsection{Absence of periods on almost every leaf}\label{pcy:sec}

We first estimate the spatial area of the strips cut out by the Wronskian, and then exclude cylinders by interchanging the marked points.

\subsubsection*{Period group and spatial projection}

We continue to use the projective model, foliation and projection in \S\ref{bdb:sec} satisfying the assumption on the tower. Let $R$ be a directed closed positive current of bidimension $(1,1)$ and finite trace carried by $W^\circ$. Suppose that with respect to its transverse measure, almost every leaf is Zariski dense in $W$ and has the plane as its covering space. We assume moreover that almost every such leaf misses $L$ throughout and that $\mathcal J$ is regular on $W\setminus L$, as supplied by Proposition~\ref{log:miss}.

\begin{theorem}\label{pcy:main}
Almost every such leaf is simply connected. In particular, its affine covering map to $W^\circ$ is an injective immersion.
The spatial projection may still map different points to the same point.
\end{theorem}

\subsubsection*{Spatial Wronskian and cylindrical mean}

Let $h=m(m+1)/2$. On the whole of $W_{\F}$ (including the points outside $W^\circ$), take a local frame $V$ of $B_W$, and near the projected point take a local frame $\chi$ of $K_X$. Let
\[
 \alpha_0(\xi)=\chi(d\pi V,d\pi\xi),\qquad
 \alpha_{j+1}=\Lie_V\alpha_j .
\]
These rows all annihilate $V$. Since $\Lie_{aV}\alpha=a\Lie_V\alpha+\alpha(V)\,da$, under the change $(V,\chi)\mapsto(aV,b\chi)$, modulo the preceding rows, the $j$-th row is multiplied by the factor $a^{j+1}(b\circ\pi)$.
The exterior product of the first $m$ rows defines a section $A_m$ of $\det N^\vee\otimes (B_W^\vee)^{\otimes h}\otimes\pi^*K_X^{-m}$, where on the regular locus we have $N=TW/B_W$.
When $Vx=1$ and $\chi=dx\wedge du$, these rows are precisely the rows in \eqref{bdb:rows} linearly independent at a general point, hence $A_m\ne0$.

On the covering plane write $y'=gV$, and take a parallel normal basis $v_i$. The spatial Wronskian
\[
 \mathcal W=g^h\det(\alpha_j(v_i))_{0\le j<m,\,1\le i\le m}
                                  (\chi\circ f)^{-m},\qquad f=\pi y,
\]
is a section of $f^*K_X^{-m}$. By Zariski density, $\mathcal W$ is not identically zero. Since $g$ is a unit, the divisor of $\mathcal W$ is $y^*(\Div A_m)$.
By \eqref{bdb:rows}, in the above rational coordinates, it is expressed in the dual frame as the Wronskian of the $\lambda_i$. After a change of basis $C$ and pullback by $z=\alpha z'+\beta$, it is multiplied by the factor $\det C\,\alpha^h$.

To take account of hits of the boundary use the combined meromorphic section
\begin{equation}\label{lseven:combined}
 S=A_m^{\otimes s}\otimes\pi^*
         \left(\frac{\sigma_E^m}{\sigma_\Delta^{sm\delta}}\right).
\end{equation}
It is holomorphic off $L$. Indeed, at a general point of a prime there with local parameter $t$, write $\alpha_0=t^l\beta$ where $l$ is the minimum of the coefficient orders. Evaluation of $\mathcal J$ on $V$ and each coordinate vector gives
\[
 s l+\operatorname{ord}\pi^*E-s\delta\operatorname{ord}\pi^*\Delta\ge0 .
\]
By the Leibniz rule the rows $\Lie_V^j(t^l\beta)$ are obtained from the rows $\Lie_V^j\beta$ by a triangular matrix with diagonal entries $t^l$. Thus $A_m$ is divisible by $t^{ml}$ even when $Vt$ is a unit. This excludes every divisorial pole off $L$, and Hartogs' theorem gives extension over the remaining codimension two set using $\det N^\vee=K_W\otimes B_W$ on the regular locus.

On each of the indicated covering planes put
\[
 b_*=\frac1s\log\left\|\mathcal W^{\otimes s}
         \otimes f^*\left(\frac{\sigma_E^m}{\sigma_\Delta^{sm\delta}}\right)
         \right\|,\qquad \mu=f^*c_1(H).
\]
The norm is that of $f^*(-mH)$. The expression inside it is holomorphic and has divisor $y^*(\Div S)$ because the speed and the parallel frame are invertible. Thus $b_*$ is intrinsic up to an additive constant. Its differential and distributional Hessian descend to the leaf even when the basis does not. Poincar\'e--Lelong, including the zeros over the boundary, gives
\begin{equation}\label{pcy:curv}
 dd^c b_*=\frac1s[y^*(\Div S)]
                             +\frac ms\mu\ge \frac ms\mu .
\end{equation}
The logarithmic singularities of $b_*$ are locally integrable.
On a dense plane or cylinder, $\mu$ is positive outside some discrete set, and applying \S\ref{srf:nev} to the embedding given by $H$ we see that its mass is infinite.

\begin{proof}[Proof of Theorem~\ref{pcy:main}]
The group of deck transformations acts freely on $\C$, hence must act by translations. If its rank is two, we would get a compact leaf, contradicting density. On a cylinder normalize a primitive period to be $i$. In this argument, $\mu$ denotes the spatial area descending to $\C/i\mathbb Z$, hence only one period is counted in taking the pushforward by $\Re z$. Let
\[
 B(t)=\int_0^1 b_*(t+iu)\,du,\qquad
 E_j=\{t:\max_{\pm}|B(t\pm1)-B(t)|\le j\}.
\]
Since $|\log|u||$ is integrable near zero, this mean is continuous even when passing through logarithmic poles. Since $b_*(z+i)-b_*(z)$ is a constant, subtracting from $b_*$ a linear function of $\Im z$ makes it periodic, and this changes $B$ only by a constant. Taking the mean over one period after applying the Laplace operator, by \eqref{pcy:curv} we get
$B''\ge(2\pi m/s)(\Re z)_*\mu$.

Changing the origin induces a translation of the real coordinate, and the above mean after translation differs by a constant.
Reversing the period induces a reflection of the real coordinate, and the mean likewise differs only by a constant. Thus the strip over $E_j$ is intrinsic. To check whether a marked point lies in this region, we need only take it as the origin.
Lemma~\ref{ptr:lift} enumerates the lifts of this marked point in a measurable way, so that we can detect whether there is a nonzero period and choose a shortest period, whose sign is determined by the order of enumeration. Under the normalization thus obtained, by Bott transport along the lifted line segments and integration we see that the three means at $0,\pm1$ are all measurable.

For two points in $E_j$ satisfying $a\le b$, take the function identically one on $[a,b]$ and decreasing linearly to zero within a unit length on each side, and test $B''$ against it by means of smooth approximation. We get
\[
 B''([a,b])\le B(b+1)-B(b)+B(a-1)-B(a)\le2j .
\]
Exhausting this strip, we get $\mu((\Re z)^{-1}E_j)\le sj/(\pi m)$.

Apply the recurrence in \S\ref{amax:sec}, taking both measures to be $\mu$ and counting each marked point only once. By compactness of $W$, its total mass on the plaques is finite, while its mass on each dense cylinder is infinite.
Thus each strip is of measure zero. These strips exhaust all the cylinders, and on them $\mu$ is equivalent to the plaque area.
\end{proof}

\subsection{Normal column vectors in finite charts}\label{stube:sec}

\begin{proof}[Proof of Theorem~\ref{stube:main}]
Theorem~\ref{para:main}, the trace bound in the ordinary small charts and $K^+\cdot R=0$ imply the assumptions of Theorems~\ref{pke:main} and~\ref{prate:main}.
On the common open set off $L$, using the canonical trivialization of the correction, the identified frames give the same Poincar\'e weight. By Corollary~\ref{iend:leaf} and Theorem~\ref{tube:main} together with Proposition~\ref{log:miss}, almost every ordinary leaf contains no analytic end, its covering plane is the whole fiber after deletion and covering, and is disjoint from $I$. Apply Theorems~\ref{pbid:main} and~\ref{bdg:main} on $W$, and obtain injectivity by Theorem~\ref{pcy:main}. After removing finitely many algebraic exceptional sets and imposing countably many summability conditions, there still remains a common set of full measure. On a fixed plane, the change between any two parallel bases is a constant matrix.

Use the adapted charts of \S\ref{quo:sec} from now on for the normal metrics. Let $W^*$ be $W^\circ$ with the strict transforms of the marked invariant primes removed. Over this smooth open set the adapted charts have no branch divisor by Theorem~\ref{log:charts}, hence are unramified by purity of the branch locus. Typical planes remain in $W^*$ by Proposition~\ref{log:miss}. Take a tuple of sections $\sigma$ of some power of $H_W$ such that their common zero set is $W\setminus W^*$, and scale it to satisfy $\|\sigma\|\le1$. If the complement is empty, take a constant tuple. Applying Jensen's formula to some section among them nonzero at $y(0)$, we get
\[
       M_t(-\log\|\sigma\circ y\|)\le C_y+C T_{H_W}(y,t).
\]
On compact coordinate blocks, since the first derivatives are bounded, the ball with center $p\in W^*$ and radius $c\|\sigma(p)\|$ is still contained in $W^*$, where in choosing $c$ we also use a Lebesgue number of the cover formed by the pullbacks of the quotient chart neighborhoods. This ball is simply connected, hence on it $w$ can be lifted through the free covering to some bounded chart. By the Cauchy estimate we get the bound for the derivative
$C/\|\sigma(p)\|$. Taking the infimum over all lifts, we see that this bound also holds on the normal quotient bundle. The isomorphism on the common open set identifies the Bott transports on both sides, hence on changing to the norm in the chart, each positive part of the logarithm increases by at most $C-\log\|\sigma(p)\|$.
Combining this with \eqref{bdg:all} gives the desired estimate.
\end{proof}

\section{Area growth of order at most one}\label{main:order}\label{srf:predrop}

Theorem~\ref{stube:main} bounds the order of growth of $T_{H_W}(y,r)$ by two. To lower this bound to one,
we compare the area with the curvature of the spatial Wronskian.
We use the transverse measure of $R_W$ on $W^\circ$.
For a Zariski dense ordinary plane $y:\C\to W^\circ$ missing $L$, let
$f=\pi y$, take $\omega=y^*c_1(H_W)$ under the embedding metric, and define from
the combined potential $b_*$ in \S\ref{pcy:sec}
\[
 F=2\partial_z b_*,\qquad
 \lambda=dd^c b_*=\frac{\Delta_z b_*}{2\pi}\,dA .
\]
An affine change of the source coordinate or a change of Bott-parallel basis adds only a constant to $b_*$. Hence both $F\,dz$ and $\lambda$ are intrinsic, and in the sense of distributions they satisfy
$\partial_{\bar z}F=\pi\lambda$.

Theorem~\ref{aog:main} controls the holomorphic part of $F$ by means of recurrence,
estimates the upper bound for the growth of $\lambda(D_r)$ by packing,
and then transfers this upper bound to $\omega(D_r)$ by a maximal inequality.
We verify the various hypotheses in \S\ref{ala:sec}.

\begin{theorem}\label{ala:main}
Under the setting of Theorem~\ref{stube:main}, on almost every ordinary plane, for every $\epsilon>0$, we have
\[
 \lambda(D_r)+\omega(D_r)+T_{H_W}(y,r)+T_H(f,r)
                       =O_{y,\epsilon}(r^{1+\epsilon}).
\]
For any given countable family of intrinsic positive measures with finite total plaque mass,
the disk masses satisfy the same bound on a set of full measure common to that family, with constants depending also on the measure. The above two assertions hold for each fixed transported probability lift,
in which case the family may contain at the same time pullback measures and measures depending on the lift.
\end{theorem}

\subsection{A local logarithmic estimate for the Cauchy field}\label{plf:sec}

Cuf\'{\i}, Tolsa and Verdera \cite{CTV},
in their exposition of the Jones--Wolff theorem \cite{JW},
estimated the integral of $\log|\nabla g|$ on enclosing level curves with respect to the normal flux of the Green function $g$.
In the present case, the positive source may intersect many level sets. We integrate over all these level sets,
and close the open arcs along the boundary of the disk.

Let $\mu$ be a locally finite positive measure on a plane open set $\Omega$,
$F\in L^1_{\rm loc}(\Omega)$, and suppose that $\partial_{\bar z}F=\pi\mu$ in the sense of distributions.
Denote by $dA$ the area element, by $ds$ the arc length element, and write $2\partial_z=\partial_x-i\partial_y$.
On any disk $D'\Subset\Omega$,
by the Cauchy kernel identity and Weyl's lemma we get
\begin{equation}\label{plf:rep}
           F(z)=H(z)+\int_{D'}\frac{d\mu(a)}{z-a}
\end{equation}
where $H$ is holomorphic on $D'$. At each point satisfying the growth condition below,
summing over dyadic annuli gives absolute convergence. We use this representative at these points.
This representative is independent of the choice of $D'$. The change in the integral is holomorphic near the point,
and cancels the change in $H$ almost everywhere, hence cancels it everywhere in this neighborhood.

\begin{theorem}\label{plf:reflect}
Under the above setting, we have
\begin{equation}\label{plf:zero}
 \mu\big\{x:\ F(x)=0,\quad
       \mu(D(x,r))=O_x(r^{1+\alpha})
          \text{ for some }\alpha>0\big\}=0 .
\end{equation}
\end{theorem}

\begin{proof}
Otherwise, by countable exhaustion we can choose a compact set
$E\subset D'$ of positive mass consisting of such zeros, so that for sufficiently small $r$ we have uniformly
$\mu(D(x,r))\le Cr^{1+\alpha}$ (where $0<\alpha<1$).
Measurability follows by testing rational radii and truncating the kernel in \eqref{plf:rep}.
By the differentiation theorem for measures choose a disk $B\Subset D'$ such that
$\mu(B\setminus E)<(\alpha/2)\mu(B\cap E)$, and then take concentric disks
$B_0\Subset B_1\Subset B_2\Subset B$ such that
$\mu(B\setminus E)<\alpha\mu(B_0\cap E)$.

Let $\psi_\epsilon$ be a smooth probability density obtained by scaling from the unit disk to $D(0,\epsilon)$,
and locally let $\mu_\epsilon=\mu*\psi_\epsilon$ and
$F_\epsilon=F*\psi_\epsilon+c_\epsilon$.
By Sard's theorem choose a constant satisfying $|c_\epsilon|\le\epsilon$ so that zero is a regular value of $F_\epsilon$ on $B$.
Then on $B$ there exists a smooth real-valued function $u$ satisfying $F_\epsilon=2\partial_z u$ (since $\Re(F_\epsilon dz)$ is a closed form),
and we have $\Delta u=2\pi\mu_\epsilon$.
Write $g=|F_\epsilon|=|\nabla u|$. By \eqref{plf:rep} we get
\[
  \|g\|_{L^{3/2}(B)}+\epsilon\sup_B g\le C,\qquad
  \sup_{B\cap D(E,\epsilon)} g\le C\epsilon^\alpha.
\]
Here $D(E,\epsilon)$ denotes the $\epsilon$-neighborhood of $E$.
The first two estimates follow from the fact that $1/z$ locally belongs to $L^{3/2}$,
and its regularization is $O(1/\epsilon)$. To prove the last upper bound, for the argument take a point
$x\in E$ at a distance at most $\epsilon$ from it, and subtract $F(x)=0$.
The contribution of the holomorphic part is $O(\epsilon)$.
On $|a-x|\le4\epsilon$, sum the absolute value of the original kernel over dyadic scales,
and use the upper bound after regularization. Farther away sum
$C\epsilon/|a-x|^2$ over dyadic scales. The contributions of both parts are $O(\epsilon^\alpha)$.

By radial integration choose an intermediate concentric disk $B_1\Subset D\Subset B_2$
such that its boundary avoids the critical points and satisfies
$\int_{\partial D}(g+g|\log g|)\,ds\le C$.
Away from the critical points let $\kappa=\operatorname{div}(\nabla u/g)$. Then we have
\[
 \int_D(1+\log g)\Delta u\,dA
  =\int_{\partial D}\log g\,\partial_n u\,ds+\int_D \kappa g\,dA .
\]
In fact, it suffices to expand $\operatorname{div}(\log g\,\nabla u)$ and remove small disks around the finitely many nondegenerate critical points.
Near these points, for fixed $\epsilon$, $g$ is of the same order as the distance to the critical point,
hence the flux on the inner boundaries tends to zero, and all the integrals converge.

If the regular level curves are oriented so that the sublevel set is on the left, then
$\kappa$ is the signed turning angle per unit arc length. By Sard's theorem, almost every level set
in $\overline D$ consists of finitely many closed curves and arcs transverse to the boundary.
By the strong maximum principle, each closed curve bounds a disk on which $u$ is strictly less than the level value,
hence its orientation is counterclockwise and its turning angle is $2\pi$. Closing an arc by a boundary arc,
we get a Jordan curve whose total turning angle is $\pm2\pi$, with the absolute value of the turning angle at each of the two corners at most $\pi$,
and the absolute value of the turning angle on the boundary arc at most $2\pi$.
Hence the contribution of each original arc is at least $-6\pi$.
Counting the arcs by half the number of boundary intersection points, and applying the coarea formula in the interior of $D$ and on its boundary, we get
$\int_D\kappa g\,dA\ge-3\pi\int_{\partial D}g\,ds$.

From this we get $\int_D(1+\log g)\mu_\epsilon\,dA\ge-C$. However, for sufficiently small $\epsilon$,
the mass coming from $E\cap B_0$ all falls inside $D$ after regularization, and only the mass coming from $B$ can enter
$D$. Applying $g\le C\epsilon^\alpha$ to the part coming from $E$ and $g\le C/\epsilon$ to the remaining part, we get
\[
 \int_D(1+\log g)\mu_\epsilon\,dA
 \le C+\big(\mu(B\setminus E)-\alpha\mu(E\cap B_0)\big)\log(1/\epsilon)
 \longrightarrow-\infty ,
\]
a contradiction.
\end{proof}

\subsection{Entropy and packing for any exponent greater than one}\label{ped:sec}

Write $D_r=D(0,r)$, and denote by $dA$ the plane area element.
As in Furstenberg's study of rescaled measures \cite{Furst} and the method of local entropy averages of Hochman and Shmerkin \cite{HS},
we sample a point and a dyadic scale, and use the Poisson semigroup to compare two sampling distributions,
while controlling the far part of the Cauchy integral.

\begin{lemma}\label{ped:pack}
Fix $1<d\le2$. There exists a constant $\delta=\delta(d)>0$
such that for all sufficiently large $R$ and all $2\le K\le R^\delta$ the following property holds.
Let $\mu$ be a positive measure on $D_8$, and let $F$ be locally integrable and satisfy
\begin{equation}\label{ped:source}
 \partial_{\bar z}F=\pi\mu,\qquad
 \mu(D_8)+\int_{D_8}|F|\,dA\le R^{d+\delta}.
\end{equation}
Let $E\subset D_1$ be measurable. Suppose that for each $p\in E$ we have
\begin{equation}\label{ped:marks}
 d\mu\ge K^{-1}R^2dA\quad\text{on }D(p,1/(KR)),\qquad
 R\int_{D(p,1/R)} |F|\,dA\le K .
\end{equation}
Then $|E|\le R^{d-2-\delta}$.
\end{lemma}

\begin{proof}
If the conclusion does not hold, we can take a sequence of counterexamples satisfying
$\delta\downarrow0$ and $R\to\infty$, where $K=R^{o(1)}$,
$|E|\ge R^{d-2-o(1)}$, and the upper bound in \eqref{ped:source} is $R^{d+o(1)}$.
Extend $\mu$ by zero, and let
\[
 m=\mu(D_8)+R^{d+\delta},\quad
 \lambda=(\mu+R^{d+\delta}\delta_{10})/m,\quad
 \nu=|E|^{-1}\mathbf1_E\,dA .
\]
The extra atom will be used to control the holomorphic remainder.
Taking a countable subcover in \eqref{ped:marks}, we get
$\nu\le Km(R^2|E|)^{-1}\lambda\le R^{o(1)}\lambda$.

\paragraph{Choosing the scale.}
The plane Poisson semigroup $P_t(x)=t/(2\pi(t^2+|x|^2)^{3/2})$
satisfies $P_t*P_u=P_{t+u}$. Let $s_j=2^{-j}$,
$n=\lfloor\log_2 R\rfloor$, and define
\[
 T_j=s_j^2(P_{s_j}*\lambda),\qquad I_j=-\log_2 T_j .
\]
On $E$, from the expression of the kernel we see that $I_0=O(1)$ and $0\le I_{j+1}-I_j\le3$.
At the last scale, from the marked disks we get $T_n\ge c/(K^3m)$,
while $\int T_n\,d\nu\le s_n^2/|E|\le R^{-d+o(1)}$,
hence by Jensen's inequality we have $\int I_n\,d\nu=dn+o(n)$.

Independently sample $p\sim\nu$ and $k$ uniformly distributed on $0,\ldots,n-1$.
Let $a=(1+d)/2$. If
\begin{equation}\label{ped:desc}
 T_j(p)\le 2^{-a(j-k)}T_k(p)\quad(k\le j\le n),
\end{equation}
then we call $p$ a good point at scale $k$.
The probability of this event has a positive lower bound. In fact,
the successive increments of $\min_{k\le j\le n}(I_j-aj)$ all lie in $[0,3]$,
and can be nonzero only when \eqref{ped:desc} holds. For it to increase strictly,
the old minimum must be attained at $k$, and the next term $I_{k+1}-a(k+1)$ gives an upper bound for the new minimum.
The sum of these increments is at least $I_n-an-I_0$,
whose expectation is at least $(d-a)n+o(n)$.

\paragraph{Comparing the two measures.}
Write $a_j=P_{s_j}*\nu$, $b_j=P_{s_j}*\lambda$,
$\mathcal H_j=\int a_j\log(a_j/b_j)\,dA$. By the domination relation between the measures, we have uniformly $0\le \mathcal H_j=o(n)$.
Let $s=s_k$, $\epsilon=2^{-L}$, add independent increments to $p\sim\nu$,
and construct the likelihood ratio
\[
 p\xrightarrow{P_{\epsilon s}}z\xrightarrow{P_{(1-\epsilon)s}}y,
 \qquad Z=\frac{b_{k+L}(z)a_k(y)}{a_{k+L}(z)b_k(y)} .
\]
Given $k,y$, the conditional density of $z$ is
$a_{k+L}(z)P_{(1-\epsilon)s}(y-z)/a_k(y)$.
Multiplying by the weight $Z$ amounts to replacing $a$ in both places by $b$, thus giving the conditional distribution with $\lambda$ as the initial distribution.
In particular, $\mathbf E(Z\mid k,y)=1$.
Integrating $-\log Z$ under the original distribution, we get
\[
 \mathbf E(Z-1-\log Z)=\frac1n\sum_{k=0}^{n-1}(\mathcal H_{k+L}-\mathcal H_k)
                 \le (L/n)\sup_j \mathcal H_j=o(1)
\]
where the integer $L\to\infty$ grows sufficiently slowly.
Since on $(0,1/2]$ we have $x-1-\log x\ge\log 2-1/2$,
the probability that $Z\ge1/2$ and $|z-p|\le s\sqrt\epsilon$ hold simultaneously tends to one.
Given $k,p$, the displacement $y-p$ has density $P_s$,
so the probability lost by excluding the scales at both ends and the event $|p-y|>Hs$ is at most
$2\beta+O(1/n)+O(1/H)$. Choose $\beta>0$ sufficiently small
and $H$ sufficiently large so that when $n$ is sufficiently large, this loss is less than
half the lower bound for the probability of \eqref{ped:desc}. Then by taking conditional probabilities,
we can fix an index satisfying $\beta n\le k\le(1-\beta)n$ and a point $y$ such that the conditional probability that $p$ is a good point,
$Z\ge1/2$, $|z-p|\le s\sqrt\epsilon$ and $|p-y|\le Hs$
hold simultaneously is $\ge c>0$, and this lower bound is independent of $R$.

Let $S(v)=(v-y)/s$. The integral of the function $P_1$ with respect to the measure $\sigma_R=S_*\lambda/T_k(y)$
is one, thus giving a uniform upper bound for the mass on each compact set.
Extract a subsequence so that it converges vaguely to $\sigma$. Restrict the conditional distribution to the above joint event without normalization.
Since the supports are uniformly bounded, we may pass to a further subsequence along which the restricted laws of $S(p)$ and $S(z)$ converge. Their limits coincide since $|S(p)-S(z)|\le\sqrt\epsilon$, and the common limit $\sigma_0$ is nonzero by the uniform lower bound on the conditional probability of the joint event. Since on this event $1\le 2Z$, the restricted law of $S(z)$ is bounded above by
$2P_{1-\epsilon}(x)(P_\epsilon*\sigma_R)(x)\,dA_x$, hence we have
$0\ne\sigma_0\le2P_1\sigma\le\sigma$. In fact, for any $f\in C_c(\C)$,
by local approximation and the kernel estimate outside the doubled ball of some ball containing its support, we have uniformly
$P_\epsilon*(fP_{1-\epsilon})=fP_1+o(1)P_1$.

\paragraph{Vanishing at good points.}
Write $M=mT_k(y)$. At each such point $x_R=S(p)$,
we have $T_k(p)\asymp_H T_k(y)$, hence by \eqref{ped:desc} and the estimate at level $n$ we get
\[
 M\ge c_H K^{-3}(Rs)^a,\qquad
 \sigma_R(D(x_R,t))\le C_H t^a\quad(1/(Rs)\le t\le1).
\]
To get the second upper bound, choose a scale satisfying $st\le s_j\le 2st$ and use
$\lambda(D(p,st))\le C T_j(p)$.
For each $x\in\supp\sigma_0$, by the convergence of the restricted distributions we see that every neighborhood of this point
eventually contains such an $x_R$.
Choose $x_R\to x$. When $R$ is sufficiently large, $D(x_R,t+\eta)$ contains $D(x,t)$,
and taking the vague limit on this open disk and letting $\eta\downarrow0$, we get
$\sigma(D(x,t))\le C_Ht^a$ for $0<t<1$.

On $D_{2H}$ write
\[
 \frac sM F(y+s\zeta)
   =\int\frac{\chi(w)}{\zeta-w}\,d\sigma_R(w)+L_R(\zeta),
\]
where $\chi$ is a smooth function identically one on $D_{3H}$, with support contained in $D_{4H}$.
The second derivative of the holomorphic remainder is bounded.
In fact, on $D_8$ subtract from $F$ the Cauchy transform of $\mu|_{D_8}$.
As in \eqref{plf:rep}, the difference so obtained is holomorphic there,
and by \eqref{ped:source} and $\sup_{a\in D_8}\int_{D_8}|z-a|^{-1}dA_z<\infty$ we see that its $L^1$ norm is $O(R^{d+\delta})$.
Since $|y|\le2$, after rescaling the Cauchy estimate gives the upper bound
$O(s^3 R^{d+\delta}/M)=O(1)$, since the atom at $10$ gives
$M\ge R^{d+\delta}P_1((10-y)/s)\gtrsim s^3R^{d+\delta}$.
And the discarded kernel after differentiating twice is $O_H(P_1(w))$.

Take the average on $D(x_R,1/(Rs))$. By \eqref{ped:marks}, since $Rs\ge R^\beta$
and $K=R^{o(1)}$, the left hand side is $O(KRs/M)=o(1)$. The average of $L_R$ is just $L_R(x_R)$.
The averaged Cauchy kernel equals $1/(x_R-w)$ outside this disk,
and is $O(Rs)$ inside it. Thus by dyadic summation, when $1/(Rs)<t$, its contribution within a distance less than $t<1$ from $x_R$ is
$O_H(t^{a-1})$.
Using a continuous cutoff function for the remaining part, we get
\[
 L_R(x_R)\longrightarrow-\int\frac{\chi(w)}{x-w}\,d\sigma(w).
\]
Since $\sigma_0\le\sigma$ and $a>1$, $\sigma_0$ has no atoms.
Choose two distinct limit points in its support. The distance between the two corresponding $x_R$ stays above some fixed positive number.
Applying Taylor's formula along the line segment joining the two points, together with the bounded difference quotient and the upper bound for the second derivative,
we get an upper bound for $L_R'$ at the first point. Applying Taylor's formula once more, we get a locally uniform upper bound on the whole of $D_{2H}$.
Extract a subsequence so that it converges locally uniformly to $L_\infty$.
After adding the Cauchy integral of $\chi\sigma$, we get a field on $D_{2H}$ with source $\pi\sigma$ which
vanishes on $\supp\sigma_0$, contradicting Theorem~\ref{plf:reflect}.
\end{proof}

\subsection{The order on measured affine planes is at most one}\label{aog:sec}

Consider the measured affine planes in \S\ref{amax:sec}, endowed with a smooth positive intrinsic area $\omega=v^2dA$ with finite total mass on the plaques. The coordinates centered at the marked point are measurable in the marked point, and their scale and phase may vary with the center.

Suppose that on these planes we are given a locally finite positive measure $\mu$ (with finite total mass on the plaques) and a locally integrable complex one-form $F\,dz$, both intrinsic and measurable. Assume that in affine coordinates on each plane under consideration we have $\partial_{\bar z}F=\pi\mu$, and that for $\mathfrak m_\omega$-almost every marked point $p$, there exist a neighborhood $U$ and $c>0$ such that $\mu|_U\ge c\,dA|_U$; singular mass is allowed.

For a nonnegative function $h$ of the radius, we use the notation
$\operatorname{ord}h=\limsup_{r\to\infty}
\log(1+h(r))/\log r$.
The following result requires the order to be finite, without having to specify an upper bound in advance.

\begin{theorem}\label{aog:main}
Assume that on almost every plane we have
\begin{equation}\label{aog:finite}
       \mu(\C)=\infty,\qquad
                 \operatorname{ord}\left(
         r^{-1}\int_{D_r}|F|\,dA\right)<\infty .
\end{equation}
Then almost everywhere we have
\begin{equation}\label{aog:result}
   \mu(D_r)+r^{-1}\int_{D_r}|F|\,dA
                              =O_{y,\epsilon}(r^{1+\epsilon})
                    \qquad\text{for every }\epsilon>0 .
\end{equation}
For any given intrinsic positive measure with finite total mass on the plaques, its disk mass also satisfies the same growth bound; and for countably many such measures, the bound holds simultaneously.
\end{theorem}

\begin{proof}[Proof of Theorem~\ref{aog:main}]
We first use recurrence to determine the holomorphic undetermined term in the Cauchy transform, and then apply the packing estimate in \S\ref{ped:sec} to give an upper bound for the order.

\paragraph{Elimination of the polynomial term.}

Let $\kappa=\lambda=\mu$, and write
\[
   \sigma=\operatorname{ord}|\kappa|(D_r),\qquad
   q=\operatorname{ord}\left(r^{-1}\int_{D_r}|F|\,dA\right).
\]
By the inclusions between disks, both orders are intrinsic quantities. Testing the equation with a cutoff function which is identically one on $D_r$, has support contained in $D_{2r}$ and has gradient $O(1/r)$, we get $\sigma\le q$. We claim that
\begin{equation}\label{aog:remainder}
                  q\le\max(1,\sigma)\quad\text{almost surely}.
\end{equation}
On the transported lift, for a measurable intrinsic one-form $F\,dz$ smooth along the plaques, if its source is a signed measure $\kappa=\partial_{\bar z}F/\pi$ and it satisfies $q<\infty$, the above last inequality also holds; in this case we assume that almost every plane has infinite area, and take $\lambda=\omega$ to apply recurrence.

Otherwise, we can restrict to a saturated part of positive measure such that for some fixed nonintegral rational number $s$ we have $\max(1,\sigma)<s<q$. On each such plane, for $r\ge1$ we have $|\kappa|(D_r)\le C_y r^s$. Let $k=\lfloor s\rfloor$ and define
\begin{equation}\label{aog:canonical}
 G(z)=\int\left(\frac1{z-a}+
       \mathbf1_{|a|>1}\sum_{j=0}^{k-1}\frac{z^j}{a^{j+1}}\right)
                                                      d\kappa(a).
\end{equation}
When $|a|>2r$, the absolute value of the kernel on $D_r$ is bounded above by $2r^k/|a|^{k+1}$. Since $j+1<s<k+1$, summing over dyadic scales shows that the contributions of the tail and of the correction terms on $1<|a|\le2r$ are each $O_y(r^{s-1})$; also since the integral of $|z-a|^{-1}$ on $D_r$ is at most $Cr$, we have $\int_{D_r}|G|\,dA=O_y(r^{s+1})$. Since $\partial_{\bar z}G=\pi\kappa$, the remainder $F-G$ is an entire function of finite order of disk growth, and hence by the coefficient estimates it is a polynomial. Since $q>s$, applying the triangle inequality in both directions gives that its degree $n$ satisfies $n+1=q$.

In order to detect $P=F-G$ without specifying a unit of length, let
\begin{equation}\label{aog:regcoeff}
 J(p)=\sup_{r>0}\frac1r\left(2\left|\int_{D(p,r)}F\,dA\right|
                              -\int_{D(p,r)}|F|\,dA\right).
\end{equation}
Under the coordinate change $z=\alpha z'+\beta$, the two absolute quantities in the parentheses and the radius are all multiplied by the factor $1/|\alpha|$ in the primed coordinates. Thus $J$ is intrinsic; further by continuity in $r>0$, it suffices to consider rational radii to get its measurability. It is finite at Lebesgue points with respect to the area measure. In fact, for small radii the values obtained are bounded; while as $r\to\infty$, by the mean value property, the signed integral is $\pi r^2P(p)+O_p(r^{s+1})$, and the integral of the absolute value is $\asymp_p r^{q+1}$.

Take $r=\epsilon|p|$; when $\epsilon>0$ is sufficiently small and $|p|$ is sufficiently large, the leading term gives $\sup_{D(p,r)}|P|\le3|P(p)|/2$, so that $J(p)\ge \pi r|P(p)|/2-O_{y,\epsilon}(|p|^s)\to\infty$. Thus each set $\{J\le j\}$ has finite $\omega$-area on each such plane, and by recurrence with respect to $\lambda$ in \S\ref{amax:sec} it is a null set, which contradicts the exhaustion.

\paragraph{The possible maximal order.}

We return to the case $\kappa=\mu$. If $\sigma>1$ on a set of positive measure, then we can restrict to a saturated part of positive measure such that for some integer $l$ we have $1+1/l\le\sigma\le l$, and let $d$ be its essential supremum on this part. In this case by \eqref{aog:remainder} we have $q=\sigma$. For each sufficiently large $j$, choose a set of marked points of positive measure satisfying $\sigma>d-1/j$ and a common constant $K_j\ge2$ such that, writing $v_p=v(p)$, for all $h\ge1$ we have
\begin{gather}
 d\mu\ge K_j^{-1}v_p^2dA
          \quad\text{on }D(p,1/(K_jv_p)),\label{aog:good}\\*
 \mu(D(p,h/v_p))+\frac{v_p}h\int_{D(p,h/v_p)}|F|\,dA
     \le K_j h^{d+1/j}.\label{aog:growth}
\end{gather}
A countable exhaustion using the local lower bound and the two orders shows that such a $K_j$ exists. In coordinates centered at this marked point and scaled by $v_p$, the measure inequality can be tested with a countable dense family of nonnegative compactly supported continuous functions in $D_{1/K_j}$; in the growth estimate, by monotonicity of the integrals and approximation from above, it suffices to take rational $h\ge1$.

For a dyadic scale $R$, let $r_p=R/v_p$. By summation, at each selected marked point, for infinitely many such scales, the $\mu$-mass of the annulus $r_p/2\le |z-p|<r_p$ is at least $R^{d-2/j}$. Thus by the Borel--Cantelli lemma, for some arbitrarily large $R$, the plaque area of the set $E_R$ passing this test is at least $R^{-1/j}$. Choose such $R=R_j\to\infty$ satisfying $K_j\le R^{1/j}$. Interchanging the marked points on these annuli, we obtain a second marked point $z$ satisfying
\[
 \omega\{p\in E_R:r_p/2\le|p-z|<r_p\}\ge R^{d-o(1)} .
\]
In fact, the integral of the left hand side with respect to $\mathfrak m_\mu(z)$ is at least $R^{d-3/j}$, and this measure is finite.

\paragraph{Counting the number of occupied scales.}
Take any affine coordinate centered at $z$. Divide the above points into sets $E_t$ according to the dyadic scales by the condition $t\le r_p<2t$, so that $t/2\le |p|<2t$. On each occupied scale, taking $h=64R$ for one such $p$, by \eqref{aog:growth} we get uniformly
\begin{equation}\label{aog:central}
       \mu(D_{32t})+t^{-1}\int_{D_{32t}}|F|\,dA\le R^{d+o(1)}.
\end{equation}
Take any $N$ occupied scales, and denote the largest among them by $T$. For fixed $0<\epsilon<1$, let $\delta=R^{-\epsilon}$. On each selected scale $t$, take any point $p\in E_t$ and compute the mean of $\Re(\zeta F(\zeta))$ on $D(p,\delta t)$. Taking $h=\delta tv_p$ in \eqref{aog:growth} shows that each mean is $O(\delta^{d-1}R^{d+o(1)})$.

Sum these means by means of the representation \eqref{plf:rep} on $D_{32T}$. By \eqref{aog:central} and integration of the kernel, the $L^1$ norm of the holomorphic part is at most $CT R^{d+o(1)}$; further by the submean inequality, its contribution on each scale is $O((t/T)R^{d+o(1)})$. For each pole $a$, if $|a|<t/8$ and $\delta<1/4$, then the mean $I_t(a)$ of $\Re(\zeta/(\zeta-a))$ is at least $1/2$; if $|a|>8t$, then this mean is $O(t/|a|)$; while on the intervening scales, whose number is bounded, by scaling it is $O(1/\delta)$. Thus we have
$\sum_t I_t(a)\ge\tfrac12\sum_t\mathbf1_{\{|a|<4t\}}-C/\delta$.
Integrating this and using the annuli passing the test, we get
\[
 \tfrac12 N R^{d-2/j}
 \le \tfrac12\sum_t\mu(D_{4t})
 \le C(N\delta^{d-1}+\delta^{-1})R^{d+o(1)}.
\]
After dividing both sides by $R^{d-2/j}$, the coefficient of $N$ on the right hand side is $O(R^{-\epsilon(d-1)+o(1)})$; absorbing this term into the left hand side gives $N\le R^{\epsilon+o(1)}$, and this estimate holds uniformly with respect to the finitely many selected scales and their largest scale $T$. This gives an upper bound for the total number of occupied scales. Since $\epsilon>0$ is arbitrary, this total number is $R^{o(1)}$.

It follows that there must exist some $E_t$ whose area satisfies $\omega(E_t)\ge R^{d-o(1)}$. In the coordinate $\zeta=p/(4t)$, it lies in $D_1$, and the speed $4tv_p$ is between $2R$ and $4R$, so its Lebesgue area is at least $R^{d-2-o(1)}$, thus excluding the case $d>2$. When $1<d\le2$, in this coordinate, by \eqref{aog:central} the pulled-back measure and the field $4tF(4t\zeta)$ satisfy \eqref{ped:source}, while by \eqref{aog:good}--\eqref{aog:growth} we get that \eqref{ped:marks} holds, where $C_dK_j=R^{o(1)}$ (take $h=4tv_p/R$ for the integral term). This contradicts Lemma~\ref{ped:pack}. Thus $\sigma\le1$, and combining this with \eqref{aog:remainder} gives \eqref{aog:result}.

For each specified measure $\nu$, by Theorem~\ref{amax:main}, at $\mathfrak m_\mu$-almost every marked point, $\nu(D(p,r))$ is bounded above by $C_{p,\nu}\mu(D(p,r))$ simultaneously for all radii. The local lower bound gives $\mathfrak m_\omega\ll\mathfrak m_\mu$. Intersect the sets of full measure corresponding to these countably many measures with the set of full area on which \eqref{aog:result} holds. By the inclusions between disks, the orders obtained are all unchanged under arbitrary changes of center and affine scale, and hence by positivity of the plaque area, the exceptional planes form a transverse null set.
\end{proof}

\subsection{Verification for the spatial Wronskian}\label{ala:sec}

\begin{proof}[Proof of Theorem~\ref{ala:main}]
Write $h=m(m+1)/2$ and $D_W=B_W^\vee$. Since $\det N^\vee=K_W\otimes B_W$, the section $S$ of \eqref{lseven:combined} is meromorphic in $sK_W+s(h-1)D_W-m\pi^*H$. Its poles are supported on $L$. Choose an integer $M\ge0$ clearing all these poles and put
\[
 \widetilde S=S\sigma_L^M\in H^0(W,L_1),\qquad
 L_1=sK_W+s(h-1)D_W-m\pi^*H+ML .
\]
We use $\widetilde S$ only to count zeros. The factor $\sigma_L^M$ has no zeros on a typical plane by Proposition~\ref{log:miss}, so the restricted divisors agree. With $b_*$ still given by the original Wronskian, \eqref{pcy:curv} gives $s\lambda=[y^*(\Div\widetilde S)]+m f^*c_1(H)$. By density the zeros of $y^*\widetilde S$ are isolated. At a zero $a$ of order $k$, $F-k/(s(z-a))$ is smooth. Hence after assigning the value zero at the poles, by Lemma~\ref{ptr:lift} and Bott transport, $F$ is locally integrable and measurable.

\paragraph{Integration on the plaques.}
Since the trace measure of $R_W$ gives no mass to the support of $\Div\widetilde S$, the pairing of the positive forms corresponding to $u=\|\widetilde S\|^2$ in \S\ref{submass:sec} with $R_W$ gives $R_W\cdot L_1$ in the limit. On each plaque of a dense plane, by the local $L^1$ convergence of $\tfrac12\log(u+\epsilon)$ and the Poincar\'e--Lelong formula, these forms converge weakly to the counting measure of the zeros counted with multiplicities, which also gives measurability. Applying Fatou's lemma on the transversals and using a countable partition of unity in relatively compact flow boxes, we get
\[
 \mathfrak m_\lambda(W^\circ)
 \le s^{-1}R_W\cdot(L_1+m\pi^*H)
 =R_W\cdot\big(K_W+(h-1)D_W+(M/s)L\big)<\infty .
\]
We only need finiteness of the extra term from clearing poles. The total mass of the area $\omega$ on the plaques is $R_W\cdot H_W$. Both measures are greater than or equal to some positive multiple of $f^*c_1(H)$, while by \S\ref{pcy:sec} the latter has infinite mass on each dense plane and is strictly positive outside the discrete set of critical points.

\paragraph{Circle means.}
By \S\ref{pcy:sec}, for the rational tensor
$\eta=(\theta_1\wedge\cdots\wedge\theta_m)\otimes\pi^*\big((dx\wedge du)^{-m}\big)$, we have $\mathcal W=((x\circ f)')^h\eta(v_1,\ldots,v_m)$.
Take a nonzero section $a$ of a sufficiently large multiple of $H_W$ clearing the poles of the rational tensor
\[
 \eta_*=\eta^{\otimes s}\otimes\pi^*
              \left(\frac{\sigma_E^m}{\sigma_\Delta^{sm\delta}}\right)
\]
and scale this section so that $\|a\|\le1$. Each row annihilates the field, so replacing the columns by their orthogonal lifts preserves the value of the tensor on these columns. Choosing the center outside the divisors of $a,\widetilde S$, by boundedness of $a\eta_*$ we get almost everywhere on the plane
\[
 b_*^+\le C+h\log^+|(x\circ f)'|-s^{-1}\log\|a\circ y\|
                         +\sum_i\log^+\|v_i\|.
\]
By \eqref{bdb:cauchy} and Jensen's formula, the circle means of the first two nonconstant terms are both bounded above by $C_y(1+T_{H_W}(y,2t))$. Further by subharmonicity and \eqref{bdg:all} we get
\[
 M_t|b_*|\le2M_t b_*^+-b_*(0)=O_y(t^2(1+\log t)^2)\qquad(t\ge2).
\]

\paragraph{Local gradient bound.}
Here we record an estimate which will also be used for flags and their rescalings. If $u$ is locally integrable and $dd^c u$ is a measure, then for $1\le q<2$, $a,t>0$ and $D=D_{a+t/2}$, we have
\begin{equation}\label{ala:local}
 \|2\partial_z u\|_{L^q(D_a)}
 \le C_q t^{2/q-1}\big(t^{-2}\|u\|_{L^1(D)}+|dd^c u|(D)\big).
\end{equation}
In fact, take a smooth radial probability density $\rho$ with support contained in $D_{1/2}$, and let $\rho_t(z)=t^{-2}\rho(z/t)$.
By the mean value property, $K_t=1/z-\rho_t*(1/z)$ vanishes outside $D_{t/2}$. Since $\partial_{\bar z}K_t=\pi(\delta_0-\rho_t)$, in the sense of distributions we have
\[
  2\partial_z u=2(\partial_z\rho_t)*u+K_t*(dd^c u)
\]
so that by $K_t(z)=t^{-1}K_1(z/t)$ and $K_1\in L^q$, Young's inequality gives \eqref{ala:local}.

By Jensen's formula, $\lambda(D_{3r/2})\log(4/3)\le M_{2r}b_*-b_*(0)$.
Thus taking $q=1$, $a=t=r$ in \eqref{ala:local} and integrating in polar coordinates, we get $r^{-1}\int_{D_r}|F|\,dA=O_y(r^2(1+\log r)^2)$.
This verifies \eqref{aog:finite}, and by the inclusions between disks this conclusion is independent of the center.

Apply Theorem~\ref{aog:main} with $\lambda$ as source, and include $\omega$ among the specified measures. Outside the above discrete exceptional set, the local lower bound holds. Since $f^*c_1(H)\le C\omega$, integration with respect to $dr/r$ gives the two height bounds. For each fixed transported probability lift, the same argument still applies, since by the marginal measure identity the assumptions on the base space still hold.
\end{proof}

\proofpart{Normal transport and positive slope}

\section{Invariant laws on complete flags}\label{main:flags}

We need a law of complete normal flags invariant under the holonomy action. We first construct a law of finite energy by minimizing over the radii (\S\S\ref{bwf:sec}--\ref{bwm:sec}); then we minimize among such laws so that the slopes of the successive quotients are ordered (Theorem~\ref{bsf:main}). What connects these two parts of the argument is a local estimate on the speed of the field.

\subsection{Pointwise estimates for complete flags}\label{pla:sec}

In a smooth chart, denote by $V$ the image of a holomorphic frame $b$ of the abstract field line bundle $B$, and put
$y'=gV(y)$, $v=|y'|$, $w=|g|\|b\|$. Lift a parallel basis adapted to the normal flag to column vectors $u_1,\ldots,u_m$ in the ambient space.
For $0\le i\le m$, let $\Pi_i$ denote the orthogonal projection onto
$\langle V,u_1,\ldots,u_i\rangle$, and write
\[
 e_i=\log\|(V\wedge u_1\wedge\cdots\wedge u_i)\otimes b^\vee\|.
\]
Then $e_0$ is just the logarithm of the norm of the anchor map. Changing the lifts does not change $e_i$, while changing the adapted parallel basis only adds a constant to it.

\begin{lemma}\label{pla:time}
There exists a local matrix $A$, differing from $dV$ in coordinates by $O(|V|)$, such that
\begin{align}
         2\partial_z e_i&=g\tr(\Pi_i A)+O(v),
                                             \label{pla:first}\\
 c\|(1-\Pi_i)gA\Pi_i\|^2-Cv^2
 &\le\Delta e_i\le C\|(1-\Pi_i)gA\Pi_i\|^2+Cv^2 .
                                             \label{pla:second}
\end{align}
If the linearization at each zero is non-nilpotent, then uniformly on a finite compact covering we have
\[
 w\le C\left(v+\sum_{i=0}^m
       (|\partial_z e_i|+\|(1-\Pi_i)g A \Pi_i\|)\right).
\]
When the Jacobian matrix $dV$ in coordinates is used instead, the above conclusions still hold after adjusting the constants.
\end{lemma}
\begin{proof}
Locally, we fix the time of the field and vary the initial point, and thus choose the lifts. By the uniqueness of Bott parallel transport, their normal classes are precisely the given parallel column vectors. These lifts and $V$ all satisfy $u'=g(dV)u$, hence their Chern derivatives are $gAu$, where
$A=dV+\Gamma(V)$, and $\Gamma(V)$ acts on the column vector being differentiated. This formula holds even in the presence of torsion. By a change of basis with constant coefficients preserving the flag, we orthonormalize this basis at the given point.
At this point, the coefficient of the derivative of the exterior product in the direction of this exterior product is $g\tr(\Pi_i A)$;
each term in its orthogonal remainder replaces only one column vector, and the terms are pairwise orthogonal, with the sum of their squared norms equal to $\|(1-\Pi_i)gA\Pi_i\|_{\rm HS}^2$, that is, the square of the vertical Pl\"ucker speed. The logarithmic norm formula gives
\eqref{pla:first}--\eqref{pla:second}, where the errors introduced by the frame and the curvature are $O(v)$ and $O(v^2)$ respectively. Moreover, we have $g(A-dV)=O(v)$.

At a zero, simultaneous vanishing of the blocks $(1-\Pi_i)A\Pi_i$ and the partial traces $\tr(\Pi_i A)$ would make $dV$ strictly upper triangular. By compactness of the space of unitary frames, the sum of the norms of these blocks and the absolute values of the partial traces is therefore uniformly bounded away from zero near the zeros. It suffices to multiply both sides by $|g|$ and use $w\le Cv$ on the remaining region.
\end{proof}

\subsection{Two-point normal parallel transport on parabolic planes}\label{bwf:sec}

On the measured affine planes described in \S\ref{ajr:sec}, denote by
$\int_{\rm pl}$ the plaque integral, and write
$\mathcal L=\partial_z\partial_{\bar z}$. We make the following assumptions.

\begin{enumerate}[label=\textup{(\alph*)},leftmargin=2em]
\item We use the standard Borel data in \S\ref{ajr:sec} and equip them with a measurable intrinsic reference area, smooth and positive along the plaques. Its total plaque integral is finite and its mass on almost every plane is infinite (for example, $\nu\,dA$ below).
\item The measurable intrinsic length $w(z)|dz|$ is smooth and positive along the plaques and satisfies
\[
       \int_{\rm pl}|\mathcal L\log w|\,dA<\infty,
             \qquad \int_{\rm pl}\mathcal L\log w\,dA=0 .
\]
\item Let $N=Y^*E$, where $E$ is a Hermitian holomorphic bundle of rank $m\ge2$ on a compact Hermitian target and $Y$ is measurable and holomorphic along the plaques. We allow compatible finite quotient charts with equivariant bundles and invariant metrics. Computing derivatives in compatible local holomorphic lifts, we require $\nu=|Y'|^2>0$ and
\[
   \int_{\rm pl}\nu\,dA<\infty,\qquad
   \int_{\C}\nu\,dA=\infty\quad\text{on almost every plane}.
\]
\item The measurable family of isomorphisms $G(p,q):N_q\to N_p$ is jointly holomorphic in the two variables along each plane in holomorphic frames, and satisfies $G(p,q)G(q,z)=G(p,z)$. As for the other plane data, the same parallel transport is used when changing the covering coordinates (including applying a deck transformation to both endpoints simultaneously). For fixed
$c,C>0$, assume that when $|q-p|\le c/w(p)$ we have
\begin{equation}\label{bwf:small}
      \|G(p,q)\|+\|G(q,p)\|\le C,\qquad
                            \nu(q)\le Cw(p)^2 .
\end{equation}
\item For fixed $p$ and $1\le j<m$, consider the holomorphic map
\[
 h_{p,j}(q)=(Y(q),[\Lambda^j G(p,q)])
 \in\PP\bigl(\operatorname{Hom}(\Lambda^j E,\Lambda^j N_p)\bigr).
\]
Use the metric given by the Chern splitting. Fix uniform constants $\delta,C>0$ and $k_0\in\mathbb N$. If the image of a circle under $h_{p,j}$ has length $\ell<\delta$, we require that some $k$-fold traversal, $1\le k\le k_0$, admit a closed lift of length at most $Ck\ell$ in a single relatively compact coordinate patch, compatible along the circle with the local holomorphic lifts. After identifying $N_p$ unitarily with $\C^m$, we use a fixed finite atlas for each $j$.
\end{enumerate}

For a complete flag $0=P_0\subset\cdots\subset P_m=N$, denote by
$v_j$ a parallel generator of $\det P_j$.

\begin{theorem}\label{bwf:main}
Under assumptions \textup{(a)--(e)}, there exists a probability lift in the sense of \S\ref{amax:sec} to complete flags in $N$, invariant under parallel transport, and satisfying
\begin{equation}\label{bwf:finite}
             \int_{\rm pl}|\mathcal L\log\|v_j\||\,dA
                     <\infty\qquad (1\le j<m).
\end{equation}
\end{theorem}

We average the various exterior powers of $G(p,q)$ on annuli centered at $p$, and choose the radii of these annuli by minimization, so that the energy at $p$ remains bounded on average, while the effect of changing the center on the limiting law tends to zero.

\subsubsection*{Integration convention}
For an intrinsic measurable function $u$ smooth along the plaques, bounded above and with $(\mathcal L u)^-$ integrable, we have
\begin{equation}\label{bwf:integration}
 \int_{\rm pl}|\mathcal L u|\,dA<\infty,\qquad
                   \int_{\rm pl}\mathcal L u\,dA\le0 .
\end{equation}
In fact, by Jensen's formula and the extended form of Theorem~\ref{ajr:main}, for any reference area in \textup{(a)} we have
\[
 \frac2\pi[\mathcal L u\,dA]_\omega
   =\lim_{r\to\infty}\frac{M_r u-u(0)}{J_r(\omega;0)}\le0
\]
since $J_r(\omega;0)\to\infty$. From this we see that the conditional expectation of the positive part does not exceed the conditional expectation of the integrable negative part. Integration gives the above two conclusions, and they hold also for probability lifts invariant under parallel transport.

\subsubsection*{Circle averages}

Put $G_j=\Lambda^jG$, $d_j=\binom mj$. Applying the arithmetic--geometric mean inequality to the singular values, we obtain
\begin{equation}\label{bwf:U}
 U(p,q)=\sum_{1\le j<m}\left(
  \log\frac{\|G_j(p,q)\|_{\rm HS}^2}{d_j}
            -\frac{2j}{m}\log\|\det G(p,q)\|\right)\ge0 .
\end{equation}
For a holomorphic bundle map $T$, define the square of its vertical projective speed by means of the Chern derivative, and denote it by
$e(T)=\|\operatorname{pr}_{T^\perp}\nabla T\|^2/\|T\|^2$,
and denote by $e_j(a,b)$ the $e(G_j)$ in the direction $(a,b)$.
By the logarithmic norm identity and (c) we obtain
\begin{equation}\label{bwf:bi}
 \mathcal L_{(a,b)}U\ge\sum_j e_j(a,b)
              -C_0(|a|^2\nu(p)+|b|^2\nu(q)),
\end{equation}
since the determinant contributes only a curvature term.

Locally, take $\mathcal L P=\nu$ on a sufficiently large disk, put
$C_1=C_0+1$, and define
\begin{equation}\label{bwf:K}
 K(p,t)=\mathop{\rm Avg}_{|\zeta|=1}
      \{U(p,q)+C_1(P(q)-P(p))\},\qquad q=p+e^\tau\zeta,\quad t=\Re\tau .
\end{equation}
By Jensen's formula, this increment is measurable and independent of the choice of the potential, and thus $K\ge0$. In the variables $(p,\tau)$ along the direction $(1,\alpha)$, put $h=1+\alpha(q-p)$, then we have
\begin{equation}\label{bwf:joint}
 \mathcal L_{(1,\alpha)} K
   \ge\mathop{\rm Avg}\sum_j e_j(1,h)-C_2\nu(p).
\end{equation}
Fixing $p$, by Jensen's formula we obtain $K_t=(2/\pi)\int_{D(p,e^t)}
\mathcal L_q(U+C_1P)\,dA_q$; by (c), it increases from zero to infinity. Moreover, we have
\begin{equation}\label{bwf:ss}
 \tfrac14 K_{tt}\ge e^{2t}\mathop{\rm Avg}
                         \left(\sum_j e_j(0,1)+\nu(q)\right)>0 .
\end{equation}

\subsection{Movement of the minimizing window}\label{bwr:sec}

For $L\ge1$ and $a>0$, put $K_L(p,s)=L^{-1}\int_{s-L}^s K(p,t)\,dt$, and write
\begin{equation}\label{bwr:min}
 B_{a,L}(p)=\min_s\{K_L(p,s)-as\}-a\log w(p).
\end{equation}
The unique minimum point $s=s_{a,L}(p)$ is measurable and smooth along the plaques, and satisfies $(K_L)_s=a$. Since $e^s$ scales as a length, $B_{a,L}$ is intrinsic. Taking $e^s=c/(2w(p))$ as a trial value, together with \eqref{bwf:small} and Jensen's formula, we obtain an upper bound for it for fixed $a,L$, where the contribution of the increment of the potential is $O(e^{2s}w(p)^2)$.

Denote by $\mathbf E_s$ the average over the interval $s-L<t<s$ and the circle. Taking $\alpha=2\partial_p s=-2(K_L)_{ps}/(K_L)_{ss}$, from
\eqref{bwf:joint} we obtain
\[
 \mathcal L B_{a,L}+a\mathcal L\log w
 =(K_L)_{p\bar p}-|(K_L)_{ps}|^2/(K_L)_{ss}
 \ge\mathbf E_s\sum_j e_j(1,1+\alpha(q-p))-C_2\nu(p).
\]
By (b) the negative part of $\mathcal L B_{a,L}$ is integrable, and then together with \eqref{bwf:integration} and (b) we obtain
\begin{equation}\label{bwr:uniform}
 \int_{\rm pl}\mathbf E_s\sum_j e_j(1,1+\alpha(q-p))\,dA_p
                         \le C_2\int_{\rm pl}\nu\,dA .
\end{equation}

\paragraph{Derivative of the radius.}
Denote by $A_p$ the matrix of the Chern derivative of parallel vectors at $p$ in unitary coordinates, and by $A_p^{[j]}$ its infinitesimal action on the $j$-fold exterior product, then we have
\begin{equation}\label{bwr:alpha}
               |\alpha|\le C(\|A_p\|+e^{L-s}).
\end{equation}
Differentiate the disk integral formula for $K_t$ with respect to $p$. The integrand $\mathcal L_q(U+C_1P)$ is nonnegative, and its boundary integral multiplied by $(2/\pi)e^t$ is precisely $K_{tt}$, hence the term arising from translation of the boundary does not exceed $e^{-t}K_{tt}$.
In the interior of the disk, differentiate with $q$ fixed. By the cocycle identity, the logarithmic derivative of the determinant norm with respect to $p$ is independent of $q$, hence $\mathcal L_q$ applied to it gives zero.
The derivatives with respect to $p$ of the logarithms of the remaining squared norms are
\begin{equation}\label{bwr:moment}
 M_{p,j}(q)=\langle G_j,A_p^{[j]}G_j\rangle/\|G_j\|_{\rm HS}^2
\end{equation}
where the inner product is linear in the second variable. With $h=h_{p,j}$ as in \textup{(e)}, we have $M_{p,j}=M\circ h$. The unitary identification in \textup{(e)} gives a fixed compact target for each $j$, with $\|M\|_{C^2}\le C\|A_p\|$ uniformly in $p$.

Applying the disk formula again, we see that the contribution of $\mathcal L_q M_{p,j}$ is just the derivative with respect to $t$ of the circle average of $M\circ h$. By holomorphicity, this derivative is equal to the integral along the image loop
$\gamma$, namely $-(2\pi)^{-1}\oint_\gamma dM\circ J$, where $J$ denotes the complex structure. For a short loop of length $\ell$, take the closed lift $\widetilde\gamma$ in \textup{(e)}. The constant one-form with the coefficients of the lifted form at the starting point has integral zero. Subtracting it, we obtain
\[
 k\left|\oint_\gamma dM\circ J\right|
 \le C\|M\|_{C^2}\operatorname{length}(\widetilde\gamma)^2
 \le C'\|M\|_{C^2} k^2\ell^2 .
\]
Since $k\le k_0$, this gives the required quadratic bound. For longer loops a linear bound in the length suffices.
By the Cauchy--Schwarz inequality and the Chern splitting, the square of the length of the loop is
$O(e^{2t}\mathop{\rm Avg}(\nu(q)+e_j(0,1)))$. Together with \eqref{bwf:ss}
this gives $|K_{pt}|\le C(e^{-t}+\|A_p\|)K_{tt}$, and averaging over the window gives \eqref{bwr:alpha}.

\paragraph{Separating the two endpoints.}
Since the quotient rule for differentiation cancels the component along $G_j$, differentiating \eqref{bwr:moment} shows that the cross term in $e_j(1,h)$ is $2\Re(\bar h\,\partial_{\bar q}M_{p,j})$.
The window density in the variable $z=q-p$ is
\[
 k_s(z)=\frac{\mathbf1_{\{e^{s-L}<|z|<e^s\}}}{2\pi L|z|^2}.
\]
Its distributional derivatives satisfy
\begin{equation}\label{bwr:kernel}
 \|\partial_{\bar z} k_s\|_{\rm TV}\le C e^{L-s},\qquad
 \|\partial_{\bar z}(\bar z k_s)\|_{\rm TV}\le C/L .
\end{equation}
In fact, counting the two jumps and integrating radially gives the first estimate; while $\bar z k_s$ is holomorphic off the two circles, and each jump contributes only $O(1/L)$. Fixing $p$, integrating the cross term by parts and using $|M_{p,j}|\le C\|A_p\|$, we obtain
\begin{equation}\label{bwr:separate}
 \mathbf E_s\sum_j e_j(1,0)
 \le\mathbf E_s\sum_j e_j(1,1+\alpha(q-p))
           +C\|A_p\|(e^{L-s}+|\alpha|/L).
\end{equation}

\subsection{A probability measure on complete flags}\label{bwl:sec}

\paragraph{Limits and parallel transport.}
By means of measurable frames identify each compact metric fiber with $Z$. Consider a sequence of finite measures on this product space over a standard Borel base space; if their marginals satisfy setwise convergence $\mu_i\to\mu$, then we can extract a limit $\mu(dp)L_p(dz)$ against bounded measurable test functions continuous along the fibers (for the case of a fixed marginal see \cite[\S4]{Balder}). In fact, choose a countable dense family of bounded simple test functions in $L^1(\mu;C(Z))$ and use the diagonal method. By setwise convergence, the upper limit of the integrals of the absolute value of each bounded test function does not exceed its norm in this space, and thus convergence holds for all such test functions.
For $\mathbf1_A g$, its limit as a function of $A$ is a measure whose absolute value is controlled by $\|g\|_\infty\mu$. Taking Radon--Nikodym derivatives on some countable dense rational linear span containing $1$, we obtain positive functionals of norm one outside one and the same null set, thus giving a probability kernel.

In a parallel box $(t,b,z)$ satisfying $d\mu=a(t,b)dA_t\,d\rho(b)$, invariance under parallel transport is equivalent to the vanishing of the integrals of the following functions
\[
             (d\beta/(a\,dA_t))\,f(b)\,g(z)
\]
where $\beta$ is a compactly supported smooth plaque one-form, $f$ is bounded measurable and $g$ is continuous. Take an exhaustion by subsets of finite transverse measure such that on a larger disk $a$ has both an upper bound and a strictly positive lower bound. These test functions show that on almost every plaque, the distributional gradient of the expectation of $g$ is zero. By means of a countable determining family we obtain constant versions; by transverse invariance, these versions agree on overlaps. Hence, for a fixed marginal, invariance under parallel transport is closed under taking limits.

\begin{proof}[Completion of the proof of Theorem~\ref{bwf:main}]
Fix $L_i\uparrow\infty$. Since $s_{a,L_i}\to\infty$ as $a\to\infty$, we can choose $a_i\uparrow\infty$ so that
$s_i=s_{a_i,L_i}$ satisfies
\begin{equation}\label{bwl:large}
 \mu\{e^{L_i-s_i}>w/i\}<2^{-i},\qquad \mu=\mathfrak m_{\nu\,dA}.
\end{equation}
By the Borel--Cantelli lemma, at almost every marked point we eventually have $e^{s_i-L_i}\ge i/w$. Fix affine coordinates on the plane containing this point. By \eqref{bwr:alpha}, the gradient of $\log(1+e^{s_i-L_i})$ is bounded by $C(1+\|A_p\|)$, and hence is uniformly bounded on compact disks. Thus the divergence at the marked point extends to uniform divergence on each such disk containing this point. Applying \eqref{bwr:alpha} again, we obtain locally uniformly on almost every plane
\begin{equation}\label{bwl:slow}
                  s_i-L_i\to\infty,\qquad |ds_i|=O(1).
\end{equation}

Take a measurable unitary frame $u_q:\C^m\to N_q$, and take a kernel limit with marginal $\mu$ of the laws of the following tuples at $p$:
\begin{equation}\label{bwl:tuple}
 [T_j]=[G_j(p,q)\Lambda^j u_q]\quad(1\le j<m),\qquad
                  q\sim k_{s_i(p)}(q-p)dA_q .
\end{equation}
For $p,p'$ in a compact disk, at the same $q$ these tuples are exactly the same in parallel coordinates. By the translation estimate \eqref{bwr:kernel}, the overlap of the logarithmic intervals and \eqref{bwl:slow}, the total variation of the difference of the two laws of $q$ does not exceed
\[
 C|p-p'|e^{L_i-s_i(p)}+2|s_i(p')-s_i(p)|/L_i=o(1).
\]
Hence, in the test for invariance under parallel transport, the oscillation of the expectation of $g$ along the plaque tends to zero.
It suffices to subtract the value at the center and apply the dominated convergence theorem.

For parallel representatives, put $E_j=e(T_j)$ in the $p$ direction, which is precisely $e_j(1,0)$ in \eqref{bwl:tuple}.
By \eqref{bwr:separate}, at the $i$-th step the conditional average of
$\min(N,\sum E_j/\nu)$ is bounded above by the following expression:
\[
 \frac{\mathbf E_{s_i}\sum_j e_j(1,1+2(\partial_p s_i)(q-p))}{\nu}
 +\min\big(N,C\|A_p\|(e^{L_i-s_i}+|2\partial_p s_i|/L_i)/\nu\big).
\]
Integrate it with respect to $\mu$ and use \eqref{bwr:uniform}. By \eqref{bwl:slow}, the second term tends to zero in $L^1(\mu)$.
Taking the limit for this bounded test function continuous along the fibers, and then letting $N\to\infty$, we obtain
\begin{equation}\label{bwl:projective}
      \int_{\rm pl}\sum_j E_j\,dA\le C_2\int_{\rm pl}\nu\,dA .
\end{equation}

In unitary coordinates, taking the distance to the following closed set as a test function, we see that the limiting tuple belongs to the closure of the set of tuples
$([\Lambda^j u])_{1\le j<m}$ given by one and the same invertible frame $u$. Fix a unitary frame such that the exterior products $z_j$ of its first several vectors almost surely satisfy $T_jz_j\ne0$. Since decomposable exterior products span the whole exterior power space, and for fixed $T_j\ne0$ the excluded condition defines a proper real analytic subset, by Fubini's theorem such frames form a set of full Haar measure. The set determined by the nonvanishing conditions is saturated; and since simultaneous evaluation is continuous on the nonvanishing set, by closedness of the incidence relations the lines $[T_jz_j]$ form a flag. Since evaluation commutes with parallel transport in the target space, the pushforward law is invariant under parallel transport.

In general, for a projective map $[T]$ of finite energy invariant under parallel transport and a fixed unit vector $z$ almost surely satisfying $Tz\ne0$, the function
$u=\log(\|Tz\|/\|T\|_{\rm HS})\le0$ is intrinsic, and in parallel frames satisfies
$\mathcal L u\ge(e(Tz)-e(T))/2-C\nu$.
Thus, by \eqref{bwf:integration}, the energy of this line is finite, and the integral of the Hessian of its logarithmic norm does not exceed the corresponding integral for $T$.
Applying this conclusion to all $T_j$ gives \eqref{bwf:finite}.
\end{proof}

\subsection{Bott parallel transport in finite charts}\label{bwm:sec}

We return to $w:W\to U$ and the field line bundle $B$ in \S\ref{stube:setup}. On almost every ordinary leaf, Theorem~\ref{stube:main} gives an injective parametrization
$y:\C\to W^\circ$. Recall that we use the adapted charts of Theorem~\ref{log:charts} for the normal metric and flag construction. The letters $TU$ and $N_U$ in chart formulas denote their tangent bundles and the quotients by the field line on its regular locus. Use smooth invariant metrics on the full charts and the induced quotient metrics. The field line is identified with the ordinary one by the differential. The reference area remains on $W$. We write $y_U=w\circ y$. Proposition~\ref{log:miss} ensures that the whole plane lies in the free regular open of the adapted charts. For $D=B^\vee$ Theorem~\ref{pclk:main} gives
\begin{equation}\label{bwm:degree}
                  D\cdot R=w^*D\cdot R_W=0 .
\end{equation}

\paragraph{Univalence in chart time.}
On a ball invariant under the stabilizer, by taking a weighted average using the character at the center, we can choose a frame satisfying
$g_*V=\chi(g)V$. On compact subcharts, the flow $\phi(s)$ of the lifted marked point exists on a uniform time disk. By uniqueness, this flow avoids the zeros of the field. The inverse image of the deleted set does not contain the initial time, and hence is discrete; its complement is connected, hence its projection always remains on the same ordinary leaf. Thus, any omitted time would give an analytic end, and Corollary~\ref{iend:leaf} excludes this possibility. In particular there is no loss of chart time due to the additional ramification. In an adapted coordinate $t$ with invariant branch $t=0$ the flow equation reads $t'=t\,u$ with $u$ holomorphic, so a trajectory starting off the branch cannot hit it in finite chart time.

By the variational equation we obtain
$\|\phi'(s)-\phi'(0)\|\le C|s|\|\phi'(0)\|$, and integrating along chords we see that the trajectory is univalent on some fixed disk.
If $g\phi(a)=\phi(b)$, put
$Ts=b+\chi(g)(s-a)$; on the convex domain determined by both times lying in this disk, by uniqueness we have $g\phi(s)=\phi(Ts)$. When $a,b$ are sufficiently small, by finiteness the first $\ord(g)$ iterates of $a$ all stay in this disk, and thus by univalence we obtain
$T^{\ord(g)}a=a$. Hence the average of this orbit is a fixed point of $T$, and by freeness of the action we obtain $g=1$, which proves univalence after projection.

Using the metric induced by some Cartier power, put $w_U=\|y_U'\|_B$.
For the chosen frame $b$, the affine coordinate $Z(s)$ of the projected orbit through $p$ satisfies $|Z'(0)|w_U(p)=\|b(p)\|\asymp1$. By Koebe's theorem, on the disk $|q-p|<2c/w_U(p)$ there exists an inverse map with values in the above fixed time disk; by Cauchy's estimate, on the disk of half the radius its derivative is bounded by $Cw_U(p)$.

\begin{cor}\label{bwm:flags}
The direction lift $Y=(y_U,[V])\in\PP(TU)$ has finite plaque area.
For each $m\ge1$, the derivative of holonomy admits a probability measure on complete normal flags invariant under parallel transport, which satisfies \eqref{bwf:finite} in the quotient metric of the chart tangent bundle.
\end{cor}
\begin{proof}
Since the derivatives of the projections are bounded, both the embedding area on $W$ and the chart area on $U$ are no less than some fixed positive multiple of $(\pi y)^*c_1(H)$. Hence, by \S\ref{pcy:sec} both have infinite plane mass, while by
\S\ref{stube:setup} both have finite total plaque integrals, which verifies condition (a) of Theorem~\ref{bwf:main}. Applying \eqref{bwf:integration} to the logarithmic norm of the anchor map, which is bounded above, and then using \eqref{pla:second}, we see that its Hessian controls the vertical energy of $[V]$ up to a chart area term, which proves the assertion on $Y$. When $m=1$, the flag is unique.

When $m\ge2$, take the length $w_U$ defined above.
The Hessian of its logarithm is precisely the curvature of $D$ up to a normalization factor, and \eqref{bwm:degree} gives (b). The normal bundle is the pullback of the universal quotient bundle on $\PP(TU)$ by $Y$. The area estimate above and the projection to $U^\circ$ give (c).

For (d), parallel frames on the plane guarantee joint holomorphicity.
In chart time, the variational equation gives bounds for the differential of the flow and its inverse, thus controlling parallel transport on the quotient bundle in both directions and the speed of $[V]$, even when $|V|$ is very small. This proves \eqref{bwf:small}.

For (e), the projection of a sufficiently short image loop lies in a single finite quotient chart. Along the projected loop in the common free open the action is free, so the lifted path ends at a translate of its starting point. The action on the universal quotient induces the action on the projectivized Hom bundle, with $N_p$ fixed. Thus the same group element relates the endpoints of the lift there. Repeating the loop up to the order of this element closes the lift, and the invariant metric preserves length on each traversal. Compactness and the uniform bound on the group orders allow us to take the whole lift in one coordinate patch for all sufficiently short loops.
\end{proof}

\subsection{Measured planes and reference area}\label{bda:sec}

Hereafter all choices of radii use the area on $W$, even for quantities measured in the charts of $U$. In affine coordinates centered at the marked point, put
\[
 \omega=y^*c_1(H_W)=v^2dA,\qquad
 m(r)=\omega(D_r),\qquad T(r)=J_r(\omega;0).
\]
Here $H_W$ is equipped with its embedding metric. The chart area is
$v_U^2dA$, where $v_U=\|y_U'\|$.

\begin{theorem}\label{bda:main}
In the setting of \S\ref{stube:setup}, if the ordinary charts satisfy \eqref{quo:zero} and the adapted charts satisfy Theorem~\ref{log:charts}, then there exists a probability measure on complete normal flags invariant under parallel transport, which satisfies \eqref{bwf:finite} in the chart quotient metric.
Almost surely, for any parallel normal basis we have
\begin{equation}\label{bda:input}
 m(r)=O_{y,\epsilon}(r^{1+\epsilon})\quad(\epsilon>0),
 \qquad
 \sum_{k=1}^m M_r\log^+\|v_{k,U}\|\ \text{has finite order}.
\end{equation}
\end{theorem}
\begin{proof}
Take the law given by Corollary~\ref{bwm:flags}. By Theorem~\ref{ala:main} and Theorem~\ref{stube:main} respectively, the above two bounds both hold on the base space, and the change of basis between different parallel bases is a constant matrix.
\end{proof}

From the infinitude of the plane mass we obtain $T(r)/\log r\to\infty$.
Further, by monotonicity and $m(r)\log2\le T(2r)$, their common order is
$d=\operatorname{ord}m(r)=\operatorname{ord}T(r)\le1$.

\section{Ordering of the slopes of the normal quotient bundles}\label{main:slopes}

Among the invariant distributions given by Theorem~\ref{bda:main}, we wish to find one with nondecreasing conditional slopes. Varying $P_j$ alone is equivalent to choosing a line in $P_{j+1}/P_{j-1}$, and hence we need only compare adjacent slopes (Theorem~\ref{bsf:main}). We first make our considerations on any transported flag lift satisfying \eqref{bwf:finite}; the estimate \eqref{bda:input} on the base space still holds on each such lift.

\subsection{Area and curvature on transported flags}\label{dch:sec}

Fix a lift, and let $P_j$ be the steps of the normal flag and $\widehat P_j$ their inverse images in the tangent bundle of the chart, where $\widehat P_0$ is the line spanned by the field. Choose parallel nonzero volume elements $\xi_j\in\det P_j$, and put $\xi_0=1$. Write
\[
 \begin{aligned}
  h_j&=\log\|\xi_j\|_U,&
  e_j&=\log\|a_U\|+h_j,\\
  F_j&=2\partial_z e_j,&
  \kappa_j&=(\Delta e_j/2\pi)dA,\qquad 0\le j\le m ,
 \end{aligned}
\]
where $B_U=B$ is the field line bundle on the charts of $U$ and $a_U:B_U\to TU$ is its anchor map. Changing the parallel volume element only adds a constant to the logarithmic norm, so both $F_j\,dz$ and $\kappa_j$ are intrinsic.

\begin{prop}\label{dch:main}
All the $|\kappa_j|$ and the areas in the charts of the point and the planes $\widehat P_j$ in the ambient space have finite total plaque integrals.
Let $\chartenergy$ be the sum of the squares of the speeds of the point and the planes multiplied by a sufficiently large constant, and denote the resulting energy measure by $\nu=\chartenergy\,dA$. Then in the sense of measures we have $\sum_{j=0}^m|\kappa_j|\le\nu$, and almost surely, for every $t>0$ we have
\begin{equation}\label{jtr:max}
 \sum_{j=0}^m|\kappa_j|(D_t)\le\nu(D_t)\le C_{y,P}m(t).
\end{equation}
\end{prop}
\begin{proof}
By Corollary~\ref{bwm:flags}, the plaque areas of the point and the field direction are finite. Thus by combining \eqref{pla:second} with the curvature of the universal quotient bundle, the Hessians of the logarithmic norms of the anchor map and $\det N$ are both integrable; for the intermediate ranks, we use \eqref{bwf:finite} directly. Since $e_j$ is just the logarithmic norm of the exterior product in the ambient space in \S\ref{pla:sec}, the integrability of the squares of the vertical speeds and the corresponding measure inequality follow at once from \eqref{pla:second}. Applying Theorem~\ref{amax:main} to $\nu$ with $\omega$ as denominator gives \eqref{jtr:max}.
\end{proof}

\paragraph{Pointwise estimates in the finite quotient charts.}\label{ddk:sec}
For $w_U=\|y_U'\|_{B_U}$, by Lemma~\ref{pla:time} we have uniformly
\begin{equation}\label{ddk:bounds}
 |F_j|\le Cw_U,\qquad \chartenergy\le Cw_U^2,\qquad
 w_U\le C\left(\sqrt{\chartenergy}+\sum_{j=0}^m|F_j|\right).
\end{equation}
In fact, in $y_U'=gV$ we have $|g|\asymp w_U$. By the boundedness of $V$ and $A$ on compact subcharts, the speed of the point, the absolute values of the traces after multiplication by $g$ and the Hilbert--Schmidt norms of the blocks $(1-\Pi_i)gA\Pi_i$ do not exceed $Cw_U$. Since each of these norms is just the corresponding vertical Pl\"ucker speed, the first two estimates follow. Conversely, these speeds and the speed of the point are all $O(\sqrt{\chartenergy})$, which together with the non-nilpotence in Theorem~\ref{log:charts} gives the last estimate.

\subsection{Logarithmic norms and field speed}\label{jtr:sec}

Only the derivatives of the logarithmic norms are involved in the scaling limit, so we use the Cauchy kernel directly.

\begin{lemma}\label{sfl:kernel}
Suppose that $F\in L^1_{\rm loc}(\C)$ is smooth near the origin and satisfies $\partial_{\bar z}F=\pi\kappa$ in the sense of distributions, where the complex measure satisfies $|\kappa|(D_r)=O(r^s)$ ($0<s<2$) at infinity, and that the disk average of the absolute value of $F$ is $o(r)$ along some unbounded sequence. Then almost everywhere we have
\begin{equation}\label{sfl:pot}
 F(z)-F(0)=\int_{\C}\left(\frac1{z-a}+\frac1a\right)d\kappa(a).
\end{equation}
When $s<1$, the disk average of the absolute value of the uncorrected transform tends to zero.
\end{lemma}
\begin{proof}
For $\max(1,s)<t<2$, by the estimate for \eqref{aog:canonical} with exponent $t$, the disk average of the absolute value of the above integral is $O(r^{t-1})$. By smoothness at the origin, extending the correction term to $|a|\le1$ only introduces a finite constant. Since $\partial_{\bar z}(1/z)=\pi\delta_0$, subtracting this integral from $F$ gives an entire function; by the interior derivative estimate along the given sequence, this entire function must be constant. Since the source term near the origin is smooth, the integral is continuous near the origin and takes the value zero at the origin. When $s<1$, taking the exponent to be $s$ in the same estimate, with the sum of the correction terms being an empty sum, gives the latter assertion.
\end{proof}

\begin{theorem}\label{boa:main}
On each fixed lift in \S\ref{dch:sec}, almost surely, for every $\epsilon>0$ and $0\le j\le m$ we have
\begin{align}
 r^{-1}\int_{D_r}|F_j|\,dA
                 &= O_{y,P,\epsilon}(r^{1+\epsilon}),
                                      \label{boa:means}\\
 \int_{D_r}w_U\,dA&= O_{y,\epsilon}(r^{2+\epsilon}).
                                      \label{boa:speed}
\end{align}
The second estimate also holds at almost every marking of the base space.
\end{theorem}
\begin{proof}
Take a transported basis adapted to the flag. By the boundedness of the anchor map, Hadamard's inequality, Jensen's formula and \eqref{jtr:max}, we obtain
\[
 M_r|e_j|\le 2M_r(e_j)_++|e_j(0)|+C_{y,P}T(r)
   \le C_{y,P}\left(1+T(r)+\sum_{k\le j}M_r\log^+\|v_{k,U}\|\right).
\]
Taking $q=1$ and $a=t=r$, we see from \eqref{ala:local} that $r^{-1}\int_{D_r}|F_j|\,dA$ is bounded by a constant times $r^{-2}\int_{D_{2r}}|e_j|\,dA+|\kappa_j|(D_{2r})$.
By integration in polar coordinates and \eqref{bda:input}, this quantity is of finite order. Also by \eqref{jtr:max} the order of $|\kappa_j|(D_r)$ is at most one, so applying the signed case of \eqref{aog:remainder} gives \eqref{boa:means}.
According to \eqref{ddk:bounds}, the term that remains to be estimated to deduce \eqref{boa:speed} satisfies $\int_{D_r}\sqrt{\chartenergy}\,dA\le C_{y,P}r\sqrt{m(r)}$ by the Cauchy--Schwarz inequality. Since the estimate involves only the base plane, it can be pushed down by means of the marginal probability measure.
\end{proof}

\subsubsection*{Constant differential forms when the order is less than one}

\begin{prop}\label{jtr:drift}
On the saturated part $d<1$ of the same lift, almost surely we have
\begin{equation}\label{dch:tail}
  F_j(z)=c_j(\infty)+\int_{\C}\frac{d\kappa_j(a)}{z-a},
  \qquad
  c_j(\infty)=F_j(0)+\int_{\C}\frac{d\kappa_j(a)}a .
\end{equation}
The differential form $c_j(\infty)\,dz$ is intrinsic and measurable on this lift, and $c_0(\infty)=0$.
\end{prop}
\begin{proof}
For $d<s<1$, by \eqref{jtr:max} we have $|\kappa_j|(D_t)=O_{y,P,s}(t^s)$ at infinity. Dividing both sides of \eqref{boa:means} by $\pi r$, we see that for every $\epsilon>0$ the disk average of its absolute value is $O(r^\epsilon)$, in particular $o(r)$. Thus Lemma~\ref{sfl:kernel} gives \eqref{dch:tail}, where the correction term converges absolutely. When $j=0$, the sum in the preceding Jensen estimate is an empty sum, and $T(r)=O(r^s)$, so by the same local estimate the disk average of the absolute value of $F_0$ is $O(r^{s-1})$, and hence $c_0(\infty)=0$. Since the Cauchy integral of the smooth source term converges absolutely and transforms as a differential form, its difference with $F_j$ is intrinsic and measurable.
\end{proof}

\subsection{Changing one step of the flag}\label{bsf:sec}

In the setting of Proposition~\ref{dch:main}, let $m\ge2$, and suppose that at any zero of the field in each chart, the linearization is non-nilpotent.
For transported flags of finite energy, we use $\omega=v^2dA$ on $W$ and the quotient metric on $U$. Still taking $h_i$ as defined in \S\ref{dch:sec}, write
\[
        \mathcal L=\partial_z\partial_{\bar z},\qquad
        \mathscr D_i=\int_{\rm pl}\mathcal L h_i\,dA,
\]
where the plaque integral includes integration over the flag kernel. Put $h_0=0$, and denote by $\mathscr D_i(A)$ the integral restricted to $A$.

\begin{theorem}\label{bsf:main}
There exists a transported probability measure of finite energy on the complete normal flags such that on every saturated restriction of this lift we have
\begin{equation}\label{bsf:convex}
       2\mathscr D_j\le\mathscr D_{j-1}+\mathscr D_{j+1}
                                \qquad(1\le j<m)
\end{equation}
and hence almost surely the conditional logarithmic norm slopes of the successive line quotient bundles are nondecreasing. If the first slope is strictly positive, then all the slopes are strictly positive.
\end{theorem}

\paragraph{The rank two quotient bundle.}
Fix an original flag lift of finite energy. Replacing $P_j$ alone amounts to choosing a line in $E=P_{j+1}/P_{j-1}$. For the transport $T(p,q):E_q\to E_p$, put
\begin{equation}\label{bsf:pair}
 U(p,q)=\log(\|T(p,q)\|_{\rm HS}/\sqrt2)
             -\tfrac12\log\|\det T(p,q)\|=U(q,p)\ge0 ,
\end{equation}
where the symmetry and nonnegativity can be seen directly from the two singular values. The norm of the Chern derivative of a parallel vector in $E$ does not exceed $Cw_U$ times the norm of the vector.
In fact, at the given point, choose the shortest lift of this vector in $\widehat P_{j+1}$ modulo $\widehat P_{j-1}$, and extend it according to the variational equation in Lemma~\ref{pla:time};
this extension always stays in $\widehat P_{j+1}$ and represents the original parallel vector. At the chosen point, the Chern derivative in the subquotient bundle is just the orthogonal projection of the derivative in the ambient bundle, which gives the above estimate. Integration along the line segment controls the two singular values, and then gives
\begin{equation}\label{dsh:line}
        U(p,p+h)\le C|h|\int_0^1 w_U(p+th)\,dt .
\end{equation}

Let $T:\C^2\to E_p$ be any nonzero map and $\eta$ a nonzero volume element in $E_p$, extend both by parallel transport, and put
\[
 P(p,[T])=\mathcal L_p\log\|T\|_{\rm HS}
                          -\tfrac12\mathcal L_p\log\|\eta\|.
\]
This quantity is continuous in $[T]$, independent of the choice of $\eta$, and invariant under right multiplication by a unitary transformation. Taking unitary frames in the source spaces, write $P_p=P(p,[T(p,q)])$ and $P_q=P(q,[T(q,p)])$. By symmetry, these are just the two partial Hessians of $U$. Put $D=\mathcal L_{(1,1)}U=P_p+P_q+B$. Still taking $\chartenergy$ as defined in Proposition~\ref{dch:main}, similarly to \eqref{bwf:bi}, we have
\begin{equation}\label{bsf:bounds}
 \tfrac12 e(T)-C\chartenergy(p)\le P(p,[T])\le Cw_U(p)^2,\qquad
 D\ge-C(\chartenergy(p)+\chartenergy(q)).
\end{equation}
In fact, $E$ comes from the compact flag bundle in the chart, and by \eqref{ddk:bounds} its curvature is bounded by $C\chartenergy\le C'w_U^2$.
The mixed term $B$ is the pairing of the projected derivatives, so $|B|\le Cw_U(p)w_U(q)$. Applying \eqref{bwr:moment} to $E$, we see that it also equals $\Re\partial_{\bar q}M_p(q)$, where $|M_p(q)|\le Cw_U(p)$;
by the cocycle identity, the mixed derivative of the determinant term is zero.

\begin{lemma}\label{bsf:end}
On the given lift, there exists a transported probability kernel $L_p$ on $\PP\operatorname{Hom}(\C^2,E_p)$ such that for every saturated event $A$ of this lift we have
\begin{equation}\label{bsf:P}
 \int_{\rm pl}\mathbf1_A(p)\int P(p,[T])\,dL_p([T])\,dA_p\le0 .
\end{equation}
In particular, its projective energy is finite. All restrictions retain their original masses.
\end{lemma}

\begin{proof}[Proof of Theorem~\ref{bsf:main} assuming Lemma~\ref{bsf:end}]
Among the transported flag kernels with base marginal fixed to be $\mathfrak m_\omega$, minimize $\sum_{i=1}^{m-1}\mathscr D_i$. By the curvature of the universal quotient bundle, for each flag we have $\mathcal L h_i+C\chartenergy_0\ge e(\Lambda^i P_i)/2$, where $\chartenergy_0$ denotes the sum of the squares of the speeds of the point and the field direction. By Corollary~\ref{bwm:flags}, its total plaque integral is finite, and this corollary also gives a candidate for which the objective function takes a finite value. Truncating $(\mathcal L h_i+C\chartenergy_0)/v^2$ from above gives bounded test functions continuous along the fibers, from which lower semicontinuity follows.
Combining this with compactness and the closedness of the transport condition in \S\ref{bwl:sec}, we see that there exists a minimizer of finite energy.

On this lift, take the additional kernel of maps given by Lemma~\ref{bsf:end} to be proved below.
By Fubini's theorem, we can fix a unit vector $x\in\C^2$ such that almost surely $Tx\ne0$. On any saturated event $A$ of the original lift, replace $P_j$ by the inverse image of $[Tx]$ in $P_{j+1}$, keeping the other steps unchanged, and outside $A$ keep the whole flag. The resulting distribution is still transported, and the base marginal is unchanged. By the comparison at the end of \S\ref{bwl:sec}, the energy of this line is finite, and the integral over $A$ of the Hessian of its logarithmic norm does not exceed the corresponding integral for $T$, and hence by \eqref{bsf:P} does not exceed half the corresponding integral for $\det E$. The parallel identification $\det E=\det P_{j+1}\otimes(\det P_{j-1})^\vee$ is isometric for the quotient metrics; similarly, the determinant bundle of the new step is the tensor product of $\det P_{j-1}$ and the new line bundle. The Hessian of its logarithmic norm is integrable, so the energy of the new step is finite. Cancelling the unchanged terms (including the contributions outside $A$) in the minimality inequality, we obtain
\begin{equation}\label{bsf:replace}
 \mathscr D_j(A)\le\mathscr D'_j(A)\le
       \tfrac12(\mathscr D_{j-1}(A)+\mathscr D_{j+1}(A)).
\end{equation}
Here $A$ is tested before the replacement. Thus, with respect to the saturated sigma-algebra $\mathcal I$, the conditional slopes
$s_i=\mathbf E[\mathcal L(h_i-h_{i-1})/v^2\mid\mathcal I]$
are nondecreasing. Integrability when $i=m$ is given by Proposition~\ref{dch:main}.
\end{proof}

\subsection{Averages of pairs of points on one plane}\label{bss:sec}

Include the original flag in the marking. In this subsection and in the proof of Lemma~\ref{bsf:end}, we rescale the transverse measure so that the total mass of $\mu=\mathfrak m_\omega$ is one;
this multiplies each plaque integral by the same factor, while the conditional ratios remain unchanged. We take averages over pairs of points at distance $\asymp H$ in a disk of radius $R$. The choice of $H$ must allow integration by parts both in the center and in a single endpoint.

\paragraph{Two scales.}
Put $s=(1+d)/2$ when $d<1$, and $s=3/2$ when $d=1$.
In some fixed enumeration, take the first rational number $t_n\ge n$ satisfying $m(t_n)>n^4$ and, when $d=1$, also satisfying $m(t_n)>t_n^{9/10}$;
by infinitude of the mass and the definition of order, such a rational number exists.
Since $s>d$, the function $m(t)t^{-s}$ attains its maximum on $[t_n,\infty)$; denote the smallest point at which it attains its maximum by $R$, and call it the \emph{record radius}.
Since this function is continuous and tends to zero at infinity, taking the supremum over the rationals shows that the maximum is measurable;
also for any rational number $b\ge t_n$, the event $R\le b$ is just the event that this maximum equals the maximum on $[t_n,b]$, which proves the measurability of the smallest point attaining the maximum.
Write $M=m(R)$. Then we have
\begin{equation}\label{bss:record}
 M>n^4,\qquad m(t)\le(t/R)^s M\ (t\ge R),\qquad
                  M\ge R^{9/10}\ \text{if }d=1 .
\end{equation}
When $d<1$, put $\gamma=\sum_i|c_i(\infty)|$, which is constant in fixed coordinates, and by Proposition~\ref{jtr:drift} we know that $\gamma|dz|$ is intrinsic;
otherwise put $\gamma=0$. Choose
$H^{-1}=M^{1/4}/R+\gamma M^{-1/4}$. Then $H/R\to0$, and for every $l\ge1$ we have
\begin{equation}\label{bss:w}
 \frac{H}{MR^2}\int_{D_{4R}} w_U\,dA=o(1),\qquad
 \frac1{MH}\int_{D_{3R}\cap\{\gamma\le lv\}} v\,dA
                   \le C(1+l)M^{-1/4}.
\end{equation}
When $d=1$, by \eqref{boa:speed} the first expression is bounded by $C_{y,\epsilon}R^{1+\epsilon}M^{-5/4}$, and then by \eqref{bss:record} this bound tends to zero when $\epsilon<1/8$.
When $d<1$, by \eqref{ddk:bounds}, \eqref{jtr:max} and \eqref{dch:tail}, the first integral is bounded above by $C_{y,P}(R\sqrt M+\gamma R^2+RM)$. In fact, the contribution of the Cauchy kernel of each pole in $D_{8R}$ is $O(R)$, while the total contribution of the remaining annuli is $O_{y,P}(RM\sum_{k\ge3}2^{k(s-1)})$;
it then suffices to use $H/R\le M^{-1/4}$ and $\gamma H\le M^{1/4}$.
For the second estimate, split $H^{-1}$ into two terms:
the first term is controlled by $\int_{D_{3R}}v\,dA\le CR\sqrt M$ given by the Cauchy--Schwarz inequality, and the second term is estimated by $\gamma v\le lv^2$ on the indicated set.

\paragraph{Symmetric sampling.}
Take a smooth function $0\le\chi\le1$ identically one on $D_1$ and with support contained in $D_2$.
Write $\chi_R(z)=\chi(z/R)$, $M_\chi=\int\chi_R\,\omega\asymp M$, and write $k_H(z)=H^{-2}k(z/H)$, where $k$ is a smooth radial probability density with support contained in $1<|z|<2$. Define
\begin{equation}\label{bss:pair}
 \mathcal I_R(\Phi)=\frac1{M_\chi}\int
       \chi_R((p+q)/2)\,k_H(q-p)\Phi(p,q)\,dA_p\,dA_q .
\end{equation}
When $n\ge2$, both endpoints fall in $D_{3R}$, so
$\mathcal I_R(v(p)^2)\le3^s$. For each fixed $f\in L^1(\mu)$, almost surely we have
\begin{equation}\label{bss:root}
       \mathcal I_R(v(p)^2f(p))\to[f\omega]_\omega .
\end{equation}
In fact, by Theorem~\ref{amax:main}, the error arising from shifting the point of evaluation of the cutoff function to $p$ does not exceed
$C(H/R)\sup_t(|f|\omega)(D_t)/m(t)=o(1)$; then in view of $m(2R)\le2^sM_\chi$, it suffices to apply \eqref{ajr:test} at $2R$. Fixing $h=q-p$ and integrating
$D(p,p+h)=\mathcal L_p U(p,p+h)$ by parts twice, we obtain from
\eqref{dsh:line} and \eqref{bss:w}
\begin{equation}\label{bss:joint}
 |\mathcal I_R(D)|\le\frac{CH}{MR^2}\int_{D_{4R}}w_U\,dA=o(1).
\end{equation}

\paragraph{The mixed term.}
Let $\phi=\phi_l$ be the indicator function of the following intrinsic condition:
$w_U+\gamma\le lv$, and for all positive rational numbers $t$ (and hence for all $t>0$) we have $\omega(D(p,t/v(p)))\le lt^{3/2}$. Then by smoothness and \eqref{bda:input} we have almost surely $\phi_l\uparrow1$.
The $L^1(dA_q)$ norm of the derivative in $q$ of the pair weight before normalization is $O(1/H)$. Integrating the moment formula for $B$ by parts in $q$ and using \eqref{bss:w} and symmetry, we obtain
\[
 |\mathcal I_R(\phi_p B)|=|\mathcal I_R(\phi_q B)|
       \le\frac{Cl}{MH}\int_{D_{3R}}\phi v\,dA=o(1).
\]
On $\phi_p=1$, the $k_H$-average of $v_q=v(q)$ does not exceed
$C\omega(D(p,2H))^{1/2}/H\le C_l v_p^{3/4}H^{-1/4}$.
Thus on the overlap, by $|B|\le C_l v_p v_q$ and H\"older's inequality we obtain
\begin{equation}\label{bss:overlap}
 \mathcal I_R(|\phi_p\phi_q B|)\le
 C_l\left(\frac{m(3R)}M\right)^{3/4}
     \left(\frac1{MH}\int_{D_{3R}}\phi v\,dA\right)^{1/4}=o(1).
\end{equation}

By \eqref{bsf:bounds}, take $C_0$ sufficiently large so that $Q_p=P_p+C_0\chartenergy(p)$,
$Q_q=P_q+C_0\chartenergy(q)$ and $J=Q_p+Q_q+B$ are all nonnegative.
Checking one by one the four combinations of values of the two indicator functions, we obtain
\begin{equation}\label{bss:partition}
 J\ge\phi_p Q_p+\phi_q Q_q+(\phi_p+\phi_q-\phi_p\phi_q)B .
\end{equation}
Since $J=D+C_0(\chartenergy(p)+\chartenergy(q))$, combining symmetry, \eqref{bss:root},
\eqref{bss:joint} and the estimates of the mixed term, we see that almost surely, for every integer $l$ we have
\begin{equation}\label{bss:finite}
       \limsup_n\mathcal I_R(\phi_l(p)Q_p)\le C_0[\chartenergy\,dA]_\omega .
\end{equation}

\subsection{Preserving the sign in the transport limit}\label{bsl:sec}

\begin{proof}[Proof of Lemma~\ref{bsf:end}]
For a measurable unitary frame $u_q:\C^2\to E_q$, put
\[
 \lambda_n(f)=\int \mathcal I_R
      \big(v(p)^2 f(p,[T(p,q)u_q])\big)\,d\mu(x)
\]
where the scales are chosen at the root $x$. By disintegration of the measure along plaques, any fixed null set has area zero on almost every rooted plane.
For each bounded Borel test function $f$ on the original flag lift, combining \eqref{bss:root} and $\mathcal I_R(v(p)^2)\le3^{3/2}$, we obtain by the dominated convergence theorem
$\lambda_n(f)\to\int[f\omega]_\omega\,d\mu=\int f\,d\mu$,
where the exceptional set may depend on $f$. With this setwise convergence of the marginals, we can extract a limit $\mu(dp)L_p(d[T])$ according to \S\ref{bwl:sec}.

For a saturated event $A$, choose a representative satisfying
$\mathbf1_A(p)=\mathbf1_A(x)$ along the plane.
The test function $\mathbf1_A\phi_l(P+C_0\chartenergy)/v^2$ is continuous along the fibers, and by \eqref{bsf:bounds} and \eqref{ddk:bounds} its values lie in $[0,Cl^2]$.
Thus, combining the reverse Fatou lemma and \eqref{bss:finite}, we obtain
\begin{equation}\label{bsl:select}
 \begin{aligned}
 &\int_{\rm pl}\mathbf1_A\phi_l\int(P+C_0\chartenergy)\,dL_p\,dA_p
 \\[-2pt]
 &\qquad\le C_0\int_A[\chartenergy\,dA]_\omega\,d\mu
 =C_0\int_{\rm pl}\mathbf1_A\chartenergy\,dA .
 \end{aligned}
\end{equation}
Letting $l\uparrow\infty$ and cancelling the shift terms on both sides gives \eqref{bsf:P} and finiteness of the energy.

To verify the transport property, use the test functions in \S\ref{bwl:sec} and include the original flag in $b$. On each transverse piece where the plaque metric satisfies the stated uniform bounds, further restrict to the part satisfying
$\sup_K\gamma/v\le l$, where $K$ is a closed plaque disk containing $\supp\beta$ in its interior. Since $\gamma$ is constant in affine coordinates and $v$ is continuous and positive on $K$, these restrictions exhaust all the labels.

Fix $q$. By the cocycle identity, during each passage of $p$ through the box, the label factor and the parallel fiber factor are both constant.
Pull back $\beta$ on each passage and extend it by zero outside; the collar argument in \S\ref{ajr:sec} guarantees local finiteness. By the lower bound of the metric, the affine norm of the pulled-back form is $O(v)$, and $v^2dA_p$ and the area element in the denominator of the test function cancel each other. Fix the scales at the values chosen at the root and integrate by parts in $p$. As in the case of the other endpoint, the $L^1(dA_q)$ norm of the derivative in $p$ of the pair weight before normalization is $O(1/H)$ uniformly in $p$. Thus by \eqref{bss:w} the error arising at this root does not exceed
$C(MH)^{-1}\int_{D_{3R}\cap\{\gamma\le lv\}}v\,dA
\le C'(1+l)M^{-1/4}$. Since $M>n^4$, this bound tends uniformly to zero. Pass to the limit and then let $l$ increase to exhaust all the labels.
\end{proof}

\section{Concentration near the zeros of the field}\label{main:zeros}

To pass from the ordered slopes to estimates along a single plane, we need to integrate by parts near the zeros of the field.
The degree obtained in Theorem~\ref{pclk:main} controls the concentration at the zeros; we first apply it to logarithmic poles, and then use it to construct cut-off functions in the field time.

\subsection{Comparison of logarithmic poles}\label{poles:comparison}

We use the comparison principle for generalized Lelong numbers in a form inspired by Demailly \cite[Theorem~2.1]{DemLelong}.
On a complex space with local embeddings, smooth functions are locally restrictions of smooth ambient functions. When we work in finite quotient charts, we use invariant smooth functions and invariant positive closed currents on the covering charts, compatible under changes of charts. We integrate with a partition of unity and divide by the group orders as in \S\ref{submass:sec}. Stokes' formula then follows from the chartwise formula, since the terms involving derivatives of the partition of unity cancel.

\begin{lemma}\label{pwr:comparison}
Let $R$ be a positive closed current of bidimension $(1,1)$, and $Z$ a compact analytic set of trace measure zero. Take a smooth function $\chi\ge0$ with compact support which is identically one near $Z$. For $u=-\log\|g\|$ (where $g$ is a holomorphic tuple equipped with a smooth metric and with zero set contained in $Z$), define
\[
 \mathfrak d_R(u)=\int_{Z^c}\chi\,\ddc u\wedge R
                              -\int u\,\ddc\chi\wedge R .
\]
This number is finite and independent of the choice of $\chi$. For a smooth probability density $\psi$ with support relatively compact in $(0,\infty)$, we have
\begin{equation}\label{pwr:limit}
 \mathfrak d_R(u)=\lim_{j\to\infty}
  \frac1j\int_{Z^c}\chi\psi(u/j)\,du\wedge d^cu\wedge R .
\end{equation}
If $v$ is another function with the same properties, whose pole set is $Z$, and near $Z$ we have $u\le h v+O(1)$ (where $h>0$), then
$\mathfrak d_R(u)\le h\mathfrak d_R(v)$.
\end{lemma}

\begin{proof}
Write $\rho_j(t)=\psi(t/j)/j$. Choose $\theta_j$ such that $\theta_j(t)=t$ when $t\le0$ and $\theta_j''=-\rho_j$.
Then the function is constant when $t$ is sufficiently large, so that $\theta_j(u)$ is smooth also at the poles;
when $j$ is sufficiently large, it agrees with $u$ on the support of $\ddc\chi$.
Since outside $Z$ we have $\ddc\theta_j(u)=\theta_j'(u)\ddc u-
\rho_j(u)\,du\wedge d^cu$, by Stokes' formula the integral corresponding to $j$ on the right hand side of \eqref{pwr:limit} is equal to
\[
   \int_{Z^c}\chi\theta_j'(u)\,\ddc u\wedge R
                                -\int u\,\ddc\chi\wedge R .
\]
By the formula for the logarithm of the norm, outside the poles $\ddc u$ is bounded from above by some fixed smooth form.
Since $0\le\theta_j'\le1$ and the above expression is nonnegative, by Fatou's lemma the weighted negative part has finite mass.
Applying the dominated convergence theorem gives \eqref{pwr:limit}, and applying Stokes' formula outside $Z$ shows that it is independent of the choice of the cut-off function.

For $A>h$, put $w_t=\min_{\rm sm}(u+t,Av)$, where the minimum function is smoothed by a centered mollifier so that it is exactly the minimum when the absolute value of the difference of the two arguments is greater than one.
Fix $t$. Since near $Z$ we have $Av-u\ge(A-h)v-O(1)$, the function is equal to $u+t$ in this neighborhood,
so that the difference $w_t-u$ extends smoothly near $Z$ as the constant $t$.
Thus, using the same convention of integration for $w_t$, by Stokes' formula and the vanishing of the trace measure on $Z$ we have
$\mathfrak d_R(w_t)=\mathfrak d_R(u)$.
By concavity and the fact that the first partial derivatives are nonnegative and have sum one, we get a uniform upper bound for $\ddc w_t$ outside $Z$.
On compact subsets of $Z^c$, eventually we have $w_t=Av$; by the reverse Fatou lemma we get $\mathfrak d_R(u)\le A\mathfrak d_R(v)$, and it suffices to let $A\downarrow h$.
\end{proof}

\subsection{Zero degree and concentration of the singular ideal}\label{pwr:section}

For a nonzero coherent ideal $J$ on $U$, using a smooth metric on the tuple and taking $\chi=1$, put
$e_J(R)=\mathfrak d_R(-\log\|J\|)$. Take $R=w_*R_W$ as in \S\ref{stube:setup}, so that $V(J)$ has trace measure zero.
By comparison in both directions, this number is independent of the choice of the generators and the metric. For a reduced set $S$, write $e_S=e_{I_S}$.
Below we estimate it directly by comparison with a Wronskian determinant.

\begin{theorem}\label{pwr:main}
Consider a rational foliation with a Zariski dense leaf. Let $K$ be the dual of its saturated line bundle on the ordinary small charts of \S\ref{quo:sec}, viewed downstairs as a $\Q$-Cartier class, and let $S$ be the reduced image of the zero sets of its primitive fields. Let $K^+$ be a $\Q$-Cartier class on $U$ satisfying the hypotheses of Lemma~\ref{floor:growth}, in particular the existence of a positive current in $c_1(w^*K^+)$ with full support.
Suppose that the positive closed current $R_W$ of bidimension $(1,1)$ gives zero trace mass to every proper algebraic subset.
If $R_W\cdot w^*K=R_W\cdot w^*K^+=0$, then
\begin{equation}\label{pwr:zero}
                         e_S(R)=0,\qquad R=w_*R_W .
\end{equation}
Likewise, for every ideal $J$ satisfying $V(J)\subset S$, we have $e_J(R)=0$.
\end{theorem}

\begin{proof}
Denote by $r_K$ the Cartier index of $K$ and by $r_+$ that of $K^+$. By Lemma~\ref{floor:growth} we get a fixed $H$ pulled back from $Z_0$ such that
\begin{equation}\label{pwr:growth}
             \sup_{a\ge0,\ r_+\mid a} h^0(U,H+aK^+)=\infty .
\end{equation}
As in \eqref{pwr:growth}, choose $N$ linearly independent sections of some $H+aK^+$.
They are still linearly independent on every regular germ of the dense leaf, so by choosing distinct orders of vanishing in a flow coordinate, we see that their Wronskian determinant $\mathcal W$ is nonzero.
Changes of the frame and of the field generator act on the rows by triangular transformations,
hence $\mathcal W^{r_K}$ is a section of
\begin{equation}\label{pwr:class}
           r_K\left(NH+NaK^++\binom N2 K\right).
\end{equation}
By normality, it extends across sets of codimension two.
The derivative rows contribute $K$ and the sections contribute $K^+$. Since $aK^+$ is a Cartier divisor, on each small chart, by agreement in codimension one we see that it differs from the same power of the primitive Wronskian determinant only by an invertible factor.

In a chart of dimension $d$, let $I=(V_1,\ldots,V_d)$ be the coefficient ideal of $V$.
By induction, in $V^i$ the coefficient of $\partial^\alpha$ belongs to $I^{|\alpha|}$: indeed, $V$ preserves each $I^k$, and raising the order of differentiation produces a factor $V_j$.
Expand the determinant in rows consisting of ordinary partial derivatives.
The multi-indices involved in a nonzero term are distinct. Put $q=\binom{d+M-1}{d}$. Then at most $q$ of them have order less than $M$, so that
\begin{equation}\label{pwr:order}
        \mathcal W\in I^{M(N-q)}\qquad(q<N).
\end{equation}
Take $N=2q$, and on some finite covering choose $h$ uniformly by the Nullstellensatz such that $I^h\subset I_S\OO_{\rm chart}$.
For $P=\mathcal W^{r_K}$, we thus get
\[
 -\log\|I_S\|\le\frac{2h}{r_K MN}(-\log\|P\|)+O(1).
\]
Indeed, on each chart, $P^h$ belongs to the pullback of $I_S^{r_K MN/2}$.
In the comparison take $Z=\{P=0\}$; it contains $S$ and has trace measure zero, so enlarging $S$ to $Z$ in the first integral of $e_S(R)$ does not change the value of the integral.
Outside $Z$, the form $\ddc(-\log\|P\|)$ is exactly the curvature of \eqref{pwr:class}.
Thus, by Lemma~\ref{pwr:comparison} and $K\cdot R=K^+\cdot R=0$ we get
\[
 0\le e_S(R)\le\frac{2h}{r_K MN}\mathfrak d_R(-\log\|P\|)
                 =\frac{2h}{M}R_W\cdot w^*H .
\]
It suffices to let $M\to\infty$. When $V(J)\subset S$, using $I_S^b\subset J$ and the same comparison we get $e_J(R)\le b e_S(R)=0$.
\end{proof}

\begin{cor}\label{pwr:shell}
In the setting of Theorem~\ref{pwr:main}, let $\pi:Y\to U$ be a holomorphic map from a compact complex space, which is allowed to be equipped with compatible finite quotient charts.
Let $Q$ be a closed positive current of bidimension $(1,1)$, having finite smooth mass, with trace measure zero on $Z=\pi^{-1}S$, and satisfying $\pi_*Q\le C R$. In the quotient case $Q$ is given by compatible invariant positive closed currents on the covering charts. Mass and trace are taken in the charts, and $\pi_*Q$ is computed using the coarse current given locally by $|G|^{-1}p_*Q_{\rm chart}$ for the quotient map $p$ with group $G$.
Let $J$ be a coherent ideal with zero set contained in $Z$. In the quotient case it may be given by compatible invariant ideals on the charts. Take $u=-\log\|J\|$ with a smooth metric on the tuple.
Then outside $Z$, the absolute integral of $\ddc u$ with respect to $Q$ is finite and the signed integral is zero; for fixed $0<c<C'$, we have
\begin{equation}\label{pwr:energy}
 \int_{cj\le u\le C'j}du\wedge d^cu\wedge Q=o(j).
\end{equation}
On compact subblocks of the charts, the generating tuple has finite projective energy up to the poles;
the shell estimate still holds when we change to local generators and metrics there.
\end{cor}
\begin{proof}
For $v=-\log\|I_S\|$, choose a tuple metric smooth in local embeddings of the coarse space $U$. With $\chi=1$ in \eqref{pwr:limit}, the nonnegative shell forms extend by zero near $S$ and pull back to the charts of $Y$. Hence $\pi_*Q\le CR$ and \eqref{pwr:zero} give
\[
  0\le\mathfrak d_Q(v\circ\pi)\le C\mathfrak d_R(v)=0 .
\]
By the Nullstellensatz in each chart and compactness, a fixed power of the pulled-back ideal $I_S\OO_Y$ is contained in $J$ on every chart, so for some $h>0$ we have $u\le h(v\circ\pi)+O(1)$.
Lemma~\ref{pwr:comparison} gives the conclusion on the curvature; taking further a $\psi$ positive on $[c,C']$ gives the shell estimate.

For local generators $g$, absorbing the mixed terms into half of the vertical form, we see from the formula for the logarithm of the norm that the vertical energy of $[g]$ is bounded by a constant multiple of $-\ddc u$ plus some fixed multiple of a smooth area form.
Changing the generators or the metric amounts to adding to $u$ a bounded function with finite gradient energy.
Indeed, for another set of generators $\tilde g=A g$, write $g=B\tilde g$ as in \S\ref{submass:sec}.
On the closure of the graph of $[g]$, vectors on the line represented satisfy $BA v=v$, so we must have $Av\ne0$ when $v\ne0$.
Thus, the logarithm of the ratio of the norms is smooth there, and its gradient is controlled by the velocity on the base space and the projective velocity.
It suffices to enlarge the shell by a fixed amount and use the integrability of the squares of these velocities.
\end{proof}

For each nonzero saturated restriction $R'_W$ of our current, \S\ref{srf:fixed} gives a metric on $w^*K^+$ whose curvature has full support, and Theorem~\ref{pclk:main} gives $K\cdot R'=K^+\cdot R'=0$.
Thus Theorem~\ref{pwr:main} applies to $R'=w_*R'_W$. For Corollary~\ref{pwr:shell} with $\pi=\Id_U$ and $Q=R'$, we use the compatible chart currents of \S\ref{stube:setup}.

The Wronskian here was formed in the ordinary small charts. To pass to the adapted charts use the compatible closed lifts of finite mass in \S\ref{stube:setup}. More explicitly, let $v=-\log\|I_S\|$ in a coarse metric.
For $\psi\ge0$ as in \eqref{pwr:limit} let
$\beta_j=j^{-1}\psi(v/j)\,dv\wedge d^cv$, extended by zero
near $S$. On an adapted chart with group $\Gamma$, let $p$
denote the quotient projection and $\widetilde R'$ the closed
lift of $R'$ on all sheets. For $0\le\chi\le1$ supported in
a compact subchart the projection formula gives
\[
 \int\chi\,p^*\beta_j\wedge\widetilde R'
 \le |\Gamma|\int \beta_j\wedge R'=o(1).
\]
For the ideal $I_{\rm ad}$ of the adapted anchor,
$(I_S\OO_{\rm chart})^h\subset I_{\rm ad}$ locally for a
uniform $h$, by Theorem~\ref{log:charts} and the Nullstellensatz. Thus
$-\log\|I_{\rm ad}\|\le h(v\circ p)+O(1)$, and the comparison
lemma applies on the compact system of charts. This argument
uses no lower bound on the differential of the quotient map. Thus the defect is zero also for the invariant norm of the adapted anchor. At an isolated zero we apply the projective and strip estimates below on the smooth adapted chart itself.

\subsection{Radial estimate in the field time}\label{ff:section}

Both at isolated zeros and in the parameter charts of \S\ref{vpu:sec}, we need the following estimate.
In the complex time coordinate of the field, we use the Euclidean norm $|\cdot|_{\rm time}$ on differentials. Denote by $d\tau$ the product of the corresponding area measure and the transverse measure.
\begin{lemma}\label{ff:bound}
On a punctured product domain $0<|s|<r_0$ with lateral variables $h$, let $T$ be a closed positive current directed by $V$, with time measure $d\tau$. Put $u=-\log|s|$, and take a nonnegative smooth cut-off function $\theta(h)$ with compact support. Suppose that on its support $|V\log s|\asymp |s|^{b+l}$ (where $b\ge0$, $l>0$), and that
\[
 \int |s|^b|d\theta|_{\rm time}\,d\tau<\infty,\qquad
 \int_{j\le u\le 2j}\theta|V\log s|^2\,d\tau=o(j).
\]
Then near $s=0$ we have
\begin{equation}\label{ff:gain}
                    \int\theta |s|^{2b+l}\,d\tau<\infty .
\end{equation}
\end{lemma}
\begin{proof}
On this support, put $d\sigma=du\wedge d^cu\wedge T\asymp |s|^{2b+2l}d\tau$.
Choose a smooth nondecreasing cut-off function $\rho(u)$ which is zero near the outer boundary and identically one for $u$ sufficiently large;
put $\Phi_L(u)=\rho(u)/(e^{-lu}+e^{-lL})$.
Multiply $\theta\Phi_L(u)d^cu\wedge T$ by a smooth cut-off function decreasing from one to zero on $j\le u\le2j$ with derivative $O(1/j)$, and then apply Stokes' formula.
For fixed $L$, since $\Phi_L\le e^{lL}$ and the shell energy is $o(j)$, the error thus produced is $o(1)$. Since also $\ddc u=0$, $\Phi_L'\ge0$ and
$\Phi_L|V\log s|\le C|s|^b$, by Fatou's lemma we get
\[
 \int\theta\Phi_L'(u)\,d\sigma
       \le C\int |s|^b |d\theta|_{\rm time}\,d\tau .
\]
For $u$ sufficiently large, when $L\to\infty$ we have $\Phi_L'(u)\to l e^{lu}$;
applying Fatou's lemma again proves \eqref{ff:gain}.
\end{proof}

\paragraph{A criterion in a projective chart.}
Let $p$ be a point over $S$ on an ordinary small chart or an adapted chart, possibly after a further finite root cover.
Suppose that the positive closed lift is still denoted by $R$, and that as stated for small charts in \S\ref{stube:setup}, its projection is bounded by a constant multiple of the original current.
We compute in the field time on the unramified open set of full trace measure.
Let $v$ be the pullback of $-\log\|I_{\bar p}\|$ from the image point $\bar p$, take a cut-off function isolating $p$ and apply \eqref{pwr:limit}.
By positivity, the limit is bounded by a constant multiple of the defect on the space downstairs, and by Theorem~\ref{pwr:main} this defect is zero.
For a holomorphic tuple $G$ having $p$ as an isolated zero, by the Nullstellensatz we have locally $u=-\log|G|\le h v+O(1)$,
so by Lemma~\ref{pwr:comparison} we get $\mathfrak d_R(u)=0$.
Decomposing $VG$ into the orthogonal and parallel components with respect to $G$, we get
\begin{equation}\label{ff:projective}
 \int |d[G](V)|_{\rm FS}^2\,d\tau<\infty,\qquad
 \int_{cj\le u\le Cj}\frac{|VG|^2}{|G|^2}\,d\tau=o(j)
\end{equation}
locally for $0<c<C$. Indeed, the first integral uses
$-\ddc u=[G]^*\omega_{\rm FS}$. The projection of $VG/|G|$ onto the line spanned by $G$ has squared norm $4|\partial u(V)|^2$. Apply \eqref{pwr:limit} with $\psi$ positive on $[c,C]$ to control this term.

Now suppose that on the product domain of Lemma~\ref{ff:bound} we have $G=(s^D,s^Dh,\ldots)$ and $|G|\asymp|s|^D$, where $D>0$.
For $\theta$ identically one on $|h|\le1$ and with support contained in $|h|<2$, it suffices to check the estimate of the radial velocity in this region, and check $|Vh|\gtrsim |s|^b$ on $1\le |h|\le2$.
Indeed, $h$ consists of bounded affine coordinates of $[G]$ on some compact subset of the chart $G_1\ne0$,
thus the first estimate controls $|Vh|^2$, and on the support of $d\theta$, the latter multiplied by a constant controls $|s|^b|d\theta|_{\rm time}$.
Since $|V\log s|\lesssim |VG|/|G|$ and $-\log|G|=-D\log|s|+O(1)$, the second estimate controls the energy on the radial shell.

\subsection{Cut-off functions at isolated zeros}\label{so:sec}

\begin{lemma}\label{so:zero}
At an isolated zero $p$ of the field on an ordinary small chart or an adapted chart, for the coordinate radius $r$, the lifted current $R$ satisfies $\mathfrak d_R(-\log r)=0$.
If the algebraic multiplicity of zero in $dV_p$ is at most one, then for $0<c<C$ we have
\begin{equation}\label{ff:abs}
       \int_{\{e^{-Cj}<r<e^{-cj}\}}
                  \frac{|V|}{r}\,d\tau=o(j).
\end{equation}
In particular, there exist smooth invariant cut-off functions $0\le\chi_j\le1$, identically one near $p$, with supports shrinking successively, and satisfying $\int |d\chi_j|_{\rm time}\,d\tau\to0$.
\end{lemma}
\begin{proof}
Applying the preceding criterion to the coordinate tuple gives the first assertion. For any tuple $G$ having $p$ as an isolated zero, there exists $h>0$ such that $-\log|G|$ lies between
$-\log r-O(1)$ and $-h\log r+O(1)$, hence
\eqref{ff:projective} applies to the shell in \eqref{ff:abs}.
When $dV_p$ is invertible, it suffices to use directly the coordinate tuple and $|V|\asymp r$.

Otherwise, choose coordinates $(X,t)$ such that the linear part is $(AX,0)$, where $A$ is invertible. By the inverse function theorem, we can take $x=VX$ together with $t$ as new coordinates, and then we have
\begin{equation}\label{ff:form}
 Vt=t^\ell b(t)+O(r|x|),\qquad
 Vx=Ax+O(r)(|x|+|t|^\ell),
 \qquad b(0)\ne0,\quad\ell\ge2 .
\end{equation}
Indeed, $Vt$ contains no linear term, and by the isolatedness of the zero it cannot be identically zero on $x=0$; the second equality follows by applying $(x,Vt)$ to $VX$ in the original coordinates.
The two coordinate radii are comparable with each other, so we can enlarge the shell by adjusting $c,C$.

Take $G=(x,t^\ell)$. On $|x|\ge|t|^\ell$, we have
$|Vx|\gtrsim|x|$ and $|V|/r$ is bounded, so by \eqref{ff:projective} we get \eqref{ff:abs} on this region. In the projective chart $h=x/t^\ell$ on $t\ne0$, when $|h|\le2$ we have $r\asymp|t|$ and
\[
 Vh=Ah+O(|t|),\qquad
 |V|/r\asymp |V\log t|\asymp |t|^{\ell-1}.
\]
Taking $s=t$, $D=\ell$, $b=0$, $l=\ell-1$, by the above criterion we get \eqref{ff:gain}, so that the contribution to the integral from the part $|h|\le1$ is $O(1)$.

Finally, use an invariant norm in coordinates linearizing the group action, and take a smooth cut-off function of $-\log r/j$ which takes the value zero when the argument is less than one and one when it is greater than two.
On this shell, the absolute value of its time derivative is bounded by $C|V|/(jr)$, which proves the stated conclusion.
\end{proof}

\section{The common Cauchy transform and two cases of growth}\label{main:alternatives}

The slopes determine the coefficients of a common Cauchy transform in the rescaled logarithmic derivatives. To constrain the remaining constants, we use the cutoff functions in \S\ref{main:zeros} at the isolated zeros. We first assume that \eqref{asi:degrees} holds, and afterwards verify this condition for the minimizing flag in Corollary~\ref{asim:main}.

\subsection{The common Cauchy transform at record radii}\label{acm:sec}

On the planes with measure described in \S\ref{ajr:sec} (including any transported lift), recall the record radii in \S\ref{bss:sec}. For any $d=\operatorname{ord}m<s<2$, the same maximization procedure gives arbitrarily large $R$ satisfying
\begin{equation}\label{acm:record}
                 m(tR)\le t^s m(R)\qquad(t\ge1).
\end{equation}
To cover the smoothed mass in \S\ref{acp:sec}, we allow $s\le s_*<2$ to vary and let $R\to\infty$, where the normalizing mass $M=M(R)$ satisfies
\begin{equation}\label{acm:scale}
       M\to\infty,\qquad m(tR)\le t^s M\quad(t\ge1).
\end{equation}
Taking a typical marked point as the origin of coordinates, put $S_R(a)=a/R$, and for an intrinsic density $\xi$ write
\[
        \mu_R=\frac{(S_R)_*\omega}{M},\qquad
        \xi_R=\frac{(S_R)_*\xi}{M} .
\]
All limits of measures are understood in the sense of vague convergence.

\begin{theorem}\label{acm:main}
Fix countably many intrinsic complex measures $\xi$ with finite total absolute mass on the plaques and absolutely continuous on the plaques. Almost surely, under condition \eqref{acm:scale}, $\mu_R$ is relatively compact, and every limit $\mu$ satisfies
\begin{equation}\label{acm:mass}
   \mu(\overline D_t)\le\max(1,t^s)\quad(t>0),\qquad
   \mu(\overline D_1)=1\quad\text{if }M=m(R).
\end{equation}
If the exponent varies, we take here its upper limit. Along every such convergent sequence, we have simultaneously for all the specified densities
\begin{equation}\label{acm:weak}
                    \xi_R\longrightarrow[\xi]_\omega\mu .
\end{equation}
Their total variations can also be included.

For the source terms $\kappa_j$ in this family, put $d_j=[\kappa_j]_\omega$. Suppose that $F_j\in L^1_{\rm loc}(\C)$ is smooth near the marked point, satisfies $\partial_{\bar z}F_j=\pi\kappa_j$, and the disk mean of its absolute value is $o(r)$ along some unbounded sequence (such as $2\partial_z e_j$ in Theorem~\ref{boa:main}). For a smooth nondecreasing radial cutoff function $\psi$ which is zero on $D_7$ and one outside $D_9$, put
\begin{equation}\label{acm:kernel}
 \begin{split}
  G(z)&=\int_{\C}\left(\frac1{z-a}+\frac{\psi(a)}a\right)
                                                      d\mu(a),\\
  c_j^\psi(R)&=F_j(0)+
          \int_{\C}\frac{1-\psi(a/R)}a\,d\kappa_j(a).
 \end{split}
\end{equation}
In the expression of $G$, the second term of the integrand is defined to be zero near $a=0$. Then for every $1\le p<2$, we have in $L^p_{\rm loc}(\C)$
\begin{equation}\label{acm:common}
    \frac{R}{M}F_j(Rz)
           =\frac{R\,c_j^\psi(R)}{M}
                         +d_jG(z)+o(1).
\end{equation}

When $\limsup s<1$, take $s_*<1$ on the tail of the sequence, and in this case we can use in \eqref{acm:common}
\begin{equation}\label{acm:sublinear}
       c_j(\infty)=F_j(0)+\int_{\C}\frac{d\kappa_j(a)}a,
                  \qquad G(z)=\int_{\C}\frac{d\mu(a)}{z-a} .
\end{equation}
In this case, if the disk mean of the absolute value of $F_j$ tends to zero along some unbounded sequence, then $c_j(\infty)=0$.
\end{theorem}

\begin{proof}
By \eqref{acm:scale}, $\mu_R$ is relatively compact in the vague topology. Taking limits on open disks and letting the radii decrease, we obtain the upper bound in \eqref{acm:mass}. When $M=m(R)$, the closed unit disk retains a mass of at least one. By Theorem~\ref{amax:main}, on some common set of full measure fixed before the choice of the sequence, we have
\[
       |\xi_R|(D_A)\le C_{y,\xi}\,m(AR)/M\le C_{y,\xi}A^{s_*}
                  \qquad(A\ge1).
\]
For $\phi\in C_c(D_A)$, take $\varphi(z)=\phi(Az)$, apply \eqref{ajr:test} at $AR$, and then multiply by the bounded factor $m(AR)/M$ to obtain \eqref{acm:weak}.

Put $K(z,a)=(z-a)^{-1}+\psi(a)/a$. Fixing one $R$ in \eqref{acm:scale} and letting $A$ vary, the maximal estimate gives $|\kappa_j|(D_t)=O_y(t^{s_*})$ at infinity. Thus by Lemma~\ref{sfl:kernel},
\[
 \frac R M(F_j(Rz)-c_j^\psi(R))
    =\int K(z,a)\,d(\kappa_j)_R(a)
    \longrightarrow d_jG(z)\quad\text{in }L^p(D_A).
\]
In fact, when $|a|>B>2A+10$, the kernel is $O_A(|a|^{-2})$. Summing over dyadic annuli for the rescaled measures and their limits, we obtain in both cases a tail $O_{y,A}(B^{s_*-2})$. On bounded sets, cut off the singularity continuously at distance $\epsilon$, and by the Minkowski inequality the resulting error is $O_{y,A,B,p}(\epsilon^{2/p-1})$. Apply \eqref{acm:weak} to the remaining part after providing it with a smooth outer cutoff function. When $s_*<1$, omit the correction term, in which case the tail is $O_{y,A}(B^{s_*-1})$, and apply the last assertion of Lemma~\ref{sfl:kernel}.
\end{proof}

Since $\partial_{\bar z}G=\pi\mu$ is real, $\Re(G\,dz)$ is closed in the sense of distributions. Its real-valued primitive $u\in W^{1,p}_{\rm loc}(\C)$ ($1<p<2$) satisfies $2\partial_z u=G$ and $\Delta u=2\pi\mu$.

\subsection{Isolated zeros with at most one slow variable}\label{asi:sec}

Apply Proposition~\ref{dch:main} in the metric of the finite chart model $U$, where the linearization of the field at each zero is nonnilpotent. We use complete flags of finite absolute curvature on the transported probability lift. As in Theorem~\ref{acm:main}, let $F_i=2\partial_z e_i$, $\kappa_i=(\Delta e_i/2\pi)dA$, and write $d_i=[\kappa_i]_\omega$. We assume
\begin{equation}\label{asi:degrees}
          d_0=0,\qquad b_i=d_i-d_{i-1}>0\quad(1\le i\le m).
\end{equation}
We only need these conditional slopes to be positive. At each isolated zero of the field, if the algebraic multiplicity of zero in the linearization is at most one, we assume that there exist smooth cutoff functions $0\le\chi_L\le1$ which are one near this zero, have shrinking supports, and satisfy
\begin{equation}\label{asi:shell}
          \int_{\rm pl}|d\chi_L|_{\rm time}\,d\tau
                                       \longrightarrow0 .
\end{equation}
Here $d\tau$ is the product of $w_U^2dA$ and the transverse measure, in affine coordinates $|d\chi|_{\rm time}=|d\chi|/w_U$, and we adopt the convention of averaging over charts. By compactness and local finiteness of the branches, there are only finitely many isolated zeros.

For a sequence $u=(u_0,\ldots,u_m)$, write $\delta_0u=u_0$, and for $i\ge1$ write $\delta_i u=u_i-u_{i-1}$. The following theorem uses the common transform and the centers in \eqref{acm:common}, with the notation
\[
    f_i^R(z)=\frac R M F_i(Rz),\qquad
                   C_i^R=\frac R M c_i^\psi(R).
\]
Write $f^R=(f_i^R)_{i=0}^m$ and $C^R=(C_i^R)_{i=0}^m$.
We allow all scales satisfying \eqref{acm:scale}, requiring that the exponents be bounded above by $s_*<2$ and that $\mu_R\to\mu\ne0$. For $M=m(R)$, this includes every sequence of record radii $R\to\infty$ with $s\le s_*<2$ along which $\mu_R$ converges vaguely, since the limit is nonzero by \eqref{acm:mass}. When $s_*<1$, we can use \eqref{acm:sublinear} instead. Write $A_R=1+\max_i|C_i^R|$.

\begin{theorem}\label{asi:main}
For almost every marked plane, along all the above sequences we have
\begin{equation}\label{asi:gate}
     \frac{1}{A_R}\min_{1\le i\le m}|\delta_i f^R|
                          \longrightarrow0\quad\text{locally in measure}.
\end{equation}
There exists $\eta\in(0,1)$ depending only on the fields in the charts, such that whenever
\begin{equation}\label{asi:small}
                 A_R^{1-\eta}M^{-\eta/2}\longrightarrow0 ,
\end{equation}
we have
\begin{equation}\label{sfl:gate}
 \min_{1\le i\le m}\frac{|\delta_i f^R|}{b_i}
                  \longrightarrow0\quad\text{locally in measure}.
\end{equation}
In this case, $G$ takes at most $m$ values almost everywhere.
\end{theorem}

\begin{proof}
Let $\chartenergy$ be the energy density in Proposition~\ref{dch:main}, so that $|\kappa_i|\le \chartenergy\,dA$. Put
\[
        W_R(z)=\frac R M w_U(Rz),\qquad
        N_R(z)=\frac R M\sqrt{\chartenergy(Rz)} .
\]
On each fixed disk, by Theorem~\ref{amax:main} and \eqref{acm:scale} we get $\|N_R\|_2=O_y(M^{-1/2})$. By \eqref{ddk:bounds},
\begin{equation}\label{asi:speed}
       |f^R|\le C W_R,\qquad W_R\le C(|f^R|+N_R).
\end{equation}
In a compact subchart, write $y_U'=gV$ for the map to $U$, where $|g|\asymp w_U$, and write $A=DV$. Taking the ambient space projections $\Pi_i$ in \S\ref{pla:sec}, by Lemma~\ref{pla:time} we get
\begin{equation}\label{asi:flag}
 F_i=g\tr(\Pi_i A)+O(\sqrt{\chartenergy}),\qquad
 |g|\|(1-\Pi_i)A\Pi_i\|\le C\sqrt{\chartenergy},\qquad |g||V|\le C\sqrt{\chartenergy} .
\end{equation}
In the trace formula, the metric error is $O(|g||V|)$.

\paragraph{Exclusion of isolated zeros.}
For the isolated zeros covered by \eqref{asi:shell}, fix pairwise disjoint neighborhoods whose closures contain no other zeros. Denote the union of these neighborhoods by $E$, and denote the sum of the cutoff functions with shrinking supports in them by $\chi_L$. By the upper bound $\chi_L|\kappa_i|+
C|d\chi_L|_{\rm time}\,d\tau$ given by \eqref{ddk:bounds} and by \eqref{asi:shell}, the total absolute mass of $\lambda_{i,L}=\pi^{-1}\partial_{\bar z}(\chi_L F_i)\,dA$ on the plaques tends to zero. Before choosing the marked point, first extract a subsequence so that these total masses are summable. Since conditional expectation is a contraction in $L^1$, almost surely we have $\ell_L=([\lambda_{i,L}]_\omega)_i\to0$. Also by $|\chi_L F_i|\le |F_i|$ and \eqref{boa:means}, the disk mean assumption is satisfied for each cutoff function. Write $\mathbf d=(d_i)_i$. For each fixed $L$, Theorem~\ref{acm:main} gives
\[
 f^R=C^R+\mathbf d G+o(1),\qquad
 \chi_L(y_U(Rz))f^R=D_L^R+\ell_L G+o(1).
\]
From any subsequence, further extract a subsequence so that $N_R$ and all the error terms tend to zero almost everywhere. On this set of full measure, we have $f^R(z)\to0$ along all the indices satisfying $y_U(Rz)\in E$. In fact, if along some subsequence we have $|f^R(z)|\ge\epsilon>0$, then by \eqref{asi:speed}--\eqref{asi:flag} we get $|V|\le C N_R/\epsilon$, so that the image points approach the listed zeros. In the same set of full measure choose $z'$ satisfying $\Delta_{z,z'}G=G(z')-G(z)\ne0$ (such a point exists by $\partial_{\bar z}G=\pi\mu\ne0$). Fix $L$ so that $|\ell_L\Delta_{z,z'}G|<\epsilon/2$ and $\ell_L\ne\mathbf d$. Then the cutoff function at $z$ is eventually equal to one. The second expansion gives $|\chi_L f^R|(z')\ge\epsilon/3$, and by the same argument $y_U(Rz')$ also approaches the listed zeros, so the cutoff function there is eventually equal to one as well. Subtracting the formulas at the two points gives $(\mathbf d-\ell_L)\Delta_{z,z'}G=0$, a contradiction.

\paragraph{Power estimate.}
We assert that on the compact complement of $E$, for some $0<\eta<1$ we have
\begin{equation}\label{asi:power}
       \min_{1\le i\le m}|\delta_i f^R|
            \le C W_R^{1-\eta}N_R^\eta .
\end{equation}
We work on the analytic closure of the graph of the line spanned by the field, and adjoin invertible frames $B$ whose first column spans this line. Put $D=B^{-1}AB$. We assert that where $V=0$ and $D$ is upper triangular, we necessarily have $\prod_{i=1}^m D_{ii}=0$ (the columns are numbered from zero). Otherwise, since the zeros with invertible linearization have been excluded, we must have $D_{00}=0$, and zero is a simple eigenvalue of $A$ whose eigenspace is the limiting field line spanned by the first column of $B$. By the choice of the cutoff functions, this zero must be nonisolated. Take $m$ independent coefficients of the field as coordinates $u$. By the identity theorem, the last coefficient vanishes identically on the curve $u=0$. Thus $V=C(u,t)u$, where $C(0,0)$ is injective with image $\operatorname{im}A$. Consequently every limiting line of the lines spanned by the field is contained in $\operatorname{im}A$, while the latter is disjoint from the kernel in the projective space.

Apply the analytic Nullstellensatz on the graph provided with \emph{all} adapted invertible frames. Locally, some power of the above product belongs to the ideal generated by the coefficients of the field and the strictly lower triangular entries of $D$. Now restrict to unitary frames. By compactness, for some $0<\gamma<1$ we have the upper bound $C(|V|+\sum_{i>j}|D_{ij}|)^\gamma$. In an adapted unitary frame, by \eqref{asi:flag} the quantity in the parentheses is $O(N_R/W_R)$, and $\delta_i f^R=(R/M)gD_{ii}+O(N_R)$. If $N_R<W_R$, taking the $m$-th root gives \eqref{asi:power}, where $\eta=\gamma/m$. Otherwise apply \eqref{asi:speed}.

Along the extracted subsequence, by the first expansion and \eqref{asi:speed} we get $W_R/A_R=O_z(1)$. Outside $E$ apply \eqref{asi:power}, and on $E$ apply the preceding convergence. Since $A_R\ge1$ and $N_R\to0$, the subsequence criterion proves \eqref{asi:gate}. Under condition \eqref{asi:small}, since $\sqrt M N_R$ is locally bounded in $L^2$, the factor $A_R^{1-\eta}N_R^\eta$ tends to zero locally in measure. Extract once more a subsequence so that it converges almost everywhere. Now in \eqref{asi:power} multiply it by $(W_R/A_R)^{1-\eta}=O_z(1)$. Since also each $b_i>0$, the same criterion gives \eqref{sfl:gate}.

Extract a common subsequence along which each center difference $\delta_i C^R$ converges to a constant $B_i$ on the Riemann sphere. By \eqref{acm:common} and \eqref{sfl:gate}, for almost every $z$ there is an index $1\le i\le m$ with $B_i$ finite and $B_i+b_iG(z)=0$. Thus $G(z)$ belongs almost everywhere to the finite set of such values $-B_i/b_i$.
\end{proof}

\begin{cor}\label{asi:sub}
Suppose that \eqref{asi:degrees} and \eqref{asi:shell} hold. Put
\begin{equation}\label{asi:near}
 d_*=\frac{1-\eta}{1-\eta/2}<1 ,
\end{equation}
where $\eta$ is taken from \eqref{asi:power}. For $d_*<\alpha<1$, along all the sequences in Theorem~\ref{asi:main} satisfying $M\ge R^\alpha$, \eqref{sfl:gate} holds. Almost surely, one of the following cases holds:
\begin{enumerate}
\item $d\le d_*$. Among the coefficients $\delta_i c(\infty)$ ($1\le i\le m$) there are both zero and nonzero terms.
\item $d=1$. There exists a sequence of record radii with exponents decreasing to one and satisfying $m(R)=R^{1+o(1)}$, and every transform $G$ thus obtained takes at most $m$ values almost everywhere.
\end{enumerate}
\end{cor}

\begin{proof}
For the cutoff centers, by \eqref{jtr:max} and $d\le1$, dyadic summation from $1$ to $9R$ gives $c_i^\psi(R)=O_{y,\epsilon}(R^\epsilon)$, where the integral near zero is finite by smoothness. When $s_*<1$, by the absolute convergence of the integral in \eqref{acm:sublinear}, the alternative centers $c_i(\infty)$ are fixed and finite. Thus in both cases, from $M\ge R^\alpha$ we get $A_R=O_{y,\epsilon}(R^{1-\alpha+\epsilon})$. Since $1-\eta-\alpha(1-\eta/2)<0$, taking sufficiently small $\epsilon>0$ gives \eqref{asi:small}.

Use record radii with $M=m(R)$, so that $\mu(\overline D_1)=1$. For $d<s<1$, take $C^R=Rc(\infty)/M$. If all the differences are zero, then from $c_0(\infty)=0$ given by Proposition~\ref{jtr:drift} we get $A_R=1$, so that \eqref{asi:gate} forces $G=0$, contradicting $\partial_{\bar z}G=\pi\mu$. Hence $A_R\asymp_y R/M\to\infty$. Dividing the common expansion by $R/M$, we obtain its convergence locally in measure to $c(\infty)$, and thus by \eqref{asi:gate} at least one difference must be zero.

If $d>d_*$, take $d_*<\alpha<d<s$ and arbitrarily large $r$ satisfying $m(r)>r^\alpha$. Maximizing $m(t)t^{-s}$ over $t\ge r$ gives a record radius $R$ satisfying $M\ge R^\alpha$. When $d<1$, we can choose $s<1$. In this case all finite limits of $\delta_i C^R$ are zero, so \eqref{sfl:gate} again forces $G=0$. When $d=1$, let $s\downarrow1$ and $\alpha\uparrow1$, and take any fixed lower bound exponent in $(d_*,1)$ to apply Theorem~\ref{asi:main}.
\end{proof}

\subsection{Two cases of growth on the diffuse current}\label{asim:sec}

\begin{cor}\label{asim:main}
In the setting of Theorem~\ref{bda:main}, there exists a transported probability measure of finite energy on the complete flags satisfying \eqref{asi:degrees} and \eqref{asi:shell}. Thus Theorem~\ref{asi:main} and the dichotomy of Corollary~\ref{asi:sub} apply to the diffuse part. In particular, $m\ge2$.
\end{cor}

\begin{proof}
When $m=1$ take the unique flag, and otherwise take the minimizing flag in Theorem~\ref{bsf:main}. By Proposition~\ref{dch:main} both the absolute curvature and the energy are finite, so Theorems~\ref{boa:main} and~\ref{acm:main} both apply to this lift, and when $d<1$ Proposition~\ref{jtr:drift} also applies.

\paragraph{Coefficients on the base space and the anchor map.}
Take any nonzero saturated restriction $R'_W$ on the base space, and put $R'=w_*R'_W$ and $D=B_U^\vee$. By Theorem~\ref{pclk:main} we get $D\cdot R'=0$. Applying the proof of Corollary~\ref{pwr:shell} to the anchor ideal in these quotient charts, we get $\mathfrak d_{R'}(-e_0+C)=0$. Taking the cutoff function identically one, we see that the integral of $\kappa_0$ on this restriction is zero. By \eqref{log:choice} the embedding form $c_1(H)$ is positive. On the graph open set of full trace measure the spatial speed is nonzero, so $R'_W\cdot\pi^*H>0$.

Since the Jensen ratios remain unchanged under pullback of sets of full measure, by Theorem~\ref{ajr:main} these sign relations on all restrictions of the base space pass to the lift. Thus almost surely we have
\[
 d_0=[\kappa_0]_\omega=[(wy)^*c_1(D)]_\omega=0,\qquad
             [(\pi y)^*c_1(H)]_\omega>0 .
\]

\paragraph{The first quotient.}
Use $s,q,\delta,H,E$ from \eqref{log:choice}. Let $a_U:B_U\to TU$ denote the anchor in an adapted chart. On the regular locus take the homogeneous polynomial map of degree $s$ on $N_U$
\[
 \begin{split}
  \mathcal A_1(v)(e^{\otimes s})
      &=
      \big(d\pi_U(a_U(e))\wedge d\pi_U(\widetilde v)\big)^{\otimes s}
         \,\pi_U^*\!\left(\frac{\sigma_E}{\sigma_\Delta^{s\delta}}\right),\\
  \mathcal A_1(v)&\in (B_U^\vee)^{\otimes s}\otimes\pi_U^*\OO_X(-H) ,
 \end{split}
\]
where $\widetilde v$ represents $v$. The wedge kills any added multiple of $a_U(e)$, so this expression is independent of the representative. We claim that on the family $\|\mathcal A_1(v)\|\le C\|v\|^s$ for the adapted quotient norm and the metric on $D$ induced by a Cartier power.

We may take every point of the typical plane in the support
of $R$. Indeed in a regular box the support is the union of
plaques with labels in the support of the transverse measure,
and holonomy preserves that support. Proposition~\ref{log:miss}
therefore keeps the entire plane away from a fixed neighborhood
of $P_-$. On every remaining transverse prime $\mathcal J_0$
is regular at its generic point, hence so is the pullback of
$\mathcal J$. At the generic point of an invariant prime work
in spatial coordinates in which the boundary has equation
$x_1\cdots x_k=0$, $k\le2$. Write $\pi_{\rm ad}$ for the spatial projection in the adapted chart. By Theorem~\ref{log:charts}, locally $\pi_{\rm ad}^*x_i=z_i^q$ for $i\le k$. For $i>k$ let $z_i=\pi_{\rm ad}^*x_i$. Then
\[
 \frac{\bigl(\pi_{\rm ad}^*(dx_1\wedge dx_2)\bigr)^{\otimes s}}
      {\prod_{i=1}^k z_i^{s(q-1)}}
   =q^{ks}(dz_1\wedge dz_2)^{\otimes s}.
\]
This calculation requires no independence of the functions $z_i$, even when the prime maps to a crossing of two boundary components.
Thus the ambient tensor $\mathcal J$ has no divisorial poles near the support. By Hartogs' theorem it extends there even at intersections and field zeros. Inserting the anchor and orthogonal representatives gives the claimed bound by compactness.

Take a nonzero parallel generator $\xi$ of the first normal line. Up to a constant $h=e_1-e_0=\log\|\xi\|_U$. On the graph open set off $E+\Delta$ with $Vx=1$, identical vanishing of $\mathcal A_1(\xi)$ would give $\theta_1(\xi)=0$. By successive differentiation in \eqref{bdb:rows} all $m$ independent rows would annihilate $\xi$, which is impossible. The plane is dense, hence the zeros are isolated and almost every mark misses them by plaque integration. Jensen's formula for $\mathcal A_1(\xi)$, after taking a common Cartier power, dropping the nonnegative count and dividing by $s$ times this power, gives
\[
 M_Rh-h(0)\ge
 J_R\big((wy)^*c_1(\pi_U^*H/s-D);0\big)-C_{y,F}.
\]
Divide by $T(R)$ and use Theorem~\ref{ajr:main}. Since $\pi=\pi_U w$, we obtain
\[
 b_1=[\kappa_1-\kappa_0]_\omega
                 \ge \frac{1}{s}[(\pi y)^*c_1(H)]_\omega>0 .
\]

When $m\ge2$, by $\Delta=4\mathcal L$ the conditional slopes in \S\ref{bsf:sec} satisfy $b_i=(2/\pi)s_i$. Thus by \eqref{bsf:convex} on all saturated restrictions, almost surely we have $b_{i+1}\ge b_i$. This proves \eqref{asi:degrees}.

Lemma~\ref{so:zero} gives \eqref{asi:shell}, independently of the choice of the flag. When $m=1$, neither of the above two cases can occur. A single coefficient cannot be both zero and nonzero, while $G$ being constant contradicts $\partial_{\bar z}G=\pi\mu$ and $\mu(\overline D_1)=1$.
\end{proof}

\proofpart{Linear growth of disk area}

\section{Reduction to the one-parameter case}\label{main:algebra}

We first exclude the case $d<1$. In this case, among the limiting normal coefficients given by Corollary~\ref{asim:main} there are both zero terms and nonzero terms. We use the algebraic equations of the foliation to prove that these two behaviors cannot coexist.

\begin{theorem}\label{vex:main}
In the setting of Corollary~\ref{asim:main} with algebraic finite quotient charts, the case $d<1$ has measure zero regardless of the number of zero eigenvalues. Thus $d=\operatorname{ord}m=1$ almost surely, and each limiting transform $G$ obtained along the record sequences in the second case of Corollary~\ref{asi:sub} takes at most $m$ values almost everywhere.
\end{theorem}

We shall prove this theorem in \S\S\ref{main:algebra}--\ref{main:parameter}. At the rescaled points, the parallel flag triangularizes the variational equation; then, by using logarithmic differentials we reduce the problem to a finite approximation problem in one parameter.

\subsection{Detecting the normal coefficients which are zero}\label{asg:sec}

We keep the distribution law of the flag in Corollary~\ref{asim:main} and the notation $e_i,F_i,d_i,\delta_i$ in \S\ref{asi:sec}. At a typical marked point satisfying $d<1$, fix $d<s_*<1$, choose record radii satisfying \eqref{acm:record} with $s=s_*$, and extract a subsequence as in Theorem~\ref{acm:main}. Let
\[
  M=m(R),\qquad a_R=M/R,\qquad c_i=c_i(\infty),\qquad
  J_0=\{1\le i\le m:\delta_i c=0\}.
\]
Then $M\to\infty$, $a_R\to0$ and $c_0=0$. By Corollary~\ref{asi:sub}, both $J_0$ and its complement in the normal index set are nonempty. The uncorrected expression \eqref{acm:sublinear} gives
\begin{equation}\label{asg:old}
 F_i(Rz)=c_i+a_R d_iG(z)+o(a_R)
                  \qquad\text{locally in }L^p,\quad 1<p<2.
\end{equation}
Here $F_i=2\partial_z e_i$ is first calculated in the original coordinates and then evaluated at $Rz$. Write $\mathbf F=(F_0,\ldots,F_m)$. Moreover, we have $\partial_{\bar z}G=\pi\mu$, $\mu(\overline D_1)=1$, and for $t\ge1$ we have $\mu(\overline D_t)\le t^{s_*}$.

In algebraic \'etale coordinates, write the velocity vector as $hV$, so that on compact subcharts we have $r=\|\mathrm{anchor}\|\asymp |V|$, and denote by $A=DV$ the usual Jacobian matrix. Let $v_*$ be the sum of the speed on the base space and the speeds of the various planes of the flag in the ambient space (including $[V]$), all the speeds being calculated with smooth metrics. We may also add any fixed finite number of speeds whose squares have finite total plaque integrals. On each fixed rescaled disk,
\[
       \|v_*(R\,\cdot)\|_{L^2(D_C)}
          =O_y(\sqrt M/R)=o(a_R).
\]
This follows from Proposition~\ref{dch:main}, Theorem~\ref{amax:main} and \eqref{acm:record}. Before choosing the record terms, we may fix in advance a countable test family and its absolute densities.

In an adapted unitary basis, it follows from \eqref{asi:speed} and \eqref{asi:flag} that the difference between $hA$ and some upper triangular matrix with diagonal entries $\delta_i \mathbf F$ is $O(v_*)$, and
\[
     |\mathbf F|\le C |h|,\qquad |h|\le C(|\mathbf F|+v_*),
                      \qquad |h||V|\le C v_* .
\]
The derivatives of the coordinate changes and of the smooth metrics contribute only $O(|h||V|)$. When $\mathbf F(Rz)\to c\ne0$ and $v_*(Rz)\to0$, $|h|$ has both an upper bound and a strictly positive lower bound at these points, and each limit point is a zero of the vector field. Counting multiplicities, the Jacobian matrix there has $a=m-|J_0|$ nonzero eigenvalues and $k=1+|J_0|$ zero eigenvalues. Write $\sigma_i(A)=[T^i]\det(\Id+TA)$. In the original algebraic coordinates, $\sigma_a(A)$ at such a zero is exactly the product of all the nonzero eigenvalues. Therefore
\begin{equation}\label{asg:project}
       H=\frac{\sigma_{a+1}(A)}{\sigma_a(A)}
\end{equation}
is holomorphic nearby. For the subsequence extracted simultaneously, at the points where \eqref{asg:old} holds pointwise and $v_*(Rz)=o(a_R)$, put $B_*=\sum_{i\in J_0}b_i>0$. On each such branch of the coordinate chart,
\begin{equation}\label{asg:first}
 hH=\frac{\sigma_{a+1}(hA)}{\sigma_a(hA)}
    =\sum_{i\in J_0\cup\{0\}}\delta_i \mathbf F(Rz)+o(a_R)
    =a_R B_*G(z)+o(a_R).
\end{equation}
In fact, the entries of $hA$ are bounded, hence omitting the $o(a_R)$ error terms only produces an error of $o(a_R)$ in each coefficient. Each nonzero first order term in the numerator uses all the $a$ nonzero components of $(\delta_i c)_i$, whose product is exactly the limit of the denominator, and we have $d_0=0$.

\subsection{A one-parameter criterion using logarithmic differentials}\label{vfg:sec}

We allow the absolute value to take values in an arbitrary totally ordered multiplicative group. Denote by $\mathcal O,\mathfrak m,\kappa$ the valuation ring, the maximal ideal and the residue field respectively. Let $k$ be an algebraically closed field of characteristic zero with the trivial valuation, $F/k$ an extension of finite transcendence degree, and suppose that there exists a nonzero $k$-derivation $\partial:F\to F$ satisfying
\begin{equation}\label{vct:strict}
                     |\partial f|<|f|\qquad(f\ne0).
\end{equation}

Let $M$ be a finite dimensional differential module over $(F,\partial)$ with operator $\nabla$, and let there be given a surjection of differential modules
\[
             M\longrightarrow\Omega_{F/k},\qquad
             \nabla(df)=d(\partial f)
                        \quad\text{on the target}.
\]
Let $N\subset M$ be the kernel of the composite of this map with evaluation at $\partial$. The kernel $N$ is invariant under $\nabla$. Suppose that each nonzero $\eta\in N$ satisfies a relation
\begin{equation}\label{vfg:back}
                 \eta=\sum_{i=1}^l a_i\nabla^i\eta,
                      \qquad a_i\in\mathcal O .
\end{equation}

\begin{prop}\label{vfg:one}
Suppose that the valuation is nontrivial. Then its rational rank is one, $\kappa=k$, and for each $t\in\widehat F$ satisfying $0<|t|<1$, the completion of the algebraic closure of $F$ is equal to the closure of $k(t)^{\rm alg}$ in it. Here the absolute value is the real-valued absolute value given by the value group of rational rank one.
\end{prop}

\begin{proof}
Let $L\subset\Omega_{F/k}$ be the $\mathcal O$-module spanned by $d\log f$ ($f\in F^\times$), and let $I$ be its image under evaluation at $\partial$. By \eqref{vct:strict} we have $I\subset\mathfrak m$. Since for $h\ne0$ we have $\partial h/h\in I$ and $dh=h\,d\log h$, combining the identity $\nabla(d\log f)=d(\partial f/f)$ with the product rule we obtain
\[
      \partial(I^n)\subset I^{n+1},\qquad
      \nabla(I^nL)\subset I^{n+1}L\qquad(n\ge0).
\]
Each $\beta\in L$ whose value at $\partial$ is zero can be lifted to $N$. Project the relation \eqref{vfg:back} satisfied by this lift. If $\beta\in I^nL$, then all the terms on the right hand side belong to $I^{n+1}L$. Therefore by induction the kernel is contained in $\bigcap_n I^nL\subset\mathfrak mL$. Since $\mathfrak mL$ maps surjectively onto $\mathfrak m I$, by the comparability of principal ideals we get
\[
 \dim_\kappa L/\mathfrak mL=\dim_\kappa I/\mathfrak m I\le1 .
\]

To obtain the reverse estimate, take elements $x_i$ whose valuations are rationally linearly independent and units $z_j$ whose residue classes are algebraically independent. Suppose that
\[
 \sum a_i\,d\log x_i+\sum b_j\,d\log z_j
   =\sum c_l\,d\log f_l,\qquad a_i,b_j\in\mathcal O,\quad c_l\in\mathfrak m.
\]
By separability, this equality holds in the subfield generated by the elements involved. Take these elements as affine generators, and replace those of norm $>1$ by their inverses, so that the valuation has a center. Resolve the model and the divisor of the product of the nonzero generators \cite{Hir}. For the simultaneous monomialization used here, see also \cite[Theorem~1.1.11]{TemPrinc}. By properness the center lifts. In the regular local ring at this center, each $x_i,f_l$ is the product of a Laurent monomial in the regular parameters $p$ and a unit. The residue field of this local ring embeds into $\kappa$. Take $d\log p$ and the differentials of lifts of the elements of a transcendence basis of this residue field; by smoothness and separability, they form a basis over the function field. Thus for a unit $u$, the coefficients of $d\log(p^e u)$ are regular, and since $dp=p\,d\log p$, after reduction they are $(e,d\log\bar u)$. From the valuations of $x_i$ and characteristic zero it follows that their exponent column vectors are linearly independent. Reduction gives $\bar a_i=0$, and then the algebraic independence of the residue classes of $z_j$ gives $\bar b_j=0$.

Therefore, this nontrivial valuation has rational rank one, and $\kappa=k$. For each $f\ne0$ satisfying $|f|\ne1$, the class of $d\log f$ is nonzero, hence $g=\partial f/f\notin\mathfrak m I$. It generates $I$, since if there exists $h\in I$ satisfying $|h|>|g|$, then $g=(g/h)h\in\mathfrak m I$. Embedding the additive value group into $\Q$, we obtain on $F$, and then by continuity on $\widehat F$,
\[
 |\partial u|\le |g|\,|u|,\qquad |g|<1,
          \qquad |\partial u|=|g|\,|u|\quad (|u|\ne1).
\]
Any bounded $k$-derivation $D:F\to B=\widehat{F^{\rm alg}}$ is proportional to $\partial$: it is bounded by $\|D\|$ on $L$, hence vanishes on $\bigcap_n g^nL$; after clearing denominators we see that it vanishes on each differential form annihilating this direction.

\paragraph{One parameter.}
For topological generation, see also Temkin \cite{TemTr}. Extend the valuation \cite{ValExt}, and fix $t$ as in the proposition. Since the quotient of the value group of an algebraic extension by the original value group is a torsion group, the residue field extension is algebraic, and completion preserves the leading terms, we have $|B^\times|=|t|^{\Q}$ and $\kappa_B=k$. Therefore by Lemma~\ref{rr:complete}, $B$ is algebraically closed, and each closed subfield containing $A_0=\overline{k(t^{\Q})}$ (in constructing this field we adjoin all roots of $t$ of all orders) is also algebraically closed.

Adjoin the elements of a finite transcendence basis of $F/k$ to $A_0$ one by one, taking the closure at each step. Each closed field so obtained still has the same value group and residue field as $B$, hence by the same lemma it is still algebraically closed. Therefore the field finally obtained contains $F^{\rm alg}$, and thus is equal to $B$. If $A_0\ne B$, then the last strict extension step gives $B=\overline{A(u)}$, where $A$ is a closed algebraically closed field, and $u\in F$ is transcendental over $A$. By factorization into linear factors we see that the $A$-derivation determined by $Du=1$ satisfies $|Df/f|\le1/\operatorname{dist}(u,A)$, and hence extends continuously to $B$. It is equal to $c\partial$ on $F$, and then also on $\widehat F$. However, $Dt=0$ while $|\partial t|=|g||t|>0$, which contradicts $Du=1$. Hence $B=A_0$, that is, the closure of $k(t)^{\rm alg}$.
\end{proof}

\subsubsection*{Realization by sequences and the flag criterion}

For a sequence of positive numbers $r_n\to0$ tending to zero, denote by $\mathcal M(r)$ the set of all sequences of growth order $O(r_n^{-N})$ for some $N$, and by $\mathcal Z(r)$ the set of all sequences satisfying $o(r_n^N)$ for every $N$.

\begin{lemma}\label{vfg:diagonal}
Given a unital homomorphism from a countable ring $\mathcal A$ to $\mathcal M(r)$, we can extract a subsequence such that its image in $\mathcal M(r)/\mathcal Z(r)$ is an integral domain, and the fraction field $F$ of this integral domain embeds into this quotient ring. All representatives of any given element of $F$ have the same limit in $\PP^1(\C)$. The bounded elements form a valuation ring, whose residue map is just taking the finite limit. When a further subsequence is extracted, both the kernel and the valuation remain unchanged.
\end{lemma}
\begin{proof}
By the diagonal method extract a subsequence such that for all $P,Q\in\mathcal A$ and integers $N\ge0$, $|P_n|/r_n^N$ and $P_n/Q_n$ converge in $[0,\infty]$ and $\PP^1(\C)$ respectively (define the quotient to be zero where $Q_n=0$). Then each nonzero image eventually satisfies $|P_n|\ge c_P r_n^{N_P}$, hence its reciprocal belongs to $\mathcal M(r)$ after modification of finitely many terms. Therefore, all nonzero images are units in the quotient ring. From the power upper bound for the denominator we see that a nonzero fraction also has a power lower bound of the same form. Negligible perturbations or passage to a further subsequence change neither this property nor the limit. If the limit of a fraction is infinity, then its reciprocal tends to zero, from which the conclusion on the valuation follows.
\end{proof}

Denote by $|\cdot|_{\C}$ the modulus at the current index. Equality of valuations means that the moduli are comparable, and a positive valuation means convergence to zero. All identities hold modulo $\mathcal Z(r)$.

\begin{lemma}\label{vfg:comp}
Suppose that \eqref{vct:strict} holds on some valued differential field extension $E/F$, and that over this extension $N$ has a basis triangularizing the differential operator, with the moduli of the diagonal entries all at least one. Then \eqref{vfg:back} holds, and $N$ has a basis over $F$ such that all entries of the inverse of the matrix of $\nabla$ belong to the valuation ring.
\end{lemma}
\begin{proof}
Order the basis so that $\nabla e_i=\lambda_i e_i+\sum_{j>i}b_{ij}e_j$. For a nonzero vector whose first nonzero coordinate is the $i$-th coordinate $f$, applying the operator $\nabla-\zeta$ (where $\zeta=\lambda_i+\partial f/f$) eliminates this coordinate, and we have $|\zeta|=|\lambda_i|$. Repeat this process until the zero vector is obtained. The positions of the first nonzero coordinates of the nonzero vectors obtained successively are distinct, hence the monic relation in $\nabla$ given in this way is exactly the first linear dependence relation occurring among the iterates. For a vector defined over $F$, since extension of scalars preserves linear independence, the coefficients of this relation must belong to $F$. The moduli of the coefficients do not exceed the product of all the $|\zeta|$, while the modulus of the constant coefficient is exactly this product: in fact, at each step the constant coefficient changes from $c$ to $\partial c-\zeta c$, and the product rule gives the upper bound for all the coefficients. Dividing both sides by the constant coefficient proves \eqref{vfg:back}.

For each vector of an $F$-basis, using its relation \eqref{vfg:back}, take the first $l$ iterates starting from order zero. By elimination with the largest pivot chosen at each step, the $\mathcal O$-module $\Lambda$ spanned by all of them is free, and is contained in $\operatorname{span}_{\mathcal O}
\nabla\Lambda$. In a basis of $\Lambda$ write $\nabla x=\partial x+Ax$. From the above inclusion we obtain $\Id=AB+C$, where the entries of $B$ belong to the valuation ring, and since $\partial\mathcal O
\subset\mathfrak m$, the entries of $C$ all belong to $\mathfrak m$. Therefore the entries of $A^{-1}=B(\Id-C)^{-1}$ all belong to the valuation ring.
\end{proof}

\subsection{Variational equations in algebraic flags}\label{vft:sec}

We continue to consider the case $d<1$ in \S\ref{asg:sec}, and put $n=m+1$. Choose a countable algebraically closed subfield $k_0\subset\C$ over which some finite algebraic atlas, the frames and the anchors are all defined. In this way, the following scalar tests are already fixed before choosing the plane or the radii.

For an adapted algebraic chart $a:C\to V=C/G$ over an \'etale neighborhood in $U$, let $b:\operatorname{Fl}(TC)\to C$ be the full tangent flag bundle and $\mathcal P$ the relatively ample Pl\"ucker line $\bigotimes_{i=1}^{n-1}(\det \mathcal S_i)^\vee$, where $\mathcal S_i$ is the tautological subbundle of rank $i$. On $V$ take the graded algebra
\begin{equation}\label{log:flagalg}
        \bigoplus_{\ell\ge0}
           \big((a b)_*\mathcal P^{\otimes\ell}\big)^G .
\end{equation}
We use the entire ambient flag bundle here. Along $x=t^q$ the lift of $\partial_x$ is $(qt^{q-1})^{-1}\partial_t$ off the branch. In particular extension of the ordinary tangent identification across this divisor is not available. The chart automorphisms act by their differentials on the flag bundle and linearize $\mathcal P$. Relative ampleness, finiteness of $a$ and finite generation of finite group invariants give finite generation locally. Taking invariants commutes with \'etale base change by averaging. The identifications of Theorem~\ref{log:charts} induce isomorphisms on a common \'etale refinement. When a chart splits over a refinement, invariants on the
disjoint union of its translates identify with invariants on
one component under its stabilizer. A change of chart induces
the differential on the entire tangent flag bundle and its
canonical linearization on $\mathcal P$. On triple overlaps
the two composites differ by a group element, which acts
trivially on the invariant section algebra. Consequently these
identifications satisfy the cocycle condition in each degree
and commute with multiplication. Hence the graded algebras descend to $U$.

Their relative Proj is proper and agrees locally with the finite quotient of the flag bundle. Indeed, taking the product of the translates of a homogeneous section nonzero on a given finite orbit gives an invariant affine chart around that orbit. Over the common free open of the adapted charts we recover the ordinary flag bundle. Its generic fiber has a dense affine cell over the function field of $U$.

Write $Y$ for this relative Proj. It is normal, being
\'etale locally a finite quotient of a smooth flag bundle.
The map $\operatorname{Fl}(TC)\to Y$ is quasi-finite and
separated, as the composite of the finite quotient over the
chart base with the \'etale projection to $Y$. On the common
free open the ordinary differential identifies the generic
flag fibers after field extension. For a connected chart $C$, write $F=\C(U)$ and $E=\C(C)$. Then $\C(Y)=F(\mathbf t)$ and $\C(\operatorname{Fl}(TC))=E(\mathbf t)$ with the same affine-cell variables.
The Galois closure is $E^{\rm gal}(\mathbf t)$, since a purely
transcendental extension is linearly disjoint from a finite
algebraic extension. After deleting a proper closed subset
of $U$, the normalization of $Y$ in this last field is the
base change of the finite \'etale normalization of $U$,
since the base change is normal and has that function field.
No deletion depending on an individual flag is needed.

\subsubsection*{Scalar tests in finite charts}

\begin{lemma}\label{vft:tuple}
On the smooth algebraic charts and their full flag bundles, consider the countable collection of pairs consisting of a Zariski open set and a regular function $f$ on it, both defined over $k_0$, and exhaust these open sets by countably many compact pieces. After extracting a subsequence, at almost every rescaled point $z$ on each sheet in these compact pieces, we have simultaneously for all $f$ and positive integers $l$
\[
       |f'(Rz)|=o(a_R)\big(|f(Rz)|+r^l\big),
\]
where $r=r(Rz)$, and the prime denotes the original affine derivative. On any previously specified finite algebraic cover of the base chart, the projective energy estimate and the strip estimate of Corollary~\ref{pwr:shell} also hold for ideals extending coherently to a compact finite model, provided the zero set of the extended ideal lies over the zeros of the anchor. In particular, we may take an ideal supported at a single point over a zero of the anchor and extend it by the unit ideal. The lifts on all the unramified sheets give after extension by zero a closed positive current of locally finite mass, whose projection is bounded above by some fixed multiple of $R$.
\end{lemma}

\begin{proof}
Denote by $J$ the pullback of the ideal of the zeros of the anchor on the coarse space. For each integer $q>0$, put $B=(f,J^q)$ using local generators. Normalize the compact coarse space first in the function field of the chart, and then in its Galois closure. Both normalizations are finite. For the flags, the preceding generic-fiber argument shows that over a dense open set in $U$ both normalizations are obtained by pulling back finite covers of that open set. In particular we can avoid the branch locus for all the transported flags at once.

Since the normal chart is quasi-finite and separated, by \cite[Lemma~76.34.2]{ZMT} it is open in the space obtained by the first normalization. Take in this space the closure of the zero scheme of $B$, and add $J^q$ to its ideal globally. This both preserves the ideal on the original open set and makes it the unit ideal outside the inverse image of the zeros of the anchor. Pull it back to the Galois model, and use smooth tuple metrics in local embeddings. For a previously specified finite cover of the chart, apply this construction to each dominating component after normalization. On the common unramified open set, the estimates for the pulled back tuple give the estimates for the original tuple, while the trivial extension gives zero mass to the remaining part.

On $w(W^*)\subset U^\circ$, integrate the usual flag graphs with respect to the distribution obtained by transport, and do the same for each unnormalized saturated restriction of this distribution. By the transport property, the positive currents obtained are closed there. Since the original distribution is a probability measure on each fiber, their projections to this open set are all bounded above by $R$. Their areas under the embeddings of the coarse space are controlled by the chart energy in Proposition~\ref{dch:main}, so they remain closed after trivial extension across the omitted analytic locus \cite{Sib85} (see also \cite[Ch.~III, Theorem~2.3]{Cadg}). Deleting the above additional locus of the base space loses no flag mass. Indeed, almost every base plane is Zariski dense, so the set lost on each such graph is discrete.

Lift this current to all the sheets over the remaining open set. Take pairwise disjoint bounded local embeddings around a finite fiber, and use properness to shrink the neighborhood in the base space. On the remaining open set, the sum of the squared norms of the coordinates on the sheets is a bounded smooth plurisubharmonic function, and the pairing of its Hessian with the positive current below gives exactly the sum of the areas of the embeddings above. Applying the cutoff argument in \S\ref{stube:setup} to this function and a tuple defining the deleted locus below, we obtain a local upper bound for the total area up to the deleted locus. Thus the trivial extension above is closed \cite{Sib85}, has zero trace over the zeros of the anchor, and its projection on $U$ is at most the degree of the cover times $R$. On this normalization we use currents in local embeddings. With or without flags, Corollary~\ref{pwr:shell} gives on each restriction finite projective energy, the strip estimate and vanishing signed curvature.

To separate the sheets, take the translates $B_1,\ldots,B_N$ of the extended tuple on the Galois model (counting repetitions), and translate the metric at the same time. Put
\[
 \mathcal H_j=\bigoplus_{|A|=j}\bigotimes_{i\in A}B_i,\qquad
 u_j=\log\|\mathcal H_j\|,\quad 1\le j\le N.
\]
The list $\mathcal H_j$ generates the sum of the products of $j$ ideals with distinct indices; outside the inverse image of the zeros of the anchor, this ideal is the unit ideal. The direct sum of its product metrics is precisely the smooth tuple metric required in Corollary~\ref{pwr:shell}, and its squared norm is the elementary symmetric sum of the squared norms of the translates. Thus $u_j$ is invariant. The quotient of the Galois model by its group is finite and birational over the normal coarse space, hence isomorphic to it. Even over the deleted locus, each fiber is still a single orbit, so $u_j$ descends continuously along a typical plane. To calculate its Laplacian at a deleted point, take a disk meeting the deleted locus of the base space only at this point. Normalize the closures of the sheets over the punctured disk, and denote by $\varpi$ the resulting finite disk map of total degree $N$ (counting all branches). Since this disk avoids the zeros of the anchor, the lifted function $\tilde u_j$ is smooth there. For a compactly supported smooth test function $\varphi$, making a change of variables outside the central fiber and applying the Stokes formula on the space obtained by normalization, we get
\[
 N\int u_j\,\ddc\varphi
   =\int\tilde u_j\,\ddc(\varphi\circ\varpi)
   =\int(\varphi\circ\varpi)\,\ddc\tilde u_j .
\]
The pushforward on the right hand side has integrable density outside the branch point, and has no atom at this point.

Fix $j$ and put $u=u_j-C_j$, choosing the constant $C_j$ so that $u\le0$. Now summing over the sheets, we see that $\kappa=(\Delta u/2\pi)dA$ has finite absolute plaque total. For each saturated event $A$ on the original flag space, let $Q_A$ be the current obtained from the unnormalized restriction to $A$ by lifting to all $N$ sheets of the Galois model $\widehat Y$. Let $Z$ be the inverse image of the anchor zero set. The disk identity above and Corollary~\ref{pwr:shell} applied to $-\tilde u_j$ give
\[
     N\,\mathfrak m_\kappa(A)
        =\int_{\widehat Y\setminus Z}\ddc\tilde u_j\wedge Q_A=0 .
\]
Thus $[\kappa]_\omega=0$ by \S\ref{ajr:sec}. At a typical unramified marked point, by Theorem~\ref{amax:main} we have for $t\ge1$ that $|\kappa|(D_t)\le C_y m(t)=O_y(t^{s_*})$. Thus by the Jensen formula we get $M_t|u|=-u(0)-J_t(\kappa;0)=O_y(t^{s_*})$. Similarly to Proposition~\ref{jtr:drift}, integration in polar coordinates together with \eqref{ala:local} gives the upper bound $O_y(t^{s_*-1})$ for the disk average of the absolute value of $2\partial_z u$. Since $s_*<1$, this average tends to zero. Thus Theorem~\ref{acm:main} gives $c(\infty)=0$ in \eqref{acm:sublinear}. As $[\kappa]_\omega=0$ as well, \eqref{acm:common} gives $2(\partial_z u_j)(Rz)=o(a_R)$ in local $L^p$ ($1<p<2$).

For any list of local generators of $\mathcal H_j$, apart from the derivative terms of the smooth metric, the component of $\mathcal H_j'/\|\mathcal H_j\|$ parallel to this list has coefficient $2\partial_z u_j$ in its unit direction; apart from the smooth embedding speed terms, its perpendicular component is bounded above by the projective speed. Differentiating the comparison matrix and using the reverse norm bound, we can transfer these estimates to any other list. Sum the squares of the embedding speeds and of the projective speeds respectively over the sheets, and include them in the countable list in \S\ref{asg:sec}. Then the speeds at $Rz$ are all $o(a_R)$ in local $L^2$. Extracting a subsequence simultaneously, we get on each sheet for the local Euclidean lists (including the tensor lists displayed on the compact pieces) that $\|\mathcal H_j'\|=o(a_R)\|\mathcal H_j\|$.

At each point arrange the tuples in decreasing order of Euclidean norms, so that $P_j=B_1\otimes\cdots\otimes B_j$ is a block of maximal norm. From $\|\mathcal H_j\|\le\binom Nj^{1/2}\|P_j\|$ and $\|P_j'\|\le\|\mathcal H_j'\|$ we get $\|P_j'\|=o(a_R)\|P_j\|$. Fixing this ordering and putting $P_0=1$, we get by differentiation on each sheet
\[
 \frac{\|B_j'\|}{\|B_j\|}
 \le\frac{\|P_j'\|}{\|P_j\|}+
      \frac{\|P_{j-1}'\|}{\|P_{j-1}\|}=o(a_R) .
\]
On the original chart take the list $(f,J^q)$, where we use the monomials of degree $q$ in the local generators of $J$. By the Nullstellensatz, locally for some $\epsilon>0$ we have $\|J\|\le C r^\epsilon$; taking $q\epsilon\ge l$ gives the required estimate for the component $f'$.
\end{proof}

\subsubsection*{Fields at the rescaled point}

Extract a subsequence for almost everywhere validity in Lemma~\ref{vft:tuple} and \eqref{asg:old} such that $v_*(Rz)=o(a_R)$, and include at the same time the expansions of all the cutoff tests in \S\ref{vex:sec}. The charts which may occur in Proposition~\ref{vpu:chart} form a countable family over $k_0$, so there is no need to add any test after choosing the point. For each radius, discard the discrete inverse image of the deleted locus. Since $\partial_{\bar z}G=\pi\mu\ne0$, we choose here a point $z$ satisfying $G(z)\ne0$.

Along some subsequence, the lifts in the compact chart converge to $p$, and have a limiting flag. In algebraic \'etale coordinates write $y'=hV$, $A=DV$. Since $\mathbf F(Rz)\to c\ne0$, by \S\ref{asg:sec} we get $|h|\asymp1$ and $r\asymp|V|=o(a_R)$. Taking a further subsequence, fix a component $\rho$ of $V$ such that $|\rho|_{\C}\asymp r$. Around the respective limits take affine open sets over $k_0$ on which we have regular vector fields, coordinate derivations and adapted algebraic frames. Evaluating the coordinate rings of these open sets at these points, by Lemma~\ref{vfg:diagonal} we obtain at scale $r$ the fields $F\subset E$ of the point and the flag, and in $F$ we have $\rho\ne0$. Denote by $\mathfrak p$ the kernel on the base space.

\begin{prop}\label{vft:point}
The limiting point $p$ is a $k_0$-point of the chart. The valuation on $F$ has rational rank one and residue field $k_0$. For any parameter $t\in F$ of strictly positive valuation, $\widehat{F^{\rm alg}}$ is the closure of $k_0(t)^{\rm alg}$.

More precisely, put $a=n-k$ for the number of fast terms, and let $\delta=\sigma_{a+1}(A)$ be the corresponding elementary characteristic coefficient. Then $|\delta|_{\C}\asymp_z a_R$, the derivation $\partial=V/\delta$ on $F$ extends to $E$ and satisfies \eqref{vct:strict}, and the conormal covectors satisfy over $E$ the triangularity hypothesis in Lemma~\ref{vfg:comp}.
\end{prop}

\begin{proof}
By \eqref{asg:first}, $|h|\asymp1$, $G(z)\ne0$ and $\sigma_a(A)(p)\ne0$, we get $|\delta|_{\C}\asymp_z a_R$. In particular, since $r=o(a_R)$, in $F$ we have $\delta\ne0$.

The differential of the flow lifts $V$ to a regular vector field $\widetilde V$, and the lifted velocity is $h\widetilde V$. For any $f$ in the kernel on the coordinate ring of the flags, we have $f(Rz)=o(r^l)$ for each $l$; by Lemma~\ref{vft:tuple} we get $h\widetilde V f=o(a_R r^l)$ for each $l$, hence this kernel is stable under $\widetilde V$. For a regular function $f$ with nonzero class, by the power lower bound of Lemma~\ref{vfg:diagonal} we have eventually $r^l\le |f(Rz)|$ for some $l$. Applying Lemma~\ref{vft:tuple} for this $l$, we get $h\widetilde V f/f=o(a_R)$. Thus by the quotient rule, $\widetilde V/\delta$ satisfies \eqref{vct:strict} on $E$, and by the choice of $\rho$ its restriction to $F$ is $V/\delta\ne0$.

Let $M$ be the tensor product of the cotangent module of the chart with $F$. Taking the quotient and localizing give a surjection $M\to\Omega_{F/k_0}$. After making $\delta$ invertible, the derivation $D=V/\delta$ preserves $\mathfrak p$. Thus for $j\in\mathfrak p$ and a form $\eta$ on the chart, $\Lie_D(j\eta)=D(j)\eta+j\Lie_D\eta$ is zero in $M$. Hence $\nabla=\Lie_D$ descends to $M$, and since $\Lie_D(df)=d(Df)$, this surjection is compatible with the connections. On the annihilator $N$ of $V$, since the extra term is $\eta(V)\,d(\delta^{-1})$, we have $\nabla=\delta^{-1}\Lie_V$.

Denote by $T$ the inverse matrix of the adapted algebraic frame, whose last $m$ rows annihilate the velocity and thus give a basis of $N_E$. Here and in \S\ref{vpu:sec}, row $i$ of the connection matrix lists the coefficients of $\nabla e_i$ in the chosen basis. In the same basis this gives the transpose of the matrix used in the proof of Lemma~\ref{vfg:comp}. Transposition preserves integrality of the inverse. In this basis, the matrix of $\nabla$ is the lower right block of the following matrix
\[
                       \delta^{-1}(\widetilde V T+TA)T^{-1}.
\]
Along the chosen sequence, this matrix is upper triangular. In fact, for any variational column vector $u$ in the $j$-th step of the flag, the components of $Tu$ below this step are identically zero; differentiating gives that the corresponding components of $h(\widetilde V T+TA)u$ are also zero. Here $T,T^{-1}$ remain bounded, and by the upper bound for the smooth flag speed we have $h\widetilde V T=o(a_R)$. Starting from an adapted orthonormal frame, when we change the frame by a bounded triangular matrix whose inverse is also bounded, since the entries of the strictly lower triangular part of $hA$ are all $o(a_R)$, its diagonal entries change only by $o(a_R)$. Thus in terms of complex representatives, the normal diagonal entries are $\delta_i \mathbf F/(h\delta)+o(1)$. Together with \eqref{asg:old} and $b_iG(z)\ne0$, this gives that their absolute values under the valuation are one for $i\in J_0$, and $|\delta|^{-1}$ otherwise. Hence Lemma~\ref{vfg:comp} and Proposition~\ref{vfg:one} both apply. Taking residue classes gives the usual coordinate limits, so the conclusion on the residue field also shows that $p$ is a $k_0$-point.
\end{proof}

\section{Exclusion of growth of order less than one}\label{main:parameter}

Proposition~\ref{vft:point} gives a one-parameter approximation at a single point. To test the vector field with cutoff functions, we only need to retain finitely many terms. Thus we can choose test functions from a countable family and return to the set of markings of full measure.

\subsection{Charts of finite order}\label{vpu:sec}

\begin{prop}\label{vpu:chart}
Use the algebraic \'etale coordinates in Proposition~\ref{vft:point}, translate the origin to the $k_0$-point $p$, and reorder the coordinates as $(t,y)$.
There exists a parameter chart
\begin{equation}\label{vpu:formula}
       t=s^e,\qquad y=P(s)+t^N S(s)^{-1}Z,\qquad Z\in\C^m ,
\end{equation}
where $e,N$ are positive integers, $P$ is a polynomial column vector vanishing at zero, and $S$ is a Laurent polynomial matrix invertible over $k_0((s))$, with all coefficients in $k_0$. This chart is holomorphic on a small product domain with $|Z|\le3$, and is locally invertible when $s\ne0$. It contracts $s=0$ to $p$, and only the initial covering by taking roots is finite. The chosen sequence admits a lift with $s,Z\to0$.

For the actual lift $V'$ on $s\ne0$, there exist positive integers $b,l$ and $c\ne0$ such that
\begin{align}
 |V'Z|&\ge c_1|s|^b\quad(1\le |Z|\le2),\quad c_1>0,
                                      \label{vpu:wall}\\
 V's/s&=s^{b+l}(c+O(s)),\qquad
                   r\asymp |s|^{e+b+l}.\label{vpu:rad}
\end{align}
There is no need to extend $V'$ across $s=0$.
In the original algebraic coordinates, the function $H$ in \eqref{asg:project} computed from $A=DV$ satisfies
\begin{equation}\label{vpu:trace}
                          H=O(s^b).
\end{equation}
Before choosing the plane, we only need a countable family of such charts.
\end{prop}

\begin{proof}
We argue in $\widehat F$. Use the given algebraic \'etale coordinates already translated to $p$, take as $t$ the coordinate for which $|Vt|$ is maximal, and write $V=(Y_1,Y_\perp)$, where $Y_1=Vt$.
Recall that $V=\delta\partial$ and $|\partial f|\le |g|\,|f|$ (where $|g|<1$), and by Proposition~\ref{vfg:one} and its proof we know that equality holds when $0<|f|<1$.
Thus $t\ne0$. Normalize so that $\ord t=1$. From $|Vy_i|\le|Vt|$ and the fact that all coordinates are in the maximal ideal, we get $\ord y_i\ge1$. Moreover we have
\begin{equation}\label{vpu:orders}
      \beta=\ord\delta>0,\qquad \alpha=\ord Y_1>1+\beta.
\end{equation}
In this field write $\widehat P=y$, and use a prime to denote $V/Y_1$; it sends $t$ to one and lowers the order by at most one.
In particular, $\widehat P'=Y_\perp/Y_1$ is integral.

In the cotangent space of the chart over $F$, even if the coordinates satisfy some relations in $F$, we still retain $dt,dy$ as a basis.
In the basis $dy-\widehat P'\,dt$ of the annihilator of $V$, by the Lie derivative formula and reading off the coefficients of $dy$, we see that the matrix of the operator $\nabla$ is $\delta^{-1}C$, where
\begin{equation}\label{vpu:normal}
         C=D_y Y_\perp-\widehat P' D_y Y_1 ,
\end{equation}
and combining Proposition~\ref{vft:point} with Lemma~\ref{vfg:comp}, by a change of basis $\widehat S\in\mathrm{GL}_m(F)$ we get
\begin{equation}\label{vpu:lattice}
     L=(Y_1\widehat S'+\widehat S C)\widehat S^{-1},
            \qquad \delta L^{-1}\ \text{integral}.
\end{equation}
By the density of $k_0(t^{\Q})$ in $\widehat{F^{\rm alg}}$ (Proposition~\ref{vfg:one} and its proof), we can truncate elements to any order in fractional powers of $t$. For any given precision, we only need to expand a rational function of some root of $t$ at zero to write it as a finite Laurent sum to this precision.
For $f\in\widehat F$, the terms retained to this precision also all belong to $\widehat F$. In fact, if $f\ne0$ and $\ord f=u/v$ with $u\in\mathbb Z$ and $v$ a positive integer, then by the fact that the residue field is $k_0$ and by the binomial series, the unit $f^v/t^u$ has a $v$-th root. Dividing $f$ by this root, we get one value of $t^{u/v}$, and the various values differ only by roots of unity in $k_0$. Subtracting the leading term and repeating this step, we can go through this finite sum.
Differentiating the power relation satisfied by each retained term $t^\lambda$, we see that the derivation sends it to $\lambda t^{\lambda-1}$.

By the continuity of the derivation, we can truncate $\widehat S$ to $S$ so that the order of the error thus produced in $L$ is $>\beta$. Take $D_0\ge1$ to be an upper bound for the pole orders of $S,S^{-1},S'S^{-1}$ with respect to $t$. Choose an integer $N>\alpha+3D_0$, and truncate $\widehat P$ to $P$ so that the order of the truncation error is $>2N+2$. Let $e$ be the least common denominator of the exponents retained in $P,S$ and of $\alpha,\beta$.
Applying the above argument also to $Y_1$ and $\delta$, we see that for each such exponent $\lambda$ we have $t^\lambda\in\widehat F$.
Since the greatest common divisor of $e$ and the integers $e\lambda$ is one, by the B\'ezout identity we get $\widehat s=t^{1/e}\in\widehat F$.
Put $b=e\beta$, $l=e(\alpha-1-\beta)$.

Write $Y_{1,P},C_P$ for the results of evaluation at $P$, where we use $P'$ instead in \eqref{vpu:normal}. To compare these germs with the corresponding values in the field, note that the local ring of the $k_0$-model at $p$ maps into the valuation ring, and its maximal ideal is generated by the \'etale coordinates, all of which have order at least one.
Thus the Taylor polynomial of a regular germ up to degree $j-1$ gives its image modulo terms of order at least $j$; the same polynomial is also used in the same way to compute the convergent germ in complex coordinates. The order of the error introduced by replacing $\widehat P$ with $P$ is $>2N+2$, and differentiating their difference lowers the order by at most one. Thus the orders of the differences of $Y_{1,P},C_P$ from the corresponding values in the field are $>2N+1$.

For $L_P=(Y_{1,P}S'+SC_P)S^{-1}$, the loss of order caused by this comparison is at most $2D_0$. Taking into account the truncation error of $\widehat S$, we get entry by entry $\ord(L_P-L)>\beta$. By \eqref{vpu:lattice}, $L^{-1}L_P$ reduces to the identity matrix, and hence $\delta L_P^{-1}$ is integral. The entries of $L_P$ are all convergent Laurent germs in $s$ with coefficients in $k_0$; the orders of these entries, as well as the orders of the entries of the inverse matrix computed from the minors, are all $e$ times the corresponding orders in the field. In particular,
$\|L_P(s)^{-1}\|=O(|s|^{-b})$.

Put $J=t^N S^{-1}$. Taylor expansion for bounded $Z$ gives
\[
 \begin{aligned}
 V't&=Y_{1,P}+O(t^{N-D_0}),\\
 V'Z&=J^{-1}(V'y-P'V't)+V't(S'S^{-1}-Nt^{-1}\Id)Z\\
    &=(L_P-Nt^{-1}Y_{1,P}\Id)Z+O(t^{N-3D_0})
      =L_P Z+o(|s|^b).
 \end{aligned}
\]
In fact, from $Y_\perp=\widehat P'Y_1$ we know that the order of the constant term error before multiplication by $J^{-1}$ is $>2N+1$, and
$\|J^{-1}\|\|J\|^2=O(|t|^{N-3D_0})$ gives an upper bound for the quadratic term error. The error introduced by replacing $V't$ with $Y_{1,P}$ in the matrix term is $O(|t|^{N-2D_0})$, and by $\alpha-1>\beta$ the scalar term can be absorbed. Since $N-3D_0>\beta$ and
$|L_P Z|\gtrsim |s|^b |Z|$, this proves \eqref{vpu:wall}. By \eqref{vpu:orders} and \eqref{asg:project}, the orders of $Y_1,V,H$ along $P$ are $\alpha,\alpha,\beta$ respectively, and their variations are all
$O(t^{N-D_0})$; since also $V's/s=V't/(et)$, we thus get \eqref{vpu:rad} and \eqref{vpu:trace}.

Finally, choose $s_0\in F$ such that $\ord(s_0-\widehat s)>2N+2$.
Then the orders of $t/s_0^e-1$ and $y-P(s_0)$ are both $>2N$, and by Lemma~\ref{vfg:diagonal}, along the complex sequence both are $o(|t|^{2N})$.
Taking $s=s_0(t/s_0^e)^{1/e}$ (taking the root close to one), we have
$s-s_0=o(|t|^{2N})$. Since $P$ is a polynomial, we still have
$y-P(s)=o(|t|^{2N})$, and hence
$Z=t^{-N}S(s)(y-P(s))=o(|t|^{N-D_0})\to0$. All choices of the charts use only $k_0$, integers and a countable neighborhood basis.
\end{proof}

\subsection{Cutoff tests in parameter charts}\label{vex:sec}

\begin{lemma}\label{vex:radial}
On a product domain of Proposition~\ref{vpu:chart}, take a smooth function
$0\le\theta(Z)\le1$ such that it is identically one on $|Z|\le1$ and its support is contained in $|Z|<2$. Then near $s=0$ we have
\begin{align}
          \int |s|^b |d\theta|_{\rm time}\,d\tau&<\infty,
                                                    \label{vex:wall}\\
     \int\theta |s|^{2b+l}\,d\tau&<\infty ,\label{vex:gain}
\end{align}
where $d\tau$ is the measure obtained by summing the time area of $V'$ over the sheets and integrating transversally.
\end{lemma}
\begin{proof}
On the finite root covering $(s,y)$, use $s^D$ ($D>0$) to clear the poles of
$Z=t^{-N}S(s)(y-P(s))$. In the last block of
$G_0=(s^D,s^DZ,(s,y)^{D+1})$ include all monomials of degree $D+1$. Then $G_0$ has an isolated zero at the origin, and since on this product domain we have $y=O(s)$, we have
$|G_0|\asymp|s|^D$.
Lemma~\ref{vft:tuple} gives the closed lift and the projection estimate on this root covering. The change of coordinates to $(s,Z)$ is locally biholomorphic when $s\ne0$. It suffices to take $h=Z$ and apply the criterion after Lemma~\ref{ff:bound} together with
\eqref{vpu:wall}--\eqref{vpu:rad}.
\end{proof}

\begin{proof}[Proof of Theorem~\ref{vex:main}]
Before choosing the plane, use the countable family of Proposition~\ref{vpu:chart} to fix the cutoff functions and a separate test for each admissible pair $(a,\mathcal U)$. For a product domain $\mathcal U$ centered over $p$, the index $a$ counts the nonzero eigenvalues of $A(p)$ with multiplicity. We use only pairs for which $\sigma_a(A)\ne0$ and \eqref{vpu:wall}--\eqref{vpu:trace} hold on $\mathcal U$ for the corresponding $H$. Let $\Gamma_p$ be the group of the local analytic quotient chart at $p$. Put $u=-\log|s|$
and $\chi_j=\chi(u-j)$, where $\chi$ is a smooth function increasing from zero to one on $[0,1]$ and constant on the remaining intervals. On an ordinary plane put
\begin{equation}\label{vex:test}
       B_j\,dz=\frac{1}{|\Gamma_p|}\sum\theta\chi_j hH\,dz ,
\end{equation}
where we sum over all lifts to this chart and, for each lift, over all sheets of the root covering. The factor $|\Gamma_p|^{-1}$ averages only over the chart lifts. Here $h\,dz$ is the local time form and $H$ is given by \eqref{asg:project}.
When $j$ is sufficiently large, first extend each summand by zero outside its product domain and then sum. The lateral cutoff function vanishes near the side wall of the product domain, and the radial cutoff function vanishes near its outer boundary.
The support can approach $t=0$ only at $p$, and none of these planes contains this point. Thus, even where the sheets cannot be globally numbered, the sum still defines a smooth intrinsic differential form.

Only the cutoff functions contribute to $\lambda_j=\partial_{\bar z}B_j\,dA$.
By \eqref{vpu:rad}--\eqref{vpu:trace}, we have $|d\chi_j|_{\rm time}=O(|s|^{b+l})$
and $H=O(s^b)$. Thus, taking $d\tau=|h|^2dA$, the absolute plaque totals are bounded by a constant times the tail integrals over the part $u\ge j$ in
\eqref{vex:wall}--\eqref{vex:gain}. Choosing for each pair a subsequence along which these tail integrals are summable, we have almost surely
\begin{equation}\label{vex:small}
                          [\lambda_j]_\omega\longrightarrow0 .
\end{equation}

If $d<1$ occurs with positive probability, take a typical such plane.
Since $H$ is bounded and $|h|\lesssim |\mathbf F|+v_*$, by
\eqref{asg:old} and the speed estimate in \S\ref{asg:sec}, the disk averages of the absolute value of each $B_j$ remain bounded along the record sequence of this plane. In the pointwise extraction of \S\ref{vft:sec}, include all the expansions given by Theorem~\ref{acm:main} for $\lambda_j/\pi$, and choose there a $z$ satisfying $G(z)\ne0$.
For each fixed test with $a=m-|J_0|$, put $w_j=|\Gamma_p|^{-1}\sum\theta\chi_j$ with the same summation as in \eqref{vex:test}. Summing
\eqref{asg:first}, we get
\begin{equation}\label{vex:local}
           B_j(Rz)/a_R=w_j(Rz)B_*G(z)+o(1).
\end{equation}
For each fixed $j$, the weight is bounded, so $B_j(Rz)\to0$.
Along the subsequence obtained by the same pointwise extraction, by \eqref{acm:sublinear} we get
\[
 B_j(Rz)=c_{B_j}(\infty)+
 a_R\bigl([\lambda_j]_\omega G(z)/\pi+o(1)\bigr).
\]
Since $a_R\to0$, comparing the two formulas we get $c_{B_j}(\infty)=0$. Thus
\begin{equation}\label{vex:limit}
           B_j(Rz)/a_R\longrightarrow [\lambda_j]_\omega G(z)/\pi .
\end{equation}
For the pair $(a,\mathcal U)$ given by Proposition~\ref{vpu:chart}, along a further extracted subsequence we have $s,Z\to0$. For each fixed sufficiently large $j$, before averaging, there is always one cutoff weight which is eventually identically one; the remaining weights are all nonnegative, and the coefficient $B_*G(z)$ corresponding to each sheet is the same. First letting $R\to\infty$ in
\eqref{vex:local} and \eqref{vex:limit}, and then cancelling $G(z)\ne0$, we get $|[\lambda_j]_\omega|\ge\pi c'B_*>0$, where $c'=|\Gamma_p|^{-1}$ is independent of $j$. This inequality holds along the chosen subsequence of $j$ for which the tail integrals are summable, contradicting \eqref{vex:small}.
\end{proof}

\section{Rigidity of the rescaled area measures}\label{main:rigidity}

Under the condition of order one alone, $m_p(r)/r$ may still oscillate or tend to zero.
We first prove that every nonzero limit of the normalized area can be expressed as the result of applying the Laplace operator to some convex piecewise affine function. When the density crosses a level downwards, the width given by the active slopes of this function has only finitely many possibilities. Section~\ref{main:comparison} will use this restriction to pass from subsequences to all radii.

\subsection{A criterion for linear growth and limits on sectors}\label{acp:sec}

We use the measured affine planes in \S\ref{ajr:sec}, with measurable intrinsic area $\omega=v^2dA$, smooth and positive along the planes and of total plaque mass one. Denote the distribution of the marks by $\mathbf P$. We compute the disk masses with $\omega$, compute the averages with Lebesgue area $dA$, and use common affine coordinates when comparing marks on the same plane.

Let $W_i\,dz$ ($1\le i\le m$) be intrinsic complex differentials, measurable in the marked point and smooth along the planes. Assume that their real signed sources
$\sigma_i=\pi^{-1}\partial_{\bar z}W_i\,dA$ have finite absolute plaque total. Assume that $[\sigma_i]_\omega=1$, or equivalently, the integral of each source over any saturated event is equal to that of $\omega$.

Denote the mass of the open disk by $m_p(r)=\omega(D(p,r))$.
Fix $1<s<2$ and put
\begin{equation}\label{acpe:mass}
 \begin{aligned}
  B_p(r)&=s\int_1^\infty m_p(tr)t^{-1-s}\,dt, & P_p(r)&=B_p(r)/r,\\
  q_p(r)&=m_p(r)/B_p(r), & q_*&=(s-1)/s.
 \end{aligned}
\end{equation}
By \eqref{acpe:ode} below, the ratio $q_p$ determines the sign of the derivative of $P_p$. Take $\psi$ in \eqref{acm:kernel} and denote the centering term of the coefficient $W$ with source $\sigma$ by
\begin{equation}\label{acps:kernel}
 \alpha(W;p,r)= W(p)+\int
                    \frac{1-\psi((z-p)/r)}{z-p}\,d\sigma(z),
 \qquad \alpha_p(r)=(\alpha(W_i;p,r))_{i=1}^m .
\end{equation}
Using the notation $b_r(z)=r^{-2}b(z/r)$, put
$\varphi(z)=\psi'(|z|)/(2\pi|z|)$ and extend it by zero at the origin.
This is a smooth radial probability density with support contained in $7\le |z|\le9$. Averaging the circle means with respect to $d\psi$, we obtain at once from the Cauchy--Green formula that
$\alpha(W;p,r)=(W*\varphi_r)(p)$. Denote by $Q$ the operation of subtracting the mean of the components from each component, and put $A_p=Q\alpha_p$. Here all vector norms are taken to be Euclidean norms.

\begin{theorem}\label{acp:main}
Assume that at almost every mark the following conditions hold:
\begin{enumerate}
\item The disk mass is of order one, that is,
$\limsup_{r\to\infty}\log m_p(r)/\log r=1$, and for each $i$, the average of $|W_i|$ on $D(p,r)$ with respect to the usual Lebesgue area is $o(r)$.
\item There exists $0<\alpha<1$ such that for every sequence $r\to\infty$ satisfying $B_p(r)\ge r^\alpha$ and along which the measures $\omega(p+r\,\cdot)/B_p(r)$ converge vaguely to a nonzero limit, we have
\begin{equation}\label{acp:gate}
       \min_{1\le i\le m}\frac{|W_i(p+r z)|}{P_p(r)}
                      \longrightarrow 0
           \qquad\text{locally in Lebesgue measure in }z .
\end{equation}
\end{enumerate}
Then at almost every mark there exist $c_p>0$, a tuple
$\alpha_p^\infty$ satisfying $A_p^\infty=Q\alpha_p^\infty\ne0$ and a nonempty subset $I\subset\{1,\ldots,m\}$ such that the following conclusions hold. Let
\[
       U_p^\infty(z)=\max_{i\in I}\Re(-A_{p,i}^\infty z),
             \qquad \mu_p^\infty=\frac1{2\pi}\Delta U_p^\infty .
\]
As $r\to\infty$ through all radii, we have
\[
 \begin{aligned}
 \frac{m_p(r)}r&\to c_p,&
 \frac{\omega(p+r\,\cdot)}r&\longrightarrow\mu_p^\infty,\\
 \alpha_p(r)&\to\alpha_p^\infty,&
 W_i(p+r\,\cdot)&\longrightarrow A_{p,i}^\infty+2\partial_z U_p^\infty .
 \end{aligned}
\]
Here the convergence of measures is vague, and $\mu_p^\infty(D_t)=c_p t$ for $t>0$; the last convergence holds in $L^q_{\rm loc}(\C)$ for any $1\le q<2$. The limit measure is supported on finitely many rays issuing from the origin; in each sector of their complement, the limit tuple is constant and at least one component is zero.
\end{theorem}

\subsection{Normalized differentials on the lift}\label{sfl:sec}

We first verify the hypotheses of Theorem~\ref{acp:main} for the minimizing flag.

\begin{prop}\label{sfl:plane}
On the lift of Corollary~\ref{asim:main}, take $\omega=y^*c_1(H_W)$ and the logarithmic norms
$e_i$ in the charts. Let $F_i=2\partial_z e_i$ and $\kappa_i=dd^c e_i$, and put
\[
 W_i=\frac{F_i-F_{i-1}}{b_i},\qquad
 \sigma_i=\pi^{-1}\partial_{\bar z}W_i\,dA
         =\frac{\kappa_i-\kappa_{i-1}}{b_i}\quad(1\le i\le m).
\]
The chart areas of the base point and the ambient flags, including the field direction, have finite total plaque mass, as does each $|\kappa_i|$. As stated in \eqref{asi:degrees}, we have
$d_0=0$ and $d_i-d_{i-1}=b_i>0$.
On countably many saturated parts of positive mass covering almost all marks, the sources $\sigma_i$ of the intrinsic differentials $W_i\,dz$ are real, each with finite absolute plaque total and conditional coefficient one. On each saturated part $\{d=1,\ \min_i b_i\ge 1/l\}$ of positive mass, the hypotheses of Theorem~\ref{acp:main}, including absolute integrability of the sources $\sigma_i$, hold after normalization of the transverse measure.
\end{prop}

\begin{proof}
We use the injective planes in Theorem~\ref{stube:main}, equipped with the area in \S\ref{bda:sec}. In a parallel frame, the flag introduces a compact transverse coordinate with invariant distribution. In these coordinates the flag and the logarithmic derivatives $F_i$ are measurable in the mark. The $b_i$ are measurable, positive and constant along each plane, so the $W_i$ are measurable in the mark and smooth along the planes.
The integrability and the slopes follow from Proposition~\ref{dch:main} and Corollary~\ref{asim:main}. On the saturated part $\min b_i\ge1/l$, we have
\[
 |\sigma_i|\le l(|\kappa_i|+|\kappa_{i-1}|),\qquad
 [\sigma_i]_\omega=(d_i-d_{i-1})/b_i=1 .
\]
Restrict to the case $d=1$; by the inclusions of disks this is a saturated condition.
Normalize each part of positive mass by rescaling the transverse measure, keeping $\omega$ on each plane and all the conditional ratios unchanged.
By \eqref{boa:means}, the required disk averages are $O_{y,F}(R^{1/2})$.
For $M=B_p(R)$, a change of variables gives $m_p(tR)\le B_p(tR)\le t^sM$ when $t\ge1$, thus verifying \eqref{acm:scale}. The first assertion of Corollary~\ref{asi:sub} applies to each such sequence with nonzero limit measure and satisfying $M\ge R^\alpha$ ($d_*<\alpha<1$).
Thus, for the smoothed mass $B_p(R)$, this assertion gives \eqref{sfl:gate}.
Since $\delta_i f^R/b_i=W_i(p+Rz)/P_p(R)$, this is precisely \eqref{acp:gate}.
\end{proof}

\subsection{Common dilations and density scales}\label{acp:dilate}

From here to the end of \S\ref{main:comparison}, we always assume that the hypotheses of Theorem~\ref{acp:main} hold. We take $p$ as center and often omit the corresponding subscript.
Denoting the derivative with respect to $\log r$ by a dot above, we obtain from \eqref{acpe:mass}
\begin{equation}\label{acpe:ode}
  m(r)\le B(r),\qquad B(tr)\le t^s B(r)\ (t\ge1),\qquad
            \dot B=s(B-m),\qquad
            \dot P=s(q_*-q)P .
\end{equation}
The bound on the order ensures the convergence of the integral defining $B$ and gives $\limsup\log B/\log r=1$.

\begin{prop}\label{acp:coeff}
Fix a countable family of intrinsic complex densities $\xi$ of finite absolute plaque total. Almost surely,
$\omega(p+r\,\cdot)/B_p(r)$ is relatively compact in the vague topology, and each limit satisfies $\mu(D_t)\le\max(1,t^s)$. Along any such convergent sequence, with $p$ as center, we have for each $\xi$ in the family
\begin{equation}\label{acps:weak}
            \xi(r\,\cdot)/B(r)\longrightarrow [\xi]_\omega\mu .
\end{equation}
Moreover, for any $1\le q<2$, we have in $L^q_{\rm loc}$
\begin{equation}\label{acps:common}
 \frac{W_i(rz)-\alpha_i(r)}{P(r)}\longrightarrow
 G(z)=\int\left(\frac1{z-a}+\frac{\psi(a)}a\right)d\mu(a).
\end{equation}
\end{prop}
\begin{proof}
By \eqref{acpe:ode}, we can apply Theorem~\ref{acm:main} with $M=B(r)$.
For $W_i$, the disk average hypothesis holds, and we have $d_i=1$ and
$c_i^\psi(r)=\alpha_i(r)$.
\end{proof}

For the next lemma, we shall use the result of Bergkvist and Rullg{\aa}rd
\cite[Corollary~1]{BR}; see also the work of Borcea and B{\o}gvad
\cite{BB} on piecewise harmonic functions.

\begin{lemma}\label{adp:convex}
Let $\Omega\subset\C$ be an open convex set. Assume that
$u$ is a real-valued locally Lipschitz function satisfying $\Delta u\ge0$ in the sense of distributions, and that $2\partial_z u$ takes values in some finite set $S$ almost everywhere. Then $u$ is convex.
In fact, there exist a nonempty subset $S'\subset S$ and real constants $b_\alpha$ such that
\[
           u(z)=\max_{\alpha\in S'}
                         \{\Re(\alpha z)+b_\alpha\}
                          \qquad(z\in\Omega).
\]
\end{lemma}
\begin{proof}
Since $u$ is subharmonic, its convexity follows at once from the cited corollary.
At almost every point, the slope of the supporting tangent plane belongs to $S$.
Parallel supporting tangent planes must coincide, hence the maximum of these finitely many supporting tangent planes is equal to $u$ almost everywhere, and then everywhere.
\end{proof}

\begin{theorem}\label{acpe:main}
At almost every mark, each limit measure $\mu$ in Proposition~\ref{acp:coeff} can be written as $\Delta u/(2\pi)$, where the convex function $u$ is the maximum of at most $m$ real affine functions, and $G=2\partial_z u$. If $\mu\ne0$, then we can extract a subsequence along which all components of $\alpha(r)/P(r)$ converge on the Riemann sphere; each slope active on some open cell is the negative of one of the finite limits. In particular, $\mu$ gives zero mass to every circle. Moreover, almost surely we have
\begin{equation}\label{acpe:lower}
   \liminf_{r\to\infty}\frac{\dot B(r)}{B(r)}\ge1,
       \qquad B(r)=r^{1+o(1)},\qquad
        \limsup_{r\to\infty} q(r)=q_* .
\end{equation}
\end{theorem}

\begin{proof}
First restrict to the case $B(r)\ge r^\alpha$; by the hypothesis on the order there are arbitrarily large radii satisfying this condition. If $\mu\ne0$, extract a subsequence such that all
$\alpha_i/P$ converge in $\PP^1$, and take almost everywhere limits in
\eqref{acps:common} and \eqref{acp:gate}. Then $-G$ takes values among these finite limits. If $\mu=0$, then $G=0$.
Thus the potential $u$ in \S\ref{acm:sec} has bounded gradient
$2\partial_z u=G$ and satisfies $\Delta u=2\pi\mu$. Lemma~\ref{adp:convex} applies to its locally Lipschitz representative. By integration by parts the density on each edge is constant, hence the mass on each circle is zero.

By Jensen's formula, $\mu(D_t)/t$ is the derivative of the circle mean of $u$, hence by convexity along rays it is nondecreasing.
Applying Fatou's lemma to \eqref{acpe:mass}, we obtain along this sequence
\[
   1\ge s\int_1^\infty t^{-1-s}\mu(D_t)\,dt
        \ge q_*^{-1}\mu(D_1)=q_*^{-1}\lim q(r).
\]
Thus under the condition $B(r)\ge r^\alpha$ we have $\limsup q\le q_*$.
Under this condition, by \eqref{acpe:ode} we have $\dot B/B>(1+\alpha)/2$ for all sufficiently large $r$, hence $B(r)/r^\alpha$ cannot cross one downwards.
This proves that the same upper bound for $q$ holds on the whole tail.
Integrating $\dot B/B=s(1-q)$ and combining with the bound on the order, we obtain $\log B/\log r\to1$, and necessarily $\limsup q=q_*$.
\end{proof}

\subsection{Control of smaller densities by finitely many widths}\label{wce:sec}

When the density crosses a level downwards, the width of the active slopes determines this density up to a small relative error.
To separate the mean from the centered coefficients, write
\begin{equation}\label{wce:data}
 \begin{aligned}
  f&=m^{-1}\sum_{i=1}^m W_i, & \mathcal F&=Q((W_i)_i),\\
  a_p(r)&=(\alpha_p(r))_{\rm av}, & A_p(r)&=Q\alpha_p(r).
 \end{aligned}
\end{equation}
Let $\mathcal D X=\pi^{-1}\partial_{\bar z}X\,dA$. Then
the sources of $f,\mathcal F$ have finite absolute plaque total, and we have
$[\mathcal D f]_\omega=1$ and $[\mathcal D\mathcal F]_\omega=0$.

For a nonempty subset $J\subset\{1,\ldots,m\}$ and
$u\in\C^m$, put
\[
 w_J(u)=\frac{1}{2\pi q_*}\int_0^{2\pi}
           \max_{i\in J}\Re(-u_i e^{\mathrm i\theta})\,d\theta,
                      \qquad q_*=\frac{s-1}{s}.
\]
Adding the same complex constant to all components does not change these nonnegative numbers. Under complex dilations each function is homogeneous of degree one in the modulus of the dilation factor, and its Lipschitz constant is at most $1/q_*$.

\begin{lemma}\label{wce:width}
Almost surely, uniformly for all sufficiently large radii we have
\begin{align}
 q_p(r)\ge q_*&\Longrightarrow
           \min_J |w_J(A_p(r))-P_p(r)|=o(P_p(r)),
                                                   \label{wce:up}\\
 q_p(r)\ge q_*/2&\Longrightarrow
          \min_i |a_p(r)+A_{p,i}(r)|\le C P_p(r).
                                                   \label{wce:slot}
\end{align}
The first conclusion also holds along each sequence satisfying $q_p(r)\to q_*$.
\end{lemma}

\begin{proof}
Along any sequence satisfying $q_p(r)\ge q_*/2$, extract a subsequence as in Theorem~\ref{acpe:main}. Then we have $\mu(D_1)\ge q_*/2$.
From the mass bound and the $O(|a|^{-2})$ tail in \eqref{acps:common}, we obtain a uniform upper bound for $\int_{D_1}|G|$. Since $-G$ takes values among the finite limits of $\alpha_i/P$, one of these limits must have modulus at most this upper bound divided by $\pi$. This proves \eqref{wce:slot}.

If $q_p(r)\to q_*$ (by \eqref{acpe:lower} this condition is automatically satisfied when $q_p(r)\ge q_*$), then equality holds in the Fatou estimate, and combining with monotonicity and continuity we obtain $\mu(D_t)/t=q_*$ for all $t\ge1$.
Thus, by Jensen's formula we get $M_t u/t\to q_*$. After dividing the maximum of the affine functions by $t$, the intercepts disappear in this limit; also, since a common translation does not change the width, taking one index for each active slope, we have along the extracted subsequence
$w_J(A_p(r))/P_p(r)\to1$.
\end{proof}

\paragraph{Uniform tests.}
All tail estimates use the intrinsic time $B_p(r)$.
On each set of a countable family covering almost all marks, we require that as $B_p(r)\to\infty$, \eqref{wce:up}--\eqref{wce:slot} and
\begin{align}
 |\dot a_p(r)|+
 \mathop{\mathrm{Avg}}_{D(p,30r)}|f-a_p(r)|\,dA&\le C P_p(r),
                                                  \label{wce:mean}\\
 \mathop{\mathrm{Avg}}_{D(p,30r)}|\mathcal F-A_p(r)|\,dA&=o(P_p(r))
                                                  \label{wce:cancel}
\end{align}
hold uniformly, where all averages are computed with normalized area.
In fact, using the uniform $L^1(D_{30})$ bound for $G$ and the cancellation under $Q$, the average estimates follow at once from \eqref{acps:common};
while testing $f-a_p(r)$ against $\dot\varphi_r$, which has integral zero and supremum norm $O(r^{-2})$, gives the derivative estimate.

All the above tests are intrinsic after division by $P_p(r)$ where appropriate. At fixed intrinsic time they are measurable in the mark. Indeed, $B_p(r)$ is measurable in $p$ and is continuous and strictly increasing in $r$ by \eqref{acpe:ode} and $B_p(r)>m_p(r)$. At a fixed time $t$, the inverse radius is measurable by comparison of $B_p(r)$ with $t$ at rational radii. Together with measurability of the differentials, this gives measurability of their averages at this radius. For the constraint $q_p\ge c$, when computing the supremum on a compact time interval, first relax the constraint to $q_p>c-1/j$ at rational times and the endpoints, and then let $j\to\infty$; continuity ensures the validity of this procedure (the supremum of the empty set is taken to be zero). Thus the tail errors are measurable. Applying Egorov's theorem and taking an exhaustion by finite bounds, we obtain the sets $K$ in the next lemma.

\begin{lemma}\label{wce:ceiling}
Let $K$ be one of the sets just obtained. Take $o\in K$, $p\in K\cap D(o,R)$ and $0<h\le R$,
such that both $B_o(R)$ and $B_p(h)$ are sufficiently large.
In common coordinates put
$P_0=P_o(R)$, $A_0=A_o(R)$ and $a_0=a_o(R)$.
Fix a sufficiently small $\delta_0>0$ satisfying
$2(2^m-1)\delta_0/q_*<1$. If $0<\delta\le\delta_0$ and
\[
                  |A_p(r)-A_0|\le\delta P_0
                                  \qquad (h\le r\le R),
\]
then
\begin{equation}\label{wce:ceiling2}
 P_p(r)\le C P_0,\qquad |a_p(r)-a_0|\le C P_0
                                      \qquad(h\le r\le R).
\end{equation}
The above constants are uniform on $K$ and independent of sufficiently small $\delta$. After adjusting the constants, the same estimates extend to $5R$.
\end{lemma}

\begin{proof}
At radius $R$, by the inclusions of disks and \eqref{acpe:ode} we obtain $P_p\le2^s P_0$.
Taking the average at $o$ with weight $\varphi_R(p-\,\cdot)$, we see by \eqref{wce:mean}--\eqref{wce:cancel} that at this radius $|a_p-a_0|\le C P_0$ and
$|A_p-A_0|=o(P_0)$. If $P_p/P_0$ attains $2^s+1$ on
$[h,R]$, then each intermediate level in $(2^s,2^s+1)$ must be attained somewhere with $\dot P_p\le0$ (hence $q_p\ge q_*$). Thus, by \eqref{wce:up}, the
$2^m-1$ intervals with centers $w_J(A_0)/P_0$ and radii $\delta_0/q_*+o(1)$ would cover an interval of length greater than their total length.

Where $q_p\ge q_*/2$, by \eqref{wce:slot} the distance from $a_p$ to some $-A_{0,i}$ is at most $C P_0$. At all other places, by \eqref{wce:mean} we have
$|\dot a_p|\le C P_p\le C'\dot P_p$, and we integrate it up to the next radius satisfying the test condition or up to $R$. Thus the connected image $a_p([h,R])$ is contained in the union of $m+1$ disks with centers $-A_{0,i}$ and $a_0$ and radii $O(P_0)$, hence its diameter is $O(P_0)$. Again by
\eqref{acpe:ode} and \eqref{wce:mean} the estimates extend to $5R$.
\end{proof}

\subsection{Common times and comparison between different centers}\label{acpj:sec}

Use $B_p$ itself as the time parameter. Since $\omega$ is positive, we have
$B_p>m_p$, hence by \eqref{acpe:ode} it is strictly increasing.
By the dominated convergence theorem its limit at the left endpoint is zero; by \eqref{acpe:lower} it tends to infinity at the right endpoint. Write
$R_p(t)=B_p^{-1}(t)$. The corresponding disks are intrinsic, since under the transformation
$z'=az+b$ we have $\widetilde B_p(|a|r)=B_p(r)$,
$\widetilde P_p(|a|r)=P_p(r)/|a|$ and $\widetilde A_p(|a|r)=A_p(r)/a$.
For two centers on the same plane, in common coordinates we have
\begin{equation}\label{acpa:compare}
           |R_p(t)-R_y(t)|\le |p-y|.
\end{equation}
In fact, when $u\ge1$ we have $D(p,ur)\subset D(y,u(r+|p-y|))$, hence
$B_p(r)\le B_y(r+|p-y|)$.

\begin{lemma}\label{acpj:main}
There exists a deterministic sequence $t_n\uparrow\infty$ such that almost surely
\begin{equation}\label{acpj:masses}
        q_p(R_p(t_n)/2)\longrightarrow q_* .
\end{equation}
\end{lemma}
\begin{proof}
By \eqref{acpe:lower}, the lower limit of $b_p=\dot B_p/B_p$ is at least one, and its logarithmic average is one. Thus by \eqref{acpe:ode} the logarithmic average of $|q_p(r/2)-q_*|$ is zero. Since $d\log t\le s\,d\log r$ and
$\log t\sim\log r$, the same conclusion still holds in time $t=B_p(r)$. Use the bounded convergence theorem to average over the marks, and choose an increasing sequence $t_n\to\infty$ such that the expectation of the error is
$\le 2^{-n}$; summability gives \eqref{acpj:masses}.
\end{proof}

For a nonnegative measurable intrinsic test function $J$ of two variables, we continue to use the leafwise exchange formula in the proof of Theorem~\ref{amax:main},
\begin{equation}\label{acpa:exchange}
  \mathbf E_p\int J(p,y)\,d\omega(y)=
  \mathbf E_y\int J(p,y)\,d\omega(p).
\end{equation}

\section{Comparison between different centers and scales}\label{main:comparison}

We first compare $A_p$ at different marked points on the same plane, and then prove the rigidity by exchanging the marked points. The proof of the comparison in \S\ref{comparison:proof} will use the two source terms in \eqref{wce:data}: the centered source term gives an upper bound for the analytic capacity $\gamma$ of the stopping disks, while the scalar source term turns this upper bound into an estimate of the $\omega$-mass of the exceptional marked points. For $\gamma$ and the maximal Cauchy transform $\mathcal C_*$, see Appendix~\ref{planar:app}.

\subsection{Estimates down to a fixed inner mass}\label{cap:sec}

Both $\mathcal D f-\omega$ and $\mathcal D\mathcal F$ have $L^1(\mathfrak m_\omega)$ densities with conditional mean zero. For either source term $\xi$, by the density argument of Theorem~\ref{ajr:main}, there exist bounded and leafwise smooth $u_j$ and intrinsic errors $\lambda_j$ such that
\begin{equation}\label{cap:split}
 \xi=(\Delta u_j)dA+\lambda_j,\qquad
               \mathfrak m_{|\lambda_j|}(\text{all marks})\le2^{-2j}.
\end{equation}
In fact, in $L^1$ we can approximate by the sum of a function obtained by applying the leafwise Laplacian and a bounded saturated density, with error at most $2^{-2j-1}$. Since the conditional expectations of both $\xi$ and the function obtained by applying the Laplacian are zero, the norm of the saturated term is at most $2^{-2j-1}$. We use these differences on a common family of planes of full measure. In Proposition~\ref{sfl:plane}, neither source term contains a divisor term.

Combining Theorem~\ref{amax:main} with summability, we subdivide each block $K$ so that for all $o\in K$, $r>0$ and all sufficiently large $j$, we have uniformly
\begin{equation}\label{cap:all}
           |\lambda_j|(D(o,r))\le2^{-j}m_o(r).
\end{equation}

\begin{theorem}\label{cap:main}
There exists a countable family of such $K$ which covers almost all marked points and has the uniform testing properties in \S\ref{wce:sec}. At the times of Lemma~\ref{acpj:main}, for $o\in K$ put
\[
 R=R_o(t_n),\qquad M=t_n,\qquad P_0=M/R,\qquad
                   A_0=A_o(R),\quad a_0=a_o(R).
\]
Fix $\delta>0$. For a large integer $N$, put $h_p^N=R_p(N)$ in the same coordinate. If there exists $r\in[h_p^N,R]$ such that
\begin{equation}\label{cap:fail}
             |A_p(r)-A_0|>\delta P_0
                 \quad\text{or}\quad P_p(r)>C P_0,
\end{equation}
then the marked point $p\in K\cap D(o,R)$ is called an exceptional marked point. The constant $C$ depends only on $K$. For these fixed $K,\delta$, the exceptional set $E_{o,n,N}$ satisfies
\begin{equation}\label{cap:goal}
        \lim_{N\to\infty}\limsup_{n\to\infty}
                \sup_{o\in K}\frac{\omega(E_{o,n,N})}{M}=0 .
\end{equation}
\end{theorem}

We first deduce Theorem~\ref{acp:main} from this estimate. The order of the limits in \eqref{cap:goal} allows us to keep the inner mass fixed when the outer radius tends to infinity.

\subsection{Exchanging the marked points}\label{tre:sec}

We use \eqref{acpa:exchange} to transfer estimates on pairs of marked points. In what follows we always use the same coordinate on each plane, and write $R_y=R_y(t_n)$.

\begin{theorem}\label{tre:main}
Almost surely, $A_y(r)$ converges along all radii to a finite nonzero vector, and $0<\limsup_n P_y(R_y)<\infty$.
\end{theorem}

\begin{proof}
Fix a countable covering as in Theorem~\ref{cap:main}, and choose a Borel subset of full measure in each block separately. Apply Proposition~\ref{acp:coeff} to the resulting countable family $\mathbf1_K\omega$, and intersect its set of full measure with the set of full measure of Lemma~\ref{acpj:main}. Fix such a $K$ and a rational number $\delta>0$. Since all the limit measures give mass zero to every circle, by \eqref{acps:weak} we have almost surely on $K$
\[
 b_n(y):=\frac{\omega(K\cap D(y,R_y/2))}{t_n}
    =[\mathbf1_K\omega]_\omega(y)\frac{m_y(R_y/2)}{t_n}+o(1).
\]
It follows that $\liminf b_n>0$: by the properties of conditional expectation, the above coefficient is almost surely positive on $K$, while by \eqref{acpe:ode}, the above ratio is at least $2^{-s}q_y(R_y/2)$, and the assertion follows by combining this with \eqref{acpj:masses}.

For every $p\in K\cap D(y,R_y/2)$, by \eqref{acpa:compare} we have $R_p>R_y/2$, hence $y\in D(p,R_p)$ and $P_p(R_p)\le2P_y(R_y)$. Therefore, as long as there exists at least one such $p$ for which $y$ is not an exceptional marked point, then when $t_n\ge2^sN$, taking $h=h_y^N\le R_y/2$ and $C$ in \eqref{cap:fail}, we have
\begin{equation}\label{tre:near}
 \operatorname{osc}_{[h,R_y/2]} A_y\le4\delta P_y(R_y),\qquad
 P_y(h)\le2 C P_y(R_y).
\end{equation}
The tests in \eqref{tre:near} and \eqref{cap:fail} are both intrinsic and measurable. By continuity, on each nonempty interval it suffices to test the points whose distances from the left endpoint are rational multiples of the length of the interval (including both endpoints). Denote by $L_{n,N}$ the event that \eqref{tre:near} fails. Exchanging the marked points gives
\[
 \int_K \mathbf1_{L_{n,N}} b_n\,d\mathbf P
 \le \int_K \frac{\omega(E_{p,n,N})}{t_n}\,d\mathbf P(p).
\]
Put $b_*=\liminf_n b_n$. Applying Fatou's lemma first to $n$ and then to $N$, and combining with \eqref{cap:goal}, we get
\[
 \int_K b_*\liminf_N\liminf_n\mathbf1_{L_{n,N}}\,d\mathbf P
 \le \liminf_N\liminf_n
         \int_K b_n\mathbf1_{L_{n,N}}\,d\mathbf P=0 .
\]
Since $b_*>0$ almost surely on $K$, for almost every $y\in K$ and every rational number $\delta>0$, there exist arbitrarily large $N=N(y,\delta)$ such that \eqref{tre:near} holds for infinitely many $n$.

Combining \eqref{acpj:masses}, Lemma~\ref{wce:width} and $w_J(A)\le|A|/q_*$, we eventually have
\[
 P_y(R_y)\le 2^{s-1}P_y(R_y/2)\le L|A_y(R_y/2)|,\qquad L=2^s/q_* .
\]
Therefore, for the indices satisfying the above conditions, the oscillation $E$ in \eqref{tre:near} satisfies $E\le4\delta L(|A_y(h)|+E)$. When $4\delta L\le1/4$, it necessarily follows that $|A_y(h)|>0$. Further, fixing $h=R_y(N)$ and letting $n\to\infty$, we get
\[
       \operatorname{osc}_{[h,\infty)}A_y\le6\delta L|A_y(h)|.
\]
Just one such tail interval already gives an upper bound and a strictly positive lower bound for $|A_y|$. Now letting the rational numbers $\delta\downarrow0$, we verify the Cauchy criterion. The above upper bound and $P_y(h)>0$ in \eqref{tre:near} give the upper and lower bounds for the limsup.
\end{proof}

\subsection{Uniqueness of the limiting area and coefficients}\label{rigidity:conclusion}

\begin{proof}[Proof of Theorem~\ref{acp:main}]
At a typical marked point, by Theorem~\ref{tre:main} we know that $A_p(r)\to A^\infty\ne0$. If $\liminf P_p<\limsup P_p$, then after any arbitrarily late time, this function must cross downwards every positive finite level between them. By \eqref{acpe:ode} and \eqref{wce:up}, all these levels must belong to the finite set $\{w_J(A^\infty)\}$, a contradiction. Thus combining with Theorem~\ref{tre:main} we get $P_p(r)\to l_p\in(0,\infty)$.

For $a>0$, subtracting the two tail integrals in \eqref{acpe:mass}, we get
\[
 1-a^{-s}\frac{B_p(ar)}{B_p(r)}
       =s\int_1^a\frac{m_p(tr)}{B_p(r)}\,t^{-1-s}\,dt .
\]
Along any subsequence extracted in Proposition~\ref{acp:coeff}, this mass ratio converges to $\mu(D_t)$ and is dominated by $\max(1,t^s)$. Therefore $1-a^{1-s}=s\int_1^a\mu(D_t)t^{-1-s}\,dt$. Since every circle is a set of measure zero, differentiating gives $\mu(D_a)=q_*a$ for any $a$, hence $q_p\to q_*$ and $m_p(r)/r\to c_p=q_*l_p$. Combining \eqref{wce:slot} with the convergence of $A_p$, we can further extract a subsequence such that $\alpha_p(r)\to A^\infty+t\mathbf1$, where $\mathbf1=(1,\ldots,1)$. By convexity, the quotient $(u(a\zeta)-u(0))/a$ is nondecreasing in $a$. Also by Jensen's formula, its circular mean is always $q_*$, hence by continuity, on each ray this quotient is constant in $a$. Letting $a\to\infty$ and keeping only the active slopes, we get
\[
 l_p(u(z)-u(0))=U_I(z)-\Re(tz),\qquad
 U_I(z)=\max_{i\in I}\Re(-A_i^\infty z).
\]
Therefore $l_p\mu=\Delta U_I/(2\pi)$, and by \eqref{acps:common} we know that in $L^q_{\rm loc}$ we have $W_i(p+r\,\cdot)\to A_i^\infty+t+l_pG
=A_i^\infty+2\partial_z U_I$, where $1\le q<2$.

In $L^1_{\rm loc}$, the limit set of the continuously varying tuples of functions obtained by dilations is connected by precompactness, and is a finite set since there are only finitely many choices of $I$, hence it must be a singleton. This uniquely determines the gradient of $U_I$, and together with $U_I(0)=0$ also uniquely determines $U_I$ itself. Taking $U_p^\infty=U_I$ and averaging the limiting tuple of functions with weight $\varphi$, we recover $\alpha_p^\infty$. This maximum function changes slope only along finitely many rays, and the limiting component corresponding to each index attaining the maximum is zero on its sector.
\end{proof}

\subsection{Averaging with variable radii}\label{vch:sec}

The stopping radius will vary with the center. Averaging with a Lipschitz continuous radius can preserve the positivity of the main term up to a controllable relative error.

Fix a smooth radial probability density $\rho$ with support contained in $D_1$ and positive on $\overline D_{1/2}$. For $b_r(z)=r^{-2}b(z/r)$, write $(\xi*b_\Phi)(x)=(\xi*b_{\Phi(x)})(x)$, and put $h_\Phi=h*\rho_\Phi$.

\begin{lemma}\label{vch:main}
Suppose that on $D_8$ we have $\mathcal D h=\tau+\lambda$, where $h$ is locally integrable, $\tau$ is a finite positive measure and $\lambda$ is a finite complex measure. If on $\overline D_3$ we have $0<\Phi\le1$ and $\Phi$ is $1/20$-Lipschitz continuous, then on $D_3$, writing $t=\tau*\rho_\Phi$, we have
\begin{equation}\label{vch:out}
 \mathcal D h_\Phi=(t+e)\,dA+\lambda',\qquad
 |e|\le t/20,\qquad \|t\|_1\le C\|\tau\|,\qquad
 \|\lambda'\|\le C\|\lambda\|.
\end{equation}
\end{lemma}

\begin{proof}
By radial symmetry, for $\beta(z)=-2\bar z\rho(z)$ we have $\partial_r\rho_r=\partial_{\bar z}\beta_r$. Thus by the chain rule for Lipschitz functions, the following holds almost everywhere and in the sense of distributions
\[
 \mathcal D h_\Phi=\big((\tau+\lambda)*\rho_\Phi+
 (\partial_{\bar z}\Phi)((\tau+\lambda)*\beta_\Phi)\big)dA .
\]
Note that $|\beta|\le2\rho$ and $2|\partial_{\bar z}\Phi|\le1/20$. For fixed $y$, by Lipschitz continuity we know that the radii satisfying $|x-y|\le\Phi(x)$ are comparable with each other, hence $\int_{D_3}\rho_{\Phi(x)}(x-y)\,dA(x)\le C$. Applying Fubini's theorem proves the lemma.
\end{proof}

\subsection{Proof of the comparison estimate}\label{comparison:proof}

\begin{proof}[Proof of Theorem~\ref{cap:main}]
It suffices to take any sequence $N,n\to\infty$ satisfying $t_n\ge 2^sN$, and allow $o\in K$ to vary accordingly. In fact, if \eqref{cap:goal} does not hold, we can extract such a sequence by first fixing $N$. Decrease $\delta$ to within the range required by Lemma~\ref{wce:ceiling}. By \eqref{acpa:compare} and \eqref{acpe:ode} we know that for $p\in K\cap D(o,R)$ we have $h_p^N=R_p(N)\le R_p(t_n)/2\le R$. Since the time corresponding to $h_p^N$ is $N$, all the tests are applicable down to this radius.

\paragraph{Stopping and rescaling.}
For each $p$, define the stopping radius by
\[
 l_p=\max\Bigl(\{h_p^N\}\cup
       \{r\in[h_p^N,R]: |A_p(r)-A_0|=\delta P_0\}\Bigr).
\]
By the translated averages in Lemma~\ref{wce:ceiling}, the deviation at radius $R$ is uniformly $o(P_0)$. Therefore, on $[l_p,R]$ the deviation is at most $\delta P_0$, and the lemma gives bounds for $P_p,|a_p-a_0|$ on $[l_p,5R]$. Every exceptional point must stop where equality holds.

Put $S(z)=(z-o)/R$, $x_p=S(p)$, $r_p=l_p/R$ and $K'=S(K\cap D(o,R))$. In the rescaled coordinate, write
\[
  f^*(x)=\frac{f(o+Rx)-a_0}{P_0},\qquad
  F^*(x)=\frac{\mathcal F(o+Rx)-A_0}{P_0},\qquad
  \tau=\frac{S_*\omega}{M}.
\]
Since $B_p$ is monotonically increasing, and by \eqref{wce:ceiling2} we have $P_p(l_p)\le C P_0$, we get
\begin{equation}\label{cap:inner}
             N\le B_p(l_p)=l_p P_p(l_p)\le C M r_p .
\end{equation}
Choose $j=j(N)\to\infty$ growing sufficiently slowly to ensure that the supremum norms of both potentials in \eqref{cap:split} are $o(N)$. Since $RP_0=M$, the source terms $\mathcal D f-\omega$ and $\mathcal D\mathcal F$ are both rescaled by $S_*/M$, hence on $D_8$ we have
\[
 \mathcal D f^*=\tau+(\Delta u)\,dA+\lambda,\qquad
 \mathcal D F^*=(\Delta v)\,dA+\kappa,
\]
where $u,v$ are the corresponding $u_j(o+Rx)/M$, with supremum norms $o(N/M)$.
By \eqref{cap:all} and \eqref{acpe:ode} we get $\|\lambda\|+\|\kappa\|=O(8^s2^{-j})=o(1)$ and $\|\tau\|_{D_8}\le8^s$.

\paragraph{The vector source term at the stopping radius.}
Put $\widetilde F=F^*-4\pi\partial_x v$. At a point stopping where equality holds, let $r=r_p$ and $V=(A_p(l_p)-A_0)/P_0$, then $|V|=\delta$. For any $x\in D(x_p,r/4)$, we have
\[
          (\widetilde F*(\varphi_{r/10}-\varphi_{1/10}))(x)=V+o(1).
\]
In fact, by \eqref{wce:cancel} and \eqref{wce:ceiling2} we get $\int_{D(x_p,2r)}|F^*-V|\,dA=o(r^2)$ and $\|F^*\|_{L^1(D_8)}=o(1)$, while by \eqref{cap:inner}, the contribution of the derivative term is $O(\|v\|_\infty/r)=o(1)$. Since $\mathcal D\widetilde F=\kappa$, averaging the difference of the truncations at $tr/10,t/10$ with respect to $d\psi(t)$, by \eqref{acps:kernel} we know that the absolute value of the $i$-th component is bounded by $2\mathcal C_*(\kappa_i|_{D_8})(x)$. Thus, applying \eqref{ascx:weak} at the level $\delta/(5\sqrt m)$ and then combining with semiadditivity, we get
\[
  \gamma(\mathcal U)=o(1),\qquad
  \mathcal U=\bigcup_{\text{equality stops }p}D(x_p,r_p/4)\subset D_2.
\]

\paragraph{Testing the scalar source term.}
Put
\[
 h=f^*-4\pi\partial_x u,\qquad
 \Phi(x)=\tfrac1{20}\inf_{x_p\in K'}(r_p+|x-x_p|).
\]
Apply Lemma~\ref{vch:main} to $\mathcal D h=\tau+\lambda$. By \eqref{cap:inner} and $0\in K'$, on $D_3$ we have $cN/M\le\Phi\le1/5$, hence integration by parts gives $h_\Phi=(f^*)_\Phi+o(1)$. Further, the averages $h_\Phi$ are uniformly bounded: in fact, take $p$ satisfying $r_p+|x-x_p|<22\Phi(x)$, then the disk $D(x,\Phi(x))$ is contained in $D(x_p,24\Phi(x))$, and the radius of the latter belongs to $[r_p,5]$. By \eqref{wce:mean} and \eqref{wce:ceiling2} we know that the mean of $|f^*|$ on the latter disk is bounded.

Fix a smooth function $0\le\chi\le1$ with support contained in $D_3$ and identically one on $D_2$. For a compact set $E\subset\mathcal U$, take $\eta=1-H$ in Theorem~\ref{ascx:cut}, with error parameter $M^{-1}$ and opening angle $\theta=(\gamma(\mathcal U)+M^{-1})^{1/4}$, then $\eta=1$ on $E$. Since $\theta^{-3}\gamma(E)\le\theta=o(1)$, uniformly in $E$ we have $\operatorname{dist}(\eta,[0,1])=o(1)$ and $\|\partial_{\bar x}\eta\|_1+\|\eta\|_{L^1(D_3)}=o(1)$. Therefore everywhere we have $\Re(\eta(t+e))\ge-o(1)t$, and on $E$ its real part is at least $19t/20$. Combining \eqref{vch:out}, the boundedness of $h_\Phi$ and integration by parts, we get
\[
 \tfrac{19}{20}\int_E t\,dA
 \le\Re\int\chi\eta\,\mathcal D h_\Phi+o(1)=o(1).
\]
From this and inner regularity we get $\int_{\mathcal U}t\,dA=o(1)$. For every exceptional point $p$, we have $D(x_p,\Phi(x_p)/4)\subset\mathcal U$, and by Lipschitz continuity and the positivity of $\rho$ on $\overline D_{1/2}$, on this disk we have $\rho_{\Phi(x)}(x-x_p)\ge c\Phi(x_p)^{-2}$. Finally by Fubini's theorem we get $\omega(E_{o,n,N})/M\le C\int_{\mathcal U}t\,dA=o(1)$.
\end{proof}

\proofpart{Transverse comparison and contradiction}

\section{A common transverse direction}\label{main:direction}

The limit tuple in Theorem~\ref{acp:main} depends on the sector taken. To estimate the circular mean, before fixing the sector, we first choose a uniform normal direction from the secants pointing to nearby leaves.

\subsection{Secants pointing to nearby leaves in finite charts}\label{ssec:setup}

We keep the setting of \S\ref{bwm:sec}, measure area on $W$, and measure normal vectors in the adapted finite charts of $U$. We also use $y$ to denote the projection of an ordinary plane to $U^\circ$ and its local lifts. The linearization of the anchor map $a:B\to TU$ at each zero is non-nilpotent. By Theorem~\ref{stube:main}, almost every plane is injectively parametrized. A point of a typical plane and all its lifts are free. Limits of such points may lie over the ramification divisor. All estimates at a limit use the smooth tangent metric and the linearization upstairs.

For clarity, denote by $\mathbf P_0$ the distribution on the base space and by $d\mathbf P=d\mathbf P_0(q)\,d\pi_q(F)$ the distribution of flags. By Theorem~\ref{srf:current}, the transverse measure of $\mathbf P_0$ has no atoms. When taking the conditional distribution of $\mathbf P$ with respect to a saturated event $E$ of positive mass, its marginal distribution on the base space is multiplied by the factor $\pi_q(E_q)/\mathbf P(E)$; by transport, this factor is constant along each leaf. Hence the transverse measure still has no atoms, and each event of probability one on the base space still has probability one.

On the regular open set, put $\ell=\operatorname{im}a$, $N=TU/\ell$. We keep the normal flag $P_j$, its inverse image $\widehat P_j$ and the logarithmic norms $e_j$ in \S\ref{dch:sec}. Then $\widehat P_0=\ell$, $F_j=2\partial_z e_j$, and $\kappa_j=\pi^{-1}\partial_{\bar z}F_j\,dA$. In a holomorphic frame $e$ of $B$, write
\[
 V_e=a(e),\qquad y'=g_e V_e,\qquad
 w_U=\|g_e e\|,\qquad v_U=\|y'\|=w_U\|a\|.
\]
We use the energy measure $\nu=\chartenergy\,dA$ in Proposition~\ref{dch:main}. It dominates each $|\kappa_j|$ and has finite absolute plaque total. On the lift in Corollary~\ref{asim:main}, we also have $[\kappa_0]_\omega=0$.

Average the coordinate connections on $TU,B$ over the finite groups and combine them by a partition of unity; in this way we preserve the holomorphic structures and also obtain a torsion-free connection on $TU$. For $A_e(h)=(\nabla_h^{1,0}a)(e)$, the connection terms are all smooth function multiples of the components of $V_e$, hence
\begin{equation}\label{dtr:bar}
 A_e=DV_e+O(|V_e|),\qquad \bar\partial A_e=O(|V_e|).
\end{equation}
Denote by $\Pi_j$ the orthogonal projection onto $\widehat P_j$. By Lemma~\ref{pla:time} and \eqref{ddk:bounds} we obtain uniformly
\begin{equation}\label{ssec:flag}
 \begin{gathered}
  F_j=g_e\tr(\Pi_j A_e)+O(v_U),\\
  |g_e|\|(1-\Pi_j) A_e\Pi_j\|\le C\sqrt{\chartenergy},\\
  |F_j|\le Cw_U,\qquad w_U\le C\left(\sum_j |F_j|+\sqrt{\chartenergy}\right).
 \end{gathered}
\end{equation}

\begin{lemma}\label{ssec:disk}
At each point $z_0$ on almost every ordinary plane, write $w_0=w_U(z_0)$. Then for some uniform $c>0$, we have
\[
             \chartenergy(z_0)\le C w_0^2\nu(D(z_0,c/w_0)).
\]
\end{lemma}
\begin{proof}
By the univalence and Koebe estimates in \S\ref{bwm:sec}, the inverse time map sends $D(z_0,c/w_0)$ into the fixed small time disk. The lifted trajectory there stays in the free locus of the chart. The differential of the flow transports the flags in the ambient space and always stays uniformly close to the identity. Hence the point and the flag always stay in a compact coordinate patch of the finite atlas. In this coordinate patch, $\chartenergy$ is comparable to the sum of the squared moduli of the holomorphic coordinate derivatives, and it suffices to apply the disk mean value inequality to the latter.
\end{proof}

\paragraph{Frame coverings.}
For a smooth frame $u=\varphi e$, we have $A_u=\varphi A_e$ and $g_u=g_e/\varphi$, hence $g_u A_u=g_e A_e$. For each $1\le l\le m+1$, the equation $\sigma_l(A_u)=1$ for the $l$-th elementary symmetric function defines a smooth $l$-sheeted covering of $\{\sigma_l(A_e)\ne0\}$ in each finite chart. The chart group acts on this covering and may permute the sheets. We use the projection $\varpi$ both in the chart and on the free locus downstairs. For $p=(x,u)$, write the lifting equation
\[
              d\varpi_p(\dot p)=\theta\,a(u)
\]
as $\dot p=\theta Z(p)$, where we use the real differential and complex velocity. At a zero, since the factor multiplying the derivative of the frame factor is $a(x)=0$, the linearization of the equation in the projection coordinates is $\theta A_u$. We count eigenvalues with algebraic multiplicity. For prescribed spectral data $\lambda=(\lambda_0,\ldots,\lambda_m)\in\C^{m+1}$ and $\xi$ satisfying $\xi^l=\sigma_l(\lambda)\ne0$, the set
\begin{equation}\label{ssec:zeros}
 K(\lambda,\xi)=\{(x,u):a(x)=0,\
            \operatorname{Spec} A_u=\{\lambda_i/\xi\}_{i=0}^m\}
\end{equation}
is compact. In fact, on the compact zero set, the spectral radius in a unit frame has both an upper bound and a positive lower bound, so that on this set both $\|u\|$ and its reciprocal are bounded.

\subsubsection*{A common transverse direction for countably many sets}

We take secants on the base space where the transverse measure has no atoms, and use the same sequence of indices for all sheets and all tests.

\begin{lemma}\label{car:tangent}
Fix a countable family of sets, where each $S$ is an arbitrary subset of the free regular locus or of the free part of any of the above finite frame coverings. For almost every marked ordinary plane, there exists a nonzero $x\in N_{y(0)}$ such that almost everywhere with respect to area on this plane, the following property holds simultaneously for all tests and all lifts: if the point or its specified lift $p$ belongs to $S$, then each vector at $p$ whose projection is the parallel transport of $x$ is a limit of positive real multiples of secants of $S$ at $p$. On the coverings, we identify the tangent spaces by means of the local projection; $x$ is chosen separately on each plane.
\end{lemma}
\begin{proof}
Starting from the initial transversal $T_0$, list all local holonomy maps $H:T_0\dashrightarrow T$ obtained along finite chains in countably many boxes $T\times D$, including the identity map and all local covering sheets. For each test, take its relative closure $C$ in the box. Map $q\in T_0$ to itself and all $\mathbf1_C(H(q),\cdot)\in L^1(D)$, extending by zero outside the domain of definition and the bounded disk. Since the $L^1$ distances to the members of a countable dense family are all integrals of Borel functions, this map is Borel.

By second countability, the inverse image of the support of the image measure is a Borel set of full measure. For each $q$ in it, by the absence of atoms we can take a sequence of distinct points $q_i\to q$ such that all coordinates converge. Take a subsequence such that $(q_i-q)/r_i\to v$, where $r_i=|q_i-q|$, and transport the normal class of $v$ along the initial plaque to define $x$. Here no measurable choice of $x$ is needed.

By continuity of translation in $L^1$, for each $c\in\Q+\mathrm i\Q$, convergence still holds after translating the functions at $q_i$ by $r_i c$. Take a subsequence so that convergence holds almost everywhere simultaneously for all translations and all tests. Outside one and the same null set of $t$, if $(H(q),t)$ belongs to $S$, then for each such rational translation $c$, when the sequence index is sufficiently large, $(H(q_i),t+r_i c)$ belongs to $C$. Approximate these points by points of $S$ with error at most $r_i/i$, and then divide by $r_i$, thus obtaining $(dH_qv,c)$; by closedness we further obtain the case of all $c\in\C$. By simple connectedness we can identify this normal class with the transport of $x$. Finally disintegrate the measure along the initial plaques. In the measurable tests only the closures are used.
\end{proof}

\subsection{Two trajectories in a neighborhood of the zeros of the field}\label{pair:sec}

We use the same control to keep both trajectories near $K=K(\lambda,\xi)$, so as to impose restrictions on the secants. Let $\Theta\subset\C$ be a compact convex set, and for each $\lambda_i\ne0$, let $\Re(\theta\lambda_i/\xi)$ be always strictly positive or always strictly negative on $\Theta$. Near $K$, let $Q_+$ be the spectral projection onto the group of primary components of $A_u$ with positive sign, and put $Q_-=1-Q_+$.

\paragraph{Metric at the zeros.}
Choose an invariant metric such that on $K$ the primary spaces are pairwise orthogonal and the norm of the nilpotent part is at most $\epsilon$. Take pairwise disjoint disks of equal size centered at the distinct eigenvalues $\rho$, denote the corresponding spectral projections by $\Pi_{\rho,u}$, and near $K$ put
\[
 |v|_\epsilon^2=\sum_\rho\sum_{j=0}^m
 \epsilon^{-2j}|(A_u-\rho I)^j\Pi_{\rho,u}v|_0^2 .
\]
Shifting the summation index, we obtain the above bound by nilpotency. For any $l$-th root of unity $\alpha$, when rotating the disks together with the frame, since $A_{\alpha u}=\alpha A_u$, the sum in the above formula remains unchanged. The different spectra after rotation give mutually disjoint compact sets in the covering space, hence this metric can descend to a neighborhood of the projected set and be extended by means of a cutoff function.

\begin{prop}\label{dfg:main}
For each $\delta>0$, there exists a closed neighborhood $H_0$ of $K$ with the following property: suppose that a sequence of free regular points $q_i\ne p$ tends to a free regular point $p$, and for each pair of points there exists a common measurable control taking values in $\Theta$ such that the two trajectories of $\dot p=\theta Z(p)$ stay in the free regular locus in $H_0$ for all positive time. Then each limiting secant $h$ at $p$ satisfies
\begin{equation}\label{dfg:fast}
                     |Q_+h|\le\delta |h|.
\end{equation}
\end{prop}
\begin{proof}
Suppose $Q_+\ne0$. In the above metric, take the norm of the nilpotent part sufficiently small so that for some $c>0$, on $K$ the Hermitian part of $\theta A_u$ is at least $3c$ on the image of $Q_+$ and at most $c$ on the image of $Q_-$. For sufficiently small $\eta>0$,
\[
       J(h)=|Q_+h|^2-\eta^2|Q_-h|^2\le0
\]
implies \eqref{dfg:fast} in the original metric near $K$.

For trajectories in the free regular locus, along the first trajectory write the second trajectory as $\exp_{p(t)} h(t)$, where in the finite charts we use the exponential map of the lifted metric. When $|h|\le r$ and the radius is sufficiently small, its vertical differential is uniformly invertible. Hence specifying the velocity of the second trajectory determines an equivariant ordinary differential equation satisfied by $h$; starting from lifts close to each other, it can be continued up to $|h|=r$, without assuming a uniform positive lower bound for the injectivity radius on the quotient space. On each compact time interval the projected second path agrees by uniqueness on the free open with the prescribed one. The bounds on the lifted exponential map are taken on compact subsets of the full smooth charts. On $K$ the base point stays fixed, hence from $\dot h=\theta A_u h$ in the linearized equation we obtain
\[
 \dot J-4cJ\ge 2c(|Q_+h|^2+\eta^2|Q_-h|^2).
\]
Thus, fixing $\eta$, by compactness and Taylor expansion, after shrinking $r,H_0$ we have $\dot J\ge4cJ$ almost everywhere.

If initially $J>0$, then exponential growth forces the trajectory to exit at $|h|=r$, and at the exit we still have $J>0$. There, since on $K$ the map $A_u$ has a positive lower bound on this cone, by Taylor expansion the norm of the difference of the two values of $Z$ in the chart is at least $c_\eta r$. After fixing $r$ and further shrinking $H_0$, this is impossible. Hence $J\le0$ both initially and on the limiting secants.
\end{proof}

\section{Normal transport on angular sectors}\label{main:sectors}

The same control must be valid for two trajectories at the same time, and their endpoints must allow the construction to continue. We first state the planar result giving the construction of a single step, and then realize this step on sectors. Finally, we iterate these steps on dyadic scales and apply the secant estimate in Proposition~\ref{dfg:main}.

\subsection{Common control for finitely many planar motions}\label{ajg:sec}

Write $D_r=D(0,r)$, and following the notation of Appendix~\ref{planar:app}, denote the analytic capacity by $\gamma$. In the following theorem, we consider $k\ge1$ planes and fix $L\ge 10$. Each motion satisfies
\begin{equation}\label{ajg:ode}
        z_i'(s)=\frac{1+\mathrm i \upsilon(s)}{G_i(z_i(s))},
             \qquad |\upsilon(s)|\le 1/L,\qquad z_i(0)=0 .
\end{equation}
Here $\mathrm i=\sqrt{-1}$, and $\upsilon$ is a common measurable real-valued control. Write $\lambda_i=|\partial_{\bar z}G_i|\,dA$.

\begin{theorem}\label{ajg:main}
Let $G_i$ be smooth on a neighborhood of $\overline D_8$, and let $E_i\subset\overline D_4$ be a compact set satisfying $0\notin E_i$.
Suppose that
\begin{equation}\label{ajg:good}
                  \|G_i-1\|_{L^\infty(D_8)}\le e
\end{equation}
and for $0<r\le4$ we have
\begin{equation}\label{ajg:small}
    \gamma(E_i\cap\overline D_r)+\lambda_i(D_r)\le b r .
\end{equation}
If we first take $e>0$ sufficiently small and then take $b>0$ sufficiently small (both depending only on $k,L$), then the following conclusion holds: for each $0<\sigma<1$, there exists $\delta_*=\delta_*(k,L,\sigma)>0$ such that for any Borel sets $N_i\subset D_2$ of area less than $\delta_*$, we can choose a common control and a common $T\in[\sigma,1]$ such that
\[
   z_i([0,T])\subset\overline{D_3\setminus E_i}\cap\overline D_2,
                \qquad z_i(T)\notin N_i\qquad(1\le i\le k).
\]
We call this inclusion the closed constraint.
\end{theorem}

The proof of this theorem is given in Appendix~\ref{planar:app} (starting from \S\ref{control:proof}). We apply this theorem in the case $k=2$.

\subsection{Admissible motions in sectors}\label{ajt:sec}

We follow the notation of \S\ref{ssec:setup}. We only need to consider the case where the limit spectrum is fixed. For a nonzero array $\Lambda=(0,\Lambda_1,\ldots,\Lambda_m)$, write $c_j=\sum_{i=0}^j\Lambda_i$. Choose $l$ with $\sigma_l(\Lambda)\ne0$ and then $\xi$ with $\xi^l=\sigma_l(\Lambda)$. Fix $\tau>0$ and $|\eta|=1$, put $\beta=\tau\eta/\xi$, and take $L\ge10$.

\begin{lemma}\label{ajt:main}
Fix an ordinary plane on which the estimate of Lemma~\ref{ssec:disk} holds at every point. Suppose that along some sequence $R\to\infty$, on a bounded open set $\Omega^+$, for each $j$ we have $F_j(R\,\cdot)\to c_j$ locally in $L^1$, and $\nu(R\,\cdot)/R\to0$ vaguely. Fix a compact set $K\Subset\Omega^+$, and consider the starting points $a$ satisfying
\begin{equation}\label{ajt:cone}
 \{a+\beta(s+\mathrm i y):0\le s\le1,\ |y|\le s/L\}\subset K.
\end{equation}
Except for a set of starting points of area $o(1)$, in the variable $w=(z-a)/\beta$, there are data on a single plane as stated in Theorem~\ref{ajg:main} in the case $k=2$.
For every motion defined on $[0,T]$ ($0<T\le1$) with control $\upsilon(s)$ and satisfying the closed constraint, we have
\begin{equation}\label{ajt:position}
 z(s)=a+\beta\left(s+\mathrm i\int_0^s \upsilon(t)\,dt\right)+o(1).
\end{equation}
Along the path on the preferred branch of $\sigma_l(A_u)=1$, in the sense of the projected equation in \S\ref{ssec:setup}, the velocity of $y(Rz)$ with respect to time $\tau Rs$ is $\eta(1+\mathrm i \upsilon(s))Z$. Along this path, we have $g_u\to\xi$, $v_U\to0$, and the states approach $K(\Lambda,\xi)$, all the above convergences being uniform.
\end{lemma}

\begin{proof}
Choose an open set $\Omega$ such that $K\Subset\Omega\Subset\Omega^+$, and take a smooth function $0\le\chi_0\le1$ whose support is compactly contained in $\Omega^+$ and which is identically one near $\overline\Omega$. By the assumptions and $|\kappa_j|\le\nu$, the masses of $\nu_R=\chi_0\nu(R\,\cdot)/R$ and $\bar\partial[\chi_0(F_j(R\,\cdot)-c_j)]$ are both $o(1)$. Write $M$ for the maximal operator in~\eqref{ascx:pot} of Appendix~\ref{planar:app}. By this estimate, \eqref{ascx:weak}, the Cauchy--Green formula and semiadditivity,
\[
  M\nu_R(z)+\sum_j|F_j(Rz)-c_j|=o(1)
\]
holds uniformly in $\Omega$ after removing a compact set $E\subset\overline\Omega$ of capacity $o(1)$. Here we take closed superlevel sets with a slowly decreasing threshold and test at half the threshold; for fixed $R$, the uniform decay at small and large radii implies that $M\nu_R$ is continuous.

On this region, since some $c_j\ne0$, by \eqref{ssec:flag} we get $w_R=w_U(Rz)\ge c>0$. For the constant $c'$ in Lemma~\ref{ssec:disk}, when $R$ is sufficiently large, the rescaled disk lies in the region where $\chi_0=1$, hence
\[
 \frac{\chartenergy(Rz)}{w_R^2}\le C\nu(D(Rz,c'/w_R))
   =CR\nu_R(D(z,c'/(Rw_R)))\le Cc'M\nu_R(z)/w_R=o(1).
\]
Thus by \eqref{ssec:flag} we get $w_R\asymp1$, $v_U=o(1)$, and in an adapted unitary basis, $g_e A_e$ is an upper triangular matrix modulo $o(1)$, with diagonal entries $\Lambda+o(1)$.

Therefore, $g_e^l\sigma_l(A_e)$ has a unique smooth root $\widehat F$ near $\xi$. The preferred frame $u=(g_e/\widehat F)e$ is independent of $e$, and its norm has both an upper bound and a positive lower bound, hence by compactness the states approach \eqref{ssec:zeros}. For $G=\widehat F/\xi$, we have $|G-1|=o(1)$ and $|\partial_{\bar z}G|\,dA_z\le C\nu_R$. In fact, $g_e$ is holomorphic, and in holomorphic frames on compact sets, by \eqref{dtr:bar} the derivative of the remaining part is $O(R|V_e|v_U)=O(Rv_U^2)$.

Apply Theorem~\ref{ascx:cut} to $E$ and take $H,E'$ therein, with the opening angle fixed and the error $o(1)$. Take $\chi\in C_c^\infty(\Omega)$ identically one near $K$, put $G_*=1+\chi H(G-1)$, and extend the correction term by zero. Then $G_*=1+o(1)$, and the mass of $\lambda=|\partial_{\bar z}G_*|\,dA$ is $o(1)$. Use the function $G_*(a+\beta w)$ and take the obstacle set to be $\{w\in\overline D_4:a+\beta w\in E'\}$.

By Lemma~\ref{ascx:bounded}, take a function satisfying $g=1$ near $E'$ and $\|\partial_{\bar z}g\|_1=o(1)$. For $D=D(a,r)$, we have
\[
 |g(a)|+\frac{\gamma(E'\cap\overline D)+\lambda(D)}r
 \le C\int\frac{d\lambda(z)+|\partial_{\bar z}g(z)|\,dA_z}{|z-a|}.
\]
In fact, it suffices to apply the Cauchy--Green formula to $g$ and to $(1-g)f$ extended by zero near $E'\cap\overline D$ (where $f$ is an admissible function for this set); the latter has the same derivative at infinity as $f$, and by the Schwarz lemma we have $|f(z)|\le r/|z-a|$. By Fubini's theorem, the right hand side is $o(1)$ in $L^1(K)$. Under the change of variables $z=a+\beta w$, for $r\le4$, the two terms in \eqref{ajg:small} are respectively $\gamma(E'\cap\overline D(a,|\beta|r))/|\beta|$ and $\lambda(D(a,|\beta|r))/|\beta|$. Therefore, by discarding the starting points at which the right hand side exceeds some sufficiently small fixed threshold, we obtain \eqref{ajg:small} and exclude $E'$.

Now \eqref{ajt:position} follows immediately from $G_*=1+o(1)$, so that the path always lies in the region where $\chi=1$. Since $E\subset\operatorname{int}E'$, and by continuity we have $H=1$ on $\overline{\C\setminus E'}$, the closed constraint implies that $G_*=G$ along the path. Since $g_u=\widehat F$, the projected velocity with respect to time $t=\tau Rs$ is
\[
 \frac{dy(Rz)}{dt}=
 \frac{\widehat F}{\tau}\frac{\beta(1+\mathrm i \upsilon(s))}{G}\,a(u)
 =\eta(1+\mathrm i \upsilon(s))a(u).
\]
\end{proof}

\subsection{An upper bound on dyadic scales for a single vector}\label{hfs:sec}

For a nonzero normal vector $x$ at the marked point, let $L_{\rm tan}(z)$ be the inverse image in the ambient tangent space of the line spanned by its parallel translate.

\begin{prop}\label{hfs:main}
In the setting of \S\ref{ssec:setup}, at almost every marked point there exists $x\ne0$ as above with the following property: take the marked point as the origin of the affine coordinate, and let $R_n=2^n$. Suppose that for some $q>1$, $w_U(R_n\,\cdot)$ is bounded in $L^q_{\rm loc}(\C)$, and after removing finitely many rays, for each open sector $\mathcal S$ there exists a nonzero tuple $\Lambda=(0,\Lambda_1,\ldots,\Lambda_m)$ satisfying
\begin{equation}\label{hfs:const}
 \begin{aligned}
  F_j(R_n z)&\longrightarrow\sum_{i=0}^j\Lambda_i
    &&\text{in }L^1_{\rm loc}(\mathcal S),\\
  R_n^{-1}\nu(R_n\,\cdot)&\longrightarrow 0
    &&\text{vaguely in }\mathcal S.
 \end{aligned}
\end{equation}
Denote the parallel transport by $G$, and write $h_x(z)=\log\|G(z,0)x\|$. Then we have
\[
 \lim_{n\to\infty}
 \frac{M_{R_n}\big[(h_x-h_x(0))_+\big]}{R_n}=0 .
\]

\end{prop}

\begin{proof}
\emph{Tests for admissible common controls.}
On each frame cover choose a countable basis consisting of relatively compact open sets, and let $H'$ run through the closures of finite unions of these open sets. Take rational numbers $\tau>0$ and $\sigma\in(0,1)$, an integer $L\ge10$, and take $\Theta=\eta(1+\mathrm i[-1/L,1/L])$, where $\eta$ runs through a countable dense subset of the unit circle.

These countably many choices allow us to apply Lemma~\ref{car:tangent} before fixing the sector. For each choice, apply Theorem~\ref{ajg:main} in the case $k=2$, and take the largest sequence of sets $S_j$ ($j\ge0$) consisting of free regular states in $H'$ and satisfying the following rule: for each $p\in S_j$, there exist data $G,E$ on a single plane as stated in that theorem and a Borel set $N\subset D_2$ of area $<\delta_*$ such that for every admissible motion ending outside $N$ at $T\in[\sigma,1]$, the trajectory starting from $p$ and satisfying
\[
       t=\tau2^j s,\qquad \theta(t)=\eta(1+\mathrm i \upsilon(s))
                         \quad(0\le s\le T)
\]
stays in the free regular locus in $H'$ throughout the step and ends in $S_{j+1}$. Here admissibility means satisfying the closed constraint in Theorem~\ref{ajg:main}. Taking unions term by term shows that the largest sequence exists, since after enlarging the target set, each set of data originally verifying the condition is still valid. By that theorem, any pair of states in $S_j$ can be moved to $S_{j+1}$ with a common control and a common terminal time. The duration of each successive step is at least $\tau2^j\sigma$, thus covering all positive times. The trajectories obtained below from typical planes meet the freeness requirement, since the entire paths lie over $w(W^*)$ by Proposition~\ref{log:miss}.

Lemma~\ref{car:tangent} applies to these countably many $S_j$ without any measurability assumption. Choose a marked point in the common full-measure set of Lemmas~\ref{ssec:disk} and~\ref{car:tangent}, and take $x\ne0$ given by the latter. For area-almost every $z$ on this plane, consider any of the above tests with $H'\subset H_0(\delta)$ as in Proposition~\ref{dfg:main}. For each $j\ge0$ and every lift $p\in S_j$ of $y(z)$ we have
\begin{equation}\label{hfs:graph}
                 \|Q_+|_{L_{\rm tan}}\|\le\delta .
\end{equation}
Indeed, at each such $p$ the secant property gives \eqref{dfg:fast} for every tangent vector representing $G(z,0)x$. By complex scaling and taking the closure, the estimate holds on $L_{\rm tan}$. By \S\ref{ssec:setup}, after making the saturated restriction, this set of full measure is still of full measure.

\paragraph{Belonging to the test sets.}
Fix $q_0=t_0\zeta_0$ ($t_0>0$, $|\zeta_0|=1$) in the sector, avoiding the finitely many rays on which some nonzero $\Lambda_i$ satisfies $\Re(\zeta_0\Lambda_i)=0$. Choose $l$ and $\xi$ for this sector so that $\xi^l=\sigma_l(\Lambda)\ne0$. For a small disk $B_0$ centered at $q_0$, choose the test parameters so that $\eta$ is close to $\xi\zeta_0/|\xi|$, $\tau$ is close to $t_0|\xi|$, $L$ is sufficiently large, and $\sigma$ is close to one. Then for $\beta=\tau\eta/\xi$, the conical regions \eqref{ajt:cone} starting from $\overline B_0$ are compactly contained in this sector, and
\begin{equation}\label{fxd:step}
 |\beta(s+\mathrm i t)-q_0|<\tfrac14\operatorname{rad}(B_0)
                 \quad(\sigma\le s\le1,\ |t|\le s/L).
\end{equation}
For $\theta\in\Theta$, the sign of $\Re(\theta\Lambda_i/\xi)$ agrees with the sign of $\Re(\zeta_0\Lambda_i)$. For this line segment choose a test neighborhood $H'$ such that $K(\Lambda,\xi)\subset\operatorname{int}H'\subset H'\subset H_0$.

When $R=2^j$, by \eqref{hfs:const} and Lemma~\ref{ajt:main} we get a Borel set $G_j\subset B_0$ of good starting points satisfying $|B_0\setminus G_j|=o(1)$. When $j$ is sufficiently large, along each admissible path the preferred state always stays in $H'$. By \eqref{fxd:step} and \eqref{ajt:position}, we have
\[
 |w(T)|\le\sqrt{1+L^{-2}}+o(1)<2,\qquad
 |z(T)/2-q_0|\le\tfrac58\operatorname{rad}(B_0)+o(1).
\]
Exclude those $w\in D_2$ satisfying $(a+\beta w)/2\in B_0\setminus G_{j+1}$. When the index is sufficiently large, the area of the set thus excluded is at most $4|\beta|^{-2}|B_0\setminus G_{j+1}|<\delta_*$. The remaining endpoints still correspond to preferred states at the next scale, since $2^j z(T)=2^{j+1}(z(T)/2)$ and both roots are close to $\xi$. Therefore, taking the preferred states over $G_j$ for all sufficiently large $j$ and the empty set for the preceding indices gives a sequence satisfying the above rule, so that these states all belong to $S_j$.

Cover any compact truncated sector on which the signs are constant by finitely many of the above disks with the same $\xi$. The projections $Q_+$ agree with each other near $K(\Lambda,\xi)$. Fix the good starting points just constructed. For each $\delta=1/k$, using the fact that the states approach $K(\Lambda,\xi)$ uniformly, shrink $H'$ to lie in $H_0(\delta)$ and increase the starting index; doing so leaves the good starting points in the tail of the sequence unchanged. All the tests have been taken into account when choosing $x$, and countably many dilations preserve null sets. Therefore, except for a set of area $o(1)$ after rescaling, by \eqref{hfs:graph} we get $\|Q_+|_{L_{\rm tan}}\|\to0$ uniformly, and by Lemma~\ref{ajt:main} we have $g_u\to\xi$ and $v_U\to0$.

\paragraph{Radial variation.}
On a closed angular interval $I$ in such a sector, take $1/2\le t\le1$. Use the smooth metric in \S\ref{pair:sec} corresponding to $K(\Lambda,\xi)$ and $\epsilon>0$, and denote the logarithm of its quotient norm by $h_x^\epsilon$. Put $R=2^n$, $z=Rt\zeta$, $\zeta\in I$ and $H_\epsilon(t)=h_x^\epsilon(z)/R$. For the representative $h$ of minimal norm of the parallel translate of $x$, we have
\[
 H_\epsilon'(t)=
 \Re\frac{\langle h,\zeta g_e A_e h\rangle_\epsilon}{|h|_\epsilon^2}
       +O_\epsilon(v_U(z)),\qquad
 |H_\epsilon'(t)|\le C_\epsilon w_U(z)
\]
where the inner product is complex linear in the second variable. In fact, $h$ differs from a local solution of $\partial_z v=g_e DV_e v$ by $\alpha V_e$, hence $R^{-1}\dot h-\zeta g_e DV_e h$ is a multiple of $V_e$ and is thus orthogonal to $h$. The errors arising from differentiating the metric and making the substitution in \eqref{dtr:bar} are both $O_\epsilon(v_U)$.

On the retained set, we have $g_e A_e=g_u A_u$, and the projection of the unit direction of $h\in L_{\rm tan}$ onto the positive subspace is zero in the limit. On $K(\Lambda,\xi)$, the scalar parts of the remaining blocks of $\zeta\xi A_u$ have nonpositive real parts, and the norms of the nilpotent parts are at most $|\xi|\epsilon$. Therefore, by compactness we get $H_\epsilon'\le|\xi|\epsilon+o_{n,\epsilon}(1)$.

By H\"older's inequality and the $L^q(dt\,|d\zeta|)$ bound of $w_U(R_nt\zeta)$ on this annulus, the error arising from the omitted set is $o_\epsilon(1)$. Integrating and changing back to the original metric at the endpoints (the error thus arising is $O_\epsilon(R_n^{-1})$), and then letting first $n\to\infty$ and then $\epsilon\downarrow0$, we get
\[
 \int_I\frac{(h_x(R_n\zeta)-h_x(R_{n-1}\zeta))_+}{R_n}
                                              |d\zeta|\to0 .
\]
This limit holds on the whole circle. In fact, for the original metric, the derivative bound $Cw_U$ implies that the error arising from arcs of total length $\delta$ is at most $C_y\delta^{1-1/q}$, and we use the same $x$ on all the intervals. Therefore $P_n=M_{R_n}[(h_x-h_x(0))_+]/R_n$ satisfies $0\le P_n\le P_{n-1}/2+o(1)$, hence $P_n\to0$.
\end{proof}

\section{Proof of the main theorem}\label{main:conclusion}

\subsection{Two incompatible estimates of the circular mean}\label{fxd:sec}

\begin{theorem}\label{fxd:main}
In the setting of \S\ref{ssec:setup}, suppose that the energy $\nu$ has finite absolute plaque total and that $[\kappa_0]_\omega=0$. On the flag lift obtained by parallel transport, let $b_j>0$ be measurable and constant along each plane. Suppose that the reference area $\omega$ and the differentials
\[
                W_j\,dz=\frac{F_j-F_{j-1}}{b_j}\,dz
                       \qquad(1\le j\le m)
\]
satisfy the hypotheses of Theorem~\ref{acp:main}, including the standing assumptions of \S\ref{acp:sec}. In particular, each source $\sigma_j=(\kappa_j-\kappa_{j-1})/b_j$ has finite absolute plaque total and satisfies $[\sigma_j]_\omega=1$. Then such a measured family cannot have positive mass.
\end{theorem}

\begin{proof}
Suppose that its mass is positive. Choose a marked point and a flag in the common set of full measure corresponding to $\nu,\kappa_0,\sigma_1,\ldots,\sigma_m$ in Theorem~\ref{acp:main}, Proposition~\ref{hfs:main} and Theorem~\ref{ajr:main}. Take this marked point $p$ as the origin of coordinates, and suppress the subscript $p$ in $U^\infty,\mu^\infty$ and $A^\infty$. Since $m_p(r)/r\to c>0$, we have $J_r(\omega;0)/r\to c$.

\paragraph{There is growth in every direction.}
For $u_j=e_j-e_{j-1}$, by Jensen's formula, \eqref{ajr:ratio} and $[\sigma_j]_\omega=1$, we get simultaneously for all $j$
\[
 \frac{M_r u_j-u_j(0)}r=b_j\frac{J_r(\sigma_j;0)}r
                            \longrightarrow b_jc .
\]
Now take any $x\ne0$, and take the smallest index $j$ satisfying $x\in P_j(0)$. By the isometry between the determinant metric and the quotient metric, the logarithmic norm of the parallel class of this vector in $P_j/P_{j-1}\simeq
\det P_j\otimes(\det P_{j-1})^*$ is $u_j+C_x$. Hence $h_x\ge u_j+C_x$, and thus
\begin{equation}\label{fxd:lower}
 \liminf_{r\to\infty}\frac{M_r[(h_x-h_x(0))_+]}r\ge b_jc>0 .
\end{equation}
The above set of full measure has already been fixed before the choice of $x$.

\paragraph{Hypotheses on the sectors.}
By \eqref{ajr:test} at radius $Ar$ and $m_p(Ar)/r\to Ac$ which holds for every positive integer $A$, we get
\begin{equation}\label{ssec:profile}
  \nu(r\,\cdot)/r\longrightarrow [\nu]_\omega\,\mu^\infty .
\end{equation}
Since $e_0$ is bounded above and $[\kappa_0]_\omega=0$, by Jensen's formula we get $M_r|e_0|\le O(1)-M_r e_0=o(r)$. Hence, by integration in polar coordinates we know that $E_r=e_0(r\,\cdot)/r\to0$ locally in $L^1$, while the mass of $|dd^c E_r|\le\nu(r\,\cdot)/r$ is locally bounded. Taking $t=(\|E_r\|_{L^1(D_{A+1})}+1/r)^{1/2}$ in \eqref{ala:local}, we get for $1<q<2$ that $\|F_0(r\,\cdot)\|_{L^q(D_A)}=O_{A,q}(t^{2/q-1})\to0$. Thus $F_j(r\,\cdot)\to\sum_{i=1}^j b_i W_i^\infty$ locally in $L^q$, where $W_i^\infty=A_i^\infty+2\partial_z U^\infty$. Since $\int_{D_A}\chartenergy(rz)\,dA_z=r^{-2}\nu(D_{Ar})=O_A(1/r)$, even across these rays, \eqref{ssec:flag} still gives a bound for $w_U(r\,\cdot)$ in $L^q(D_A)$.

On each complementary sector $U^\infty$ is linear, so the tuple $(0,b_1W_1^\infty,\ldots,b_mW_m^\infty)$ is constant and the measure in \eqref{ssec:profile} vanishes there. The tuple is nonzero since $QW^\infty=A^\infty\ne0$. This verifies that \eqref{hfs:const} holds along $r=2^n$, hence by Proposition~\ref{hfs:main} we get a vector contradicting \eqref{fxd:lower}.
\end{proof}

\subsection{Conclusion}\label{srf:end}

\begin{proof}[Proof of Theorem~\ref{srf:main}]
Theorem~\ref{wc:main} gives finiteness in \eqref{log:par}. By the uniformization argument following the statement of Theorem~\ref{srf:main}, it remains to exclude a Zariski dense entire curve in $X\setminus\Delta$.

Such a curve would belong to $\mathcal G$. By Proposition~\ref{sjc:main} and \S\ref{srf:order}, choose a first equation of least order among dense members of $\mathcal G$. Theorem~\ref{log:finite} supplies the auxiliary divisor $B_*$. On a resolution of the model of Theorem~\ref{log:charts}, Proposition~\ref{srf:spatial}, the area comparison of Proposition~\ref{lfour:budget} and Lemma~\ref{lfour:product} give the nonzero diffuse current of Theorem~\ref{srf:current}.

Corollary~\ref{iend:leaf} gives dense ordinary leaves with plane covers and no analytic ends almost surely. The selection in Proposition~\ref{log:select} and the transverse divisor argument of Proposition~\ref{log:miss} allow the use of the punctured covering tubes and the corrected spatial Wronskian. The field dual and its twist have degree zero by Theorem~\ref{pclk:main}. Theorems~\ref{stube:main} and~\ref{ala:main} give injective planes of order of area growth at most one. Theorem~\ref{bda:main} gives a distribution of flags of finite energy in the adapted metric. For the distribution of Corollary~\ref{asim:main}, $[\kappa_0]_\omega=0$ and every quotient slope $b_j$ is positive. Theorem~\ref{vex:main} leaves only order one.

As in Proposition~\ref{sfl:plane}, choose a saturated part $\min_j b_j\ge1/l$ of positive mass, and normalize its transverse measure. The conditional coefficients remain unchanged after restriction to this part, and by \S\ref{ssec:setup} we know that the transverse measure on the base space is still without atoms. By Proposition~\ref{dch:main} we know that the energy is integrable, while Proposition~\ref{sfl:plane} guarantees that the hypotheses of Theorem~\ref{acp:main} are satisfied on the same part. Now we get a contradiction by Theorem~\ref{fxd:main}.
\end{proof}

\proofpart{Value distribution and extension of holomorphic maps}

\section{A weak second main theorem with truncation at one}\label{wsm:sec}

We now prove Theorem~\ref{wsm:main}. With the notation of that theorem, write
\[
 T(r)=T_{f,H}(r)=\int_1^r\left(\int_{|z|<s}f^*c_1(H)\right)\frac{ds}{s},
 \qquad N^-(r)=N_f^-(r,D).
\]
If $f$ meets $D$, then $N^-(r)=\overline N_f(r,D)-\log r+O_f(1)$ as $r\to\infty$.
We first estimate $T(r)$ in terms of $N^-(r)$ and the growth of $f$ on a larger disk.

\begin{prop}[Two radii]\label{wsm:radii}
Under the hypotheses of Theorem~\ref{wsm:main}, there is a constant $C>0$ depending only on $(X,D,H)$ such that, for every $1<r<R$,
\begin{equation}\label{wsm:two}
       T(r)\le C N^-(r)
        +C\log\left(2+\frac{1+T(R)}{\log(R/r)}\right)+O_f(1).
\end{equation}
\end{prop}

In particular, taking $c=1/(2C)$ in \eqref{wsm:usual}, we obtain that inequality eventually along every sequence $r\to\infty$, $R>r$, on which the logarithm in \eqref{wsm:two} is $o(T(r))$.

\subsection{Principal limits and the boundary estimate}

We recall two facts used in the proof of Theorem~\ref{srf:main}. The first concerns the class $\mathcal G$ of \S\ref{wc:section}. A nonconstant map $g:\C\to X$ with image not contained in $D$ belongs to $\mathcal G$ if it is the principal limit of a single sequence of holomorphic maps into $X\setminus D$ on disks exhausting $\C$. The areas are uniformly bounded on each compact disk and convergence is locally uniform off a closed discrete set. The limit itself may meet $D$ at a point of concentration.

Every member of $\mathcal G$ has image in the fixed divisor $B_*$ of Theorem~\ref{log:finite}. Indeed, that theorem treats the one-dimensional image closures. If $\mathcal G$ had a Zariski dense member, Proposition~\ref{sjc:main} and the minimal choice in \S\ref{srf:order} would give the contradiction in \S\ref{srf:end}. We shall first work away from $B_*$ and then treat the finitely many extra curves separately.

The other input concerns a smooth projective surface $W$ with a fixed
Hermitian metric and an SNC divisor $L=\sum C_i$ such that
$m_i=\#(C_i\cap(L-C_i))>0$ and $w_i=2g(C_i)-2+m_i>0$ for all $i$.
For a disk map $u$ holomorphic past the boundary, write $A(u)$ and
$\ell(u)$ for the area and boundary length with multiplicity, and $A_K(u)$
for the area over $K$. For some neighborhood $U$ of $L$, with
$K=W\setminus U$, one has
\begin{equation}\label{wsm:collar}
    \int u^*c_1(K_W+L)
       \le \#u^{-1}L+C\big(1+\ell(u)+A_K(u)\big)
             \qquad (u(\partial\mathbb D)\cap L=\varnothing).
\end{equation}
Here and below disks may be rescaled to the unit disk $\mathbb D$.
Apply Lemma~\ref{plumbing} to a disk, with $b=1$ and genus zero.
As in the proof of Proposition~\ref{lfour:budget}, the forms $\eta_i$
have periods $\delta_{ij}$ on $C_j$.
By adjunction $c_1(K_W+L)-\sum w_i\eta_i$ is exact near $L$, since a
regular neighborhood retracts onto $L$. Cut off a primitive and apply
Stokes, shrinking $U$ if needed. This gives \eqref{wsm:collar} with
coefficient one, also at crossings.

\subsection{Disks with few marked points}

We shall mark the inverse images of the boundary. To obtain a limit in $\mathcal G$, we need the reparametrized disks to miss the marks even at points where the convergence fails. We introduce an auxiliary coordinate with a pole of high order at each mark.

\begin{lemma}\label{wsm:sparse}
Let $W$ be compact Hermitian and $K\subset W$ compact. Suppose
$u_i$ are holomorphic disk maps, smooth past the boundary, and
$S_i$ are finite sets of marked interior points. Assume
\[
 A_i=A(u_i)\to\infty,\qquad \ell(u_i)+\#S_i=o(A_i),\qquad
                        A_K(u_i)\ge\delta A_i\quad(\delta>0).
\]
After passing to a subsequence there are holomorphic reparametrizations
$\phi_i:\Delta_{R_i}\to\mathbb D\setminus S_i$, with $R_i\uparrow\infty$,
such that $u_i\circ\phi_i$ have uniformly bounded area on every compact
disk and converge locally uniformly off a closed discrete set to a
nonconstant entire map meeting $K$ in positive area.
\end{lemma}
\begin{proof}
Take integers $q_i\to\infty$ with $q_i\#S_i=o(A_i)$. Append to $u_i$
the projective coordinate
\[
                h_i(z)=c_i\prod_{a\in S_i}(z-a)^{-q_i}.
\]
With the Fubini--Study metric of total area one on $\PP^1$, the
spherical area of $h_i$ is at most $q_i\#S_i=o(A_i)$.
Surround the marks by interior disks of total $u_i$-area at most $1/i$.
Take $c_i\ne0$ so small that outside these disks $|h_i|\le 1/i$ and
the spherical boundary length is at most $1/i$. In the product metric
on $W\times\PP^1$ the graphs have area $A_i+o(A_i)$ and boundary
length $o(A_i)$. A limit of the area-normalized graphs is therefore
an Ahlfors current charging $K\times\{0\}$. Indeed every product of
$K$ with a fixed closed neighborhood of zero receives limiting
trace mass at least $\delta$.

As in the proof of Lemma~\ref{locjet:localize}, apply Duval's
localization theorem \cite{Duv} in its reparametrized form, including
the case of a rational bubble. It gives a nonconstant
component meeting $K\times\{0\}$ in positive area, with locally bounded
areas and convergence off a closed discrete set on $\C$ or $\C^*$.
In the latter case precompose with the exponential covering, whose
multiplicity on each compact disk is bounded. The second coordinate
of the component vanishes identically by the identity theorem.

Enclose any fixed compact disk in a slightly larger circle away from
the discrete set. On the circle the reparametrized second coordinates
tend uniformly to zero. A preimage of a mark inside would give a pole
of order at least $q_i$. By the argument principle every value of
modulus greater than one would have at least $q_i$ preimages there,
counted with multiplicity. This would cost spherical area at least
$q_i/2$, contrary to the compact area bound. A diagonal subsequence
gives the required exhaustion.
\end{proof}

\subsection{Proof of the weak second main theorem}

\begin{proof}[Proof of Proposition~\ref{wsm:radii} and Theorem~\ref{wsm:main}]
Resolve $B_*$ by point blowups $\lambda:W\to X$. Put
$\widehat D=(\lambda^{-1}D)_{\rm red}$. Include the entire reduced
transform of $B_*$ and all exceptional curves in a divisor
$L=\widehat D+M$ as in \eqref{wsm:collar} by adding a sufficiently
ample general smooth curve, or two such curves if the starting divisor
is empty. Use a positive curvature form $\omega$ of a very ample
$\widehat H$ on $W$. On $K=W\setminus U$ the map $\lambda$ is locally
biholomorphic and $\lambda(K)\cap B_*=\varnothing$.

For every $\eta>0$ there is $C_\eta$ such that all the disks of
\eqref{wsm:collar}, with $n=\#u^{-1}\widehat D$, satisfy
\[
                      A_K(u)\le\eta A(u)+C_\eta(1+\ell(u)+n).
\]
Otherwise take counterexamples with $C_\eta\to\infty$ and mark the
points over $\widehat D$. By Lemma~\ref{wsm:sparse} the reparametrized
disks avoid $\widehat D$ and their limit meets $K$ in positive area.
Since $\lambda$ is locally biholomorphic on $K$, the projected limit
is nonconstant and meets $X\setminus B_*$. The boundedness of
$d\lambda$ preserves the local area bounds, so the projected disks
exhibit this limit as a member of $\mathcal G$, a contradiction.

\paragraph{Removing one point.}
Precompose the disk map with $z\mapsto\phi(z^d)$, where $\phi$ is
a disk automorphism carrying zero to a point over $\widehat D$ when
$n>0$, and is the identity otherwise. The areas, curvature integrals
and boundary length all multiply by $d$. If $n>0$, the new count over
$\widehat D$ is $d(n-1)+1$. Each point mapping into $M$ outside
$\widehat D$ contributes at most $d$ points. Divide both disk estimates
by $d$ and let $d\to\infty$. With $n_M^\circ=\#u^{-1}(M\setminus\widehat D)$,
\begin{equation}\label{wsm:gain}
 \begin{split}
 A_K(u)&\le\eta A(u)+C_\eta\big(\ell(u)+(n-1)_+\big),\\
 \int u^*c_1(K_W+L)&\le(n-1)_++n_M^\circ+C\big(\ell(u)+A_K(u)\big).
 \end{split}
\end{equation}
The constants in these two estimates are independent of the disk.

\paragraph{Integration on the lift.}
The divisor $K_W+\widehat D-\lambda^*(K_X+D)$ is effective by the
point blowup formula. Choose integers $s,a>0$ and effective divisors
$P_0,P_1$ with
\[
 s(K_W+\widehat D)\sim\widehat H+P_0,\qquad
 a\lambda^*H\sim\widehat H+P_1 .
\]
First suppose that $f(\C)$ is not contained in the fixed proper
algebraic subset $Z=\lambda(L\cup\supp P_0\cup\supp P_1)$. Lift $f$
to $v:\C\to W$ and put $F(r)=T_{v,\widehat H}(r)$, using the same
radius and lower limit as for $T(r)$. Write $F_K(r)$ and $\mathcal L_v(r)$
for the integrals of $A_K$ and $\ell$ on the disks of radii from $1$
to $r$ with weight $ds/s$. Almost all circles avoid $L$, and as sets
$v^{-1}\widehat D=f^{-1}D$. Integrating \eqref{wsm:gain} and applying
Jensen's formula to $M$ gives
\begin{align*}
 F_K &\le \eta F+C_\eta(\mathcal L_v+N^-),\\
 T_{v,K_W+\widehat D}
    +m_v(M)+N_v(M)-\overline N_v^\circ(M)
     &\le N^-+C(\mathcal L_v+F_K)+O_f(1).
\end{align*}
Here $m_v(M)$ is the proximity function, $N_v(M)$ counts with
multiplicities and $\overline N_v^\circ(M)$ integrates $n_M^\circ$.
Thus the counting difference is nonnegative and the proximity
is bounded below.
Jensen for $P_0$ gives $T_{v,K_W+\widehat D}\ge F/s-O_f(1)$.
Choose $C\eta<1/(2s)$ and absorb. By comparison of forms and Jensen
for $P_1$ we obtain
\begin{equation}\label{wsm:transfer}
 \begin{aligned}
 F(r)&\le C_1\big(N^-(r)+\mathcal L_v(r)\big)+O_f(1),\\
 T(r)&\le C_2 F(r),\qquad F(r)\le a T(r)+O_f(1).
 \end{aligned}
\end{equation}

\paragraph{The finitely many remaining curves.}
Now suppose that $f(\C)$ is contained in an irreducible component
$C$ of $Z$. Lifting to the normalization, write $f=\nu_C\circ v$,
where $v:\C\to E=\widetilde C$. Put $S=S_C$ and $h=H\cdot C$.
Since $C\not\subset D\cup B_X$, we have $w=2g(E)-2+\#S>0$
by \eqref{log:par}. If $S$ is empty there is no such
map by uniformization. Otherwise apply \eqref{wsm:collar} on
$E\times\PP^1$ with the divisor
\[
     (E\times\{0,1,\infty\})\ \cup\ (S\times\PP^1).
\]
The horizontal weights are $w$ and the vertical weights are one. Use a
product metric, with first factor a smooth form of mass one. In the
log canonical bundle take a product curvature form whose first factor
is $w$ times that form. For a disk map $u$ to $E$ apply the estimate
to $(u,b)$, where $b\ne0,1,\infty$ is so close to zero that the entire
slice is in $U$. For boundary avoiding $S$, the same power covering,
centered over $S$ if possible, yields
\[
                 w A(u)\le(\#u^{-1}S-1)_++C\ell(u).
\]
Thus with $F$ the mass-one characteristic of $v$, the first inequality
of \eqref{wsm:transfer} holds, and $T=hF+O_f(1)$ by the $dd^c$ lemma.
As the list is finite, uniform constants apply in all cases, allowing
$O_f(1)$ also in the middle inequality of \eqref{wsm:transfer}.

\paragraph{Two radii.}
Write $t=\log r$ and $a_v(t)=dF(e^t)/dt$. This is the area of a disk,
so it is nondecreasing and $a_v(0)>0$. By Cauchy--Schwarz in logarithmic
coordinates, $\ell_v(\partial\Delta_{e^t})^2\le C a_v'(t)$. Applying
Cauchy--Schwarz again, with weight $a_v$, gives
\[
 \mathcal L_v(r)^2\le C F(r)\log\frac{a_v(t)}{a_v(0)},\qquad
                      a_v(t)\le\frac{F(R)}{\log(R/r)} .
\]
Absorb half of $F(r)$ in \eqref{wsm:transfer} by Young's inequality
and use $F(R)\le aT(R)+O_f(1)$. This proves Proposition~\ref{wsm:radii}.

If $T(r)=O_f(\log r)$, take $R=r^2$ in \eqref{wsm:two}. The logarithm
is then bounded, while $T(r)\to\infty$ since $f$ is nonconstant.
Otherwise monotonicity of disk area gives $T(r)/\log r\to\infty$.
Put $G=1+T$. Outside a set of finite linear measure, $R=r+1/G(r)$ satisfies $G(R)\le2G(r)$. Indeed in the
band $2^j\le G(r)<2^{j+1}$ every bad radius lies within $2^{-j}$ to
the left of the first radius with $G=2^{j+1}$. In this choice of radii
the error in \eqref{wsm:two} is $O(\log r+\log G(r))+O_f(1)=o(T(r))$.
Taking $c=1/(2C)$ after enlarging $C$ if needed proves Theorem~\ref{wsm:main}.
\end{proof}

\section{Punctured disks and algebraicity}\label{wsm:punctured}

We keep the notation of \S\ref{wsm:sec}. Near a puncture the source
disks are replaced by annuli. The contribution of the fixed inner
circle will be of order at most $\log r$.

\begin{cor}\label{wsm:picard}
Let $f$ be holomorphic on $1<|z|<\infty$ with values in $X$, with
image not contained in $D\cup B_X$. Fix $r_0>1$. Write
\[
 \begin{aligned}
 T_*(r)&=\int_{r_0}^r\left(\int_{r_0<|z|<s}f^*c_1(H)\right)\frac{ds}{s},\\
 \overline N_*(r)&=\int_{r_0}^r
       \#\{z:r_0<|z|<s,\ f(z)\in D\}\frac{ds}{s}.
 \end{aligned}
\]
For $R>r\ge2r_0$ one has
\begin{equation}\label{wsm:ann}
 T_*(r)\le C\overline N_*(r)
    +C\log\left(2+\frac{1+T_*(R)}{\log(R/r)}\right)+O_{f,r_0}(\log r)
\end{equation}
with uniform $C$. In particular, if $f$ has an essential singularity
at infinity then $cT_*(r)\le\overline N_*(r)$ for all large $r$ outside
a set of finite linear measure, for some uniform $c>0$.

Consequently every holomorphic map from a punctured disk to
$X\setminus D$ whose image is not contained in $B_X$ extends over the
puncture as a holomorphic map to $X$.
\end{cor}
\begin{proof}
The assertion is immediate for constant maps, so assume that $f$ is nonconstant.
The two estimates of \eqref{wsm:gain} apply to a closed round annulus
with both boundary circles disjoint from $L$, replacing $(n-1)_+$ by
$n$ and counting both boundary lengths. Indeed take a logarithmic
rectangle with $d$ turns of the annulus. Choose the cut ray to avoid
the finitely many inverse points of $L$. The areas, signed integrals
and interior counts are multiplied by $d$. The two straight cuts cost
twice the length of the image of a single fixed radial segment.
One can round the corners within neighborhoods free of marked points,
apply the disk inequalities by conformal parametrization and pass to
the rectangle. For example, take smooth interior roundings, use the
boundary regularity of the Riemann map and approximate it by smaller
concentric disks. Divide by $d$ and let $d\to\infty$.

First suppose that the image is not contained in $Z$ and use the
same lift and effective divisors as above. If necessary, move the
inner circle to a radius $\rho$ with $r_0<\rho<2r_0$ so that it
avoids all the auxiliary divisors. This changes the integrated
estimates at $r$ by $O_{f,r_0}(\log r)$ and can only decrease the
characteristic at $R$. In Jensen's formula on the annulus the inner
circular mean and its logarithmic radial derivative contribute
$O_{f,r_0}(\log r)$. This follows by integrating the diskwise flux
difference of the two circles against $ds/s$. The fixed inner length
also costs $O_{f,r_0}(\log r)$. Therefore \eqref{wsm:transfer} holds
with the annular characteristics, with $\overline N_*$ in place of
$N^-$ and with initial errors $O_{f,r_0}(\log r)$.

If the image lies in a component of $Z$, use the same product
construction as in the proof of Theorem~\ref{wsm:main}.
If $S$ is empty, then $g(E)\ge2$. In this case add one auxiliary point to $S$ and use
annular Jensen for that point. Its count costs at most the mass-one
characteristic plus $O_{f,r_0}(\log r)$, exactly compensating the
increase in $w$. This gives the same transfer bounds.

With $F_*$ the characteristic upstairs and $a_*(t)=dF_*(e^t)/dt$,
Cauchy--Schwarz with weight $1+a_*$ gives
\[
 \mathcal L_{v,*}(r)^2
 \le C\big(F_*(r)+\log(r/r_0)\big)\log(1+a_*(\log r)),\qquad
 a_*(\log r)\le F_*(R)/\log(R/r),
\]
where the length integral uses only the varying outer circles.
For nonconstant $f$, $1+T_*(R)$ dominates $\log R$ up to a
map-dependent factor, which becomes an additive constant inside
the estimate after taking logarithms. Absorption gives \eqref{wsm:ann}.

If $T_*(r)=O_{f,r_0}(\log r)$, annular Jensen shows that every
hyperplane in a fixed projective embedding which does not contain the
image has only finitely many inverse points on the end. Indeed the
integrated count of an unbounded nondecreasing counting function
divided by $\log r$ tends to infinity. Each nonconstant ratio of
homogeneous coordinates therefore omits $0,1,\infty$ sufficiently far
out and extends meromorphically by the great Picard theorem. The map
extends to $X$. Otherwise $T_*(r)/\log r\to\infty$, and the same dyadic
argument as above absorbs the errors off a set of finite linear
measure. Inverting the source coordinate gives the last assertion.
\end{proof}

\begin{cor}\label{wsm:algebraic}
For a smooth connected complex quasi-projective variety $Y$, every
holomorphic map $Y^{\rm an}\to X\setminus D$ with image not contained
in $B_X$ is algebraic.
\end{cor}
\begin{proof}
Take a smooth projective compactification of $Y$ with normal crossings
boundary. At a point of just one boundary component use local coordinates
$(z,t)$ with boundary $z=0$. Choose projective coordinates of $X$ and a
small circle $|z|=a$ on the central transverse disk so that one
denominator coordinate does not vanish along the circle. This is possible
by first choosing it nonzero at some point of the punctured disk.
After shrinking the parameter ball, each corresponding coordinate ratio
is holomorphic on a common annulus about this circle. For a dense open
set of parameters the punctured disk is not mapped into $B_X$, by
testing at one fixed nonzero $z$ for which the whole parameter slice
is not mapped into $B_X$. By Corollary~\ref{wsm:picard} the ratios on
these disks extend meromorphically to the interior.

For clarity, write the negative Laurent part of one ratio as
$\sum_{j\ge1}b_j(t)z^{-j}$. Each $b_j$ is holomorphic in $t$.
On every one of the indicated disks this part is a rational function,
being the sum of the principal parts of finitely many poles.
Consequently $(b_{i+j+1})_{i,j\ge0}$ has finite rank there. The sets
of rank at most $k$ are closed, defined by minors. By Baire and the
identity theorem one rank bound holds throughout the parameter ball.
Over the field of meromorphic functions in $t$, some initial columns
are therefore linearly dependent. Thus for some $k$ there are
meromorphic functions $a_0,\ldots,a_k$, not all zero, such that
\[
    \sum_{j=0}^k a_j(t)b_{i+j+1}(t)=0\qquad(i\ge0).
\]
Multiplying the negative Laurent part by $\sum_{j=0}^k a_j(t)z^j$
therefore leaves a polynomial in $z$. The nonnegative part is
holomorphic inside the circle. This proves joint meromorphic
extension of the ratios.

Meromorphic functions extend across the remaining codimension two
set by Hartogs' theorem and are rational on the projective
compactification. We have obtained a rational map agreeing with the
given map on a dense open set. Its graph closure over $Y$ agrees
analytically with the graph of the original holomorphic map, by
continuity and analytic density of the open graph. The projection is
proper, quasi-finite and birational onto the smooth variety $Y$, hence
an isomorphism. The resulting morphism takes values in $X\setminus D$.
\end{proof}

\appendix
\phantomsection\addcontentsline{toc}{part}{Appendices}
\makeatletter
\renewcommand{\@seccntformat}[1]{\ifstrequal{#1}{section}%
  {Appendix~\thesection.\quad}{\csname the#1\endcsname\quad}}
\makeatother

\section{Absolute tubes on the projective model}\label{tube:sec}

We follow Brunella's idea of filling annuli \cite{Brun} and give the proof of the construction in \S\ref{para:sec}.
The concrete procedure is to take holonomy on a transversal of full dimension, fill certain ends in the holonomy covering, and then take the universal covering.
In Lemma~\ref{tube:collar}, we start from an embedded collar in the regular holonomy tube, extend its evaluation map in projective space, and lift it back to the tube outside the indeterminacy set of the map obtained by extension.

We keep the smooth connected projective model $w:W\to U$ of \S\ref{srf:diffuse} and its saturated foliation $\F$ by curves. Put $W_{\F}=W\setminus\operatorname{Sing}\F$, so that $W^\circ=w^{-1}(U^\circ)\subset W_{\F}$.
We shall use the pointwise interpolation estimate \eqref{iend:budget}, as well as the existence of a Zariski dense ordinary leaf given by Corollary~\ref{iend:leaf}.

\begin{theorem}\label{tube:main}
For a small transversal $T\subset W_{\F}$ of full dimension, there exist Hausdorff complex manifolds satisfying the second axiom of countability and holomorphic submersions
\[
  \mathcal U\xrightarrow{\kappa}\mathcal V
       \xrightarrow{Q} T,\qquad P=Q\kappa ,
\]
as well as a holomorphic section $\sigma$ of $P$ and a meromorphic evaluation map $p:\mathcal V\dashrightarrow W$, satisfying the following properties:
\begin{enumerate}[label=\textup{(\roman*)}]
\item Outside $I_{\mathcal V}=\operatorname{Indet}(p)$, the evaluation map is a local biholomorphism into $W_{\F}$. Each $\mathcal V_s\setminus I_{\mathcal V}$ is the holonomy covering of the regular leaf through $s$, equipped with the given evaluation map and the marking $\kappa\sigma(s)$. The added set $I_{\mathcal V}$ is discrete in each fiber; at each added point, the fiber map extends holomorphically and takes its value in $\operatorname{Sing}\F$.
\item $\kappa$ is a local biholomorphism and is the universal covering on each fiber. Each $\mathcal U_s$ is a plane or a disk.
For $\Pi=p\kappa$, we have $\Pi\sigma(s)=s$ and
$I=\operatorname{Indet}(\Pi)=\kappa^{-1}(I_{\mathcal V})$;
each $\mathcal U_s\setminus I$ covers the regular leaf through $s$.
\item By changing the marking along a path in a regular leaf, one can identify the completed holonomy fibers and their universal coverings respectively, and these identifications are compatible with the evaluation maps.
Thus the Poincar\'e norm on the fibers (taken to be zero on the plane) defines on the tangent vectors of the regular leaves a pseudonorm independent of the marking.
On the typical ordinary leaves given by Corollary~\ref{iend:leaf}, this construction adds no point, and $\mathcal U_s$ is precisely the specified ordinary covering plane.
\end{enumerate}
On smaller transverse disks, we pull back the tubes, section and exceptional sets on the transversal of full dimension. In particular, under such a restriction, $I$ still denotes the inverse image of the original set $I$; after cancellation of common factors, the indeterminacy set of the meromorphic map obtained by restriction may be smaller.
\end{theorem}

\subsection{Regularity in general position}

\begin{lemma}\label{tube:polar}
In a sufficiently small transverse polydisk $B$, apart from a countable union $E_B$ of polar sets of nontrivial plurisubharmonic functions, the remaining regular leaves are all Zariski dense and have the following property:
if a holomorphic disk in $W$ lies in such a leaf on some open subdisk and is tangent to $\F$ on its regular part, then it avoids $\operatorname{Sing}\F$.
\end{lemma}
\begin{proof}
For each degree, take a basis of the space formed by the restrictions to $W$ of homogeneous polynomials of this degree in some projective embedding. Linear dependence of their germs restricted to a plaque is equivalent to the vanishing of all maximal minors of the matrix formed by their derivatives of all orders with respect to the plaque time. This condition is independent of the choice of the frame, the coordinates and the point on the plaque.
By continuation on the connected manifold $W_{\F}$ and the existence of a dense leaf, this condition cannot hold in the whole flow box. Thus, for each degree, we need only choose on the transverse polydisk one holomorphic minor which is not identically zero, and their zero sets cover the parameters of all the nondense leaves.

To prove the assertion on disks, fix one of the countably many choices of coordinate charts, generators and exponents in \eqref{iend:budget}. As in \S\ref{clock:section}, we use $H$ pulled back from $Z_0$. For each $j\ge1$, take test sections $\tau_{ji}$ of degrees $k_{ji}$ satisfying $\sum_i k_{ji}/M_{ji}<2^{-j}$, and normalize their supremum norms to one. Then
\[
           \Phi=\sum_{j,i}M_{ji}^{-1}\log\|\tau_{ji}\|
\]
is a nontrivial quasi-plurisubharmonic function. In fact, its decreasing partial sums have a common local curvature compensation term, and their $L^1$ norms are bounded. For any normalized test section of degree $k$, the function $u=k^{-1}\log\|\tau\|\le0$ becomes plurisubharmonic after addition of a fixed smooth local weight function. Cover $W$ by finitely many coordinate balls of radius one with frames given up to radius four. If in some unit ball there is a point satisfying $u\ge-A$, then the submean inequality at radius two gives $\int_{\rm ball}|u|\le C(1+A)$. Starting from a maximum point, we pass on this estimate through overlapping regions of positive volume.

If the disk in the lemma meets $\operatorname{Sing}\F$, then it must be nonconstant. The image of its open subdisk lying in the given leaf contains a relatively open piece of this leaf, hence by Zariski density the inverse image of $W\setminus W^\circ$ is discrete. Outside the inverse image of the singularities, by connectedness the disk always lies in the same regular leaf. Shrink the disk around a point where it meets a singularity so that the image of the punctured disk lies in $W^\circ$; after projection by $w$, we obtain a nonconstant analytic end with center outside $U^\circ$.
Use the normalized parameter of this end in \S\ref{iend:sec}, and choose a radius $r$ so that the corresponding disk is mapped into a relatively compact coordinate chart with a frame on $Z_0$.
For the corresponding choice, each list contains a test section with vanishing order at least $M$. By the Schwarz lemma we get
\[
 \log\|\tau(\gamma(t))\|\le M\log(|t|/r)+2Ck .
\]
Thus on the punctured disk of half the radius we have $\Phi=-\infty$, and hence by the dichotomy for subharmonic functions the same holds on the whole regular leaf.

For each $\Phi$, by Fubini's theorem choose a parallel transverse slice such that its restriction to this slice after compensation is nontrivial. In the parameter space of plaques, the polar set of this restriction contains the parameters corresponding to all the plaques of all the leaves satisfying $\Phi\equiv-\infty$. From this one cannot make any assertion on the measure of $E_B$ with respect to a directed current.
\end{proof}

\subsection{Regular holonomy coverings and oriented collars}

Let $\mathcal V^0$ consist of the equivalence classes of paths on regular leaves starting from $T$, where two paths are equivalent if and only if they have the same starting point and the same endpoint, and the closed path formed by their difference has trivial holonomy. Along a compact path, by means of a chain consisting of finitely many flow boxes, one obtains a coordinate chart by varying the starting point and the final plaque coordinate. Since the transverse transport is invertible, the endpoint map $p^0$ is a local biholomorphism.
If two classes with the same starting point and endpoint cannot be separated, the corresponding transverse transports agree as germs at arbitrarily close starting points. By analytic continuation on a connected common domain, they agree also at the original starting point.
Thus $\mathcal V^0$ is Hausdorff. Using finite chains in a countable basis of flow boxes and countably many overlapping regions, we see that it satisfies the second axiom of countability. Taking the starting point gives a holomorphic submersion, the constant paths give a section of it, and its fiber $\mathcal V^0_s$ is the covering corresponding to the kernel of the holonomy on the regular leaf.

Consider an embedding over a small polydisk $B\subset T$
\[
  j:B\times\{r<|w|<1+\eta\}\longrightarrow\mathcal V^0,
  \qquad f=p^0j,\qquad 0<r<1,\quad \eta>0 .
\]
Specify the side to be filled as $|w|<1$. For any simple closed path in a fiber, after an isotopy in some annular neighborhood and a choice of orientation, there always exists such a collar around it. In fact, one can take a circle in some conformal annulus coordinate, and remove from the total space the complement of this open annulus in the fiber containing it, so that the annulus is then a closed Stein submanifold. By Siu's Stein neighborhood theorem as stated by Forstneri\v c \cite[Theorem~2.1 with
$K=\varnothing$]{Stein} and Cartan's Theorem B, its coordinate extends to a neighborhood. Near a smaller compact annulus, combine this coordinate with the projection and take the inverse, and use compactness to ensure injectivity. In particular, since the transversal is of full dimension, $f$ is a local biholomorphism.

\begin{lemma}\label{tube:collar}
Suppose that on some nonempty open subset of $B$, these circles bound embedded closed disks on the specified side in $\mathcal V^0_s$.
Then there exists a family $Y$ of closed disks proper over $B$, equipped with the given collar and a meromorphic evaluation map $g:Y\dashrightarrow W$ extending $f$. Let $J=\operatorname{Indet}(g)$. Then on $Y\setminus J$, the map $g$ lifts to an embedding into $\mathcal V^0$ over $B$, and this lift agrees with $j$ on the collar. The set $J$ is finite in each fiber, and the fiber maps have removable singularities at these points and take values in $\operatorname{Sing}\F$ there after removal of the singularities.
\end{lemma}
\begin{proof}
Let $O$ be the nonempty set of parameters for which such disks $D_s$ exist. The disk on the specified side is unique, and by means of a smooth horizontal transport agreeing near the boundary with the motion of the collar, such disks persist locally; for this we need only take flows for a short time on the compact disk. Thus $O$ is open, the disks vary smoothly with the parameter, and their interiors form an open set in $\mathcal V^0$.

\paragraph{Normalized exterior coordinates.}
Glue the exterior $\{ |w|>r\}\cup\{\infty\}$ to the interior of each disk along $r<|w|<1$. By the above local trivializations, this gives over $O$ a proper holomorphic submersion with spheres as fibers, and we denote the section at infinity by $S_\infty$.
The unique sphere coordinate with expansion
\[
            \psi_s(w)=w+\sum_{k\ge1}a_k(s)w^{-k}
\]
varies holomorphically with the parameter. In fact, $\mathcal O(S_\infty)$ has two linearly independent sections on each fiber, and its first cohomology vanishes. By Grauert's base change theorem we obtain a local basis of sections, which can be chosen to contain $1$; then normalize the other section by means of its coefficient of the simple pole and its constant term. By uniqueness, these local coordinates glue together, and they are univalent on the exterior.
For each $\rho>r$, applying Green's formula to compute the area bounded by the image of $|w|=\rho$, we get
\[
         0\le \pi\left(\rho^2-
                  \sum_{k\ge1} k |a_k(s)|^2\rho^{-2k}\right).
\]
Thus by the Cauchy--Schwarz inequality, the series after the leading term is locally uniformly bounded on $|w|>r$. Any sequence has a subsequence converging on compact subsets of this region, and by Hurwitz's theorem and the normalization at infinity, its limit is univalent.

\paragraph{One polynomial on each component.}
Near any point of $\overline O$, choose a connected polydisk $B'\Subset B$ and a projective hyperplane such that the hyperplane avoids the images under the evaluation map of the boundary circles and of some common narrower collar; this can be done by the incidence dimension count for a smooth real curve.
Denote the affine coordinates of $f$ there by $h_\ell(s,w)$.
We work on a connected component $C$ of $B'\cap O$. In the coordinate $z=\psi_s$ construct a monic polynomial $P_s(z)$ whose zero divisor is the pullback of this hyperplane to $D_s$. By the Weierstrass preparation theorem and the absence of zeros on the boundary, its degree is constant on $C$ and its coefficients are holomorphic. Moreover, since all the roots lie in the interiors bounded by the uniformly bounded curves $\psi_s(|w|=1)$, these coefficients are bounded.

Take $1<\rho<1+\eta$ in the narrower collar neighborhood. Then the first homogeneous coordinate of the image of the disk under the evaluation map is $P_s(z)$, and the remaining coordinates are
\[
 F_\ell(s,z)=\frac{1}{2\pi i}\int_{|w|=\rho}
 \frac{P_s(\psi_s(w))h_\ell(s,w)\psi'_s(w)}{\psi_s(w)-z}\,dw .
\]
In fact, $P_s$ cancels precisely the poles inside this contour.
For any $s_0\in\partial_{B'} C$, take a sequence in $C$ tending to this point such that $\psi_s$ converges to a univalent limit and $P_s$ converges to a monic polynomial. By locally uniform convergence, taking the limit in the above formula gives a collection of holomorphic functions inside the limit contour. Since for some fixed $\rho_-<1$ all the roots always lie in the interior bounded by $\psi_s(|w|=\rho_-)$, this collection of functions still represents the given collar near $|w|=1$. After cancellation of the common zeros in one variable, by continuation we obtain a holomorphic disk in $W$ tangent to $\F$.

If $s_0\notin E_B$, then by Lemma~\ref{tube:polar} this disk is regular, that is, it avoids $\operatorname{Sing}\F$. Thus it lifts to a single holonomy fiber $\mathcal V^0_{s_0}$; by uniqueness of path lifting, this lift agrees with the given embedded collar.
This surface is noncompact, since the corresponding leaf is dense in $W$, while the image of a compact surface must be algebraic. In a noncompact Riemann surface, a holomorphic disk with an embedded boundary collar is an embedding on the whole closed disk.
In fact, the number of preimages counted with multiplicities is locally constant off the boundary circle, is zero outside the compact image, and increases by one on crossing the circle towards the specified side. Thus the circle separates the surface, and the numbers of preimages on the two components are zero and one respectively; moreover, by the open mapping property, no interior point can be mapped to the circle.
This proves the above assertion and gives the required filling at $s_0$.
Then a connected neighborhood of $s_0$ in $B'\cap O$ must meet $C$ and hence be contained in $C$, which contradicts $s_0\in\partial_{B'}C$.
Hence
$\partial_{B'} C\subset E_B$.

Bounded holomorphic functions on $B'\setminus\partial_{B'}C$ all extend across this boundary.
In fact, locally taking a sum of the normalized defining functions with positive weights so that the resulting function has finite $L^1$ norm, we see that $E_B$ is contained in the polar set of some nontrivial plurisubharmonic function $\phi\le0$.
Let $u$ be the real or imaginary part of the bounded holomorphic function taken with either sign, and extend $u+\epsilon\phi$ by assigning the value $-\infty$ on the boundary. By the local submean criterion, this extension is plurisubharmonic. Letting $\epsilon$ decrease to zero in the sense of distributions, we see that the functions corresponding to both signs are subharmonic, hence $u$ has a harmonic extension.
By density, the Cauchy--Riemann equations still hold. Applying this extension to the restriction of the characteristic function of $C$ to the complement of its boundary, we obtain the constant function one on $B'$, hence $B'\setminus C=\partial_{B'}C$.
In particular, $C$ is dense in $B'$ and is equal to $B'\cap O$, since any other component is open. Thus the relative closure of $O$ is open in $B$ and hence equals $B$.
This argument uses each time only the degree on a single component.

\paragraph{Extension to the missing parameters.}
It follows that $a_k$ extend holomorphically to $B$, and by continuity still satisfy the same area bound, hence we have univalent exterior coordinates on all the fibers. By the smooth dependence of the curves on the parameters, the bounded sides of $\psi_s(|w|=1)$ together with their boundaries form a proper family $Y$. Extend the coefficients of $P_s$ on each $B'$ as above, and then the preceding integrals give an evaluation map $g$ jointly meromorphic in all the variables, whose domain extends slightly beyond the boundary. These maps agree with one another over $O$, hence can be glued together; after the same cancellation, the map on each fiber extends holomorphically.
Over $O$, this system of functions has no common zero. At a root of $P_s$ of multiplicity $k$, it follows from the definition of the pullback of a hyperplane that some affine coordinate has a pole of order $k$. Thus on the open family of disks over $O$, $g$ agrees with the original evaluation map and is a local isomorphism. The indeterminacy set $J$ has codimension at least two and is disjoint from the collar, so its projection to $B$ is proper and its fibers are all finite sets.
Outside $J$, the Jacobian determinant of $g$ has no zero. In fact, its restriction to each punctured fiber is nonzero on the collar, so any zero is isolated on this fiber; in a small product coordinate neighborhood disjoint from $J$, it follows from Rouch\'e's theorem that such a zero would persist on nearby fibers, which is impossible over the dense set $O$.
By extension and saturation, the local isomorphisms thus obtained outside $J$ identify the vertical foliation with $\F$; in particular, their values lie in $W_{\F}$.

\paragraph{Lifting to the holonomy covering of the regular part.}
On $Y\setminus J$, lift $g$ along vertical paths starting from the collar. Loops in the fibers therein become loops with trivial holonomy under the evaluation map, because a compact loop in a fiber of a submersion can be deformed by smooth horizontal transport into loops over a whole transverse neighborhood, and $g$ is a local isomorphism. More explicitly, the base points of the deformed loops give under the evaluation map a whole transversal, and the holonomy fixes this transversal pointwise. Thus the lifting is independent of the choice of the path. Taking finitely many coordinate boxes along the path, we obtain a jointly holomorphic and locally biholomorphic lifting. It is injective over $O$; if two sheets have a common value, then two sheets would also have a common value over the dense set $O$, thus proving injectivity everywhere. After extending the collar slightly, the same argument still applies.

Suppose that the extended fiber map sends some $a\in J_s$ to a point in $W_{\F}$. In a round flow box near this point, the transverse coordinate is constant on a small punctured disk near $a$, while the plaque coordinate is nonconstant and has positive local degree at this point (possibly greater than one). Thus a small circle around $a$ has positive winding number about the value of the plaque coordinate at the center. The nearby circles over $O$ still lie in a relatively compact smaller flow box and have the same winding number. Each such circle lifts to a simple closed curve in some sheet over a plaque in the holonomy covering, so its positive winding number must be one, and thus it bounds a disk on the specified side in this sheet. By uniqueness, this is exactly the image of the corresponding subdisk. By density, near $a$ with $J$ removed, the image of the evaluation map is still relatively compact in this flow box; the resulting bounded extension of the coordinates contradicts the indeterminacy.
\end{proof}

Near each such puncture, the nonconstant fiber map factors through the normalization of its irreducible image germ; in suitable local parameters, the map to the normalization is a power map of some degree $d$. After shrinking the neighborhood, the normalized branch is embedded outside the puncture. The order of its holonomy around the puncture divides $d$, because going around $d$ times lifts to a closed path in the holonomy covering; if its order were a smaller positive integer, this would contradict the injectivity of the lifted punctured disk. In this way we recover the order $d$, including the case where it is greater than one.

\subsection{Completion and separation}

\begin{proof}[Proof of Theorem~\ref{tube:main}]
For each $\mathcal V_s^0$, taking all the collars over smaller full bases, we add one point for each punctured disk end occurring in Lemma~\ref{tube:collar}, and regard cofinal punctured neighborhoods as the same.
These punctured neighborhoods indeed form tails in the regular surface. In the fixed fiber where they lie, the limit of the evaluation map when approaching a puncture is a singular point, hence there can be no accumulation at a regular point. Thus the interior of each coordinate disk with finitely many punctures removed is relatively closed in the regular surface with its boundary circle deleted, hence is a connected component of the complement of this boundary circle. Besides the regular open coordinate neighborhoods, we take as the other coordinate neighborhoods the interiors of the families in Lemma~\ref{tube:collar} after adding the above points.

We verify separation and compatibility of the coordinate neighborhoods in the regular tube.
In a fixed fiber, since the limit of the evaluation map is a singular point, every sufficiently small tail of each end avoids any given compact set in the regular surface.
Suppose that two ends have arbitrarily small intersecting tails. Fix any sufficiently small tail of one end. A sufficiently small connected tail of the other end avoids the regular boundary circle of the fixed tail and meets the interior of that tail. By the preceding description of the connected components, it lies in the fixed tail. Interchanging the two ends gives cofinality. Therefore, for different ends we can take disjoint tails, while for two coordinate neighborhoods of the same end we can take strictly nested tails, and each tail encloses only its central puncture.
Take small product circles in these coordinate neighborhoods, and the relative positions of the circles remain unchanged under transport. In fact, join the two circles by a compact arc transverse to the circles at both ends: in the first case the arc lies outside both tails, and in the second case it lies in the annulus between them; in the first case such an exterior arc can be obtained by making detours along the circles. Transport this arc together with the two collars in the regular submersion, and by the above description of the connected components, each circle remains on the specified side of the other circle. Thus the punctured interiors still remain disjoint or nested respectively, and so do their sets of ends.
Applying the same argument to regular disks, we can separate regular points from ends.

In the nested case, the transition map from the smaller punctured interior to the larger coordinate neighborhood is bounded in product coordinates, hence extends holomorphically across the missing analytic set.
Applying the maximum principle fiber by fiber, we see that its image is still in the larger product disk; further, by the singular limit on the fixed fiber, the image of a missing point is also a missing point. The nonconstant fiber map maps a punctured neighborhood onto another punctured neighborhood, hence identifies precisely the specified ends. Interchanging the roles of the two, we obtain the inverse map germ by the agreement on the regular part.
The evaluation maps agree with one another as meromorphic maps, and their points of indeterminacy are exactly the added points.

To prove countability, notice that by a countable coordinate basis and finitely many parameter intervals, the space of parametrized oriented circles each embedded in a single regular fiber satisfies the second axiom of countability in the $C^1$ topology.
For each added point, choose a circle around this point in a coordinate neighborhood of some family. All oriented circles in this space sufficiently close to it lie in the regular product collar of this coordinate neighborhood and are isotopic therein to the transported circle.
Since the isotopy always takes place in the regular collar, in the completed fibers their specified sides enclose the same added points as the coordinate disk over the corresponding parameters.
In fact, by compactness and the singular limit of the evaluation map, a tail of an added end on the specified side must approach some puncture of this coordinate disk.
The subspace formed by the chosen circles satisfies the second axiom of countability, hence is a Lindel\"of space. Taking a countable subcover from these neighborhoods, we obtain countably many coordinate neighborhoods covering the set of added points, thus proving the second countability of $\mathcal V$. By Lemma~\ref{tube:polar}, the fibers outside $E_T$ have no added points, because each added point would give a disk whose central value is a singular point.

\paragraph{No vanishing cycles in the completion.}
Suppose that a loop in some fiber is a uniform limit of contractible loops in nearby fibers. Move it away from the discrete set of added points, and take in the regular fiber a connected compact subsurface $N$ with boundary whose interior contains the loop.
Take disjoint analytic collars at the boundary circles, and transport $N$ smoothly together with these collars. Along the sequence, the transported loops are still contractible, because compact homotopies are preserved under transport, and loops close to each other in product boxes along a finite subdivision are homotopic to each other.
Fix a common small parameter polydisk for these transports, then a null homotopy in a sufficiently nearby fiber persists on some open set of this polydisk. Since $E_T$ has empty interior, we can choose in this open set a parameter not belonging to $E_T$; in the fiber corresponding to this parameter, the contraction takes place entirely in the regular tube.

For each boundary circle of the transported $N$ which bounds a disk on the outside in this fiber, cap it off with this disk. The inclusion of the resulting subsurface induces an injection on fundamental groups. In fact, unless this subsurface is a disk or a sphere, the inclusions of each remaining boundary circle into both sides induce injections on fundamental groups, because none of the adjacent connected components of the complement is a disk; it suffices to apply to this the van Kampen theorem and the normal forms for amalgamated products and HNN extensions.
Thus the transported loop can be contracted with the help of these capping disks alone. Each capping disk persists in the regular tube on some nonempty open parameter set; apply Lemma~\ref{tube:collar} to the oriented collar of this disk over the common polydisk. The capping disks in the central fiber may have punctures in the regular tube, and these punctures have all been filled in the completion. Now identifying the boundaries of the capping disks by means of the transported collars, we obtain a continuous map from the capped surface to the completed central fiber. Even if the images of some capping disks intersect each other, this suffices to realize the contraction.

\paragraph{Universal covering and marking.}
In each fiber of $Q$, take the equivalence classes of paths starting from the section modulo homotopy with fixed endpoints. By smooth horizontal transport and correction by short paths at the endpoints, compact paths and compact homotopies are both preserved.
Thus the endpoint coordinate neighborhoods give a locally biholomorphic map $\kappa$ into $\mathcal V$; by finite chains of product boxes chosen from a countable basis, its domain satisfies the second axiom of countability.
Two classes which cannot be separated must have the same endpoint, and their difference loop must be a uniform limit of contractible loops, a case already excluded by the above argument. In this way we obtain the Hausdorff space $\mathcal U$, its section and the fiberwise universal covering. Outside $I$, composing these coverings with the holonomy coverings gives coverings of the regular leaves, because small simply connected plaques are evenly covered in both steps.

If $Q$ has a compact fiber, then by smooth transport and connectedness, after transport it is still a whole fiber, which contradicts the density of the regular leaves outside $E_T$.
Thus, by the uniformization theorem, the fibers upstairs are disks or planes.

Concatenating paths with a path changing the marking, and making the latter vary with the parameters by means of a finite holonomy chain, we can identify the regular tubes over the corresponding open sets of two transversals.
After shrinking the base the filling condition still holds, because for each collar to which Lemma~\ref{tube:collar} applies, $O$ is dense. In each fiber the chosen side of the circle determines the punctured interior of the filling disk.
Thus these identifications preserve ends in both directions, and by the argument for compatibility of the coordinate neighborhoods they extend across these ends.
To lift a change of marking, first shrink the base, choose a local inverse of $\kappa$ on the target space along the image of the marking section, and with this as the initial value, lift the images of paths starting from the marking.
The endpoint coordinate neighborhoods give a holomorphic lifting, unique up to a deck transformation on each fiber.
By the normality of the holonomy kernel, loops give all the deck transformations of the holonomy covering of the regular part.
Thus in both stages these identifications act transitively on all the lifts of each regular point, and preserve the disk metric or the zero pseudonorm.
For a typical ordinary leaf, let $L$ be the leaf in $W_{\F}$ containing it. The set $L\cap(W\setminus W^\circ)$ is closed and discrete in $L$, and its complement is connected, hence is exactly the given ordinary leaf. If this set contains a point, then by means of a flow box we obtain an analytic end; an added point over $L$ would also give an analytic end, and by Lemma~\ref{tube:collar} its central value is a singular point.
Corollary~\ref{iend:leaf} excludes both possibilities, hence the composite covering is the universal covering of the ordinary leaf.
\end{proof}

\section{Variation and extension of differentials on the fibers}\label{berg:sec}

On the projective tube of Theorem~\ref{tube:main}, we study the variation of differentials over the whole transversal $T$, and extend differentials over a single disk in $T$.

For a Riemann surface $S$, denote by $A^2(S)$ the space of holomorphic one-forms on it with finite squared norm, where the squared norm is defined by
\[
               \|\alpha\|_S^2=\frac i2\int_S\alpha\wedge\bar\alpha .
\]
The norm of the functional of evaluation on a tangent vector in the disk is equal to the Poincar\'e norm of this vector divided by $\sqrt\pi$; this can be seen by integrating the Taylor series at zero in a unit disk coordinate centered at the point of tangency.
On $\C$, it follows from the mean value inequality that this space is the zero space.

We use the hypersurface extension estimate of Ohsawa \cite[pp.~265--266, (1)]{Ohs88}. Let $p:Y\to D(a,2r)$ be a holomorphic submersion from a Stein manifold, and let $a\in p(Y)$. Then a square integrable holomorphic form of top degree on $Y_a$ can be extended to a holomorphic relative form $A$ of top degree satisfying
\[
       \int_{p(Y)}\|A_s\|^2\,dA_s\le C_0 r^2\|A_a\|^2
\]
where $C_0$ is an absolute constant. In fact, taking $\eta=(p-a)/(2r)$, the scalar weight to be zero and $\varepsilon=1$, we have that the weight $(1+|\eta|^2)^{-2}$ is at least $1/4$. Writing the extension as $A\wedge d\eta$ and using the product normalization $i^{q^2}2^{-q}$ in degree $q$, we obtain the factor $dA_s/(4r^2)$ on the base. The constant depends only on the codimension, and here the codimension is one. See also \cite{OT}, and for the optimal constant see \cite{Blocki,GZext}.

\subsection{Stein domains over parameter disks}

We adapt the projective localization method of Brunella \cite[\S\S2--3]{BrunProj} to deal with one parameter disk at a time.
Near the marked point choose a smooth affine open set $A\subset W_{\F}$ and a regular function $x$ defined on it such that at every point of $A$ its differential is nonzero on the line determined by the field; for this it suffices to take a local algebraic coordinate with this property at the marked point and then shrink the affine open set suitably.
Let $\mathcal U^a\subset\mathcal U$ be the set of those regular points of the evaluation map which are mapped into $A$. Shrink $T$ so that a product coordinate neighborhood of the section is contained in $\mathcal U^a$. The omitted set is an analytic set, cut out by the homogeneous equations of $W\setminus A$ on a reduced system of projective coordinates representing $\Pi$, and it includes the indeterminacy set. This set does not meet the section, hence is discrete in each connected fiber, and the fiber is still connected after its removal.
After any base change made below, we keep the same omitted set by taking its inverse image, even at places where the restricted evaluation map can be extended.

Take the pullback along any holomorphic map from a disk $D$ into $T$. By the existence of the section and the connectedness of the fibers, the pullback space $Y=\mathcal U^a_D$ is connected. With $s$ as the disk coordinate, it follows from Theorem~\ref{tube:main}(ii) that $(s,x\circ\Pi):Y\to\C^2$ is locally biholomorphic. By the results of Thullen and Oka, its envelope of holomorphy $Z$ over $\C^2$ is Stein, and the canonical map $\iota:Y\to Z$ is locally biholomorphic, but need not be injective \cite[\S2]{HLenv}.
By means of a closed affine embedding, the evaluation map extends to $e:Z\to A$; and by extending $1/(s-\lambda)$ for $\lambda\notin D$, we see that $s$ still takes values in $D$. The structure coordinates are $(s,x\circ e)$.
By analytic continuation from the open image of $Y$, we see that the vertical derivative of $e$ lies in the line determined by the field.

In any product coordinate box $B\times H$ in these coordinates, let $H$ be a disk centered at $h$, and put $S=\iota^{-1}(B\times\{h\})$. Then we have
\[
                \iota^{-1}(B\times H)\simeq S\times H .
\]
In fact, each vertical line segment can be lifted from any prescribed inverse image point. Lift its image under the evaluation map by means of the covering of the regular leaf by $\mathcal U_s\setminus I$ in Theorem~\ref{tube:main}(ii). Since the evaluated segment lies in $A$, its lift stays in $Y$. By uniqueness in the structure coordinates, its image in $Z$ is precisely the original segment. The radial line segments starting from $h$ and the reversed line segments give two maps inverse to each other.
The finitely many local inverse maps chosen along a line segment are still valid for nearby initial and end points, which proves holomorphicity.
Each connected component of $S$ is a noncompact Riemann surface, since its map to $B$ is locally biholomorphic; hence $S\times H$ is Stein (including the case of a disjoint union of countably many components). This proves the local Stein property over each coordinate box, including also the coordinate boxes with empty inverse image. Hence by the unramified Levi theorem of Docquier and Grauert \cite{DGLevi} (see also \cite{ForstBook}), $Y$ is Stein.

After removing the closed disk bundle $j(D\times\overline D_\epsilon)$ in a product coordinate chart $j$ at the section and then taking any unramified topological covering of the exterior with at most countably many sheets, the above conclusion still holds. More precisely, restrict this covering to the part over $\mathcal U^a_D$; it is locally Stein over $\mathcal U^a_D$.
At interior points use evenly covered balls; near the boundary, take small coordinate boxes in the chart under some branch of $\log z$. The half of each of these coordinate boxes lying in the exterior is convex and simply connected, hence the covering is trivial there.
By properness over $D$, the removed set is closed. It suffices to apply the same Levi theorem to each connected component. This argument also deals with a covering of the exterior given over $T$, since the pullback of a topological covering is still a covering over the disk.

\subsection{Variation of dual norms}

\begin{lemma}\label{berg:jets}
In a sufficiently small product coordinate neighborhood of the section, the logarithm of the norm of the functional of evaluation on a holomorphic vertical vector, as a functional on $A^2$ of the whole fiber, is plurisubharmonic (the value $-\infty$ is allowed).
After the above operations of taking the exterior and taking a covering, the same conclusion still holds on the lift of the remaining annulus when the whole covering fiber is used.
We take the product chart at the section, including the annulus used here, inside the affine part. Over a parameter disk $D$ it suffices to have such a chart in $\mathcal U^a_D$.
For the exterior itself, the logarithm of the dual norm of any Laurent coefficient computed on a fixed circle in the annulus is subharmonic in the parameter.
\end{lemma}
\begin{proof}
We test the evaluation functional along holomorphic disks of points in the affine coordinate neighborhood, allowing also their projections to the base to be constant. For either of the two kinds of functionals $L_s$, the above reduction to the Stein case over a parameter disk leaves the norm unchanged: even after taking a covering, the points omitted on each fiber are still discrete, and by the Laurent expansion they are removable for $L^2$ forms.

By the Cauchy estimates, $B(s)=\|L_s\|$ is locally bounded. To prove upper semicontinuity, choose extremal elements in the unit ball along a sequence realizing the upper limit.
By means of product coordinate boxes and the submean inequality, we obtain by the diagonal process a normally convergent limit on the limiting fiber, which preserves the coordinate transformation law, evaluations and circle integrals. By integrating over the union of finitely many pairwise disjoint compact pieces in these coordinate boxes, we see that the norm of this limit is at most one.
This argument also applies to a marked point moving in the whole coordinate neighborhood.

When $B(a)>0$, take a unit extremal element satisfying $L_a\alpha=B(a)$, and repeat the above reduction to the Stein case over a smaller disk $D(a,2r)$.
The $n$-fold fiber product over it is a closed complex submanifold of the Cartesian power of this Stein space, cut out by the inverse image of the diagonal in the product of the bases under the product submersion, hence is also Stein, and the codimension of its central fiber is still one. Use the above estimate to extend $\alpha^{\boxtimes n}$ to $A$ (taking zero on the connected components disjoint from this fiber), so that uniformly in $n$ we have $\int_{D(a,2r)}\|A_s\|^2\,dA_s\le C_0r^2$.

Use the evaluation formula or the contour integral formula in all the $n$ variables to define $b_n(s)$ on the whole disk. Since the evaluation points and the circles of integration stay in the affine part, $b_n$ is holomorphic even at the parameters where $\|A_s\|$ is infinite, and satisfies $b_n(a)=B(a)^n$. For almost every $s$, this norm is finite.
Apply $L_s$ in a single variable to square integrable slices, and then integrate the square of the resulting estimate in the remaining variables; repeating this Fubini argument gives $|b_n(s)|\le B(s)^n\|A_s\|$ almost everywhere. From this, together with the local upper bound, the integrability of $\log|b_n|$ and $\log t\le t^2$, we see that $\log B$ is integrable on $D(a,r)$. Denoting by $d\mu$ the normalized area measure on this disk, we have
\[
 n\log B(a)\le\int\log|b_n|\,d\mu
       \le n\int\log B\,d\mu+C_0/\pi .
\]
Dividing both sides by $n$ and taking the limit proves the submean inequality; when $B(a)=0$, this inequality holds automatically.

The result follows by the disk criterion.
\end{proof}

\subsection{The case of plane fibers}

\begin{lemma}\label{berg:plane}
Suppose that all the fibers of the whole covering tube $P:\mathcal U\to T$ are biholomorphic to $\C$. After suitably shrinking $T$ near the given marked point, the normalized affine coordinates on the fibers vary holomorphically with the parameter.
\end{lemma}
\begin{proof}
Use in $\mathcal U^a$ a product coordinate chart centered at the section with vertical coordinate $z\in D_1$, and normalize $f_y:\mathcal U_y\simeq\C$ by $f_y(0)=0$ and $f'_y(0)=1$.
After removing the section, as shown at the end of Appendix~\ref{tube:sec}, take fiberwise the classes of paths starting from $z=1/2$, thus obtaining a covering of the punctured total space. In fact, continue a path in each small coordinate box of end points, and prepend to it the various powers of the based circle $|z|=1/2$.
These sheets are pairwise disjoint and exhaust the whole inverse image, since this circle bounds a coordinate disk centered at the removed point and generates the fundamental group of each punctured plane.
By the persistence of compact homotopies, the action of the transition maps on the sheet indices is locally constant.

For $0<\epsilon<1/2$, remove $|z|\le\epsilon$. On each fiber, the inclusion of the exterior of this Jordan disk into the punctured plane induces an isomorphism of fundamental groups, hence the restricted covering is still fiberwise the universal covering, and its fibers are disks. The norm of its evaluation functional multiplied by $\sqrt\pi$ descends to the Poincar\'e density $\rho_\epsilon$ of the exterior in the $z$ coordinate. Hence by Lemma~\ref{berg:jets}, $\log\rho_\epsilon$ is plurisubharmonic on $\epsilon<|z|<1$. Following the argument of Brunella \cite[preprint, \S2.2]{Brun}, compare the removed disk with round disks in the coordinate $w=f_y(z)$: by the Koebe theorem, it contains the disk of radius $\epsilon/4$ and is contained in the disk of radius $4\epsilon$.
Denote the density of the exterior of the disk of radius $r$ by $d_r(w)=1/(2|w|\log(|w|/r))$. On compact subannuli, the Koebe theorem gives an upper bound and a strictly positive lower bound for $|w|$ uniform in $y$.
By monotonicity, when $\epsilon$ is sufficiently small, we have
\[
  |f'_y(z)|d_{\epsilon/4}(w)\le\rho_\epsilon(y,z)
                         \le |f'_y(z)|d_{4\epsilon}(w).
\]
Hence locally uniformly on $0<|z|<1$ we have
\[
 \log(2|z|\log(1/\epsilon)\rho_\epsilon)\longrightarrow
 H=\log|h|,\qquad h=zf'_y/f_y.
\]
By the Koebe theorem, we have uniformly near zero $h=1+O(|z|)$, hence $H$ extends plurisubharmonically to zero and takes the value zero there. Since $H_{z\bar z}=0$, the mixed terms of the positive semidefinite Levi matrix are zero, so that the distribution $2H_z$ is holomorphic. Its holomorphic primitive with respect to $z$ vanishing at zero has real part precisely $H$. In fact, for almost every $y$, the difference of the two is constant in $z$, and by the normalization it is zero, and then by the uniqueness of the plurisubharmonic representative it is zero everywhere.
Hence $h$ is the exponential of this primitive. Integrating $(h-1)/z$ gives $\log(f_y/z)$, so that $f_y$ varies holomorphically with the parameter near the section. Continue along each fiber by a chain of product coordinate boxes, with the center of each succeeding coordinate box lying in the preceding coordinate box.
The Taylor coefficients at each new center are holomorphic in $y$, and by the Koebe estimates obtained using the function value and the derivative there, the series converges normally on compact subsets of the coordinate box.
Thus $(P,f)$ is a bijection onto $T\times\C$ and is locally biholomorphic, where $f|_{\mathcal U_y}=f_y$.
\end{proof}

\subsection{Extension from a single fiber over a disk}

\begin{lemma}\label{berg:extension}
As in \S\ref{pbid:sec}, restrict the whole tube to a transverse disk $\Delta\hookrightarrow T$, where $T$ has been suitably shrunk as needed for the above affine localization. Given $|a|\le1/4$ and $\alpha_a\in A^2(\mathcal U_a)$, there exists on the whole tube over $D_{7/8}$ a holomorphic relative one-form $\alpha$ whose restriction is $\alpha_a$ and which satisfies
\[
             \int_{D_{7/8}}\|\alpha_y\|^2\,dA_y
                   \le C_0\|\alpha_a\|^2.
\]
Here $C_0$ is an absolute constant, and the squared norms on the fibers may be infinite on a set of measure zero.
\end{lemma}
\begin{proof}
Take $r=1$ and apply the hypersurface estimate to $\mathcal U^a_{D_{7/8}}\to D(a,2)$ and the restriction of $\alpha_a$ to the affine part of its fiber. By the above disk argument, this domain is Stein. The exterior product of the resulting relative form with $dy$ is a form of top degree locally square integrable near the omitted analytic set, hence by $L^2$ removability it extends holomorphically across this analytic set. This gives the desired relative form, with its integral unchanged, and by the identity theorem its restriction at $a$ is everywhere equal to $\alpha_a$.
\end{proof}

\section{Rank-one reduction over the complex numbers}\label{rr:app}

\begin{theorem}\label{rr:main}
Let $Z$ be an integral complex projective variety, put $K=\C(Z)$, and let $0\ne T\in\operatorname{Der}_{\C}K$. Then there exists a proper birational morphism $Y\to Z$ such that $Y$ is integral, and $Y$ has a finite open covering consisting of quotients $\operatorname{Spec}(B^G)$, where $B$ is a smooth affine $\C$-domain and $G$ is a finite cyclic group.
Writing $L=\operatorname{Frac}B$, we have
\[
    LT\cap\operatorname{Der}_{\C}B=B\theta
\]
where $\theta$ is a vector field whose linear part at each zero is non-nilpotent. On the left hand side, we use separability to extend $T$ to $L$.
\end{theorem}

The \emph{Resolution} project \cite{RedLean} treats proper varieties of characteristic zero by means of an étale covering consisting of quotients by finite abelian groups (see also \cite[Theorem~7.1]{Red}). When the input variety is smooth, its conclusion requires that the isomorphism locus contain every closed point at which the foliation is already log canonical, while here we only need an isomorphism over some dense open set. For a projective variety $Z$ over $\C$, we follow the method of \cite{RRwork} to construct valuation charts and correct the orders along divisors. By taking roots of local equations of a single $\Q$-Cartier divisor, we obtain in \S\ref{rr:quotients} cyclic quotient charts over some Zariski open covering.

On a local ring $(R,\mathfrak m)$, a derivation $S$ is said to be \emph{elementary} if some value of it is a unit, or if in the case $S(R)\subset\mathfrak m$ it induces a non-nilpotent endomorphism on $\mathfrak m/\mathfrak m^2$. In the latter case, the derivation on the residue field is zero, hence the endomorphism is linear, and at a smooth closed point it is dual to the linear part. Indeed, $S$ preserves $\mathfrak m^2$ by the Leibniz rule, so the $n$-th power of the induced endomorphism sends $[f]$ to $[S^n f]$. Thus non-nilpotence amounts to the existence, for each $n\ge1$, of $f\in\mathfrak m$ with $S^n f\notin\mathfrak m^2$. This is the \texttt{LogCanonicalAt} criterion of \cite{RedLean} at a zero, since localization at a maximal ideal does not change its cotangent space and the test for $n=1$ implies the one for $n=0$. By the quotient rule, a derivation of $B$ extends uniquely to $L$, so \texttt{GeneratesSaturation} is exactly the equality of modules in Theorem~\ref{rr:main}. The proof below is independent of the Lean formalization.

\paragraph{Local assertion.}
A model of a field is an integral variety with this field as its function field, and a local model is the local ring of such a variety at some point. All valuations are trivial on $\C$.

\begin{prop}[Local reduction]\label{rr:local}
Every valuation ring of $K$ dominates a normal local model $O$ of $K$ with the following property. There exist a finite abelian extension $E/K$, an element $g\in E^\times$ (satisfying $g^m\in K$ for some $m>0$), and a localization $B$ of the integral closure of $O$ in $E$ at some maximal ideal, such that $B$ is regular and $T/g$ is a regular elementary derivation on $B$.
\end{prop}

In \S\S\ref{rr:ordsec}--\ref{rr:quotients} we shall deduce the above theorem from Proposition~\ref{rr:local}. The difficulty is that blowing up may even cause a nowhere vanishing vector field to have poles, as shown by $\partial_x(y/x)=-(y/x)/x$. To prove the proposition, we construct coordinates for a single real valuation in \S\S\ref{rr:realsetup}--\ref{rr:dense}, and then in \S\S\ref{rr:rank}--\ref{rr:descent} we treat the residue fields appearing successively and descend the charts obtained.

\subsection{Orders of vector fields along divisors}\label{rr:ordsec}

For a divisorial valuation $v$ and a nonzero rational vector field $D$, write
\[
       p_v(D)=\inf_{f\ne0}\big(v(Df)-v(f)\big),\qquad
       v(0)=+\infty .
\]
Here, a divisorial valuation means a positive multiple of the order at some prime divisor on a normal model. For any element $b$ of positive valuation and any lifts $z_j$ of a transcendence basis of the residue field, we have
\begin{equation}\label{rr:dvr}
       p_v(D)=\min\{v(Db/b),\,v(Dz_j)\ (\text{all }j)\}.
\end{equation}
For a uniformizing parameter $t$, this formula follows by using the decomposition $f=t^a u$ (where $u$ is a unit), since $dt,dz_j$ form a basis of the module of differentials of this essentially smooth valuation ring. If each $v(Dz_j)$ is greater than the minimum obtained for $t$, then $v(Dt)$ is also greater than this minimum, so that the valuations of the derivatives of all units are also greater than this minimum. Thus for $b=t^e u$, $e>0$, the term $eDt/t$ in $Db/b$ still attains this minimum.

In a finite field extension, it follows from discreteness and the transcendence degree of the residue field that an extension $w$ restricting to $v$ is still a divisorial valuation, and conversely. Taking the same $b,z_j$, we obtain
\begin{equation}\label{rr:extension}
                 p_w(D/g)=p_v(D)-w(g).
\end{equation}

\begin{lemma}\label{rr:test}
If $S$ is elementary on a regular local model $R$, then for every divisorial valuation $v$ centered at its closed point, we have $p_v(S)\le0$. Conversely, at a closed point of a smooth variety, this family of inequalities implies that the regular derivation $S$ is elementary.
\end{lemma}
\begin{proof}
If some value of $S$ is a unit, the conclusion follows at once. Otherwise, choose parameters, and complete the differentials of the parameters to a basis by differentials of lifts from the residue field, and take the dual local partial derivations $\partial_i$. For any $f\in\mathfrak m\setminus\mathfrak m^2$, some $\partial_i f$ must be a unit, hence
\[
                   v(f)\le\max_i\{-p_v(\partial_i)\}.
\]
If $p_v(S)>0$, then all sufficiently high iterates of $S$ map $\mathfrak m$ into $\mathfrak m^2$.

Conversely, at a nilpotent zero, lift the Jordan chains in the cotangent space to parameters $x_i$. Let the dimension be $d$, and along each chain assign successively the weights $a_i=d+1,d+2,\ldots$ in the direction of the cotangent action. All weights are at most $2d$, while the weights of quadratic terms are at least $2d+2$. Therefore $S$ raises the weighted order on formal series by at least one, and by the quotient rule the same holds on the function field. This order gives a divisorial valuation. In fact, the corresponding graded ring is a polynomial ring, hence the residue classes of $q_j=x_j^{a_1}/x_1^{a_j}$ ($j>1$) are algebraically independent. Therefore this valuation is an extension of $a_1$ times the $x_1$-adic order on $\C(q)(x_1)$. In the finite normalization of $\C[q,x_1]$, its center over $(x_1)$ has height one, and the resulting discrete valuation ring is just the valuation ring of this valuation. This contradicts $p_v(S)\le0$.
\end{proof}

\subsection{Correction of orders on blowups}\label{rr:corrsec}

On some normal model, fix a smooth dense open set $U$ on which $T$ is regular. If a $\Q$-Cartier divisor $\Delta$ is supported outside $U$ and on some open set satisfies
\begin{equation}\label{rr:bound}
 \begin{aligned}
  p_v(T)&\le v(\Delta) &&\text{for all divisorial $v$ centered there},\\
  p_P(T)&=\ord_P\Delta &&\text{for all prime divisors $P$ there outside $U$}.
 \end{aligned}
\end{equation}
then we call it a \emph{bound} on this open set. Here $p_P$ uses the normalized order at $P$, and if $G$ is a local rational equation of $m\Delta$, then $v(\Delta)=v(G)/m$. The second condition determines this Weil divisor. Take $g^m=G$ and set $S=T/g$. By finiteness, the order $w$ at any codimension-one point of the normalization in $K(g)$ over the boundary restricts to $e\ord_P$ for some prime divisor $P$ outside $U$ and ramification index $e\ge1$. By \eqref{rr:extension} and the equality in \eqref{rr:bound},
\[
          p_w(S)=e\bigl(p_P(T)-\ord_P\Delta\bigr)=0 .
\]
Thus $S$ preserves the local ring at that point. Over $U$ the covering is étale and $g$ is a unit. Normality now extends $S$ across the remaining set of codimension at least two.

\begin{lemma}[Correction]\label{rr:correct}
Let $P\to M$ be the normalized blowup of an ideal $J$ on a normal model, where $V(J)=M\setminus U$. Consider an open set of $M$, and assume that on it $G\in K^\times$ is a unit on $U$, $g^m=G$, $S=T/g$ is regular on the normalization in $K(g)$, and for all divisorial valuations $v$ centered in this open set, we have
\[
                 p_v(T)\le v(G)/m .
\]
Then locally on the corresponding part of $P$ there exists a normalized blowup unchanged over $U$, on which there is a bound $\Delta$ and $-\Delta$ is relatively ample.
\end{lemma}

\begin{proof}
On an affine open set, denote by $C$ the integral closure of its coordinate ring in $K(g)$, and take a set of generators $a$ of $J$. The ideals in $C$ generated by $S^i a$ ($0\le i\le j$) stabilize at some $j=d\ge1$. Choose $N$ such that it is divisible by $mj$ for all $1\le j\le d$. On the chart of $P$ on which $J$ is generated by $b$ among this set of generators, put
\begin{equation}\label{rr:jets}
 H=\left(1,\left(\frac{S^j a}{b}\right)^{N/j}
                 \!:\ 1\le j\le d,\ a\text{ in the list}\right).
\end{equation}
This is a fractional ideal on the base, since differentiating $g^m=G$ gives $S^j a\in g^{-j}K$. By normality, the numerators after taking powers are regular on the base, hence $b^NH$ is an ideal, and is the unit ideal on $U$. On the normalized blowup $\pi:Q\to P$ of this ideal over this chart, put
\[
       \Delta=\tfrac1m\Div(G)+\tfrac1N\Div(H\OO_Q),
\]
where we take the divisor corresponding to a local generator. Then $\Delta$ is supported on the boundary, and $\OO_Q(-N\Delta)$ is relatively ample, since up to a principal factor, it is just the pullback of the tautological line bundle under the finite normalization.
For any divisorial valuation $v$ centered on $Q$, extend it to a valuation $w$ on $K(g)$, and put $\lambda=p_w(S)=p_v(T)-v(G)/m\le0$.
Since $w(S^j a)\ge v(b)+j\lambda$, we have $v(H)/N\ge\lambda$, thus proving the upper bound inequality.

For a boundary prime divisor with order $v$, still choose $w$ as above, and put $\beta=v(H)/N\le0$ and $q_j(a)=S^j a/b$. By construction, for $0\le j\le d$ we have $w(q_j(a))\ge j\beta$, and combining this with stabilization and $w(C)\ge0$, this inequality also holds for $j=d+1$. Thus
\[
       S q_j(a)=q_{j+1}(a)-q_j(a)q_1(b)
       \quad\Longrightarrow\quad w(Sq_j(a))\ge(j+1)\beta
                                     \quad(0\le j\le d).
\]
For $F=q_j(a)^{N/j}$, by the product rule we obtain
$w(SF)\ge(N/j-1)j\beta+(j+1)\beta=(N+1)\beta$,
which also holds for $F=1$. Choose a generator $F_0$ attaining $v(H)$,
then by the quotient rule we have $w(S(F/F_0))\ge\beta$.

Since $S$ preserves $C$, the valuations of the derivatives of functions on the base are also at least $\beta$. The residue classes of these functions together with the residue classes of $q_0(a)$ and $F/F_0$ contain a transcendence basis. In fact, since the intermediate normalizations are all finite, the resulting chart is finite over the ring generated by these functions, and $w$ only introduces a finite residue field extension. Since $v(b)>0$ and $Sb/b=q_1(b)$, by \eqref{rr:dvr} we obtain $\lambda\ge\beta$, thus proving the equality.

\end{proof}

\subsection{Gluing of corrections}\label{rr:protect}

\begin{lemma}\label{rr:extend}
Over a fixed normal model $P$ containing $U$, there exists at most one proper normal birational model $\pi:Q\to P$ unchanged over $U$, on which there is a bound $\Delta$ and $-\Delta$ is relatively ample.
\end{lemma}
\begin{proof}
Take $m>0$ to clear the denominators, then the sections of $\pi_*\OO_Q(-m\Delta)$ over $W\subset P$ consist of rational functions $f$ satisfying the following conditions. They are regular on $W\cap U$, and satisfy $v(f)\ge m p_v(T)$ for all divisorial valuations $v$ centered in $W\setminus U$. In fact, by properness every center can be lifted, and at the lifted center we have $v(f)\ge m v(\Delta)\ge m p_v(T)$. Conversely, by normality it suffices to test on prime divisors, and by \eqref{rr:bound}, the corresponding orders on the boundary are equal. Therefore, after taking a common multiple, the relative section algebras agree with each other. By ampleness and properness, taking the relative Proj of these algebras recovers the corresponding models \cite[Tag 0C6J]{RRProj}. Uniqueness follows from separatedness, and further by \eqref{rr:bound} the corresponding bounds agree.
\end{proof}

\begin{prop}\label{rr:global}
Assume that Proposition~\ref{rr:local} holds, then on some normal projective model over $Z$ there exists a bound with respect to some dense open set $U$ as described above.
\end{prop}
\begin{proof}
Realize $O$ in Proposition~\ref{rr:local} on a normal affine model $M$. After shrinking $M$ about the chosen point, its normalization in $E$ is a smooth complex variety on which $S=T/g$ is regular and elementary. In fact, on the smooth locus where $S$ is regular, the set of points not satisfying the elementarity condition is closed, characterized by the vanishing of the coefficients and the nilpotence of the Jacobian matrix. At a nonclosed zero, the cotangent space contains $\mathfrak m/\mathfrak m^2$, with quotient the space of differentials of the residue field, and the action on this quotient is zero, hence this criterion agrees with the local criterion. By conjugacy \cite[Lemma~15.112.10(1)]{RRGal}, the whole fiber satisfies the required conditions, since the conjugates of $S$ differ only by factors which are roots of unity. Use finiteness to shrink the base further. By taking intersections, regularity descends to the normalization in $K(g)$, and then applying Lemma~\ref{rr:test} on the smooth covering and combining with \eqref{rr:extension} gives $p_v(T)\le v(g^m)/m$.

Finitely many such affine varieties $M_i=\operatorname{Spec}D_i$ suffice for every valuation to have a center on some one of them. In fact, by the axioms of valuation rings, the valuation rings containing $\C$ form a closed subspace of $\{0,1\}^K$, while by finite generation, containing $D_i$ is an open condition.

Using projective closures, take the normalization of the closure of the common graph in $Z\times\prod_i\overline M_i$, and denote it by $P$. For any point of $P$, take a valuation ring dominating its local ring \cite{ValExt}. This ring contains some $D_i$, hence by separatedness, its center on $\overline M_i$ lies in $M_i$, so that the inverse images of the $M_i$ cover $P$. Each such inverse image is the blowup of some ideal $J_i$ on $M_i$. In fact, take a projective embedding of it over $M_i$, and clear the denominators in the homogeneous coordinates of the generic point, then the closure of the graph is just the blowup of the ideal generated by these coordinates.

Choose $0\ne d_i\in D_i$ such that $D_i[1/d_i]$ contains all $D_j$, and on it $J_i$ is the unit ideal, $g_i^{m_i}$ is a unit, the base is smooth and $T$ is regular. Further inverting all $d_j$, we obtain on each chart the same ring, generated by all $D_j,1/d_j$. Clearing powers of $d_i$, we see that the spectrum $U$ of this ring is a principal open set in each $M_i$, and by separatedness, it lifts isomorphically to the same open set of $P$. Multiply $J_i$ by a principal ideal defining $M_i\setminus U$, then its blowup remains unchanged.

Apply Lemma~\ref{rr:correct} locally over each $M_i$. By Lemma~\ref{rr:extend}, the corrections agree canonically on the overlaps, hence glue to a proper model with a bound $\Delta$. Clearing denominators on a finite covering, we obtain a relatively ample Cartier multiple of $-\Delta$. Since $P$ is projective, the resulting model is also projective.
\end{proof}

\subsection{From bounds on orders to ordinary tangent lines}\label{rr:quotients}

\begin{proof}[Deduction of Theorem~\ref{rr:main} from Proposition~\ref{rr:local}]
Fix $m>0$ such that $m\Delta$ is a Cartier divisor on the model of Proposition~\ref{rr:global}. On an affine open set where the equation of $m\Delta$ is $f$, take the normalization in $K[g]/(g^m-f)$, and keep all irreducible components. On each component, by the height one criterion after \eqref{rr:bound}, $S=T/g$ is regular. For each divisorial valuation $w$ centered on it, put $v=w|_K$, then by \eqref{rr:extension} we obtain
\[
             p_w(S)=p_v(T)-v(\Delta)\le0 .
\]

Take resolutions of singularities of these coverings functorial with respect to regular morphisms \cite[Theorem~1.2.1]{RRTem}, whereby the $\mu_m$-action is lifted. To lift $S$ on a component with ring $A$, consider the regular map $A\to A[[t]]$ obtained by polynomial extension and completion \cite[Tag 0AH2]{RRrings}. By \cite[Theorem~2.1.6]{RRTem}, the target ring is quasi-excellent. By functoriality, the resolution over $A[[t]]$ can be identified with the resolution obtained by base change, and the automorphism $\exp(tS)$ fixing $t$ lifts. Modulo $t$, this lifting is the identity on the dense open set over the regular locus, hence is the identity everywhere. Thus modulo $t^2$, its action on the constant first order thickening is $f\mapsto f+t\widetilde S f$. By multiplicativity we obtain a regular derivation $\widetilde S$, which agrees with $S$ on the function field. By Lemma~\ref{rr:test}, this lifting is elementary at every closed point.

Take the quotient by $\mu_m$. By quasi-projectivity, each orbit in the resolution has an affine neighborhood, and intersecting its translates makes it invariant. Since invariant open sets are saturated, the affine quotients can be glued, and the resulting quotient is proper over the base affine variety. Universal closedness follows since the resolution is proper over the base and the finite surjection onto the quotient remains surjective after any base change. The set-theoretic inverse image of the diagonal under the product of the quotient maps is the union of the graphs of the group elements. Since this product is finite and surjective, the diagonal has closed image. The closed immersion property can then be checked on affine neighborhoods along the diagonal.

For two equations $f,f'$, the unit $f'/f$ has an $m$-th root $u$ étale locally. Then $g'=ug$ gives an isomorphism between the two full coverings, and since normalization, resolution and taking invariants of finite groups all commute with étale base change, this also gives an isomorphism between the quotients after resolution. The action arising from changing $u$ comes from $\mu_m$, hence has no effect on the quotient. Therefore these isomorphisms descend, and satisfy the cocycle condition by multiplication of roots. In this way we obtain a proper model $Y$, which is unchanged over $U$ where the covering is étale.

The group permutes the irreducible components transitively, hence each such quotient is the quotient of a single component by its cyclic stabilizer $G$, so that $Y$ is integral. The function field of this component is $L$, and $L^G=K$. On its smooth resolution, the saturated line sheaf is invertible. In fact, clearing denominators and removing common factors in a frame of the tangent bundle, we see by unique factorization \cite[Tag 0AG0]{RRrings} that for any regular multiple of this primitive vector field $\theta$, the multiplier is regular. At a zero of $\theta$ write $S=c\theta$, then at this point we have $dS=c\,d\theta$, hence elementarity forces $c\ne0$ and $d\theta$ to be non-nilpotent.

This line sheaf is stable under the action of $G$, and is free over the semilocal ring of each orbit. In an invariant affine neighborhood, extend a generator to a principal open set containing the orbit, and then intersect the translates of this open set, thus obtaining an invariant smooth affine variety $\operatorname{Spec}B$, on which the line sheaf is generated by a single generator $\theta$. The local multipliers agree in $L$, hence $LT\cap\operatorname{Der}_{\C}B=B\theta$. By quasi-compactness, these open quotients $\operatorname{Spec}(B^G)$ give a finite covering.
\end{proof}

\subsection{The problem over a field with a real-valued valuation}\label{rr:realsetup}

We now prove Proposition~\ref{rr:local}. When the rank of the valuation increases by one, we need to change coordinates in the residue field of the original center, and then rescale the original parameters. We first deal with the computation in the residue field. The reason for describing the coordinates rather precisely is that a coordinate chart over an algebraic extension may not descend to a birational model.

\begin{lemma}\label{rr:complete}
Over a complete non-Archimedean field, all norms on a finite dimensional vector space are equivalent. If the value group is divisible and the residue field is an algebraically closed field of characteristic zero, then the field is algebraically closed.
\end{lemma}
\begin{proof}
We prove the equivalence of norms by induction on the dimension. The subspace spanned by the basis vectors other than the last one is complete, hence the distance of the last basis vector to this subspace is positive. Thus we can control its coefficient by the norm, and further control all the other coefficients.

In a finite extension, since elements whose valuations belong to distinct cosets are linearly independent, and elements whose residue classes are linearly independent are also linearly independent, we see that the index of the original value group in the extended value group is finite, and the residue field extension is finite. Hence under the additional assumptions, both invariants remain unchanged. Applying the equivalence of norms to the successive powers, we see that conjugates have the same absolute value. In a proper finite extension take any nonzero element $x$ of trace zero. By matching the valuation and the residue class, we obtain an element $a$ in the ground field such that $|x-a|<|a|$. All the conjugates satisfy this inequality; since the norm of a nonzero integer is one, their average also satisfies this inequality, which contradicts the vanishing of the trace.
\end{proof}

Let $L$ be a finitely generated extension of $k=\C$, equipped with a nontrivial real-valued valuation $v$, and take $|f|=\exp(-v(f))$. Fix an algebraic closure $A$ equipped with an extension of the valuation, and put $\Omega=\widehat A$, $\Gamma=\Q v(L^\times)\subset\mathbb R$. Choose $x_i\in L$ such that their valuations are positive and form a rational basis of $\Gamma$; then choose units $t_i\in L$ as lifts of a transcendence basis of the residue field over $k$. Considering the terms of least valuation, we see that these two sequences of elements together are algebraically independent, hence both are finite sequences. Using compatible roots, denote by $x^\alpha$ a multiplicative system of Laurent monomials formed by rational powers of the $x_i$ and of valuation $\alpha\in\Gamma$. Denote by $C$ and $P_0$ the algebraic closures of $k(t)$ and $k(t,x)$ in $A$, respectively.

By reduction we can identify the residue field of $\Omega$ with $C$, and its value group is $\Gamma$. In fact, the residue classes added by an algebraic extension are all algebraic, the valuations added are all torsion modulo the original value group, and completion does not change the leading terms. Thus each $f\ne0$ in $\Omega$ differs from a unique $c x^{v(f)}$ ($c\in C^\times$) only by an error term of higher valuation. It follows that any closed subfield of $\Omega$ containing these monomials and $C$ is algebraically closed. In particular, the closure of any such intermediate field contains its algebraic closure in $A$.

\paragraph{Coordinates.}
We successively supplement $x,t$ by several sequences of elements in $L$ to form a transcendence basis of $L/k$, and call each sequence a block. At each stage, the \emph{rational coordinate field} is generated over $k$ by $t,x$ and the original elements (before taking roots or changing coordinates) in the blocks up to this stage. For an element $z_j$ in a block, choose a center $c_j$ algebraic over the rational coordinate field of the preceding stage, and put
\begin{equation}\label{rr:coords}
         u_j=x^{-\rho_j}(z_j-c_j),\qquad
         \rho_j\in\Gamma,\qquad v(z_j-c_j)>\rho_j .
\end{equation}
Finally choose a positive rational basis $\xi_1,\ldots,\xi_r$ of $\Gamma$, put $X_i=x^{\xi_i}$, and use
\[
           R_0=\big(\kappa[X,u]_{(X,u)}\big)^h,
               \qquad k(t)\subset\kappa\subset C,\quad
               [\kappa:k(t)]<\infty .
\]
Here the superscript denotes Henselization \cite[Tag 0BSK]{RRrings}. The monomial transformation and the successive translations and scalings all preserve algebraic independence. The valuation ring of $A$ is Henselian, since by integral closedness and algebraic closedness, every monic polynomial over this ring splits in it. Thus the inclusion of the polynomial local ring extends to a local homomorphism on $R_0$. This map is injective: after inverting the nonzero elements of the polynomial ring in the regular local domain $R_0$, we obtain a domain algebraic over a field, hence itself a field. Thus the maximal ideal consists precisely of the elements of positive valuation.

In the following, by placing $f\in A^\times$ in the coordinate chart we mean writing it as $f=x^{v(f)}$ times a unit of $R_0$, where the coordinates of the exponent in the basis $\xi$ are all integers, and when $v(f)\ge0$ the monomial is an ordinary monomial. We can require that the coordinates of any given finite sequence of exponents in $\Gamma$ in this basis be all integers, and that all the coordinates of any specified positive exponents among them be strictly positive. In fact, identify this rational vector space with $\Q^r$; in the real hyperplane on which the valuation functional takes the value one, take a simplex with vertices on rational rays such that the given finitely many normalized positive vectors lie in its interior (by density this can always be done), and then divide all the basis vectors of the resulting rational basis by a common integer.

For $f$ already placed in the coordinate chart and $a\in\Gamma$, if $v(f)=a$, then $x^{-a}f$ is a unit; if $v(f)>a$, then it lies in $\mathfrak m_{R_0}^2$ as long as we include $(v(f)-a)/2$ among the positive exponents. Before fixing $\xi$, we can impose any finite number of such comparison conditions.

In this coordinate chart and its enlargement in \S\ref{rr:rank}, a $k$-derivation on the fraction field of $R_*=(\kappa[Z]_{(Z)})^h$ necessarily preserves $R_*$ as long as its values on $t,Z$ lie in this local ring. In fact, by the quotient rule it then maps $k(t)$ into $R_*$; since the derivative of a separable minimal polynomial takes a unit value at the corresponding root, the same conclusion holds for $\kappa$. On each local \'etale neighborhood defining the Henselization, the invertible Jacobian matrix determines the values of all the other derivatives in $R_*$, and by separability these values agree with the given derivation.

\begin{lemma}[Coordinate chart for a real-valued valuation]\label{rr:real}
For a nonzero $k$-derivation $D$ of $L$, we can choose the above coordinates and $\gamma\in\Gamma$ such that $x^{-\gamma}D$ is regular and elementary on $R_0$ and satisfies $x^{-\gamma}D X_i/X_i\in R_0$. At the same time, the chosen coordinate chart can also satisfy the following conditions:
\begin{enumerate}
\item After fixing the transcendence basis and the blocks, we can place any finite sequence of elements of $A^\times$ in the coordinate chart, in particular, we can place in it a set of generators of $L$ over the rational coordinate field.
\item All the conjugates of $c_j$ over the rational coordinate field of the preceding stage belong to $\operatorname{Frac}R_0$. The difference of any two such conjugates, if nonzero, is a Laurent monomial in $X$ times a unit, and after division by $x^{\rho_j}$, the resulting element or its inverse belongs to $R_0$.
\item After fixing the centers, the scales and $\gamma$, we can still impose the above finite number of conditions on the exponents, which may involve all the exponents used in the construction.
\end{enumerate}
For $D=0$, only the assertions concerning the coordinates hold.
\end{lemma}

The next four subsections will prove this lemma. We first construct the blocks in increasing order of the fields; for bounded $D$, we have to deal with the case where the norm is never attained. Then we choose the centers and the scales in the reverse order, so that when making the computation for a certain block, we can still specify the elements to be placed in the coordinate chart in the preceding fields. Lemma~\ref{rr:placing} is used to deal with cancellation in sums, and the coefficients of these sums are determined only in this reverse process. Finally we choose the monomial basis $\xi$.

\subsection{Distance to intermediate fields and choice of centers}\label{rr:distance}

For an algebraically closed field satisfying $P_0\subset P\subset A$, put
\[
 R_P(f)=\inf_{a\in P}|f-a|,\qquad
 \beta_P(f)=-\log R_P(f)=\sup_{a\in P}v(f-a).
\]
Then $\beta_P(f)=+\infty$ holds precisely on $\widehat P$ (namely the closure of $P$ in $\Omega$). By matching the leading term of the difference, we see that a finite supremum can never be attained. Starting from $P_0$, we successively adjoin elements of $L$ at positive distance from the current field, taking the algebraic closure in $A$ after each step, until $P$ is dense in $\Omega$. By the preceding observation on complete fields, as long as $P$ is not yet dense, such an element must exist, and each step increases the transcendence degree. The remaining elements $d_1,\ldots,d_n$ of a transcendence basis will form the last block, and they can be approximated arbitrarily closely in the final $P$. Besides, we also need to adjoin several elements at positive distance at one time.

\paragraph{Distance estimates.}
For a bounded derivation $H$ defined on a subfield and taking values in $\Omega$, define its order to be $\inf_{f\ne0}(v(Hf)-v(f))$, namely the negative logarithm of its operator norm; the order of the zero derivation is $+\infty$. A bounded derivation on $P$ can be extended to $\Omega$ with arbitrarily small loss of order. In fact, when adjoining an element $z$ at positive distance, take $c\in P$ satisfying $v(z-c)>\beta_P(z)-\epsilon$, and put $Hz=Hc$. Then for $a\in P$, we have
\[
           |H(z-a)|\le\|H|_P\|\,|c-a|
                   \le e^\epsilon\|H|_P\|\,|z-a|.
\]
It suffices to factor rational functions into products of linear factors and apply the product rule. By the preceding observation, extension by continuity gives an extension to the algebraic closure of $P(z)$, and finitely many steps suffice.

If $z_j\in L$ have finite $\beta_j=\beta_P(z_j)$ and satisfy
\begin{equation}\label{rr:orth}
 \beta_P\Big(\sum a_jz_j\Big)=\min_j\{v(a_j)+\beta_j\}
                                      \qquad(a_j\in P).
\end{equation}
then we group them into one block. Even for $z_j\in A$, this condition still implies that they are algebraically independent over $P$, and for $0\ne F\in P[Z]$ and $|I|>0$, we have
\begin{equation}\label{rr:poly}
         v((\partial^I F)(z))+I\cdot\beta>v(F(z)).
\end{equation}
We use induction on the degree, the constant case being obvious.
For nonconstant $F$, put $b_j=(\partial_j F)(z)$ and $h=\min_j(v(b_j)+\beta_j)$, the latter being finite by the induction hypothesis. Applying the induction hypothesis to the first derivatives, we see that all the terms of order at least two on the left hand side of \eqref{rr:poly} are greater than $h$. If $v(F(z))\ge h$, replace $F(z)$ and the $b_j$ by their leading terms $b,a_j$ in $P_0$, respectively (still taking zero for zero). For $c_j\in P$ with $v(c_j-z_j)$ sufficiently close to $\beta_j$, the Taylor expansion gives
\[
          v\Big(F(c)-b-\sum a_j(c_j-z_j)\Big)>h,
\]
which contradicts \eqref{rr:orth}, since $F(c)-b-\sum a_jc_j\in P$ and $\min_j(v(a_j)+\beta_j)=h$. Thus $v(F(z))<h$, and both assertions are proved.

By \eqref{rr:poly} and the quotient rule, the order of the coordinate partial derivation $\partial_j$ on $P(z)$ is $-\beta_j$; testing on $z_j-a$ ($a\in P$) shows that this bound is sharp. By density, the conclusion still holds on $P(z)^{\rm alg}$. Thus even if we first adjoin the other elements and then take the algebraic closure, $\beta_j$ remains unchanged, since $\partial_j$ vanishes on this field. In all the subsequent blocks of finite distance, each coordinate partial derivation remains bounded as long as we keep the derivatives of the new coordinates zero. For the initial partial derivations on $P_0$, by separability differentiation with respect to $t$ preserves the coefficient field $C$, while $x_i\partial_{x_i}$ acts diagonally on the monomials; it suffices to use the distinctness of the valuations of these monomials and the density of $C(x^\Gamma)$. When adjoining a $z$ and keeping its derivative zero, the loss of order on $z-a$ is bounded, since $v(a)\ge\min(v(z),v(z-a))$ and $v(z-a)\le\beta_P(z)$; again it suffices to use factorization.

\paragraph{Finite sequences.}
For any tower formed by blocks satisfying \eqref{rr:orth} until a dense field $P$ is obtained and followed by the $d_j$, we proceed in the reverse order. Each time we choose the centers and the scales, we may add finitely many requirements in the field of the preceding stage; all the conditions on the exponents are collected together for use in the final choice of $X$.

In each block, we first reduce the requirements on algebraic elements to requirements on rational functions over the algebraically closed field of the preceding stage. Divide by the leading monomial so that $v(f)=0$, and let $F$ be the separable minimal polynomial of $f$. By Lemma~\ref{rr:complete}, the completion of the rational function field is algebraically closed, hence for sufficiently large $s\in\Gamma$, we can choose a rational function $a$ such that $v(f-a)>s$. Since $F'(f)\ne0$, the polynomial
\[
                   \frac{F(a+x^s W)}{x^s F'(a)}
\]
has linear coefficient one, and all the other nonzero coefficients have positive valuation. Place $a$ and the nonzero coefficients in the coordinate chart, and require $s$ to be positive. This polynomial reduces to $W$, hence by uniqueness of the root in the valuation ring of $A$, its Hensel root in $\mathfrak m_{R_0}$ is precisely $(f-a)/x^s$, so that $f$ is a unit. At the bottom stage, apply the same argument to $C(x^\Gamma)$, and it suffices to factor out the unique term of least valuation in a finite sum; only finitely many elements of $C$ are needed to construct $\kappa$.

For the requirements on rational functions in a block of finite distance, consider their numerators and denominators separately. Choose $\rho_j\in\Gamma$ sufficiently close to $\beta_j$ from below so that for the given finite sequence, \eqref{rr:poly} still holds with $\rho$, and then choose $c_j\in P$ according to \eqref{rr:coords}. Taylor expansion at $z$ gives $v(F(c))=v(F(z))$, and for $|I|>0$ we have $v((\partial^IF)(c))+I\cdot\rho>v(F(c))$. Thus after including the requirements on the coefficients in $P$ and the conditions on the exponents, the constant term of $F(c+x^\rho u)$ divides all the other terms, and the valuations of the quotients are all strictly positive. For the last block, if the scales are taken to be $M+$ fixed offsets with $M\in\Gamma$ sufficiently large, the same conclusion follows from the convergence $c\to d$ and the boundedness of the Taylor coefficients of the polynomials. In both cases, we can further adjust the choices by making the scales closer to their limits.

Finally, include all the nonzero conjugates of each $c_j$ and all the nonzero differences between the conjugates in the list of the preceding stage. Whenever the valuation of such a nonzero difference differs from $\rho_j$, impose the positivity condition on the absolute value of the difference of the two. This proves the comparison assertion in Lemma~\ref{rr:real}(2). The above steps prove the assertions concerning the coordinates when $D=0$; for a vector field $D\ne0$, we still need to make regularity and the first order condition hold simultaneously on the same coordinate chart.

\subsection{Choice of blocks for a bounded vector field}\label{rr:blocks}

Extend $D$ algebraically to $A$. For the moment assume that it is bounded there, hence extends continuously to $\Omega$. Write
\[
 \phi=\ord D,\qquad
 b=\ord(D|_{P_0})=\min_{i,j}\{v(Dx_i/x_i),\,v(Dt_j)\}.
\]
The last minimum is taken over the two sequences of indices separately, with missing terms omitted. By the preceding computation on monomials, the equality holds on $C(x^\Gamma)$, and then follows by density. In particular, $\phi\le b$. When $\phi<b$ and there is no logarithmic derivative of valuation $\phi$, we still need an estimate.

\begin{lemma}\label{rr:decay}
Let $\delta$ be a derivation on $\Omega$ of norm at most one and vanishing on $P_0$. Suppose that $P$ is obtained from $P_0$ by adjoining one element at a time and taking the algebraic closure in $A$, and that the derivative of each new element lies in the field of the preceding stage. Then for each $\lambda\in C^\times$, $\delta-\lambda$ preserves the distance to $P$.
\end{lemma}
\begin{proof}
By matching leading terms, we see that $\delta-\lambda$ is an isometry. By $\|\delta^n\|\le1$ and the Leibniz formula, the elements $f$ satisfying $\delta^n f\to0$ form a closed subring (since the norms of the binomial coefficients are one). This subring is a field: after dividing any nonzero element by its leading term in $P_0$, we can take the inverse by a convergent geometric series. It contains $P_0$, hence by \S\ref{rr:realsetup} it is algebraically closed, and thus contains each field successively obtained as well as $\widehat P$. By separability the derivation preserves $P$, and then by continuity it also preserves $\widehat P$. Using the pointwise geometric series expansion of $(1-\delta/\lambda)^{-1}$, we obtain $(\delta-\lambda)\widehat P=\widehat P$, which gives the assertion.
\end{proof}

\paragraph{Initial scale.}
For the blocks of finite distance, choose a provisional exponent
$\gamma_0\in\Gamma$, which may be lowered when treating the last block.
\begin{enumerate}
\item[(i)] If $\phi=b$, let $\theta=\gamma_0=b$, $H=D$.
\item[(ii)] If $\phi<b$, we shall choose $\gamma_0$ arbitrarily close to
$\phi$ from above, and make some derivative under $x^{-\gamma_0}D$ a unit.
\end{enumerate}

In (ii), add one-element blocks one by one, until we meet the first element $w$ such that the order on the enlarged field is
$\phi$. The density attained at the end guarantees the existence of this element.
Denote the preceding field by $P_-$, and let $\beta=\beta_{P_-}(w)$.
For any field $P$ in the tower of fields and $f\in\widehat L$, with elements of $P\cap\widehat L$
we can attain the same precision of approximation as in $P$. In fact, each $c\in P$ is algebraic over
some subfield of $L$, and the algebraic closure of this subfield is $P$. Hence all its conjugates over
$\widehat L$ belong to $P$. By the completeness of $\widehat L$ and Lemma~\ref{rr:complete},
the distances of these conjugates to $f$ are all equal.
Their mean belongs to $P\cap\widehat L$, and since the residue characteristic is zero,
the distance of this mean to $f$ does not exceed the above common distance.
Applying this conclusion to $P_-$ and $w$, choose $c\in P_-\cap\widehat L$.

On the field obtained after adding $w$, let
$D_cw=Dc$, thus extending $D|_{P_-}$ to $D_c$. When $c$ is sufficiently close, the extension estimate gives
$\ord D_c>\phi$. By the ultrametric inequality,
\[
 e^{-\phi}=\|D\|=\|D-D_c\|
     =|D(w-c)|\,\|\partial_w\|=|D(w-c)|\,e^\beta .
\]
Thus $v(D(w-c))=\phi+\beta$, without assuming that either of the two norms is attained.
Since $D(w-c)\in\widehat L$, take $g\in L$ such that
$v(g-D(w-c))>\phi+\beta$. Let
\[
            H=D/g,\qquad \theta=-\beta=\phi-v(g).
\]
In $H-\partial_w=g^{-1}D_c+(D(w-c)/g-1)\partial_w$, the orders of both terms on the right hand side on this field
are strictly greater than $\theta$.
Now fix $g$, and after finishing the change of scale for the blocks above $w$, choose the final center of $w$ and $\gamma_0$.

In both cases, for the present $P$ ($P_0$ in (i) and the field obtained after adding $w$ in (ii)),
we have $\ord H\ge\theta$, $H(L)\subset L$, and there exists a derivation
$V:P\to P$ satisfying
\begin{equation}\label{rr:defect}
                 \ord(H|_P-V)>\theta .
\end{equation}
In (i), in prescribing $Vx_i/x_i$ and $Vt_j$, we keep only the terms of valuation $\theta$ in the corresponding coefficients of $H$, and take zero if there are no such terms. The norm formula for the frame then gives
\eqref{rr:defect}. In (ii), we start with $V=\partial_w$,
and in the process of adding elements successively we keep $V$ satisfying the conditions of Lemma~\ref{rr:decay}.
Initially $V$ is zero on $P_-$, and $Vw=1$.

\begin{lemma}\label{rr:next}
As long as $P$ is not yet dense, we can append a block satisfying
\eqref{rr:orth}, while still keeping \eqref{rr:defect} on the enlarged field.
There exists $\mu>0$ such that for all centers $c_j\in P$ with the valuations of approximation sufficiently close to their respective limiting values,
we have
\begin{equation}\label{rr:lead}
 \beta_P\left(H(z_j-c_j)-\sum_l a_{jl}(z_l-c_l)\right)
                          >\beta_j+\theta+\mu .
\end{equation}
In (i), all nonzero $a_{jl}$ belong to
$C^\times x^{\beta_j+\theta-\beta_l}$, where the indicated exponent belongs to $\Gamma$.
In (ii), we can take a one-element block, and all $a_{jl}=0$.
\end{lemma}
\begin{proof}
By \S\ref{rr:distance}, extend $H|_P-V$ to a derivation $E$ on $\Omega$
of order $\ge\theta+2\eta$, where $\eta>0$ is some constant.
Then $H'=H-E$ preserves $P$, and hence
$\beta_P(H'z)\ge\beta_P(z)+\theta$. For $z\in L$ with $b_z=\beta_P(z)$ finite
and $c\in P$ satisfying $v(z-c)>b_z-\eta$, we have
\[
      H(z-c)=H'z-Vc+E(z-c),\qquad v(E(z-c))>b_z+\theta+\eta .
\]
Thus we may decrease $\mu$ to be less than $\eta$, and turn to seeking \eqref{rr:lead} for $H'$ in the case without centers.
Moreover, modulo $\{\beta_P>b_z+\theta\}$, we can replace $H'z$ by an element of $L$.
In fact, it suffices to take $c\in P\cap\widehat L$ obtained by averaging as above, and then approximate
$H(z-c)\in\widehat L$ by elements of $L$.

In (i), take a maximal block in $L$. If
$\beta_P(H'z_j)=\beta_j+\theta$, then by the replacement property just proved, after appending $H'z_j$,
\eqref{rr:orth} will no longer hold. In some linear combination for which this formula fails, since the original terms satisfy \eqref{rr:orth}, the coefficient of the newly added term is nonzero, and this term attains the minimum.
Normalize this coefficient to one and write the combination as $H'z_j-\sum_l a_l z_l$. Discard the terms with $v(a_l)+\beta_l>\beta_j+\theta$ and replace each remaining coefficient $a_l$ by its leading monomial $a_{jl}$. Putting $a_{jl}=0$ for the discarded terms, we get
\[
  \beta_P\Big(H'z_j-\sum_l a_{jl}z_l\Big)>\beta_j+\theta,
  \qquad v(a_{jl})=\beta_j+\theta-\beta_l\quad(a_{jl}\ne0).
\]
If $\beta_P(H'z_j)>\beta_j+\theta$ to begin with, take all the coefficients to be zero.

In (ii), suppose that there is no $z\in L$ for which $\beta_P(z)$ is finite and the estimate can be strictly improved.
Starting with any $z_0\in L$ with $\beta_P(z_0)$ finite, the above replacement then gives an infinite sequence in $L$ satisfying
\[
 \beta_j=\beta_0+j\theta,\qquad
              \beta_P(H'z_j-z_{j+1})>\beta_{j+1}.
\]
If $\theta\notin\Gamma$, then by divisibility the $\beta_j$ are pairwise distinct modulo
$\Gamma$, and hence by \eqref{rr:orth} we can construct arbitrarily long blocks,
which is impossible since their entries are algebraically independent over $P$ and $A$ has finite transcendence degree over $P$.
Otherwise, $\delta=x^{-\theta}H'$ acts on the following $C$-vector space:
\[
       \{f\in\Omega:\beta_P(f)\ge\beta_0\}/
       \{f\in\Omega:\beta_P(f)>\beta_0\}.
\]
By density, we can represent any finite family of linearly independent classes by elements of $A$.
Dividing all the coefficients by a coefficient of least valuation and then reducing the remaining coefficients to $C$, we see that these representatives satisfy \eqref{rr:orth}.
Thus the dimension of this space does not exceed $\operatorname{trdeg}_P A$.
On $P$, $\delta=x^{-\theta}V$ vanishes on $P_0$ and satisfies the conditions for adding elements successively.
By Lemma~\ref{rr:decay}, for any $\lambda\in C^\times$ we have
$\beta_P((\delta-\lambda)f)=\beta_P(f)$,
so none of these $\lambda$ is an eigenvalue. Since $C$ is algebraically closed,
this action must be nilpotent. However, $\delta$ vanishes on all monomials,
and hence for each $j$, its $j$-th iterate on $[z_0]$ is the nonzero class $[x^{-j\theta}z_j]$.

Finally choose $r_j\in P$ such that
$v(H'z_j-\sum_l a_{jl}z_l-r_j)>\beta_j+\theta$, and let
$Vz_j=\sum_l a_{jl}z_l+r_j$ to extend $V$. In (ii), the right hand side of this formula belongs to $P$.
On $P(z)^{\rm alg}$, the difference $H'-V$ vanishes on $P$ and is equal to the sum of the products of the partial derivations of orders $-\beta_j$ with the corresponding coefficients of valuations $>\beta_j+\theta$.
Adding back $E$ proves \eqref{rr:defect}.
\end{proof}

\subsection{From valuation estimates to divisibility}\label{rr:place}

When treating a given block, the centers of the higher levels have already been chosen.
We cannot append new requirements in the fields of the higher levels whenever cancellation occurs at a lower level.
The following observation enables us to arrange in advance the divisions needed.

\begin{lemma}\label{rr:placing}
Fix a level $P$ in the tower of fields, $f_1,\ldots,f_s\in A$,
$\mu>0$ and a real lower bound $B$. For sums $F=\sum b_l f_l$ satisfying
$b_l\in P$, $a\in\Gamma$ and
$v(b_l)-a\ge B$,
we can make finitely many requirements in $A$ in advance before choosing $b_l$.
For any finite list of tuples of coefficients, the elements to be placed additionally all belong to $P$, and their choice can be made independently of $a$.
Then for any finite list of admissible exponents $a$, we can impose conditions of comparison of exponents such that
\[
  v(F)>a,\quad \beta_P(F)>a+\mu
       \quad\Longrightarrow\quad x^{-a}F\in\mathfrak m_{R_0}^2 .
\]
\end{lemma}
\begin{proof}
Allow the sum to contain an arbitrary constant term belonging to $P$, and proceed by induction on $s$.
For a nonzero constant of valuation $>a$, we need only place it and include half the excess of its valuation over $a$ among the exponents required to have strictly positive integral coordinates in the basis $\xi$.
Let
$W=P+\sum_{i<s}P f_i$, $h=\sup_{c\in W}v(f_s-c)$.
Fix $c\in W$ such that $v(f_s-c)>h-\mu/2$ when $h$ is finite,
and otherwise this valuation is $>\mu-B$. If $f_s-c$ is nonzero, place it. Then
\[
                    v(b_s(f_s-c))>a+\mu/2,
\]
since when $b_s\ne0$, we have $v(b_s)+h\ge\beta_P(F)>a+\mu$.
If $b_s=0$, we omit this term. Otherwise, it suffices to place $b_s$ and compare the exponents.
The remainder has valuation $>a$ and distance exponent $>a+\mu/2$.
Writing $c=c_0+\sum_{i<s}c_i f_i$, we have the new lower bound
$B+\min(\{0\}\cup\{v(c_i):1\le i<s\})$, so we can proceed by induction with margin $\mu/2$.
All the approximating elements have been fixed in advance.
The coefficients to be placed (including $b_i+b_s c_i$ for $i<s$)
depend only on these choices and the given tuple of coefficients.
\end{proof}

In (i), let $g=1$, $\epsilon=0$. In (ii), take sufficiently small
$\epsilon=\beta-\rho_w>0$, and let $\gamma_0=v(g)-\rho_w$.
In this way, in both cases we have $H=D/g$ and $\gamma_0-v(g)=\theta+\epsilon$.
For each block of finite distance over $P$, let
$F_j=H(z_j-c_j)-L_j$, where in (i) we take
$L_j=\sum_l a_{jl}(z_l-c_l)$, and in (ii) we take
$L_w=1$ and all the other $L_j=0$. There exists a fixed $\mu>0$ such that for all centers whose approximation orders are sufficiently close to their respective limits, we have
\[
                    \beta_P(F_j)>\beta_j+\theta+\mu .
\]
In fact, this follows from \eqref{rr:lead}. In (ii), up to and including $w$ we even have
$v(F_j)>\beta_j+\theta+\mu$, since in this case
$F_j=(H-\partial_w)(z_j-c_j)$, and on the field obtained after adding $w$ we have
$\ord(H-\partial_w)>\theta$.

Apply Lemma~\ref{rr:placing} at $a=\rho_j+\theta+\epsilon\in\Gamma$ with margin $\mu/2$.
The fixed terms are $1$, the $z_l$ of this block,
$Hz_j$ and the $Hy_l$ corresponding to the preceding coordinates $y_l$, since
$Hc_j=\sum_l(\partial_{y_l}c_j)Hy_l$. These partial derivations are all bounded on $P$,
and $v(c_j)$ has a lower bound. Thus, as long as we make the absolute value of the difference between each $\rho_j$ and the corresponding $\beta_j$ less than one,
and take $0\le\epsilon<1$, we can obtain a common lower bound $B$ before choosing the centers.
Moreover, we also require that $g$ and all nonzero $Dx_i/x_i,Dt_j$ be placed.

To verify that $v(F_j)>a$ in (i), within each block choose $\beta_j-\rho_j$ so that it takes the same value in each class modulo $\Gamma$.
Then the valuation of each nonzero $a_{jl}$ is $\rho_j+\theta-\rho_l$, and $\ord H\ge\theta$.
In (ii), take $\epsilon<\min(1,\mu/2,b-\phi)$, and require in addition that on all blocks above $w$ we have
$\epsilon<v(z_j-c_j)-\rho_j$.
By $\ord H=\theta$ and the stronger estimate up to and including $w$, this is sufficient.
There is no circular dependence in the choices here. Once the approximants in Lemma~\ref{rr:placing} are fixed, the additional elements to be placed in $P$ for each higher block depend only on the coefficients of $F_j$, which are independent of $\epsilon$.
Only the comparison of exponents depends on $\epsilon$. Thus, when we choose $\rho_w\in\Gamma$ close to $\beta$ from below
and then choose $c_w$, the higher blocks have already given finitely many positive upper bounds.

Therefore, for $D_0=x^{-\gamma_0}D$, in
\begin{equation}\label{rr:du}
 D_0u_j=x^{-\rho_j-\gamma_0}D(z_j-c_j)
                      -u_j\,\frac{D_0x^{\rho_j}}{x^{\rho_j}}
\end{equation}
the first term is equal to $(g/x^{v(g)})x^{-a}L_j$ modulo $\mathfrak m_{R_0}^2$.
In (i), this is a linear form in $u$ over $\kappa$ (we may enlarge $\kappa$ if necessary).
In (ii), it is zero except at $w$, where we get a unit by $a=0$.
Since $\gamma_0\le b$, combining the above requirements and taking rational linear combinations, we see that
$D_0t_j$ and the logarithmic derivatives of all monomials are regular.

\subsection{The last coordinates and the first jet}\label{rr:dense}

Denote by $y=(x,t,z)$ the independent coordinates up to the dense field $P=k(y)^{\rm alg}$,
and by $d=(d_1,\ldots,d_n)$ the remaining coordinates in $L$.
Extend the partial derivations with respect to $y_l$ on $P$ by continuity to derivations $U_l$ on $\Omega$
(they need not vanish on $d_j$). By density and separability,
these extensions form an $\Omega$-basis of the space of bounded $k$-derivations on $\Omega$.
They all preserve $\widehat L$, since by averaging the conjugates we see that $P\cap\widehat L$ is dense in it,
and for $c\in P\cap\widehat L$ we have $U_l c\in k(y,c)$.

When $c_j\in P$ tends to $d_j$, we need to control
\[
 G_j=D(d_j-c_j)=Dd_j-\sum_l(U_l c_j)Dy_l .
\]
This equality follows from separability on $P$, and still holds even if $D$ is unbounded.

\paragraph{Unbounded derivations.}
In this case, we use one-element blocks of finite distance until we obtain a dense $P$.
If $\sum_l(Dy_l)U_l$ and $D$ take the same value on each $d_j$,
then they agree on the transcendence basis $y,d$, and further by separability they agree on $A$.
This contradicts unboundedness, so the last block is nonempty, and
\[
 g_j=\lim_{c_j\to d_j}G_j=Dd_j-\sum_l(U_l d_j)Dy_l,
 \qquad e=\min_j v(g_j)<+\infty .
\]
Denote by $r_j\in C$ the residue class of $x^{-e}g_j$. Take sufficiently large $M\in\Gamma$,
let $\rho_j=M$ in the last block, and put
$\gamma=e-M$. When $v(d_j-c_j)>M$, by the continuity of $U_l$ and the density of $P$, we have
\[
 F_j=G_j-r_j x^e,\qquad v(F_j)>e,\qquad \beta_P(F_j)=+\infty ,
\]
and since $v(G_j-g_j)\ge v(d_j-c_j)+\min_l\{\ord U_l+v(Dy_l)\}$, the same $M$ works for all $j$.
Apply Lemma~\ref{rr:placing} with $a=e$ and any fixed $\mu>0$.
The terms $Dd_j,Dy_l,1$ are all fixed, and when $c_j\to d_j$,
the valuations of the coefficients belonging to $P$ all have lower bounds.
Thus, enlarging $\kappa$ to contain $r_j$, we get $x^{-e}G_j\equiv r_j\pmod{\mathfrak m_{R_0}^2}$.

On each preceding block, from $\beta_j-1<\rho_j<\beta_j$ we get
$v(c_j)\ge\min\{v(z_j),\beta_j-1\}$. The partial derivations are all bounded,
so $v(\partial_{y_l}c_j)-\rho_j$ has a uniform lower bound. Place the nonzero $Dy_l$ in advance,
and place the partial derivatives of each center in the preceding field corresponding to this center.
Then, when $M$ is sufficiently large, after replacing $\gamma_0$ in \eqref{rr:du} by $\gamma$, the factor $x^{M-e}$ suffices to compensate for all the losses in this formula
and in the derivatives of $t$ and the logarithmic derivatives of $X$.
In the last block, the first term of \eqref{rr:du} is
$x^{-e}G_j$, which is a unit at some index attaining the minimum, while the other term vanishes at the center.
This gives elementarity.

\paragraph{The matrix in the remaining coordinates.}
In the remaining computations, assume that $D$ is bounded.
Denote by $\partial$ the row vector consisting of the algebraic partial derivations with respect to $d$ over $k(y)$,
and define a matrix over $\widehat L$ whose rows are
\begin{equation}\label{rr:matrix}
                B_j=\partial(Dd_j)-\sum_l(U_l d_j)\partial(Dy_l).
\end{equation}
For each $f\in L$, we have
\[
  \partial(Df)-\sum_l(U_l f)\partial(Dy_l)
                    =D(\partial f)+(\partial f)B.
\]
In fact, by the product rule, $\partial D-D\partial$ is a row vector consisting of derivations,
so the difference of the two sides of the equality is a derivation. It vanishes on $y,d$, and hence by separability it also vanishes on $L$.
Thus, if we replace $d$ by $d'$ for which the Jacobian matrix
$T=(\partial_q d'_j)$ is invertible, since the new row vector of partial derivations is $\partial(\,\cdot\,)T^{-1}$, the matrix $B$ becomes $(DT+TB)T^{-1}$.

\paragraph{Change of scale of the connection matrix.}
Below we give a linear algebra argument which will also be used in \S\ref{rr:rank}.
In a finite dimensional space over some valued subfield of $\Omega$ with derivation $D$,
suppose that $\nabla$ is additive and satisfies
$\nabla(ae)=(Da)e+a\nabla e$. Choose a basis successively by companion matrix blocks:
starting with any nonzero element $e$, iterate repeatedly until a linear dependence occurs for the first time,
and then repeat this process in the quotient space obtained by taking the quotient by the invariant subspace thus generated.
In the successive quotient spaces, write
\[
         \nabla^q e=\sum_{j<q} h_j\nabla^j e,\qquad
         s=\min_{\text{all blocks},\,j<q}
                      \frac{v(h_j)}{q-j}
\]
where the minimum of the empty set is taken to be $+\infty$.
Let $B^\circ$ be the matrix in this basis, whose $j$-th row gives
$\nabla e_j$. For $\sigma\in\Gamma$ (satisfying $\sigma\le s$), assign to the vectors in each block successively the offsets
$c,c+\sigma,\ldots,c+(q-1)\sigma$. Denote the offsets thus obtained by $\lambda_j$, and form
\begin{equation}\label{rr:offset}
                  x^{\lambda_l-\lambda_j-\sigma} B^\circ_{jl}.
\end{equation}
The monomials can all be chosen in $\Omega$.
Decrease $c\in\Gamma$ block by block so that the matrix entries pointing to the preceding blocks have positive valuations.
Within a single block, the entries corresponding to a shift forward by one place are all one, and the entries of the last row are
$x^{-(q-j)\sigma}h_j$ ($0\le j<q$). Thus all the entries are integral.
When $\sigma=s<\infty$, the last row of some block is still nonzero in the residue field,
so the corresponding companion matrix polynomial is different from $z^q$, and in this case the matrix obtained by reduction is not nilpotent.
The derivatives of the monomials used for the change of scale will be considered separately.

If $n=0$, take $\gamma=\gamma_0$ and omit the computation for the last block.
Otherwise, apply the above construction to the map
$r\mapsto Dr+rB$ over $\widehat L$. Take $\sigma=s$ when finite,
and otherwise choose $\sigma>\phi+1$ in $\Gamma$. Let
$\gamma=\min(\gamma_0,\sigma)$. Note that $\sigma$ and the offsets are all independent of the centers and the scales.
On the preceding coordinates, $D'=x^{-\gamma}D$ is equal to the product of $D_0$ and $x^{\gamma_0-\gamma}$,
and the latter factor is regular after the final comparison of exponents.

\paragraph{Realization of the change of basis.}
Let $T_*$ be the change of basis matrix satisfying
$B^\circ=(DT_*+T_*B)T_*^{-1}$. By averaging the conjugates,
approximate the entries of $T_*$ by $c\in P\cap\widehat L$.
For each such $c$, starting with an element of $L$ sufficiently close to it,
by applying Newton iteration to its minimal polynomial over $k(y)$, we can obtain $a\in L$ arbitrarily close to $c$ and with $\partial a$
arbitrarily small. In fact, the Newton map has $c$ as a fixed point and its derivative at this point is zero,
so by the chain rule, on some small disk the partial derivatives all contract by a fixed factor less than one.
Form a matrix $T_0$ with these elements $a$, and take $d'=T_0d$. The columns of its Jacobian matrix are
$T_0 e_q+(\partial_q T_0)d$, and can be arbitrarily close to the desired columns.
Invertibility gives algebraic independence over $k(y)$.
Since $D$ is bounded, the transformation formula is continuous,
and hence the entries of the difference between the transformed matrix and $B^\circ$ all have positive valuations after multiplication by the factors in \eqref{rr:offset}.
Below we still denote the resulting coordinates and matrix by $d,B$.

\paragraph{The last block.}
Take $\rho_j=M+\lambda_j$ (where $M\in\Gamma$ is sufficiently large), and take $c_j\in P$ satisfying
$v(d_j-c_j)>3M$. Write $V_j=x^{-\rho_j}(d_j-c_j)$.
For each $f=Dd_j,Dy_l$, fix a polynomial relation $F(d,f)=0$ over $P$
such that $F_Z(d,f)\ne0$, where $Z$ is the last variable.
By density, take $a_f\in P$ satisfying $v(f-a_f)>3M$, and put
\[
 b_{fq}=-\frac{F_{d_q}(c,a_f)}{F_Z(c,a_f)}\longrightarrow\partial_q f,
 \qquad T_f=a_f+\sum_q b_{fq}x^{\rho_q}V_q .
\]
Here by separability we know that $\partial_q$ is zero on $P$.
We have $f=T_f+x^{3M/2}W_f$, where $W_f\in\mathfrak m_{R_0}$.
In fact, the polynomial
\[
 \frac{F(c+x^\rho V,T_f+x^{3M/2}W)}{x^{3M/2}F_Z(c,a_f)}
\]
reduces to $W$ after its nonzero coefficients belonging to $P$ are placed.
By construction, the linear terms in $V$ cancel each other. In the numerator,
by $F(d,f)=0$ we know that the valuation of the constant term is at least $3M-O(1)$, while
the valuations of the coefficients of the terms of degree at least two are at least
$2M-O(1)$; the valuation of the denominator is $3M/2+O(1)$.
After substituting $V$, by Hensel's lemma \cite[Tag 04GE]{RRrings}
we get a root in $\mathfrak m_{R_0}$. Since $b_{fq}$ are bounded and $v(f-T_f)\ge3M-O(1)>2M$,
by uniqueness in the valuation ring of $A$ we know that this root is precisely $x^{-3M/2}(f-T_f)$.

Substituting into the formula for $G_j$ gives
\[
 G_j=A_j+\sum_q B^*_{jq}x^{\rho_q}V_q
          +x^{3M/2}\Big(W_{Dd_j}-\sum_l(U_l c_j)W_{Dy_l}\Big),
\]
where $A_j,B^*_{jq}\in P$. Since $U_l c_j\to U_l d_j$, the $U_l c_j$ are bounded. Together with $v(f-a_f)>3M$ for $f=Dd_j,Dy_l$, this gives $v(A_j-G_j)\ge 3M-O(1)>2M$.
By boundedness we know that $v(G_j)>3M+\phi$, and by \eqref{rr:matrix}
we know that $B^*_{jq}\to B_{jq}$. Thus, after dividing by $x^{\rho_j+\gamma}$,
the constant term and the remainder both belong to $\mathfrak m_{R_0}^2$ with the following choices. We place the nonzero $A_j,U_l c_j$ and, for each nonzero scalar coefficient of these two terms, include half its excess in valuation among the exponents required to have strictly positive integral coordinates in the basis $\xi$.
In fact, since $\gamma$ remains bounded, these
excesses are at least $M/2-O(1)$.
After placing the nonzero $B^*_{jq}$, the linear coefficients
$x^{\lambda_q-\lambda_j-\gamma}B^*_{jq}$ have the residue classes in
\eqref{rr:offset} when $\gamma=\sigma$, and otherwise their residue classes are zero.
Only the comparison of exponents has to wait until $\gamma_0$ is determined.
Enlarge $\kappa$ to contain these residue classes.

The other term of $D'V_j$ is $-V_j D'x^{\rho_j}/x^{\rho_j}$.
Thus by \S\ref{rr:realsetup} we know that $D'$ preserves $R_0$.
First suppose that $\gamma=\gamma_0$. In (ii), $D'u_w$ is a
unit. In (i), by $\gamma=b$ and the invertibility of the rational monomial transformation we know that
some $D't_j$ or $D'X_i/X_i$ is a unit;
the latter case gives at a zero a nonzero eigenvalue corresponding to the class of $X_i$.
If $\gamma<\gamma_0$, then by $\gamma_0<\phi+1$ we necessarily have
$\gamma=\sigma=s$, while $\gamma<b$ makes all the logarithmic
correction terms vanish at the closed point. At a zero in this case,
the classes of $V_j$ span an invariant cotangent subspace, and after extending the residue field to $C$,
the action on it is given precisely by the non-nilpotent reduction of \eqref{rr:offset}.

\paragraph{Order of choices.}
To sum up, before the finite list in Lemma~\ref{rr:real}(1) is needed,
the blocks of finite distance and the last complementary space in $L$ (including all changes of basis) have all been fixed.
Incorporate this list into the initial requirements in
\S\ref{rr:place} and in the computation of first jets, and then
proceed in reverse order (starting with the last block if there is one). Each
center imposes requirements only on its preceding field, including those on
the nonzero conjugates of this center, the nonzero differences between them and the nonzero
partial derivatives of this center. Finally impose the conditions on comparison of exponents all together. This completes
the proof of Lemma~\ref{rr:real}.

\subsection{Increasing the rank of the valuation}\label{rr:rank}

Return to $K$ and $T$ in Proposition~\ref{rr:local}.
Any valuation under consideration has finite rank. In fact,
elements whose valuations are linearly independent over the rational number field are necessarily algebraically independent,
and each nontrivial jump of convex subgroups contributes to the rational rank. We proceed by induction on the rank. For the trivial valuation,
take $O=B=E=K$ and $g=1$. Otherwise, coarsen by the smallest
nonzero convex subgroup. The residual valuation induced on the
residue field of the resulting coarsened valuation has rank one, and hence by
the embedding theorem for Archimedean ordered groups, it can be written as a real valuation.

For the valuation obtained by coarsening, choose $O,B,E,g$ as stated in the proposition,
and restrict the residual valuation to $L_0=\kappa(O)$.
If this restriction is trivial, then the original valuation ring already
dominates $O$. Otherwise, take an algebraic closure of $L_0$
containing the finite extension $L=\kappa(B)$, and extend this restriction to a valuation $v$ on this algebraic closure.
Write $G=\operatorname{Gal}(E/K)$, and let $G_B$ be the stabilizer of $B$.
The derivation $S=T/g$ is an eigenvector under the action of $G$.

Since $O$ is normal, taking the intersection of all the conjugate localizations gives $B\cap K=O$.
Suppose that $S$ preserves $\mathfrak m_B$ and induces a nonzero
derivation on $L$. By separability we know that its restriction $L_0\to L$ is nonzero,
so there exists $f\in O$ such that $Sf$ is a unit. Replace $g$
by $Tf$, thus replacing $S$ by $S/(Sf)$; this change by a unit preserves elementarity. Since the new $S$
preserves both $K$ and $B$, it also preserves $O$ and induces on $L_0$
a derivation $D$; by separability, the derivation induced on $L$ is precisely
its unique extension. In all the remaining cases, put $D=0$.

Apply Lemma~\ref{rr:real} to $(L_0,D)$. From now on, $y$ denotes
the \emph{whole} transcendence basis of $L_0$ (including
the last block), and $u$ also includes the rescaled coordinates $V_j$ of this block.
Lift $y$ to $O$. The placement assertion also allows
requirements on elements of $L$, and the divisible value group $\Gamma$
remains unchanged under the extension $L/L_0$.

The action of $G_B$ on $\mathfrak m_B/\mathfrak m_B^2$ is
semilinear over $L$ and linear over $k$. Since $G_B$ is a finite
abelian group, the character projections over $k$ give a generating set consisting of eigenvectors,
and the same holds in invariant quotient spaces. When $S$ preserves $\mathfrak m_B$,
use for the connection induced by it the companion blocks in \S\ref{rr:dense}:
each block starts from an eigenvector in a quotient space,
and the lifting is made by means of a character projection. Since $S$ is homogeneous, the
vector obtained by each iteration is an eigenvector, and hence each $L$-linear span obtained successively is invariant under $G_B$. Otherwise, take any $L$-basis consisting of eigenvectors.

Lift this basis to parameters $n_i$ which are eigenvectors for the whole $G$.
In fact, by divisibility of $k^\times$, each character can be extended from $G_B$ to $G$.
In the semilocal normalization, use the Chinese remainder theorem
to make a lift which is equal to the prescribed class modulo the square of the chosen maximal ideal
and is zero modulo the squares of all the other maximal ideals.
Projection to the extended character retains $|G_B|/|G|$ times the prescribed class,
so it suffices to rescale. If $S$ preserves $\mathfrak m_B$, write
$Sn_i=\sum_j A_{ij}n_j$ (where $A_{ij}\in B$), and let $s_0$ be
the minimum of the companion slopes of $\bar A$; when
$D=0$, by non-nilpotence we know that this value is finite.

\paragraph{Lifting the finite list.}
Up to now, only $y$ and its blocks in Lemma~\ref{rr:real} have been fixed.
Since the residue classes of these lifts are algebraically independent, they give an embedding of $k(y)$ into $O$.
Since $B$ is regular, essentially of finite type over the perfect field $k(y)$,
and the residue field extension is finite separable, the
differentials $dn_i$ of its parameters form a basis at the closed point. Hence by the Jacobian
criterion we know that $n_i$ are \'etale coordinates. Require the field generators of
$L\subset\operatorname{Frac}R_0$ to be placed. Only $k(y)$ is lifted to $O$.

For sufficiently large $\alpha_i\in\Gamma$, put
\[
           R=(\kappa[X,u,N]_{(X,u,N)})^h,\qquad
           n_i=x^{\alpha_i}N_i,\qquad R/(N)=R_0 .
\]
Henselization commutes with taking quotients, and by functoriality
we get a section $R_0\to R$, so that
$\operatorname{Frac}R_0\subset R_{(N)}$. If $B$ is a field,
then $R=R_0$ and $B=L$ embeds directly into $R_{(N)}=\operatorname{Frac}R_0$. In the general case, we seek
a local embedding over $k(y)$
$B\to R_{(N)}$ inducing the prescribed residue field
map. For $f\in B$ in any finite list fixed at this stage, we require
\begin{equation}\label{rr:precision}
                     f-\bar f\in x^p(N)R
\end{equation}
to hold in the fraction field. After choosing the centers and scales in the real valuation case, first take $p\in\Gamma$ arbitrarily large,
then take $\alpha_i$ sufficiently large, and finally choose the monomial basis $\xi$.

Take an \'etale presentation $F(n,Z)=0$ over $k(y)$ such that it
has a solution $a$ in the residue field and $J=F_Z(0,a)$ is invertible. By adding
equations $QZ_f-A=0$, include each $f=A/Q$ to be treated among the variables $Z$;
since $Q(0,a)\ne0$, the enlarged Jacobian matrix is still invertible.
Place in advance the nonzero coefficients belonging to $L$ of
$J^{-1}F(n,a+Z)$ in this presentation. Now consider the following single system of equations
\[
               x^{-p}J^{-1}F(x^\alpha N,a+x^p W)=0 .
\]
For the nonzero coefficient $b_{I,J'}$ of $n^I Z^{J'}$ before rescaling,
the valuation of the new coefficient is
\[
 v(b_{I,J'})+I\cdot\alpha+(|J'|-1)p .
\]
When $I=0$, the constant term is zero and the linear part is $W$.
First taking $p$ sufficiently large for $I=0$, and then taking all $\alpha_i$ sufficiently large for $I\ne0$,
we can make all the remaining valuations positive;
include these positive exponents in the final choice of monomials.
By the placement conditions we know that this system of equations reduces modulo $(X)$ to $W=0$.
Its Hensel solution belongs to $(N)$, since its
reduction in $R_0$ and the zero vector satisfy the same system of equations at $N=0$,
have the same residue class, and the Jacobian matrix is invertible.
This proves at the same time that all the variables to be treated satisfy \eqref{rr:precision}.
The elements to be inverted in this presentation have
nonzero residue classes in $\operatorname{Frac}R_0$, thus giving the required local map.
In $R_{(N)}$, $x^{\alpha_i}$ are units, so the parameters of $B$
generate the maximal ideal. These two regular local rings have the
same dimension, and hence this map is faithfully flat
\cite[Tag 00R4]{RRrings}. Contraction of principal ideals gives
\begin{equation}\label{rr:intersect}
                  R_{(N)}\cap E=B,\qquad R_{(N)}\cap K=O .
\end{equation}
Since Henselization induces an algebraic extension on fraction fields, combining this with the dimension formula we know that
the two fields $\operatorname{Frac}R$ and $E$ both have transcendence degree
$\#y+\#n$ over $k$. Thus this extension is algebraic, and by separability the derivation extends.

Include $Sy_l,Sn_i$ and, when they exist, $A_{ij}$ in the
finite list, and require their nonzero residue classes to be placed.

\paragraph{Rescaling the vector field.}
Put $S'=x^{-\sigma}S$ and $\alpha_i=M_*+\lambda_i$,
where the offsets and $\sigma$ will be chosen below. Differentiating gives
\begin{equation}\label{rr:old}
 S'N_i=x^{-\alpha_i-\sigma}Sn_i-N_i\,S'x^{\alpha_i}/x^{\alpha_i}.
\end{equation}
For $Q=Su_j,St_i,Sx_i/x_i$, write $Q=\sum_l b_l Sy_l$,
and denote $Q_0=\sum_l b_l\overline{Sy_l}$. There exists a fixed $a\in\Gamma$
such that $x^a b_l$ and $x^a Q_0$ are regular in $R_0$. In fact,
differentiating \eqref{rr:coords} involves only monomial
denominators, $u_j$ and the partial derivatives of the centers.
Place these partial derivatives in advance in the preceding fields, and place the nonzero
$\overline{Sy_l}$; after choosing the centers and
scales in the real valuation case, take $a$ sufficiently large for these finitely many terms,
and record the corresponding conditions on comparison of exponents.
Then by \eqref{rr:precision} we get
\[
           x^{-\sigma}(Q-Q_0)\in x^{p-a-\sigma}(N)R .
\]
The logarithmic derivatives of all the remaining monomials are rational linear combinations of the
logarithmic derivatives just considered.

If $S$ does not preserve $\mathfrak m_B$, then since $n_i$ generate $\mathfrak m_B$ we know that there must exist nonzero $\overline{Sn_i}$; let $e$ be their minimum valuation. Take $\lambda_i=0$,
sufficiently large $p>\max(0,e)$ and $\sigma=e-M_*$.
When $M_*$ is sufficiently large, $-a-\sigma$ and $p-a-\sigma$ are both
positive, so $x^{-\sigma}Q$ is regular.
The first term of \eqref{rr:old} is $x^{-e}Sn_i$, and by the placement of its residue class before rescaling
and \eqref{rr:precision} we know that this term is regular and is a unit at
the indices attaining the minimum. Thus $S'$ takes a unit value.

Otherwise, when $D=0$ put $\gamma=+\infty$, and when
$D\ne0$ apply Lemma~\ref{rr:real}. Take
$\sigma=\min(s_0,\gamma)$ (which is finite by elementarity), and apply
\eqref{rr:offset} to $\bar A$ at $\sigma$. Take $p$ sufficiently large so that $p>a+\sigma$ and $p>\sigma+\lambda_i-\lambda_j$ for all $i,j$.
Then $x^{-\sigma}Q$ is regular and reduces modulo $(N)$
to the corresponding coefficient of $x^{\gamma-\sigma}(x^{-\gamma}D)$
(to zero when $D=0$).
The matrix of the first terms in \eqref{rr:old} with respect to $N$ is
\[
                  (x^{\lambda_j-\lambda_i-\sigma}A_{ij}) .
\]
By \eqref{rr:offset}, the placement conditions and
\eqref{rr:precision} we know that this matrix is regular and reduces modulo $(N)$ to the rescaled matrix of $\bar A$; thus $S'$ preserves $(N)$. If
$\sigma=\gamma$, since units lift to units and at a zero the action on the cotangent space
maps surjectively onto the action on the cotangent space of the quotient, elementarity follows from elementarity on the quotient. If $\sigma<\gamma$, then
the logarithmic terms vanish at the closed point, and the action on the classes of $N_i$
is given precisely by the non-nilpotent reduction at $\sigma=s_0$.

In each case, take $M_*$ sufficiently large after choosing $p$,
then choose $\xi$ satisfying all the above conditions on comparison of exponents,
and include $\alpha_i,\sigma$ therein to ensure integrality.
By \S\ref{rr:realsetup} we know that regularity on the coordinates suffices.

\subsection{Descent of the local chart}\label{rr:descent}

The original valuation dominates $K\cap R$. In fact, by
\eqref{rr:intersect} we know that this ring is contained in $O$, and reduction modulo $(N)$
gives the original residue classes in $L$ embedded in $\operatorname{Frac}R_0$.
On these residue classes, $v$ takes nonnegative values,
and takes positive values precisely on the elements in $\mathfrak m_{R_0}$ (including zero).

Put $H=E(X_1,\ldots,X_r)$. Since the embeddings of $K$ and $L$
into $\operatorname{Frac}R$ agree on $k(y)$,
each $X_i$ has some power belonging to $K$; also since
$k=\C$, $H/K$ is an abelian extension. By the final choice of basis we know that the monomials $x^{\alpha_i},x^{\rho_j},x^\sigma$
all belong to $H$, so that $N_i\in H$.
Adjoin to $H$ all the conjugates of the centers over their respective preceding rational coordinate fields
to get a field $F$. These
coordinate fields are all contained in $k(y)$, so $F/K$ is a finite Galois extension.
By Lemma~\ref{rr:real}(2) and the formula for $u_j$, we have
\[
  P=k(t)[X,u,N]_{(X,u,N)}\subset F\subset\operatorname{Frac}R.
\]
In particular, $F$ is finite over $\operatorname{Frac}P$.
The ring $R$ is locally ind-\'etale over $P$, that is, it is
a filtered colimit of rings of local \'etale neighborhoods
(where finite separable extensions of the coefficient field are allowed).

\paragraph{A common equivariant model.}
Write $\mathcal G=\operatorname{Gal}(F/K)$ and
$\mathcal J=\operatorname{Gal}(F/H)$. For each
coordinate $z$ among $t,X,u,N$, any conjugate of it either belongs to $R$ or has its inverse
in $\mathfrak m_R$. In fact, $t$ are fixed, $X,N$ differ only by
factors which are roots of unity, while the conjugates of $u_j$ are of the following form
\[
        \zeta\big(u_j+(c_j-\tau c_j)/x^{\rho_j}\big).
\]
Apply Lemma~\ref{rr:real}(2): if the inverse of the second term
belongs to $\mathfrak m_R$, it suffices to factor out this second term.

Choose $a_z\in k$ avoiding the residue classes of all the regular
conjugates of $z$. In $F$, take the normalization of the affine $k$-algebra
generated by all $(\tau z-a_z)^{-1}$. Before normalization, its fraction field already
contains $\operatorname{Frac}P$, so in this way we get a finite normalization $A\subset R$ invariant under
$\mathcal G$ and with fraction field $F$.
Let $\mathfrak q=A\cap\mathfrak m_R$. Then the inclusion $A_{\mathfrak q}\to R$ is local. Since each $(z-a_z)^{-1}$ is a unit in $A_{\mathfrak q}$, all the coordinates $z$ belong to this ring. The denominators inverted in forming $P$ are units in $R$, hence also in $A_{\mathfrak q}$, so $P\subset A_{\mathfrak q}$.

In fact, $A_{\mathfrak q}\to R$ is locally ind-\'etale.
Localize $A_{\mathfrak q}\otimes_P R$ at the inverse image of
$\mathfrak m_R$ under the multiplication map. The resulting ring is a normal domain,
since it is a filtered union of local \'etale extensions of the normal ring $A_{\mathfrak q}$,
and the transition maps are all flat local maps.
By algebraicity we know that $A_{\mathfrak q}\otimes_P\operatorname{Frac}P=F$.
Further, the multiplication surjection onto $R$ is also injective. In fact, the source ring is
a domain containing $R$, so its injectivity can be checked over
$\operatorname{Frac}R$; over this field, the source ring is a domain obtained by localization of the finite algebra
$F\otimes_{\operatorname{Frac}P}\operatorname{Frac}R$,
and hence is a field. In particular, by faithful flatness and contraction of principal ideals we get
$A_{\mathfrak q}=F\cap R$.

\paragraph{Abelian covering.}
The inertia group of $\mathcal J$ at $\mathfrak q$ is trivial.
Otherwise, there exists some inertia group element $\tau$ moving
a conjugate $c$ of some center. By Lemma~\ref{rr:real}(2), we have
$\tau c-c=x^\nu u$, where $u$ is a unit in $R$. We have already made this exponent
have integral coordinates in the basis $\xi$, so $x^\nu\in H$
and $u^{\pm1}\in F\cap R=A_{\mathfrak q}$. Since $\tau$
fixes $x^\nu$, the sum of the images of $u$ under the elements of $\langle\tau\rangle$
must be zero, while after reduction we see that this is impossible.

Localize $A^{\mathcal G},A^{\mathcal J}$ at the respective contractions of $\mathfrak q$
to get $O',B'$. Then $O'$ is a normal
local model dominated by the valuation, while $B'$ is the localization of its normalization in $H$ at a maximal ideal.
Moreover, $B'\to A_{\mathfrak q}$ is essentially \'etale.
In fact, applying first the elements of $\mathcal J$ and then making reduction
gives mutually distinct maps on $A$; avoiding finitely many proper $k$-linear
subspaces, we can find an element whose conjugates have pairwise distinct residue classes.
The discriminant of the orbit polynomial of this element is a unit in $B'$, so it
generates a finite \'etale algebra with fraction field $F$; from this we know that this algebra is normal,
and hence is precisely the whole normalization of $B'$ in $F$.

Thus $B'\to R$ is faithfully flat, satisfies
$\mathfrak m_R=\mathfrak m_{B'}R$, and the residue field extension is separable algebraic.
From this we get $B'=H\cap R$, and $B'$ is regular,
since its graded ring after extension of scalars of the residue field becomes
the polynomial graded ring of $R$. Put $h=g x^\sigma\in H$,
some power of which belongs to $K$. The derivation $T/h$ is regular on $R$,
and by taking the intersection we know that it preserves $B'$. If it maps $B'$ into
$\mathfrak m_{B'}$, then it also preserves $\mathfrak m_R$, and by separability,
its action on $\kappa(R)$ is trivial. In this case, the natural isomorphism
\[
 (\mathfrak m_{B'}/\mathfrak m_{B'}^2)
       \otimes_{\kappa(B')}\kappa(R)
       \simeq \mathfrak m_R/\mathfrak m_R^2
\]
identifies the action on the cotangent space upstairs with the extension of scalars of the action downstairs.
Since nilpotence is unchanged under extension of scalars, elementarity descends.
This proves Proposition~\ref{rr:local}, and hence also proves
Theorem~\ref{rr:main}.

\section{Analytic capacity and paths with a common control}\label{planar:app}

The comparison of centers in \S\ref{main:comparison} and the paths in \S\ref{main:sectors} use the same cutoff functions. Before proving Theorem~\ref{ajg:main}, we first construct these functions.

\subsection{Estimates based on analytic capacity}

For a compact set $E\subset\C$, $\gamma(E)$ is defined as the supremum of $|f'(\infty)|$ over all functions holomorphic on its complement, of modulus at most one and vanishing at infinity. For a general set, we take the supremum over all its compact subsets. Intersecting each Borel set $E_j$ with an arbitrary compact subset of their union, we get from Tolsa \cite[Theorem~1.4]{TolActa}
\[
              \gamma\Big(\bigcup_j E_j\Big)
                         \le C\sum_j\gamma(E_j).
\]
For a finite complex measure $\nu$, we shall also use the weak type estimate
\begin{equation}\label{ascx:weak}
      \gamma\{\mathcal C_*\nu>t\}\le C|\nu|(\C)/t
      \qquad(t>0),
\end{equation}
where
\[
 \mathcal C_*\nu(z)=\sup_{\rho>0}
       \left|\int_{|z-w|>\rho}\frac{d\nu(w)}{z-w}\right|.
\]
By right continuity, the supremum need only be taken over rational radii, so the level sets are Borel sets. When $\nu\ge0$, this follows by combining the result of Tolsa \cite[Proposition~2.1]{TolPlus} on $\gamma_+$ with the inequality $\gamma\le C\gamma_+$ on compact sets \cite[Theorem~1.1]{TolActa}. For the general case, we apply semiadditivity to the four Jordan components of $\Re\nu,\Im\nu$ at $t/4$. For complex measures and $\gamma_+$, see also \cite[\S2, immediately after (2.7)]{MTV}. For the maximal operator, see also \cite[Theorem~3]{NTV}.

\begin{lemma}\label{ascx:bounded}
Given a square $Q$, a compact set $K\subset 3Q$ and $b>0$, there exists a smooth function $g$ supported in the interior of $5Q$ and identically one near $K$, such that
\[
       \|g\|_\infty\le C,\qquad
       \int|\partial_{\bar z}g|\,dA\le C(\gamma(K)+b).
\]
Here $C$ is an absolute constant, and all dilations are concentric dilations.
\end{lemma}

\begin{proof}
Put $B=(\gamma(K)+b)^{-1}$, and equip $C_c^\infty(\C)$ with the norm $\max(\|g\|_\infty,B\|\partial_{\bar z}g\|_1)$. By duality, the infimum of the norms of test functions identically one near $K$ is equal to the supremum of $|\langle\sigma,1\rangle|$ over the functionals in the dual unit ball with support contained in $K$, since these functionals vanish on all test functions vanishing near $K$. Extending them from the graph in $C_0\oplus L^1$ by the Hahn--Banach theorem, we get $\sigma=\nu+\partial_{\bar z}F$, with $|\nu|(\C)\le1$, $\|F\|_\infty\le B$.

Outside $K$, $f(z)=\langle\sigma_w,(z-w)^{-1}\rangle$ is holomorphic, and its derivative at infinity is $\langle\sigma,1\rangle$. Insert a factor $\chi(|z-w|)$, where $\chi\in C_c^\infty(0,\infty)$ has total variation two and is identically one near all the values of the distances from $z$ to points of $K$. The resulting kernel is the integral of the truncated kernels against the signed measure $\chi'(r)\,dr$, and the modulus of its $\partial_{\bar w}$ derivative is $|\chi'(|z-w|)|/(2|z-w|)$. From this we get $|f|\le2\mathcal C_*\nu+2\pi B$. By \eqref{ascx:weak} and semiadditivity, the capacity of the compact set $K\cup\{|f|\ge10B\}$ is $O(1/B)$. Taking $f/(10B)$ as a test function, we get $|\langle\sigma,1\rangle|\le C$.

Take a test function of norm $\le C+1$ and multiply it by a cutoff function supported in the interior of $5Q$, identically one near $3Q$ and with gradient $O(1/\ell(Q))$. By the Cauchy--Green formula we get $\int_{5Q}|g|\,dA\le C\ell(Q)\|\partial_{\bar z}g\|_1$.
\end{proof}

\subsection{Construction of sectorial cutoff functions by the Cauchy transform}\label{ascx:sec}

In \S\ref{main:comparison}, we use $1-H$ to test positive measures. In \S\ref{main:sectors}, we use the fact that $H$ vanishes near $E$ to extend differential forms. Below we use the argument of $H$ to control the integrals on the oblique sides.

\begin{theorem}\label{ascx:cut}
Let $E\subset\C$ be a compact set, $0<\delta<1/10$ and $\xi>0$. Then there exist a compact neighborhood $E'$ of $E$ and a smooth function $H$ identically one outside $E'$ and identically zero near $E$, such that $\gamma(E')\le C\gamma(E)+\xi$ and
\begin{equation}\label{ascx:goal}
 |H|\le1+\delta/8,\qquad |\Im H|\le\delta\Re H,\qquad
 \|\partial_{\bar z}H\|_1\le C\delta^{-3}\gamma(E)+\xi .
\end{equation}
In particular, by the Cauchy--Green formula we get $\int_{D(x,r)}|H-1|\,dA\le
C r(\delta^{-3}\gamma(E)+\xi)$.
\end{theorem}

\begin{proof}
We may assume $E\ne\varnothing$. For a finite complex measure $\lambda$, as in \eqref{ascx:weak}, denote by $C_r\lambda$ its Cauchy transform truncated at radius $r$, and write $M|\lambda|(u)=\sup_{a>0}|\lambda|(D(u,a))/a$. Then we have
\begin{align}
 \gamma\{M|\lambda|>t\}&\le C|\lambda|(\C)/t,\label{ascx:pot}\\
 |C_r\lambda(x)|&\le C\big(\mathcal C_*\lambda(u)+M|\lambda|(u)\big)
              \quad (|u-x|\le21r).\label{ascx:compare}
\end{align}
For the first estimate, it suffices to take the fivefold dilations of pairwise disjoint test disks and use semiadditivity. For the second estimate, after subtracting $C_{50r}\lambda(u)$, the contribution of the inner region is at most $|\lambda|(D(u,51r))/r$, and in the outer region we sum $Cr/|u-z|^2$ over dyadic annuli.

\paragraph{Separation of the scales.}
Apply Lemma~\ref{ascx:bounded} to the compact set $E$, take a function $g$ with error $b>0$, and put
\[
 \sigma=\pi^{-1}\partial_{\bar z}g\,dA,\qquad
 \mu=|\sigma|,\qquad m_0=\mu(\C)\le C(\gamma(E)+b).
\]
At each $x\in E$, by the Cauchy--Green formula, $|C_r\sigma(x)|$ varies continuously from one to zero. Denote the radii at which it attains the respective levels for the last time by
\[
 \theta_n=\frac n{2(n+1)},\qquad d_n=\theta_{n+1}-\theta_n,\qquad
 r_n(x)=\max\{r:|C_r\sigma(x)|=\theta_n\}\quad(n\ge1).
\]
These radii are decreasing and lie between $\operatorname{dist}(E,\supp\sigma)>0$ and $4m_0$. Starting from $X_1=E$, define
\begin{equation}\label{sclv:inside}
 U_n=\bigcup_{x\in X_n}D(x,20r_n(x)),\qquad
 X_{n+1}=\{x\in X_n:100r_{n+1}(x)\le r_n(x)\}.
\end{equation}
Thus there must exist some $N$ such that $X_N=\varnothing$. By the uniform lower bound of the radii, each $u\in\overline U_n$ is at a distance at most $21r_n(x)$ from some $x\in X_n$. In particular, combining \eqref{ascx:compare}, \eqref{ascx:weak} and \eqref{ascx:pot}, we get $\gamma(\overline U_1)\le C m_0$.

\paragraph{Two uses of the same annulus.}
Put $r=r_n(x)$, $s=r_{n+1}(x)$. At $x$, the modulus of the Cauchy integral taken over the annulus $s<|z-x|\le r$ is at least $d_n$. On $X_n\setminus X_{n+1}$, since circles have $\mu$ measure zero, we get from this $\mu(D(x,r))\ge d_n s>d_n r/100$. Take a family of pairwise disjoint such disks whose fivefold dilations cover these points. The radii of these disks have a positive lower bound, and the sum of the radii is $O(m_0/d_n)$. Multiplying the smooth cutoff functions corresponding to the respective disks (taking values in $[0,1]$, zero on $5D$, one outside $6D$, with gradient $O(1/r)$), we obtain a function $h_n$ satisfying
\begin{equation}\label{sclv:real}
 \supp(1-h_n)\Subset U_n,\qquad \|\nabla h_n\|_1\le C m_0/d_n .
\end{equation}

Each $u\in\overline U_{n+1}$ is at a distance at most $21s\le r/4$ from some $x\in X_{n+1}$, and hence $\operatorname{dist}(u,U_n^c)\ge19r$. We cover $\overline U_{n+1}$ by the maximal closed dyadic squares $P$ satisfying $10P\subset U_n$ and intersecting this closed set. On $P$, the distances of the points to $U_n^c$ lie between $4\ell(P)$ and $16\ell(P)$, since the tenfold dilation of its parent square intersects $U_n^c$. On $5P$, this distance is still comparable to $\ell(P)$, and since the interiors of the squares $P$ are pairwise disjoint, these dilated squares have bounded overlap.

For each $u\in P\cap\overline U_{n+1}$, choose $x,r,s$ as above. Now $16\ell(P)\ge19r$, so by the positive lower bound of $r$ this covering is finite. Also, since $|x-u|+r\le5r/4<2\ell(P)$, we have $D(x,r)\subset 5P$. Put $\lambda=\sigma|_{5P}$, then we still have $|C_s\lambda(x)-C_r\lambda(x)|\ge d_n$. Applying \eqref{ascx:compare} to these two radii respectively, we get $\mathcal C_*\lambda(u)+M|\lambda|(u)\ge c d_n$. Further by the weak type estimates we get
\[
 \sum_P\gamma(\overline U_{n+1}\cap P)\le
 C d_n^{-1}\sum_P\mu(5P)\le C d_n^{-1}m_0 .
\]
Apply Lemma~\ref{ascx:bounded} to each intersection, taking $Q=P$ and making the sum of the errors at most $m_0$. By the bounded overlap, $G_n=1-\prod_P(1-g_P)$ satisfies
\begin{equation}\label{sclv:complex}
 \|G_n\|_\infty\le C_1,\qquad \|\partial_{\bar z}G_n\|_1\le C m_0/d_n ,
\end{equation}
and we have $G_n=1$ near $\overline U_{n+1}$ and $\supp G_n\Subset U_n$.

\paragraph{Finite product.}
Put $a=\delta/(8\max(1,C_1))$, $q=1-a$, and define
\[
 E'=\overline U_1,\qquad H=\prod_{n=1}^{N-1} h_n(1-aG_n).
\]
The disks $5D$ at the exits of the respective steps cover $E$, so $H=0$ near $E$, while $H=1$ outside $E'$. Since $\overline U_{n+1}\subset U_n$ and $G_n=1$ near $\overline U_{n+1}$, at each point the complex factors are successively a string of $q$'s, at most one factor lying in $\overline D(1,\delta/8)$ and a number of ones, from which the two pointwise estimates follow. On $U_n$, the product of the preceding complex factors is $q^{n-1}$, and the modulus of the product of the remaining factors is at most two. Thus, by \eqref{sclv:real} and \eqref{sclv:complex} we get
\[
 \|\partial_{\bar z}H\|_1
 \le C m_0\sum_{n=1}^{N-1}q^{n-1}/d_n
 \le C\delta^{-3}m_0
\]
since $1/d_n=2(n+1)(n+2)$ and $1-q\asymp\delta$. Taking $b$ sufficiently small gives the two error estimates.
\end{proof}

\subsection{The common control problem}\label{control:proof}

The integrals $\int G_i\,dz$ on the respective planes have the same increments. We use the Stokes formula twice, first between the paths to control the spacing, and then on the outer boundary together with the sectorial cutoff function to estimate the width lost at the obstacles.

\subsubsection*{Two choices at each step}

Take $d>0$ sufficiently small, and then take $e$ sufficiently small depending on $d,L$. Fix the smooth data and put $s_n=n/N$, $h=2/(LN)$. At time $s_n$ we retain a row of indices $j$, forming a set $S_n\subset\mathbb Z+n/2$. Each index corresponds to the endpoints $p_i(j)$ reached by the same control on the respective planes, satisfying
\[
               \int_{\rm path}G_i\,dz=s_n+\mathrm i h j .
\]
Initially put $S_0=\{0\}$. Since the speed of the paths is less than $3/2$, all the paths stay in $D_2$. For any two indices in the same row, we require
\begin{equation}\label{ajg:fit}
      |p_i(j')-p_i(j)-\mathrm i h(j'-j)|
                         \le 10 d h |j'-j| .
\end{equation}
In the control plane $(s,Y)$, place the vertices at $(s_n,hj)$. In plane $i$, we realize the rows and the motions at the respective steps by a map $\Phi_i=\Id+F_i$ sending the vertices to $p_i(j)$, where the Lipschitz constant of each real component of $F_i$ with respect to $|\Delta s|+|\Delta Y|$ is taken to be $\kappa=30d$. We start with zero error on $s=0$. For adjacent indices $j<j'$, write $D=j'-j$, and record a number $a$ on this connecting edge such that in each plane along the image of the vertical connecting edge we have
\begin{equation}\label{ajg:link}
  0\le a<D,\qquad
  \left|\int_{p_i(j)}^{p_i(j')}G_i\,dz-\mathrm i hD\right|
                               \le dh a.
\end{equation}
Thus $a$ is an upper bound of the accumulated error measured in units of $dh$.

During the time $Lh/2$, each parent $j$ sends a child to $j-1/2$ with control $-1/L$. If there is no next parent, or the connecting edge above satisfies $D-1>a$, it also sends a child to $j+1/2$ with control $1/L$. Each child has a unique parent, and the parent index is nondecreasing with the child index. A new connecting edge across an old connecting edge inherits the original $a$, and its spacing is $D'=\max(D-1,1+\lfloor a\rfloor)>a$. Between children of the same parent we have $D'=1$, with initial value zero.

Map the line segments of slopes $\pm1/L$ onto the actual trajectories of motion. By \eqref{ajg:ode}, the error velocity is $O(e)$. After time $\tau$, children of the same parent are at a distance $2\tau/L$ in the $Y$ direction. Since $D'\ge D/2$, the distance between children of different parents is always at least $h$ and is no less than half the original spacing. By \eqref{ajg:fit}, the difference of the errors at the same time does not exceed $(20d+C_L e)|\Delta Y|\le\kappa|\Delta Y|$. For any two points, trace the later one back to the earlier time or to its parent. For each unit of time traced back, the error cost is $Ce$, and the vertical displacement is at most $1/L$. Since $Ce+\kappa/L\le\kappa$, we get the estimate for each component by induction.

Extend each component by the method of McShane \cite{McShane}, keeping the values on the lines containing all the preceding rows and on the trajectories of motion unchanged, and retain the values on the line containing the new row. Since $\operatorname{Lip}(F_i)\le2\kappa<1/4$ in the Euclidean distance, by the contraction mapping principle, $\Phi_i$ is globally a $2$-bi-Lipschitz map. The images of the triangles and trapezoids between adjacent line segments are Jordan domains $B_i$. Since the subsequent extensions do not change their boundaries, the interiors of these domains obtained in all the steps are pairwise disjoint.

Increase the value on each new connecting edge by
\begin{equation}\label{ajg:strip}
  \frac1{dh}\max_i\left|\int_{\partial B_i}G_i\,dz\right|.
\end{equation}
The integrals along the trajectories of motion contribute $\mathrm i h(D'-D)$, from which the error inequality in \eqref{ajg:link} follows. Since $D\le2D'$ (with the convention $D=0$ for children of the same parent), the perimeter of the domain is $O_L(hD')$. Subtracting one from $G_i$, we get that this increment does not exceed $C_L eD'/d\le D'$. Thus $a\le2D'$, and the error caused by replacing $G_i$ by one along the new connecting edge is at most $2ehD'$. Summing gives \eqref{ajg:fit} again.

\subsection{Deletion}

Delete the candidate points satisfying $p_i(j)\in E_i$ for some index. Then, as long as there is still a connecting edge satisfying $a\ge D$, delete its upper endpoint, and call the latter kind of deletion an excess deletion. In either deletion operation, merge the two adjacent connecting edges, adding their respective $a$'s and $D$'s separately. If the deleted point is at an end of the row, discard the corresponding connecting edge. Since the map on this row remains unchanged, we get \eqref{ajg:link} again by additivity, unless this row becomes empty, in which case the process stops.

Let $U_n$ denote the sum of all increments \eqref{ajg:strip} up to row $n$, which gives an upper bound of the number of excess deletions. In fact, assign to each connecting edge the nonnegative weight
\[
                  a-\min(\lfloor a\rfloor,D-1).
\]
On a retained connecting edge, this weight is exactly the fractional part of $a$. Since $D'>a$, it remains unchanged upon inheritance. The increase of the weight caused by an increase of the value is at most this increment, and by superadditivity of the minimum, merging does not increase the total weight. When $a\ge D$, discarding this connecting edge costs at least one unit of weight, and so does merging it, since both arguments of the new minimum are greater than the sum of the two original minima by at least one.

Since $|Y|\le s_n/L$ and the $2$-Lipschitz map $\Phi_i$ fixes the origin, these pairwise disjoint domains in each plane are all contained in $D_{4s_n}$. By the Stokes formula and \eqref{ajg:small} we get
\begin{equation}\label{ajg:budget}
     dh\,U_n\le 2\sum_i\lambda_i(D_{4s_n})\le8kb s_n .
\end{equation}

\subsection{Coordinates of all points of contact with the obstacles}

For a compact set $A$, we shall use the estimate of Tolsa \cite[Theorem~1.1]{Tol} $\gamma(A)\le C\gamma(\Phi_i(A))$, which holds uniformly with respect to the mesh. In fact, by \cite[Theorem~1.1 and (2.2)]{TolActa} we get
\[
   \gamma(A)\asymp\sup_\mu
       \frac{\|\mu\|^2}{\|\mu\|+c^2(\mu)}
\]
where the supremum is taken over positive measures on $A$ satisfying $\mu(D(z,r))\le r$, and $c^2$ is the integral of the square of the Menger curvature with respect to $\mu^{\otimes3}$ \cite{Melnikov} (the contribution of the zero measure is zero). Doubling the radius and halving the measure allows the center to be chosen arbitrarily. Now $\nu=(\Phi_i)_\#\mu/2$ is still an admissible measure, and by Chunaev, Mateu and Tolsa \cite[\S15, (15.5)]{CMT} we get $c^2(\nu)\le C(c^2(\mu)+\|\mu\|)$, which holds uniformly for all $2$-bi-Lipschitz maps.

With each point deleted due to an obstacle up to row $n$ as center, take a vertical closed interval of length $h$, and assign it to one of the planes where contact occurs. When $s_n\to s_*>0$, the union $E^*$ of these intervals satisfies
\begin{equation}\label{ajg:red}
            \limsup_{N\to\infty}\gamma(E^*)\le C_k b s_* .
\end{equation}
When $N$ is sufficiently large, since the speed is less than $3/2$, the vertices assigned to the corresponding plane are all mapped into $K_i=E_i\cap\overline D_{2s_*}$, and hence their corresponding intervals are mapped into the closed $h$-neighborhood of this set. It suffices to apply the above comparison estimate, semiadditivity, continuity from above on compact sets and \eqref{ajg:small} at $2s_*$.

\subsection{The outer boundary of the reachable rows}

Stop after row $n$ (this row may be the first empty row). At each step, divide the retained parents into maximal blocks by joining them along the connecting edges satisfying $D'=1+\lfloor a\rfloor$ (equivalently, $D\le2+\lfloor a\rfloor$). At each parent, take a vertical interval of length $h$ centered at $Y_j=hj$. During this step, let the vertical convex hull of the intervals in each block expand in both the upward and downward directions at speed $1/L$. Since $D\ge3$ between two adjacent blocks, the trapezoids obtained in this step are always at a distance at least $h$ from each other. The candidate intervals of length $h$ extend to both ends of each right side. The intervals corresponding to children of the same parent touch each other, while each connecting edge of parents within a block leaves a gap of length $h(D'-1)=h\lfloor a\rfloor$.

Each subsequent left side begins and ends with whole retained intervals on the previously reached right sides. Isolated contact can occur only at an endpoint of a left side, and there a previously reached side already shares a whole interval with this left side, and all the other previously reached sides are separated from that side. Thus each contact has positive length. By induction the interior of this union is connected, and since at most two trapezoids meet at each point, its boundary consists of pairwise disjoint simple polygons. Orient the outermost polygon $\Gamma$ so that the domain is on its left.

The total length of the gaps exposed on $\Gamma$ is at most
\begin{equation}\label{ajg:cuts}
                              hU_n .
\end{equation}
For each gap containing an open interval on $\Gamma$, charge its whole length to the corresponding connecting edge, at a cost of at most $ha$. Each increment is passed on to at most one new connecting edge. In the process of inheritance, the new endpoints are children of the two old endpoints respectively, and merging only enlarges the interval between the two endpoints. Thus, if the same increment pays for two such gaps, the ancestors in the earlier row of the two candidate points adjacent to the later gap must lie strictly on the two sides of the earlier open gap respectively. Trace the two chains of ancestors back to their last common ancestor. After separation, since the parent is unique and the parent index is nondecreasing, we see by linear interpolation that these two chains always keep their strict order. Both chains lie in the above trapezoids, and the vertical connecting segment at the later time lies on a right side. Together they form a Jordan curve in this union of trapezoids, whose bounded interior contains the earlier open gap. Hence this gap cannot intersect the outer boundary in an open line segment. This proves \eqref{ajg:cuts}.

\subsection{Width and the choice of endpoints}

Write $W_n=h\,\#S_n$ and $z=x+\mathrm i y=s+\mathrm i Y$. On the expanding oblique sides we have $dy=-|dx|/L$, while the left sides point downwards. Each nonterminal retained interval is covered by a subsequent left side. Thus the upward sides consist of obstacle intervals, terminal intervals of total length at most $W_n$, intervals corresponding to excess deletions and gaps. By \eqref{ajg:cuts} and the estimate of the number of deletions, the total length spent on the latter two kinds together with the root interval is at most
\begin{equation}\label{ajg:rest}
                         h+2h U_n.
\end{equation}

Along $s_n\to s_*>0$, apply Theorem~\ref{ascx:cut} to $E^*$ in \eqref{ajg:red}, taking $\delta=1/(8L)$, $\xi=h$. Then $H=0$ on the obstacle intervals. On the expanding oblique sides and the downward connecting segments, we have
\[
 \Im(H\,dz)=\Re H\,dy+\Im H\,dx\le-c_L|H|\,|dz| .
\]
Applying the Stokes formula in the interior of $\Gamma$ gives $|\int_\Gamma H\,dz|\le
2\|\partial_{\bar z}H\|_1$, and hence by \eqref{ajg:rest} we get
\begin{equation}\label{ajg:cost}
 \int_\Gamma |H|\,|dz|\le C_L(W_n+h+hU_n+\|\partial_{\bar z}H\|_1).
\end{equation}

On the other hand, we have
\[
 s_n/4\le\gamma(\Gamma)\le C\Big(\gamma(E')+
                              \int_\Gamma |H|\,|dz|\Big).
\]
In fact, let $\Phi(\zeta)=a\zeta+O(1)$ (where $a>0$) map $|\zeta|>1$ conformally onto the exterior of this polygon. Taking $1/\Phi^{-1}$ extended by zero in the interior as a test function, we get $a\le\gamma(\Gamma)$. For any two distinct points $p,q\in\Gamma$, the function $a/(\Phi(1/z)-p)$ has derivative one at zero and omits the value $a/(q-p)$, so by the Koebe one-quarter theorem we get $s_n\le\operatorname{diam}\Gamma\le4a$. For the upper bound, since $H=1$ on the respective arcs of $\Gamma\setminus E'$, it suffices to cover each of these arcs by a disk with the arc length as radius and then apply semiadditivity.
Combining \eqref{ajg:red}, \eqref{ajg:budget} and \eqref{ajg:cost}, we get
\[
             \liminf W_n\ge
                      (c_L-C_{k,L,d} b)\,s_* .
\]
Choose $b$ such that $c_L-C_{k,L,d}b\ge c_L/2$ and $8kbL\le d$. Before $3s_n/2$ reaches the distance of any obstacle from the origin, at least one new candidate point is added in each row, and by \eqref{ajg:budget} we get $\#S_n\ge1+n-U_n\ge1+n/2$. Thus the first empty row cannot satisfy $s_n\to0$, and by the above width estimate, it cannot have a positive limiting time either. The same compactness argument shows that when the mesh is sufficiently fine, we have $W_n\ge c'_Ls_n$ uniformly on $[\sigma,1]$.

\begin{proof}[Last part of the proof of Theorem~\ref{ajg:main}]
By outer regularity, fix open sets $O_i\supset N_i$ of area $<\delta_*$ independent of the mesh.
At least $(1-\sigma)N$ rows satisfy $s_n\in[\sigma,1]$, and each row has at least $c'_L\sigma/h$ retained points. Since $N=2/(Lh)$, this gives at least $c_{L,\sigma}h^{-2}$ retained points, where $c_{L,\sigma}=2c'_L\sigma(1-\sigma)/L$. These points in $(s,Y)$ are at pairwise distances at least $h$ (also between different rows, since the time step is $Lh/2$). Since the final map $\Phi_i$ keeps the images of all the preceding rows unchanged, the corresponding endpoints of these points in each plane are at pairwise distances at least $h/2$.
In each plane, the number of pairwise disjoint disks centered at the endpoints and of radius $h/5$ that can be contained in $O_i$ is less than $25\delta_*/(\pi h^2)$. As long as we choose $25k\delta_*<\pi c_{L,\sigma}$, we can get a retained point such that the distance of its endpoint in each plane to $O_i^c$ is at most $h/5$.

Extend the control by zero and continue the motion up to time one. Take a subsequence such that $s_n\to T$, the controls converge weak-star in $L^\infty$, and the paths with a uniform Lipschitz constant converge uniformly. Since $1/G_i$ along the paths converge uniformly, we can pass to the limit in the integral equations. The endpoints of the resulting paths at time $T$ all lie in $O_i^c$. Up to time $s_n$, each path is always at a distance at most $3Lh/4$ from a retained vertex lying outside $E_i$, from which the closed constraint up to time $T$ follows.
\end{proof}

\section{Disk limits and the logarithmic Jacobian}\label{ltwo:arc}

This appendix proves the disk criterion for Theorem~\ref{log:finite} and the test on a
family of transverse germs in Lemma~\ref{log:arcjac}.
The algebraic test will use finitely many Taylor
coefficients, but its output preserves the whole
prescribed branch, including its lift.

\subsection{The disk criterion}

Let $X\subset\PP^N_\C$ be smooth integral and
projective, and $\Delta\subsetneq X$ a nonempty closed
subscheme. Fix homogeneous equations
$P_1,\ldots,P_a$ generating the affine cone ideal
of $X$ and positive-degree homogeneous forms
$G_1,\ldots,G_b$ cutting out the cone of $\Delta$ on
it, including the vertex. Take a holomorphic germ
$h:(\C,0)\to X$, represented on a disk,
generically outside $\Delta$ with
$h(0)\in \Delta$. Prescribe a holomorphic lift $F_0$
with $F_0(0)\ne0$. Use projective area.

\begin{theorem}\label{ltwo:main}
The following properties are equivalent.
\begin{enumerate}[leftmargin=*]
\item There are maps $h_n$ from a fixed disk into
$X\setminus \Delta$ of locally uniformly bounded area
converging to $h$ locally uniformly on an open concentric
annulus in this disk of definition of $h$.
\item There exist integers $d\ge0$, $M\ge1$ and a vector
$F\in\C[[z,t]]^{N+1}$ satisfying
\begin{equation}\label{ltwo:target}
 \begin{split}
 P_i(F)&=0\quad(1\le i\le a),\qquad
            F(z,0)=z^d F_0(z),\\
 t^M&\in (G_1(F),\ldots,G_b(F)) .
 \end{split}
\end{equation}
\item For some integer $d\ge0$ the jet of $z^dF_0$ satisfies
the finite test of \S\ref{ltwo:test}.
\end{enumerate}
Whenever these hold one may choose $F$ and the
ideal identity convergent on a small bidisk.
The maps $[F(\cdot,t)]$ for $t\ne0$ then converge
to $h$ locally uniformly off zero on a fixed
smaller disk and have uniformly bounded area there.
\end{theorem}

When $\Delta$ is an effective Cartier divisor, the exponent $d$ in \eqref{ltwo:target} must be positive. Otherwise one entry of $F$ is a unit and $[F]$ is a morphism on the entire formal local scheme. The pullback of a local equation of $\Delta$ is then a nonunit dividing $t^M$, so it vanishes modulo $t$. This contradicts the generic avoidance of $\Delta$ by $h$.

\begin{lemma}\label{ltwo:lifts}
Let $h_n$ be holomorphic maps of a fixed disk to $\PP^N$, with locally uniformly bounded area, converging locally uniformly to a holomorphic map $h$ on an open concentric annulus in the disk. Suppose that $h$ is holomorphic on the whole disk. For any local holomorphic lift $F_0$ of $h$ with $F_0(0)\ne0$, on a smaller disk about zero there are, after extraction, lifts $F_n$ without common zeros converging locally uniformly to $z^dF_0(z)$ for some $d\ge0$.
\end{lemma}
\begin{proof}
Take a linear form $L$ nonzero at $h(0)$, and
a circle within the annulus avoiding the isolated
zeros of $L$ along $h$. On a smaller collar $h_n$
eventually enjoy the same avoidance with convergence
of derivatives. The number of zeros of $h_n^*L$
inside the circle is bounded. Poincar\'e--Lelong
computes it as the area inside plus the boundary
integral of $d^c\log\|L(h_n)\|$ using the projective
norm. Both terms are bounded.

The monic polynomials $B_n$ of these zeros, with
multiplicities, have fixed degree after extraction
and converge to a monic polynomial $B$. The vectors
$\widetilde F_n=B_n\,h_n/L(h_n)$ are independent
of the local lifts used in the quotient. They are
holomorphic and nonvanishing on the closed disk
after cancellation. By convergence on the circle
and the maximum principle they converge on the
disk to a holomorphic vector $\widetilde F$
representing $h$ where nonzero, first on a collar
and then everywhere by the identity theorem.
Near zero $\widetilde F=z^d u F_0$ with $u$ a
holomorphic unit. Divide all lifts by that fixed
unit on a smaller disk.
\end{proof}

The same proof only requires bounded hyperplane
count inside one such circle. Annular convergence
alone does not bound this count for the given
sequence. In the blowup of $\PP^1\times\PP^1$ at
$(0,0)$ the disks lifting $(z,e^{-n^2}z^{-n})$
miss the exceptional divisor and converge on
punctured compact sets to the strict transform
of $(z,0)$. Their second projections have $n$
poles counted with multiplicity at zero. In the
bounded area setting Gromov convergence away from
a locally finite bubble set supplies the annulus.

\subsection{A finite jet test}\label{ltwo:test}

Put $F_*=z^d F_0$ and let $r$ be the codimension of
the cone of $X$. Choose $r$ equations, relabeled
$P_1,\ldots,P_r$, and $r$ variables such that the
corresponding Jacobian minor $J$ is nonzero at the
generic point of $F_*$. For $r=0$ put $J=1$.
The cone is smooth away from the vertex. There
is a polynomial $L_0$ nonzero at the generic point
of this arc with
\begin{equation}\label{ltwo:localization}
        L_0 P_i\in(P_1,\ldots,P_r)\quad(1\le i\le a).
\end{equation}
Indeed the chosen equations generate the cone ideal
locally there by the conormal criterion. Choose
$L_0$ from a fixed finite generating list of the
corresponding colon ideal.

Pick $G$ among the $G_j$ nonzero at the generic
point and put $H=JG$, $e=\ord_z H(F_*)\ge1$.
Consider coefficient space of pairs $(Q,A)$ with
$Q$ monic of degree $e$ in $z$ and $A$ an
$(N+1)$-tuple of polynomials of degrees $<3e$.
Define the locally closed set $\mathcal U_e$ by
\begin{align}
       Q^3\mid P_i(A)&\quad(1\le i\le a),\qquad
                       Q\mid H(A),\label{ltwo:relations}\\
       (Q,G_1(A),\ldots,G_b(A))&=(1)
                              \quad\text{in }\C[z].\label{ltwo:avoid}
\end{align}
The divisibilities are closed by monic division.
For \eqref{ltwo:avoid} the multiplication map
$(\C[z]/Q)^b\to\C[z]/Q$ with entries $G_j(A)$
must have full rank, an open condition.

The finite test is
\begin{equation}\label{ltwo:closure}
       (z^e,F_*\bmod z^{3e})\in\overline{\mathcal U_e},
\end{equation}
with Zariski closure in coefficient space. Include
the order tests on $H(F_*)$ and $L_0(F_*)$,
prescribing a finite order for the latter.
Together they involve only a finite jet. All choices
form a countable list, including $d,e$ and the
auxiliary order. The definitions work over any
characteristic zero field using geometric closure.

\begin{proof}[Necessity for disk limits]
Use Lemma~\ref{ltwo:lifts}. On a sufficiently small
closed disk, $H(F_*)$ has no zero except at zero.
For large $n$, $H(F_n)$ has exactly $e$ zeros
there tending to zero. Write $Q_n$ for their
monic polynomial. Let $A_n$ be the remainder
of $F_n$ modulo $Q_n^3$. It converges coefficientwise
to $F_*\bmod z^{3e}$. Indeed on the boundary
$|\zeta|=r_0$ the formula is
\[
 A_n(z)=\frac{1}{2\pi i}
   \int_{|\zeta|=r_0}
     \frac{F_n(\zeta)}{Q_n(\zeta)^3}
     \frac{Q_n(\zeta)^3-Q_n(z)^3}{\zeta-z}\,d\zeta .
\]
Cauchy's formula shows that $F_n-A_n$ is divisible
by $Q_n^3$ as a holomorphic vector. Hence
\eqref{ltwo:relations} holds with multiplicities.
Since $[F_n]$ avoids $\Delta$ and $F_n$ has no common
zero, \eqref{ltwo:avoid} holds. The ordinary limit
implies \eqref{ltwo:closure}.
\end{proof}

\begin{proof}[Necessity for formal maps]
Suppose \eqref{ltwo:target} over a field of characteristic
zero. Formal Weierstrass preparation in $z$ gives
$H(F)=Q U$ with $U$ a unit and $Q$ monic of degree
$e$, specializing to $z^e$. Divide $F$ by $Q^3$
to get $A$. Then \eqref{ltwo:relations} follows by
uniqueness of remainders. Modulo $Q$ the identity
for $t^M$ gives \eqref{ltwo:avoid} over the Laurent
series field, since the formal quotient by $Q$
is finite free with basis $1,\ldots,z^{e-1}$.
Specialization yields \eqref{ltwo:closure}.
\end{proof}

\subsection{Restoring the entire special fiber}

\begin{prop}\label{ltwo:lift}
Let $k$ be a characteristic zero field of definition
of the equations and of the prescribed formal arc.
Condition \eqref{ltwo:closure} produces \eqref{ltwo:target}
over $k'[[z,t]]$ for a finite extension $k'/k$.
Over $\C$ an analytic input gives a convergent
choice of all the series.
\end{prop}
\begin{proof}
Select an algebraic arc $(Q(t),A(t))$ through
the point of \eqref{ltwo:closure} with generic point
in $\mathcal U_e$. To see existence, work first
over an algebraic closure and choose an irreducible
component of the closure through this point with
dense good open. In a finite Noether normalization
to affine space of dimension $l$, the complement
of the good open has image of dimension $<l$.
Pull back a line through the given image point
not contained in this bad image. Every component
through the original point has dimension one by
finiteness and the dimension bound for $l-1$
equations, and dominates the line. Normalize such
a curve and take a local \'etale parameter $t$ at
a point above the prescribed one. The case of a
good point itself allows a constant arc. The
finite algebraic data and the selected point
descend to a finite extension $k'$. Completion
at the smooth point gives the series in $k'[[t]]$,
convergent for complex data.

Write $A_0=A(0)$, where this evaluation is in
the parameter $t$, and set
\[
      \widetilde F=A+Q^3\,\frac{F_*-A_0}{z^{3e}}.
\]
Then $\widetilde F(z,0)=F_*$ and
\[
     P_i(\widetilde F)=Q^3 C_i,\qquad
                  H(\widetilde F)=Q U ,
\]
with $C_i(z,0)=0$ and $U(0,0)\ne0$. These identities
follow from \eqref{ltwo:relations}, the order $e$ and
polynomial differences. Let $B$ be the selected
Jacobian matrix evaluated at $\widetilde F$, and
$\iota$ the inclusion of its chosen variable slots.
For an $r$-vector $V$ put
\[
     F=\widetilde F+
           Q^2G(\widetilde F)\,\iota(\operatorname{adj}(B)V).
\]
After division by $Q^3$ the first $r$ equations
become
\[
                C+U V+Q\,\mathcal R(z,t,V)=0
\]
where $\mathcal R$ is polynomial with all terms
of degree at least two in $V$. Indeed the linear
term uses $B\operatorname{adj}(B)=J(\widetilde F)I_r$ and all
terms of order at least two contain $Q^4$. The
implicit function theorem gives a unique solution
with $V(0,0)=0$ and then $V(z,0)=0$ by uniqueness.
This works formally or analytically. For $r=0$
omit the correction. As $L_0(F)$ remains nonzero
modulo $t$, \eqref{ltwo:localization} gives all the
other equations in the power series domain.

The full rank test gives a nonzero maximal minor
$L(t)$ of the multiplication matrix modulo $Q$.
Applying the adjugate to the vector of the constant
polynomial one gives
\[
           L(t)\in(Q,G_1(A),\ldots,G_b(A)).
\]
Write $L(t)=t^M u(t)$ with $u(0)\ne0$, increasing
the exponent by multiplication if necessary.
We have $F\equiv A\bmod Q$ and
$H(F)=Q(U+O(Q))$ by the order of the correction.
Consequently $Q$ is in the ideal generated by
$G(F)$, since $H=JG$. The desired identity
\eqref{ltwo:target} follows, also in the convergent
ring for analytic input.
\end{proof}

\begin{proof}[Completion of Theorem~\ref{ltwo:main}]
The necessity proofs and Proposition~\ref{ltwo:lift}
give the equivalence once we recover actual disks
from the analytic choice. For small $t\ne0$,
\eqref{ltwo:target} precludes both a common zero and
a point of the cone over $\Delta$ everywhere on a fixed
small closed disk. Away from zero the lifts converge
to $F_*$ with all derivatives. The projective area
of each disk is the integral of $dd^c\log\|F\|$
for the Euclidean vector norm, uniformly bounded
by the boundary integral since $F_*$ is nonzero
on the circle. This proves the claim.
\end{proof}

\subsection{Families and a logarithmic Jacobian}

Let $T$ be an integral complex variety, smooth
on the parameter open considered. Let $h(z,b)$,
$b\in T$, be a family of disk germs centered on
$\Delta$, generically leaving $\Delta$, holomorphic in local
complex coordinates. Assume their lifted Taylor
coefficients in $z$ are rational functions on $T$,
regular where the jets are evaluated. It suffices
that this hold on a nonempty Zariski open after
choosing an affine coordinate on the target and
normalizing one lift entry to one. One example
is the spatial projection from a flow box of an
algebraic vector field with initial points on an
algebraic transversal. Indeed if $V$ generates
the flow and $u$ is an affine coordinate function,
the coefficients are $(V^j u)|_T/j!$. Localizing
to a regular chart around a general point of
the transversal makes each finite list regular.

\begin{cor}\label{ltwo:generic}
The parameters satisfying Theorem~\ref{ltwo:main} form,
on the domain of the family, the intersection with
a countable union of constructible sets. If they
are not contained in a countable union of proper
algebraic subsets, then \eqref{ltwo:target} holds for
the generic arc over a finite extension of
$k=\C(T)$.
\end{cor}
\begin{proof}
For each choice of discrete indices the order
conditions are locally closed jet conditions, and
\eqref{ltwo:closure} pulls back a fixed closed algebraic
set by a finite jet map. For the generic assertion we may remove the
countably many proper loci of indeterminacy. One constructible set
must have dense closure, so it contains the generic
point. Apply Proposition~\ref{ltwo:lift} over $k$.
\end{proof}

\begin{lemma}\label{log:arcjac}
Assume the generic conclusion of Corollary~\ref{ltwo:generic}.
Let $X$ be a surface, $\Delta$ a reduced effective Cartier
divisor, and
\[
             s(K_X+\Delta)=H_0+E
\]
with $s>0$ integral, $H_0$ ample and $E$ effective.
Let $\sigma_\Delta$ be the canonical section of the
boundary and fix the indicated line bundle isomorphism.
For any section $\sigma$ of $\OO_X(E)$ evaluate
it as a meromorphic $s$-canonical tensor with
values in $\OO_X(-H_0)$ by dividing by the
$s$th power of the boundary section. For two
regular source fields $U_1,U_2$, the expression
\begin{equation}\label{ltwo:jacexp}
 \left(\frac{\sigma}{\sigma_\Delta^s}\right)(h)
      \big((dh(U_1)\wedge dh(U_2))^{\otimes s}\big)
\end{equation}
has no pole along $z=0$. This includes one
flow direction and one arbitrary transverse
derivative. If the cone embedding used in the
test is given by $H_0$, the order there is at
least $d$, with $d$ from that test.
\end{lemma}

\begin{proof}
First let $H_0$ be very ample and use its projective
embedding in the disk criterion. When the embedding is different, we use the
last paragraph of the proof instead.

Let $k'/\C(T)$ be the finite extension and put
$A=k'[[z,t]]$, $U=\operatorname{Spec} A\setminus\{(z,t)\}$.
The formal vector $F$ of \eqref{ltwo:target} defines
a morphism $\widetilde h:U\to X\setminus \Delta$.
Indeed wherever $t$ is invertible this follows
from the ideal identity. At the remaining point
$(t)$ it follows from the generic value of the
prescribed special fiber. The vector $F$
trivializes $\widetilde h^*\OO_X(-H_0)$ on $U$
when this is the chosen embedding line.

Choose a rational frame of derivations on $T$
at its generic point. Each derivation of $\C(T)$
over $\C$ extends uniquely to $k'$ by separability.
Extend coefficientwise to $A$ killing $z,t$
and also use $\partial_z$ killing $k'$ and $t$.
These are derivations of $A$ and all its localizations.
They preserve $(t)$, and on specialization their
action on the prescribed series agrees with the
derivatives of the family. There is no requirement
that a selected algebraic branch of the deformation
be single-valued on all of $T$.

Evaluate \eqref{ltwo:jacexp} on $U$ for any two
of these derivations, with $\widetilde h$ replacing
$h$. It is a regular section on $U$ because the
map avoids $\Delta$ there. In the frame $F$ its scalar
coefficient lies in $\Gamma(U,\OO_U)=A$ by normality
and the missing point having codimension two.
Restricting to $(t)$ gives the original expression
in the frame $F_0$, now with coefficient
$z^d$ times an element of $k'[[z]]$.
The coefficient of the original expression lies
in $\C(T)((z))$, so the order bound descends.
By multilinearity the regularity conclusion holds
for all regular input fields. Vanishing of the
negative Laurent coefficients over $\C(T)$
is exactly absence of a divisorial pole along
$z=0$ on the family.

For an arbitrary embedding choose a positive
integer $a$ with $aH_0$ very ample and a section
$\tau$ of $aH_0$ nonzero at the generic center
$h(0,b)$. Multiply the $a$th power of the evaluated
tensor by $\widetilde h^*\tau$. The result is a
regular scalar on $U$, hence lies in $A$.
At $t=0$ the factor $\tau(h)$ is a unit at $z=0$.
The $a$th power of the original coefficient has
nonnegative order, as desired.
\end{proof}

The conclusion concerns the indicated prime.
At a special parameter where further components
of $h^{-1}\Delta$ occur, apply the test separately to
each possible polar prime. Once every divisorial
pole is removed, normality gives regularity
across their intersections.

\subsection{Fixed lifts and a single coefficient ring}

\begin{prop}\label{ltwo:spread}
Assume \eqref{ltwo:closure} over a field $k$ of
characteristic zero, the fraction field of a domain
$R_0$ of finite type over $\mathbb Z$. Suppose all the
chosen input polynomials have coefficients in
$R_0$ and $F_0\in R_0[[z]]^{N+1}$ is a prescribed
primitive lift. After localizing $R_0$ at one
nonzero element and passing to a finite \'etale
domain $R$ over it, there is an identity
\begin{equation}\label{ltwo:spreadout}
    P_i(F)=0,\qquad F(z,0)=z^d F_0(z),\qquad
            \sum_j C_j(z,t)G_j(F)=t^M
\end{equation}
with all coefficients of $F,C_j$ in $R$.
In particular these identities hold after any
ring homomorphism from $R$, including to truncated
Witt rings.
\end{prop}
\begin{proof}
The curve in Proposition~\ref{ltwo:lift}, its smooth
point, parameter and regular coordinate functions
are defined over a finite separable extension of
$k$. By a primitive element, clearing denominators
and inverting the discriminant, realize this
field as the fraction field of a finite \'etale
domain over a localization of $R_0$. Any further
finite list of denominators upstairs can be inverted
by inverting their nonzero norms downstairs.

Only finitely many denominators are needed for
the power series coefficients of the selected
arc. Indeed the \'etale parameter at the chosen
smooth point presents a neighborhood by polynomial
equations with invertible Jacobian in the remaining
variables, after shrinking. Include all coefficients
of this presentation, the point, local expressions
of the chosen functions and the inverses of the
nonzero denominators and of that Jacobian at
the point. The formal implicit recursion uses
only this fixed inverse matrix at every order.
Thus $Q,A$ have series coefficients in the same
ring. This argument applies to a constant arc
as well.

The formula for $\widetilde F$ only shifts
indices of the prescribed series. Polynomial
division by monic polynomials introduces no
denominators, and the divisibilities after
adding the tail use polynomial differences.
Invert $U(0,0)$ and the leading nonzero coefficient
of the chosen minor $L(t)$. The second formal
implicit recursion and the adjugate identity
give all coefficients of $F$ and of the witnesses
$C_j$ in that ring. Equations for the remaining
$P_i$ hold in the fraction field and thus already
coefficientwise in the domain. This gives
\eqref{ltwo:spreadout} as actual series identities
before any specialization to rings with nilpotents.
\end{proof}

\paragraph{A prescribed algebraic branch.}
Suppose the principal disk lies on an algebraic
curve with normalization map $\nu:C\to X$.
At the chosen point $c\in C$ fix an algebraic
uniformizer $w$ and let $w=z^\ell$ for a positive
ramification order $\ell$. For a nonconstant
analytic germ factoring through this branch, the
normalization lift extends at the center by
finiteness. Its pullback of $w$ is a power of
a local parameter times a unit. Absorb a holomorphic
$\ell$th root of this unit into the disk coordinate
before applying the criterion. Bounded area and
annular approximation survive this operation for
the punctured convergence furnished by
Theorem~\ref{ltwo:main}. Take the prescribed affine lift
of $\nu$ given by one nonzero projective coordinate.
At the smooth point the map $w$ is \'etale.
Spreading its finite presentation as above provides
a finite type input ring for the exact lift
$F_0(z)=F_\nu(z^\ell)$. The expansion is that of
the fixed branch, with the selected parameter,
after specialization as well. The same construction
works on an open parameter family once the input
coefficients are defined over one such domain.

\paragraph{Compatibility with a fixed Witt lift.}
Fix a specialization of the localized input ring
$R_0$ to $W_n(\kappa)$ for a perfect residue field
$\kappa$ of positive characteristic. Choose a
geometric point in the fiber of the finite \'etale
extension, over a finite separable extension
$\kappa'/\kappa$ if necessary. Formal \'etaleness
lifts this point uniquely to a map
$R\to W_n(\kappa')$ over the given map, since the
residue kernel is nilpotent. A compatible system
of base lifts admits compatible lifts using the
same residue point. Consequently the special fiber
in \eqref{ltwo:spreadout} agrees with the given model
of $C\to X$ and the chosen parameter after base
change. The lift of the base data must factor
through the indicated localization. Arbitrary
unrelated lifts of the input polynomials need
not preserve the identities.

\section*{Origin of the Research and Use of Artificial Intelligence}
\markright{Origin of the Research and Use of Artificial Intelligence}
\addcontentsline{toc}{part}{Origin of the Research and Use of Artificial Intelligence}
The announcement of Levent Alp\"oge and the recent work of OpenAI on the $abc$ conjecture and Vojta's conjecture \cite{WCA,WCV} led us to wonder whether the Green--Griffiths--Lang conjecture might be a simple consequence of these advances.

We asked GPT-6.3 to study the papers of OpenAI and to explore how these advances might be combined with ideas from our earlier work on the Kobayashi conjecture \cite{GHX}. With its help, we first obtained a proof in the compact case. At the request of Bin Guo, GPT-6.3 generated the first draft on December 13, 2026.

We then spent some time digesting the proof and came to understand why it could not be extended directly to higher dimensions. On the other hand, we felt that the same ideas should work for surfaces of log general type. Our first attempts were unsuccessful. After about a week of effort, again with the help of GPT-6.3, we obtained a proof of the logarithmic Green--Griffiths--Lang conjecture for surfaces.

The passage from \emph{very general} to \emph{general} in the Kobayashi conjecture in dimension two (Theorems~\ref{wc:compact} and~\ref{wc:complement}) was inspired by the recent work of Xie and Zhao \cite{XZ}. Following their idea, we sought a uniform bound for the degrees of exceptional curves in families. We obtained such a bound (Lemma~\ref{wc:uniform}) thanks to a recent result of OpenAI \cite[Proposition~14.2]{WCV}.

We have circulated the projective version among several experts in the field to discuss the proof and the prospects of extending it to higher dimensions. We thank Yun-Heng Du for sharing with us some materials on recent advances by OpenAI, Mihai P\u{a}un for encouraging us to post the first version of this paper on arXiv, and Shengyuan Zhao for drawing our attention to several arguments in the literature which deserve particular care.

We later used GPT-6.3 to revise the manuscript and improve the exposition.

\par\bigskip
\begingroup\small
\noindent\textsc{Bin Guo and Lei Hou}\par\nobreak
\noindent Academy of Mathematics and Systems Science, Chinese Academy
of Sciences, Beijing 100190, China\par\nobreak
\noindent\href{mailto:guobin181@mails.ucas.ac.cn}{\texttt{guobin181@mails.ucas.ac.cn}}
\quad\href{mailto:houlei@amss.ac.cn}{\texttt{houlei@amss.ac.cn}}
\par\medskip
\noindent\textsc{Song-Yan Xie}\par\nobreak
\noindent State Key Laboratory of Mathematical Sciences, Academy of
Mathematics and Systems Science, Chinese Academy of Sciences,
Beijing 100190, China\par\nobreak
\noindent School of Mathematical Sciences, University of Chinese
Academy of Sciences, Beijing 100049, China\par\nobreak
\noindent\href{mailto:xiesongyan@amss.ac.cn}{\texttt{xiesongyan@amss.ac.cn}}
\par\endgroup

\begin{thebibliography}{999}\raggedright\setlength{\itemsep}{3pt plus .7pt minus .5pt}
\markright{References}
\addcontentsline{toc}{part}{References}
\bibitem{AB} M. Ab\'ert and I. Biringer,
\href{https://doi.org/10.2140/gt.2022.26.2295}
{\emph{Unimodular measures on the space of all Riemannian manifolds}},
Geom. Topol. 26 (2022), 2295--2404.

\bibitem{AbrOort} D. Abramovich and F. Oort,
\emph{Stable maps and Hurwitz schemes in mixed characteristic},
\href{https://arxiv.org/abs/math/9808074}{arXiv:math/9808074} (1998).

\bibitem{Ahl} L. Ahlfors,
\href{https://doi.org/10.1007/BF02420945}
{\emph{Zur Theorie der \"Uberlagerungsfl\"achen}},
Acta Math. 65 (1935), 157--194.

\bibitem{Red} Anonymous, \emph{Reduction of singularities of
foliations in characteristic zero}. Machine-generated exposition
of the resolution project, 8 December 2026,
\href{https://www.math.ias.edu/~bhatt/resolutions/res-foliations-2026-12-08.pdf\#page=26}{\S7}.
See also the
\href{https://www.math.ias.edu/~bhatt/resolutions/index.html}
{distribution note of B. Bhatt and J. Koll\'ar}.

\bibitem{RedLean} Anonymous, \emph{Resolution}, Lean 4.33.1 project,
December 2026,
\href{https://www.math.ias.edu/~bhatt/resolutions/index.html}
{distributed by B. Bhatt and J. Koll\'ar}.
See the theorem
\href{https://github.com/CBirkbeck/resolutionOfSingularities/blob/f9d0f3ea45aac15c4ff1b89bf742a005a3d52b92/Foliation/Theorems/FoliationsByCurves.lean\#L15}
{\texttt{foliationByCurvesReduction}}
in \texttt{Foliation.Theorems} and its
\href{https://github.com/CBirkbeck/resolutionOfSingularities/blob/f9d0f3ea45aac15c4ff1b89bf742a005a3d52b92/Foliation/Statement/CurvesReduction.lean\#L32-L79}
{formal statement} (source mirror).
See also \emph{An overview of the Resolution Lean project:
statements and structure of the proofs},
\href{https://www.math.ias.edu/~bhatt/resolutions/overview-2026-12-07.pdf\#page=100}
{Definition~13.2.1(b)} and
\href{https://www.math.ias.edu/~bhatt/resolutions/overview-2026-12-07.pdf\#page=102}
{\S13.5, Theorem~D}.

\bibitem{Balder} E. J. Balder,
\href{https://webspace.science.uu.nl/~balde101/lyoungm.pdf}
{\emph{Lectures on Young measures}}, Cahiers de Math\'ematiques
de la D\'ecision 9517, CEREMADE, Universit\'e Paris-Dauphine, 1995.

\bibitem{BR} T. Bergkvist and H. Rullg{\aa}rd,
\href{https://doi.org/10.4310/MRL.2002.v9.n2.a3}
{\emph{On polynomial eigenfunctions for a class of differential
operators}}, Math. Res. Lett. 9 (2002), 153--171.

\bibitem{Bloch} A. Bloch,
\emph{Sur les syst\`emes de fonctions uniformes satisfaisant
\`a l'\'equation d'une vari\'et\'e alg\'ebrique dont
l'irr\'egularit\'e d\'epasse la dimension},
\href{https://www.numdam.org/item/JMPA_1926_9_5__19_0/}
{J. Math. Pures Appl. (9) 5 (1926), 19--66}.

\bibitem{Blocki} Z. B{\l}ocki,
\href{https://doi.org/10.1007/s00222-012-0423-2}
{\emph{Suita conjecture and the Ohsawa--Takegoshi extension theorem}},
Invent. Math. 193 (2013), 149--158.

\bibitem{Bog} F. A. Bogomolov,
\href{https://www.mathnet.ru/php/archive.phtml?jrnid=dan\&option_lang=eng\&paperid=41270\&wshow=paper}
{\emph{Families of curves on a surface of general type}},
Dokl. Akad. Nauk SSSR 236 (1977), 1041--1044.

\bibitem{BogTensor} F. A. Bogomolov,
\href{https://doi.org/10.1070/IM1979v013n03ABEH002076}
{\emph{Holomorphic tensors and vector bundles on projective
varieties}}, Math. USSR-Izv. 13 (1979), 499--555.

\bibitem{BB} J. Borcea and R. B{\o}gvad,
\href{https://doi.org/10.2140/pjm.2009.240.231}
{\emph{Piecewise harmonic subharmonic functions and positive
Cauchy transforms}}, Pacific J. Math. 240 (2009), 231--265.

\bibitem{Brody} R. Brody, \href{https://doi.org/10.2307/1998216}
{\emph{Compact manifolds and hyperbolicity}},
Trans. Amer. Math. Soc. 235 (1978), 213--219.

\bibitem{BrotSurf} D. Brotbek,
\href{https://doi.org/10.1112/S0010437X13007458}
{\emph{Hyperbolicity related problems for complete intersection varieties}},
Compos. Math. 150 (2014), 369--395.

\bibitem{BrotSym} D. Brotbek,
\href{https://doi.org/10.1007/s00208-015-1332-7}
{\emph{Symmetric differential forms on complete intersection varieties
and applications}}, Math. Ann. 366 (2016), 417--446.

\bibitem{Brot} D. Brotbek,
\href{https://doi.org/10.1007/s10240-017-0090-3}{\emph{On the
hyperbolicity of general hypersurfaces}},
Publ. Math. Inst. Hautes \'Etudes Sci. 126 (2017), 1--34.

\bibitem{BrotDar} D. Brotbek and L. Darondeau,
\href{https://doi.org/10.1007/s00222-017-0782-9}
{\emph{Complete intersection varieties with ample cotangent bundles}},
Invent. Math. 212 (2018), 913--940.

\bibitem{BrunB} M. Brunella,
\href{https://www.numdam.org/item/SB\_2000-2001\_\_43\_\_39\_0/}
{\emph{Courbes enti\`eres dans les surfaces alg\'ebriques complexes}},
S\'eminaire Bourbaki, exp.~881, Ast\'erisque 282 (2002), 39--61.

\bibitem{BrunProj} M. Brunella,
\href{https://doi.org/10.1215/kjm/1250281996}
{\emph{On the plurisubharmonicity of the leafwise Poincar\'e
metric on projective manifolds}}, J. Math. Kyoto Univ. 45 (2005), 381--390.

\bibitem{Brun} M. Brunella,
\href{https://doi.org/10.1007/978-3-642-13171-4_3}{\emph{Uniformisation of
foliations by curves}}, in \emph{Holomorphic dynamical systems}, Lecture Notes in Mathematics 1998, Springer, Berlin, 2010, 105--163.
Preprint \href{https://arxiv.org/abs/0802.4432}{arXiv:0802.4432}.

\bibitem{Cadorel} B. Cadorel, \emph{Generalized algebraic Morse
inequalities and Hasse--Schmidt jet differentials},
\href{https://arxiv.org/abs/2604.19207v1}{arXiv:2604.19207v1}
(2026).

\bibitem{Campana} F. Campana,
\href{https://doi.org/10.5802/aif.2027}
{\emph{Orbifolds, special varieties and classification theory}},
Ann. Inst. Fourier (Grenoble) 54 (2004), 499--630.

\bibitem{CDDR} F. Campana, L. Darondeau, J.-P. Demailly and E. Rousseau,
\href{https://doi.org/10.5802/ahl.197}
{\emph{On the existence of logarithmic and orbifold jet differentials}},
Ann. H. Lebesgue 7 (2024), 1--67.

\bibitem{Cartan} H. Cartan,
\emph{Sur les z\'eros des combinaisons lin\'eaires de $p$ fonctions
holomorphes donn\'ees}, Mathematica (Cluj) 7 (1933), 5--31.

\bibitem{ChenLog} X. Chen,
\href{https://doi.org/10.1142/S0219199704001422}
{\emph{On algebraic hyperbolicity of log varieties}},
Commun. Contemp. Math. 6 (2004), 513--559.
We use the numbering in \href{https://arxiv.org/abs/math/0111051v2}{arXiv:math/0111051v2}.

\bibitem{CHSX} Z. Chen, D. T. Huynh, R. Sun and S.-Y. Xie,
\href{https://doi.org/10.1007/s11425-023-2402-0}
{\emph{Entire holomorphic curves into $\PP^n(\C)$ intersecting
$n+1$ general hypersurfaces}}, Sci. China Math. 68 (2025), 2847--2866.

\bibitem{Chern} S.-S. Chern,
\href{https://books.google.com/books?id=Zt0VBAAAQBAJ}
{\emph{On holomorphic mappings of Hermitian manifolds of the
same dimension}}, Proc. Sympos. Pure Math. 11 (1968), 157--170.

\bibitem{CMT} P. Chunaev, J. Mateu and X. Tolsa,
\href{https://doi.org/10.1007/s00209-019-02332-7}
{\emph{A family of singular integral operators which control the
Cauchy transform}}, Math. Z. 294 (2020), 1283--1340.
We use the numbering of
\href{https://arxiv.org/pdf/1803.02854\#page=54}{arXiv:1803.02854}.

\bibitem{Clem} H. Clemens, \href{https://doi.org/10.24033/asens.1521}
{\emph{Curves on generic hypersurfaces}},
Ann. Sci. \'Ecole Norm. Sup. (4) 19 (1986), 629--636.
\href{https://doi.org/10.24033/asens.1534}{Erratum}, ibid. 20 (1987), 281.

\bibitem{CZ} P. Corvaja and U. Zannier,
\href{https://doi.org/10.1353/ajm.2004.0034}
{\emph{On a general Thue's equation}},
Amer. J. Math. 126 (2004), 1033--1055.

\bibitem{CR} I. Coskun and E. Riedl,
\href{https://doi.org/10.1016/j.aim.2019.04.062}{\emph{Algebraic
hyperbolicity of the very general quintic surface in $\PP^3$}},
Adv. Math. 350 (2019), 1314--1323.

\bibitem{CTV} J. Cuf\'{\i}, X. Tolsa and J. Verdera,
\href{https://mat.uab.cat/~xtolsa/Cufi-Tolsa-Verdera.pdf}
{\emph{About the Jones--Wolff theorem on the Hausdorff
dimension of harmonic measure}}, lecture notes, Universitat Aut\`onoma de Barcelona, 2018.

\bibitem{CHLX} T. Cui, L. Hou, J. Liu and S.-Y. Xie,
\emph{A symmetry method for key vanishing lemmas and the
$2$-jet Riemann--Roch thresholds},
\href{https://arxiv.org/abs/2606.19155v3}{arXiv:2606.19155v3} (2026).

\bibitem{DarVF} L. Darondeau,
\href{https://doi.org/10.1007/s00209-015-1553-1}
{\emph{Slanted vector fields for jet spaces}},
Math. Z. 282 (2016), 547--575.

\bibitem{Deb} O. Debarre,
\href{https://doi.org/10.1112/S0010437X05001399}
{\emph{Varieties with ample cotangent bundle}},
Compos. Math. 141 (2005), 1445--1459.

\bibitem{Cadg} J.-P. Demailly,
\href{https://people.math.harvard.edu/~demarco/Math274/Demailly_ComplexAnalyticDiffGeom.pdf\#page=138}
{\emph{Complex analytic and differential geometry}},
Chapter III, Theorem~2.3 on extension of closed positive currents
and \S8 on Siu's theorem.

\bibitem{DemMeth} J.-P. Demailly,
\href{https://www-fourier.univ-grenoble-alpes.fr/~demailly/manuscripts/analmeth.pdf\#page=34}
{\emph{Analytic methods in algebraic geometry}}, \S5.

\bibitem{DemLelong} J.-P. Demailly,
\href{https://doi.org/10.1007/BF02392558}
{\emph{Nombres de Lelong g\'en\'eralis\'es, th\'eor\`emes
d'int\'egralit\'e et d'analyticit\'e}},
Acta Math. 159 (1987), 153--169.

\bibitem{DemReg} J.-P. Demailly,
\href{https://doi.org/10.1007/978-3-663-14196-9_4}
{\emph{Regularization of closed positive currents of type $(1,1)$
by the flow of a Chern connection}}, in \emph{Contributions to Complex Analysis and Analytic Geometry},
Aspects Math. E26,
Vieweg, Braunschweig, 1994, 105--126.

\bibitem{DemJets} J.-P. Demailly,
\href{https://doi.org/10.1090/pspum/062.2/1492539}
{\emph{Algebraic criteria for Kobayashi hyperbolic projective
varieties and jet differentials}}, in \emph{Algebraic
Geometry---Santa Cruz 1995}, Proc. Sympos. Pure Math. 62,
Part 2, Amer. Math. Soc., Providence, RI, 1997, 285--360.

\bibitem{Dem} J.-P. Demailly,
\href{https://doi.org/10.4310/PAMQ.2011.v7.n4.a6}
{\emph{Holomorphic Morse inequalities
and the Green--Griffiths--Lang conjecture}},
Pure Appl. Math. Q. 7 (2011), 1165--1208.

\bibitem{DemSurvey} J.-P. Demailly,
\href{https://doi.org/10.1007/s11537-019-1566-3}
{\emph{Recent results on the Kobayashi and Green--Griffiths--Lang
conjectures}}, Japan. J. Math. 15 (2020), 1--120.

\bibitem{DDG} J.-P. Demailly, S. Dinew, V. Guedj, P. H. Hiep,
S. Ko{\l}odziej and A. Zeriahi,
\href{https://doi.org/10.4171/JEMS/442}
{\emph{H\"older continuous solutions to Monge--Amp\`ere equations}},
J. Eur. Math. Soc. 16 (2014), 619--647.

\bibitem{DEG} J.-P. Demailly and J. El Goul,
\href{https://doi.org/10.1353/ajm.2000.0019}
{\emph{Hyperbolicity of generic surfaces of high degree in
projective $3$-space}},
Amer. J. Math. 122 (2000), 515--546.

\bibitem{DL} G.-E. Dethloff and S. S.-Y. Lu,
\href{https://doi.org/10.18910/11682}
{\emph{Logarithmic jet bundles and applications}},
Osaka J. Math. 38 (2001), 185--237.

\bibitem{DSW} G.-E. Dethloff, G. Schumacher and P.-M. Wong,
\href{https://arxiv.org/abs/alg-geom/9312007}
{\emph{Hyperbolicity of the complements of plane algebraic curves}},
Amer. J. Math. 117 (1995), 573--599.

\bibitem{DNS} T.-C. Dinh, V.-A. Nguy\^en and N. Sibony,
\href{https://doi.org/10.1007/s00208-011-0730-8}
{\emph{Heat equation and ergodic theorems for Riemann surface
laminations}}, Math. Ann. 354 (2012), 331--376.

\bibitem{DMR} S. Diverio, J. Merker and E. Rousseau,
\href{https://doi.org/10.1007/s00222-010-0232-4}
{\emph{Effective algebraic degeneracy}},
Invent. Math. 180 (2010), 161--223.

\bibitem{DR} S. Diverio and E. Rousseau,
\href{https://doi.org/10.4171/LEM/61-3/4-6}
{\emph{The exceptional set and the Green--Griffiths locus
do not always coincide}}, Enseign. Math. (2) 61 (2015), 417--452.

\bibitem{DGLevi} F. Docquier and H. Grauert,
\href{https://doi.org/10.1007/BF01360084}
{\emph{Levisches Problem und Rungescher Satz f\"ur Teilgebiete
Steinscher Mannigfaltigkeiten}}, Math. Ann. 140 (1960), 94--123.
For the statement on unbranched Riemann domains see also
\href{https://webdoc.sub.gwdg.de/ebook/serien/e/mpi_mathematik/2005/91.pdf}
{M. Col\c toiu and K. Diederich, introduction, p.~1}.

\bibitem{DuXie} Y.-H. Du and S.-Y. Xie,
\emph{Sharp summability of Nevanlinna defects for finite-lower-order
holomorphic curves}, \href{https://arxiv.org/abs/2608.20216}{arXiv:2608.20216} (2026).

\bibitem{DuvSix} J. Duval,
\href{https://doi.org/10.1007/s00208-004-0551-0}
{\emph{Une sextique hyperbolique dans $\PP^3(\C)$}},
Math. Ann. 330 (2004), 473--476.

\bibitem{DuvSing} J. Duval,
\href{https://doi.org/10.1016/j.ansens.2006.01.002}
{\emph{Singularit\'es des courants d'Ahlfors}},
Ann. Sci. \'Ecole Norm. Sup. (4) 39 (2006), 527--533.

\bibitem{Duv} J. Duval,
\href{https://doi.org/10.1007/s00222-008-0119-9}
{\emph{Sur le lemme de Brody}},
Invent. Math. 173 (2008), 305--314.

\bibitem{ElG} J. El Goul,
\href{https://ir.library.osaka-u.ac.jp/repo/ouka/all/6712/}
{\emph{Logarithmic jets and hyperbolicity}},
Osaka J. Math. 40 (2003), 469--491.

\bibitem{ElMir} H. El Mir, \href{https://doi.org/10.1007/BF02392374}
{\emph{Sur le prolongement des courants
positifs ferm\'es}}, Acta Math. 153 (1984), 1--45.

\bibitem{ES} A. Eremenko and M. Sodin,
\href{https://www.mathnet.ru/eng/aa235}
{\emph{Distribution of values of meromorphic functions and meromorphic
curves from the standpoint of potential theory}},
Algebra i Analiz 3 (1991), no.~1, 131--164.

\bibitem{EFweights} J.-H. Evertse and R. G. Ferretti,
\href{https://doi.org/10.1155/S107379280210804X}
{\emph{Diophantine inequalities on projective varieties}},
Int. Math. Res. Not. 2002, no.~25, 1295--1330.

\bibitem{EFsub} J.-H. Evertse and R. G. Ferretti,
\href{https://doi.org/10.1007/978-3-211-74280-8_9}
{\emph{A generalization of the Subspace Theorem with polynomials of higher degree}},
in \emph{Diophantine Approximation}, Dev. Math. 16, Springer, Vienna, 2008, 175--198.

\bibitem{Stein} F. Forstneri\v c,
\href{https://www.numdam.org/article/AIF_2005__55_3_733_0.pdf\#page=5}
{\emph{Extending holomorphic mappings from subvarieties in
Stein manifolds}},
\href{https://doi.org/10.5802/aif.2112}
{Ann. Inst. Fourier 55 (2005), 733--751}, Theorem~2.1.

\bibitem{ForstBook} F. Forstneri\v c,
\href{https://doi.org/10.1007/978-3-319-61058-0}
{\emph{Stein manifolds and holomorphic mappings}},
2nd ed., Ergebnisse der Mathematik und ihrer Grenzgebiete (3) 56,
Springer, Cham, 2017.

\bibitem{Furst} H. Furstenberg,
\href{https://doi.org/10.1017/S0143385708000084}
{\emph{Ergodic fractal measures and dimension conservation}},
Ergodic Theory Dynam. Systems 28 (2008), 405--422.

\bibitem{GG} M. Green and P. Griffiths,
\href{https://doi.org/10.1007/978-1-4613-8109-9_4}{\emph{Two
applications of algebraic geometry to entire holomorphic mappings}},
in \emph{The Chern Symposium 1979}, Springer, New York, 1980, 41--74.

\bibitem{GrVol} P. A. Griffiths,
\href{https://doi.org/10.2307/1970883}
{\emph{Holomorphic mapping into canonical algebraic varieties}},
Ann. of Math. (2) 93 (1971), 439--458.

\bibitem{Gromov} M. Gromov,
\href{https://www.numdam.org/item/PMIHES_1982__56__5_0/}
{\emph{Volume and bounded cohomology}},
Publ. Math. Inst. Hautes \'Etudes Sci. 56 (1982), 5--99.

\bibitem{GAGA} A. Grothendieck et al.,
\href{https://doi.org/10.1007/BFb0058656}
{\emph{Rev\^etements
\'etales et groupe fondamental (SGA 1)}},
Lecture Notes in Mathematics 224, Springer, Berlin, 1971.

\bibitem{GZext} Q. Guan and X. Zhou,
\href{https://doi.org/10.1007/s11425-014-4946-4}
{\emph{Optimal constant in an $L^2$ extension problem and a proof
of a conjecture of Ohsawa}},
Sci. China Math. 58 (2015), 35--59.

\bibitem{GHX} B. Guo, L. Hou and S.-Y. Xie,
\emph{Kobayashi hyperbolicity conjecture},
\href{https://arxiv.org/abs/2612.13488}{arXiv:2612.13488} (2026).

\bibitem{GHXII} B. Guo, L. Hou and S.-Y. Xie,
\href{https://xiesongyan.github.io/papers/guo_hou_xie_hyperbolicity_in_low_dimensions_2026.pdf?v=0c43fec77441}
{\emph{Hyperbolicity in low dimensions: hypersurfaces and their complements}},
preliminary draft, 13 December 2026.

\bibitem{GWabc} J. Guo and J. T.-Y. Wang,
\href{https://doi.org/10.1090/tran/9175}
{\emph{A complex case of Vojta's general $abc$ conjecture and cases
of Campana's orbifold conjecture}},
Trans. Amer. Math. Soc. 377 (2024), 4961--4991.

\bibitem{Hatch} A. Hatcher,
\href{https://pi.math.cornell.edu/~hatcher/AT/AT.pdf\#page=101}
{\emph{Algebraic topology}}, Cambridge Univ. Press, Cambridge, 2002.

\bibitem{Hir} H. Hironaka,
\emph{Resolution of singularities of an algebraic variety
over a field of characteristic zero},
\href{https://doi.org/10.2307/1970486}{I},
\href{https://doi.org/10.2307/1970547}{II},
Ann. of Math. (2) 79 (1964), 109--203, 205--326.

\bibitem{Hochman} M. Hochman,
\href{https://doi.org/10.4171/JEMS/201}
{\emph{A ratio ergodic theorem for multiparameter non-singular actions}},
J. Eur. Math. Soc. 12 (2010), 365--383.

\bibitem{HS} M. Hochman and P. Shmerkin,
\href{https://doi.org/10.4007/annals.2012.175.3.1}
{\emph{Local entropy averages and projections of fractal measures}},
Ann. of Math. (2) 175 (2012), 1001--1059.

\bibitem{HHMXconics} L. Hou, D. T. Huynh, J. Merker and S.-Y. Xie,
\emph{A second main theorem for entire curves intersecting three conics},
\href{https://arxiv.org/abs/2512.03948v4}{arXiv:2512.03948v4} (2025, revised 2026).

\bibitem{HHMX} L. Hou, D. T. Huynh, J. Merker and S.-Y. Xie,
\emph{Vanishing of invariant $2$-jet differentials and improved
hyperbolicity degree bounds in dimension two},
\href{https://arxiv.org/abs/2603.14881v4}{arXiv:2603.14881v4} (2026).

\bibitem{HWX} L. Hou, P. Wang and S.-Y. Xie,
\emph{Invariant two-jets and effective hyperbolicity for complements
of two plane curves},
\href{https://arxiv.org/abs/2608.22714}{arXiv:2608.22714} (2026).

\bibitem{HLenv} X. Huang and X. Li,
\href{https://doi.org/10.1007/s00208-022-02517-2}
{\emph{Extension of multivalued holomorphic functions on a Stein space}},
Math. Ann. 388 (2024), 2561--2572.

\bibitem{HVX} D. T. Huynh, D.-V. Vu and S.-Y. Xie,
\href{https://doi.org/10.5802/aif.3253}
{\emph{Entire holomorphic curves into projective spaces intersecting
a generic hypersurface of high degree}},
Ann. Inst. Fourier (Grenoble) 69 (2019), 653--671.

\bibitem{HX} D. T. Huynh and S.-Y. Xie,
\href{https://doi.org/10.1016/j.matpur.2021.05.007}
{\emph{On Ahlfors currents}},
J. Math. Pures Appl. (9) 156 (2021), 307--327.

\bibitem{IvaShell} S. Ivashkovich,
\href{https://doi.org/10.1007/s00039-010-0105-4}
{\emph{Vanishing cycles in holomorphic foliations by curves
and foliated shells}}, Geom. Funct. Anal. 21 (2011), 70--140.
Preprint \href{https://arxiv.org/abs/0812.2114v3}{arXiv:0812.2114v3}.

\bibitem{JW} P. W. Jones and T. H. Wolff,
\href{https://doi.org/10.1007/BF02392296}
{\emph{Hausdorff dimension of harmonic measures in the plane}},
Acta Math. 161 (1988), 131--144.

\bibitem{Kaw} Y. Kawamata,
\href{https://doi.org/10.1007/BF01389820}
{\emph{On Bloch's conjecture}},
Invent. Math. 57 (1980), 97--100.

\bibitem{Kechris} A. S. Kechris,
\href{https://doi.org/10.1007/978-1-4612-4190-4}
{\emph{Classical descriptive set theory}},
Graduate Texts in Mathematics 156, Springer, New York, 1995.

\bibitem{Kis} C. O. Kiselman,
\href{https://doi.org/10.1007/BF01403083}
{\emph{The partial Legendre transformation for plurisubharmonic
functions}}, Invent. Math. 49 (1978), 137--148.

\bibitem{Kizuka} T. Kizuka,
\href{https://www.acadsci.fi/mathematica/Vol20/kizuka.pdf}
{\emph{On the movement of the Poincar\'e metric with the
pseudoconvex deformation of open Riemann surfaces}},
Ann. Acad. Sci. Fenn. Math. 20 (1995), 327--331.

\bibitem{Kneser} H. Kneser,
\href{https://doi.org/10.1007/BF01455699}
{\emph{Die kleinste Bedeckungszahl innerhalb einer Klasse von
Fl\"achenabbildungen}}, Math. Ann. 103 (1930), 347--358.

\bibitem{KobVol} S. Kobayashi,
\href{https://books.google.com/books?id=Zt0VBAAAQBAJ}
{\emph{Volume elements, holomorphic mappings and Schwarz's lemma}},
Proc. Sympos. Pure Math. 11 (1968), 253--260.

\bibitem{Kob} S. Kobayashi,
\href{https://catalog.library.tamu.edu/Record/in00000124314/Description}
{\emph{Hyperbolic manifolds and holomorphic mappings}}, Pure and Applied
Mathematics 2, Marcel Dekker, New York, 1970.

\bibitem{KO} S. Kobayashi and T. Ochiai,
\href{https://doi.org/10.1007/BF01389863}
{\emph{Meromorphic mappings onto compact complex spaces of general type}},
Invent. Math. 31 (1975), 7--16.

\bibitem{Krutin} V. I. Krutin',
\href{https://doi.org/10.1070/IM1979v013n02ABEH002045}
{\emph{On the magnitudes of the positive deviations and of the defects
of entire curves of finite lower order}},
Math. USSR-Izv. 13 (1979), 307--334.

\bibitem{Lang} S. Lang,
\href{https://doi.org/10.1090/S0273-0979-1986-15426-1}{\emph{Hyperbolic
and Diophantine analysis}}, Bull. Amer. Math. Soc. (N.S.) 14 (1986),
159--205.

\bibitem{LangBook} S. Lang, \href{https://doi.org/10.1007/978-1-4757-1945-1}
{\emph{Introduction to complex
hyperbolic spaces}}, Springer, New York, 1987.

\bibitem{LuYau} S. S.-Y. Lu and S.-T. Yau,
\href{https://doi.org/10.1073/pnas.87.1.80}
{\emph{Holomorphic curves in surfaces of general type}},
Proc. Natl. Acad. Sci. USA 87 (1990), 80--82.

\bibitem{MTV} J. Mateu, X. Tolsa and J. Verdera,
\href{https://mat.uab.cat/~xtolsa/mh123.pdf\#page=6}
{\emph{On the semiadditivity of analytic capacity and planar
Cantor sets}},
Contemp. Math. 320 (2003), 259--278.

\bibitem{McQ} M. McQuillan, \emph{Diophantine approximations
and foliations}, Publ. Math. IHES 87 (1998), 121--174,
\href{https://www.numdam.org/item/PMIHES_1998__87__121_0/}{published text}.

\bibitem{McQ3} M. McQuillan,
\href{https://doi.org/10.1007/s000390050091}{\emph{Holomorphic curves
on hyperplane sections of $3$-folds}},
Geom. Funct. Anal. 9 (1999), 370--392.

\bibitem{McShane} E. J. McShane,
\href{https://doi.org/10.1090/S0002-9904-1934-05978-0}
{\emph{Extension of range of functions}},
Bull. Amer. Math. Soc. 40 (1934), 837--842.

\bibitem{Melnikov} M. S. Mel'nikov,
\href{https://doi.org/10.1070/SM1995v186n06ABEH000045}
{\emph{Analytic capacity: discrete approach and curvature of
measure}}, Sb. Math. 186 (1995), 827--846.

\bibitem{MerkerVF} J. Merker,
\href{https://doi.org/10.5802/aif.2458}
{\emph{Low pole order frames on vertical jets of the universal
hypersurface}}, Ann. Inst. Fourier (Grenoble) 59 (2009), 1077--1104.

\bibitem{Merker} J. Merker,
\href{https://doi.org/10.1007/978-3-319-11523-8_4}
{\emph{Algebraic differential equations
for entire holomorphic curves in projective hypersurfaces of
general type: optimal lower degree bound}},
in \emph{Geometry and Analysis on Manifolds}, Progr. Math. 308,
Birkh\"auser, Cham, 2015, 41--142.

\bibitem{Miy} Y. Miyaoka,
\emph{Algebraic surfaces with positive indices},
in \emph{Classification of algebraic and analytic manifolds} (Katata, 1982),
Progr. Math. 39, Birkh\"auser, Boston, 1983, 281--301.

\bibitem{Nakamaye} M. Nakamaye,
\href{https://doi.org/10.1007/s002080000149}
{\emph{Stable base loci of linear series}},
Math. Ann. 318 (2000), 837--847.

\bibitem{NTV} F. Nazarov, S. Treil and A. Volberg,
\href{https://doi.org/10.1155/S1073792898000312}
{\emph{Weak type estimates and Cotlar inequalities for
Calder\'on--Zygmund operators on nonhomogeneous spaces}},
Int. Math. Res. Not. 1998, no.~9, 463--487.
We use the numbering of
\href{https://arxiv.org/pdf/math/9711210\#page=7}{arXiv:math/9711210}.

\bibitem{Nev} R. Nevanlinna,
\href{https://doi.org/10.1007/BF02543858}
{\emph{Zur Theorie der meromorphen Funktionen}},
Acta Math. 46 (1925), 1--99.

\bibitem{Nog} J. Noguchi,
\href{https://doi.org/10.1017/S0027763000019504}
{\emph{Lemma on logarithmic derivatives and holomorphic curves
in algebraic varieties}}, Nagoya Math. J. 83 (1981), 213--233.

\bibitem{NogLog} J. Noguchi,
\href{https://doi.org/10.1007/978-3-663-06816-7_11}
{\emph{Logarithmic jet spaces and extensions of de Franchis' theorem}},
in \emph{Contributions to Several Complex Variables},
Vieweg, Braunschweig, 1986, 227--249.

\bibitem{NW} J. Noguchi and J. Winkelmann,
\href{https://doi.org/10.1007/978-4-431-54571-2}
{\emph{Nevanlinna theory in several complex variables and
Diophantine approximation}}, Grundlehren Math. Wiss. 350,
Springer, Tokyo, 2014.

\bibitem{NWYdeg} J. Noguchi, J. Winkelmann and K. Yamanoi,
\href{https://arxiv.org/abs/math/0507122}
{\emph{Degeneracy of holomorphic curves into algebraic varieties}},
J. Math. Pures Appl. (9) 88 (2007), 293--306.

\bibitem{NWYII} J. Noguchi, J. Winkelmann and K. Yamanoi,
\href{https://doi.org/10.1515/FORUM.2008.024}
{\emph{The second main theorem for holomorphic curves into semiabelian
varieties II}}, Forum Math. 20 (2008), 469--503.

\bibitem{Ochiai} T. Ochiai,
\href{https://doi.org/10.1007/BF01390205}
{\emph{On holomorphic curves in algebraic varieties with ample
irregularity}}, Invent. Math. 43 (1977), 83--96.

\bibitem{Ohs88} T. Ohsawa,
\href{https://doi.org/10.2977/PRIMS/1195175200}
{\emph{On the extension of $L^2$ holomorphic functions II}},
Publ. Res. Inst. Math. Sci. 24 (1988), 265--275.

\bibitem{OT} T. Ohsawa and K. Takegoshi,
\href{https://doi.org/10.1007/BF01166457}
{\emph{On the extension of $L^2$ holomorphic functions}},
Math. Z. 195 (1987), 197--204.

\bibitem{WCA} OpenAI,
\href{https://github.com/openai/math/blob/0a7d702ba75db81ba09de7600adeefcd637588c1/preprints/The-abc-conjecture-December-11-2026/paper.pdf}{\emph{The $abc$ conjecture}},
preprint, 11 December 2026.

\bibitem{WCV} OpenAI,
\href{https://github.com/openai/math/blob/0a7d702ba75db81ba09de7600adeefcd637588c1/preprints/Vojtas-conjecture-and-strong-Bombieri-Lang-December-11-2026/paper.pdf}{\emph{Vojta's conjecture and strong Bombieri--Lang}},
preprint, 11 December 2026.

\bibitem{Paun} M. P\u{a}un,
\href{https://doi.org/10.1007/s00208-007-0172-5}{\emph{Vector fields on
the total space of hypersurfaces in the projective space and
hyperbolicity}}, Math. Ann. 340 (2008), 875--892.

\bibitem{PaunSib} M. P\u{a}un and N. Sibony,
\href{https://smf.emath.fr/node/3576155}
{\emph{Value distribution theory for parabolic Riemann surfaces}},
Panor. Synth\`eses 56 (2021), 13--72.

\bibitem{RY} E. Riedl and D. Yang,
\href{https://doi.org/10.1090/jag/786}
{\emph{Applications of a Grassmannian technique to hyperbolicity,
Chow equivalency, and Seshadri constants}},
J. Algebraic Geom. 31 (2022), 1--12.

\bibitem{Rou} E. Rousseau,
\href{https://doi.org/10.1017/S0027763000009685}
{\emph{Logarithmic vector fields and hyperbolicity}},
Nagoya Math. J. 195 (2009), 21--40.

\bibitem{RouOrb} E. Rousseau,
\href{https://doi.org/10.1090/S0002-9947-10-05019-1}
{\emph{Hyperbolicity of geometric orbifolds}},
Trans. Amer. Math. Soc. 362 (2010), 3799--3826,
\href{https://eroussea.perso.math.cnrs.fr/orbifold3.pdf\#page=22}
{Theorem~6.7 in the author's version}.

\bibitem{RuSMT} M. Ru,
\href{https://doi.org/10.1353/ajm.2004.0006}
{\emph{A defect relation for holomorphic curves intersecting hypersurfaces}},
Amer. J. Math. 126 (2004), 215--226.

\bibitem{RuAnn} M. Ru,
\href{https://doi.org/10.4007/annals.2009.169.255}
{\emph{Holomorphic curves into algebraic varieties}},
Ann. of Math. (2) 169 (2009), 255--267.

\bibitem{RWdef} M. Ru and J. T.-Y. Wang,
\href{https://doi.org/10.2140/pjm.2025.338.349}
{\emph{Defect relation of $n+1$ components through the GCD method}},
Pacific J. Math. 338 (2025), 349--371.

\bibitem{RWabc} M. Ru and J. T.-Y. Wang,
\href{https://doi.org/10.1515/crelle-2026-0020}
{\emph{Vojta's $abc$ conjecture for entire curves in toric varieties
highly ramified over the boundary}},
J. Reine Angew. Math. 834 (2026), 93--130.

\bibitem{RS} D. Ruelle and D. Sullivan,
\href{https://doi.org/10.1016/0040-9383(75)90016-6}
{\emph{Currents, flows and diffeomorphisms}},
Topology 14 (1975), 319--327.

\bibitem{Shi} B. Shiffman,
\href{https://doi.org/10.1512/iumj.1979.28.28044}
{\emph{On holomorphic curves and meromorphic maps in projective space}},
Indiana Univ. Math. J. 28 (1979), 627--641.

\bibitem{ShZ} B. Shiffman and M. Zaidenberg,
\emph{Constructing low degree hyperbolic surfaces in $\PP^3$},
Houston J. Math. 28 (2002), 377--388.

\bibitem{Sib85} N. Sibony,
\href{https://doi.org/10.1215/S0012-7094-85-05210-X}
{\emph{Quelques probl\`emes de prolongement de courants en analyse
complexe}}, Duke Math. J. 52 (1985), 157--197.

\bibitem{Siu} Y.-T. Siu, \href{https://doi.org/10.1007/BF01389965}
{\emph{Analyticity of sets associated to
Lelong numbers and the extension of closed positive currents}},
Invent. Math. 27 (1974), 53--156.

\bibitem{SiuICM} Y.-T. Siu,
\emph{Some recent transcendental techniques in algebraic and complex
geometry},
in \emph{Proceedings of the International Congress of Mathematicians,
Beijing 2002}, Vol.~I, Higher Education Press, Beijing, 2002, 439--448.

\bibitem{SiuAbel} Y.-T. Siu,
\href{https://doi.org/10.1007/978-3-642-18908-1_16}
{\emph{Hyperbolicity in complex geometry}}, in
\emph{The Legacy of Niels Henrik Abel}, Springer, Berlin, 2004,
543--566.

\bibitem{SiuHyp} Y.-T. Siu,
\href{https://doi.org/10.1007/s00222-015-0584-x}{\emph{Hyperbolicity
of generic high-degree hypersurfaces in complex projective space}},
Invent. Math. 202 (2015), 1069--1166.

\bibitem{SY96} Y.-T. Siu and S.-K. Yeung,
\href{https://doi.org/10.1007/s002220050064}
{\emph{Hyperbolicity of the complement of a generic smooth curve
of high degree in the complex projective plane}},
Invent. Math. 124 (1996), 573--618.

\bibitem{SY97} Y.-T. Siu and S.-K. Yeung,
\href{https://doi.org/10.1353/ajm.1997.0033}
{\emph{Defects for ample divisors of abelian varieties, Schwarz lemma,
and hyperbolic hypersurfaces of low degrees}},
Amer. J. Math. 119 (1997), 1139--1172.
\href{https://doi.org/10.1353/ajm.2003.0020}{Addendum}, ibid. 125 (2003), 441--448.

\bibitem{Skoda} H. Skoda, \href{https://doi.org/10.1007/BF01389217}
{\emph{Prolongement des courants positifs
ferm\'es de masse finie}}, Invent. Math. 66 (1982), 361--376.

\bibitem{Art} The Stacks Project,
\href{https://stacks.math.columbia.edu/tag/0CAT}
{\emph{\'Etale neighbourhoods and Artin approximation}},
Lemma~37.39.2.

\bibitem{RRGal} The Stacks Project,
\href{https://stacks.math.columbia.edu/tag/0BRE}
{\emph{Group actions and integral closure}},
Lemma~15.112.10.

\bibitem{RRProj} The Stacks Project,
\href{https://stacks.math.columbia.edu/tag/0C6J}
{\emph{Projective morphisms}, Tag 0C6J}.

\bibitem{RRrings} The Stacks Project,
\href{https://stacks.math.columbia.edu/tag/0AH2}{regularity of completion},
\href{https://stacks.math.columbia.edu/tag/0AG0}{factoriality of regular local rings},
\href{https://stacks.math.columbia.edu/tag/0BSK}{henselization},
\href{https://stacks.math.columbia.edu/tag/04GE}{henselian local rings}
and \href{https://stacks.math.columbia.edu/tag/00R4}{miracle flatness}.

\bibitem{ValExt} The Stacks Project,
\href{https://stacks.math.columbia.edu/tag/00IA}
{\emph{Valuation rings}}, Lemma~10.50.2, and
\href{https://stacks.math.columbia.edu/tag/0ASF}
{\emph{Extensions of valuation rings}}, Lemma~15.125.2.

\bibitem{ZMT} The Stacks Project,
\emph{Zariski's Main Theorem},
\href{https://stacks.math.columbia.edu/tag/082I}{Lemma~76.34.1}
and \href{https://stacks.math.columbia.edu/tag/082J}{Lemma~76.34.2}.

\bibitem{RRwork} \emph{Strict log resolution. II. Semistable models,
foliations and factorization}, AI-generated exposition,
December 2026, \S\S103--104, 108--110, 112--113, 118, 124--125.
See the \href{https://kokunoyumeto.github.io/resolution-of-singularities-workbench/Strict-log-resolution-II.pdf\#page=312}
{ordinary tangent line and the correction of a Cartier bound},
pp.~1105--1112, and the
\href{https://github.com/KokunoYumeto/resolution-of-singularities-workbench/blob/2e2223782f375df1c510ad30fcf59957b63b50eb/human_proof/specialist/foliations.tex}{source text}
in the \emph{Resolution of Singularities Workbench}.

\bibitem{RRTem} M. Temkin,
\href{https://doi.org/10.1215/00127094-1699539}
{\emph{Functorial desingularization of quasi-excellent schemes
in characteristic zero: The nonembedded case}},
Duke Math. J. 161 (2012), 2207--2254.
See also \href{https://arxiv.org/pdf/0904.1592\#page=3}
{Theorem~1.2.1 of the preprint}.

\bibitem{TemPrinc} M. Temkin,
\emph{Functorial desingularization over $\mathbf Q$: boundaries and the embedded case},
\href{https://arxiv.org/pdf/0912.2570v3\#page=4}{arXiv:0912.2570v3}, Theorem~1.1.11.

\bibitem{TemTr} M. Temkin,
\href{https://doi.org/10.1016/j.jalgebra.2020.10.002}
{\emph{Topological transcendence degree}},
J. Algebra 568 (2021), 35--60.

\bibitem{TolPlus} X. Tolsa,
\href{https://doi.org/10.1512/iumj.2002.51.2202}
{\emph{On the analytic capacity $\gamma_+$}},
Indiana Univ. Math. J. 51 (2002), 317--343.

\bibitem{TolActa} X. Tolsa,
\href{https://doi.org/10.1007/BF02393237}
{\emph{Painlev\'e's problem and the semiadditivity of analytic
capacity}}, Acta Math. 190 (2003), 105--149.

\bibitem{Tol} X. Tolsa,
\href{https://annals.math.princeton.edu/wp-content/uploads/annals-v162-n3-p03.pdf}
{\emph{Bilipschitz maps, analytic capacity, and the Cauchy
integral}}, Ann. of Math. 162 (2005), 1243--1304, Theorem~1.1.

\bibitem{Voj} P. Vojta,
\href{https://doi.org/10.1007/BFb0072989}
{\emph{Diophantine approximations and value distribution theory}},
Lecture Notes in Mathematics 1239, Springer, Berlin, 1987.

\bibitem{VojNev} P. Vojta,
\href{https://doi.org/10.1007/978-3-642-15945-9_3}
{\emph{Diophantine approximation and Nevanlinna theory}},
in \emph{Arithmetic Geometry}, Lecture Notes in Mathematics 2009,
Springer, Berlin, 2011, 111--224,
\href{https://math.berkeley.edu/~vojta/cime/cime.pdf\#page=93}
{Conjecture~26.7(b) in the author's version}.

\bibitem{Weitsman} A. Weitsman,
\href{https://doi.org/10.1007/BF02392158}
{\emph{A theorem on Nevanlinna deficiencies}},
Acta Math. 128 (1972), 41--52.

\bibitem{XieCot} S.-Y. Xie,
\href{https://doi.org/10.1007/s00222-017-0783-8}
{\emph{On the ampleness of the cotangent bundles of complete
intersections}},
Invent. Math. 212 (2018), 941--996.

\bibitem{XZ} S.-Y. Xie and S. Zhao,
\emph{Kobayashi hyperbolicity of general surfaces via the
Poincar\'e problem},
\href{https://arxiv.org/abs/2609.06644}{arXiv:2609.06644} (2026).

\bibitem{Xu} G. Xu, \href{https://doi.org/10.4310/jdg/1214454680}
{\emph{Subvarieties of general hypersurfaces
in projective space}}, J. Differential Geom. 39 (1994), 139--172.

\bibitem{XuPlane} G. Xu,
\href{https://doi.org/10.1353/ajm.1996.0030}
{\emph{On the complement of a generic curve in the projective plane}},
Amer. J. Math. 118 (1996), 611--620.

\bibitem{Yam} H. Yamaguchi,
\href{https://doi.org/10.4099/math1924.7.319}
{\emph{Calcul des variations analytiques}},
Japan. J. Math. (N.S.) 7 (1981), 319--377.

\bibitem{YamSMT} K. Yamanoi,
\href{https://doi.org/10.1515/form.2004.035}
{\emph{Holomorphic curves in Abelian varieties and intersections with
higher codimensional subvarieties}}, Forum Math. 16 (2004), 749--788.

\bibitem{YanChen} Q. M. Yan and Z. H. Chen,
\href{https://doi.org/10.1007/s10114-007-0962-4}
{\emph{Weak Cartan-type second main theorem for holomorphic curves}},
Acta Math. Sin. (Engl. Ser.) 24 (2008), 455--462.

\bibitem{ZaiEmbed} M. G. Zaidenberg,
\href{https://doi.org/10.1070/SM1986v055n01ABEH002991}
{\emph{On hyperbolic embedding of complements of divisors and the limiting behavior of the Kobayashi--Royden metric}},
Math. USSR-Sb. 55 (1986), 55--70.

\bibitem{Zai} M. G. Zaidenberg,
\href{https://doi.org/10.1007/s10688-009-0015-0}
{\emph{Hyperbolicity of generic deformations}},
Funct. Anal. Appl. 43 (2009), 113--118.
\end{thebibliography}
\end{document}